\documentclass[11pt,letterpaper,oneside,openany]{book}
\usepackage[T1]{fontenc}
\usepackage{lmodern,amsmath,amssymb,amsthm,mathtools,microtype}

\usepackage[letterpaper,top=.92in,bottom=.91in,left=1in,right=1in,headheight=15pt,headsep=17pt,footskip=29pt]{geometry}
\usepackage{needspace}
\usepackage{xcolor,fancyhdr,titlesec,array,booktabs,tikz}
\usetikzlibrary{arrows.meta}
\usepackage[hidelinks,bookmarksnumbered=true,bookmarksdepth=2]{hyperref}
\hypersetup{pdftitle={Dimension Drop and Entropy Rigidity for Salem Bernoulli Convolutions},
pdfauthor={Guozheng Cheng, Xiang Fang, Xueqing Ma, Hongli Zhang},
pdfsubject={Exact sums, dimension and the quartic recurrences}}
\definecolor{ink}{HTML}{1C3849}
\definecolor{sea}{HTML}{126C67}
\definecolor{muted}{HTML}{425D6C}
\definecolor{rulegrey}{HTML}{B5C8CA}
\titleclass{\part}{straight}
\titleclass{\chapter}{straight}
\titleformat{\part}[block]{\large\sffamily\bfseries\color{sea}}{Part \thepart\enspace\textbar}{.6em}{}
\titlespacing*{\part}{0pt}{0pt}{5pt}
\titleformat{\chapter}[block]{\LARGE\bfseries\raggedright\color{ink}}{\thechapter}{.5em}{}
\titlespacing*{\chapter}{0pt}{4pt}{6pt}
\titleformat{\section}[block]{\large\bfseries\color{ink}}{\thesection}{.6em}{}
\titlespacing*{\section}{0pt}{9pt}{3pt}
\counterwithout{figure}{chapter}
\counterwithout{equation}{chapter}

\newtheoremstyle{headline}{7pt}{5pt}{\itshape}{}{\bfseries\color{ink}}{.}{.55em}{}
\theoremstyle{headline}
\newtheorem{principal}{Theorem}
\newtheorem{enclosure}{Quantitative bounds}

\newtheorem{theorem}{Theorem}[chapter]
\newtheorem{lemma}[theorem]{Lemma}
\newtheorem{proposition}[theorem]{Proposition}
\newtheorem{corollary}[theorem]{Corollary}
\newtheoremstyle{romanbody}{7pt}{5pt}{}{}{\bfseries\color{ink}}{.}{.55em}{}
\theoremstyle{romanbody}
\newtheorem{definition}[theorem]{Definition}
\newtheorem{example}[theorem]{Example}
\newtheorem{record}[theorem]{Record}
\newcommand{\ppr}{\mathfrak p}
\newcommand{\ssr}{\mathfrak s}
\newcommand{\gap}{\mathfrak g}
\newcommand{\KL}{\operatorname{KL}}
\newcommand{\A}{\mathcal A}
\newcommand{\Z}{\mathbb Z}
\newcommand{\R}{\mathbb R}
\newcommand{\T}{\mathbb T}
\newcommand{\Ord}{\mathcal O}
\newcommand{\E}{\mathbb E}
\newcommand{\Prob}{\mathbb P}
\newcommand{\rev}{\mathrm{rev}}
\newcommand{\law}{\mathrel{\overset{\mathrm{law}}{=}}}
\newcommand{\Haar}{m_{\T^d}}
\newcommand{\doi}[1]{\href{https://doi.org/#1}{\textcolor{sea}{doi:\nolinkurl{#1}}}}
\newcommand{\biblink}[2]{\href{#1}{\textcolor{sea}{#2}}}

\newcommand{\BiasProfileFigure}{%
\begin{center}
\begin{minipage}{\linewidth}\centering
\begin{tikzpicture}[x=1cm,y=1cm,>=Stealth,font=\small]
\begin{scope}
\node[anchor=west,font=\bfseries\small] at (0,3.48) {$D_2(1/2)<1$};
\draw[gray!75,->] (0,0)--(5.85,0) node[right,text=black] {$p$};\draw[gray!75,->] (0,0)--(0,3.03) node[above left,text=black,inner sep=1pt] {$D_2$};
\draw[gray,dashed] (0,2.72)--(5.55,2.72);
\node[left] at (0,2.72) {$1$};
\draw[very thick,teal!85!black]
(0,0)
.. controls (1.1,1.85) and (1.9,2.35) ..
(2.775,2.35)
.. controls (3.65,2.35) and (4.45,1.85) ..
(5.55,0);
\node[below] at (0,0) {$0$};\node[below] at (2.775,0) {$1/2$};\node[below] at (5.55,0) {$1$};
\node[anchor=north,text width=5.4cm,align=left,font=\footnotesize] at (2.775,-.48) {Only $p=1/2$ attains the maximum.};
\end{scope}
\begin{scope}[xshift=6.6cm]
\node[anchor=west,font=\bfseries\small] at (0,3.48) {$D_2(1/2)=1$};
\draw[gray!75,->] (0,0)--(5.85,0) node[right,text=black] {$p$};\draw[gray!75,->] (0,0)--(0,3.03) node[above left,text=black,inner sep=1pt] {$D_2$};
\draw[gray,dashed] (0,2.72)--(5.55,2.72);\node[left] at (0,2.72) {$1$};
\draw[very thick,violet!80!black] (0,0) .. controls (.78,1.82) and (1.33,2.72) .. (1.82,2.72) -- (3.73,2.72) .. controls (4.22,2.72) and (4.77,1.82) .. (5.55,0);
\node[below] at (0,0) {$0$};\node[below] at (2.775,0) {$1/2$};\node[below] at (5.55,0) {$1$};
\node[anchor=north,text width=5.4cm,align=left,font=\footnotesize] at (2.775,-.48) {The central interval may reduce to a single point.};
\end{scope}
\end{tikzpicture}
\refstepcounter{figure}\label{fig:bias}
\par\small\textbf{Figure \thefigure.} The graphs show the two alternatives for $D_2$. They indicate monotonicity only. They make no assertion about smoothness or about the monotonicity of $D_1$.\par
\end{minipage}
\end{center}
}

\newcommand{\DeficitIdentity}{%
\begin{equation}\label{eq:deficits}
\underbrace{\log\beta-h_2}_{\text{collision pressure}}
=\underbrace{\log\beta-h_1}_{\text{Shannon deficit}}
+\underbrace{h_1-h_2}_{\text{entropy gap}}.
\end{equation}}
\newcommand{\PaperOpening}{%
\chapter*{Introduction}\markboth{Introduction}{Introduction}\phantomsection\label{intro}
\addcontentsline{toc}{chapter}{Introduction}

Two words of the same length can have the same value in a
nonintegral base.
For example, the root $\beta\in(1,2)$ of
$X^4-X^3-X^2-X+1$ satisfies
\[
1+r^4=r+r^2+r^3,\qquad r=\beta^{-1}.
\]
Thus the words $10001$ and $01110$, read in increasing powers
of $r$, give the same sum.
When the digits are random, the mass of this sum includes
the probabilities of both words.
Although the digits are independent, coincidences between
finite sums can produce nonuniform distributions of mass.
We study how the dimensions of the resulting measure depend
on the order of the entropy and on the digit probabilities.

Throughout the introduction, $\beta$ is a Salem number in
$(1,2)$ and $r=\beta^{-1}$.
The independent digits $U_j\in\{0,1\}$ have
$\Prob(U_j=1)=p$ for $j\ge0$, where $0\le p\le1$.
The Bernoulli convolution $\nu_{\beta,p}$ is the law of $X$ in
\begin{equation*}\tag{I.a}\label{eq:intro-sums}
X=\sum_{j=0}^\infty U_jr^j,\qquad
S_n=\sum_{j=0}^{n-1}U_j\beta^j,\qquad
a_{n,p}(x)=\Prob(S_n=x)\quad(n\ge1).
\end{equation*}
We denote the set of values of $S_n$ over all binary words
by $\A_n$.
Reversal of the digits shows that the first $n$ terms of
$X$ have sum distributed as $r^{n-1}S_n$.
For an independent copy $S_n'$ of $S_n$, the collision
probability is
\[
Q_n(p)=\Prob(S_n=S_n')
=\sum_{x\in\A_n}a_{n,p}(x)^2.
\]

For a Borel probability measure $\nu$ on the real line,
we write $\dim_{\rm H}\nu$ for its Hausdorff dimension
and $\dim_{\rm F}\nu$ for its Fourier dimension.
The latter is the supremum of $u\in[0,1]$ such that
\[
|\widehat\nu(\xi)|
\le C(1+|\xi|)^{-u/2}
\]
for some finite $C$ and all $\xi\in\R$.
For $0<s<1$, we define the energy
\[
I_s(\nu)=
\iint_{\R^2}|x-y|^{-s}\,d\nu(x)\,d\nu(y).
\]
The kernel is understood to be $+\infty$ on the diagonal.
With the energy definition
\[
D_2(\nu)=
\sup\bigl(\{0\}\cup
\{s\in(0,1):I_s(\nu)<\infty\}\bigr),
\]
we have the inequalities
\[
\dim_{\rm F}\nu\le D_2(\nu)
\le\dim_{\rm H}\nu\le1.
\]
One of our questions is when the correlation dimension
is strictly smaller than the Hausdorff dimension.

The finite-sum distributions give an entropy formulation
of this question.
For a probability vector $a$ on a finite set $E$,
the R\'enyi entropy of order $q$ is
\[
H_q(a)=\frac{1}{1-q}\log\sum_{x\in E}a(x)^q
\qquad(1<q<\infty).
\]
At the endpoints we use
\[
H_1(a)=-\sum_{x\in E}a(x)\log a(x),
\qquad
H_\infty(a)=-\log\max_{x\in E}a(x).
\]
All logarithms are natural and $0\log0=0$.
For a finite-valued random variable $Z$, $H_q(Z)$
denotes the order-$q$ entropy of its law.
We write
\[
H_{q,p}(n):=H_q(S_n)=H_q(a_{n,p}),
\qquad
H_{2,p}(n)=-\log Q_n(p).
\]

Proposition~\ref{prop:finite-entropy-rate} and
Theorem~\ref{thm:dimension-formulas} give
\begin{equation*}\tag{I.b}\label{eq:intro-rates}
h_q(p)=\lim_{n\to\infty}\frac{H_{q,p}(n)}n,\qquad
D_q=D_q(\nu_{\beta,p})=\frac{h_q(p)}{\log\beta}
\qquad(1\le q\le\infty).
\end{equation*}
Here the R\'enyi dimensions are defined using partitions
into intervals of equal length.
The measure is exact dimensional, with Hausdorff dimension
$D_1$, and its order-two R\'enyi dimension agrees with
the correlation dimension defined through energy,
as in \eqref{eq:energy-dimension}.
We write
\[
H(p)=H_{1,p}(1)
=-p\log p-(1-p)\log(1-p).
\]
The rates are jointly continuous in
$(p,q)\in[0,1]\times[1,\infty]$ and vanish at $p=0,1$.
For $0<p<1$ we have
\[
0<D_q\le D_1\le1.
\]

Although $H_{q,p}(n)\le H_{1,p}(n)$ for $q>1$,
a strict inequality at a finite length does not by
itself imply a strict inequality between the entropy
rates.
The difference between the finite entropies may grow
sublinearly with the word length.
Our first result studies the consequences of equality
between two entropy rates.

With the bias understood, the following identity separates
the loss at order two into two nonnegative terms.
\DeficitIdentity
Dividing by $\log\beta$ gives
\[
1-D_2=(1-D_1)+(D_1-D_2).
\]
By Proposition~\ref{prop:pressure}, the left side is
positive precisely when $\beta^nQ_n(p)>1$ for some $n\ge1$.
At an interior bias, does this imply $D_2<D_1$?
More generally, can two different orders give the same
dimension below one?

\section*{Main results}

Our first result answers both questions for all Salem
numbers in $(1,2)$.

\begin{principal}\label{thm:A}
For a Salem number $\beta\in(1,2)$ and $0<p<1$, we write $D_u=D_u(\nu_{\beta,p})$ as in \eqref{eq:intro-rates}. For every $1\le s<q\le\infty$, exactly one of the following alternatives holds:
\[
D_q=D_s=1\qquad\text{or}\qquad 0<D_q<D_s\le1.
\]
\end{principal}

Theorem~\ref{thm:rigidity-all-orders} proves this for
every degree.
In particular, for $0<p<1$, taking $s=1$ and $q=2$
gives
\[
D_2(\nu_{\beta,p})=\dim_{\rm H}\nu_{\beta,p}
\quad\Longleftrightarrow\quad
D_2(\nu_{\beta,p})=\dim_{\rm H}\nu_{\beta,p}=1.
\]
If $D_1<1$, the dimensions decrease strictly with the
order (Corollary~\ref{cor:strict-collision-comparison}).
Theorem~\ref{thm:A} does not assert that $D_1=1$
implies $D_q=1$ for every $q>1$.
If $\nu_{\beta,p}\ll dx$, then by Kittle and
Kogler~\cite[Theorem~1.1]{KKLp},
\[
f:=\frac{d\nu_{\beta,p}}{dx}\in L^{q_0}(\R)
\quad\text{for some }q_0>1.
\]
By H\"older's inequality, for $\delta>0$,
\[
\sum_{j\in\Z}
\nu_{\beta,p}([j\delta,(j+1)\delta))^{q_0}
\le\delta^{q_0-1}\|f\|_{L^{q_0}(\R)}^{q_0},
\]
and hence
\[
D_q=1\qquad(1\le q\le q_0).
\]

For each fixed pair $1\le s<q\le\infty$,
Theorem~\ref{thm:fixed-pair-comparison} shows that a
finite uniform entropy loss,
\[
\max_{p\in[0,1]} H_{q,p}(n)<n\log\beta
\]
for some $n\ge1$, is equivalent to a uniform comparison
\[
\sup_{0<p<1}\frac{D_q}{D_s}<1.
\]

We next ask whether a strict dimension loss can be
established at order one, uniformly over all biases,
for a given Salem number.
The next theorem answers this question for both quartic
Salem numbers in $(1,2)$.

\begin{principal}\label{thm:B}
For $i=1,2$, we denote by $\beta_i$ the unique root in $(1,2)$ of $P_i$, where
\[
P_1(X)=X^4-X^3-X^2-X+1,\qquad P_2(X)=X^4-2X^3+X^2-2X+1.
\]
The dimensions in \eqref{eq:intro-rates} satisfy the following bounds.
\begin{enumerate}\renewcommand{\labelenumi}{(\roman{enumi})}
\item The Hausdorff dimension satisfies
\[
\sup_{\substack{i\in\{1,2\}\\0<p<1}}D_1(\nu_{\beta_i,p})<1.
\]
\item For each fixed pair $1\le s<q\le\infty$, we have
\[
\sup_{\substack{i=1,2\\0<p<1}}
\frac{D_q(\nu_{\beta_i,p})}{D_s(\nu_{\beta_i,p})}<1.
\]
\item There exists $c>0$ such that for $i\in\{1,2\}$, $0<p<1$ and $1<q\le\infty$ we have
\[
D_q(\nu_{\beta_i,p})\le\left[1-c\left(1-\frac1q\right)\right]
D_1(\nu_{\beta_i,p}),\qquad 1/\infty=0.
\]
\end{enumerate}
\end{principal}

Proposition~\ref{prop:quartic-bases} identifies these roots
as the only quartic Salem numbers in $(1,2)$.
The proofs of (i)--(iii) are in
Theorem~\ref{thm:common-shannon-deficit} and
Corollaries~\ref{cor:strict-quartic-hierarchy}
and~\ref{cor:joint-quartic-comparison}, respectively.

The proof of (i) gives a common integer $N_*$ such that
\[
H_{1,p}(N)\le N\log\beta_i-1
\]
for both bases, all $N\ge N_*$ and all $p\in[0,1]$.
The bounds in (ii) may depend on the pair $(s,q)$.
In (iii) the constant $c$ is independent of both the bias
and the order, while the factor $1-1/q$ tends to zero
as $q\downarrow1$.

Corollary~\ref{cor:strict-quartic-hierarchy} also gives,
for both quartics and every interior bias,
\[
0=\dim_{\rm F}\nu_{\beta_i,p}
<D_2(\nu_{\beta_i,p})
<D_1(\nu_{\beta_i,p})<1.
\]
In particular, the Fourier, correlation and Hausdorff
dimensions are pairwise distinct at these parameters.

By Corollary~\ref{cor:all-quartics}, the uniform Hausdorff
dimension loss extends to all quartic Salem numbers,
including those greater than two.
For any fixed number of factors,
Corollary~\ref{cor:finite-convolutions} gives a common
Hausdorff dimension bound below one for convolutions
of measures with the same base
$\beta\in\{\beta_1,\beta_2\}$,
uniformly over all choices of the digit biases.

The comparison in Theorem~\ref{thm:B}(iii) leads us
to study the entropy rate at orders close to one.
The information $-\log a_{n,p}(S_n)$ has expectation
$H_{1,p}(n)$.
The following theorem relates the right derivative
of the entropy rate at order one to the limiting
variance of this information.

\begin{principal}\label{thm:C}
For a fixed Salem number $\beta\in(1,2)$ and $p\in[0,1]$, we use \eqref{eq:intro-sums}--\eqref{eq:intro-rates} and set $F_n=\log a_{n,p}(S_n)$ on the event of probability one where the sampled mass is positive.
\begin{enumerate}\renewcommand{\labelenumi}{(\roman{enumi})}
\item The limit $\sigma^2(p)=\lim_{n\to\infty}n^{-1}\operatorname{Var}(F_n)$ exists and is continuous in $p$. Both this convergence and the following expansion are uniform on $[0,1]$.
\[
h_{1+t}(p)=h_1(p)-\tfrac12t\sigma^2(p)+o(t)\qquad(t\downarrow0).
\]
\item At every interior bias, $\sigma^2(p)=0$
if and only if $h_1(p)=\log\beta$, equivalently
$D_1=1$. At $p=0,1$ the variance rate and the
entropy rate both vanish.

\item For each $p\in[0,1]$, we have
\[
\frac{F_n+nh_1(p)}{\sqrt n}
\xrightarrow{\mathrm d}\mathcal N(0,\sigma^2(p))
\qquad(n\to\infty),
\]
where $\mathcal N(0,0)=\delta_0$.
\end{enumerate}
\end{principal}

Proposition~\ref{prop:uniform-standard-deviation}
and Theorem~\ref{thm:right-order-derivative} give (i),
with explicit error estimates.
Theorem~\ref{thm:zero-variance-full-entropy} proves (ii),
and Corollary~\ref{cor:normal-fluctuations} proves (iii).

The equivalence in (ii) holds only at interior biases.
Together with the strict Shannon dimension loss in
Theorem~\ref{thm:B}(i), it gives a positive variance
rate at every interior bias for both quartics.
The uniform estimate in Theorem~\ref{thm:C}(i) is used
to obtain the comparison in Theorem~\ref{thm:B}(iii)
near order one.

We also obtain quantitative bounds for the dimensions
of the two quartic Bernoulli convolutions.

\begin{enclosure}\label{thm:Q}
For the bases in Theorem~\ref{thm:B} and all $0<p<1$, the Hausdorff dimensions satisfy
\[
D_1(\nu_{\beta_1,p})<1-2.11\cdot10^{-23},\qquad
D_1(\nu_{\beta_2,p})<1-8.15\cdot10^{-22}.
\]
For $i,q\in\{1,2\}$, we write $D_q^{(i)}=D_q(\nu_{\beta_i,1/2})$. At equal weights we have
\[
\begin{aligned}
3.261926983770\cdot10^{-9}
&<1-D_1^{(1)}<4.73894960346\cdot10^{-7},\\
2.24818292851456\cdot10^{-7}
&<1-D_2^{(1)}<4.73894960346\cdot10^{-7},\\
1.382003880089\cdot10^{-11}
&<1-D_1^{(2)}<5.693235164354\cdot10^{-7},\\
7.554592387009\cdot10^{-9}
&<1-D_2^{(2)}<5.693235164354\cdot10^{-7}.
\end{aligned}
\]
For $i=1,2$ we have $0<D_2^{(i)}<D_1^{(i)}<1$.
\end{enclosure}

Theorem~\ref{thm:certified-enclosures} gives these bounds.
The numerical intervals place both dimensions close
to one.
However, the intervals for the two deficits overlap
at each base, so they give no positive numerical lower
bound for $D_1^{(i)}-D_2^{(i)}$.
The strict inequality follows from
Theorem~\ref{thm:A} and $D_1^{(i)}<1$.

\emph{Dependence on the bias.}
Fix a Salem number $\beta\in(1,2)$ and write
$D_2(p)=D_2(\nu_{\beta,p})$.
The function $D_2(p)$ is symmetric about $1/2$.
Theorem~\ref{thm:bias-shape} gives two cases according
to the value of $D_2(1/2)$.

If $D_2(\nu_{\beta,1/2})<1$, the function is strictly
increasing on $[0,1/2]$ and strictly decreasing on
$[1/2,1]$, as happens for the two quartics by
Corollary~\ref{cor:quartic-profile-scales}.
If $D_2(\nu_{\beta,1/2})=1$, the full-dimension set
is a central closed interval, possibly a single point,
with strict monotonicity on either side.
We do not know whether $D_2(\nu_{\beta,1/2})=1$
for any Salem number $\beta\in(1,2)$.

In both cases $D_2'(1/2)=0$.
If $D_2(1/2)<1$, then $D_2(1/2)-D_2(p)$ is bounded
above and below by positive multiples of $(p-1/2)^2$.
\BiasProfileFigure

\section*{Outline of the proof}

The two terms on the right of \eqref{eq:deficits}
lead to two questions.
When can two entropy rates agree?
How can we establish a strict loss at order one?
Both arguments use estimates for the distributions
of the finite sums.

\emph{Finite-scale entropy estimates.}
Let $d$ be the degree of the Salem number $\beta$.
We distinguish the growing sum $S_n$ from the
contracting sum
\[
X_n=\sum_{j=0}^{n-1}U_jr^j.
\]
The algebraic norm gives the lower bound
\[
(\beta-1)r^n n^{-(d-2)}
\]
for the distance between distinct values of $X_n$
(Lemma~\ref{lem:endpoint-separation}).
Since
\[
0\le X-X_n\le\frac{r^n}{1-r},
\]
the number of distinct values of $X_n$ compatible
with a given interval of length $r^n$ is bounded
by $O_\beta(n^{d-2})$.

The same separation argument controls the number
of ways in which a growing sum can be written as
the sum of two block sums.
For block lengths $n$ and $\ell$, the number of
pairs giving a prescribed total $a+\beta^n b$
is at most $K_\beta(\min\{n,\ell\})$, where
\[
K_\beta(k)=
1+\frac{\beta}{(\beta-1)^2}k^{d-2}
\]
(Lemma~\ref{lem:endpoint-split}).

Proposition~\ref{prop:finite-entropy-rate} gives
\[
0\le H_{q,p}(n)-nh_q(p)
\le\log K_\beta(n)
=O_\beta(\log(n+1)),
\]
uniformly in $p\in[0,1]$ and $q\in[1,\infty]$.
At scale $r^n$, the mesh entropy differs from
$H_{q,p}(n)$ by at most $O_\beta(\log(n+1))$,
as in the proof of Theorem~\ref{thm:dimension-formulas}.
These estimates relate the entropy rates to the
dimensions and allow us to pass from equality of
entropy rates to estimates for finite sums.

\emph{Equality of entropy rates.}
For Theorem~\ref{thm:A}, we fix an interior bias
$0<p<1$.
By concavity of $(u-1)h_u$ and monotonicity of $h_u$,
equality at two different orders reduces to
\[
h_1(p)=h_{1+t}(p)
\]
for some finite $t>0$
(Lemma~\ref{lem:equal-slopes}).
It suffices to prove that this equality implies
$h_1(p)=\log\beta$.

We set
\[
F_n=\log a_{n,p}(S_n),
\qquad
G_n=F_n-\E F_n.
\]
The moment identity
\[
\log\E e^{tG_n}
=t\bigl(H_{1,p}(n)-H_{1+t,p}(n)\bigr)
\]
expresses the difference between the two finite
entropies in terms of the centered log mass.
Under equality of the entropy rates, the right side
is $O_{\beta,t}(\log(n+1))$.
Since $\E G_n=0$, the resulting upper tail estimate gives
\[
\E|G_n|=O_{\beta,t}(\log(n+1)).
\]

To compare the two values of a digit at position $j$,
we use a real-valued function of finitely many other
digits.
Writing $p_0=1-p$ and $p_1=p$, we form the test
\[
z_j=
\left(
\frac{\mathbf1_{\{U_j=1\}}}{p_1}
-
\frac{\mathbf1_{\{U_j=0\}}}{p_0}
\right)f_j,
\]
where $f_j$ is obtained by translating a fixed function
of finitely many digits outside the selected position.
The normalization by $p_0$ and $p_1$ gives zero
conditional mean when the other digits are fixed.

For every such function and every fixed interval
containing the digits on which the test depends,
we sum the translated tests over disjoint blocks.
Writing $\mathcal T_n$ for this sum,
Lemma~\ref{lem:equality-small-covariances} gives
\[
\E[F_n\mathcal T_n]=o(n).
\]
This estimate holds for every fixed function of
finitely many exterior digits.

We then use a two-sided sequence of independent digits.
For a finite integer interval $J$, we write
\[
S_J=\sum_{i\in J}\beta^iU_i
\]
and consider the completed sigma-algebra
$\mathcal F_J$ generated by $S_J$ and the digits
outside $J$.
Their intersection gives the limiting sigma-algebra
$\mathcal F$.

At a fixed position $j$, write $w=(U_i)_{i\ne j}$
for the exterior digits.
For each $e\in\{0,1\}$, we evaluate the conditional
probability of $U_j=e$ given $\mathcal F$ at the
configuration $(e,w)$, and divide by $p_e$.
These are the limiting normalized sections
$c_e(w)$ in \eqref{eq:normalized-digit-sections}.
The small covariance estimates imply that
\[
c_0(w)=c_1(w)
\qquad\text{almost surely}
\]
at every position
(Lemma~\ref{lem:equal-normalized-sections}).

Let $a_J$ be the law of $S_J$.
For $v\in\mathbb Z[\beta]$, we consider the
translation affinities
\[
b_J(v)=
\sum_{x\in\mathbb Z[\beta]}
\sqrt{a_J(x)a_J(x+v)}.
\]
Proposition~\ref{prop:limiting-affinity-law} shows
that their limiting values are the Fourier coefficients
of a probability measure $\eta$ on the dual torus
of $\mathbb Z[\beta]$.

Using equality of the normalized sections,
Lemma~\ref{lem:unequal-weight-case} and
Proposition~\ref{prop:fair-identity-concentration}
show, respectively at unequal and equal weights, that
$\eta=\delta_0$.
Thus the limiting translation affinities are equal
to one.
Proposition~\ref{prop:interior-entropy-recovery}
then gives
\[
\sum_{j=0}^{n-1}
\operatorname{TV}
\bigl(a_{n,p},\tau_{\beta^j}a_{n,p}\bigr)
=o(n),
\qquad
\tau_v a(x)=a(x-v).
\]
In particular, translation by $\beta^j$ changes the
law of $S_n$ little in total variation when $j$ is
far from both ends of the sum.

We use this fact to recover the full Shannon entropy
rate.
Fix an integer $k>0$ such that
$M=\lfloor\beta^k\rfloor\ge2$, and put
$m=\lfloor n/k\rfloor$.
We add the independent sum
\[
Z=\sum_{i=0}^{m-1}\beta^{ki}V_i,
\]
where the $V_i$ are independent uniform digits in
$\{0,\ldots,M-1\}$, independent also of $S_n$.
Since $M\le\beta^k$, different words in these digits
give distinct values of $Z$.
Hence
\[
H_1(Z)=m\log M.
\]
For fixed $k$, the total variation estimates imply
that adding $Z$ increases the Shannon entropy of
$S_n$ by at most $o(n)$.
On the other hand, independence gives
\[
H_1(S_n+Z)\ge H_1(Z).
\]
Dividing by $n$ and letting first $n$ and then $k$
tend to infinity, we obtain
\[
h_1(p)\ge
\lim_{k\to\infty}\frac{\log\lfloor\beta^k\rfloor}{k}
=\log\beta.
\]
The reverse inequality follows from the upper bound
on the entropy rate.
This proves Theorem~\ref{thm:A}.

\emph{Fourier estimates and the Shannon entropy loss.}
For Theorem~\ref{thm:B}(i), each quartic has one
conjugate pair on the unit circle.
In Proposition~\ref{prop:delayed-differences}, we
use returns of the corresponding rotation to choose
delays $L_k$ and subtract delayed copies of the orbit.
At the expanding real embedding, the coefficients
satisfy
\[
c_k=c_{k-1}(1-r^{L_k}).
\]
The delays control the sums of logarithmic cosine
losses along the cut orbits.
Their growth also ensures that the coefficients
converge to a nonzero limit $c_\infty$.

For the signed series $2X-(1-r)^{-1}$, we write
\[
\varphi_p(\xi)=
\E e^{i\xi(2X-(1-r)^{-1})}.
\]
Theorem~\ref{thm:fixed-coefficient} gives, for every
$n\ge0$ and $p\in[0,1]$,
\[
|\varphi_p(\pi|c_\infty|\beta^n)|
\ge\exp\left[
-\tfrac12 A_\beta
(1+\log(n+1))^{\gamma_*}
\right],
\qquad
\gamma_*=\log2/\log3<1.
\]
Equal weights minimize the modulus of each factor
in the product for $\varphi_p$.

For large $N$, we take the frequencies
$\pi|c_\infty|\beta^{2j}$ with $0\le2j\le N$
which belong to $[\pi,\beta^N]$.
This gives a separated list of length
$M=N/2+O(1)$, independent of the bias.
At each of these frequencies, the modulus of
$\varphi_p$ is at least $a_N=N^{-1/4}$ for all
sufficiently large $N$, uniformly in $p$.

A positive trigonometric product and the relative
entropy estimate in Proposition~\ref{prop:fourier-entropy}
then give
\[
H_{1,p}(N)
\le N\log\beta-\tfrac12 Ma_N^2+2\log N+4.
\]
Since
\[
\frac12 Ma_N^2\sim\frac{\sqrt N}{4},
\]
the gain dominates the error for sufficiently large
$N$.
We obtain a common finite Shannon entropy deficit
for both quartics and all biases.
This proves Theorem~\ref{thm:B}(i).
The singularity of the measures alone would not
give this conclusion.

\emph{Fluctuations and the derivative at order one.}
The proof of Theorem~\ref{thm:C} also starts with
the estimate for the number of pairs of block sums
giving a prescribed total.
If a word is split into blocks of lengths $a$ and
$b$, Lemma~\ref{lem:join-tail} gives
\[
F_{a+b}=F_a+F_b'+R,
\]
where $F_b'$ is independent of $F_a$ and has the
law of $F_b$.
The joining error $R$ is the negative logarithm
of the conditional probability of the sampled pair
of block sums given their total.
In particular,
\[
\|R\|_2
\le\log K_\beta(\min\{a,b\})+\sqrt2.
\]

Grouping independent blocks at dyadic lengths
controls the accumulated joining errors.
This gives uniform convergence of the variance
per digit in
Proposition~\ref{prop:uniform-standard-deviation}
and uniform exponential moment bounds for
$G_n/\sqrt n$ at dyadic lengths in
Lemma~\ref{lem:dyadic-exponential-moment}.

To obtain the expansion near order one, we apply
Taylor expansion to the moment identity for
$\E e^{tG_n}$.
The dyadic length $n$ is chosen as a function of
$t$ so that
\[
t\sqrt n\longrightarrow0,
\qquad
\frac{\log n}{nt}\longrightarrow0
\qquad(t\downarrow0).
\]
In the proof of Theorem~\ref{thm:right-order-derivative},
we take
\[
n\asymp
t^{-4/3}\bigl(\log(2/t)\bigr)^{2/3}.
\]
Combining the moment expansion with the finite
entropy and variance estimates gives
\[
\lim_{t\downarrow0}
\frac{h_1(p)-h_{1+t}(p)}{t}
=\frac{\sigma^2(p)}2,
\]
uniformly in $p\in[0,1]$.

At an interior bias with $\sigma^2(p)=0$, we have
$\|G_n\|_2=o(\sqrt n)$.
This gives the same small covariance estimate as
in the proof of Theorem~\ref{thm:A}.
The subsequent argument with normalized sections
and translation affinities therefore gives
$h_1(p)=\log\beta$.
Conversely, full Shannon entropy, the count of
distinct sums and the moment estimates imply
that the variance rate is zero.
This proves Theorem~\ref{thm:C}(ii).

For the central limit theorem, we approximate
$G_n$ by a sum of independent centered log masses
of blocks of a fixed length.
We first let the total length tend to infinity
and then let the block length tend to infinity.
The joining estimates control the difference
between the centered log mass of the whole sum
and the sum of the centered log masses of its blocks.
Since
\[
H_{1,p}(n)-nh_1(p)=O_\beta(\log(n+1)),
\]
the same limiting distribution holds for
$(F_n+nh_1(p))/\sqrt n$.
This gives Theorem~\ref{thm:C}(iii).

\emph{Uniform comparisons in the bias and the order.}
For a fixed pair of orders, Theorem~\ref{thm:A}
gives strict comparison at interior biases
whenever the corresponding dimension is below one.
Continuity of the entropy rates and their
asymptotics as $p$ tends to zero or one extend
this to the uniform comparison in
Theorem~\ref{thm:B}(ii).

Part (iii) requires an estimate which remains
valid as the order tends to one.
The uniform Shannon dimension loss implies,
by Theorem~\ref{thm:C}(ii), that the variance
rate has a positive minimum on every closed
interval of interior biases.
The uniform expansion at order one gives a
lower bound for the entropy gap near one.
Monotonicity in the order extends the comparison
to the remaining orders on this interval.

Near the deterministic biases,
Proposition~\ref{prop:least-normalized-gap}
gives a lower bound for the normalized entropy
gap, uniformly in the order.
Combining the interior and endpoint estimates
gives the comparison
\[
D_q(p)\le
\left[1-c\left(1-\frac1q\right)\right]D_1(p),
\]
with a constant $c>0$ independent of both $p$ and $q$.

More generally, Theorem~\ref{thm:joint-finite-criterion}
gives equivalent finite tests for this joint
comparison.
One is a uniform finite Shannon entropy deficit,
\[
\max_{p\in[0,1]}H_{1,p}(N)<N\log\beta
\]
for some $N\ge1$.
For the other, we choose $0<\epsilon<1/2$
such that $H(\epsilon)<\log\beta$ and put
$J=[\epsilon,1-\epsilon]$.
The criterion is
\[
\min_{p\in J}\sigma_n(p)>\mathfrak e_n
\]
for some $n\ge1$, where
\[
\sigma_n(p)=
\sqrt{\frac{\operatorname{Var}(F_n)}{n}}
\]
and $\mathfrak e_n$ is the uniform error bound
in the convergence of the standard deviation
per square root of the length.
The one-digit entropy controls the Shannon
dimension outside $J$, while the rare-digit
estimates give the uniform comparison in the
order near the endpoints.

Theorem~\ref{thm:fair-test} also shows that a single
fair collision test
\[
\beta^nQ_n(1/2)>1
\]
for some $n\ge1$ is equivalent to a positive uniform
lower bound for
\[
\frac{h_1(p)-h_2(p)}{H(p)}
\]
on $(0,1)$.

\emph{Further entropy and energy estimates.}
Proposition~\ref{prop:bias-derivative} proves that
$h_1\in C^1(0,1)$ and estimates its derivative
from the finite sums.

For the two quartic bases, we also determine the
leading entropy losses near deterministic biases.
With $t=\min(p,1-p)$ and $m=3,4$ at
$\beta_1,\beta_2$, respectively,
Proposition~\ref{prop:sharp-end-losses} gives
\[
\begin{aligned}
H(p)-h_1(p)
&\sim(m-2)t^m\log(1/t),\\
H_{q,p}(1)-h_q(p)
&\sim\frac{q}{q-1}t^{m+2(q-1)}
\qquad(1<q<\infty\text{ fixed})
\end{aligned}
\]
as $t\downarrow0$.

Propositions~\ref{prop:centered-shannon-error}
and~\ref{prop:gaussian-midpoint} give improved
finite error estimates for Shannon entropy and
collision probabilities, respectively.
For every Bernoulli convolution with $0<r<1$
and $0<p<1$, Theorem~\ref{thm:critical-near-energy}
gives an explicit lower bound for the truncated
energy at the correlation dimension.
With the cutoff at $Rr^N$, where $R=2/(1-r)^2$,
the bound is linear in $N$.
In particular, the energy at this order is infinite.

\emph{Quantitative dimension bounds.}
To estimate $D_2$ from below, we first consider the
return generating function of the difference walk
at equal weights,
\[
G_0(s)=\sum_{n\ge0}s^nQ_n(1/2).
\]
If $s_c$ denotes its radius of convergence, then
\[
D_2(\nu_{\beta,1/2})
=\frac{\log s_c}{\log\beta},
\]
as in \eqref{eq:quartic-dimension-radius}.
Stopping-time estimates for the difference walk
give lower bounds for $s_c$, and hence lower
bounds for both $D_2$ and $D_1$ at equal weights.

For the upper bounds on $D_2$, we use Fourier
samples of the finite sums at equal weights.
The separation of the frequencies, together with
the Plancherel--P\'olya inequality and Plancherel's
theorem, gives a lower bound for the growth of
$\beta^NQ_N(1/2)$
(Lemma~\ref{lem:quartic-return-pressure}).
This gives upper bounds for the correlation
dimension.

For the upper bounds on $D_1$ at equal weights,
we use the decreasing increments of the finite
Shannon entropies.
Lemma~\ref{lem:fair-entropy-secant} gives an upper
bound for the entropy rate from two finite
lengths $k<N$.
We combine a lower bound for $H_{1,1/2}(k)$
with an upper bound for $H_{1,1/2}(N)$.
A separate choice of frequencies independent of
the bias gives upper bounds for $D_1$ valid
for all $0<p<1$
(Proposition~\ref{prop:certified-hausdorff-upper}).

Record~\ref{rec:arithmetic-reproduction} lists the finite
computations and explains which steps the programs verify.
The strict inequality $D_2<D_1$ at equal weights
follows from Theorem~\ref{thm:A} and $D_1<1$.

\section*{Relation to earlier work}

Garsia's separation estimate~\cite[Lemma~1.51]{Garsia1962}
and his study of entropy per digit~\cite[Theorem~I.2]{Garsia}
are the starting points for the finite sums.
Let $(p_0,p_1)=(1-p,p)$. For
$u=(u_0,\ldots,u_{n-1})\in\{0,1\}^n$, set
\[
x_n(u)=\sum_{j=0}^{n-1}u_jr^j,
\qquad
s_n(u)=\sum_{j=0}^{n-1}u_j\beta^j,
\]
and
\[
\Delta_n(\beta)=
\min_{\substack{u,v\in\{0,1\}^n\\u\ne v}}
|x_n(u)-x_n(v)|.
\]
Hochman~\cite[Theorem~1.1]{Hochman2014} gives
\[
\dim_{\rm H}\nu_{\beta,p}
<
\min\left\{1,\frac{H(p)}{\log\beta}\right\}
\quad\Longrightarrow\quad
\lim_{n\to\infty}\Delta_n(\beta)^{1/n}=0.
\]
For each $\beta\in\{\beta_1,\beta_2\}$, there are $n_0\ge1$
and distinct $u,v\in\{0,1\}^{n_0}$ with
$x_{n_0}(u)=x_{n_0}(v)$.
Appending zeros gives
\[
\Delta_n(\beta)=0\qquad(n\ge n_0).
\]
By \eqref{eq:intro-sums}--\eqref{eq:intro-rates},
\[
a_{n,p}(x)=
\sum_{\substack{u\in\{0,1\}^n\\s_n(u)=x}}
\prod_{j=0}^{n-1}p_{u_j},
\]
and
\[
h_1(p)=\lim_{n\to\infty}
\left(-\frac1n\sum_{x\in\A_n}
a_{n,p}(x)\log a_{n,p}(x)\right).
\]

For the fair law $p_0=p_1=1/2$, Breuillard and
Varj\'u~\cite[Theorem~5]{BVentropy} proved that
for algebraic $\beta$,
\[
c\log\min\{2,M(\beta)\}
\le h_1(1/2)
\le \log\min\{2,M(\beta)\},
\]
where $c>0$ is an absolute constant and $M(\beta)$ is the Mahler
measure of $\beta$. For a Salem number $\beta\in(1,2)$,
$M(\beta)=\beta$, so
\[
c\log\beta\le h_1(1/2)\le\log\beta.
\]
Breuillard and Varj\'u~\cite[Problem~3]{BVentropy}
asked whether $h_1(1/2)=\log\beta$ for every Salem
number $\beta\in(1,2)$.
Varj\'u~\cite[Question~8]{VarjuEntropy2025}
asked whether $\dim_{\rm H}\nu_{\beta,1/2}<1$
for some non-Pisot $\beta\in(1,2]$.
For each $\beta\in\{\beta_1,\beta_2\}$, our earlier
result~\cite[Theorem~1.1]{CFMZhausdorff} gives
\[
\dim_{\rm H}\nu_{\beta,1/2}<1.
\]
By \eqref{eq:intro-rates}, this is equivalent to
$h_1(1/2)<\log\beta$.
Thus the answer to the first question is negative.
Since neither quartic is a Pisot number, the answer
to the second is affirmative.
In Theorem~\ref{thm:B}(i) we obtain a common positive
lower bound for $1-D_1$ over both bases and all
interior biases.

For Lebesgue-almost every $r\in(1/2,1)$,
Solomyak~\cite{Solomyak1995} proved
\[
\nu_{r^{-1},1/2}\ll dx,
\qquad
\frac{d\nu_{r^{-1},1/2}}{dx}\in L^2(\R).
\]
Varj\'u~\cite{Varju2019Norm} proved full dimension
for every transcendental contraction in $(1/2,1)$
at equal weights.
For algebraic $r$ and each fixed $0<p<1$,
his theorem~\cite[Theorem~1]{VarjuAC}
gives a sufficient condition for absolute continuity
in terms of $1-r$ and the Mahler measure $M(r)$.
At equal weights, Kittle and Kogler~
\cite[Corollary~1.15]{KKAC} improved the dependence
on $M(r)$.
Algebraicity alone does not imply either condition.

For comparison, Shmerkin~
\cite[Theorem~1.1]{Shmerkin2014}
proved absolute continuity outside a set $E\subset(1/2,1)$
of Hausdorff dimension zero whenever the similarity
dimension $H(p)/(-\log r)$ exceeds one.
The set $E$ is independent of the bias.
By Shmerkin and Solomyak~
\cite[Theorem~A and Remarks~1.2(3)]{ShmerkinSolomyak},
$E$ can be chosen so that, for all such $r$ and $p$,
the density belongs to $L^q(\R)$ for some $q=q(r,p)>1$.
For $i=1,2$, Theorem~\ref{thm:B}(i) gives
$\dim_{\rm H}\nu_{\beta_i,p}<1$ for every $0<p<1$.
Thus $r=\beta_i^{-1}$ is exceptional for every $p$
with $H(p)>\log\beta_i$.

For the interior-bias laws considered here,
existence of the mesh dimensions at finite orders
$q>1$ and of the entropy dimension follows from
Peres and Solomyak's self-conformal
theory~\cite{PeresSolomyak}.
Let $m_p$ be the Bernoulli measure with weights
$(1-p,p)$, let $\sigma$ be the left shift, and set
\[
\pi(u)=\sum_{j=0}^{\infty}u_jr^j,
\qquad
\nu_{\beta,p}=\pi_*m_p.
\]
By Feng and Hu~
\cite[Theorems~2.3(i) and~2.8]{FengHu},
\[
\lim_{\delta\downarrow0}
\frac{\log\nu_{\beta,p}(B(x,\delta))}{\log\delta}
=
\frac{h_\pi(\sigma,m_p)}{\log\beta}
=
\dim_{\rm H}\nu_{\beta,p}
\]
for $\nu_{\beta,p}$-almost every $x$.
By \eqref{eq:projection-entropy-rate},
\[
h_\pi(\sigma,m_p)=h_1(p).
\]

For algebraic $\beta\in(1,2)$, the formula
\[
\dim_{\rm H}\nu_{\beta,p}
=\min\{1,h_1(p)/\log\beta\}
\]
follows from Hochman's entropy theorem~
\cite[Theorem~1.3]{Hochman2014}
and exponential separation of distinct maps.
In the Salem case this separation follows from
Lemma~\ref{lem:endpoint-separation}.
For the deduction at equal weights, see Breuillard and
Varj\'u~\cite[\S3.4]{BVentropy}.
For general weights, see Akiyama, Feng, Kempton and
Persson~\cite[(1)]{AFKP} and
Varj\'u~\cite[Theorem~5]{VarjuEntropy2025}.

For a finitely supported law $\mu$ on contracting
similarities of the line, Kittle and Kogler~
\cite[Theorem~1.1]{KKExact} proved, without a separation
assumption, that the associated self-similar measure
$\nu$ satisfies
\[
\dim_{\rm H}\nu
=\min\left\{1,\frac{h_\mu}{|\chi_\mu|}\right\}.
\]
An independent proof was announced in
OpenAI Math~\cite{OpenAI148}.
Here $h_\mu$ is the random walk entropy and $\chi_\mu$
is the Lyapunov exponent.
In our setting, $g_i(x)=rx+i$ for $i=0,1$ and
$\mu=(1-p)\delta_{g_0}+p\delta_{g_1}$.
The composition of $n$ independent maps has slope $r^n$
and translation distributed as $r^{n-1}S_n$.
Thus $H_1(\mu^{*n})=H_{1,p}(n)$ and $h_\mu=h_1(p)$.
For Salem numbers, \eqref{eq:endpoint-count} gives
$h_1(p)\le\log\beta=|\chi_\mu|$, so
\[
\dim_{\rm H}\nu_{\beta,p}
=\frac{h_1(p)}{\log\beta}.
\]

Shmerkin~\cite{Shmerkin2019} proved an inverse theorem
for the $L^q$ norms of convolutions.
For homogeneous systems with algebraic parameters,
the formula in~\cite[Corollary~17, p.~284]{Shmerkin}
allows exact overlaps. In our notation it gives
\[
D_q(\nu_{\beta,p})
=\min\left\{1,\frac{h_q(p)}{\log\beta}\right\}
\qquad(1<q<\infty).
\]
For Salem numbers, $h_q(p)\le h_1(p)\le\log\beta$,
so the minimum equals $h_q(p)/\log\beta$.

Theorem~\ref{thm:dimension-formulas} gives
\[
\sup_{\substack{p\in[0,1]\\q\in[1,\infty]}}
\left|
H_q(\nu_{\beta,p},\mathcal D_{r^n})
-nh_q(p)
\right|
\ll_\beta\log(n+1).
\]
In particular, for $q=\infty$,
\[
-\log\max_{I\in\mathcal D_{r^n}}\nu_{\beta,p}(I)
=nh_\infty(p)+O_\beta(\log(n+1)).
\]

Let $\tau_p$ denote the $L^q$-spectrum of
$\nu_{\beta,p}$, so that
\[
\tau_p(q)=(q-1)D_q\qquad(q>1).
\]
For Pisot numbers $\beta\in(1,2)$ and $0<p<1$,
Akiyama, Feng, Kempton and Persson~
\cite[proof of Proposition~4.1]{AFKP}
use the formula of Feng~\cite[Theorem~5.2]{Feng2003}
to express $\tau_p$ in terms of matrix pressure.
They then apply the results of Feng, Lo and Shen~
\cite[proof of Theorem~1.8 and
Theorem~6.2]{FengLoShen2020} to show that $\tau_p$
cannot be affine on any interval $(a,b)$ with $0<a<b$.
Thus
\[
q\mapsto\tau_p(q)
\quad\text{is strictly concave on }(0,\infty).
\]
In particular,
\[
D_q<D_s\qquad(1\le s<q\le\infty).
\]

For $\beta\in(1,2)$, Feng~
\cite[Corollary~1.12]{Feng2016} proves that
the system $\{x\mapsto rx,\ x\mapsto rx+1\}$
satisfies
\[
\begin{gathered}
\text{weak separation condition}\\
\Updownarrow\\
\text{finite type condition}\\
\Updownarrow\\
\beta\text{ is a Pisot number}.
\end{gathered}
\]
Neither condition holds for Salem numbers
$\beta\in(1,2)$.
In this case, Theorem~\ref{thm:A} gives
\[
D_s=D_q
\quad\Longleftrightarrow\quad
D_s=D_q=1
\qquad(1\le s<q\le\infty,\ 0<p<1).
\]

Motivated by a question of Solomyak on the range of
local dimensions of non-Pisot Bernoulli convolutions,
Feng~\cite[Theorem~1.1, p.~3054]{Feng}
proved that for every Salem number $\beta\in(1,2)$
the fair law $\nu_{\beta,1/2}$ satisfies the
multifractal formalism for $q>0$.

For $n\ge4$, let $b_n$ be the largest real root of
\[
\mathcal Q_n(X)=X^n-\sum_{j=1}^{n-1}X^j+1.
\]
For $\beta=b_n$, Feng~\cite[Theorem~1.2, p.~3054]{Feng}
proved that the interval of local dimensions in
his Theorem~1.1 is nondegenerate.
Since $\mathcal Q_4=P_1$ and $\mathcal Q_5=(X+1)P_2$,
we have $b_4=\beta_1$ and $b_5=\beta_2$.
In our notation, his estimate for the left endpoint gives
\[
D_\infty(\nu_{\beta,1/2})
=\lim_{q\to\infty}\frac{\tau_{1/2}(q)}{q}<1
\qquad(\beta\in\{\beta_1,\beta_2\}).
\]
Thus $D_q(\nu_{\beta,1/2})<1$ for all sufficiently
large $q$ at both bases.
As Feng~\cite[Proposition~5.1]{Feng} shows, an
absolutely continuous self-similar measure may also
have a nondegenerate interval of local dimensions.

By \eqref{eq:intro-rates} and Theorem~\ref{thm:B}(i),
\[
\sup_{p\in[0,1]}D_1(\nu_{\beta,p})
=\frac{\sup_{p\in[0,1]}h_1(p)}{\log\beta}<1
\qquad(\beta\in\{\beta_1,\beta_2\}).
\]

In~\cite[Theorem~1.1]{CFMZcorrelation} and
\cite[Theorems~1.1--1.2]{CFMZhausdorff}, we proved
$D_2<1$ and $D_1<1$, respectively, for the two
quartic Salem numbers at equal weights.
The proof in~\cite{CFMZhausdorff} uses a positive
trigonometric product to estimate finite entropy.

In the present paper we prove a uniform bound
$D_1<1$ over all digit probabilities for both bases.
The Fourier estimates use a fixed coefficient and
frequencies independent of the digit probabilities.
We also compare the dimensions at distinct orders
for every Salem number in $(1,2)$ and determine the
right derivative of the entropy rate at order one.

Let $\beta$ be a quartic Salem number with conjugates
$r=\beta^{-1},\zeta,\bar\zeta$, where $|\zeta|=1$.
For $A\in\Z[X]$ and $j\in\Z$,
\[
A(\beta)\beta^j
\equiv -A(r)r^j
-2\operatorname{Re}(A(\zeta)\zeta^j)\pmod1.
\]
Salem~\cite[Chapter~III, \S\S3 and~5]{Salem1963}
used $A(\beta)$ with small $|A(\zeta)|$.
For an algebraic integer $\theta>1$ with a conjugate
$\gamma\ne\theta$ satisfying $|\gamma|>1$,
Bufetov and Solomyak~\cite[Proposition~5.5 and Corollary~A.3]{BufetovSolomyak2014}
proved that for each $0<p<1$ there exists $\alpha>0$
such that
\[
\sup_{t\in\R}|\widehat\nu_{\theta,p}(t)|
(\log(2+|t|))^\alpha<\infty,
\]
where $\nu_{\theta,p}$ is given by
\eqref{eq:intro-sums} with $\beta=\theta$.
The hypothesis $|\gamma|>1$ excludes Salem numbers.
Mercat~\cite[Proposition~4.23]{Mercat2013} treats
the second quartic in his counting framework for
the two maps $x\mapsto\beta x$ and
$x\mapsto\beta x+1$.
The independent singularity result for the fair
quartic laws in
OpenAI~\cite[\S5, Lemmas~5.2--5.3 and Corollary~5.4]{OpenAI}
comes with quantitative Fourier estimates using
varying multipliers.

Our construction and that of
OpenAI~\cite[\S5]{OpenAI} were developed
independently at about the same time.
OpenAI's preprint appeared first.
Both constructions reduce the oscillation from
the conjugates on the unit circle by subtracting
shifted sequences.
In Chapter~\ref{ch:orbits}, we construct a sequence
of coefficients $(c_k)$ by subtracting shifted
copies of the orbit.
We prove that $c_k$ converges to a nonzero limit
$c_\infty$ and obtain a Fourier lower bound for
$\nu_{\beta,p}$ at the frequencies
\[
2\pi|c_\infty|\beta^n,
\]
uniformly in $p\in[0,1]$.

Golubeva, Pan and
Tamuz~\cite[Theorem~1.1 and p.~4]{GPT2024}
study asymptotic R\'enyi entropies of group walks
with finitely supported step laws.
Their information variable corresponds to $-F_n$
in our setting.
Their general theorem allows a right discontinuity
at order one.

Let $a\ge2$ be an integer and let $(B_j)_{j\ge1}$
be iid integer-valued random variables with a
finitely supported law. Put
\[
T_n=\sum_{j=1}^n B_ja^j,
\qquad
\mu_n=\operatorname{Law}(T_n).
\]
Eberhard and Varj\'u~
\cite[Lemma~2.2 and proof of Theorem~2.1]{EberhardVarju2021}
compare the logarithm of the sampled mass with
the corresponding quantity after omitting the
term $B_ja^j$.
Their $L^2$ bound for the difference and the
Efron--Stein inequality give
\[
\operatorname{Var}(\log\mu_n(\{T_n\}))=O(n).
\]
For Salem numbers $\beta\in(1,2)$,
Theorem~\ref{thm:C} gives
\[
\lim_{n\to\infty}
\frac{\operatorname{Var}(F_n)}n
=\sigma^2(p)
=-2\lim_{q\downarrow1}
\frac{h_q(p)-h_1(p)}{q-1}.
\]

Mathieu and
Sisto~\cite[Definition~3.2, Theorems~4.1--4.2 and Lemma~4.6]{MathieuSisto}
obtain a variance-per-step limit and a central
limit theorem for additive cocycles with deviations
on iid product spaces, using a finite second moment
at one step and a uniform second-moment bound on
the joining defect.
Their dyadic block argument is closely related
to the method here, but our logarithmic upper
bound in Lemma~\ref{lem:join-tail} does not
establish that uniform defect hypothesis.

Hermon, Huang, Pedrotti and
Salez~\cite[Assumption~1, Theorem~1 and Corollary~1]{HHPS2024}
bound the variance of sampled information for
continuous-time group walks with finitely supported,
conjugacy-invariant and reversible jump laws.
These hypotheses differ from those for our
finite sums.

In Chapter~\ref{ch:fluctuations}, we adapt the
argument of Eberhard and Varj\'u to obtain
$\operatorname{Var}(F_n)\le16e^{-2}n$ uniformly
in $p\in[0,1]$.
For the convergence of the variance per digit and
the central limit theorem, we use the conditional
distribution of the two block sums given their total
to bound the joining error in $L^2$
(Lemma~\ref{lem:join-tail}).

\emph{Organization.}
Chapters~\ref{ch:arithmetic}--\ref{ch:rigidity}
prove Theorem~\ref{thm:A} and establish the
uniform comparison for fixed pairs of orders.
Chapter~\ref{ch:fluctuations} proves
Theorem~\ref{thm:C}, and Chapter~\ref{ch:uniform}
treats uniform comparisons in the bias and the
order.

Chapters~\ref{ch:fourier} and~\ref{ch:orbits}
prove the uniform Shannon dimension loss for
the quartic bases and, together with the earlier
uniform comparison results, establish
Theorem~\ref{thm:B}.
They also give the dimension loss for finite
convolutions.

Chapter~\ref{app:extreme} obtains the leading
entropy losses for nearly deterministic digits
at the quartics.
Chapters~\ref{ch:finite} and~\ref{ch:bias}
treat finite errors, critical energies and
dependence on the bias.
Chapters~\ref{ch:numeric}--\ref{ch:numeric-summary}
prove the bounds in~\ref{thm:Q} and compare the
bounds for the correlation dimension with those of
Kleptsyn, Pollicott and Vytnova~\cite{KPV}.
}

\makeatletter
\newcommand{\SalemTOCRow}[2]{%
\noindent
\parbox[t]{\dimexpr\linewidth-3.4em\relax}{%
\raggedright\strut #1\strut\par}%
\hfill\makebox[2.6em][r]{#2}\par
\vspace{3pt}}
\newcommand{\SalemTOCPart}[2]{%
\ifnum\c@tocdepth>-2\relax
\vspace{6pt}%
\SalemTOCRow{%
\sffamily\bfseries\color{sea}%
\renewcommand{\hspace}[1]{\enspace\textbar\enspace}%
\renewcommand{\numberline}[1]{##1\enspace\textbar\enspace}%
Part~#1}{#2}%
\vspace{1pt}%
\fi}
\newcommand{\SalemTOCChapter}[2]{%
\ifnum\c@tocdepth>-1\relax
\SalemTOCRow{%
\hangindent=\dimexpr1.5em+14pt\relax\hangafter=1\relax
\renewcommand{\numberline}[1]{%
\makebox[1.5em][r]{\textcolor{muted}{##1}}\hspace{14pt}}%
#1}{#2}%
\fi}
\renewcommand{\tableofcontents}{%
\begingroup
\normalfont\normalsize
\setlength{\parskip}{0pt}%
\setlength{\parindent}{0pt}%
\hypersetup{linktoc=all}%
{\Large\bfseries\color{ink}Contents}\par\vspace{5.5pt}%

\let\l@part\SalemTOCPart
\let\l@chapter\SalemTOCChapter
\@starttoc{toc}%
\endgroup}
\makeatother

\begin{document}
\setlength{\abovedisplayskip}{7pt plus 1pt minus 1pt}
\setlength{\belowdisplayskip}{7pt plus 1pt minus 1pt}
\pdfbookmark[-1]{Title and contents}{title}
\thispagestyle{empty}
{\LARGE\bfseries\color{ink}Dimension Drop and Entropy Rigidity\\[3pt]for Salem Bernoulli Convolutions}\par
\medskip
{\large Guozheng Cheng, Xiang Fang, Xueqing Ma, Hongli Zhang}\par
\vspace{9pt}{\color{rulegrey}\hrule height .6pt}\vspace{12pt}
\noindent\textbf{Abstract.}\enspace
For a Salem number $\beta\in(1,2)$, let $\nu_{\beta,p}$ be the
law of $\sum_{j\ge0}U_j\beta^{-j}$, where the $U_j$ are independent
Bernoulli digits with parameter $p$. For $0<p<1$ and
$1\le s<q\le\infty$, we prove that the R\'enyi dimensions of
$\nu_{\beta,p}$ satisfy either $D_q=D_s=1$ or $0<D_q<D_s\le1$.
Here $D_1$ and $D_2$ are the Hausdorff and correlation dimensions.

Let $h_q(p)$ be the order-$q$ entropy rate of
$S_n=\sum_{j=0}^{n-1}U_j\beta^j$. Then $D_q=h_q(p)/\log\beta$.
If $0<p<1$ and $h_s(p)=h_q(p)$ for some $1\le s<q\le\infty$,
the total variation distance between the laws of $S_n$ and
$S_n+\beta^j$ tends to zero as $\min(j,n-1-j)\to\infty$.

Write $F_n=\log a_{n,p}(S_n)$, where $a_{n,p}$ is the mass
function of $S_n$. We prove that $\operatorname{Var}(F_n)/n$
converges to a continuous function $\sigma^2(p)$ and that
$h_{1+t}(p)=h_1(p)-t\sigma^2(p)/2+o(t)$ as $t\downarrow0$,
both uniformly in $p\in[0,1]$. For each $p$,
$(F_n+nh_1(p))/\sqrt n$ converges in law to $\mathcal N(0,\sigma^2(p))$.
For $0<p<1$, $\sigma^2(p)=0$ if and only if $D_1=1$.

For the two quartic Salem numbers $1<\beta_1<\beta_2<2$,
we prove that $1-D_1(\nu_{\beta_1,p})>2.11\cdot10^{-23}$ and
$1-D_1(\nu_{\beta_2,p})>8.15\cdot10^{-22}$ for all $0<p<1$.
For each base, $\sup_{0<p<1}D_q/D_s<1$ for fixed $1\le s<q\le\infty$,
and $D_q\le[1-c(1-1/q)]D_1$ for $0<p<1$ and $1<q\le\infty$
with a common constant $c>0$.

At equal weights, write $D_q^{(i)}=D_q(\nu_{\beta_i,1/2})$.
We prove that
\[
\begin{aligned}
3.261926983770\cdot10^{-9}
&<1-D_1^{(1)}<4.73894960346\cdot10^{-7},\\
2.24818292851456\cdot10^{-7}
&<1-D_2^{(1)}<4.73894960346\cdot10^{-7},\\
1.382003880089\cdot10^{-11}
&<1-D_1^{(2)}<5.693235164354\cdot10^{-7},\\
7.554592387009\cdot10^{-9}
&<1-D_2^{(2)}<5.693235164354\cdot10^{-7}.
\end{aligned}
\]
In particular, the comparison theorem gives
$0<D_2^{(i)}<D_1^{(i)}<1$ for $i=1,2$.

\medskip
{\small\noindent\textbf{Keywords.} Bernoulli convolutions, Salem numbers, R\'enyi entropy, Hausdorff dimension, correlation dimension, Fourier transforms of measures.\par
\textbf{2020 Mathematics Subject Classification.} Primary 28A80. Secondary 11R06, 42A38, 94A17.\par}

\clearpage
\pdfbookmark[0]{Contents}{FW110.contents}
\tableofcontents

\clearpage
\newcounter{FWOpeningSavedEquation}
\setcounter{FWOpeningSavedEquation}{\value{equation}}
\begingroup
\setcounter{equation}{0}
\renewcommand{\theequation}{I.\arabic{equation}}
\renewcommand{\theHequation}{FW80opening.\arabic{equation}}
\PaperOpening
\clearpage
\endgroup
\setcounter{equation}{\value{FWOpeningSavedEquation}}
\part{Exact sums and dimension}\label{part:basics}
\chapter{Exact sums and collisions: preliminary issues}\label{ch:arithmetic}

We begin with the two distinct words $10001$ and $01110$
considered in the introduction. Let $\beta\in(1,2)$ be the root of
\[
\beta^4-\beta^3-\beta^2-\beta+1=0,
\]
and set $r=\beta^{-1}$. We read the digits of a word from left
to right as the coefficients of $1,r,r^2,\ldots$.
Multiplying the equation by $r^4$ gives
\[
\underbrace{1+r^4}_{10001}
=\underbrace{r+r^2+r^3}_{01110}.
\]
Thus the two words give the same value, and their probabilities
contribute to the mass of a single atom. In general, to compute
the entropy of a finite sum, we first add the probabilities of
all words that give the same value.

The two words represent the same point. We recall from the
introduction that $U_0,U_1,\ldots$ are the independent random
digits in the series
\[
X=\sum_{j=0}^{\infty}U_jr^j.
\]
For each $j\geq 0$, we have
\[
\Prob(U_j=0)=1-p,\qquad \Prob(U_j=1)=p,
\]
where $0<p<1$. Their total contribution to the mass at this
point is
\[
p^2(1-p)^3+p^3(1-p)^2=p^2(1-p)^2.
\]
In general, the mass of each atom is the sum of the probabilities
of all words of the same length that represent that point.
We compute the entropy of the finite sum from these masses.

We first estimate the number of distinct values of the sum
\[
S_n=\sum_{j=0}^{n-1}U_j\beta^j,\qquad n\geq 1,
\]
defined in~\eqref{eq:intro-sums}. We then split the $n$ digits
into two blocks and bound the number of pairs of block sums
that give a prescribed value of $S_n$.

For $1\leq q\leq\infty$, we recall that
$H_{q,p}(n)=H_q(S_n)$ and that $h_q(p)$ is the entropy rate
defined in~\eqref{eq:intro-rates}. These estimates allow us
to compare $H_{q,p}(n)$ with $nh_q(p)$.

\begin{definition}\label{def:word-sums}
Let \(\beta>1\), \(p\in[0,1]\) and  \(r=\beta^{-1}\). The digits \(U_j\), \(j\ge0\), are independent Bernoulli variables with \(\Prob(U_j=1)=p\). We write \(\nu_{\beta,p}\) for the law of \(X=\sum_{j\ge0}U_j r^j\). For a binary word \(u=(u_0,\ldots,u_{n-1})\) of length \(n\ge1\), we define
\[
x_n(u)=\sum_{j=0}^{n-1}u_jr^j,\qquad
s_n(u)=\sum_{j=0}^{n-1}u_j\beta^j,\qquad
\A_n=\{s_n(u):u\in\{0,1\}^n\}.
\]
Using the first \(n\) random digits gives \(X_n=x_n(U)\) and \(S_n=s_n(U)\). We call the values in \(\A_n\) \emph{endpoints} and write \(a_{n,p}(x)=\Prob(S_n=x)\). Two distinct words of the same length giving the same endpoint form an \emph{exact overlap}.
\end{definition}

The partial sum \(X_n\) and the sum \(S_n\)   are related by reversing the word. Writing
\[
u^{\rev}=(u_{n-1},\ldots,u_0),
\]
we have
\begin{equation}\label{eq:word-reversal}
s_n(u^{\rev})=\sum_{j=0}^{n-1}u_j\beta^{n-1-j}=\beta^{n-1}x_n(u).
\end{equation}

Since the digits $U_j$, $j\geq 0$, are independent and
identically distributed, the probability of a word depends
only on the number of zeros and ones it contains. Thus a word
$u$ and its reversal $u^{\rev}$ have the same probability.
It follows from~\eqref{eq:word-reversal} that
\[
S_n\law\beta^{n-1}X_n,\qquad n\geq 1.
\]
For a fixed word $u\in\{0,1\}^n$, however, $s_n(u)$ need
not equal $\beta^{n-1}x_n(u)$. For example,
\[
s_2(10)=1,\qquad
\beta x_2(10)=\beta=s_2(01).
\]

For an \emph{interior bias} \(0<p<1\), every endpoint in \(\A_n\) has positive mass. We call \(p=1/2\) the \emph{fair bias}. At \(p=0\) or \(1\), the set \(\A_n\) is unchanged but the law is a point mass.

We use natural logarithms. The Shannon entropy is 
\[H_{1,p}(n)=-\sum_{x\in\A_n} a_{n,p}(x)\log a_{n,p}(x),\]
with \(0\log0=0\). The entropy of order \(\infty\) is 
\[H_{\infty,p}(n)=-\log\max_{x\in\A_n} a_{n,p}(x).\]
Both vanish at a deterministic bias.

\section*{How close can two different sums be?}
To decide whether exact overlaps occur at other bases, we estimate the minimum distance between distinct endpoints. This bounds the number of endpoints in the range of the sum.

For the rest of this chapter, we assume that $\beta$ is a
\emph{Salem number}. Thus $\beta$ is a real algebraic integer
greater than one whose other conjugates are $r=\beta^{-1}$
and one or more pairs of nonreal complex conjugates on the
unit circle.

We denote by $P$ the monic minimal polynomial of $\beta$
over $\mathbb{Q}$ and set $d=\deg P$. Exactly $d-2$ roots
of $P$ lie on the unit circle. Since the roots of $P$ occur
in reciprocal pairs, $P$ is reciprocal and has constant term
one.

\begin{lemma}\label{lem:endpoint-separation}
For a Salem number \(\beta\) of degree \(d\), we set \(r=\beta^{-1}\) and use \(x_n\) and \(\A_n\) from Definition~\ref{def:word-sums}.
For \(n\ge1\), distinct endpoints \(a,a'\in\A_n\) satisfy
\begin{equation}\label{eq:growing-separation}
|a-a'|\ge (1-r)n^{-(d-2)}.
\end{equation}
Distinct values of \(x_n\) are at least \((\beta-1)\beta^{-n}n^{-(d-2)}\) apart. Moreover,
\begin{equation}\label{eq:endpoint-count}
\#\A_n\le 1+\frac{\beta(\beta^n-1)}{(\beta-1)^2}\,n^{d-2}.
\end{equation}
If \(\beta<2\), there is an exact overlap at every sufficiently large length.
\end{lemma}

\begin{proof}
For words \(u,v\) representing the two endpoints, we have
\[a-a'=F(\beta)\]
with \(F(T)=\sum_{j=0}^{n-1}(u_j-v_j)T^j\). Each coefficient has absolute value at most one, so
\[
|F(r)|\le\sum_{j=0}^{n-1}r^j\le\frac1{1-r},
\qquad |F(\zeta)|\le n\quad\text{when }|\zeta|=1.
\]
The norm of the nonzero algebraic integer \(F(\beta)\) in \(\mathbb Q(\beta)\) is a nonzero integer. Taking the product over the conjugates of \(\beta\) gives
\[
1\le |F(\beta)|\,|F(r)|\prod_{\substack{P(\zeta)=0\\|\zeta|=1}}|F(\zeta)|
\le |a-a'|\,\frac{n^{d-2}}{1-r},
\]
where the product is over the \(d-2\) conjugates on the unit circle. This proves \eqref{eq:growing-separation}. Multiplication by \(\beta^{1-n}\) gives the bound for \(x_n\) by \eqref{eq:word-reversal}.

All endpoints lie in \([0,(\beta^n-1)/(\beta-1)]\). Dividing its length by the spacing and adding one gives \eqref{eq:endpoint-count}.

For \(\beta<2\) the ratio \(n^{d-2}(\beta/2)^n\) tends to zero as \(n\to\infty\). Eventually there are fewer endpoints than words, so two different words must give the same sum.
\end{proof}

The separation argument goes back to
Garsia~\cite[Lemma~1.51]{Garsia1962}.
For the dependence on the number of conjugates on the
unit circle, see Varj\'u~\cite[Lemma~32]{VarjuAC}.
See also \cite[Theorem~4]{Varju2019Norm} and Akiyama,
Feng, Kempton and Persson~\cite[Lemmas~2.2 and~2.4]{AFKP}.
The bound in \eqref{eq:endpoint-count} is of the same
order as that of Breuillard and Varj\'u~\cite[Lemma~16]{BVentropy}.
Mercat's counting argument~\cite[Proposition~5.4]{Mercat2013}
gives an overlap whenever the Mahler measure of the base
is less than two. For a Salem number this measure is
\(\beta\).

Recall that $\Delta_n(\beta)$ in the introduction is
the minimum of $|x_n(u)-x_n(v)|$ over distinct words
$u,v$ of length $n$, as in
Hochman~\cite[\S1.2, p.~775]{Hochman2014}.
For every Salem number $\beta\in(1,2)$,
Lemma~\ref{lem:endpoint-separation} gives
\[
\Delta_n(\beta)=0
\qquad\text{for all sufficiently large }n.
\]
The lower bound in the lemma concerns distinct values
of $x_n$.

Write $W_n=\{0,1\}^n$ and
$\delta_n=(1-r)n^{-(d-2)}$.
For $x\in\A_n$, put $I_x=(x-\delta_n,x+\delta_n)$ and
\[
m_n(x)=\#\{u\in W_n:s_n(u)=x\}.
\]
By \eqref{eq:growing-separation},
\[
\A_n\cap I_x=\{x\},
\qquad
m_n(x)=\#\{u\in W_n:s_n(u)\in I_x\},
\]
and
\[
a_{n,1/2}(x)=2^{-n}m_n(x).
\]
Since $\A_n\subset[0,L_n]$, where
$L_n=(\beta^n-1)/(\beta-1)$,
and $\sum_{x\in\A_n}m_n(x)=2^n$, we have
\[
\#\A_n\le1+\frac{L_n}{\delta_n},
\qquad
\max_{x\in\A_n}m_n(x)
\ge\frac{2^n}{\#\A_n}
\ge\frac{2^n}{1+L_n/\delta_n}.
\]

Let
\[
g_0(x)=rx,\qquad g_1(x)=rx+1,
\qquad \mathcal F=\{g_0,g_1\}.
\]
Let $K$ be the attractor of $\mathcal F$ and, for
$u\in W_n$, put $g_u=g_{u_0}\circ\cdots\circ g_{u_{n-1}}$.
Then
\[
\operatorname{diam}K=\frac1{1-r},
\qquad
g_u(t)=r^nt+x_n(u).
\]

By Lemma~\ref{lem:endpoint-separation},
\[
N_n:=
\sup_{|I|\le r^{n-1}/(1-r)}
\#\{g_u:u\in W_n,\ g_u(K)\cap I\ne\varnothing\}
\ll_\beta n^{d-2},
\]
where the supremum is over intervals $I$. Hence
\[
\lim_{n\to\infty}\frac{\log N_n}{n}=0.
\]
Since
$r^n\operatorname{diam}K\le2^{-k}
<r^{n-1}\operatorname{diam}K$ implies $n=O_\beta(k+1)$,
$\mathcal F$ satisfies the asymptotically weak separation
condition introduced by Feng~\cite{Feng2007}.
For a more general class of systems associated with
Salem numbers, see Feng~\cite[Definition~3.2 and the paragraph following it]{Feng}.
In defining $N_n$, we count each map only once, even if
several words define it.

For $u,v\in W_n$, we have $g_u=g_v$ if and only if
$x_n(u)=x_n(v)$. Put
\[
\Delta_n^{\rm map}=
\min_{\substack{u,v\in W_n\\g_u\ne g_v}}
|x_n(u)-x_n(v)|.
\]
By Lemma~\ref{lem:endpoint-separation},
\[
(\beta-1)r^n n^{-(d-2)}
\le\Delta_n^{\rm map}\le r^{n-1},
\]
where the upper bound follows by taking two words
which differ only in the last digit.
In the notation of Kittle~
\cite[arXiv version, Definitions~1.8--1.10]{Kittle2024},
\[
M_{\mathcal F}
=\limsup_{n\to\infty}(\Delta_n^{\rm map})^{-1/n}
=\beta.
\]

For the metric used by Kittle and Kogler~\cite[\S1]{KKAC},
we have
\[
d_G(r^jx+a,r^kx+b)
=|j-k|\log\beta+|a-b|.
\]
Thus maps of different lengths are at distance at least
$\log\beta$, with equality for the identity and $g_0$.
Since $x_{n+1}(u0)=x_n(u)$ for $u\in W_n$, we have
$\Delta_{n+1}^{\rm map}\le\Delta_n^{\rm map}$.
Hence the minimum distance between distinct maps of
lengths at most $n$, including the identity, is
$\min\{\log\beta,\Delta_n^{\rm map}\}$.
For $\mu=(1-p)\delta_{g_0}+p\delta_{g_1}$, $0<p<1$,
we obtain
\[
S_\mu
=\limsup_{n\to\infty}
\frac{-\log\min\{\log\beta,\Delta_n^{\rm map}\}}{n}
=\log\beta
\]
in the notation of \cite[(1.4)]{KKAC}.

Passing from signs to binary digits halves the distances
at each fixed level. Distances between different levels
are at least $\log\beta$ in both systems.
Thus both rates are unchanged. They are also unchanged
when we vary the positive weights.
For $1<\beta<2$, we have equality in the bounds of
Kittle~\cite[arXiv version, Corollary~5.9]{Kittle2024}
and Kittle and Kogler~\cite[(1.12)]{KKAC},
since $M(r)=M(\beta)=\beta$.

\section*{How many ways can a sum split?}
A word has a unique cut after its first \(n\) digits. Its sum can split in several ways. Both words from our opening example read the same backwards, so by \eqref{eq:word-reversal} their sums also agree when we use the increasing powers of \(\beta\). Cutting after the second digit gives
\[
1+\beta^2\cdot\beta^2
=\beta+\beta^2(1+\beta).
\]
Here the first pair of block sums is \((1,\beta^2)\) and the second is \((\beta,1+\beta)\). When we know only the total, how many such pairs are possible?

In general, the powers in the second block start at \(\beta^n\). Factoring it out leaves a sum \(b\) whose first digit again multiplies \(1\). If the first block gives \(a\), the total is \(a+\beta^n b\).

\begin{lemma}\label{lem:endpoint-split}
Let $\beta$ be a Salem number of degree $d$.
For each integer $m\geq 1$, let $\A_m$ be as in
Definition~\ref{def:word-sums}. We set
\[
C_\beta^{\rm pair}=\frac{\beta}{(\beta-1)^2},
\qquad
K_\beta(k)=1+C_\beta^{\rm pair}k^{d-2},
\qquad k\geq 1.
\]
Let $n,\ell\geq 1$ be integers and set $k=\min\{n,\ell\}$.
Then for every $x\in\A_{n+\ell}$, we have
\begin{equation}\label{eq:split-bound}
\#\bigl\{(a,b)\in\A_n\times\A_\ell:
a+\beta^n b=x\bigr\}
\leq K_\beta(k).
\end{equation}

\end{lemma}

\begin{proof}
For simplicity, we write $K(k)$ for $K_\beta(k)$.
Fix $x\in\A_{n+\ell}$. Since $a=x-\beta^n b$, it suffices
to count the possible values of $b$.

Let $(a,b)$ and $(a',b')$ be two distinct pairs in
$\A_n\times\A_\ell$ satisfying
\[
a+\beta^n b=a'+\beta^n b'=x.
\]
Then
\[
z:=b-b'=\beta^{-n}(a'-a)
\]
is a nonzero algebraic integer. For every embedding
$\sigma:\mathbb{Q}(\beta)\to\mathbb{C}$ with
$|\sigma(\beta)|=1$, we have
\[
|\sigma(z)|=|\sigma(b-b')|\leq\ell,
\qquad
|\sigma(z)|=|\sigma(a'-a)|\leq n.
\]
Hence $|\sigma(z)|\leq k$. For the embedding $\sigma_r$
with $\sigma_r(\beta)=r=\beta^{-1}$, we have
\[
|\sigma_r(z)|=|\sigma_r(b-b')|
\leq\sum_{j=0}^{\ell-1}r^j
\leq\frac{1}{1-r}.
\]
As in the proof of Lemma~\ref{lem:endpoint-separation},
taking the algebraic norm gives
\[
1\leq
\bigl|N_{\mathbb{Q}(\beta)/\mathbb{Q}}(z)\bigr|
\leq |b-b'|\,\frac{k^{d-2}}{1-r}.
\]
Consequently,
\[
|b-b'|\geq(1-r)k^{-(d-2)}.
\]

Since
\[
0\leq a\leq\frac{\beta^n-1}{\beta-1},
\]
all possible values of $b=\beta^{-n}(x-a)$ lie in an
interval of length $(1-\beta^{-n})/(\beta-1)$.
Their number is therefore at most
\[
1+\frac{1-\beta^{-n}}{\beta-1}\,
\frac{k^{d-2}}{1-r}
\leq 1+\frac{\beta k^{d-2}}{(\beta-1)^2}
=K(k).\qedhere
\]
\end{proof}

For each $x\in\A_{n+\ell}$, the independence of the two
blocks gives
\[
a_{n+\ell,p}(x)
=\sum_{\substack{(a,b)\in\A_n\times\A_\ell\\
a+\beta^n b=x}}
a_{n,p}(a)\,a_{\ell,p}(b).
\]
Each term is the total probability of all pairs of words
$u\in\{0,1\}^n$ and $v\in\{0,1\}^\ell$ satisfying
$s_n(u)=a$ and $s_\ell(v)=b$.

By Lemma~\ref{lem:endpoint-split}, the number of terms
in this sum is at most
\[
K(\min\{n,\ell\})\leq K(\ell).
\]
Thus, when we successively append blocks of $\ell$ digits,
the same bound $K(\ell)$ holds at each step, independently
of the number of preceding digits.

\section*{When two independent sums agree}
Let $(U'_j)_{j\geq 0}$ be an independent copy of
$(U_j)_{j\geq 0}$, and let $X'_n$ and $S'_n$ be the
corresponding sums. For $n\geq 1$, we call the event
$S_n=S'_n$ a \emph{collision}. The two words may be
identical. If they are distinct, they form an exact overlap.

By independence, the collision probability is
\begin{equation}\label{eq:collision}
Q_n(p)=\Prob(S_n=S'_n)
=\sum_{x\in\A_n}a_{n,p}(x)^2,
\qquad Q_0(p)=1.
\end{equation}
For example, when $\beta=\beta_1$, the words $10001$ and
$01110$ give the same sum. If their respective probabilities
are $a$ and $b$, the four ordered pairs formed from these
two words contribute
\[
a^2+b^2+2ab
\]
to $Q_5(p)$. The term $2ab$ comes from the two ordered
pairs of distinct words.

We next express $Q_n(p)$ as a return probability.
For $j\geq 0$, set $\Delta_j=U_j-U'_j$.
The random variables $\Delta_j$ are independent, with
\[
\Prob(\Delta_j=0)=\theta:=p^2+(1-p)^2,\qquad
\Prob(\Delta_j=1)=\Prob(\Delta_j=-1)=p(1-p).
\]
We define a random walk $(Z_j)_{j\geq 0}$ by
\begin{equation}\label{eq:difference-walk}
Z_0=0,\qquad Z_{j+1}=\beta Z_j+\Delta_j,
\qquad j\geq 0.
\end{equation}
Iterating \eqref{eq:difference-walk} and using
\eqref{eq:word-reversal}, we obtain, for every $n\geq 1$,
\begin{equation}\label{eq:collision-return}
Z_n=\sum_{j=0}^{n-1}\beta^{n-1-j}\Delta_j
=\beta^{n-1}(X_n-X'_n)
\law S_n-S'_n.
\end{equation}
Consequently,
\[
Q_n(p)=\Prob(Z_n=0).
\]
This probability includes paths that return to zero
before time $n$.

\section*{Orthogonality of characters}

We recall from Definition~\ref{def:word-sums} that
$p=\Prob(U_j=1)$ for every $j\geq 0$.
We now use the orthogonality of characters on the torus
to express the return probability $Q_n(p)=\Prob(Z_n=0)$
as an integral.

By \eqref{eq:difference-walk}, $Z_n$ takes values in
$\Ord=\Z[\beta]$. Since the minimal polynomial $P\in\Z[T]$
of $\beta$ is monic of degree $d$, each $x\in\Ord$ has a
unique representation
\[
x=\sum_{j=0}^{d-1}x_j\beta^j,\qquad x_j\in\Z.
\]
We write $\mathbf{x}=(x_0,\ldots,x_{d-1})^{\mathsf T}$.

Let $\T=\R/\Z$ and let $\Haar$ denote the normalized Haar
measure on $\T^d$, identified with Lebesgue measure on
$[0,1)^d$. For $x\in\Ord$ and $y\in\T^d$, we define
\[
\chi_x(y)=\exp(2\pi i\,\mathbf{x}^{\mathsf T}y).
\]
As $\mathbf{x}$ ranges over $\Z^d$, the functions $\chi_x$
give all the characters of $\T^d$. Integration in each
coordinate gives
\begin{equation}\label{eq:orthogonality}
\int_{\T^d}\chi_x(y)\,d\Haar(y)
=\prod_{j=0}^{d-1}\int_0^1 e^{2\pi i x_j t}\,dt
=\mathbf{1}_{\{x=0\}}.
\end{equation}

For each fixed $y\in\T^d$, the map $x\mapsto\chi_x(y)$
is a character of the discrete additive group $\Ord$.
Conversely, every character $\psi$ of $\Ord$ has this form
for a unique $y\in\T^d$, determined by
\[
\psi(\beta^j)=e^{2\pi i y_j},
\qquad 0\leq j\leq d-1.
\]

\section*{A product for the collision probability}

To apply \eqref{eq:orthogonality} to $Z_n$ in
\eqref{eq:collision-return}, we first express
$\chi_{\beta^j x}(y)$ in terms of $\chi_x$.

Let $M$ be the matrix of the map $x\mapsto\beta x$
on $\Ord=\Z[\beta]$ with respect to the $\Z$-basis
$1,\beta,\ldots,\beta^{d-1}$. Since $P(0)=1$, we have
$\beta^{-1}\in\Ord$. Thus both $M$ and $M^{-1}$ have
integer entries, and the map
\[
A:\T^d\to\T^d,\qquad Ay=M^{\mathsf T}y,
\]
is an automorphism of $\T^d$.

For $x\in\Ord$ and $j\in\Z$, the coordinate vector of
$\beta^j x$ is $M^j\mathbf{x}$. Hence, for every $y\in\T^d$,
\begin{equation}\label{eq:dual-orientation}
\chi_x(A^j y)
=e^{2\pi i\,\mathbf{x}^{\mathsf T}(M^{\mathsf T})^j y}
=e^{2\pi i\,(M^j\mathbf{x})^{\mathsf T}y}
=\chi_{\beta^j x}(y).
\end{equation}
In particular, for $y=(y_0,\ldots,y_{d-1})^{\mathsf T}$,
we have $\chi_1(y)=e^{2\pi i y_0}$.

\begin{proposition}
\label{prop:haar-product}
Let $\beta$ be a Salem number of degree $d$, and fix
$p\in[0,1]$. Let $Q_n(p)$ and $Z_n$ be as in
\eqref{eq:collision} and \eqref{eq:difference-walk},
respectively. Let $\Haar$ denote the normalized Haar measure
on $\T^d$ and $A$ the automorphism in
\eqref{eq:dual-orientation}.
Set $\theta=p^2+(1-p)^2$. Then for every integer $n\geq 1$,
we have
\begin{align}
Q_n(p)&=\Prob(Z_n=0)
=\int_{\T^d}\prod_{j=0}^{n-1}
g_\theta(A^j y)\,d\Haar(y),
\label{eq:haar-product}\\
g_\theta(y)&=\theta+(1-\theta)\operatorname{Re}\chi_1(y)
=\big|(1-p)+p\chi_1(y)\big|^2.
\label{eq:digit-factor}
\end{align}
For each fixed $n\geq 1$, $Q_n(p)$ is nondecreasing
as a function of $\theta$. In particular,
\[
Q_n(p)\geq Q_n(1/2).
\]
\end{proposition}

\begin{proof}
For one digit, independence of \(U_0\) and \(U'_0\) gives
\[
\E\,\chi_{\Delta_0}(y)
=\E\,\chi_{U_0}(y)\,\overline{\E\,\chi_{U'_0}(y)}
=\big|(1-p)+p\chi_1(y)\big|^2.
\]
Expanding the square gives the first expression in \eqref{eq:digit-factor}. By \eqref{eq:dual-orientation} and independence across digits,
\[
\E\,\chi_{S_n-S'_n}(y)
=\prod_{j=0}^{n-1}\E\,\chi_{\Delta_j}(A^j y)
=\prod_{j=0}^{n-1} g_\theta(A^j y).
\]
The expectation is a finite sum. Integrating it and using \eqref{eq:orthogonality} keeps exactly the terms for which \(S_n=S'_n\). This proves \eqref{eq:haar-product} by \eqref{eq:collision-return}.

For \(1/2\le\theta'\le\theta\le1\),
\[
g_\theta(y)-g_{\theta'}(y)
=(\theta-\theta')(1-\operatorname{Re}\chi_1(y))\ge0 .
\]
The factors are nonnegative, so the same comparison holds for the products and their integrals. The smallest value of \(\theta\) occurs at \(p=1/2\).
\end{proof}

For $p=1/2$, the factor is
\[
g_{1/2}(y)=\tfrac12(1+\cos(2\pi y_0))=\cos^2(\pi y_0).
\]
For $p=0$ or $p=1$, every factor is one.

\section*{Which sequences of observations can occur?}
By~\eqref{eq:digit-factor}, for every $y\in\T^d$ and $j\in\Z$,
\[
g_\theta(A^j y)
=\theta+(1-\theta)\cos\bigl(2\pi(A^j y)_0\bigr),
\]
where $(A^j y)_0$ denotes the first coordinate of $A^j y$.
To identify regions of $\T^d$ on which the product in
\eqref{eq:haar-product} is large, we first characterize the
sequences $\bigl((A^j y)_0\bigr)_{j\in\Z}$ arising from
points $y\in\T^d$.

We write \(P(T)=T^d+c_{d-1}T^{d-1}+\cdots+c_1T+1\) and put \(c_0=1\). In the power basis, multiplication by \(\beta\) sends the first \(d-1\) basis vectors to their successors. The last column of \(M\) is \(-(c_0,\ldots,c_{d-1})^{\mathsf T}\). Thus
\begin{equation}\label{eq:toral-shift}
A(y_0,\ldots,y_{d-1})
=\Big(y_1,\ldots,y_{d-1},-\sum_{i=0}^{d-1}c_i y_i\Big)
\pmod 1 .
\end{equation}
This description of the action by a shift and a polynomial relation is used by Lindenstrauss and Schmidt~\cite[(2.4)--(2.7)]{LindenstraussSchmidt}. Their earlier paper gives the matrix for our opening quartic~\cite[Examples~3.1(1)]{LS2004}.

For \(t\in\T\), \(\langle t\rangle\) denotes its representative in \([-1/2,1/2)\). We use \(S\) for the shift on sequences indexed by all integers, so \((Sh)_j=h_{j+1}\).

\begin{lemma}\label{lem:orbit-reconstruction}
Let $\beta$ be a Salem number of degree $d$ with minimal
polynomial
\[
P(T)=T^d+\sum_{i=0}^{d-1}c_iT^i.
\]
Let $A:\T^d\to\T^d$ be the automorphism defined
by~\eqref{eq:toral-shift}, and let $S$ denote the shift
operator defined by $(Sh)_j=h_{j+1}$ for $j\in\Z$.
Let $h=(h_j)_{j\in\Z}$ be a sequence in $[-1/2,1/2)$.
Then there exists a point $y\in\T^d$ such that
\[
h_j=\langle(A^j y)_0\rangle
\qquad (j\in\Z)
\]
if and only if
\begin{equation}\label{eq:orbit-recurrence}
(P(S)h)_j
=h_{j+d}+\sum_{i=0}^{d-1}c_i h_{j+i}\in\Z
\qquad (j\in\Z).
\end{equation}
In this case, $y$ is unique and is given by
\[
y=(h_0,\ldots,h_{d-1})^{\mathsf T}
\pmod{\Z^d}.
\]
\end{lemma}

\begin{proof}
For each $j\in\Z$, set
\[
v_j=(h_j,\ldots,h_{j+d-1})^{\mathsf T}+\Z^d
\in\T^d.
\]
By~\eqref{eq:toral-shift}, we have
\[
Av_j=
\left(h_{j+1},\ldots,h_{j+d-1},
-\sum_{i=0}^{d-1}c_i h_{j+i}\right)^{\mathsf T}
+\Z^d.
\]
Hence, for every $j\in\Z$,
\[
v_{j+1}=Av_j
\quad\Longleftrightarrow\quad
h_{j+d}+\sum_{i=0}^{d-1}c_i h_{j+i}\in\Z.
\]

Suppose that $h_j=\langle(A^j y)_0\rangle$ for all $j\in\Z$.
Since
\[
(A^j y)_i=(A^{j+i}y)_0
\qquad (j\in\Z,\ 0\leq i\leq d-1),
\]
we have $v_j=A^j y$ for every $j\in\Z$. Thus
$v_{j+1}=Av_j$, and \eqref{eq:orbit-recurrence} follows.
Moreover, $y=v_0$, which proves uniqueness.

Conversely, suppose that \eqref{eq:orbit-recurrence} holds.
Then $v_{j+1}=Av_j$ for all $j\in\Z$. Since $A$ is invertible,
\[
v_j=A^jv_0
\qquad (j\in\Z).
\]
Taking $y=v_0$, we obtain
\[
\langle(A^j y)_0\rangle
=\langle(v_j)_0\rangle=h_j
\qquad (j\in\Z),
\]
where the last equality follows from $h_j\in[-1/2,1/2)$.
\end{proof}

For $n>d$, the values $h_0,\ldots,h_{n-1}$ uniquely determine
the integers $(P(S)h)_j$ in~\eqref{eq:orbit-recurrence}
for $0\leq j<n-d$.

\medskip
To study the dimensions of $\nu_{\beta,p}$, we partition
$\R$ into intervals of length $r^n$.
Lemma~\ref{lem:endpoint-separation} bounds the number of
distinct values of $X_n$ in each interval and hence the
resulting loss of entropy.

\clearpage
\chapter{Entropy rates and dimensions}\label{ch:entropy}

Throughout this chapter, $\beta\in(1,2)$ is a Salem
number of degree $d$. Unless otherwise specified,
$p\in[0,1]$.
We use the notation of Definition~\ref{def:word-sums}.

For $\delta>0$, let
\[
\mathcal D_\delta
=\{[i\delta,(i+1)\delta):i\in\Z\}.
\]
We write $H_q(\nu_{\beta,p},\mathcal D_\delta)$
for the R\'enyi entropy of the cell masses.

We first estimate $H_{q,p}(n)-nh_q(p)$.
We then prove that
\[
\bigl|
H_q(\nu_{\beta,p},\mathcal D_{r^n})
-H_{q,p}(n)
\bigr|
\ll_\beta\log(n+1),
\]
uniformly in $p\in[0,1]$ and $q\in[1,\infty]$.

\section*{Finite entropies and entropy rates}

Recall that for a finite probability vector
$v=(v_i)_{i\in I}$,
\[
\begin{aligned}
H_1(v)&=-\sum_{i\in I}v_i\log v_i,\\
H_q(v)&=\frac{1}{1-q}\log\sum_{i\in I}v_i^q
\qquad(1<q<\infty),\\
H_\infty(v)&=-\log\max_{i\in I}v_i,
\end{aligned}
\]
where $0\log0=0$.

For $1\le q\le\infty$, recall that
\[
H_{q,p}(n)=H_q(S_n)=H_q(a_{n,p}).
\]
Since $S_1=U_0$,
\[
H_{q,p}(1)=H_q((1-p,p)).
\]
We write
\[
H(p):=H_{1,p}(1)
=-p\log p-(1-p)\log(1-p).
\]

By definition and \eqref{eq:collision},
\[
\begin{aligned}
H_{1,p}(n)&=-\E\log a_{n,p}(S_n),\\
H_{2,p}(n)&=-\log Q_n(p).
\end{aligned}
\]

\begin{proposition}\label{prop:finite-entropy-rate}
We write $K(n)=K_\beta(n)$ as in
Lemma~\ref{lem:endpoint-split}.
For $p\in[0,1]$ and $q\in[1,\infty]$, the limit
\begin{equation}\label{eq:entropy-rate-limit}
h_q(p)
=\lim_{n\to\infty}\frac{H_{q,p}(n)}n
=\inf_{n\ge1}\frac{H_{q,p}(n)}n
\end{equation}
exists. For every $n\ge1$,
\begin{equation}\label{eq:finite-entropy-error}
0\le H_{q,p}(n)-nh_q(p)\le\log K(n).
\end{equation}
The function $(p,q)\mapsto h_q(p)$ is continuous
on $[0,1]\times[1,\infty]$ and nonincreasing in $q$.
Moreover,
\[
h_q(0)=h_q(1)=0.
\]
For $0<p<1$ and every integer $k\ge1$ with $\beta^k>2$,
\begin{equation}\label{eq:positive-rates}
0<-\frac{\log\max(p,1-p)}k
\le h_\infty(p)\le h_q(p)\le h_1(p)
\le\min\{H(p),\log\beta\}.
\end{equation}
\end{proposition}

\begin{proof}
By \cite[(2) and Theorems~3, 7 and~28]
{vanErvenHarremoes2014}, for every finite probability
vector $v$, the function $q\mapsto H_q(v)$ is continuous
and nonincreasing on $[1,\infty]$. Moreover, for
independent finite-valued random variables $Y$ and $Z$,
\[
H_q(Y,Z)=H_q(Y)+H_q(Z).
\]

Let $\mathcal B$ be a partition of $I$ with
$\#B\le M$ for every $B\in\mathcal B$.
For $v=(v_i)_{i\in I}$, we set
\[
w_B=\sum_{i\in B}v_i,
\qquad w=(w_B)_{B\in\mathcal B}.
\]
For $1<q<\infty$,
\[
\sum_{i\in B}v_i^q
\le w_B^q
\le M^{q-1}\sum_{i\in B}v_i^q.
\]
Summing over $B\in\mathcal B$ gives
\begin{equation}\label{eq:entropy-grouping}
0\le H_q(v)-H_q(w)\le\log M.
\end{equation}
By continuity in $q$, \eqref{eq:entropy-grouping}
also holds for $q=1,\infty$.

Recall that
\[
S_{n+\ell}\law S_n+\beta^n S_\ell',
\]
where $S_\ell'$ is independent of $S_n$ and
$S_\ell'\law S_\ell$. Thus
\[
H_q(S_n,S_\ell')
=H_{q,p}(n)+H_{q,p}(\ell).
\]
By \eqref{eq:split-bound} and
\eqref{eq:entropy-grouping},
\begin{equation}\label{eq:join-cost}
\begin{aligned}
0&\le H_{q,p}(n)+H_{q,p}(\ell)-H_{q,p}(n+\ell)\\
&\le\log K(\min\{n,\ell\}).
\end{aligned}
\end{equation}

By \eqref{eq:join-cost} and Fekete's lemma,
\eqref{eq:entropy-rate-limit} holds.
Iterating \eqref{eq:join-cost} gives, for $j\ge1$,
\[
H_{q,p}(jn)
\ge jH_{q,p}(n)-(j-1)\log K(n).
\]
Dividing by $j$ and letting $j\to\infty$, we obtain
\[
nh_q(p)\ge H_{q,p}(n)-\log K(n).
\]
Together with \eqref{eq:entropy-rate-limit},
this proves \eqref{eq:finite-entropy-error}.

For fixed $n$, the masses $a_{n,p}(x)$ are polynomials
in $p$. Hence $p\mapsto H_{q,p}(n)$ is continuous
for every $q\in[1,\infty]$.
Let $(p_j,q_j)\to(p,q)$.
For fixed $q_-<q<q_+$, monotonicity in $q$ gives,
for all sufficiently large $j$,
\[
H_{q_+,p_j}(n)
\le H_{q_j,p_j}(n)
\le H_{q_-,p_j}(n).
\]
By continuity in $p$,
\[
\begin{aligned}
H_{q_+,p}(n)
&\le\liminf_{j\to\infty}H_{q_j,p_j}(n)\\
&\le\limsup_{j\to\infty}H_{q_j,p_j}(n)\\
&\le H_{q_-,p}(n).
\end{aligned}
\]
Letting $q_-\uparrow q$ and $q_+\downarrow q$
gives joint continuity.
For $q=1$ or $q=\infty$, we take $q_-=1$
or $q_+=\infty$, respectively, in the same argument.

By \eqref{eq:finite-entropy-error},
\begin{equation}\label{eq:entropy-rate-uniform}
\sup_{\substack{p\in[0,1]\\q\in[1,\infty]}}
\left|\frac{H_{q,p}(n)}n-h_q(p)\right|
\le\frac{\log K(n)}n
\longrightarrow0.
\end{equation}
Thus $(p,q)\mapsto h_q(p)$ is continuous.
Monotonicity in $q$ passes to the limit, giving
\[
h_\infty(p)\le h_q(p)\le h_1(p).
\]

For $1<q<\infty$, we have
\[
\begin{aligned}
\left(\max_{x\in\A_n}a_{n,p}(x)\right)^q
&\le\sum_{x\in\A_n}a_{n,p}(x)^q\\
&\le
\left(\max_{x\in\A_n}a_{n,p}(x)\right)^{q-1}.
\end{aligned}
\]
Consequently,
\begin{equation}\label{eq:entropy-largest-mass}
H_{\infty,p}(n)
\le H_{q,p}(n)
\le\frac q{q-1}H_{\infty,p}(n).
\end{equation}
By \eqref{eq:entropy-rate-limit},
\begin{equation}\label{eq:rate-largest-mass}
h_\infty(p)\le h_q(p)
\le\frac q{q-1}h_\infty(p)
\qquad(1<q<\infty).
\end{equation}

Taking $n=1$ in \eqref{eq:entropy-rate-limit} gives
\[
h_1(p)\le H_{1,p}(1)=H(p).
\]
By \eqref{eq:endpoint-count},
\[
H_{1,p}(n)\le\log\#\A_n
\le n\log\beta+\log K(n).
\]
Dividing by $n$ and using
\eqref{eq:entropy-rate-limit}, we obtain
\[
h_1(p)\le\min\{H(p),\log\beta\}.
\]
Suppose that $0<p<1$ and $\beta^k>2$.
Let $u,v\in\{0,1\}^n$ satisfy
\[
u\ne v,\qquad
u_j=v_j\quad(0\le j<n,\ k\nmid j).
\]
We set
\[
i=\max\{j\ge0:jk<n,\ u_{jk}\ne v_{jk}\}.
\]
Then
\[
\begin{aligned}
|s_n(u)-s_n(v)|
=\left|\sum_{j=0}^{i}
(u_{jk}-v_{jk})\beta^{jk}\right|\ge\beta^{ik}-\sum_{j=0}^{i-1}\beta^{jk}=\beta^{ik}-\frac{\beta^{ik}-1}{\beta^k-1}>0.
\end{aligned}
\]
Consequently, for every $u\in\{0,1\}^n$ and $x\in\A_n$,
\[
\#\left\{v\in\{0,1\}^n:
\begin{array}{l}
s_n(v)=x,\\
v_j=u_j\quad(0\le j<n,\ k\nmid j)
\end{array}
\right\}\le1.
\]
By independence,
\[
\Prob(S_n=x\mid (U_j)_{0\le j<n,\ k\nmid j})
\le\max(p,1-p)^{\lceil n/k\rceil}.
\]
Taking expectations gives
\[
\max_{x\in\A_n}a_{n,p}(x)
\le\max(p,1-p)^{\lceil n/k\rceil}.
\]
Consequently,
\[
\begin{aligned}
h_\infty(p)
=\lim_{n\to\infty}
\frac{-\log\max_{x\in\A_n}a_{n,p}(x)}n\ge-\frac{\log\max(p,1-p)}k>0.
\end{aligned}
\]
This proves \eqref{eq:positive-rates}.

For $p=0,1$, we have
$H_{q,p}(n)=0$ for every $n\ge1$.
Hence $h_q(0)=h_q(1)=0$.
\end{proof}

Garsia~\cite[p.~1160]{Garsia} studied the Shannon
entropy rate $h_1(1/2)$.
For every algebraic integer $\beta\in(1,2)$,
Akiyama, Feng, Kempton and Persson~
\cite[Theorem~1.1 and Corollary~3.4]{AFKP}
proved that $h_1\in C((0,1))$ and
\[
0\le H_{1,p}(n)-nh_1(p)
\ll_\beta\log(n+1)
\qquad(0<p<1).
\]
For Salem numbers, \eqref{eq:finite-entropy-error}
extends the Shannon entropy estimate to
\[
0\le H_{q,p}(n)-nh_q(p)\le\log K(n)
\qquad(p\in[0,1],\ 1\le q\le\infty,\ n\ge1).
\]
By Breuillard and Varj\'u~
\cite[Theorem~5]{BVentropy}
and \eqref{eq:positive-rates},
\[
c\log\beta\le h_1(1/2)\le\log\beta
\]
for an absolute constant $c>0$.

\section*{Relative error estimates}

For fixed $n$, monotonicity in $q$ and
\eqref{eq:join-cost} give
\[
H_{q,p}(n)\le H_{1,p}(n)\le nH(p)
\longrightarrow0
\qquad(p\downarrow0).
\]
Thus the lower bound
\[
h_q(p)\ge\frac{H_{q,p}(n)-\log K(n)}n
\]
in \eqref{eq:finite-entropy-error} is negative
for sufficiently small $p>0$.

\begin{lemma}\label{lem:separated-blocks}
For $n\ge1$, set
\[
k_n=\left\lceil\frac{\log K(n)}{\log\beta}\right\rceil.
\]
For every $p\in[0,1]$ and $q\in[1,\infty]$,
\begin{equation}\label{eq:relative-entropy-error}
\begin{gathered}
\frac{H_{q,p}(n)}{n+k_n}
\le h_q(p)\le\frac{H_{q,p}(n)}n,\\
0\le H_{q,p}(n)-nh_q(p)\le k_nh_q(p).
\end{gathered}
\end{equation}
Moreover, as $t:=\min(p,1-p)\downarrow0$,
for every fixed $1<q\le\infty$,
\begin{equation}\label{eq:rare-rate}
h_1(p)\sim H(p),\qquad h_q(p)\sim c_qt,
\end{equation}
where
\[
c_q=\frac q{q-1}\quad(1<q<\infty),
\qquad c_\infty=1.
\]
\end{lemma}

\begin{proof}
Fix $n\ge1$. For $m\ge1$, we set
\[
N=mn+(m-1)k_n,
\qquad
S_n^{(i)}
=\sum_{j=0}^{n-1}U_{i(n+k_n)+j}\beta^j
\quad(0\le i<m).
\]
The random variables $S_n^{(0)},\ldots,S_n^{(m-1)}$
are independent and have the same law as $S_n$.
We write
\begin{equation}\label{eq:separated-block-decomposition}
S_N=V+W,\qquad
V=\sum_{i=0}^{m-1}\beta^{i(n+k_n)}S_n^{(i)},
\qquad W=S_N-V.
\end{equation}
By disjointness of their digit indices,
$V$ and $W$ are independent.

For distinct $(a_i)_{i=0}^{m-1},(b_i)_{i=0}^{m-1}
\in\A_n^m$, we set
\[
i_0=\max\{0\le i<m:a_i\ne b_i\}.
\]
By \eqref{eq:growing-separation},
\[
|a_{i_0}-b_{i_0}|
\ge(1-r)n^{-(d-2)}.
\]
Since $\beta^{k_n}\ge K(n)$, we have
\[
\begin{aligned}
\left|
\sum_{i=0}^{i_0-1}
\beta^{(i-i_0)(n+k_n)}(a_i-b_i)
\right|&\le
\sum_{i=0}^{i_0-1}\sum_{j=0}^{n-1}
\beta^{(i-i_0)(n+k_n)+j}\\
&\le\sum_{j=k_n+1}^{\infty}\beta^{-j}=\frac{\beta^{-k_n}}{\beta-1}\\
&\le\frac1{(\beta-1)K(n)}
<(1-r)n^{-(d-2)}.
\end{aligned}
\]
Consequently,
\[
\left|
\sum_{i=0}^{m-1}
\beta^{(i-i_0)(n+k_n)}(a_i-b_i)
\right|>0.
\]
Thus the map
\begin{equation}\label{eq:separated-block-injectivity}
\A_n^m\ni(a_i)_{i=0}^{m-1}
\longmapsto
\sum_{i=0}^{m-1}\beta^{i(n+k_n)}a_i
\end{equation}
is injective.

By \eqref{eq:separated-block-injectivity} and
additivity of entropy for independent random variables,
\begin{equation}\label{eq:separated-block-entropy}
\begin{aligned}
H_q(V)
=H_q(S_n^{(0)},\ldots,S_n^{(m-1)})=mH_{q,p}(n).
\end{aligned}
\end{equation}
By independence and Jensen's inequality, for
$1<q<\infty$,
\[
\begin{aligned}
\sum_x\Prob(V+W=x)^q
&=\sum_x
\left(\sum_y\Prob(W=y)\Prob(V=x-y)\right)^q\\
&\le\sum_y\Prob(W=y)
\sum_x\Prob(V=x-y)^q\\
&=\sum_x\Prob(V=x)^q.
\end{aligned}
\]
By the definition of $H_q$ and continuity in $q$,
\[
H_q(V+W)\ge H_q(V)
\qquad(1\le q\le\infty).
\]

Together with \eqref{eq:separated-block-decomposition}
and \eqref{eq:separated-block-entropy},
\[
H_{q,p}\bigl(mn+(m-1)k_n\bigr)
\ge mH_{q,p}(n).
\]
Dividing by $mn+(m-1)k_n$ and letting $m\to\infty$,
we obtain from \eqref{eq:entropy-rate-limit}
\[
h_q(p)\ge\frac{H_{q,p}(n)}{n+k_n}.
\]
Combining this with \eqref{eq:entropy-rate-limit}
proves \eqref{eq:relative-entropy-error}.

Since
\[
\Prob(1-U_j=1)=1-p,\qquad
\sum_{j=0}^{n-1}(1-U_j)\beta^j
=\sum_{j=0}^{n-1}\beta^j-S_n,
\]
we have
\begin{equation}\label{eq:endpoint-bias-symmetry}
a_{n,p}(x)
=a_{n,1-p}\left(\sum_{j=0}^{n-1}\beta^j-x\right).
\end{equation}
Hence
\begin{equation}\label{eq:finite-entropy-bias-symmetry}
H_{q,p}(n)=H_{q,1-p}(n),
\qquad h_q(p)=h_q(1-p).
\end{equation}
We may therefore assume $p=t$.

Since
\[
\{S_n=0\}=\{U_0=\cdots=U_{n-1}=0\},
\]
we have
\[
\Prob(S_n>0)=1-(1-t)^n.
\]
By \cite[Section~2.1, (iii)]{GPT2024}
and \eqref{eq:join-cost},
\begin{equation}\label{eq:rare-finite-entropy-bound}
\begin{aligned}
H_{q,1-(1-t)^n}(1)
&=H_q(\mathbf1_{\{S_n>0\}})\\
&\le H_{q,t}(n)\le nH_{q,t}(1).
\end{aligned}
\end{equation}

As $t\downarrow0$, we have
\begin{equation}\label{eq:binary-entropy-asymptotics}
\begin{aligned}
H_{1,t}(1)
&=H(t)\sim t\log(1/t),\\
H_{q,t}(1)
&=\frac{\log((1-t)^q+t^q)}{1-q}\\
&=\frac{\log(1-qt+o(t))}{1-q}
\sim c_qt
\qquad(1<q<\infty),\\
H_{\infty,t}(1)
&=-\log(1-t)\sim t.
\end{aligned}
\end{equation}
For fixed $n$, since
\[
1-(1-t)^n\sim nt,
\]
\eqref{eq:binary-entropy-asymptotics} gives
\[
\frac{H_{q,1-(1-t)^n}(1)}{H_{q,t}(1)}
\longrightarrow n.
\]
By \eqref{eq:rare-finite-entropy-bound},
\begin{equation}\label{eq:rare-finite-entropy-asymptotics}
H_{q,t}(n)\sim nH_{q,t}(1)
\qquad(t\downarrow0).
\end{equation}

Dividing \eqref{eq:relative-entropy-error}
by $H_{q,t}(1)$ and using
\eqref{eq:rare-finite-entropy-asymptotics},
we obtain
\[
\begin{aligned}
\frac{n}{n+k_n}
&\le\liminf_{t\downarrow0}
\frac{h_q(t)}{H_{q,t}(1)}\\
&\le\limsup_{t\downarrow0}
\frac{h_q(t)}{H_{q,t}(1)}
\le1.
\end{aligned}
\]
Since $k_n=O_\beta(\log(n+1))$, letting $n\to\infty$
gives
\[
h_q(t)\sim H_{q,t}(1).
\]
Together with \eqref{eq:binary-entropy-asymptotics}
and \eqref{eq:finite-entropy-bias-symmetry},
this proves \eqref{eq:rare-rate}.
\end{proof}

By \eqref{eq:positive-rates} and
\eqref{eq:relative-entropy-error},
\[
0\le\frac{H_{q,p}(n)}{nh_q(p)}-1
\le\frac{k_n}{n}\longrightarrow0,
\]
uniformly in $p\in(0,1)$ and $q\in[1,\infty]$.

By \eqref{eq:rare-rate} and
\eqref{eq:binary-entropy-asymptotics},
\[
\frac{h_2(p)}{h_1(p)}
\sim\frac{2}{\log(1/t)}
\longrightarrow0
\qquad(t=\min(p,1-p)\downarrow0).
\]

\section*{Dimension formulas}

We write $\nu=\nu_{\beta,p}$ and set
\[
L_\beta=\frac1{1-r}.
\]
By Definition~\ref{def:word-sums},
\begin{equation}\label{eq:prefix-tail-bound}
0\le X-X_n=\sum_{j=n}^{\infty}U_jr^j
\le L_\beta r^n,
\qquad 0\le X\le L_\beta.
\end{equation}

Recall the partition $\mathcal D_\delta$
and the entropy $H_q(\nu,\mathcal D_\delta)$
defined at the beginning of this chapter.

The Hausdorff dimension of $\nu$ is
\[
\dim_{\rm H}\nu
=\inf\{\dim_{\rm H}E:
E\subset\R\text{ Borel},\ \nu(E)=1\}.
\]
Let $X'=\sum_{j\ge0}U'_jr^j$, where $(U'_j)_{j\ge0}$
is the independent copy used to define $X'_n$ in
Chapter~\ref{ch:arithmetic}.
We set
\begin{equation}\label{eq:close-pair-probability}
C_p(u)=\Prob(|X-X'|\le u)
\qquad(u>0).
\end{equation}

\begin{theorem}\label{thm:dimension-formulas}
For every $p\in[0,1]$ and $q\in[1,\infty]$,
the mesh dimension exists and satisfies
\begin{equation}\label{eq:dimension-dictionary}
D_q(\nu)
=\lim_{\delta\downarrow0}
\frac{H_q(\nu,\mathcal D_\delta)}{\log(1/\delta)}
=\frac{h_q(p)}{\log\beta}.
\end{equation}
Moreover, $\nu$ is exact dimensional: with
$B(x,u)=[x-u,x+u]$,
\begin{equation}\label{eq:local-dimension}
\lim_{u\downarrow0}
\frac{\log\nu(B(x,u))}{\log u}
=\dim_{\rm H}\nu=D_1(\nu)
\qquad\text{for $\nu$-almost every }x.
\end{equation}
The correlation dimension satisfies
\begin{equation}\label{eq:correlation-dimension}
D_2(\nu)
=\lim_{u\downarrow0}\frac{\log C_p(u)}{\log u}.
\end{equation}
For $0<p<1$, the measure $\nu$ has no atoms.
\end{theorem}

\begin{proof}
For $0<\delta<1$, we choose $n\ge1$ such that
\begin{equation}\label{eq:mesh-scale}
r^n\le\delta<\beta r^n.
\end{equation}
We set
\[
Y_\delta=\lfloor X/\delta\rfloor.
\]
By \eqref{eq:prefix-tail-bound}, on $\{X_n=x\}$,
\[
x\le X\le x+L_\beta r^n.
\]
Hence, by \eqref{eq:mesh-scale},
\[
\#\{i\in\Z:\Prob(X_n=x,Y_\delta=i)>0\}
\le2+L_\beta.
\]
Conversely, on $\{Y_\delta=i\}$,
\[
i\delta-L_\beta r^n
\le X_n<(i+1)\delta.
\]
By Lemma~\ref{lem:endpoint-separation} and
\eqref{eq:mesh-scale},
\[
\begin{aligned}
&\#\{x:\Prob(X_n=x,Y_\delta=i)>0\}\\
&\quad\le
1+\frac{\delta+L_\beta r^n}
{(\beta-1)r^n n^{-(d-2)}}\\
&\quad\le
1+\frac{\beta+L_\beta}{\beta-1}n^{d-2}
=:J_n.
\end{aligned}
\]
Applying \eqref{eq:entropy-grouping} to the law of
$(X_n,Y_\delta)$ gives
\begin{equation}\label{eq:mesh-grouping-bound}
\begin{aligned}
0&\le H_q(X_n,Y_\delta)-H_q(X_n)
\le\log(2+L_\beta),\\
0&\le H_q(X_n,Y_\delta)-H_q(Y_\delta)
\le\log J_n.
\end{aligned}
\end{equation}

By \eqref{eq:word-reversal},
\[
H_q(X_n)=H_{q,p}(n),
\qquad H_q(Y_\delta)=H_q(\nu,\mathcal D_\delta).
\]
Thus \eqref{eq:mesh-grouping-bound} gives
\begin{equation}\label{eq:mesh-endpoint-error}
H_{q,p}(n)-\log J_n
\le H_q(\nu,\mathcal D_\delta)
\le H_{q,p}(n)+\log(2+L_\beta).
\end{equation}
Combining \eqref{eq:mesh-endpoint-error} with
\eqref{eq:finite-entropy-error}, we obtain
\begin{equation}\label{eq:mesh-entropy-rate}
H_q(\nu,\mathcal D_\delta)
=nh_q(p)+O_\beta(\log(n+1)),
\end{equation}
uniformly in $p\in[0,1]$ and $q\in[1,\infty]$.
By \eqref{eq:mesh-scale},
\[
(n-1)\log\beta<\log(1/\delta)\le n\log\beta.
\]
Dividing \eqref{eq:mesh-entropy-rate} by
$\log(1/\delta)$ and letting $\delta\downarrow0$
proves \eqref{eq:dimension-dictionary}.

For $0<p<1$, let $m_p$ be the Bernoulli measure on
$\{0,1\}^{\mathbb N_0}$ with weights $(1-p,p)$,
and let $\sigma$ be the left shift. We set
\[
\pi(u)=\sum_{j=0}^{\infty}u_jr^j,
\qquad \nu=\pi_*m_p.
\]
The measure $m_p$ is ergodic, and the similarities
\[
x\mapsto rx,\qquad x\mapsto1+rx
\]
have common Lyapunov exponent $-\log r=\log\beta$.
By \cite[Theorem~2.3(i)]{FengHu} and
\eqref{eq:mesh-entropy-rate},
\begin{equation}\label{eq:projection-entropy-rate}
h_\pi(\sigma,m_p)
=\lim_{n\to\infty}
\frac{H_1(\nu,\mathcal D_{r^n})}{n}
=h_1(p).
\end{equation}
Hence \cite[Theorem~2.8, (2.6)]{FengHu} gives
\[
\begin{aligned}
\lim_{u\downarrow0}\frac{\log\nu(B(x,u))}{\log u}
&=\frac{h_\pi(\sigma,m_p)}{\log\beta}\\
&=\frac{h_1(p)}{\log\beta}
=D_1(\nu)
\end{aligned}
\]
for $\nu$-almost every $x$.
Since $\nu$ is exact dimensional, its Hausdorff
dimension equals this common local dimension.
This proves \eqref{eq:local-dimension}.
At $p=0,1$, the measure $\nu$ is a point mass,
so \eqref{eq:local-dimension} holds directly.

For later use, let $\beta>1$, set $r=\beta^{-1}$ and fix
an integer $k\ge1$.
Let $(V_i)_{i\ge0}$ be independent real random variables
with the same finitely supported law.
The law of
\[
\sum_{i=0}^{\infty}r^{ik}V_i
\]
is self-similar for the maps
\[
x\mapsto v+r^kx,
\qquad v\in\operatorname{supp}(V_0),
\]
with weights $\Prob(V_0=v)$.
The corresponding Bernoulli measure is ergodic,
with entropy $H_1(V_0)$, and the Lyapunov exponent
is $k\log\beta$.
By \cite[Theorems~2.2(i) and~2.8]{FengHu},
\begin{equation}\label{eq:general-block-cover}
\dim_{\rm H}\operatorname{Law}
\left(\sum_{i=0}^{\infty}r^{ik}V_i\right)
\le\frac{H_1(V_0)}{k\log\beta}.
\end{equation}
The inequality is immediate if $V_0$ is constant.

In particular, taking
\[
V_i=\sum_{a=0}^{k-1}r^aU_{ik+a}
\]
gives
\[
X=\sum_{i=0}^{\infty}r^{ik}V_i,
\qquad H_1(V_0)=H_{1,p}(k)
\]
by \eqref{eq:word-reversal}.
Thus \eqref{eq:general-block-cover} gives
\begin{equation}\label{eq:typical-block-cover}
\dim_{\rm H}\nu
\le\frac{H_{1,p}(k)}{k\log\beta}
\qquad(\beta>1).
\end{equation}

We return to the Salem number $\beta\in(1,2)$ of degree $d$
fixed at the beginning of the chapter. We set
\[
b_i=\nu([i\delta,(i+1)\delta)),
\qquad i\in\Z.
\]
Writing $Y_\delta'=\lfloor X'/\delta\rfloor$, we have
\[
\{Y_\delta=Y_\delta'\}
\subset\{|X-X'|\le\delta\}
\subset\{|Y_\delta-Y_\delta'|\le1\}.
\]
By independence, \eqref{eq:close-pair-probability}
and $2b_ib_{i+1}\le b_i^2+b_{i+1}^2$,
\begin{equation}\label{eq:cell-pairs}
\begin{aligned}
\sum_{i\in\Z}b_i^2
&\le C_p(\delta)\\
&\le\sum_{i\in\Z}b_i(b_{i-1}+b_i+b_{i+1})\\
&\le3\sum_{i\in\Z}b_i^2.
\end{aligned}
\end{equation}
Hence
\[
0\le\log C_p(\delta)+H_2(\nu,\mathcal D_\delta)
\le\log3.
\]
Dividing by $\log(1/\delta)$ and using
\eqref{eq:dimension-dictionary}
proves \eqref{eq:correlation-dimension}.

By \eqref{eq:prefix-tail-bound},
\[
|(X-X')-(X_n-X_n')|\le L_\beta r^n.
\]
In particular,
\[
\begin{aligned}
\{X_n=X_n'\}
&\subset\{|X-X'|\le L_\beta r^n\},\\
\{|X-X'|\le r^n\}
&\subset\{|X_n-X_n'|\le(1+L_\beta)r^n\}.
\end{aligned}
\]
By Lemma~\ref{lem:endpoint-separation},
for every $x\in\operatorname{supp}(X_n)$,
\[
\begin{aligned}
&\#\{y\in\operatorname{supp}(X_n):
|x-y|\le(1+L_\beta)r^n\}\\
&\quad\le
1+\frac{2(1+L_\beta)}{\beta-1}n^{d-2}
=:M_n.
\end{aligned}
\]
Writing $v(x)=\Prob(X_n=x)$, and summing over
$x,y\in\operatorname{supp}(X_n)$, we obtain
\[
\begin{aligned}
C_p(r^n)
&\le\sum_{|x-y|\le(1+L_\beta)r^n}v(x)v(y)\\
&\le\frac12
\sum_{|x-y|\le(1+L_\beta)r^n}
(v(x)^2+v(y)^2)\\
&\le M_n\sum_xv(x)^2
=M_nQ_n(p),
\end{aligned}
\]
where the last equality follows from
\eqref{eq:word-reversal} and \eqref{eq:collision}.
Consequently,
\begin{equation}\label{eq:near-collision-bound}
\begin{gathered}
Q_n(p)\le C_p(L_\beta r^n),\\
C_p(r^n)
\le\left(1+\frac{2(1+L_\beta)}{\beta-1}n^{d-2}\right)
Q_n(p).
\end{gathered}
\end{equation}

Fix an integer $a\ge1$ such that $L_\beta r^a\le1$.
By \eqref{eq:join-cost} at $q=2$ and
\eqref{eq:near-collision-bound},
\[
\begin{aligned}
Q_n(p)Q_a(p)
&\le Q_{n+a}(p)\\
&\le C_p(L_\beta r^{n+a})\\
&\le C_p(r^n)
\le M_nQ_n(p).
\end{aligned}
\]
Since $Q_a(p)>0$ and $\log M_n=O_\beta(\log(n+1))$,
\eqref{eq:entropy-rate-limit} gives
\[
\lim_{n\to\infty}-\frac1n\log C_p(r^n)
=\lim_{n\to\infty}-\frac1n\log Q_n(p)
=h_2(p).
\]
For $0<p<1$, by \eqref{eq:positive-rates},
$h_2(p)>0$. Hence, for every $x\in\R$,
\[
0\le\nu(\{x\})^2\le C_p(r^n)\longrightarrow0.
\]
Thus $\nu$ has no atoms.
\end{proof}

\section*{What the dimension formulas give us}
Peres and Solomyak~\cite{PeresSolomyak} proved
the existence of $D_q$ for $1\le q<\infty$
for self-conformal measures with overlaps.

For $0<p<1$ and $1<q<\infty$,
Shmerkin~\cite[Corollary~17, p.~284]{Shmerkin}
gives, in our setting,
\[
D_q(\nu)=\min\left\{\frac{h_q(p)}{\log\beta},1\right\}
=\frac{h_q(p)}{\log\beta},
\]
where the last equality follows from
\eqref{eq:positive-rates}.
By Shmerkin and Solomyak~
\cite[Theorem~5.1]{ShmerkinSolomyak},
\[
\lim_{q\downarrow1}D_q(\nu)=D_1(\nu).
\]
For Salem numbers, Theorem~\ref{thm:C}(i)
and \eqref{eq:dimension-dictionary} give
\[
\lim_{q\downarrow1}
\frac{D_q(\nu)-D_1(\nu)}{q-1}
=-\frac{\sigma^2(p)}{2\log\beta},
\]
uniformly in $p\in[0,1]$.
The estimate \eqref{eq:mesh-endpoint-error}
holds uniformly in $p\in[0,1]$ and $q\in[1,\infty]$.

\section*{Dimension drop and energy}

By \eqref{eq:entropy-rate-limit} and
\eqref{eq:dimension-dictionary}, for $1\le q\le\infty$,
\begin{equation}\label{eq:one-length}
D_q(\nu)<1
\quad\Longleftrightarrow\quad
H_{q,p}(n)<n\log\beta
\quad\text{for some }n\ge1.
\end{equation}

For $s>0$, using
\[
z^{-s}=s\int_z^\infty u^{-s-1}\,\mathrm du
\]
and Tonelli's theorem, we obtain
\begin{equation}\label{eq:energy-integral}
\begin{aligned}
I_s(\nu)
&:=\iint_{\R^2}|x-y|^{-s}
\,\mathrm d\nu(x)\,\mathrm d\nu(y)\\
&=s\int_0^\infty C_p(u)u^{-s-1}\,\mathrm du.
\end{aligned}
\end{equation}
By \eqref{eq:correlation-dimension},
\[
C_p(u)u^{-s-1}
=u^{D_2(\nu)-s-1+o(1)}
\qquad(u\downarrow0).
\]
Since $0\le C_p(u)\le1$, the integral in
\eqref{eq:energy-integral} converges at infinity.
Consequently,
\begin{equation}\label{eq:energy-convergence}
\begin{cases}
I_s(\nu)<\infty, & 0<s<D_2(\nu),\\
I_s(\nu)=\infty, & s>D_2(\nu).
\end{cases}
\end{equation}
In particular,
\begin{equation}\label{eq:energy-dimension}
D_2(\nu)
=\sup\bigl(\{0\}\cup
\{s\in(0,1):I_s(\nu)<\infty\}\bigr).
\end{equation}
The case $s=D_2(\nu)>0$ requires a separate estimate.

\section*{What a collision can tell us}

\begin{proposition}\label{prop:pressure}
For $p\in[0,1]$, we set
\[
\ppr(p)=\log\beta-h_2(p),\qquad
\ssr(p)=\log\beta-h_1(p),\qquad
\gap(p)=h_1(p)-h_2(p).
\]
Then
$
\ppr(p),\ssr(p),\gap(p)\ge0.
$
Moreover,
\begin{equation}\label{eq:pressure-decomposition}
\lim_{n\to\infty}\frac1n
\log\bigl(\beta^nQ_n(p)\bigr)
=\ppr(p)=\ssr(p)+\gap(p).
\end{equation}
Moreover,
\begin{equation}\label{eq:pressure-finite-test}
\ppr(p)>0
\quad\Longleftrightarrow\quad
\beta^nQ_n(p)>1
\quad\text{for some }n\ge1.
\end{equation}
We have
\begin{equation}\label{eq:pressure-rate}
\begin{aligned}
\rho(p):=\lim_{n\to\infty}Q_n(p)^{1/n}=\sup_{n\ge1}Q_n(p)^{1/n}
=e^{-h_2(p)}
=\beta^{-D_2(\nu)}.
\end{aligned}
\end{equation}
The radius of convergence of $\sum_{n\ge0}Q_n(p)z^n$ is
\begin{equation}\label{eq:pressure-radius}
R(p)=\frac1{\rho(p)}.
\end{equation}
\end{proposition}

\begin{proof}
By \eqref{eq:collision},
\[
H_{2,p}(n)=-\log Q_n(p).
\]
Hence, by \eqref{eq:entropy-rate-limit} and
\eqref{eq:dimension-dictionary},
\[
\begin{aligned}
\lim_{n\to\infty}Q_n(p)^{1/n}
&=\sup_{n\ge1}Q_n(p)^{1/n}\\
&=\exp\left(-\inf_{n\ge1}\frac{H_{2,p}(n)}n\right)\\
&=e^{-h_2(p)}
=\beta^{-D_2(\nu)}.
\end{aligned}
\]
This proves \eqref{eq:pressure-rate}.

By \eqref{eq:positive-rates} and $h_q(0)=h_q(1)=0$,
\[
0\le h_2(p)\le h_1(p)\le\log\beta
\qquad(p\in[0,1]).
\]
Thus $\ppr(p),\ssr(p),\gap(p)\ge0$.
By \eqref{eq:pressure-rate},
\[
\begin{aligned}
\lim_{n\to\infty}\frac1n
\log\bigl(\beta^nQ_n(p)\bigr)
&=\log\bigl(\beta\rho(p)\bigr)\\
&=\log\beta-h_2(p)\\
&=\ppr(p)=\ssr(p)+\gap(p),
\end{aligned}
\]
which proves \eqref{eq:pressure-decomposition}.

Combining \eqref{eq:pressure-decomposition} and
\eqref{eq:pressure-rate}, we obtain
\begin{equation}\label{eq:pressure-supremum}
\begin{aligned}
\ppr(p)
&=\log\bigl(\beta\rho(p)\bigr)\\
&=\sup_{n\ge1}\frac1n
\log\bigl(\beta^nQ_n(p)\bigr).
\end{aligned}
\end{equation}
This proves \eqref{eq:pressure-finite-test}.

Finally, by the Cauchy--Hadamard formula and
\eqref{eq:pressure-rate},
\[
R(p)
=\left(\limsup_{n\to\infty}Q_n(p)^{1/n}\right)^{-1}
=\rho(p)^{-1}.
\]
\end{proof}

When $\nu$ is fixed, we write $D_q=D_q(\nu)$.
Feng and Wang~\cite[Lemmas~2.3--2.4]{FengWang2004} group words of length $n$
according to the value of $x_n$. They also consider
refinements of this partition. In our notation their
criteria give, for $n\ge1$,
\[
H_{1,1/2}(n)<n\log\beta
\ \Longrightarrow\ \nu_{\beta,1/2}\perp dx,
\]
and, for $1<q\le\infty$,
\[
H_{q,1/2}(n)<n\log\beta
\ \Longrightarrow\
\nu_{\beta,1/2}\text{ has no }L^q(\R)\text{ density}.
\]

For $0<p<1$, we add the probabilities of all words of
length $n$ which define the same map. By
\eqref{eq:word-reversal}, the map
$t\mapsto r^nt+r^{n-1}x$ has weight $a_{n,p}(x)$ for
each $x\in\A_n$. If $1<q<\infty$ and $\nu_{\beta,p}$
has an $L^q(\R)$ density, then by Peres and Solomyak~
\cite[Theorem~1.3(c)]{PSCantor},
\[
\sum_{x\in\A_n}a_{n,p}(x)^q\le r^{n(q-1)}
\qquad(n\ge1).
\]
Hence $H_{q,p}(n)\ge n\log\beta$ for every $n\ge1$.

For $p\in[0,1]$ and $1\le q\le\infty$,
\eqref{eq:one-length} gives
\[
D_q<1
\ \Longleftrightarrow\
\exists n\ge1:\ H_{q,p}(n)<n\log\beta.
\]
By \eqref{eq:pressure-decomposition} and
\eqref{eq:dimension-dictionary},
\begin{equation}\label{eq:dimension-pressure-decomposition}
\frac{\ppr(p)}{\log\beta}
=1-D_2=(1-D_1)+(D_1-D_2).
\end{equation}

For $p=0,1$, we have
\[
\ppr(p)=\ssr(p)=\log\beta,
\qquad \gap(p)=0.
\]

\section*{Change of bias}

For positive probability vectors $b,u$ on a
common finite set $E$, we define
\begin{equation}\label{eq:relative-entropy-definition}
\KL(b\Vert u)
=\sum_{x\in E}b(x)\log\frac{b(x)}{u(x)}.
\end{equation}
For $0<p,p'<1$, we write
\begin{equation}\label{eq:binary-relative-entropy}
\begin{aligned}
d_{\rm bin}(p'\Vert p)
&:=\KL((1-p',p')\Vert(1-p,p))\\
&=p'\log\frac{p'}p
+(1-p')\log\frac{1-p'}{1-p}.
\end{aligned}
\end{equation}

For $0<p<1$, we set
\[
u(x)=a_{n,p}(x),\qquad x\in\A_n.
\]
By independence and \eqref{eq:collision},
\begin{equation}\label{eq:conditional-collision-law}
\begin{aligned}
\Prob(S_n=x\mid S_n=S_n')
=\frac{\Prob(S_n=S_n'=x)}{Q_n(p)}=\frac{u(x)^2}{Q_n(p)}.
\end{aligned}
\end{equation}
By \eqref{eq:relative-entropy-definition}
and \eqref{eq:collision},
\begin{equation}\label{eq:finite-gap}
\begin{aligned}
\KL\left(u\,\middle\Vert\,\frac{u^2}{Q_n(p)}\right)
&=\sum_{x\in\A_n}u(x)\log\frac{Q_n(p)}{u(x)}\\
&=H_{1,p}(n)-H_{2,p}(n).
\end{aligned}
\end{equation}
Hence, by \eqref{eq:entropy-rate-limit},
\begin{equation}\label{eq:relative-entropy-gap}
\gap(p)=
\lim_{n\to\infty}\frac1n
\KL\left(u\,\middle\Vert\,\frac{u^2}{Q_n(p)}\right).
\end{equation}
In particular, if $h_1(p)=h_2(p)$,
\eqref{eq:finite-entropy-error} gives
\[
0\le
\KL\left(u\,\middle\Vert\,\frac{u^2}{Q_n(p)}\right)
\le\log K(n).
\]

\begin{lemma}\label{lem:bias-kl}
Let $0<p,p'<1$, $1<q\le\infty$, and set
$a=1-1/q$, with $1/\infty=0$. Then
\begin{equation}\label{eq:bias-all-orders}
h_q(p)
\le h_1(p')+\frac{d_{\rm bin}(p'\Vert p)}a
\le h_1(p')+\frac{(p'-p)^2}{ap(1-p)}.
\end{equation}
Moreover,
\begin{equation}\label{eq:bias-kl}
\gap(p)\ge
\ppr(p)-\ppr(p')-2d_{\rm bin}(p\Vert p').
\end{equation}
\end{lemma}

\begin{proof}
We first assume $1<q<\infty$.
Recall $u=a_{n,p}$ and set
\[
b=a_{n,p'},\qquad
Z_q=\sum_{x\in\A_n}u(x)^q.
\]
Since $0<p,p'<1$, both $u$ and $b$ are positive on $\A_n$.
By \cite[Theorem~8]{vanErvenHarremoes2014}
and \eqref{eq:relative-entropy-definition},
\begin{equation}\label{eq:finite-endpoint-kl}
\begin{aligned}
0&\le\KL\left(b\,\middle\Vert\,\frac{u^q}{Z_q}\right)\\
&=\sum_{x\in\A_n}b(x)\log\frac{b(x)Z_q}{u(x)^q}\\
&=q\KL(b\Vert u)
+(1-q)\sum_{x\in\A_n}b(x)\log b(x)
+\log Z_q\\
&=(q-1)\bigl(H_{1,p'}(n)-H_{q,p}(n)\bigr)
+q\KL(b\Vert u).
\end{aligned}
\end{equation}

By Definition~\ref{def:word-sums},
\[
u=(s_n)_*\bigl((1-p,p)^{\otimes n}\bigr),
\qquad
b=(s_n)_*\bigl((1-p',p')^{\otimes n}\bigr).
\]
By \cite[Theorems~9 and~28]{vanErvenHarremoes2014}
and \eqref{eq:binary-relative-entropy},
\begin{equation}\label{eq:endpoint-kl-bound}
\begin{aligned}
\KL(b\Vert u)
&\le\KL((1-p',p')^{\otimes n}
\Vert(1-p,p)^{\otimes n})\\
&=n\KL((1-p',p')\Vert(1-p,p))\\
&=nd_{\rm bin}(p'\Vert p).
\end{aligned}
\end{equation}
Combining \eqref{eq:finite-endpoint-kl} and
\eqref{eq:endpoint-kl-bound}, we obtain
\begin{equation}\label{eq:bias-finite-entropy}
\frac{H_{q,p}(n)}n
\le\frac{H_{1,p'}(n)}n
+\frac{q}{q-1}d_{\rm bin}(p'\Vert p).
\end{equation}
Letting $n\to\infty$ and using
\eqref{eq:entropy-rate-limit}, we have
\[
h_q(p)
\le h_1(p')+\frac{d_{\rm bin}(p'\Vert p)}a.
\]
The case $q=\infty$ follows by continuity
in Proposition~\ref{prop:finite-entropy-rate}.

By \eqref{eq:binary-relative-entropy} and
$\log z\le z-1$ for $z>0$,
\[
\begin{aligned}
d_{\rm bin}(p'\Vert p)
&\le p'\left(\frac{p'}p-1\right)
+(1-p')\left(\frac{1-p'}{1-p}-1\right)\\
&=p'\frac{p'-p}{p}
+(1-p')\frac{p-p'}{1-p}\\
&=\frac{(p'-p)^2}{p(1-p)}.
\end{aligned}
\]
This proves \eqref{eq:bias-all-orders}.

Taking $q=2$ and exchanging $p$ and $p'$ in
\eqref{eq:bias-all-orders} gives
\[
h_2(p')\le h_1(p)+2d_{\rm bin}(p\Vert p').
\]
Consequently,
\[
\begin{aligned}
\gap(p)
&=h_1(p)-h_2(p)\\
&\ge h_2(p')-
h_2(p)-2d_{\rm bin}(p\Vert p')\\
&=\ppr(p)-\ppr(p')-2d_{\rm bin}(p\Vert p').
\end{aligned}
\]
This proves \eqref{eq:bias-kl}.
\end{proof}

For $n=1$, take $p=1/3$, $p'=1/5$ and $q=2$.
Then
\[
u=(2/3,1/3),\qquad
b=(4/5,1/5)
=\frac{u^2}{(2/3)^2+(1/3)^2}.
\]
Thus
\[
\KL\left(b\,\middle\Vert\,\frac{u^2}{Z_2}\right)=0.
\]
By \eqref{eq:finite-endpoint-kl} and
\eqref{eq:binary-relative-entropy},
\[
H_{2,1/3}(1)=H(1/5)+2d_{\rm bin}(1/5\Vert1/3).
\]
Since $d_{\rm bin}(1/5\Vert1/3)>0$, the factor $2$
in \eqref{eq:bias-finite-entropy} at $q=2$
cannot be replaced by a smaller constant.

Equation~\eqref{eq:finite-endpoint-kl} is a finite
form of the identity in
\cite[(9)--(10)]{Bercher2012}.

\section*{Equality of entropy rates}

We fix $p\in[0,1]$ and write $h_q=h_q(p)$.
For $1<q<\infty$, the function $\tau$ defined below satisfies
$\tau(q)=\tau_p(q)\log\beta$, where $\tau_p$ is the
$L^q$-spectrum from the introduction. We set
\begin{equation}\label{eq:tau-definition}
\tau(q):=(q-1)h_q
=(q-1)D_q\log\beta
\qquad(1\le q<\infty).
\end{equation}
In particular,
\begin{equation}\label{eq:tau-chord-slope}
\tau(1)=0,\qquad
h_q=\frac{\tau(q)-\tau(1)}{q-1}
\qquad(1<q<\infty).
\end{equation}

\begin{lemma}\label{lem:equal-slopes}
The function $\tau$ in \eqref{eq:tau-definition}
is concave on $[1,\infty)$ and
\begin{equation}\label{eq:tau-right-derivative}
\tau'_+(1)=h_1.
\end{equation}
For $1\le s<q\le\infty$,
\begin{equation}\label{eq:equal-entropy-rates}
h_s=h_q
\quad\Longrightarrow\quad
h_u=h_1
\qquad(1\le u\le q).
\end{equation}
Equivalently,
\begin{equation}\label{eq:equal-order-dimensions}
D_s=D_q
\quad\Longrightarrow\quad
D_u=D_1
\qquad(1\le u\le q).
\end{equation}
\end{lemma}

\begin{proof}
By \eqref{eq:tau-definition} and
\eqref{eq:entropy-rate-limit}, for $1\le q<\infty$,
\[
\begin{aligned}
\tau(q)
&=\lim_{n\to\infty}\frac{q-1}{n}H_{q,p}(n)\\
&=\lim_{n\to\infty}
-\frac1n\log\sum_{x\in\A_n}a_{n,p}(x)^q.
\end{aligned}
\]
By \cite[Section~2.1, (2.1)]{GPT2024},
$q\mapsto(q-1)H_{q,p}(n)$ is concave for every $n\ge1$.
Hence $\tau$ is concave.

By \eqref{eq:tau-chord-slope} and continuity in
Proposition~\ref{prop:finite-entropy-rate},
\[
\tau'_+(1)
=\lim_{q\downarrow1}
\frac{\tau(q)-\tau(1)}{q-1}
=\lim_{q\downarrow1}h_q
=h_1.
\]

Suppose that $h_s=h_q$ for some $1\le s<q\le\infty$.
If $s=1$, monotonicity gives
\[
h_1\ge h_u\ge h_q=h_1
\qquad(1\le u\le q).
\]

Suppose that $1<s<q<\infty$.
For $1<u<s$, concavity gives
\[
\frac{\tau(s)-\tau(u)}{s-u}
\ge\frac{\tau(q)-\tau(s)}{q-s}
=h_s,
\]
where the last equality follows from $h_s=h_q$.
By \eqref{eq:tau-definition},
\[
\begin{aligned}
(u-1)h_u
=\tau(u)\le\tau(s)-(s-u)h_s=(u-1)h_s.
\end{aligned}
\]
Thus $h_u\le h_s$. Monotonicity also gives $h_u\ge h_s$.
Consequently,
\[
h_u=h_s\qquad(1<u<s).
\]
Letting $u\downarrow1$ gives $h_1=h_s=h_q$.
The case $s=1$ then yields
\eqref{eq:equal-entropy-rates}.

If $1<s<q=\infty$, monotonicity gives
\[
h_s\ge h_{s+1}\ge h_\infty=h_s.
\]
Hence $h_s=h_{s+1}$. By the finite-order case,
\[
h_1=h_s=h_\infty.
\]
Thus \eqref{eq:equal-entropy-rates} holds also for
$q=\infty$.
Finally, \eqref{eq:equal-order-dimensions} follows from
\eqref{eq:dimension-dictionary} and
\eqref{eq:equal-entropy-rates}.
\end{proof}

\clearpage
\part{Rigidity, fluctuations and quantitative principles}\label{part:rigidity}
\chapter{Why equality forces full dimension}\label{ch:rigidity}
For $1\le s<q\le\infty$, Lemma~\ref{lem:equal-slopes} gives
\[
h_s(p)=h_q(p)
\quad\Longrightarrow\quad
h_u(p)=h_1(p)\qquad(1\le u\le q).
\]
Thus, at an interior bias $0<p<1$, it suffices to prove that,
for every fixed finite order $v>1$,
\[
h_1(p)=h_v(p)
\quad\Longrightarrow\quad
h_1(p)=\log\beta.
\]
We first prove that
\begin{equation}\label{eq:rigidity-log-mass-bound}
h_v(p)=h_1(p)
\quad\Longrightarrow\quad
\E\left|\log a_{n,p}(S_n)
-\E\log a_{n,p}(S_n)\right|=O(\log n)
\qquad(n\to\infty).
\end{equation}

Throughout this chapter, fix a Salem number $\beta\in(1,2)$.
Unless otherwise stated, assume $0<p<1$.
We extend the independent digits of Definition~\ref{def:word-sums}
to all integer indices, with
\[
(U_i)_{i\in\Z},\qquad
\Prob(U_i=e)=p_e,\quad e\in\{0,1\},
\qquad p_0=1-p,\quad p_1=p.
\]
Their product law is
\[
b_p=\bigotimes_{i\in\Z}(p_0\delta_0+p_1\delta_1).
\]
Unless specified otherwise, all expectations are taken
with respect to $b_p$. We write
\[
I_n^+=\{0,\ldots,n-1\},\qquad
S_n=\sum_{i\in I_n^+}U_i\beta^i.
\]
We define
\begin{equation}\label{eq:log-endpoint-mass}
F_n=\log a_{n,p}(S_n),\qquad
G_n=F_n-\E F_n.
\end{equation}
Since $a_{n,p}(S_n)>0$ almost surely, we have
\[
\E F_n
=\sum_{x\in\A_n}a_{n,p}(x)\log a_{n,p}(x)
=-H_{1,p}(n),
\qquad \E G_n=0.
\]

To see how changing one digit affects $G_n$, we fix
$j\in I_n^+$ and write
\[
w=(U_i)_{i\ne j},\qquad
x=\sum_{i\in I_n^+\setminus\{j\}}U_i\beta^i,
\qquad S_n=x+U_j\beta^j.
\]
For $e\in\{0,1\}$, let $F_n(e,w)$ and $G_n(e,w)$ denote
the values of $F_n$ and $G_n$ obtained by setting $U_j=e$
and keeping $w$ fixed. By the definition of $G_n$,
\begin{equation}\label{eq:rigidity-one-digit-difference}
\begin{aligned}
G_n(1,w)-G_n(0,w)
&=F_n(1,w)-F_n(0,w)\\
&=\log a_{n,p}(x+\beta^j)-\log a_{n,p}(x).
\end{aligned}
\end{equation}
We shall use \eqref{eq:rigidity-log-mass-bound} to study
averages of the difference in
\eqref{eq:rigidity-one-digit-difference}.
\section*{Covariance estimates under equality of entropy rates}
We take $j=0$ in \eqref{eq:rigidity-one-digit-difference},
so that $w=(U_i)_{i\ne0}$.
Let $f(w)$ be a real-valued function depending on only
finitely many exterior digits, so that
\[
f(w)=g((U_i)_{i\in\Lambda}),
\qquad
g:\{0,1\}^{\Lambda}\to\R,
\]
for some finite set $\Lambda\subset\Z\setminus\{0\}$.
For example, we may take
\[
f(w)=\mathbf1_{\{U_{-1}=0,\ U_1=0\}}.
\]
In particular, $\|f\|_\infty<\infty$.

We define
\begin{equation}\label{eq:exterior-test}
z=\left(\frac{\mathbf1_{\{U_0=1\}}}{p_1}
-\frac{\mathbf1_{\{U_0=0\}}}{p_0}\right)f(w).
\end{equation}
By independence of $U_0$ and $w$,
\[
\E[z\mid w]
=\left(\frac{p_1}{p_1}-\frac{p_0}{p_0}\right)f(w)=0.
\]
Moreover,
\[
\begin{aligned}
\E[G_nz\mid w]
&=f(w)\bigl(G_n(1,w)-G_n(0,w)\bigr)\\
&=f(w)\bigl(\log a_{n,p}(x+1)-\log a_{n,p}(x)\bigr),
\end{aligned}
\]
where the last equality follows from
\eqref{eq:rigidity-one-digit-difference}.
For any event $C$ of positive probability determined
by finitely many exterior digits, taking $f=\mathbf1_C$
gives
\[
\E[G_nz]
=\E[\mathbf1_C(G_n(1,w)-G_n(0,w))]
=\Prob(C)\E[G_n(1,w)-G_n(0,w)\mid C].
\]
We fix $f$ and an integer interval $[-a,b]$ independently
of $n$, with
\[
\{0\}\cup\Lambda\subset[-a,b],
\qquad L=a+b+1.
\]
For $j\in\Z$, the translate of $z$ is
\[
z_j=\left(\frac{\mathbf1_{\{U_j=1\}}}{p_1}
-\frac{\mathbf1_{\{U_j=0\}}}{p_0}\right)
f((U_{i+j})_{i\ne0}).
\]
Since the digits are independent and identically distributed,
\[
z_j\law z,\qquad \E z_j=\E z=0.
\]

To obtain disjoint copies of the interval $[-a,b]$ inside
$I_n^+$, we set
\begin{equation}\label{eq:exterior-test-windows}
m_n=\lfloor n/L\rfloor,\qquad
j_k=a+kL\quad(0\le k<m_n),\qquad
\mathcal T_n=\sum_{k=0}^{m_n-1}z_{j_k}.
\end{equation}
The corresponding integer intervals
\[
[j_k-a,j_k+b]
=[kL,(k+1)L-1]\subset I_n^+,
\qquad 0\le k<m_n,
\]
are pairwise disjoint. In particular,
$z_{j_0},\ldots,z_{j_{m_n-1}}$ are independent.

Since
\[
\E\mathcal T_n=\sum_{k=0}^{m_n-1}\E z_{j_k}=0,
\]
we have
\[
\E[G_n\mathcal T_n]
=\E[F_n\mathcal T_n]
=\sum_{k=0}^{m_n-1}\E[F_nz_{j_k}].
\]
For $n<L$ the sum is empty.

\begin{lemma}\label{lem:equality-small-covariances}
Let $\beta\in(1,2)$ be a Salem number and $0<p<1$.
Suppose that
\[
h_q(p)=h_1(p)
\qquad\text{for some fixed }1<q<\infty.
\]
For every real-valued function $f$ depending only on
$(U_i)_{i\in\Lambda}$, where
$\Lambda\subset\Z\setminus\{0\}$ is finite,
and every fixed integer interval $[-a,b]$ satisfying
\[
\{0\}\cup\Lambda\subset[-a,b],
\qquad L=a+b+1,
\]
let $\mathcal T_n$ be defined by
\eqref{eq:exterior-test}--\eqref{eq:exterior-test-windows}.
Then
\begin{equation}\label{eq:small-local-covariance}
|\E G_n\mathcal T_n|
=|\E F_n\mathcal T_n|
=O_{\beta,p,q,f,L}
\bigl(n^{3/4}\log^{3/4}(2n)\bigr)
=o(n)
\qquad(n\to\infty),
\end{equation}
where $F_n$ and $G_n$ are defined in
\eqref{eq:log-endpoint-mass}.
\end{lemma}

\begin{proof}

By Proposition~\ref{prop:finite-entropy-rate},
we have
\begin{equation}\label{eq:finite-entropy-bounds}
H_{1,p}(n)\le nh_1(p)+O_\beta(\log(2n)),
\qquad
H_{q,p}(n)\ge nh_q(p).
\end{equation}
Since $h_q(p)=h_1(p)$ and $q>1$,
combining \eqref{eq:finite-entropy-bounds}
with the monotonicity of the R\'enyi entropies gives
\begin{equation}\label{eq:finite-entropy-gap}
0
\le H_{1,p}(n)-H_{q,p}(n)\le n\bigl(h_1(p)-h_q(p)\bigr)
+O_\beta(\log(2n))=O_\beta(\log(2n)).
\end{equation}
We set $t=q-1>0$. By
\eqref{eq:log-endpoint-mass} and
$\E F_n=-H_{1,p}(n)$, we have
\begin{equation}\label{eq:score-exponential-moment}
\E e^{tG_n}
=e^{-t\E F_n}\E e^{tF_n}=e^{tH_{1,p}(n)}
\sum_{x\in\A_n}a_{n,p}(x)^{1+t}=e^{tH_{1,p}(n)}e^{-tH_{q,p}(n)}.
\end{equation}
Taking logarithms in \eqref{eq:score-exponential-moment}
and using \eqref{eq:finite-entropy-gap}, we obtain
\begin{equation}\label{eq:score-moment}
\log\E e^{tG_n}
=t\bigl(H_{1,p}(n)-H_{q,p}(n)\bigr)
=O_{\beta,q}(\log(2n)).
\end{equation}

We write $G_n^+=\max\{G_n,0\}$. Since
\[
e^{tG_n^+}
=\max\{1,e^{tG_n}\}
\le 1+e^{tG_n},
\]
Jensen's inequality gives
\begin{equation}\label{eq:positive-part-moment}
e^{t\E G_n^+}
\le \E e^{tG_n^+}
\le 1+\E e^{tG_n}.
\end{equation}
Taking logarithms in \eqref{eq:positive-part-moment}
and using \eqref{eq:score-moment}, we obtain
\[
\E G_n^+
\le \frac{1}{t}\log\bigl(1+\E e^{tG_n}\bigr)
=O_{\beta,q}(\log(2n)).
\]
Since
\[
\E G_n=0,
\qquad
|G_n|=2G_n^+-G_n,
\]
we obtain
\begin{equation}\label{eq:score-L1}
\|G_n\|_1
=\E|G_n|
=2\E G_n^+
=O_{\beta,q}(\log(2n)).
\end{equation}
We set
\[
p_*=\min\{p_0,p_1\}>0.
\]
Since $a_{n,p}(S_n)$ includes the probability of
the realized digit word $(U_i)_{i\in I_n^+}$, we have
\begin{equation}\label{eq:endpoint-mass-bounds}
0<p_*^n
\le\prod_{i\in I_n^+}p_{U_i}
\le a_{n,p}(S_n)
\le1.
\end{equation}
Taking logarithms in \eqref{eq:endpoint-mass-bounds},
we obtain
\[
n\log p_*\le F_n\le0.
\]
Consequently,
$
F_n,\ \E F_n\in[n\log p_*,0],
$
and hence
\begin{equation}\label{eq:score-Linfty}
\|G_n\|_\infty
=\|F_n-\E F_n\|_\infty
\le n|\log p_*|
=O_p(n).
\end{equation}
By \eqref{eq:exterior-test-windows},
\[
\mathcal T_n=\sum_{k=0}^{m_n-1}z_{j_k},
\qquad
m_n=\lfloor n/L\rfloor,
\]
where $z_{j_0},\ldots,z_{j_{m_n-1}}$ are independent
and satisfy
\[
\E z_{j_k}=0,
\qquad
|z_{j_k}|\le \frac{\|f\|_\infty}{p_*}.
\]
Applying Rosenthal's inequality~\cite{Rosenthal1970}
with exponent $4$, we obtain
\begin{align*}
\E|\mathcal T_n|^4
&\le C_4\left[
\sum_{k=0}^{m_n-1}\E|z_{j_k}|^4
+\left(
\sum_{k=0}^{m_n-1}\E z_{j_k}^2
\right)^2
\right]\le C_4\frac{\|f\|_\infty^4}{p_*^4}
(m_n+m_n^2)\le 2C_4\frac{\|f\|_\infty^4}{p_*^4}m_n^2,
\end{align*}
where $C_4$ is an absolute constant.
Consequently,
\begin{equation}\label{eq:test-L4}
\|\mathcal T_n\|_4
\le (2C_4)^{1/4}
\frac{\|f\|_\infty}{p_*}\sqrt{m_n}
=O_{p,f,L}(\sqrt n).
\end{equation}
Since
\begin{align*}
\|G_n\|_{4/3}^{4/3}
=\E|G_n|^{4/3}=\E\bigl(|G_n|\cdot|G_n|^{1/3}\bigr)\le\|G_n\|_1\|G_n\|_\infty^{1/3},
\end{align*}
we have
\[
\|G_n\|_{4/3}
\le\|G_n\|_1^{3/4}
\|G_n\|_\infty^{1/4}.
\]
Combining \eqref{eq:score-L1} and
\eqref{eq:score-Linfty}, we obtain
\begin{equation}\label{eq:score-L43}
\|G_n\|_{4/3}
=O_{\beta,p,q}
\bigl(n^{1/4}\log^{3/4}(2n)\bigr).
\end{equation}

Since $\E\mathcal T_n=0$, we have
\[
\E G_n\mathcal T_n
=\E F_n\mathcal T_n
-\E F_n\,\E\mathcal T_n
=\E F_n\mathcal T_n.
\]
Finally, by H\"older's inequality, \eqref{eq:test-L4} and \eqref{eq:score-L43}, we obtain
\begin{align*}
|\E F_n\mathcal T_n|
=|\E G_n\mathcal T_n|\le\|G_n\|_{4/3}\|\mathcal T_n\|_4=O_{\beta,p,q,f,L}
\bigl(n^{3/4}\log^{3/4}(2n)\bigr)=o(n).
\end{align*}
This proves \eqref{eq:small-local-covariance}.
\end{proof}

Since
\[
m_n=\lfloor n/L\rfloor,
\qquad
\frac{m_n}{n}\longrightarrow\frac1L
\qquad(n\to\infty),
\]
it follows from \eqref{eq:small-local-covariance} that
\begin{equation}\label{eq:average-small-covariance}
\frac1{m_n}\sum_{k=0}^{m_n-1}\E[F_nz_{j_k}]
=\frac{\E[F_n\mathcal T_n]}{m_n}
=\frac{n}{m_n}\frac{\E[F_n\mathcal T_n]}{n}
\longrightarrow0.
\end{equation}

For every fixed integer $l\ge0$, we have
\[
I_n^+-j_k=\{-j_k,\ldots,n-1-j_k\},
\]
and hence
\[
[-l,l]\cap\Z\subset I_n^+-j_k
\quad\Longleftrightarrow\quad
l\le j_k\le n-1-l.
\]
Since
\begin{equation}\label{eq:boundary-centers}
\#\{0\le k<m_n:
j_k<l\text{ or }j_k>n-1-l\}
\le2l,
\end{equation}
we obtain
\[
\frac1{m_n}
\#\{0\le k<m_n:
[-l,l]\cap\Z\subset I_n^+-j_k\}
\longrightarrow1
\qquad(n\to\infty).
\]

\section*{Convergence of normalized conditional probabilities}

To use \eqref{eq:average-small-covariance},
we introduce conditional probabilities on the
recentered intervals $I_n^+-j_k$.
More generally, for every nonempty finite integer
interval $J$, we set
\[
S_J=\sum_{i\in J}\beta^i U_i,
\qquad
a_J(x)=\Prob(S_J=x).
\]
On the completed product probability space
$(\Omega,\mathcal B,b_p)$, where $\Omega=\{0,1\}^{\Z}$,
we define
\[
\mathcal F_J
=\sigma\bigl(S_J,(U_i)_{i\notin J}\bigr),
\]
augmented by all null sets of the completed product space.
We write
\[
\mathcal I_{\mathrm{fin}}
=\{[r,s]\cap\Z:r,s\in\Z,\ r\le s\},
\qquad
\mathcal F
=\bigcap_{J\in\mathcal I_{\mathrm{fin}}}\mathcal F_J.
\]
For $g\in L^2(b_p)$, we define 
\[
P_Jg=\E[g\mid\mathcal F_J],
\qquad
Pg=\E[g\mid\mathcal F].
\]
We fix $j\in\Z$ and write
$
w=(U_i)_{i\ne j}.
$
For $e\in\{0,1\}$, we define
\[
(e,w)_i=
\begin{cases}
e, & i=j,\\
U_i, & i\ne j.
\end{cases}
\]
In particular,
$
(U_i)_{i\in\Z}=(U_j,w).
$
We denote by $\E_w$ and $\Prob_w$ the expectation
and probability under the product law of $w$.

For $e\in\{0,1\}$, we define
\[
B_{j,e}g=\mathbf1_{\{U_j=e\}}g,
\qquad g\in L^2(b_p).
\]
In particular,
\[
\begin{aligned}
P_JB_{j,e}1
=\Prob(U_j=e\mid\mathcal F_J),\qquad
PB_{j,e}1
=\Prob(U_j=e\mid\mathcal F).
\end{aligned}
\]
For $J\in\mathcal I_{\mathrm{fin}}$ with $j\in J$
and $e\in\{0,1\}$, we define
\begin{equation}\label{eq:normalized-digit-sections}
c_{J,e}(w)=\frac{(P_JB_{j,e}1)(e,w)}{p_e},
\qquad
c_e(w)=\frac{(PB_{j,e}1)(e,w)}{p_e}.
\end{equation}

The next lemma establishes the convergence
\[
c_{J,e}\xrightarrow{L^2(w)}c_e,
\qquad
\log c_{J,e}\xrightarrow{L^1(w)}\log c_e,
\]
uniformly over $J\supseteq[-l,l]\cap\Z$ as $l\to\infty$.

\begin{lemma}\label{lem:conditional-sections}
Let $\beta\in(1,2)$ be a Salem number and $0<p<1$.
We use the notation in and immediately before
\eqref{eq:normalized-digit-sections}, and write
$I_l=[-l,l]\cap\Z$ for $l\ge0$.

For $I,J\in\mathcal I_{\mathrm{fin}}$,
\[
I\subseteq J
\quad\Longrightarrow\quad
\mathcal F_J\subseteq\mathcal F_I.
\]
For every $g\in L^2(b_p)$,
\begin{equation}\label{eq:cofinal-projections}
\sup_{\substack{J\in\mathcal I_{\mathrm{fin}}\\
J\supseteq I_l}}
\|(P_J-P)g\|_2
\le\|(P_{I_l}-P)g\|_2
\longrightarrow0
\qquad(l\to\infty).
\end{equation}

Fix $j\in\Z$ and $e\in\{0,1\}$.
For $J\in\mathcal I_{\mathrm{fin}}$ containing $j$,
we set
\[
S_J^{\setminus j}
=\sum_{i\in J\setminus\{j\}}\beta^iU_i,
\qquad
\nu_J(x)=\Prob_w(S_J^{\setminus j}=x).
\]
Then, almost surely,
\begin{equation}\label{eq:finite-digit-section}
\begin{gathered}
c_{J,e}(w)
=\frac{\nu_J(S_J^{\setminus j})}
{a_J(S_J^{\setminus j}+e\beta^j)},\qquad
0<c_{J,e}\le p_e^{-1},
\qquad
\E_w c_{J,e}^{-1}\le1.
\end{gathered}
\end{equation}
The same bounds hold for $c_e$.
Moreover, as $l\to\infty$ with $l\ge|j|$,
\begin{equation}\label{eq:cofinal-section-logs}
\begin{aligned}
&\sup_{\substack{J\in\mathcal I_{\mathrm{fin}}\\
J\supseteq I_l}}
\|c_{J,e}-c_e\|_{L^2(w)}
\longrightarrow0,\\
&\sup_{\substack{J\in\mathcal I_{\mathrm{fin}}\\
J\supseteq I_l}}
\|\log c_{J,e}-\log c_e\|_{L^1(w)}
\longrightarrow0.
\end{aligned}
\end{equation}
The family $(\log c_{J,e})_{J\ni j}$ is bounded
in $L^1(w)$, and its negative parts are uniformly
integrable.
\end{lemma}

\begin{proof}
For $I\subseteq J$, the identity
\[
S_J=S_I+\sum_{i\in J\setminus I}\beta^iU_i
\]
gives $\mathcal F_J\subseteq\mathcal F_I$.
Since
\[
\mathcal F=\bigcap_{l\ge0}\mathcal F_{I_l},
\qquad
\mathcal F_{I_{l+1}}\subseteq\mathcal F_{I_l},
\]
the reverse martingale convergence theorem
\cite[Corollary~7.22 and Theorem~7.23]{Kallenberg2002}
gives
\[
P_{I_l}g\longrightarrow Pg
\qquad\text{in }L^2(b_p).
\]
For $J\supseteq I_l$, the tower property gives
\[
P_JP_{I_l}=P_J,\qquad P_JP=P.
\]
Consequently,
\[
\|(P_J-P)g\|_2
=\|P_J(P_{I_l}-P)g\|_2
\le\|(P_{I_l}-P)g\|_2.
\]
This proves \eqref{eq:cofinal-projections}.

Fix $j\in\Z$ and $e\in\{0,1\}$.
By independence and Bayes' formula,
\[
P_JB_{j,e}1
=\Prob(U_j=e\mid S_J)
=\frac{p_e\nu_J(S_J-e\beta^j)}{a_J(S_J)}
\qquad\text{almost surely}.
\]
Evaluating at $(e,w)$ and using
\eqref{eq:normalized-digit-sections}, we obtain
\[
c_{J,e}(w)
=\frac{\nu_J(S_J^{\setminus j})}
{a_J(S_J^{\setminus j}+e\beta^j)}.
\]
Since $a_J(x+e\beta^j)\ge p_e\nu_J(x)$,
we have $0<c_{J,e}\le p_e^{-1}$ almost surely.
Moreover,
\begin{equation}\label{eq:section-reciprocal}
\begin{aligned}
\E_w c_{J,e}^{-1}
=\sum_{\substack{x\in\Ord\\\nu_J(x)>0}}
\nu_J(x)\frac{a_J(x+e\beta^j)}{\nu_J(x)}=\sum_{\substack{x\in\Ord\\\nu_J(x)>0}}
a_J(x+e\beta^j)\le\sum_{y\in\Ord}a_J(y)
=1.
\end{aligned}
\end{equation}
This proves \eqref{eq:finite-digit-section}.
For $h\in L^2(b_p)$, we have
\[
\|h\|_{L^2(b_p)}^2
=\sum_{e=0}^1p_e\|h(e,\cdot)\|_{L^2(w)}^2.
\]
Hence,
\begin{equation}\label{eq:fixed-digit-evaluation}
\|h(e,\cdot)\|_{L^2(w)}^2
\le p_e^{-1}\|h\|_{L^2(b_p)}^2.
\end{equation}
In particular, for $h_1,h_2\in L^2(b_p)$,
\[
h_1=h_2\quad b_p\text{-a.s.}
\quad\Longrightarrow\quad
h_1(e,\cdot)=h_2(e,\cdot)
\quad\Prob_w\text{-a.s.}
\]
By \eqref{eq:normalized-digit-sections} and
\eqref{eq:fixed-digit-evaluation},
\[
\|c_{J,e}-c_e\|_{L^2(w)}
\le p_e^{-3/2}\|(P_J-P)B_{j,e}1\|_2.
\]
Together with \eqref{eq:cofinal-projections},
this proves the first part of
\eqref{eq:cofinal-section-logs}.

By the first part of \eqref{eq:cofinal-section-logs},
there exists a subsequence $(l_k)$ such that
\[
c_{I_{l_k},e}\longrightarrow c_e
\qquad\Prob_w\text{-a.s.}
\]
By \eqref{eq:finite-digit-section},
\[
0\le c_e
=\lim_{k\to\infty}c_{I_{l_k},e}
\le p_e^{-1}
\qquad\Prob_w\text{-a.s.}
\]
With $1/0=+\infty$, Fatou's lemma and
\eqref{eq:section-reciprocal} give
\[
\E_w c_e^{-1}
\le\liminf_{k\to\infty}
\E_w c_{I_{l_k},e}^{-1}
\le1.
\]
Consequently,
\[
0<c_e\le p_e^{-1}
\quad\text{almost surely},
\qquad
\E_w c_e^{-1}\le1.
\]
Since $\mathcal I_{\mathrm{fin}}$ and $\Z$ are countable,
these assertions hold simultaneously for all $j\in\Z$,
$J\ni j$ and $e\in\{0,1\}$ outside a common
$b_p$-null set.

For $C\in\{c_{J,e},c_e\}$, we have
$0<C\le p_e^{-1}$ and $\E_w C^{-1}\le1$.
Hence, Markov's inequality gives
\begin{equation}\label{eq:section-log-tail}
\Prob_w((-\log C)_+>t)\le e^{-t},
\qquad
(\log C)_+\le\log(1/p_e)
\qquad(t\ge0).
\end{equation}
By \eqref{eq:section-log-tail} and the tail integral formula,
we have
\begin{equation}\label{eq:section-log-L1}
\E_w|\log C|\le1+\log(1/p_e),
\end{equation}
and
\[
\E_w\left[
(-\log C)_+
\mathbf1_{\{(-\log C)_+>M\}}
\right]
\le(M+1)e^{-M}
\longrightarrow0
\qquad(M\to\infty).
\]
Finally, by $\log(1+u)\le2\sqrt u$ for $u\ge0$,
\[
|\log x-\log y|
\le2\sqrt{|x-y|}
\sqrt{x^{-1}+y^{-1}}
\qquad(x,y>0).
\]
The Cauchy--Schwarz inequality gives
\begin{align*}
\|\log c_{J,e}-\log c_e\|_{L^1(w)}
&\le
2\|c_{J,e}-c_e\|_{L^1(w)}^{1/2}
\bigl(\E_w[c_{J,e}^{-1}+c_e^{-1}]\bigr)^{1/2}\\
&\le
2\sqrt2\,\|c_{J,e}-c_e\|_{L^1(w)}^{1/2}.
\end{align*}
Consequently,
\begin{equation}\label{eq:section-log-modulus}
\|\log c_{J,e}-\log c_e\|_{L^1(w)}
\le2\sqrt2\,\|c_{J,e}-c_e\|_{L^2(w)}^{1/2}.
\end{equation}
Combining \eqref{eq:section-log-modulus} with the
$L^2(w)$ convergence in \eqref{eq:cofinal-section-logs},
we obtain the required $L^1(w)$ convergence.
\end{proof}

We take $j=0$ and $w=(U_i)_{i\ne0}$.
For $J\ni0$ and every real-valued function $f$
depending on finitely many exterior digits,
\eqref{eq:section-log-L1} gives
\begin{equation}\label{eq:uniform-section-log-bound}
\begin{aligned}
\big|\E_w[f(\log c_{J,0}-\log c_{J,1})]\big|\le
\|f\|_\infty
\bigl(2+\log(1/p_0)+\log(1/p_1)\bigr).
\end{aligned}
\end{equation}
The same bound holds for $c_0,c_1$.

Moreover, by \eqref{eq:cofinal-section-logs},
\begin{equation}\label{eq:uniform-section-log-expectation}
\begin{aligned}
&\sup_{J\supseteq I_l}
\big|\E_w[f(\log c_{J,0}-\log c_{J,1})]
-\E_w[f(\log c_0-\log c_1)]\big|\\
&\quad\le\|f\|_\infty
\sum_{e=0}^1
\sup_{J\supseteq I_l}
\|\log c_{J,e}-\log c_e\|_{L^1(w)}
\longrightarrow0
\qquad(l\to\infty).
\end{aligned}
\end{equation}
The next lemma requires only
\[
\E[F_n\mathcal T_n]=o(n),
\]
rather than the assumption $h_q(p)=h_1(p)$.

\begin{lemma}\label{lem:equal-normalized-sections}
Let $\beta\in(1,2)$ be a Salem number and $0<p<1$,
with $F_n$ as in \eqref{eq:log-endpoint-mass}.
Let $f$ be a real-valued function depending only on
$(U_i)_{i\in\Lambda}$, where
$\Lambda\subset\Z\setminus\{0\}$ is finite.
For each integer interval $[-a,b]$ containing
$\{0\}\cup\Lambda$, define $\mathcal T_n$ by
\eqref{eq:exterior-test}--\eqref{eq:exterior-test-windows}.
Suppose that for every such $f$ and every such interval
we have
\begin{equation}\label{eq:section-small-covariance-hypothesis}
\E[F_n\mathcal T_n]=o(n)
\qquad(n\to\infty).
\end{equation}
Then, at every site $j\in\Z$, the limiting sections
in \eqref{eq:normalized-digit-sections} satisfy
\begin{equation}\label{eq:equal-normalized-sections}
c_0(w)=c_1(w)
\qquad\Prob_w\text{-a.s.}
\end{equation}
Moreover, there exists a $b_p$-null set $N\subseteq\Omega$
such that \eqref{eq:equal-normalized-sections} holds
for every $\omega\in\Omega\setminus N$ and every $j\in\Z$,
with $w=(U_i(\omega))_{i\ne j}$.
\end{lemma}

\begin{proof}
We first consider site zero.
Fix $f$ and its interval $[-a,b]$ as in the statement,
with $L=a+b+1$.

For a center $j=j_k$, we set
\[
J=I_n^+-j,\qquad V_i=U_{i+j},
\qquad w=(V_i)_{i\ne0}.
\]
Then,
\[
\beta^{-j}S_n
=\sum_{i\in J}\beta^iV_i=x+V_0,
\qquad
x=\sum_{i\in J\setminus\{0\}}\beta^iV_i.
\]
Since multiplication by $\beta^{-j}$ is injective,
\[
a_{n,p}(S_n)=a_J(x+V_0),
\qquad
F_n=\log a_J(x+V_0).
\]
Conditioning on $w$ and using
\eqref{eq:finite-digit-section}, we obtain
\begin{align*}
\E[F_nz_j\mid w]
&=p_1\log a_J(x+1)\frac{f(w)}{p_1}
-p_0\log a_J(x)\frac{f(w)}{p_0}\\
&=f(w)\bigl(\log a_J(x+1)-\log a_J(x)\bigr)\\
&=f(w)\bigl(\log c_{J,0}(w)-\log c_{J,1}(w)\bigr).
\end{align*}
Consequently,
\[
\E[F_nz_j]
=\E_w[f(\log c_{J,0}-\log c_{J,1})],
\qquad J=I_n^+-j.
\]
Summing over $j=j_k$ and using
\eqref{eq:exterior-test-windows}, we obtain,
for $n\ge L$,
\begin{equation}\label{eq:section-covariance-average}
\frac{\E[F_n\mathcal T_n]}{m_n}
=\frac1{m_n}\sum_{k=0}^{m_n-1}
\E_w[f(\log c_{I_n^+-j_k,0}
-\log c_{I_n^+-j_k,1})].
\end{equation}
For every fixed integer $l\ge0$, by
\eqref{eq:boundary-centers},
\begin{equation}\label{eq:boundary-interval-count}
\#\{0\le k<m_n:I_l\not\subseteq I_n^+-j_k\}
\le2l.
\end{equation}
By \eqref{eq:section-covariance-average},
\eqref{eq:uniform-section-log-bound}
and \eqref{eq:boundary-interval-count}, we obtain
\begin{equation}\label{eq:section-average-error}
\begin{aligned}
&\left|
\frac{\E[F_n\mathcal T_n]}{m_n}
-\E_w[f(\log c_0-\log c_1)]
\right|\\
&\quad\le
\sup_{J\supseteq I_l}
\big|\E_w[f(\log c_{J,0}-\log c_{J,1})]
-\E_w[f(\log c_0-\log c_1)]\big|\\
&\qquad+
\frac{4l\|f\|_\infty}{m_n}
\bigl(2+\log(1/p_0)+\log(1/p_1)\bigr).
\end{aligned}
\end{equation}

Since $m_n/n\to1/L>0$, the hypothesis
\eqref{eq:section-small-covariance-hypothesis}
gives
\[
\frac{\E[F_n\mathcal T_n]}{m_n}
=\frac{n}{m_n}\frac{\E[F_n\mathcal T_n]}{n}
\longrightarrow0.
\]
Letting $n\to\infty$ with $l$ fixed in
\eqref{eq:section-average-error}, and then
$l\to\infty$ by \eqref{eq:uniform-section-log-expectation},
we obtain
\begin{equation}\label{eq:vanishing-exterior-tests}
\E_w[f(\log c_0-\log c_1)]=0
\end{equation}
for every real-valued $f$ depending on finitely
many exterior digits.

Since $\log c_0-\log c_1\in L^1(w)$,
the monotone class theorem
\cite[Theorem~1.1]{Kallenberg2002}
extends \eqref{eq:vanishing-exterior-tests}
to every bounded measurable real-valued function $f$
on the exterior space.
Taking $f=\operatorname{sgn}(\log c_0-\log c_1)$ gives
\[
\E_w|\log c_0-\log c_1|=0.
\]
Consequently,
\[
c_0(w)=c_1(w)
\qquad\Prob_w\text{-a.s.},
\]
which proves \eqref{eq:equal-normalized-sections}
at site zero.

Let $\sigma$ be the left shift on $\Omega$, defined by
$(\sigma\omega)_i=\omega_{i+1}$.
For $j\in\Z$ and $I\in\mathcal I_{\mathrm{fin}}$, we have
\[
S_I\circ\sigma^j=\beta^{-j}S_{I+j},
\qquad
(\sigma^j)^{-1}\mathcal F_I=\mathcal F_{I+j}.
\]
Consequently,
\[
(\sigma^j)^{-1}\mathcal F
=\bigcap_{I\in\mathcal I_{\mathrm{fin}}}
(\sigma^j)^{-1}\mathcal F_I
=\bigcap_{I\in\mathcal I_{\mathrm{fin}}}
\mathcal F_{I+j}
=\mathcal F.
\]
Since $(\sigma^j)^{-1}\mathcal F=\mathcal F$, by
\cite[online draft, Section~2.8, equation~(2.71)]
{Tao2009Poincare},
\[
\E[g\circ\sigma^j\mid\mathcal F]
=\E[g\mid\mathcal F]\circ\sigma^j,
\qquad g\in L^2(b_p).
\]
In particular,
\[
B_{j,e}1=(B_{0,e}1)\circ\sigma^j
\quad\Longrightarrow\quad
PB_{j,e}1=(PB_{0,e}1)\circ\sigma^j
\qquad b_p\text{-a.s.}
\]
Writing $\widetilde w=(U_{i+j})_{i\ne0}$, we have
\[
\sigma^j(e,w)=(e,\widetilde w).
\]
By \eqref{eq:fixed-digit-evaluation} and
\eqref{eq:equal-normalized-sections} at site zero,
\begin{equation}\label{eq:shifted-section-equality}
\frac{(PB_{j,0}1)(0,w)}{p_0}
=\frac{(PB_{0,0}1)(0,\widetilde w)}{p_0}
=\frac{(PB_{0,1}1)(1,\widetilde w)}{p_1}
=\frac{(PB_{j,1}1)(1,w)}{p_1}
\qquad\Prob_w\text{-a.s.}
\end{equation}
By \eqref{eq:shifted-section-equality},
\eqref{eq:equal-normalized-sections} holds
at every site $j\in\Z$.
By countability of $\Z$,
\eqref{eq:equal-normalized-sections} holds
simultaneously at all sites outside a common
$b_p$-null set.
\end{proof}

\section*{Translation affinities and the digit-flip identity}

We construct a probability measure on $Y=\T^d$
from the distributions $a_J$, without assuming
\eqref{eq:section-small-covariance-hypothesis}
or \eqref{eq:equal-normalized-sections}.

We use the notation from Chapter~\ref{ch:arithmetic}:
\[
\Ord=\Z[\beta],
\qquad
\beta\Ord=\Ord,
\qquad
Y=\widehat{\Ord}\cong\T^d,
\qquad
m=\Haar.
\]
By \eqref{eq:orthogonality} and
\eqref{eq:dual-orientation},
\[
\int_Y\chi_x\overline{\chi_z}\,dm
=\mathbf1_{\{x=z\}},
\qquad
\chi_v\circ A=\chi_{\beta v}
\qquad(x,z,v\in\Ord).
\]

For $J\in\mathcal I_{\mathrm{fin}}$, we regard $a_J$
as a finitely supported probability mass function
on $\Ord$.
For every complex-valued function $f$ depending only on
$(U_i)_{i\in J}$, we define
\begin{equation}\label{eq:affinity-fourier-sum}
T_Jf
=\sum_{\substack{x\in\Ord\\a_J(x)>0}}
\sqrt{a_J(x)}\,\E[f\mid S_J=x]\chi_x,
\qquad
\lambda_J=|T_J1|^2m.
\end{equation}

\begin{proposition}\label{prop:limiting-affinity-law}
Let $\beta\in(1,2)$ be a Salem number and $0<p<1$.
For $J\in\mathcal I_{\mathrm{fin}}$, let $\lambda_J$
be defined by \eqref{eq:affinity-fourier-sum}.
Then $\lambda_J$ is a probability measure on $Y$,
with Fourier coefficients
\begin{equation}\label{eq:translation-affinity}
b_J(v)
=\int_Y\overline{\chi_v(y)}\,d\lambda_J(y)
=\sum_{x\in\Ord}\sqrt{a_J(x)a_J(x+v)}
\in[0,1],
\qquad v\in\Ord.
\end{equation}
Moreover,
\[
J\subseteq J'
\quad\Longrightarrow\quad
b_J(v)\le b_{J'}(v).
\]

There exists a unique probability measure $\eta$ on $Y$
with Fourier coefficients
\begin{equation}\label{eq:limiting-affinity}
b(v)
=\int_Y\overline{\chi_v(y)}\,d\eta(y)
=\sup_{J\in\mathcal I_{\mathrm{fin}}}b_J(v).
\end{equation}
For every $h\in C(Y)$,
\begin{equation}\label{eq:cofinal-affinity-law}
\sup_{\substack{J\in\mathcal I_{\mathrm{fin}}\\
J\supseteq I_l}}
\left|\int_Y h\,d\lambda_J-\int_Y h\,d\eta\right|
\longrightarrow0
\qquad(l\to\infty).
\end{equation}
Furthermore, $A_*\eta=\eta$.
\end{proposition}

\begin{proof}
For $f$ depending only on $(U_i)_{i\in J}$,
independence gives
\[
P_Jf=\E[f\mid S_J]
\qquad b_p\text{-a.s.}
\]
By \eqref{eq:affinity-fourier-sum} and
\eqref{eq:orthogonality},
\begin{equation}\label{eq:affinity-norm}
\|T_Jf\|_{L^2(m)}^2
=\sum_{x\in\Ord:\,a_J(x)>0}
a_J(x)|\E[f\mid S_J=x]|^2
=\|P_Jf\|_{L^2(b_p)}^2.
\end{equation}
Taking $f=1$ in \eqref{eq:affinity-norm}, we obtain
\[
\lambda_J(Y)
=\|T_J1\|_{L^2(m)}^2
=\|P_J1\|_{L^2(b_p)}^2
=1.
\]
By \eqref{eq:affinity-fourier-sum} and
\eqref{eq:orthogonality},
\begin{align*}
\int_Y\overline{\chi_v(y)}\,d\lambda_J(y)
&=\sum_{x,t\in\Ord}\sqrt{a_J(x)a_J(t)}
\int_Y\chi_{x-t-v}(y)\,dm(y)\\
&=\sum_{x,t\in\Ord}\sqrt{a_J(x)a_J(t)}
\mathbf1_{\{x=t+v\}}\\
&=\sum_{t\in\Ord}\sqrt{a_J(t+v)a_J(t)}=b_J(v).
\end{align*}
By the Cauchy--Schwarz inequality,
\[
0\le b_J(v)
\le
\left(\sum_{x\in\Ord}a_J(x)\right)^{1/2}
\left(\sum_{x\in\Ord}a_J(x+v)\right)^{1/2}
=1.
\]
Also, $b_J(0)=1$ and $b_J(-v)=b_J(v)$.
This proves \eqref{eq:translation-affinity}.

For $J\subseteq J'$, let $\mu$ be the law of
$\sum_{i\in J'\setminus J}\beta^iU_i$.
By independence,
\[
a_{J'}=a_J*\mu.
\]
By $a_{J'}=a_J*\mu$ and the Cauchy--Schwarz inequality,
\[
\begin{aligned}
\sqrt{a_{J'}(x)a_{J'}(x+v)}
&=\left(\sum_{z\in\Ord}\mu(z)a_J(x-z)\right)^{1/2}\cdot
\left(\sum_{z\in\Ord}\mu(z)a_J(x+v-z)\right)^{1/2}\\
&\ge\sum_{z\in\Ord}\mu(z)
\sqrt{a_J(x-z)a_J(x+v-z)}.
\end{aligned}
\]
Summing over $x\in\Ord$, we obtain
\begin{align*}
b_{J'}(v)
&\ge
\sum_{z\in\Ord}\mu(z)
\sum_{x\in\Ord}\sqrt{a_J(x-z)a_J(x+v-z)}\\
&=\sum_{z\in\Ord}\mu(z)b_J(v)
=b_J(v).
\end{align*}
Consequently,
\begin{equation}\label{eq:affinity-monotone-limit}
b_{I_l}(v)\uparrow
\sup_{l\ge0}b_{I_l}(v)
=\sup_{J\in\mathcal I_{\mathrm{fin}}}b_J(v)
=:b(v)
\qquad(l\to\infty).
\end{equation}
By \eqref{eq:affinity-monotone-limit} and monotonicity,
for every $J\supseteq I_l$, we have
\begin{equation}\label{eq:cofinal-affinity-coefficients}
0\le b(v)-b_J(v)
\le b(v)-b_{I_l}(v)
\longrightarrow0
\qquad(l\to\infty).
\end{equation}

By \eqref{eq:translation-affinity} and
\eqref{eq:affinity-monotone-limit},
$b$ is positive definite with $b(0)=1$.
Since $\Ord$ is discrete,
Bochner's theorem~\cite[Theorem~1.4.3]{Rudin1962}
gives a unique probability measure $\eta$ on $Y$
satisfying \eqref{eq:limiting-affinity}.

For $h\in C(Y)$ and a trigonometric polynomial
\[
h_0=\sum_{v\in V}q_v\overline{\chi_v},
\qquad V\subset\Ord\text{ finite},
\qquad q_v\in\mathbb{C},
\]
it follows from \eqref{eq:cofinal-affinity-coefficients}
that, for $J\supseteq I_l$,
\begin{equation}\label{eq:affinity-weak-convergence-bound}
\begin{aligned}
\left|\int_Y h\,d\lambda_J-\int_Y h\,d\eta\right|
\le2\|h-h_0\|_\infty+\sum_{v\in V}|q_v|
\bigl(b(v)-b_{I_l}(v)\bigr).
\end{aligned}
\end{equation}
By the Stone--Weierstrass theorem, the trigonometric
polynomials are uniformly dense in $C(Y)$.
Taking the supremum over $J\supseteq I_l$ in
\eqref{eq:affinity-weak-convergence-bound},
then letting $l\to\infty$ and
$\|h-h_0\|_\infty\to0$, we obtain
\eqref{eq:cofinal-affinity-law}.

Finally, by the identical digit laws,
\[
S_{J-1}\law\beta^{-1}S_J,
\qquad
a_{J-1}(x)=a_J(\beta x).
\]
Since $\beta\Ord=\Ord$, it follows from
\eqref{eq:translation-affinity} that
\begin{equation}\label{eq:affinity-shift}
\begin{aligned}
b_{J-1}(v)
=\sum_{x\in\Ord}
\sqrt{a_{J-1}(x)a_{J-1}(x+v)}=\sum_{x\in\Ord}
\sqrt{a_J(\beta x)a_J(\beta x+\beta v)}=b_J(\beta v).
\end{aligned}
\end{equation}
By \eqref{eq:affinity-shift},
\[
b(\beta v)
=\sup_{J\in\mathcal I_{\mathrm{fin}}}b_J(\beta v)
=\sup_{J\in\mathcal I_{\mathrm{fin}}}b_{J-1}(v)
=b(v).
\]
Consequently,
\[
\int_Y\overline{\chi_v(y)}\,d(A_*\eta)(y)
=\int_Y\overline{\chi_{\beta v}(y)}\,d\eta(y)
=b(\beta v)
=b(v).
\]
By uniqueness of Fourier coefficients, $A_*\eta=\eta$.
\end{proof}
Our aim is to prove $\eta=\delta_0$.
By \eqref{eq:limiting-affinity} and
\eqref{eq:cofinal-affinity-coefficients},
\[
\eta=\delta_0
\quad\Longrightarrow\quad
b(1)=1
\quad\Longrightarrow\quad
\sup_{J\supseteq I_l}|b_J(1)-1|
\longrightarrow0
\qquad(l\to\infty).
\]
For a complex-valued function $f$ depending only on
$(U_i)_{i\in I_l}$ and a trigonometric polynomial
$\phi$ on $Y$, we define
\begin{equation}\label{eq:affinity-cross-integral}
\begin{aligned}
\Lambda_{I_l}(f,\phi)
&=\langle T_{I_l}f,(T_{I_l}1)\phi\rangle_{L^2(m)}\\
&=\int_Y(T_{I_l}f)(y)
\overline{(T_{I_l}1)(y)}
\overline{\phi(y)}\,dm(y).
\end{aligned}
\end{equation}

For $j\in\Z$, $e\in\{0,1\}$ and $w=(U_i)_{i\ne j}$,
we define
\[
(\mathcal U_jf)(e,w)=f(1-e,w),
\qquad
\xi_j=\chi_{\beta^j}.
\]

\begin{lemma}\label{lem:contraction-digit-flip}
Assume the hypotheses of Proposition~\ref{prop:limiting-affinity-law},
with $\eta$ as in \eqref{eq:limiting-affinity}.
There exist integers $l_k\uparrow\infty$ and a linear contraction
$\mathcal R:L^2(b_p)\to L^2(\eta)$ such that, for every
cylinder function $f$ and trigonometric polynomial $\phi$,
\begin{equation}\label{eq:affinity-cross-limit}
\langle\mathcal R f,\phi\rangle_{L^2(\eta)}
=\lim_{k\to\infty}\Lambda_{I_{l_k}}(f,\phi).
\end{equation}
For every $f\in L^2(b_p)$,
\begin{equation}\label{eq:affinity-contraction-properties}
\begin{gathered}
\|\mathcal R f\|_{L^2(\eta)}\le\|Pf\|_{L^2(b_p)},
\qquad \mathcal RP=\mathcal R,\\
\mathcal R1=1,\qquad
\int_Y\mathcal R f\,d\eta=\E f.
\end{gathered}
\end{equation}
If, in addition, $c_0=c_1$ $\Prob_w$-a.s. at site $j$, then
\begin{equation}\label{eq:affinity-one-digit-flip}
\mathcal R B_{j,1}
=\frac{p_1}{p_0}\xi_j\mathcal R B_{j,0}\mathcal U_j
\end{equation}
on $L^2(b_p)$.
Under the hypothesis of Lemma~\ref{lem:equal-normalized-sections},
the same $\mathcal R$ satisfies \eqref{eq:affinity-one-digit-flip}
for all $j\in\Z$.
\end{lemma}

\begin{proof}
For a cylinder function $f$, a trigonometric polynomial $\phi$
and $J=I_l$ sufficiently large, the Cauchy--Schwarz inequality
and \eqref{eq:affinity-norm} give
\begin{equation}\label{eq:affinity-cross-bound}
\begin{aligned}
|\Lambda_J(f,\phi)|
&\le
\|T_Jf\|_{L^2(m)}
\|T_J1\,\phi\|_{L^2(m)}\\
&=\|P_Jf\|_{L^2(b_p)}
\|\phi\|_{L^2(\lambda_J)}\\
&\le\|f\|_{L^2(b_p)}\|\phi\|_\infty.
\end{aligned}
\end{equation}
The indicator functions of cylinder sets form a countable family
$\{f_r:r\ge1\}$.
Since $\Ord$ is countable, \eqref{eq:affinity-cross-bound}
and a diagonal argument give a subsequence $I_{l_k}$
such that
\[
\lim_{k\to\infty}\Lambda_{I_{l_k}}(f_r,\chi_v)
\]
exists for every $r\ge1$ and $v\in\Ord$.
By finite linear combinations,
\begin{equation}\label{eq:affinity-limiting-form}
\Lambda(f,\phi)
:=\lim_{k\to\infty}\Lambda_{I_{l_k}}(f,\phi)
\end{equation}
exists for every cylinder function $f$ and trigonometric
polynomial $\phi$.

By \eqref{eq:affinity-limiting-form},
\eqref{eq:cofinal-projections} and
\eqref{eq:cofinal-affinity-law} applied to $|\phi|^2$,
passing to the limit in \eqref{eq:affinity-cross-bound} gives
\begin{equation}\label{eq:affinity-limiting-bound}
|\Lambda(f,\phi)|
\le\|Pf\|_{L^2(b_p)}\|\phi\|_{L^2(\eta)}.
\end{equation}
By the Stone--Weierstrass theorem and the density of $C(Y)$
in $L^2(\eta)$, the trigonometric polynomials are dense in
$L^2(\eta)$.
By \eqref{eq:affinity-limiting-bound},
$\Lambda(f,\cdot)$ extends uniquely to a bounded
conjugate-linear functional on $L^2(\eta)$.
The Riesz representation theorem
\cite[Theorem~12.5]{Rudin1991}
then gives a unique $\mathcal Rf\in L^2(\eta)$ such that
\begin{equation}\label{eq:affinity-riesz-representation}
\langle\mathcal Rf,\phi\rangle_{L^2(\eta)}
=\Lambda(f,\phi),\qquad
\|\mathcal Rf\|_{L^2(\eta)}
\le\|Pf\|_{L^2(b_p)}.
\end{equation}
This defines a linear map on cylinder functions satisfying
\eqref{eq:affinity-cross-limit}.
By \eqref{eq:affinity-riesz-representation},
$\|Pf\|_{L^2(b_p)}\le\|f\|_{L^2(b_p)}$ and the density
of cylinder functions in $L^2(b_p)$, $\mathcal R$ extends
uniquely to a linear contraction on $L^2(b_p)$
with the same bound. Since $P^2=P$,
\[
\|\mathcal R(f-Pf)\|_{L^2(\eta)}
\le\|P(f-Pf)\|_{L^2(b_p)}=0,
\]
and hence $\mathcal RP=\mathcal R$.

By \eqref{eq:affinity-cross-limit} and
\eqref{eq:cofinal-affinity-law},
\[
\langle\mathcal R1,\phi\rangle_{L^2(\eta)}
=\lim_{k\to\infty}
\int_Y\overline{\phi}\,d\lambda_{I_{l_k}}
=\langle1,\phi\rangle_{L^2(\eta)}.
\]
By density, $\mathcal R1=1$. Moreover,
\eqref{eq:affinity-fourier-sum} and
\eqref{eq:orthogonality} give
\begin{equation}\label{eq:affinity-finite-integral}
\Lambda_J(f,1)
=\sum_{x:\,a_J(x)>0}
a_J(x)\E[f\mid S_J=x]
=\E f.
\end{equation}
By \eqref{eq:affinity-cross-limit} and
\eqref{eq:affinity-finite-integral},
\[
\int_Y\mathcal Rf\,d\eta=\E f,
\]
first for cylinder functions and then for all
$f\in L^2(b_p)$ by density and continuity.
This proves \eqref{eq:affinity-contraction-properties}.

We now fix $j\in\Z$ such that $c_0=c_1$ $\Prob_w$-a.s.
For $g\in L^2(b_p)$,
\begin{equation}\label{eq:digit-flip-boundedness}
\begin{aligned}
\|\mathcal U_jg\|_{L^2(b_p)}^2
&=p_0\|g(1,\cdot)\|_{L^2(w)}^2
+p_1\|g(0,\cdot)\|_{L^2(w)}^2\\
&\le
\max\left\{\frac{p_0}{p_1},\frac{p_1}{p_0}\right\}
\|g\|_{L^2(b_p)}^2.
\end{aligned}
\end{equation}
Thus, $\mathcal U_j$ is well defined and bounded on $L^2(b_p)$.

Let $f$ be a cylinder function and take $J=I_l$
containing $j$ and all coordinates on which $f$ depends.
With $S_J^{\setminus j}$ and $\nu_J$ as in
Lemma~\ref{lem:conditional-sections}, we set
\[
h(x)=\E_w[f(1,w)\mid S_J^{\setminus j}=x],
\qquad \nu_J(x)>0.
\]
By independence,
\begin{align*}
\E[B_{j,1}f\mathbf1_{\{S_J=x+\beta^j\}}]
&=p_1\nu_J(x)h(x),\\
\E[B_{j,0}\mathcal U_jf\mathbf1_{\{S_J=x\}}]
&=p_0\nu_J(x)h(x).
\end{align*}
Set
\[
\mathcal E_{J,j}(f)
=T_JB_{j,1}f
-\frac{p_1}{p_0}\xi_jT_JB_{j,0}\mathcal U_jf.
\]
By \eqref{eq:affinity-fourier-sum} and
$\xi_j\chi_x=\chi_{x+\beta^j}$, the Fourier coefficient
of $\mathcal E_{J,j}(f)$ at $x+\beta^j$ is
\begin{equation}\label{eq:affinity-flip-coefficient}
p_1\nu_J(x)h(x)
\left(
\frac{1}{\sqrt{a_J(x+\beta^j)}}
-\frac{1}{\sqrt{a_J(x)}}
\right),
\qquad \nu_J(x)>0.
\end{equation}
If $\nu_J(x)=0$, the Fourier coefficients of both terms
in $\mathcal E_{J,j}(f)$ at $x+\beta^j$ vanish.
For $\nu_J(x)>0$,
\[
a_J(x+e\beta^j)\ge p_e\nu_J(x)>0,
\qquad e=0,1.
\]
By \eqref{eq:orthogonality},
\eqref{eq:affinity-flip-coefficient} and
\eqref{eq:finite-digit-section},
\begin{equation}\label{eq:affinity-flip-error}
\begin{aligned}
\|\mathcal E_{J,j}(f)\|_{L^2(m)}^2
&=p_1^2\E_w\left[
|h(S_J^{\setminus j})|^2
|\sqrt{c_{J,1}}-\sqrt{c_{J,0}}|^2
\right]\\
&\le p_1^2\|f\|_\infty^2
\E_w|\sqrt{c_{J,1}}-\sqrt{c_{J,0}}|^2.
\end{aligned}
\end{equation}
Since $|\sqrt u-\sqrt v|^2\le|u-v|$ for $u,v\ge0$
and $c_0=c_1$ $\Prob_w$-a.s.,
\begin{align*}
\E_w|\sqrt{c_{J,1}}-\sqrt{c_{J,0}}|^2
\le\|c_{J,1}-c_{J,0}\|_{L^1(w)}\le\sum_{e=0}^1\|c_{J,e}-c_e\|_{L^2(w)}
\longrightarrow0
\qquad(l\to\infty),
\end{align*}
by \eqref{eq:cofinal-section-logs}.
Consequently, \eqref{eq:affinity-flip-error} gives
\[
\|\mathcal E_{J,j}(f)\|_{L^2(m)}\longrightarrow0.
\]

By \eqref{eq:affinity-cross-integral} and the
Cauchy--Schwarz inequality,
\begin{equation}\label{eq:affinity-flip-pairing-bound}
\begin{aligned}
\left|
\Lambda_J(B_{j,1}f,\phi)
-\frac{p_1}{p_0}
\Lambda_J(B_{j,0}\mathcal U_jf,\overline{\xi_j}\phi)
\right|
&=
\left|
\langle\mathcal E_{J,j}(f),T_J1\,\phi\rangle_{L^2(m)}
\right|\\
&\le
\|\mathcal E_{J,j}(f)\|_{L^2(m)}
\|\phi\|_\infty
\longrightarrow0.
\end{aligned}
\end{equation}
Taking $J=I_{l_k}$ in \eqref{eq:affinity-flip-pairing-bound}
and using \eqref{eq:affinity-cross-limit}, we obtain
\begin{align*}
\langle\mathcal RB_{j,1}f,\phi\rangle_{L^2(\eta)}
&=\frac{p_1}{p_0}
\langle\mathcal RB_{j,0}\mathcal U_jf,
\overline{\xi_j}\phi\rangle_{L^2(\eta)}\\
&=\frac{p_1}{p_0}
\langle\xi_j\mathcal RB_{j,0}\mathcal U_jf,
\phi\rangle_{L^2(\eta)}.
\end{align*}
By density of the trigonometric polynomials,
\eqref{eq:affinity-one-digit-flip} holds for cylinder
functions. Since $B_{j,e}$ is bounded, $|\xi_j|=1$,
and $\mathcal U_j$ is bounded by
\eqref{eq:digit-flip-boundedness},
\eqref{eq:affinity-one-digit-flip} extends to $L^2(b_p)$
by density.

The subsequence $I_{l_k}$ is independent of $j$.
Thus Lemma~\ref{lem:equal-normalized-sections} gives
\eqref{eq:affinity-one-digit-flip} for every $j\in\Z$
under its hypothesis, with the same operator $\mathcal R$.
\end{proof}

\section*{Concentration of the limiting measure at the identity}

\begin{lemma}\label{lem:unequal-weight-case}
Assume the hypotheses of Proposition~\ref{prop:limiting-affinity-law}
and that $p_0\ne p_1$.
If \eqref{eq:equal-normalized-sections} holds at site zero,
then $\eta=\delta_0$.
\end{lemma}

\begin{proof}
We set $r_e=PB_{0,e}1$ for $e=0,1$. Then
\[
0\le r_e\le1,\qquad
r_0+r_1=1\quad b_p\text{-a.s.},\qquad
\E r_e=p_e.
\]
By \eqref{eq:normalized-digit-sections} and
\eqref{eq:equal-normalized-sections}, with $c=c_0=c_1$,
\[
r_e(e,w)=p_ec(w),\qquad e=0,1,
\qquad \Prob_w\text{-a.s.}
\]
Moreover, Lemma~\ref{lem:conditional-sections} gives
\[
0<c\le\min\{p_0^{-1},p_1^{-1}\}
\qquad \Prob_w\text{-a.s.}
\]

Since $P$ is an orthogonal projection and $U_0$
is independent of $w$,
\[
\E r_e^2
=\E[B_{0,e}r_e]
=p_e\E_w r_e(e,w)
=p_e^2\E_w c.
\]
Consequently,
\begin{equation}\label{eq:unequal-projection-variance}
\operatorname{Var}(r_e)
=\E(r_e-p_e)^2
=p_e^2(\E_w c-1).
\end{equation}
Since $r_0+r_1=1$,
$\operatorname{Var}(r_0)=\operatorname{Var}(r_1)$.
By \eqref{eq:unequal-projection-variance},
\[
(p_0^2-p_1^2)(\E_w c-1)=0.
\]
Since $p_0^2-p_1^2=p_0-p_1\ne0$, we have $\E_w c=1$.
By \eqref{eq:unequal-projection-variance},
\begin{equation}\label{eq:unequal-constant-projections}
r_e=p_e\qquad b_p\text{-a.s.},\qquad e=0,1.
\end{equation}
Let $\mathcal R$ be as in Lemma~\ref{lem:contraction-digit-flip}.
By \eqref{eq:affinity-contraction-properties} and
\eqref{eq:unequal-constant-projections},
\begin{equation}\label{eq:unequal-constant-images}
\mathcal RB_{0,e}1
=\mathcal RPB_{0,e}1
=\mathcal Rr_e
=p_e\mathcal R1
=p_e.
\end{equation}
Taking $j=0$ and $f=1$ in \eqref{eq:affinity-one-digit-flip},
and using \eqref{eq:unequal-constant-images},
$\mathcal U_01=1$ and $\xi_0=\chi_1$, we obtain
\[
p_1=\frac{p_1}{p_0}\chi_1p_0=p_1\chi_1.
\]
Since $p_1>0$, we have $\chi_1=1$ $\eta$-a.s.
By $A_*\eta=\eta$ and \eqref{eq:dual-orientation},
\[
\chi_{\beta^k}
=\chi_1\circ A^k
=1\qquad\eta\text{-a.s.},
\qquad k=0,\ldots,d-1.
\]
Since $1,\beta,\ldots,\beta^{d-1}$ form a $\Z$-basis of $\Ord$,
\[
\eta(\{0\})
=\eta\left(
\bigcap_{k=0}^{d-1}
\{y\in Y:\chi_{\beta^k}(y)=1\}
\right)
=1.
\]
Hence, $\eta=\delta_0$.
\end{proof}

For $p_0=p_1$, the argument in Lemma~\ref{lem:unequal-weight-case}
no longer gives $PB_{0,e}1=p_e$.

\begin{lemma}\label{lem:overlap-positive-product}
Assume the hypotheses of Proposition~\ref{prop:limiting-affinity-law}
and that $p_0=p_1=1/2$.
Set $r_e=PB_{0,e}1$ for $e=0,1$, and $g=r_0r_1$.
Then $0\le g\le1/4$ and $\E g>0$.

If \eqref{eq:equal-normalized-sections} holds at site zero,
then $z=\mathcal Rg\in L^2(\eta)\subset L^1(\eta)$, where
$\mathcal R$ is as in Lemma~\ref{lem:contraction-digit-flip},
satisfies
\begin{equation}\label{eq:fair-positive-product}
z=\chi_1z,\qquad
\int_Y z\,d\eta=\E g>0.
\end{equation}
In particular, $z\ne0$ and $z=0$ $\eta$-a.e. on $Y\setminus E$,
where $E=\{y\in Y:\chi_1(y)=1\}$.
\end{lemma}

\begin{proof}
Since $0\le r_e\le1$ and $r_0+r_1=1$,
\[
0\le g=r_0r_1=r_1(1-r_1)\le\frac14
\qquad b_p\text{-a.s.}
\]
By Lemma~\ref{lem:endpoint-separation} and a translation of indices,
there exist a finite interval $K\ni0$ and
$u^{(0)},u^{(1)}\in\{0,1\}^K$ such that
\[
u_0^{(e)}=e,\qquad
\sum_{i\in K}\beta^iu_i^{(e)}=s,
\qquad e=0,1.
\]
We set
\[
C_e=\{(U_i)_{i\in K}=u^{(e)}\},
\qquad e=0,1.
\]
Then, $b_p(C_e)=2^{-|K|}$.
By independence of the digits inside and outside $K$,
\begin{equation}\label{eq:fair-common-fiber}
P_K\mathbf1_{C_e}
=\E[\mathbf1_{C_e}\mid S_K]
=\frac{2^{-|K|}}{a_K(s)}\mathbf1_{\{S_K=s\}}.
\end{equation}
Since $\mathcal F\subseteq\mathcal F_K$, the tower property
and \eqref{eq:fair-common-fiber} give
\[
h:=P\mathbf1_{C_0}
=PP_K\mathbf1_{C_0}
=PP_K\mathbf1_{C_1}
=P\mathbf1_{C_1},
\qquad \E h=2^{-|K|}.
\]
Moreover, $C_e\subseteq\{U_0=e\}$ implies
\begin{equation}\label{eq:fair-common-lower-bound}
0\le h\le PB_{0,e}1=r_e,\qquad e=0,1.
\end{equation}
By \eqref{eq:fair-common-lower-bound} and the
Cauchy--Schwarz inequality,
\begin{equation}\label{eq:fair-mixed-mass}
\E g\ge\E h^2\ge(\E h)^2=2^{-2|K|}>0.
\end{equation}

Since $r_0,r_1$ are bounded and $\mathcal F$-measurable,
\begin{equation}\label{eq:fair-product-projection}
PB_{0,e}r_{1-e}
=r_{1-e}PB_{0,e}1
=r_0r_1=g,\qquad e=0,1.
\end{equation}
We now assume that \eqref{eq:equal-normalized-sections}
holds at site zero.
Since $p_0=p_1$, \eqref{eq:normalized-digit-sections} gives
\begin{equation}\label{eq:fair-equal-digit-sections}
r_0(0,w)=r_1(1,w)\qquad\Prob_w\text{-a.s.}
\end{equation}
By $r_0+r_1=1$, \eqref{eq:fixed-digit-evaluation} and
\eqref{eq:fair-equal-digit-sections},
\begin{equation}\label{eq:fair-cross-digit-sections}
r_0(1,w)=1-r_1(1,w)
=1-r_0(0,w)=r_1(0,w)
\qquad\Prob_w\text{-a.s.}
\end{equation}
By \eqref{eq:fair-cross-digit-sections},
\begin{equation}\label{eq:fair-product-flip}
B_{0,0}\mathcal U_0r_0=B_{0,0}r_1.
\end{equation}

By \eqref{eq:affinity-contraction-properties},
\eqref{eq:fair-product-projection},
\eqref{eq:affinity-one-digit-flip} and
\eqref{eq:fair-product-flip},
\begin{align*}
z
=\mathcal Rg=\mathcal RB_{0,1}r_0=\chi_1\mathcal RB_{0,0}\mathcal U_0r_0=\chi_1\mathcal RB_{0,0}r_1=\chi_1\mathcal Rg
=\chi_1z.
\end{align*}
Since $\mathcal R$ is a contraction and $\eta$ is a probability
measure,
\[
\|z\|_{L^1(\eta)}
\le\|z\|_{L^2(\eta)}
\le\|g\|_{L^2(b_p)}
\le\frac14.
\]
By \eqref{eq:affinity-contraction-properties} and
\eqref{eq:fair-mixed-mass},
\[
\int_Yz\,d\eta=\E g>0.
\]
This proves \eqref{eq:fair-positive-product}.
In particular, $z\ne0$ and
\[
(1-\chi_1)z=0\qquad\eta\text{-a.s.},
\]
so $z=0$ $\eta$-a.e. on $Y\setminus E$.
\end{proof}

\begin{lemma}\label{lem:atoms-character-levels}
Assume the hypotheses of Proposition~\ref{prop:limiting-affinity-law}.
If \eqref{eq:equal-normalized-sections} holds at every
$j\in\Z$, then every atom of $\eta$ is at $0$.

Independently, if $\rho$ is a finite nonnegative nonatomic
Borel measure on $Y$ with $A_*\rho=\rho$, then
\begin{equation}\label{eq:nonatomic-character-cosets}
\rho\{y\in Y:\chi_s(y)=\omega\}=0,
\qquad s\in\Ord\setminus\{0\},\quad |\omega|=1.
\end{equation}
In particular, the nonatomic part of $\eta$ satisfies
\eqref{eq:nonatomic-character-cosets}.
\end{lemma}

\begin{proof}
Assume that \eqref{eq:equal-normalized-sections} holds
at every $j\in\Z$.
Let $y$ be an atom of $\eta$ with $\alpha=\eta(\{y\})>0$.
Let $\mathcal R$ be as in Lemma~\ref{lem:contraction-digit-flip}.
Evaluation at $y$ is well defined on $L^2(\eta)$.
By \eqref{eq:affinity-contraction-properties}, the linear
functional $L_y(f):=(\mathcal Rf)(y)$ satisfies
\begin{equation}\label{eq:atomic-evaluation-bound}
|L_y(f)|
\le\alpha^{-1/2}\|\mathcal Rf\|_{L^2(\eta)}
\le\alpha^{-1/2}\|f\|_{L^2(b_p)}.
\end{equation}

Taking $f=1$ in \eqref{eq:affinity-one-digit-flip} and
using \eqref{eq:affinity-contraction-properties},
we obtain
\begin{equation}\label{eq:atomic-digit-identity}
\mathcal RU_j
=\frac{p_1}{p_0}\xi_j(1-\mathcal RU_j),
\qquad j\in\Z.
\end{equation}
Evaluating \eqref{eq:atomic-digit-identity} at $y$ gives
\begin{equation}\label{eq:atomic-denominator}
(p_0+p_1\xi_j(y))(\mathcal RU_j)(y)
=p_1\xi_j(y).
\end{equation}

By independence, the functions
\[
e_j=\frac{U_j-p_1}{\sqrt{p_0p_1}},
\qquad j\ge0,
\]
form an orthonormal family in $L^2(b_p)$.
Substituting
$\mathcal RU_j=p_1+\sqrt{p_0p_1}\,\mathcal Re_j$
into \eqref{eq:atomic-denominator} gives
\begin{equation}\label{eq:atomic-centered-digit}
(p_0+p_1\xi_j(y))(\mathcal Re_j)(y)
=\sqrt{p_0p_1}\,(\xi_j(y)-1).
\end{equation}
By the Riesz representation theorem
\cite[Theorem~12.5]{Rudin1991}, Bessel's inequality and
\eqref{eq:atomic-evaluation-bound},
\begin{equation}\label{eq:atomic-bessel}
\sum_{j\ge0}|(\mathcal Re_j)(y)|^2
=\sum_{j\ge0}|L_y(e_j)|^2
\le\|L_y\|^2
\le\alpha^{-1}.
\end{equation}
Since $|p_0+p_1\xi_j(y)|\le1$,
\eqref{eq:atomic-centered-digit} and
\eqref{eq:atomic-bessel} give
\[
\sum_{j\ge0}|\xi_j(y)-1|^2
\le\frac{1}{p_0p_1}
\sum_{j\ge0}|(\mathcal Re_j)(y)|^2
\le\frac{1}{\alpha p_0p_1}.
\]
Consequently, $\xi_j(y)\to1$ as $j\to\infty$.

Since $A$ is invertible and $A_*\eta=\eta$,
\[
\eta(\{A^jy\})=\alpha,\qquad j\in\Z.
\]
Thus, the orbit of $y$ is finite, and $A^ty=y$
for some integer $t>0$.
By \eqref{eq:dual-orientation},
$\xi_j(y)=\chi_1(A^jy)$ is periodic in $j$.
Hence, $\xi_j(y)=1$ for every $j\ge0$.
Since $1,\beta,\ldots,\beta^{d-1}$ form a $\Z$-basis
of $\Ord$, we obtain $y=0$.

We now prove \eqref{eq:nonatomic-character-cosets}.
Suppose that
\[
\rho\{y\in Y:\chi_s(y)=\omega\}>0
\]
for some $s\in\Ord\setminus\{0\}$ and $|\omega|=1$.
Choose $s_1,\ldots,s_k\in\Ord$ linearly independent
over $\mathbb Q$
and $|\omega_i|=1$ such that
\[
D=\bigcap_{i=1}^k\{y\in Y:\chi_{s_i}(y)=\omega_i\},
\qquad \rho(D)>0,
\]
with $k$ maximal. Set
\[
V=\operatorname{span}_{\mathbb Q}\{s_1,\ldots,s_k\}.
\]
If $k=d$, there exists an integer $N>0$ such that
\[
N\beta^j=\sum_{i=1}^d n_{ji}s_i,\qquad
n_{ji}\in\Z,\quad 0\le j<d.
\]
Thus, for $y\in D$,
\begin{equation}\label{eq:nonatomic-character-powers}
\chi_{\beta^j}(y)^N
=\chi_{N\beta^j}(y)
=\prod_{i=1}^d\chi_{s_i}(y)^{n_{ji}}
=\prod_{i=1}^d\omega_i^{n_{ji}},
\qquad 0\le j<d.
\end{equation}
By \eqref{eq:nonatomic-character-powers},
$\#\chi_{\beta^j}(D)\le N$ for $0\le j<d$.
Since $1,\beta,\ldots,\beta^{d-1}$ form a $\Z$-basis of $\Ord$,
\[
\#D\le\prod_{j=0}^{d-1}\#\chi_{\beta^j}(D)
\le N^d<\infty.
\]
By nonatomicity, $\rho(D)=0$, a contradiction.
Thus, $1\le k<d$.

By Poincar\'e recurrence, there exists an integer $n>0$
such that
\[
\rho(D\cap A^{-n}D)>0.
\]
By \eqref{eq:dual-orientation},
\[
D\cap A^{-n}D
=
\bigcap_{i=1}^k
\{y\in Y:\chi_{s_i}(y)=\chi_{\beta^ns_i}(y)=\omega_i\}.
\]
By the maximality of $k$,
\[
\beta^ns_i\in V,\qquad i=1,\ldots,k,
\]
and hence $\beta^nV\subseteq V$.

By \cite[Lemma~2]{Smyth2015}, $\beta^n$ is a Salem number
of degree $d$. Since $\mathbb Q(\beta^n)\subseteq\mathbb Q(\beta)$
and
\[
[\mathbb Q(\beta^n):\mathbb Q]
=[\mathbb Q(\beta):\mathbb Q]=d,
\]
we have
\[
\mathbb Q(\beta^n)=\mathbb Q(\beta).
\]
As $s_1\ne0$ and $\beta^nV\subseteq V$,
\[
\mathbb Q(\beta)
=s_1\mathbb Q(\beta^n)
=\operatorname{span}_{\mathbb Q}
\{s_1\beta^{nj}:0\le j<d\}
\subseteq V,
\]
contradicting $\dim_{\mathbb Q}V=k<d$.
This proves \eqref{eq:nonatomic-character-cosets}.

Finally, set
\[
\mathcal S=\{y\in Y:\eta(\{y\})>0\}.
\]
Since $\eta$ is finite, $\mathcal S$ is at most countable.
By $A_*\eta=\eta$ and the invertibility of $A$,
\[
\eta(\{Ay\})
=(A_*\eta)(\{Ay\})
=\eta(\{y\}),
\qquad y\in Y.
\]
In particular, $A(\mathcal S)=\mathcal S$.
Let
\[
\eta_{\mathrm{at}}
=\sum_{y\in\mathcal S}\eta(\{y\})\delta_y,
\qquad
\rho=\eta-\eta_{\mathrm{at}}.
\]
Since $A_*\delta_y=\delta_{Ay}$, we have
\begin{align*}
A_*\eta_{\mathrm{at}}
=\sum_{y\in\mathcal S}\eta(\{y\})\delta_{Ay}=\sum_{y\in\mathcal S}\eta(\{Ay\})\delta_{Ay}=\eta_{\mathrm{at}}.
\end{align*}
Consequently,
\[
A_*\rho
=A_*\eta-A_*\eta_{\mathrm{at}}
=\eta-\eta_{\mathrm{at}}
=\rho.
\]
Since $\rho$ is a finite nonnegative nonatomic Borel
measure on $Y$, it satisfies
\eqref{eq:nonatomic-character-cosets}.
\end{proof}

\begin{proposition}\label{prop:fair-identity-concentration}
Assume the hypotheses of Proposition~\ref{prop:limiting-affinity-law}
and that $p_0=p_1=1/2$.
If \eqref{eq:equal-normalized-sections} holds at every $j\in\Z$,
then $\eta=\delta_0$.
\end{proposition}

\begin{proof}
Let $g,z,E$ be as in Lemma~\ref{lem:overlap-positive-product}.
By Lemma~\ref{lem:atoms-character-levels},
$
\eta(E\setminus\{0\})=0.
$
Since $z=0$ $\eta$-a.e. on $Y\setminus E$,
\eqref{eq:fair-positive-product} gives
\[
0<\E g=\int_Y z\,d\eta=\int_E z\,d\eta.
\]
Consequently,
\[
\alpha:=\eta(\{0\})=\eta(E)>0.
\]

We set $L(f)=(\mathcal Rf)(0)$ for $f\in L^2(b_p)$.
By \eqref{eq:atomic-evaluation-bound} and
\eqref{eq:affinity-contraction-properties},
\begin{equation}\label{eq:fair-atom-evaluation}
\begin{gathered}
|L(f)|
\le\alpha^{-1/2}\|\mathcal Rf\|_{L^2(\eta)}
\le\alpha^{-1/2}\|Pf\|_{L^2(b_p)}
\le\alpha^{-1/2}\|f\|_{L^2(b_p)},\qquad
L(1)=1.
\end{gathered}
\end{equation}

Fix $j\in\Z$. Let $f\in L^2(b_p)$ depend only on
$(U_i)_{i\ne j}$.
Then $\mathcal U_jf=f$.
Evaluating \eqref{eq:affinity-one-digit-flip} at $0$ and using
$p_0=p_1=1/2$, $\xi_j(0)=1$ and
$B_{j,0}+B_{j,1}=\mathrm{Id}$, we obtain
\[
L(B_{j,1}f)=L(B_{j,0}f),
\qquad
L(B_{j,0}f)+L(B_{j,1}f)=L(f).
\]
Consequently,
\begin{equation}\label{eq:fair-atom-digit}
L(B_{j,e}f)=p_eL(f),\qquad e=0,1.
\end{equation}

For distinct $j_1,\ldots,j_k\in\Z$ and
$e_1,\ldots,e_k\in\{0,1\}$, successive applications of
\eqref{eq:fair-atom-digit} and $L(1)=1$ give
\begin{equation}\label{eq:fair-atom-cylinder}
\begin{aligned}
L(B_{j_1,e_1}\cdots B_{j_k,e_k}1)
=\prod_{i=1}^k p_{e_i}=2^{-k}
=\E[B_{j_1,e_1}\cdots B_{j_k,e_k}1].
\end{aligned}
\end{equation}
By \eqref{eq:fair-atom-cylinder} and \eqref{eq:fair-atom-evaluation},
together with linearity and the density of cylinder functions
in $L^2(b_p)$, we obtain
\[
L(f)=\E f,\qquad f\in L^2(b_p).
\]
In particular,
\begin{equation}\label{eq:fair-atom-product-value}
z(0)=L(g)=\E g.
\end{equation}
By \eqref{eq:fair-positive-product},
\eqref{eq:fair-atom-product-value} and
$\eta(E\setminus\{0\})=0$,
\[
\E g=\int_E z\,d\eta
=\alpha z(0)=\alpha\E g.
\]
Since $\E g>0$, we obtain $\alpha=1$.
Hence, $\eta=\delta_0$.
\end{proof}

\section*{Entropy recovery and rigidity}

\begin{proposition}\label{prop:interior-entropy-recovery}
Assume the hypotheses of Lemma~\ref{lem:equal-normalized-sections}.
For $v\in\Ord$, we write $\tau_v a(x)=a(x-v)$ and set
\[
\operatorname{TV}(a,a')=\tfrac12\|a-a'\|_{\ell^1(\Ord)},
\qquad
d_{n,j}=\operatorname{TV}(a_{n,p},\tau_{\beta^j}a_{n,p}),
\quad j\in I_n^+.
\]
Then, $b_{I_l}(1)\uparrow1$ as $l\to\infty$, and for every
integer $l\ge0$ and $j,n-1-j\ge l$,
\begin{equation}\label{eq:interior-tv}
d_{n,j}^2
\le 1-b_{I_n^+-j}(1)^2
\le 2(1-b_{I_n^+-j}(1))
\le 2(1-b_{I_l}(1)).
\end{equation}
In particular,
\[
\sum_{j=0}^{n-1}d_{n,j}=o(n)
\qquad(n\to\infty),
\qquad
h_1(p)=\log\beta.
\]
\end{proposition}

\begin{proof}
By Lemma~\ref{lem:equal-normalized-sections},
\eqref{eq:equal-normalized-sections} holds at every
$j\in\Z$. Applying Lemma~\ref{lem:unequal-weight-case}
if $p_0\ne p_1$ and
Proposition~\ref{prop:fair-identity-concentration}
if $p_0=p_1$, we obtain $\eta=\delta_0$.
By Proposition~\ref{prop:limiting-affinity-law},
\[
b(1)=1,
\qquad b_{I_l}(1)\uparrow1.
\]

We fix $j\in I_n^+$ and set $J=I_n^+-j$.
Since $\beta$ is a unit, multiplication by $\beta^{-j}$
is a bijection of $\Ord$. Since
$\beta^{-j}S_n\overset{d}{=}S_J$, we have
\begin{equation}\label{eq:shifted-digit-law}
a_J(x)=a_{n,p}(\beta^jx),\qquad x\in\Ord.
\end{equation}
By a change of variables and \eqref{eq:shifted-digit-law},
\begin{equation}\label{eq:shifted-digit-tv}
\begin{aligned}
d_{n,j}
&=\frac12\sum_{u\in\Ord}
|a_{n,p}(u)-a_{n,p}(u-\beta^j)|\\
&=\frac12\sum_{x\in\Ord}
|a_{n,p}(\beta^jx)-a_{n,p}(\beta^j(x-1))|\\
&=\frac12\sum_{x\in\Ord}
|a_J(x)-a_J(x-1)|\\
&=\operatorname{TV}(a_J,\tau_1a_J).
\end{aligned}
\end{equation}
By \eqref{eq:shifted-digit-tv},
\eqref{eq:translation-affinity} and Cauchy--Schwarz,
\begin{equation}\label{eq:tv-affinity-bound}
\begin{aligned}
d_{n,j}
&=\frac12\sum_{x\in\Ord}
\left|\sqrt{a_J(x)}-\sqrt{a_J(x-1)}\right|
\left(\sqrt{a_J(x)}+\sqrt{a_J(x-1)}\right)\\
&\le\frac12\sqrt{2-2b_J(1)}\sqrt{2+2b_J(1)}
=\sqrt{1-b_J(1)^2}.
\end{aligned}
\end{equation}
Since $0\le b_J(1)\le1$ and
\[
j,n-1-j\ge l
\quad\Longrightarrow\quad
J\supseteq I_l,
\]
\eqref{eq:tv-affinity-bound} and monotonicity in
Proposition~\ref{prop:limiting-affinity-law}
give \eqref{eq:interior-tv}.

As $d_{n,j}\le1$ and at most $2l$ indices satisfy
$j<l$ or $n-1-j<l$, \eqref{eq:interior-tv} gives
\begin{equation}\label{eq:aggregate-interior-tv}
\frac1n\sum_{j=0}^{n-1}d_{n,j}
\le\sqrt{2(1-b_{I_l}(1))}+\frac{2l}{n}.
\end{equation}
Letting first $n\to\infty$ and then $l\to\infty$, we obtain
\[
\sum_{j=0}^{n-1}d_{n,j}=o(n).
\]
We next estimate the entropy increment caused by adding
an independent digit.
Let $a$ be a finitely supported probability mass function
on $\Ord$ and $M\ge2$ an integer.
Let $X$ and $V$ be independent random variables.
We assume that $X$ has law $a$ and that $V$ is uniform on
$\{0,\ldots,M-1\}$.
For $s\in\Ord$, we set
\[
a^{(i)}=\tau_{is}a,\qquad
c(x)=\min_{0\le i<M}a^{(i)}(x),\qquad
C=\sum_{x\in\Ord}c(x).
\]
For each $x\in\Ord$, we choose $0\le k<M$ such that
$c(x)=a^{(k)}(x)$. Then
\begin{equation}\label{eq:common-digit-telescoping}
\begin{aligned}
a^{(0)}(x)-c(x)
&=\sum_{i=0}^{k-1}(a^{(i)}(x)-a^{(i+1)}(x))\\
&\le\sum_{i=0}^{M-2}
(a^{(i)}(x)-a^{(i+1)}(x))_+.
\end{aligned}
\end{equation}
By \eqref{eq:common-digit-telescoping}
and translation invariance of total variation,
\begin{equation}\label{eq:common-digit-mass}
\begin{aligned}
1-C
&=\sum_{x\in\Ord}(a^{(0)}(x)-c(x))\\
&\le\sum_{i=0}^{M-2}\sum_{x\in\Ord}
(a^{(i)}(x)-a^{(i+1)}(x))_+\\
&=\sum_{i=0}^{M-2}
\operatorname{TV}(a^{(i)},a^{(i+1)})\\
&=(M-1)\operatorname{TV}(a,\tau_sa).
\end{aligned}
\end{equation}

Let $B$ be a Bernoulli variable independent of $V$ with
$\mathbb P(B=0)=C$, and let $W$ have conditional laws
\[
\mathcal L(W\mid V=i,B=0)=\frac{c}{C},
\qquad
\mathcal L(W\mid V=i,B=1)=\frac{a^{(i)}-c}{1-C},
\]
where each conditional law is specified only when its
denominator is positive.
Then,
\[
\mathcal L(W\mid V=i)
=c+(a^{(i)}-c)
=a^{(i)}
=\mathcal L(X+sV\mid V=i).
\]
Hence, $(V,W)\overset{d}{=}(V,X+sV)$.
If $C>0$, then $V$ and $W$ are independent given $B=0$,
so $I(V;W\mid B=0)=0$.
If $C<1$, the independence of $V$ and $B$ gives
\[
I(V;W\mid B=1)\le H_1(V\mid B=1)=\log M.
\]
Since $I(V;B)=0$, the chain rule gives
\begin{equation}\label{eq:common-mass-information-bound}
\begin{aligned}
I(V;X+sV)
=I(V;W)\le I(V;W,B)=I(V;W\mid B)\le(1-C)\log M.
\end{aligned}
\end{equation}
By \eqref{eq:common-mass-information-bound}
and \eqref{eq:common-digit-mass},
\begin{equation}\label{eq:independent-digit-cost}
I(V;X+sV)
\le(M-1)\log M\,\operatorname{TV}(a,\tau_sa).
\end{equation}

We fix an integer $k>0$ such that
$M=\lfloor\beta^k\rfloor\ge2$, and set
\[
m=\lfloor n/k\rfloor,\qquad
Z=\sum_{i=0}^{m-1}\beta^{ki}V_i,
\]
where $V_0,\ldots,V_{m-1}$ are mutually independent,
uniform on $\{0,\ldots,M-1\}$ and independent of $S_n$.
For distinct words $v,v'\in\{0,\ldots,M-1\}^m$,
we set $t=\max\{i:v_i\ne v'_i\}$.
Since $M\le\beta^k$,
\begin{align*}
\left|\sum_{i=0}^{m-1}\beta^{ki}(v_i-v'_i)\right|
&\ge\beta^{kt}-(M-1)\sum_{i=0}^{t-1}\beta^{ki}\\
&=\beta^{kt}-(M-1)\frac{\beta^{kt}-1}{\beta^k-1}\\
&\ge1.
\end{align*}
Thus, the map $v\mapsto\sum_{i=0}^{m-1}\beta^{ki}v_i$
is injective, and $Z$ is uniform on a set of $M^m$ points.
Hence $H_1(Z)=m\log M$.

For $0\le i\le m$, we set
\[
A_i=\sum_{h=0}^{i-1}\beta^{kh}V_h,\qquad
X_i=S_n+A_i.
\]
For $0\le i<m$, we have
\[
X_{i+1}=X_i+\beta^{ki}V_i,
\qquad
H_1(X_{i+1}\mid V_i)=H_1(X_i),
\]
since $V_i$ is independent of $X_i$.
Since $A_i$ is independent of $(V_i,S_n+\beta^{ki}V_i)$,
we have the Markov chain
\[
V_i\longrightarrow S_n+\beta^{ki}V_i
\longrightarrow S_n+\beta^{ki}V_i+A_i.
\]
By the data-processing inequality and
\eqref{eq:independent-digit-cost},
\begin{equation}\label{eq:entropy-increment-bound}
\begin{aligned}
H_1(X_{i+1})-H_1(X_i)
&=I(V_i;X_i+\beta^{ki}V_i)\\
&\le I(V_i;S_n+\beta^{ki}V_i)\\
&\le(M-1)\log M\,d_{n,ki}.
\end{aligned}
\end{equation}
Summing \eqref{eq:entropy-increment-bound} over $0\le i<m$
and using
\[
H_1(S_n+Z)\ge H_1(S_n+Z\mid S_n)=H_1(Z),
\]
we obtain
\begin{equation}\label{eq:entropy-recovery-sandwich}
\begin{aligned}
m\log M
=H_1(Z)\le H_1(S_n+Z)\le H_{1,p}(n)
+(M-1)\log M\sum_{i=0}^{m-1}d_{n,ki}.
\end{aligned}
\end{equation}
By \eqref{eq:aggregate-interior-tv},
\begin{equation}\label{eq:subsampled-interior-tv}
\sum_{i=0}^{m-1}d_{n,ki}
\le\sum_{j=0}^{n-1}d_{n,j}=o(n).
\end{equation}
Dividing \eqref{eq:entropy-recovery-sandwich} by $n$
and using \eqref{eq:subsampled-interior-tv},
we let $n\to\infty$ with $k$ fixed to obtain
\[
h_1(p)\ge\frac1k\log\lfloor\beta^k\rfloor.
\]
Letting $k\to\infty$ gives $h_1(p)\ge\log\beta$.
Together with \eqref{eq:positive-rates}, this yields
$h_1(p)=\log\beta$.
\end{proof}

By Proposition~\ref{prop:interior-entropy-recovery},
\eqref{eq:section-small-covariance-hypothesis} implies
$h_1(p)=\log\beta$.
We will use Proposition~\ref{prop:interior-entropy-recovery}
again in Chapter~\ref{ch:fluctuations}.

By Lemma~\ref{lem:equal-slopes}, for $1\le s<q\le\infty$,
\[
h_s(p)=h_q(p)
\quad\Longrightarrow\quad
h_s(p)=h_q(p)=h_1(p).
\]
\begin{theorem}\label{thm:rigidity-all-orders}
Let $\beta\in(1,2)$ be a Salem number and $0<p<1$.
We write $D_u=D_u(\nu_{\beta,p})$ as in
Theorem~\ref{thm:dimension-formulas}.
For every $1\le s<q\le\infty$, exactly one of the
following holds:
\[
D_q=D_s=1
\qquad\text{or}\qquad
0<D_q<D_s\le1.
\]
\end{theorem}

\begin{proof}
By \eqref{eq:positive-rates} and
\eqref{eq:dimension-dictionary},
\[
0<D_q\le D_s\le1.
\]
Suppose that $D_s=D_q$.
By \eqref{eq:dimension-dictionary} and
Lemma~\ref{lem:equal-slopes},
\[
h_u(p)=h_1(p),\qquad 1\le u\le q.
\]
In particular, for $v=\min\{q,2\}\in(1,\infty)$,
we have $h_v(p)=h_1(p)$.

By Lemma~\ref{lem:equality-small-covariances},
\eqref{eq:section-small-covariance-hypothesis} holds.
Hence, Proposition~\ref{prop:interior-entropy-recovery}
gives $h_1(p)=\log\beta$.
By \eqref{eq:dimension-dictionary},
\[
D_s=D_q=\frac{h_1(p)}{\log\beta}=1.
\]
\end{proof}

Theorem~\ref{thm:rigidity-all-orders} does not assert that
$D_1=1$ implies $D_q=1$ for every $q>1$.

\section*{Strict and uniform dimension comparisons}
By Proposition~\ref{prop:pressure}, $\ppr(p)>0$ if and
only if $D_2<1$.
For $0<p<1$, Theorem~\ref{thm:rigidity-all-orders}
then gives $D_2<D_1$.

\begin{corollary}\label{cor:strict-collision-comparison}
Let $\beta\in(1,2)$ be a Salem number and $0<p<1$.
We write $D_q=D_q(\nu_{\beta,p})$ and use
$Q_n$, $\ppr$ and $\gap$ from
Proposition~\ref{prop:pressure}.
The following conditions are equivalent:
\[
\begin{gathered}
D_2<1,\qquad \ppr(p)>0,\qquad
\beta^nQ_n(p)>1\ \text{for some integer }n\ge1,\\
D_2<D_1,\qquad \gap(p)>0.
\end{gathered}
\]
In particular, these conditions hold if $D_1<1$.
Moreover,
\begin{align*}
D_2<1
&\quad\Longrightarrow\quad 0<D_q<D_s\le1
\qquad(1\le s<q\le\infty,\ q\ge2),\\
D_1<1
&\quad\Longrightarrow\quad 0<D_q<D_s<1
\qquad(1\le s<q\le\infty),\\
D_2=1
&\quad\Longrightarrow\quad D_u=1
\qquad(1\le u\le2).
\end{align*}
\end{corollary}

\begin{proof}
By Proposition~\ref{prop:pressure} and
\eqref{eq:dimension-dictionary},
\[
\ppr(p)=(1-D_2)\log\beta,\qquad
\gap(p)=(D_1-D_2)\log\beta.
\]
Thus, Proposition~\ref{prop:pressure} gives
\[
D_2<1
\quad\Longleftrightarrow\quad \ppr(p)>0
\quad\Longleftrightarrow\quad
\beta^nQ_n(p)>1\ \text{for some }n\ge1.
\]
By Theorem~\ref{thm:rigidity-all-orders} with
$s=1$ and $q=2$,
\[
D_2<1
\quad\Longleftrightarrow\quad D_2<D_1
\quad\Longleftrightarrow\quad \gap(p)>0.
\]
Since $D_2\le D_1$, these conditions hold if $D_1<1$.

By Theorem~\ref{thm:rigidity-all-orders}, for
$1\le s<q\le\infty$,
\[
D_q<1\quad\Longrightarrow\quad 0<D_q<D_s\le1.
\]
By monotonicity, if $D_2<1$, then $D_q\le D_2<1$
for every $q\ge2$.
If $D_1<1$, then $D_q\le D_s\le D_1<1$
for every $1\le s<q\le\infty$.

Finally, if $D_2=1$, then
\[
1=D_2\le D_u\le D_1\le1
\qquad(1\le u\le2).
\]
Hence, $D_u=1$ for every $u\in[1,2]$.
\end{proof}

By \eqref{eq:pressure-decomposition} and
Corollary~\ref{cor:strict-collision-comparison},
for $0<p<1$,
\[
\ppr(p)>0
\quad\Longrightarrow\quad
0\le\ssr(p)<\ppr(p).
\]
If $\ppr(p)>0$, then $D_2<1$. By continuity in $q$,
we have $D_q<1$ for $q<2$ sufficiently close to $2$.
The argument above does not show that $\ssr(p)>0$
or that $D_q<1$ for every $1<q<2$.

At $p=0,1$, we have
\[
\ppr(p)=\log\beta,\qquad \gap(p)=0,\qquad
D_q=0\quad(1\le q\le\infty).
\]

For fixed $1\le s<q\le\infty$, the inequality
$h_q(p)<h_s(p)$ for every $0<p<1$ does not by itself give
\[
\sup_{0<p<1}\frac{h_q(p)}{h_s(p)}<1.
\]
Since $h_s(p),h_q(p)\to0$ as $p\to0,1$,
we use \eqref{eq:rare-rate} to estimate
$\frac{h_q(p)}{h_s(p)}$ as $p\to0,1$.

\begin{theorem}\label{thm:fixed-pair-comparison}
Let $\beta\in(1,2)$ be a Salem number and
$1\le s<q\le\infty$ fixed.
We write $D_u(p)=D_u(\nu_{\beta,p})$.
The following conditions are equivalent:
\begin{align*}
&\exists n\ge1:\quad
\max_{0\le p\le1}H_{q,p}(n)<n\log\beta,\\
&\max_{0\le p\le1}h_q(p)<\log\beta,\\
&\sup_{0<p<1}\frac{D_q(p)}{D_s(p)}<1.
\end{align*}
\end{theorem}

\begin{proof}
Since $H_{q,p}(n)$ and $h_q(p)$ are continuous in $p$,
the maxima in the first two conditions exist.
By \eqref{eq:finite-entropy-error},
\[
\max_{0\le p\le1}h_q(p)
\le\frac1n\max_{0\le p\le1}H_{q,p}(n)
\le\max_{0\le p\le1}h_q(p)+\frac{\log K(n)}n.
\]
Since $\log K(n)/n\to0$ as $n\to\infty$,
the first two conditions are equivalent.

Suppose that
\[
\max_{0\le p\le1}h_q(p)<\log\beta.
\]
By \eqref{eq:positive-rates} and
\eqref{eq:dimension-dictionary},
\[
\frac{D_q(p)}{D_s(p)}=\frac{h_q(p)}{h_s(p)}
\qquad(0<p<1).
\]
Since $D_q(p)<1$,
Theorem~\ref{thm:rigidity-all-orders} gives
\[
\frac{h_q(p)}{h_s(p)}<1
\qquad(0<p<1).
\]
By \eqref{eq:rare-rate} and
$H(p)\sim t\log(1/t)$ as $t=\min\{p,1-p\}\downarrow0$,
\[
\frac{h_q(p)}{h_s(p)}
\sim
\begin{cases}
\dfrac{c_q}{\log(1/t)},&s=1,\\[4pt]
\dfrac{c_q}{c_s},&1<s<q\le\infty.
\end{cases}
\]
Consequently,
\[
\lim_{p\downarrow0}\frac{h_q(p)}{h_s(p)}
=\lim_{p\uparrow1}\frac{h_q(p)}{h_s(p)}
=
\begin{cases}
0,&s=1,\\
c_q/c_s,&1<s<q\le\infty.
\end{cases}
\]
Since $c_q<c_s$ for $1<s<q\le\infty$,
both limits are strictly less than one.
The function $h_q/h_s$ is continuous and strictly
less than one on $(0,1)$.
By assigning the above limits at $p=0,1$,
we obtain a continuous function on $[0,1]$
whose maximum is strictly less than one.
Hence
\[
\sup_{0<p<1}\frac{D_q(p)}{D_s(p)}
=\sup_{0<p<1}\frac{h_q(p)}{h_s(p)}<1.
\]
Conversely, suppose that
\[
\sup_{0<p<1}\frac{D_q(p)}{D_s(p)}<1.
\]
By \eqref{eq:dimension-dictionary},
\eqref{eq:positive-rates} and $h_q(0)=h_q(1)=0$,
\[
\max_{0\le p\le1}h_q(p)
\le\log\beta\sup_{0<p<1}\frac{D_q(p)}{D_s(p)}
<\log\beta.
\]
\end{proof}
By \eqref{eq:positive-rates} and
\eqref{eq:relative-entropy-error}, for $n\ge1$ and $0<p<1$,
\[
\frac{n}{n+k_n}\frac{H_{q,p}(n)}{H_{s,p}(n)}
\le\frac{h_q(p)}{h_s(p)}
\le\frac{n+k_n}{n}\frac{H_{q,p}(n)}{H_{s,p}(n)},
\]
where $k_n/n\to0$ as $n\to\infty$.

For $q=2$, Proposition~\ref{prop:haar-product} gives
\[
\max_{0\le p\le1}H_{2,p}(n)
=H_{2,1/2}(n)=-\log Q_n(1/2).
\]
The upper bound in Theorem~\ref{thm:fixed-pair-comparison}
may depend on $s$ and $q$.

\clearpage
\chapter{Fluctuations and the derivative at order one}\label{ch:fluctuations}

For $0<p<1$, we fix $f$ and an interval $[-a,b]$
as in \eqref{eq:exterior-test}--\eqref{eq:exterior-test-windows},
and recall that
\[
L=a+b+1,\qquad m_n=\lfloor n/L\rfloor,\qquad
\mathcal T_n=\sum_{k=0}^{m_n-1}z_{j_k}.
\]
By Lemma~\ref{lem:equality-small-covariances},
for every fixed $1<v<\infty$,
\[
h_v(p)=h_1(p)
\quad\Longrightarrow\quad
\E[F_n\mathcal T_n]=o(n).
\]
By \eqref{eq:exterior-test}--\eqref{eq:exterior-test-windows},
the $z_{j_k}$ are independent, with
\[
z_{j_k}\law z,\qquad
\E z=0,\qquad
\E z^2=(p_0^{-1}+p_1^{-1})\E_w f^2<\infty.
\]
Hence,
\[
\E\mathcal T_n=0,\qquad
\|\mathcal T_n\|_2^2
=\sum_{k=0}^{m_n-1}\E z_{j_k}^2
=m_n\E z^2=O_{p,f,L}(n).
\]
As in \eqref{eq:log-endpoint-mass}, we write
$G_n=F_n-\E F_n$.
Since $\E\mathcal T_n=0$, we have
\[
\begin{aligned}
\E[F_n\mathcal T_n]
&=\E[G_n\mathcal T_n]
+\E F_n\,\E\mathcal T_n\\
&=\E[G_n\mathcal T_n].
\end{aligned}
\]
If $\operatorname{Var}(F_n)=o(n)$, then
\[
\|G_n\|_2
=\sqrt{\operatorname{Var}(F_n)}
=o(\sqrt n).
\]
By Cauchy--Schwarz,
\[
|\E[F_n\mathcal T_n]|
=|\E[G_n\mathcal T_n]|
\le\|G_n\|_2\|\mathcal T_n\|_2
=o(n).
\]
Thus, \eqref{eq:section-small-covariance-hypothesis}
holds for every fixed $f$ and interval $[-a,b]$.
Proposition~\ref{prop:interior-entropy-recovery} therefore gives
\[
\operatorname{Var}(F_n)=o(n)
\quad\Longrightarrow\quad
h_1(p)=\log\beta.
\]
We shall also prove that $h_1(p)=\log\beta$
implies $\operatorname{Var}(F_n)=o(n)$.

Throughout this chapter, $\beta\in(1,2)$ is a fixed Salem number.
Unless otherwise specified, $p\in[0,1]$.
Recall from \eqref{eq:log-endpoint-mass} that
$F_n=\log a_{n,p}(S_n)$.
For every $p\in[0,1]$,
\begin{equation}\label{eq:positive-endpoint-mass}
\Prob(a_{n,p}(S_n)>0)
=\sum_{\substack{x\in\A_n\\a_{n,p}(x)>0}}
a_{n,p}(x)=1.
\end{equation}
At $p=0,1$, we have
\[
a_{n,p}(S_n)=1,\qquad F_n=0
\qquad\text{almost surely}.
\]
We first prove that the limit
\[
\sigma^2(p)=\lim_{n\to\infty}
\frac{\operatorname{Var}(F_n)}{n}
\]
exists uniformly in $p\in[0,1]$.
We then show that
\[
\lim_{t\downarrow0}
\frac{h_{1+t}(p)-h_1(p)}{t}
=-\frac{\sigma^2(p)}{2},
\]
also uniformly in $p\in[0,1]$.

\newpage

\section*{Convergence of the variance per digit}

\begin{lemma}\label{lem:join-tail}
For integers $a,b\ge1$, set $k=\min(a,b)$ and
\[
S'_b=\sum_{j=0}^{b-1}U_{a+j}\beta^j,\qquad
F'_b=\log a_{b,p}(S'_b).
\]
Then $F_a$ and $F'_b$ are independent, $F'_b\law F_b$,
and almost surely,
\begin{equation}\label{eq:join-information}
F_{a+b}=F_a+F'_b+R,\qquad
R=-\log\frac{a_{a,p}(S_a)a_{b,p}(S'_b)}
{a_{a+b,p}(S_{a+b})}\ge0.
\end{equation}
With $K(k)$ as in \eqref{eq:split-bound},
uniformly for $p\in[0,1]$ and $x\ge0$,
\begin{equation}\label{eq:join-tail}
\Prob\{R>\log K(k)+x\}\le e^{-x},
\qquad
\|R\|_2\le\log K(k)+\sqrt2.
\end{equation}
Moreover,
\[
\Prob\{-F_1>\log2+x\}\le e^{-x},
\qquad
\|F_1\|_2\le\log2+\sqrt2.
\]
\end{lemma}

\begin{proof}
By independence of the digits, $S_a$ and $S'_b$
are independent, and $S'_b\law S_b$.
Recall that
\[
S_{a+b}=S_a+\beta^a S'_b.
\]
For $a_{a+b,p}(t)>0$, we have
\[
\begin{aligned}
\pi_t(u,v)
:=\Prob(S_a=u,\ S'_b=v\mid S_{a+b}=t)
=\frac{a_{a,p}(u)a_{b,p}(v)}{a_{a+b,p}(t)}
\mathbf1_{\{u+\beta^a v=t\}}.
\end{aligned}
\]
By \eqref{eq:positive-endpoint-mass} and $S'_b\law S_b$,
we have $0<\pi_{S_{a+b}}(S_a,S'_b)\le1$ almost surely.
Hence,
\[
0\le R=-\log\pi_{S_{a+b}}(S_a,S'_b)
=F_{a+b}-F_a-F'_b,
\]
which gives \eqref{eq:join-information}.

By Lemma~\ref{lem:endpoint-split},
\[
\E[e^R\mid S_{a+b}=t]
=\sum_{\pi_t(u,v)>0}
\frac{\pi_t(u,v)}{\pi_t(u,v)}
=\#\operatorname{supp}\pi_t
\le K(k).
\]
Taking expectations,  we obtain
\begin{equation}\label{eq:join-exponential-moment}
\E e^R=\E\big[\E(e^R\mid S_{a+b})\big]\le K(k).
\end{equation}
Since $S_1=U_0$,
\begin{equation}\label{eq:one-digit-exponential-moment}
\E e^{-F_1}
=\sum_{\substack{e\in\{0,1\}\\a_{1,p}(e)>0}}
\frac{a_{1,p}(e)}{a_{1,p}(e)}
\le2.
\end{equation}

For $(Z,M)=(R,K(k))$ or $(-F_1,2)$,
we have $Z\ge0$ and $\E e^Z\le M$.
By Markov's inequality,
\[
\Prob\{Z>\log M+x\}
\le\frac{\E e^Z}{Me^x}
\le e^{-x}
\qquad(x\ge0).
\]
By Tonelli's theorem,
\[
\begin{aligned}
\|(Z-\log M)_+\|_2^2
=2\int_0^\infty x\Prob\{Z>\log M+x\}\,dx\le2\int_0^\infty xe^{-x}\,dx=2.
\end{aligned}
\]
Since $0\le Z\le\log M+(Z-\log M)_+$,
Minkowski's inequality gives
\[
\|Z\|_2
\le\log M+\|(Z-\log M)_+\|_2
\le\log M+\sqrt2.
\qedhere
\]
\end{proof}

For a finitely supported real random variable $Y$,
put $\rho_Y=\operatorname{Law}(Y)$.
Kittle and Kogler~\cite[(1.2)--(1.3)]{KKExact}
define the variance energy
\[
\mathcal E(Y)
=4\int_0^\infty\frac{1}{s^4}
\int_\R
\inf_{c\in\R}
\int_{[x,x+s)}(y-c)^2\,d\rho_Y(y)\,dx\,ds.
\]
By \eqref{eq:join-information} and
Kittle and Kogler~\cite[Theorem~1.3]{KKExact}
applied to the independent random variables
$S_a$ and $\beta^aS'_b$,
\[
\begin{aligned}
\E R
&=H_{1,p}(a)+H_{1,p}(b)-H_{1,p}(a+b)\\
&\le60\bigl(
\mathcal E(S_a)+\mathcal E(\beta^aS'_b)
\bigr).
\end{aligned}
\]
This bounds the mean of the joining error $R$.
The proof of Proposition~\ref{prop:uniform-standard-deviation}
uses the $L^2$ estimate of Lemma~\ref{lem:join-tail},
\[
\|R\|_2\le\log K(k)+\sqrt2,
\qquad k=\min\{a,b\}.
\]

We adapt the argument of Eberhard and Varj\'u~
\cite[Lemma~2.2]{EberhardVarju2021}.
For $0<p<1$ and $0\le j<n$, set
\[
Y_j=S_n-\beta^jU_j,\qquad
g_j(y)=\Prob(Y_j=y).
\]
For $u\in\{0,1\}$ and $a_{n,p}(s)>0$, put
\[
q_j(u,s)=\Prob(U_j=u\mid S_n=s).
\]
With $p_0=1-p$ and $p_1=p$, set
\[
A_j=-\log p_{U_j},\qquad
B_j=-\log q_j(U_j,S_n).
\]
By Bayes' formula,
\[
F_n-\log g_j(Y_j)=B_j-A_j.
\]
Since $A_j,B_j\ge0$ and
$\max_{0<x\le1}x(\log x)^2=4e^{-2}$,
\[
\E(B_j-A_j)^2
\le\E A_j^2+\E B_j^2\le16e^{-2}.
\]
By the conditional-variance form of the Efron--Stein
inequality,
\[
\operatorname{Var}(F_n)
\le\sum_{j=0}^{n-1}
\E(F_n-\log g_j(Y_j))^2
\le16e^{-2}n.
\]
The same bound holds for $p=0,1$, since $F_n=0$
almost surely.

\begin{proposition}\label{prop:uniform-standard-deviation}
Let $d$ be the degree of $\beta$. With $G_n$ as in
\eqref{eq:log-endpoint-mass}, set
\begin{equation}\label{eq:standard-deviation-definition}
\sigma_n(p)=\frac{\|G_n\|_2}{\sqrt n}
=\sqrt{\frac{\operatorname{Var}(F_n)}n}.
\end{equation}
Then, $\sigma_n$ converges uniformly on $[0,1]$ to a
continuous nonnegative function $\sigma$, with
$\sigma(0)=\sigma(1)=0$, and
$\operatorname{Var}(F_n)/n\to\sigma^2$ uniformly.
For all $m,n\ge1$ and $p\in[0,1]$,
\begin{equation}\label{eq:variance-product-length}
|\sigma_{mn}(p)-\sigma_n(p)|
\le C_\beta\frac{\log(2n)}{\sqrt n}.
\end{equation}
More precisely, with $K$ as in \eqref{eq:split-bound},
\begin{equation}\label{eq:variance-remainder}
\begin{split}
|\sigma_n(p)-\sigma(p)|
&\le\sum_{j\ge0}
\frac{\log K(2^jn)+\sqrt2}{\sqrt{2^{j+1}n}}
\le \mathfrak{e}_n,\\
\mathfrak{e}_n&=\frac1{\sqrt n}
\left[\frac{\log K(n)+\sqrt2}{\sqrt2-1}
+\frac{(d-2)\log2}{(\sqrt2-1)^2}\right].
\end{split}
\end{equation}
In particular, $\mathfrak{e}_n\ll_\beta\log(2n)/\sqrt n$.
\end{proposition}

\begin{proof}
We write $\sigma_n=\sigma_n(p)$.
By \eqref{eq:join-information},
\begin{equation}\label{eq:centered-join}
G_{a+b}=F_{a+b}-\E F_{a+b}
=G_a+(F'_b-\E F'_b)+(R-\E R).
\end{equation}
By Lemma~\ref{lem:join-tail}, $F_a$ and $F'_b$
are independent and $F'_b\law F_b$. Thus,
\begin{equation}\label{eq:variance-independent-sum}
\begin{aligned}
\|G_a+(F'_b-\E F'_b)\|_2^2
=\operatorname{Var}(F_a)+\operatorname{Var}(F'_b)=a\sigma_a^2+b\sigma_b^2.
\end{aligned}
\end{equation}
By the reverse triangle inequality,
\eqref{eq:centered-join}, \eqref{eq:variance-independent-sum}
and \eqref{eq:join-tail}, we have
\begin{equation}\label{eq:variance-join}
\begin{aligned}
\left|\sqrt{a+b}\,\sigma_{a+b}
-\sqrt{a\sigma_a^2+b\sigma_b^2}\right|
&\le\|G_{a+b}-G_a-(F'_b-\E F'_b)\|_2\\
&=\|R-\E R\|_2\le\|R\|_2\\
& \le\log K(\min(a,b))+\sqrt2.
\end{aligned}
\end{equation}
By \eqref{eq:split-bound}, for $j\ge0$,
\[
K(2^jn)
=1+2^{j(d-2)}C_\beta^{\rm pair}n^{d-2}
\le2^{j(d-2)}K(n).
\]
Hence,
\[
\log K(2^jn)\le\log K(n)+j(d-2)\log2.
\]
Using
\[
\sum_{j\ge0}2^{-(j+1)/2}=\frac1{\sqrt2-1},
\qquad
\sum_{j\ge0}j2^{-(j+1)/2}
=\frac1{(\sqrt2-1)^2},
\]
we obtain
\begin{equation}\label{eq:variance-series-bound}
\begin{aligned}
\sum_{j\ge0}\frac{\log K(2^jn)+\sqrt2}{\sqrt{2^{j+1}n}}
\le\frac1{\sqrt n}\sum_{j\ge0}2^{-(j+1)/2}
\bigl[\log K(n)+\sqrt2+j(d-2)\log2\bigr]=\mathfrak{e}_n.
\end{aligned}
\end{equation}
For $1\le i\le m$, we set
\[
G_n^{(i)}=\log a_{n,p}\left(
\sum_{\ell=0}^{n-1}U_{(i-1)n+\ell}\beta^\ell
\right)-\E F_n.
\]
By independence of the digits,
$G_n^{(1)},\ldots,G_n^{(m)}$ are independent, with
\[
G_n^{(i)}\law G_n,\qquad
\E G_n^{(i)}=0,\qquad
\|G_n^{(i)}\|_2^2=n\sigma_n^2.
\]
At each level, we join adjacent blocks in pairs.
If the number of blocks is odd, the last block
remains unchanged until the next level.
At the start of level $1\le j\le\lceil\log_2m\rceil$,
there are $\lceil m/2^{j-1}\rceil$ blocks of length
at most $2^{j-1}n$.
Thus, the number of joins is
\[
\left\lfloor\frac{\lceil m/2^{j-1}\rceil}{2}\right\rfloor
\le\frac{m}{2^j}+\frac12
\le\frac{2m}{2^j},
\]
where the last inequality follows from $2^j\le2m$.
At each level, the variables $R-\E R$ in
\eqref{eq:centered-join} are independent, since the
corresponding digit intervals are disjoint.
By \eqref{eq:variance-join} and monotonicity of $K$,
\begin{equation}\label{eq:variance-level-error}
\|R-\E R\|_2
\le\log K(\min(a,b))+\sqrt2
\le\log K(2^{j-1}n)+\sqrt2.
\end{equation}
For each level $j$, we set
\[
E_j=\sum_{\text{joins at level }j}(R-\E R),
\]
where $R$ denotes the remainder in \eqref{eq:join-information}
for the corresponding join. Iterating \eqref{eq:centered-join} gives
\begin{equation}\label{eq:variance-block-decomposition}
G_{mn}-\sum_{i=1}^mG_n^{(i)}
=\sum_{j=1}^{\lceil\log_2m\rceil}E_j.
\end{equation}
By independence within each level and
\eqref{eq:variance-level-error},
\begin{equation}\label{eq:variance-level-sum}
\begin{aligned}
\|E_j\|_2^2
=\sum_{\text{joins at level }j}\|R-\E R\|_2^2\le\frac{2m}{2^j}
\bigl[\log K(2^{j-1}n)+\sqrt2\bigr]^2.
\end{aligned}
\end{equation}
By \eqref{eq:variance-block-decomposition},
Minkowski's inequality, \eqref{eq:variance-level-sum}
and \eqref{eq:variance-series-bound}, we obtain
\begin{equation}\label{eq:variance-block-approx}
\begin{aligned}
\left\|G_{mn}-\sum_{i=1}^mG_n^{(i)}\right\|_2
&\le\sum_{j=1}^{\lceil\log_2m\rceil}\|E_j\|_2\\
&\le\sqrt{2m}\sum_{j=1}^{\lceil\log_2m\rceil}
2^{-j/2}\bigl[\log K(2^{j-1}n)+\sqrt2\bigr]\\
&\le\sqrt{2mn}\,\mathfrak{e}_n.
\end{aligned}
\end{equation}
Since $\|\sum_{i=1}^m G_n^{(i)}\|_2=\sqrt{mn}\,\sigma_n$,
the reverse triangle inequality and
\eqref{eq:variance-block-approx} give
\[
|\sigma_{mn}-\sigma_n|
\le\frac1{\sqrt{mn}}
\left\|G_{mn}-\sum_{i=1}^m G_n^{(i)}\right\|_2
\le\sqrt2\,\mathfrak{e}_n.
\]
This proves \eqref{eq:variance-product-length}.
Interchanging $m$ and $n$ and using the triangle inequality,
we obtain
\[
|\sigma_m-\sigma_n|
\le|\sigma_m-\sigma_{mn}|+|\sigma_{mn}-\sigma_n|
\le\sqrt2(\mathfrak{e}_m+\mathfrak{e}_n).
\]
Since $\mathfrak{e}_n\ll_\beta\log(2n)/\sqrt n\to0$,
$(\sigma_n)$ converges uniformly on $[0,1]$
to a nonnegative function $\sigma$.

Taking $a=b=n$ in \eqref{eq:variance-join} gives
\begin{equation}\label{eq:variance-dyadic-step}
|\sigma_{2n}-\sigma_n|
\le\frac{\log K(n)+\sqrt2}{\sqrt{2n}}.
\end{equation}
Summing \eqref{eq:variance-dyadic-step} along
$n,2n,4n,\ldots$ and using \eqref{eq:variance-series-bound},
we obtain
\[
\begin{aligned}
|\sigma_n-\sigma|
\le\sum_{j\ge0}
|\sigma_{2^{j+1}n}-\sigma_{2^jn}|\le\sum_{j\ge0}
\frac{\log K(2^jn)+\sqrt2}{\sqrt{2^{j+1}n}}\le\mathfrak{e}_n,
\end{aligned}
\]
which is \eqref{eq:variance-remainder}.
By Definition~\ref{def:word-sums}, each $a_{n,p}(x)$
is a finite sum of word probabilities and hence
a polynomial in $p$.
Since $t(\log t)^\ell$ extends continuously by zero
at $t=0$ for $\ell=1,2$, the moments
\[
\E F_n^\ell
=\sum_{x\in\A_n}a_{n,p}(x)
\bigl(\log a_{n,p}(x)\bigr)^\ell,
\qquad \ell=1,2,
\]
are continuous in $p$.
Thus, $\sigma_n$ is continuous on $[0,1]$,
and so is its uniform limit $\sigma$. Since $\sigma_n(0)=\sigma_n(1)=0$,
also $\sigma(0)=\sigma(1)=0$.
By continuity of $\sigma$ on $[0,1]$ and
\eqref{eq:variance-remainder},
\[
\sup_{n\ge1,\ p\in[0,1]}
\bigl(\sigma_n(p)+\sigma(p)\bigr)<\infty.
\]
Hence,
\[
\left| \frac{\operatorname{Var}(F_n)}n-\sigma^2\right|
=|\sigma_n-\sigma|(\sigma_n+\sigma)\to0
\]
uniformly in $p\in[0,1]$.
\end{proof}

\section*{Exponential moments and the right derivative at order one}

To control the Taylor remainder in
Theorem~\ref{thm:right-order-derivative},
we establish a uniform exponential moment bound
for $G_n/\sqrt n$ along dyadic lengths.

\begin{lemma}\label{lem:dyadic-exponential-moment}
With $G_n$ as in \eqref{eq:log-endpoint-mass},
there exist $c_\beta>0$ and $B_\beta<\infty$ such that
\begin{equation}\label{eq:dyadic-exponential-moment}
\sup_{\substack{p\in[0,1]\\m\in\Z_{\ge0}}}
\E\exp\left(c_\beta\frac{|G_{2^m}|}{\sqrt{2^m}}\right)
\le B_\beta.
\end{equation}
\end{lemma}

\begin{proof}
Let $n=2^m$. As in Proposition~\ref{prop:uniform-standard-deviation},
we start with the digit intervals $\{0\},\ldots,\{n-1\}$
and join adjacent intervals in pairs.
With $E_j$ as in \eqref{eq:variance-block-decomposition}
for $1\le j\le m$, set
\[
E_0=\sum_{i=1}^nG_1^{(i)}.
\]
By \eqref{eq:variance-block-decomposition},
\begin{equation}\label{eq:dyadic-level-decomposition}
G_n=\sum_{i=1}^nG_1^{(i)}+\sum_{j=1}^mE_j
=\sum_{j=0}^mE_j.
\end{equation}
For $0\le j\le m$, write
\[
E_j=\sum_{i=1}^{n/2^j}X_{j,i},\qquad
X_{j,i}=
\begin{cases}
G_1^{(i)},&j=0,\\
R-\E R,&j\ge1,
\end{cases}
\]
where $R-\E R$ is given by \eqref{eq:centered-join}
for the corresponding join.
Since $X_{j,i}$ depends only on
$(U_{(i-1)2^j},\ldots,U_{i2^j-1})$,
the random variables $X_{j,1},\ldots,X_{j,n/2^j}$
are independent.

For $X=X_{j,i}$, set
\[
T=
\begin{cases}
-\log a_{1,p}(U_{i-1}),&j=0,\\
R,&j\ge1.
\end{cases}
\]
By \eqref{eq:positive-endpoint-mass} and
\eqref{eq:join-information}, $T\ge0$ almost surely.
Since $\log a_{1,p}(U_{i-1})\law F_1$,
\[
T-\E T=
\begin{cases}
-X,&j=0,\\
X,&j\ge1,
\end{cases}
\qquad
|X|=|T-\E T|.
\]
Hence, by \eqref{eq:one-digit-exponential-moment}
and \eqref{eq:join-exponential-moment},
there exists $A_\beta\ge2$ such that
\begin{equation}\label{eq:dyadic-uncentered-moment}
\log\E e^T
\le
\begin{cases}
\log2,&j=0,\\
\log K(2^{j-1}),&j\ge1,
\end{cases}
\le\frac{A_\beta(j+1)}2\log2.
\end{equation}
By Jensen's inequality,
\begin{equation}\label{eq:dyadic-centering-exp}
\E e^{t|X|}
\le e^{t\E T}\E e^{tT}
\le(\E e^T)^{2t}
\qquad(0\le t\le1).
\end{equation}
Taking $t=1/[A_\beta(j+1)]$ in
\eqref{eq:dyadic-centering-exp} and using
\eqref{eq:dyadic-uncentered-moment}, we obtain
\begin{equation}\label{eq:dyadic-node-moment}
\E\exp\left(\frac{|X|}{A_\beta(j+1)}\right)\le2.
\end{equation}
By \eqref{eq:dyadic-node-moment}, $\E X=0$ and
\cite[Proposition~2.7.1]{Vershynin2018},
enlarging $A_\beta$ if necessary, we have
\begin{equation}\label{eq:dyadic-node-mgf}
\E\exp\left(\frac{zX}{A_\beta(j+1)}\right)
\le e^{z^2}
\qquad(z\in\R,\ |z|\le1).
\end{equation}

For $0\le j\le m$, set
\[
Y_j=\frac{E_j}{A_\beta(j+1)\sqrt{n/2^j}}.
\]
Since $n/2^j\ge1$, by independence within level $j$
and \eqref{eq:dyadic-node-mgf}, for $|z|\le1$,
\[
\begin{aligned}
\E e^{zY_j}
=\prod_{i=1}^{n/2^j}
\E\exp\left(
\frac{zX_{j,i}}{A_\beta(j+1)\sqrt{n/2^j}}
\right)\le\prod_{i=1}^{n/2^j}
\exp\left(\frac{z^2}{n/2^j}\right)
=e^{z^2}.
\end{aligned}
\]
Consequently,
\begin{equation}\label{eq:dyadic-level-moment}
\E e^{|Y_j|}
\le\E e^{Y_j}+\E e^{-Y_j}\le2e.
\end{equation}
Since
\[
\sum_{j\ge0}(j+1)2^{-j/2}
=\frac1{(1-2^{-1/2})^2},
\]
we set
\[
w_j=(1-2^{-1/2})^2(j+1)2^{-j/2},
\qquad
\sum_{j\ge0}w_j=1.
\]
By \eqref{eq:dyadic-level-decomposition},
\[
\frac{G_n}{\sqrt n}
=A_\beta\sum_{j=0}^m(j+1)2^{-j/2}Y_j
=\frac{A_\beta}{(1-2^{-1/2})^2}
\sum_{j=0}^m w_jY_j.
\]
Taking $c_\beta=(1-2^{-1/2})^2/A_\beta$, we obtain
\begin{equation}\label{eq:dyadic-weighted-decomposition}
c_\beta\frac{G_n}{\sqrt n}
=\sum_{j=0}^m w_jY_j.
\end{equation}
Since $w_j\ge0$ and $\sum_{j=0}^m w_j\le1$,
we assign the remaining weight
$1-\sum_{j=0}^m w_j$ to zero.
By \eqref{eq:dyadic-weighted-decomposition},
the triangle inequality, Jensen's inequality,
and \eqref{eq:dyadic-level-moment},
\[
\begin{aligned}
\E\exp\left(c_\beta\frac{|G_n|}{\sqrt n}\right)
&\le\E\exp\left(\sum_{j=0}^m w_j|Y_j|\right)\\
&\le\sum_{j=0}^m w_j\E e^{|Y_j|}
+1-\sum_{j=0}^m w_j\\
&\le2e\sum_{j=0}^m w_j+1-\sum_{j=0}^m w_j\\
&\le2e.
\end{aligned}
\]
The estimates are uniform in $p\in[0,1]$ and $m\ge0$,
so \eqref{eq:dyadic-exponential-moment} holds with
$B_\beta=2e$.
\end{proof}

\begin{theorem}\label{thm:right-order-derivative}
Let $\beta\in(1,2)$ be a Salem number, and let
$h_q(p)$ and $\sigma(p)$ be as in
Propositions~\ref{prop:finite-entropy-rate} and
\ref{prop:uniform-standard-deviation}, respectively.
Then, for every $p\in[0,1]$,
\begin{equation}\label{eq:order-one-right-derivative}
\left.\frac{\partial^+}{\partial q}h_q(p)\right|_{q=1}
=-\frac{\sigma^2(p)}2.
\end{equation}
More precisely, for all sufficiently small $t>0$,
\begin{equation}\label{eq:order-one-slope-error}
\sup_{p\in[0,1]}
\left|
\frac{h_1(p)-h_{1+t}(p)}{t}
-\frac{\sigma^2(p)}2
\right|
\ll_\beta \bigl(t\log(2/t)\bigr)^{1/3}.
\end{equation}
\end{theorem}

\begin{proof}
Let $n=2^m$, $m\ge0$, and set
\[
W=\frac{G_n}{\sqrt n},
\qquad M(z)=\E e^{zW}.
\]
By \eqref{eq:log-endpoint-mass} and the definition
of $\sigma_n$ in Proposition~\ref{prop:uniform-standard-deviation},
\[
\E W=0,\qquad \E W^2=\sigma_n^2(p).
\]
By Definition~\ref{def:word-sums} and
\eqref{eq:log-endpoint-mass}, $W$ has finite support.
Hence,
\begin{equation}\label{eq:mgf-differentiation}
M^{(\ell)}(z)=\E(W^\ell e^{zW})
\qquad(\ell=1,2,3).
\end{equation}
By \eqref{eq:mgf-differentiation} and
\eqref{eq:dyadic-exponential-moment}, for
$\ell=1,2,3$ and real $|z|\le c_\beta/2$,
\begin{equation}\label{eq:order-one-mgf-derivatives}
\begin{aligned}
|M^{(\ell)}(z)|
&\le \E\bigl[|W|^\ell e^{|z||W|}\bigr]\le \E\bigl[|W|^\ell e^{c_\beta|W|/2}\bigr]\\
&\le
\left(\sup_{x\ge0}x^\ell e^{-c_\beta x/2}\right)
\E e^{c_\beta|W|}\\
&\le B_\beta
\left(\frac{2\ell}{ec_\beta}\right)^\ell
\ll_\beta 1.
\end{aligned}
\end{equation}
By Jensen's inequality,
\begin{equation}\label{eq:order-one-mgf-lower-bound}
M(z)=\E e^{zW}\ge e^{z\E W}=1.
\end{equation}
By \eqref{eq:order-one-mgf-derivatives} and
\eqref{eq:order-one-mgf-lower-bound},
\begin{equation}\label{eq:order-one-log-third-derivative}
\begin{aligned}
|(\log M)'''(z)|
&=\left|
\frac{M'''}{M}
-\frac{3M'M''}{M^2}
+2\left(\frac{M'}{M}\right)^3
\right|\\
&\le |M'''|+3|M'||M''|+2|M'|^3\ll_\beta 1
\qquad (|z|\le c_\beta/2).
\end{aligned}
\end{equation}
Since $M(0)=1$, by \eqref{eq:mgf-differentiation},
\begin{equation}\label{eq:order-one-log-initial-values}
\log M(0)=0,\qquad
(\log M)'(0)=0,\qquad
(\log M)''(0)=\sigma_n^2(p).
\end{equation}
Taylor's theorem, \eqref{eq:order-one-log-third-derivative}
and \eqref{eq:order-one-log-initial-values} give
\begin{equation}\label{eq:order-one-log-moment}
\log M(z)
=\frac12 z^2\sigma_n^2(p)+O_\beta(|z|^3)
\qquad (|z|\le c_\beta/2),
\end{equation}
uniformly in $p\in[0,1]$ and $m\ge0$.

For $t>0$, we set $z=t\sqrt n$, so that $zW=tG_n$.
By \eqref{eq:score-exponential-moment}, which holds
without the assumption $h_{1+t}(p)=h_1(p)$,
\begin{equation}\label{eq:order-one-entropy-mgf}
\log M(t\sqrt n)
=\log\E e^{tG_n}
=t\bigl(H_{1,p}(n)-H_{1+t,p}(n)\bigr).
\end{equation}
By \eqref{eq:order-one-log-moment} and
\eqref{eq:order-one-entropy-mgf}, for
$0<t\sqrt n\le c_\beta/2$,
\begin{equation}\label{eq:order-one-finite-slope}
\begin{aligned}
\frac{H_{1,p}(n)-H_{1+t,p}(n)}{nt}
&=\frac{\log M(t\sqrt n)}{nt^2}\\
&=\frac{\sigma_n^2(p)}2
+O_\beta\left(\frac{(t\sqrt n)^3}{nt^2}\right)\\
&=\frac{\sigma_n^2(p)}2+O_\beta(t\sqrt n).
\end{aligned}
\end{equation}

By \eqref{eq:finite-entropy-error},
\[
H_{u,p}(n)-nh_u(p)\in[0,\log K(n)]
\qquad (u=1,1+t).
\]
Hence,
\begin{equation}\label{eq:order-one-rate-error}
\left|
\frac{H_{1,p}(n)-H_{1+t,p}(n)}{nt}
-\frac{h_1(p)-h_{1+t}(p)}t
\right|
\le\frac{\log K(n)}{nt}.
\end{equation}
By Proposition~\ref{prop:uniform-standard-deviation},
$\sigma_n$ and $\sigma$ are uniformly bounded.
Using \eqref{eq:variance-remainder}, we obtain
\begin{equation}\label{eq:order-one-variance-error}
|\sigma_n^2(p)-\sigma^2(p)|
\le(\sigma_n(p)+\sigma(p))\mathfrak{e}_n
\ll_\beta\frac{\log(2n)}{\sqrt n}.
\end{equation}
Combining \eqref{eq:order-one-finite-slope},
\eqref{eq:order-one-rate-error} and
\eqref{eq:order-one-variance-error} gives
\begin{equation}\label{eq:order-one-three-errors}
\sup_{p\in[0,1]}
\left|
\frac{h_1(p)-h_{1+t}(p)}t
-\frac{\sigma^2(p)}2
\right|
\ll_\beta
t\sqrt n+\frac{\log(2n)}{\sqrt n}
+\frac{\log K(n)}{nt}.
\end{equation}

For $t\sqrt n\le1$, we have $n\le t^{-2}$.
Hence, by \eqref{eq:split-bound},
\[
\log K(n)
\ll_\beta\log(2n)
\le\log(2/t^2)
\le2\log(2/t).
\]
Moreover,
\[
\frac{\log(2/t)}{\sqrt n}
=t\sqrt n\frac{\log(2/t)}{nt}
\le\frac{\log(2/t)}{nt}.
\]
Thus, \eqref{eq:order-one-three-errors} reduces to
\begin{equation}\label{eq:order-one-two-errors}
\sup_{p\in[0,1]}
\left|
\frac{h_1(p)-h_{1+t}(p)}t
-\frac{\sigma^2(p)}2
\right|
\ll_\beta
t\sqrt n+\frac{\log(2/t)}{nt},
\end{equation}
whenever $0<t\sqrt n\le\min\{1,c_\beta/2\}$.

Balancing the two terms in
\eqref{eq:order-one-two-errors}, we set
\[
t\sqrt N=\frac{\log(2/t)}{Nt},
\qquad
N=t^{-4/3}\bigl(\log(2/t)\bigr)^{2/3}.
\]
For sufficiently small $t>0$, choose
\[
n=2^{\lfloor\log_2N\rfloor},
\qquad N/2<n\le N.
\]
Then,
\begin{equation}\label{eq:order-one-length-errors}
\begin{aligned}
t\sqrt n
&\le t\sqrt N
=\bigl(t\log(2/t)\bigr)^{1/3},\\
\frac{\log(2/t)}{nt}
&\le\frac{2\log(2/t)}{Nt}
=2\bigl(t\log(2/t)\bigr)^{1/3}.
\end{aligned}
\end{equation}
Since $t\log(2/t)\to0$ as $t\downarrow0$,
we have $t\sqrt n\le\min\{1,c_\beta/2\}$
for sufficiently small $t$.
Combining \eqref{eq:order-one-two-errors} and
\eqref{eq:order-one-length-errors} proves
\eqref{eq:order-one-slope-error}.
Letting $t\downarrow0$ in
\eqref{eq:order-one-slope-error} gives
\eqref{eq:order-one-right-derivative}, uniformly
in $p\in[0,1]$.

\end{proof}

\section*{Zero variance rate and full Shannon dimension}

We now characterize the biases for which $\sigma^2(p)=0$.

\begin{theorem}\label{thm:zero-variance-full-entropy}
Let $\beta\in(1,2)$ be a Salem number, and let $h_1(p)$
and $\sigma^2(p)$ be as in
Propositions~\ref{prop:finite-entropy-rate} and
\ref{prop:uniform-standard-deviation}, respectively.
For every $0<p<1$,
\begin{equation}\label{eq:zero-variance-full-entropy}
\sigma^2(p)=0
\quad\Longleftrightarrow\quad
h_1(p)=\log\beta.
\end{equation}
At $p=0,1$, we have $\sigma^2(p)=h_1(p)=0$.
\end{theorem}

\begin{proof}
Assume $h_1(p)=\log\beta$. By \eqref{eq:finite-entropy-error},
\begin{equation}\label{eq:full-entropy-finite-lower-bound}
H_{1,p}(n)\ge nh_1(p)=n\log\beta.
\end{equation}
By \eqref{eq:log-endpoint-mass} and
$\E F_n=-H_{1,p}(n)$, we have
$
G_n=F_n+H_{1,p}(n).
$
Since $a_{n,p}(x)>0$ for $x\in\A_n$ and $0<p<1$,
by \eqref{eq:full-entropy-finite-lower-bound} and
\eqref{eq:endpoint-count},
\begin{equation}\label{eq:full-entropy-negative-moment}
\begin{aligned}
\E e^{-G_n}
&=e^{-H_{1,p}(n)}
\sum_{x\in\A_n}a_{n,p}(x)\frac1{a_{n,p}(x)}\\
&=e^{-H_{1,p}(n)}\#\A_n\\
&\le\beta^{-n}\#\A_n
\ll_\beta n^{d-2}.
\end{aligned}
\end{equation}

Since $\E G_n=0$, applying the inequality
\eqref{eq:positive-part-moment} to $-G_n$ with $t=1$
and using \eqref{eq:full-entropy-negative-moment},
we obtain
\begin{equation}\label{eq:full-entropy-L1}
\E|G_n|
=2\E(-G_n)_+
\le2\log(1+\E e^{-G_n})
\ll_\beta\log(2n).
\end{equation}

For dyadic lengths $n=2^m$, by
\eqref{eq:order-one-mgf-derivatives} with $\ell=3$,
\begin{equation}\label{eq:full-entropy-L3}
\begin{aligned}
\E|G_n|^3
&=n^{3/2}\E\left|\frac{G_n}{\sqrt n}\right|^3\le n^{3/2}\E\left[
\left|\frac{G_n}{\sqrt n}\right|^3
e^{c_\beta|G_n|/(2\sqrt n)}
\right]\ll_\beta n^{3/2}.
\end{aligned}
\end{equation}
By \eqref{eq:standard-deviation-definition},
Cauchy--Schwarz, \eqref{eq:full-entropy-L1} and
\eqref{eq:full-entropy-L3},
\begin{equation}\label{eq:full-entropy-variance-bound}
\begin{aligned}
\sigma_n^2(p)
=\frac1n\E|G_n|^2\le\frac1n
(\E|G_n|)^{1/2}(\E|G_n|^3)^{1/2}\ll_\beta
\left(\frac{\log(2n)}{\sqrt n}\right)^{1/2}
\longrightarrow0
\qquad(m\to\infty).
\end{aligned}
\end{equation}
By Proposition~\ref{prop:uniform-standard-deviation},
$\sigma_n^2(p)\to\sigma^2(p)$ as $n\to\infty$.
Hence, \eqref{eq:full-entropy-variance-bound} gives
$\sigma^2(p)=0$.

Assume $\sigma^2(p)=0$. By
Proposition~\ref{prop:uniform-standard-deviation} and
\eqref{eq:standard-deviation-definition},
\begin{equation}\label{eq:zero-variance-L2}
\|G_n\|_2
=\sqrt n\,\sigma_n(p)
=o(\sqrt n).
\end{equation}

To apply Proposition~\ref{prop:interior-entropy-recovery},
we verify \eqref{eq:section-small-covariance-hypothesis}.
Fix a real-valued function $f$ depending on finitely many
digits other than $U_0$.
Fix an integer interval $[-a,b]$ containing zero
and the indices of these digits.
Both choices are independent of $n$.
Let $\mathcal T_n$ be as in
\eqref{eq:exterior-test}--\eqref{eq:exterior-test-windows}.
Then $\E\mathcal T_n=0$.
The proof of \eqref{eq:test-L4} does not use
the assumption $h_q(p)=h_1(p)$. Hence,
\begin{equation}\label{eq:zero-variance-test-L2}
\|\mathcal T_n\|_2
\le\|\mathcal T_n\|_4
\ll_{p,f,a,b}\sqrt n.
\end{equation}
By Cauchy--Schwarz, \eqref{eq:zero-variance-L2}
and \eqref{eq:zero-variance-test-L2},
\begin{equation}\label{eq:zero-variance-covariance}
|\E F_n\mathcal T_n|
=|\E G_n\mathcal T_n|
\le\|G_n\|_2\|\mathcal T_n\|_2
=o(n).
\end{equation}
Since $f$ and $[-a,b]$ were arbitrary and fixed,
\eqref{eq:zero-variance-covariance} implies
\eqref{eq:section-small-covariance-hypothesis}.
Proposition~\ref{prop:interior-entropy-recovery}
therefore gives $h_1(p)=\log\beta$.

At $p=0,1$, the law of $S_n$ is a point mass, so
$F_n=G_n=0$ almost surely for every $n$.
Hence $\sigma^2(p)=h_1(p)=0$.
\end{proof}

The following corollary gives a finite-length
criterion for $D_1(p)<1$.

\begin{corollary}\label{cor:finite-variance-test}
Let $\beta\in(1,2)$ be a Salem number and $0<p<1$.
Write $D_1(p)=D_1(\nu_{\beta,p})$, and let $\sigma_n(p)$
and $\mathfrak{e}_n$ be as in
Proposition~\ref{prop:uniform-standard-deviation}.
Then
\begin{equation}\label{eq:finite-variance-test}
D_1(p)<1
\quad\Longleftrightarrow\quad
\exists n\ge1:\ \sigma_n(p)>\mathfrak{e}_n.
\end{equation}
If $D_1(p)=1$, then for every $n\ge1$,
\begin{equation}\label{eq:full-dimension-variance-bound}
\sigma_n(p)\le\mathfrak{e}_n,
\qquad
\operatorname{Var}(F_n)
\le n\mathfrak{e}_n^2
\ll_\beta\log^2(2n).
\end{equation}
If $D_1(p)<1$, then $\sigma_n(p)>\mathfrak{e}_n$
for all sufficiently large $n$.
\end{corollary}

\begin{proof}
By \eqref{eq:dimension-dictionary} and
\eqref{eq:positive-rates},
\[
D_1(p)=\frac{h_1(p)}{\log\beta}\le1.
\]
Since $\sigma(p)\ge0$,
\eqref{eq:zero-variance-full-entropy} gives
\begin{equation}\label{eq:dimension-loss-positive-variance}
D_1(p)<1
\quad\Longleftrightarrow\quad
\sigma(p)>0.
\end{equation}

If $\sigma_n(p)>\mathfrak{e}_n$ for some $n\ge1$,
then \eqref{eq:variance-remainder} gives
\begin{equation}\label{eq:finite-variance-sufficiency}
\sigma(p)\ge\sigma_n(p)-\mathfrak{e}_n>0.
\end{equation}
Conversely, assume $\sigma(p)>0$.
Since $\mathfrak{e}_n\to0$ by
Proposition~\ref{prop:uniform-standard-deviation},
we have $2\mathfrak{e}_n<\sigma(p)$
for all sufficiently large $n$.
For every such $n$, \eqref{eq:variance-remainder} gives
\begin{equation}\label{eq:finite-variance-eventual}
\sigma_n(p)\ge\sigma(p)-\mathfrak{e}_n
>\mathfrak{e}_n.
\end{equation}
Combining \eqref{eq:dimension-loss-positive-variance},
\eqref{eq:finite-variance-sufficiency} and
\eqref{eq:finite-variance-eventual} proves
\eqref{eq:finite-variance-test}.

If $D_1(p)=1$, then $\sigma(p)=0$ by
\eqref{eq:dimension-loss-positive-variance}.
Hence, \eqref{eq:variance-remainder} gives
\[
\sigma_n(p)\le\mathfrak{e}_n
\qquad(n\ge1).
\]
By \eqref{eq:standard-deviation-definition} and
Proposition~\ref{prop:uniform-standard-deviation},
\[
\operatorname{Var}(F_n)
=n\sigma_n^2(p)
\le n\mathfrak{e}_n^2
\ll_\beta\log^2(2n).
\]
This proves \eqref{eq:full-dimension-variance-bound}.

At $p=0,1$, we have $D_1(p)=0<1$, but
$\sigma_n(p)=0\le\mathfrak{e}_n$ for every $n\ge1$.
Thus, the restriction $0<p<1$ is necessary.
\end{proof}

The proof of Corollary~\ref{cor:finite-variance-test}
gives no effective upper bound for the first $n$
with $\sigma_n(p)>\mathfrak{e}_n$.

\section*{A central limit theorem for the logarithmic mass}

\begin{corollary}\label{cor:normal-fluctuations}
Let $\beta\in(1,2)$ be a Salem number and $p\in[0,1]$.
With $F_n$ as in \eqref{eq:log-endpoint-mass} and
$\sigma$ as in Proposition~\ref{prop:uniform-standard-deviation},
we have
\begin{equation}\label{eq:normal-fluctuations}
\frac{F_n+nh_1(p)}{\sqrt n}
\xrightarrow{\mathrm d}
\mathcal N(0,\sigma^2(p))
\qquad(n\to\infty).
\end{equation}
Here, $\mathcal N(0,0)=\delta_0$.
\end{corollary}

\begin{proof}
We fix an integer $k\ge1$.
For $n\ge k$, we write
\[
n=mk+\ell,\qquad 0\le\ell<k.
\]
As in the proof of
Proposition~\ref{prop:uniform-standard-deviation},
for $1\le i\le m$, we set
\[
G_k^{(i)}
=\log a_{k,p}\left(
\sum_{j=0}^{k-1}U_{(i-1)k+j}\beta^j
\right)-\E F_k.
\]
These variables are independent and satisfy
\[
G_k^{(i)}\law G_k,\qquad 1\le i\le m.
\]
By \eqref{eq:variance-block-approx},
\begin{equation}\label{eq:normal-equal-block-approx}
\left\|G_{mk}-\sum_{i=1}^mG_k^{(i)}\right\|_2
\le\sqrt{2mk}\,\mathfrak{e}_k.
\end{equation}
For $0<\ell<k$, we have $mk\ge k>\ell$.
Centering \eqref{eq:join-information} gives
\[
G_n-G_{mk}
=(F'_\ell-\E F'_\ell)+(R-\E R).
\]
Since $F'_\ell\law F_\ell$, by Minkowski's inequality,
\eqref{eq:standard-deviation-definition} and
\eqref{eq:join-tail},
\begin{equation}\label{eq:normal-remainder-block}
\begin{aligned}
\|G_n-G_{mk}\|_2
&\le\|F'_\ell-\E F'_\ell\|_2
+\|R-\E R\|_2\\
&\le\sqrt{\ell}\,\sigma_\ell(p)
+\log K(\ell)+\sqrt2\\
&\le\sqrt{k}\sup_{\substack{r\ge1\\u\in[0,1]}}
\sigma_r(u)+\log K(k)+\sqrt2\\
&=O_{\beta,k}(1),
\end{aligned}
\end{equation}
where we used the uniform boundedness of $\sigma_n$
in Proposition~\ref{prop:uniform-standard-deviation}.
For $\ell=0$, this error is zero.

By \eqref{eq:normal-equal-block-approx} and
\eqref{eq:normal-remainder-block},
\begin{equation}\label{eq:normal-block-approx}
\begin{aligned}
\limsup_{n\to\infty}
\frac1{\sqrt n}
\left\|G_n-\sum_{i=1}^mG_k^{(i)}\right\|_2\le
\limsup_{n\to\infty}
\left(
\sqrt{\frac{2mk}{n}}\,\mathfrak{e}_k
+O_{\beta,k}(n^{-1/2})
\right)
\le\sqrt2\,\mathfrak{e}_k.
\end{aligned}
\end{equation}

By \eqref{eq:log-endpoint-mass} and
\eqref{eq:standard-deviation-definition},
\[
\E G_k=0,\qquad
\operatorname{Var}(G_k)=k\sigma_k^2(p).
\]
For fixed $k$ and $\sigma_k(p)>0$, the central limit theorem
\cite[Theorem~27.1]{Billingsley1995} gives
\begin{equation}\label{eq:normal-fixed-block-clt}
\frac1{\sqrt{mk}}\sum_{i=1}^mG_k^{(i)}
\xrightarrow{\mathrm d}
\mathcal N(0,\sigma_k^2(p)).
\end{equation}
The same holds if $\sigma_k(p)=0$, since then
$G_k^{(i)}=0$ almost surely.

Since $mk/n\to1$, Slutsky's theorem and
\eqref{eq:normal-fixed-block-clt} give
\begin{equation}\label{eq:normal-fixed-block-limit}
\frac1{\sqrt n}\sum_{i=1}^mG_k^{(i)}
=\sqrt{\frac{mk}{n}}\,
\frac1{\sqrt{mk}}\sum_{i=1}^mG_k^{(i)}
\xrightarrow{\mathrm d}
\mathcal N(0,\sigma_k^2(p))
\qquad(n\to\infty).
\end{equation}

By Proposition~\ref{prop:uniform-standard-deviation},
$\sigma_k(p)\to\sigma(p)$ and $\mathfrak{e}_k\to0$.
Consequently,
\begin{equation}\label{eq:normal-gaussian-limit}
\mathcal N(0,\sigma_k^2(p))
\Longrightarrow
\mathcal N(0,\sigma^2(p))
\qquad(k\to\infty).
\end{equation}
By Markov's inequality and \eqref{eq:normal-block-approx},
for every $\varepsilon>0$,
\begin{equation}\label{eq:normal-approx-probability}
\begin{aligned}
\limsup_{n\to\infty}
\Prob\left(
\frac1{\sqrt n}
\left|G_n-\sum_{i=1}^mG_k^{(i)}\right|
\ge\varepsilon
\right)\le\frac1{\varepsilon^2}
\limsup_{n\to\infty}
\frac1n\left\|G_n-\sum_{i=1}^mG_k^{(i)}\right\|_2^2\le\frac{2\mathfrak{e}_k^2}{\varepsilon^2}
\longrightarrow0
\quad(k\to\infty).
\end{aligned}
\end{equation}
Applying \cite[Theorem~3.2]{Billingsley1999} to
\eqref{eq:normal-fixed-block-limit},
\eqref{eq:normal-gaussian-limit} and
\eqref{eq:normal-approx-probability}, we obtain
\begin{equation}\label{eq:normal-centered-limit}
\frac{G_n}{\sqrt n}
\xrightarrow{\mathrm d}
\mathcal N(0,\sigma^2(p)).
\end{equation}

Finally, since $\E F_n=-H_{1,p}(n)$, by
\eqref{eq:log-endpoint-mass},
\eqref{eq:finite-entropy-error} and
\eqref{eq:split-bound},
\begin{equation}\label{eq:normal-entropy-centering}
\begin{aligned}
\left|
\frac{F_n+nh_1(p)}{\sqrt n}
-\frac{G_n}{\sqrt n}
\right|
=\frac{H_{1,p}(n)-nh_1(p)}{\sqrt n}\le\frac{\log K(n)}{\sqrt n}\ll_\beta\frac{\log(2n)}{\sqrt n}
\longrightarrow0.
\end{aligned}
\end{equation}
Combining \eqref{eq:normal-centered-limit} and
\eqref{eq:normal-entropy-centering} with
\cite[Theorem~3.1]{Billingsley1999}
proves \eqref{eq:normal-fluctuations}.
\end{proof}

\clearpage
\chapter{Uniform separation in bias and order}\label{ch:uniform}

For fixed orders $1\le s<q\le\infty$,
Theorem~\ref{thm:fixed-pair-comparison}
gives a criterion for
\[
\sup_{0<p<1}\frac{D_q(p)}{D_s(p)}<1.
\]
We now seek a criterion for
\[
D_q(p)\le
\left(1-c\left(1-\frac1q\right)\right)D_1(p)
\qquad(0<p<1,\ 1<q\le\infty),
\]
with a constant $c>0$ independent of $p$ and $q$.
We first study the limits $p\to0$ and $p\to1$.
We then use Theorem~\ref{thm:right-order-derivative}
on compact subintervals of $(0,1)$.

\section*{Differentiation with respect to bias}

We use the notation of Definition~\ref{def:word-sums}
for a Salem number $\beta\in(1,2)$ and fix
an integer $k\ge2$ such that
\begin{equation}\label{eq:rare-mark-spacing}
r+r^k<1.
\end{equation}
For $p\in[0,1]$ and $n\ge1$, we set
\[
t=\min(p,1-p),\qquad
V_j=
\begin{cases}
U_j, & p\le1/2,\\
1-U_j, & p>1/2.
\end{cases}
\]
For $0\le j<n$, we define
\begin{equation}\label{eq:rare-mark-definition}
\mathsf M_j=
\mathbf1_{\{
V_j=1,\ \exists\,0\le i<n:
\ 0<|i-j|<k,\ V_i=1
\}}.
\end{equation}
Thus, a digit $V_j=1$ is marked if another nonzero
digit lies at distance less than $k$ from it.
We write $U=(U_0,\ldots,U_{n-1})$ and
$\mathbf M=(\mathsf M_j)_{j=0}^{n-1}$.
We set
\begin{equation}\label{eq:rare-information-definition}
L=-\log\left.
\Prob(U=u\mid S_n=s)
\right|_{u=U,\,s=S_n}.
\end{equation}
For $\mathbf m=(m_j)_{j=0}^{n-1}\in\{0,1\}^n$,
we define
\begin{equation}\label{eq:rare-reference-law}
Q(\mathbf m)=
(t^2)^{\sum_{j=0}^{n-1}m_j}
(1-t^2)^{n-\sum_{j=0}^{n-1}m_j},
\end{equation}
with the convention $0^0=1$.

\begin{lemma}\label{lem:rare-marks}
With the notation above, $S_n$ and $\mathbf M$
uniquely determine the word $U$.
Moreover,
\begin{gather}
L=-\log\left.
\Prob(\mathbf M=\mathbf m\mid S_n=s)
\right|_{\mathbf m=\mathbf M,\,s=S_n},
\label{eq:rare-conditional-information}\\
\E\bigl[e^LQ(\mathbf M)\mid S_n\bigr]\le1,
\label{eq:marks-reference}\\
\Prob(\mathsf M_j=1)\le2(k-1)t^2,
\qquad 0\le j<n.
\label{eq:rare-mark-probability}
\end{gather}
For any $I\subseteq\{0,\ldots,n-1\}$ with
$|i-j|\ge2k$ for all $i,j\in I$, $i\ne j$,
\begin{equation}\label{eq:rare-mark-independence}
\Prob(\mathsf M_j=m_j,\ j\in I)
=
\prod_{j\in I}\Prob(\mathsf M_j=m_j)
\end{equation}
for all $(m_j)_{j\in I}\in\{0,1\}^{I}$.
\end{lemma}

\begin{proof}
By Definition~\ref{def:word-sums} and the definition
of $V_j$, the variables $V_j$ are independent
Bernoulli$(t)$ random variables.
Writing $V=(V_j)_{j=0}^{n-1}$, we have
\begin{equation}\label{eq:rare-unmarked-endpoint}
s_n(V-\mathbf M)+s_n(\mathbf M)
=s_n(V)
=
\begin{cases}
S_n, & p\le1/2,\\
\displaystyle\sum_{j=0}^{n-1}\beta^j-S_n,
& p>1/2.
\end{cases}
\end{equation}
Thus, $s_n(V-\mathbf M)$ is determined by
$S_n$ and $\mathbf M$.

Suppose that $i\ne j$ and
\[
V_i-\mathsf M_i=V_j-\mathsf M_j=1.
\]
Then, $V_i=V_j=1$ and $\mathsf M_i=\mathsf M_j=0$.
If $|i-j|<k$, then \eqref{eq:rare-mark-definition}
gives $\mathsf M_i=\mathsf M_j=1$, a contradiction.
Hence, the nonzero digits of $V-\mathbf M$ have
gaps of at least $k$.
By \eqref{eq:word-reversal},
\[
r^n s_n(V-\mathbf M)
=r x_n((V-\mathbf M)^{\rev})
=\sum_{i=1}^n(V_{n-i}-\mathsf M_{n-i})r^i.
\]
For every integer $h\ge1$, the $\ell$-th nonzero
digit in the tail has index at least $h+(\ell-1)k$.
Since $0<r<1$, by \eqref{eq:rare-mark-spacing},
\begin{equation}\label{eq:rare-greedy-tail}
\sum_{i=h}^n(V_{n-i}-\mathsf M_{n-i})r^i
\le\sum_{\ell=1}^{\infty}r^{h+(\ell-1)k}
=\frac{r^h}{1-r^k}
<r^{h-1},
\end{equation}
where the sum on the left is empty if $h>n$.

By \eqref{eq:rare-greedy-tail} and
\cite[Lemma~2.3.7]{FrougnySakarovitch2010},
the greedy $\beta$-expansion of $r^n s_n(V-\mathbf M)$ is
\[
(V_{n-1}-\mathsf M_{n-1},\ldots,
V_0-\mathsf M_0,0,0,\ldots).
\]
By \eqref{eq:rare-unmarked-endpoint} and the
uniqueness of the greedy expansion, $S_n$ and
$\mathbf M$ uniquely determine $V-\mathbf M$.
Since $V=(V-\mathbf M)+\mathbf M$, $S_n$ and
$\mathbf M$ also determine $V$ and hence $U$.

We fix $u,\mathbf m,s$ with
\[
\Prob(U=u,\mathbf M=\mathbf m,S_n=s)>0.
\]
Since $U$ determines $S_n$ and $\mathbf M$,
and conversely $S_n$ and $\mathbf M$ determine $U$,
\[
\{U=u\}=\{S_n=s,\mathbf M=\mathbf m\}.
\]
Hence,
\begin{align*}
\Prob(U=u\mid S_n=s)
=\frac{\Prob(U=u)}{\Prob(S_n=s)}=\frac{\Prob(S_n=s,\mathbf M=\mathbf m)}
{\Prob(S_n=s)}=\Prob(\mathbf M=\mathbf m\mid S_n=s).
\end{align*}
Together with \eqref{eq:rare-information-definition},
this proves \eqref{eq:rare-conditional-information}.
Consequently,
\begin{align*}
\E[e^LQ(\mathbf M)\mid S_n=s]
&=
\sum_{\substack{\mathbf m:\,
\Prob(\mathbf M=\mathbf m\mid S_n=s)>0}}
\frac{\Prob(\mathbf M=\mathbf m\mid S_n=s)}
{\Prob(\mathbf M=\mathbf m\mid S_n=s)}
Q(\mathbf m)\\
&=
\sum_{\substack{\mathbf m:\,
\Prob(\mathbf M=\mathbf m\mid S_n=s)>0}}
Q(\mathbf m)
\le1.
\end{align*}
This proves \eqref{eq:marks-reference}.
Finally, by \eqref{eq:rare-mark-definition}
and independence,
\begin{align*}
\Prob(\mathsf M_j=1)
\le
\sum_{\substack{0\le i<n\\0<|i-j|<k}}
\Prob(V_j=1,V_i=1)=t^2
\sum_{\substack{0\le i<n\\0<|i-j|<k}}1\le2(k-1)t^2,
\end{align*}
which proves \eqref{eq:rare-mark-probability}.
By \eqref{eq:rare-mark-definition}, $\mathsf M_j$
depends only on the digits $V_\ell$ with
\begin{equation}\label{eq:rare-mark-window}
\ell\in[j-k+1,j+k-1]\cap\{0,\ldots,n-1\}.
\end{equation}
For $I$ as in \eqref{eq:rare-mark-independence}
and $i<j$ in $I$,
\[
j-i=|i-j|\ge2k
\quad\Longrightarrow\quad
i+k-1<j-k+1.
\]
Thus, the index sets in \eqref{eq:rare-mark-window}
for $j\in I$ are pairwise disjoint.
The independence of the digits $V_\ell$ gives
\eqref{eq:rare-mark-independence}.
\end{proof}

\begin{proposition}\label{prop:bias-derivative}
We use the assumptions and notation of
Proposition~\ref{prop:finite-entropy-rate}.
Then $h_1\in C^1(0,1)$.
For every $n\ge1$ and $p\in(0,1)$,
\begin{equation}\label{eq:bias-derivative-error}
\left|h_1'(p)-\frac{H_{1,p}'(n)}n\right|
\le\frac{\mathfrak{e}_n}{\sqrt{p(1-p)}}
\ll_\beta\frac{\log(2n)}{\sqrt{np(1-p)}},
\end{equation}
where $\mathfrak{e}_n$ is defined in
\eqref{eq:variance-remainder}.

As $p\downarrow0$,
\begin{equation}\label{eq:rare-bias-derivative}
h_1'(p)=H'(p)+O_\beta\bigl(\sqrt p\log(1/p)\bigr),
\qquad H'(p)=\log\frac{1-p}{p}.
\end{equation}
As $p\uparrow1$,
\begin{equation}\label{eq:rare-bias-derivative-reflected}
h_1'(p)=H'(p)+O_\beta\left(
\sqrt{1-p}\log\frac1{1-p}
\right).
\end{equation}
\end{proposition}

\begin{proof}
Taking $f\equiv1$ and $a=b=0$ in
\eqref{eq:exterior-test}--\eqref{eq:exterior-test-windows},
we have
\begin{equation}\label{eq:bias-score}
\mathcal T_n
=\sum_{j=0}^{n-1}
\left(\frac{U_j}{p}-\frac{1-U_j}{1-p}\right)
=\sum_{j=0}^{n-1}\frac{U_j-p}{p(1-p)}.
\end{equation}
By independence,
\begin{equation}\label{eq:bias-score-L2}
\E\mathcal T_n=0,\qquad
\|\mathcal T_n\|_2^2=\frac{n}{p(1-p)}.
\end{equation}
Writing $b_p(u)=\prod_{j=0}^{n-1}p_{u_j}$,
we have, by \eqref{eq:bias-score},
\begin{equation}\label{eq:bias-word-derivative}
b_p'(u)
=b_p(u)\sum_{j=0}^{n-1}
\left(\frac{u_j}{p}-\frac{1-u_j}{1-p}\right)
=b_p(u)\mathcal T_n(u).
\end{equation}
By \eqref{eq:bias-word-derivative} and
$a_{n,p}(x)=\sum_{u:s_n(u)=x}b_p(u)$,
\[
a_{n,p}'(x)
=\sum_{u:s_n(u)=x}b_p'(u)
=\sum_{u:s_n(u)=x}b_p(u)\mathcal T_n(u).
\]
Since $\sum_{x\in\A_n}a_{n,p}(x)=1$,
we have $\sum_{x\in\A_n}a_{n,p}'(x)=0$.
Hence, by \eqref{eq:log-endpoint-mass},
\begin{equation}\label{eq:bias-finite-entropy-derivative}
H_{1,p}'(n)
=-\sum_{x\in\A_n}a_{n,p}'(x)\log a_{n,p}(x)
=-\E(F_n\mathcal T_n).
\end{equation}
Similarly, differentiating
$nH(p)=-\sum_{u\in\{0,1\}^n}b_p(u)\log b_p(u)$
and using \eqref{eq:bias-word-derivative},
we obtain
\begin{equation}\label{eq:bias-word-entropy-derivative}
nH'(p)
=-\sum_{u\in\{0,1\}^n}b_p'(u)\log b_p(u)
=-\E[\log b_p(U)\mathcal T_n].
\end{equation}

We split $(U_0,\ldots,U_{2n-1})$ into two blocks
$(U_0,\ldots,U_{n-1})$ and $(U_n,\ldots,U_{2n-1})$.
We define $F_n^{(1)}$ and $\mathcal T_n^{(1)}$
using the first block, and $F_n^{(2)}$ and
$\mathcal T_n^{(2)}$ using the second block.
By \eqref{eq:join-information} and \eqref{eq:bias-score},
\[
F_{2n}=F_n^{(1)}+F_n^{(2)}+R,\qquad
\mathcal T_{2n}
=\mathcal T_n^{(1)}+\mathcal T_n^{(2)}.
\]
By the independence of
$(F_n^{(1)},\mathcal T_n^{(1)})$ and
$(F_n^{(2)},\mathcal T_n^{(2)})$,
and by \eqref{eq:bias-score-L2},
\[
\E(F_n^{(1)}\mathcal T_n^{(2)})
=\E(F_n^{(2)}\mathcal T_n^{(1)})=0.
\]
Since $(F_n^{(1)},\mathcal T_n^{(1)})
\law(F_n^{(2)},\mathcal T_n^{(2)})
\law(F_n,\mathcal T_n)$,
by \eqref{eq:bias-finite-entropy-derivative},
\begin{equation}\label{eq:bias-derivative-join}
H_{1,p}'(2n)
=2H_{1,p}'(n)-\E(R\mathcal T_{2n}).
\end{equation}
By \eqref{eq:bias-derivative-join}, Cauchy--Schwarz,
\eqref{eq:join-tail} and \eqref{eq:bias-score-L2},
\begin{align}
\left|
\frac{H_{1,p}'(2n)}{2n}-\frac{H_{1,p}'(n)}n
\right|
=\frac{|\E(R\mathcal T_{2n})|}{2n}\le\frac{\|R\|_2\|\mathcal T_{2n}\|_2}{2n}\le\frac{\log K(n)+\sqrt2}{\sqrt{2np(1-p)}}.
\label{eq:bias-dyadic-derivative}
\end{align}
Summing \eqref{eq:bias-dyadic-derivative}
over dyadic lengths, by \eqref{eq:variance-remainder},
\begin{equation}\label{eq:bias-derivative-series}
\sum_{j\ge0}
\left|
\frac{H_{1,p}'(2^{j+1}n)}{2^{j+1}n}
-\frac{H_{1,p}'(2^jn)}{2^jn}
\right|
\le\frac{\mathfrak{e}_n}{\sqrt{p(1-p)}}.
\end{equation}
Since $p(1-p)$ is bounded away from zero on every
compact subinterval of $(0,1)$ and
$\mathfrak{e}_{2^mn}\to0$ as $m\to\infty$,
applying \eqref{eq:bias-derivative-series} with
$n$ replaced by $2^mn$ shows that the derivatives
of $H_{1,p}(2^jn)/(2^jn)$ converge uniformly
on each such interval.
By \eqref{eq:finite-entropy-error},
\[
\frac{H_{1,p}(2^jn)}{2^jn}
\longrightarrow h_1(p).
\]
For each $j\ge0$, the function
$p\mapsto H_{1,p}(2^jn)/(2^jn)$ is continuously
differentiable on $(0,1)$.
The sequence $H_{1,p}'(2^jn)/(2^jn)$ converges
uniformly on every compact subinterval of $(0,1)$.
Hence, by \cite[Theorem~7.17]{RudinPMA},
\begin{equation}\label{eq:bias-derivative-limit}
h_1'(p)=
\lim_{j\to\infty}\frac{H_{1,p}'(2^jn)}{2^jn}.
\end{equation}
The locally uniform convergence in
\eqref{eq:bias-derivative-limit} gives
$h_1'\in C(0,1)$.
Hence, $h_1\in C^1(0,1)$.
By \eqref{eq:bias-derivative-limit} and
\eqref{eq:bias-derivative-series},
\begin{align*}
\left|h_1'(p)-\frac{H_{1,p}'(n)}n\right|
\le
\sum_{j\ge0}
\left|
\frac{H_{1,p}'(2^{j+1}n)}{2^{j+1}n}
-\frac{H_{1,p}'(2^jn)}{2^jn}
\right|\le\frac{\mathfrak{e}_n}{\sqrt{p(1-p)}}.
\end{align*}
Together with \eqref{eq:variance-remainder},
this proves \eqref{eq:bias-derivative-error}.

Since $S_n=s_n(U)$, by
\eqref{eq:rare-information-definition} and
\eqref{eq:log-endpoint-mass},
\begin{equation}\label{eq:rare-information-identity}
L=-\log\frac{b_p(U)}{a_{n,p}(S_n)}
=F_n-\log b_p(U).
\end{equation}
By \eqref{eq:bias-finite-entropy-derivative},
\eqref{eq:bias-word-entropy-derivative} and
\eqref{eq:rare-information-identity},
\begin{equation}\label{eq:bias-entropy-gap-derivative}
nH'(p)-H_{1,p}'(n)
=\E[(F_n-\log b_p(U))\mathcal T_n]
=\E(L\mathcal T_n).
\end{equation}
By \eqref{eq:bias-derivative-error},
\eqref{eq:bias-entropy-gap-derivative},
Cauchy--Schwarz and \eqref{eq:bias-score-L2},
\begin{align}
|h_1'(p)-H'(p)|
&\le
\left|h_1'(p)-\frac{H_{1,p}'(n)}n\right|
+\left|\frac{H_{1,p}'(n)}n-H'(p)\right|
\notag\\
&\le
\frac{\mathfrak{e}_n}{\sqrt{p(1-p)}}
+\frac{\|L\|_2\|\mathcal T_n\|_2}{n}
\notag\\
&\ll_\beta
\frac{\log(2n)+\|L\|_2}{\sqrt{np(1-p)}}.
\label{eq:bias-derivative-comparison}
\end{align}

For $0<p\le1/2$, we choose
\begin{equation}\label{eq:rare-bias-length}
n=\lceil p^{-2}\rceil,\qquad
1\le np^2\le1+p^2.
\end{equation}
With $k$ as in \eqref{eq:rare-mark-spacing}, let
$M=\sum_{j=0}^{n-1}\mathsf M_j$.
Since $t=p$, by \eqref{eq:rare-mark-probability}
and \eqref{eq:rare-mark-independence},
\[
\E(\mathsf M_i\mathsf M_j)
\le
\begin{cases}
2(k-1)p^2, & |i-j|<2k,\\
4(k-1)^2p^4, & |i-j|\ge2k.
\end{cases}
\]
There are at most $(4k-1)n$ ordered pairs
$(i,j)$ with $|i-j|<2k$.
Hence, by \eqref{eq:rare-bias-length},
\begin{align}
\E M^2
=\sum_{0\le i,j<n}\E(\mathsf M_i\mathsf M_j)
\ll_\beta np^2+n^2p^4
\ll_\beta1.
\label{eq:rare-mark-second-moment}
\end{align}
By \eqref{eq:rare-reference-law} and
$-\log(1-p^2)\le2p^2$,
\begin{equation}\label{eq:rare-reference-log-bound}
-\log Q(\mathbf M)
=2M\log(1/p)-(n-M)\log(1-p^2)
\le2M\log(1/p)+2np^2.
\end{equation}
Taking expectations in \eqref{eq:marks-reference}
and using $x_+^2\le2e^x$ for $x\in\R$, we obtain
\begin{equation}\label{eq:rare-positive-part-L2}
\|(L+\log Q(\mathbf M))_+\|_2^2
\le2\E[e^LQ(\mathbf M)]
\le2.
\end{equation}
Since
\[
0\le L\le-\log Q(\mathbf M)
+(L+\log Q(\mathbf M))_+,
\]
by Minkowski's inequality,
\eqref{eq:rare-reference-log-bound},
\eqref{eq:rare-positive-part-L2},
\eqref{eq:rare-mark-second-moment} and
\eqref{eq:rare-bias-length},
\begin{align}
\|L\|_2
&\le\|-\log Q(\mathbf M)\|_2
+\|(L+\log Q(\mathbf M))_+\|_2\notag\\
&\le2\|M\|_2\log(1/p)+2np^2+\sqrt2\notag\\
&\ll_\beta\log(1/p).
\label{eq:rare-information-L2}
\end{align}
By \eqref{eq:rare-bias-length},
\[
\log(2n)\le\log(4p^{-2})\ll\log(1/p),
\qquad
\frac1{\sqrt{np(1-p)}}
\le\sqrt{\frac p{1-p}}
\ll\sqrt p.
\]
Combining these estimates with
\eqref{eq:rare-information-L2} and
\eqref{eq:bias-derivative-comparison}, we obtain
\[
|h_1'(p)-H'(p)|
\ll_\beta\sqrt p\log(1/p).
\]
This proves \eqref{eq:rare-bias-derivative}.

Finally, since $1-U_j$ are independent
Bernoulli$(1-p)$ random variables,
by Definition~\ref{def:word-sums} and \eqref{eq:endpoint-bias-symmetry},
\begin{equation}\label{eq:bias-mass-reflection}
a_{n,p}(x)
=a_{n,1-p}\left(\sum_{j=0}^{n-1}\beta^j-x\right).
\end{equation}
Hence, $H_{1,p}(n)=H_{1,1-p}(n)$. By
Proposition~\ref{prop:finite-entropy-rate},
$h_1(p)=h_1(1-p)$.
Since $H(p)=H(1-p)$, we have
\[
h_1'(p)-H'(p)
=-\bigl(h_1'(1-p)-H'(1-p)\bigr).
\]
Thus, \eqref{eq:rare-bias-derivative} implies
\eqref{eq:rare-bias-derivative-reflected}.
\end{proof}

\section*{Entropy gaps near deterministic biases}

\begin{lemma}\label{lem:joint-corner}
We use the assumptions and notation of
Proposition~\ref{prop:finite-entropy-rate}.
For $0<p<1$ and $1<q<\infty$, we set
\[
a=1-\frac1q,\qquad
t=\min(p,1-p),\qquad
G(p,a)=\frac{h_1(p)-h_q(p)}{aH(p)}.
\]
There exists $p_{\rm small}(\beta)\in(0,1/2)$
such that, for $0<p\le p_{\rm small}(\beta)$
and $B>0$ with $Ba<1$,
\begin{equation}\label{eq:rare-tilt}
\frac{h_1(p)-h_q(p)}a
\ge p\left(
\frac34 B\log(1/p)-\frac{B^2}{1-p}
\right).
\end{equation}
Moreover, for $0<t\le p_{\rm small}(\beta)$,
\begin{equation}\label{eq:joint-corner}
G(p,a)\ge
\frac1{32}\min\{1/a,\log(1/t)\}.
\end{equation}
In particular, $G(p,a)\to+\infty$ as
$q\downarrow1$ and $t\downarrow0$.
\end{lemma}

\begin{proof}
By \eqref{eq:rare-bias-derivative},
$h_1'(u)\sim\log(1/u)$ as $u\downarrow0$.
We choose $p_{\rm small}(\beta)\in(0,e^{-1})$
such that
\begin{equation}\label{eq:rare-bias-derivative-lower}
h_1'(u)\ge\frac34\log(1/u),
\qquad 0<u\le p_{\rm small}(\beta).
\end{equation}
For $0<p\le p_{\rm small}(\beta)$ and $B>0$
with $Ba<1$, we set $p'=(1-Ba)p$.
Then $0<p'<p$.
By Proposition~\ref{prop:bias-derivative} and
\eqref{eq:rare-bias-derivative-lower},
\begin{align}
h_1(p)-h_1(p')
&=\int_{p'}^p h_1'(u)\,\mathrm du\notag\\
&\ge\frac34(p-p')\log(1/p)\notag\\
&=\frac34 Bap\log(1/p).
\label{eq:rare-bias-shannon-decrease}
\end{align}
By \eqref{eq:bias-all-orders},
\begin{equation}\label{eq:rare-bias-comparison-cost}
h_q(p)-h_1(p')
\le\frac{(p'-p)^2}{ap(1-p)}
=\frac{B^2ap}{1-p}.
\end{equation}
Subtracting \eqref{eq:rare-bias-comparison-cost}
from \eqref{eq:rare-bias-shannon-decrease}
and dividing by $a$ proves \eqref{eq:rare-tilt}.

We now take
\[
B=\frac14\min\{1/a,\log(1/p)\}.
\]
Then $Ba\le1/4$ and $B\le\log(1/p)/4$.
Since $p\le1/2$, by \eqref{eq:rare-tilt},
\begin{align}
\frac{h_1(p)-h_q(p)}a
&\ge p\left(\frac34 B\log(1/p)-2B^2\right)
\notag\\
&\ge\frac14 pB\log(1/p).
\label{eq:rare-uniform-gap}
\end{align}
Since $-(1-p)\log(1-p)\le p$ and $\log(1/p)\ge1$,
\begin{equation}\label{eq:rare-binary-entropy}
p\log(1/p)
\le H(p)
\le p(\log(1/p)+1)
\le2p\log(1/p).
\end{equation}
Hence, by \eqref{eq:rare-uniform-gap} and
\eqref{eq:rare-binary-entropy},
\[
G(p,a)
\ge\frac B8
=\frac1{32}\min\{1/a,\log(1/p)\}.
\]
This proves \eqref{eq:joint-corner} for
$0<p\le p_{\rm small}(\beta)$.

By \eqref{eq:bias-mass-reflection},
$H_{q,p}(n)=H_{q,1-p}(n)$.
Hence, by Proposition~\ref{prop:finite-entropy-rate},
$h_q(p)=h_q(1-p)$.
Since $H(p)=H(1-p)$, we have
$G(p,a)=G(1-p,a)$.
Thus \eqref{eq:joint-corner} holds for
$0<t\le p_{\rm small}(\beta)$.
As $q\downarrow1$ and $t\downarrow0$,
both $1/a$ and $\log(1/t)$ tend to infinity.
The last assertion follows from \eqref{eq:joint-corner}.
\end{proof}

\begin{proposition}\label{prop:largest-atom}
Let $\beta>1$.
We use the notation of Definition~\ref{def:word-sums}
and set $t=\min(p,1-p)$ for $p\in[0,1]$.
Let $M\ge1$ be an integer such that
\begin{equation}\label{eq:largest-atom-spacing}
r^M<1-r.
\end{equation}
If $t\le1/(M+1)$, then for every $n\ge1$,
\begin{equation}\label{eq:largest-atom-mass}
\max_{x\in\A_n}a_{n,p}(x)=(1-t)^n,
\qquad
H_{\infty,p}(n)=-n\log(1-t).
\end{equation}
In particular,
\begin{equation}\label{eq:largest-atom-rate}
h_\infty(p)
=\lim_{n\to\infty}\frac{H_{\infty,p}(n)}n
=-\log(1-t).
\end{equation}
\end{proposition}

\begin{proof}
By \eqref{eq:bias-mass-reflection},
\[
\max_{x\in\A_n}a_{n,p}(x)
=\max_{x\in\A_n}a_{n,1-p}(x).
\]
Hence, we may assume $p=t$.
By \eqref{eq:word-reversal},
$S_n\law\beta^{n-1}X_n$, so it suffices to consider
the largest mass of $X_n$.

Setting $X_0=0$, we prove by induction on $n$ that
\begin{equation}\label{eq:largest-atom-induction}
\Prob(X_n=x)\le(1-t)^n,
\qquad x\in\R.
\end{equation}
The case $n=0$ is immediate.
Suppose that \eqref{eq:largest-atom-induction}
holds at every length smaller than $n$.

If $x<1$, then $X_n=x$ implies $U_0=0$.
By independence of $U_0$ and $(U_j)_{j=1}^{n-1}$,
and by \eqref{eq:largest-atom-induction} at length
$n-1$,
\[
\Prob(X_n=x)
=(1-t)\Prob(X_{n-1}=x/r)
\le(1-t)^n.
\]

If $x\ge1$, by \eqref{eq:largest-atom-spacing},
\[
\sum_{j=M}^{\infty}r^j
=\frac{r^M}{1-r}<1.
\]
If $X_n=x\ge1$, then
$U_0=\cdots=U_{k-1}=0$ and $U_k=1$
for some $0\le k<\min\{M,n\}$.
For such $k$,
\[
X_n
=r^k+r^{k+1}
\sum_{j=0}^{n-k-2}U_{k+1+j}r^j,
\]
where the sum has the law of $X_{n-k-1}$.
By independence and \eqref{eq:largest-atom-induction}
at length $n-k-1$,
\begin{align*}
\Prob(X_n=x)
&=t\sum_{k=0}^{\min\{M,n\}-1}
(1-t)^k
\Prob\left(
X_{n-k-1}=\frac{x-r^k}{r^{k+1}}
\right)\\
&\le t\sum_{k=0}^{\min\{M,n\}-1}
(1-t)^k(1-t)^{n-k-1}\\
&\le Mt(1-t)^{n-1}\\
&\le(1-t)^n,
\end{align*}
since $Mt\le1-t$.
This proves \eqref{eq:largest-atom-induction}.

Since
\[
\Prob(X_n=0)
=\Prob(U_0=\cdots=U_{n-1}=0)
=(1-t)^n,
\]
the upper bound in \eqref{eq:largest-atom-induction}
is attained.
By \eqref{eq:word-reversal} and
\eqref{eq:bias-mass-reflection},
\[
\max_{x\in\A_n}a_{n,p}(x)
=\max_{x\in\A_n}a_{n,t}(x)
=\max_{y\in\R}\Prob(X_n=y)
=(1-t)^n.
\]
The definition of $H_{\infty,p}(n)$ gives
\eqref{eq:largest-atom-mass}, and dividing by $n$
gives \eqref{eq:largest-atom-rate}.
\end{proof}

Proposition~\ref{prop:largest-atom} does not
determine the largest range of $t$ for which
\eqref{eq:largest-atom-rate} holds.

\begin{proposition}\label{prop:least-normalized-gap}
We use the assumptions and notation of
Lemma~\ref{lem:joint-corner}, allowing $q=\infty$
with $a=1$.
There exists $\epsilon_\beta\in(0,1/2)$ such that,
whenever $0<t\le\epsilon_\beta$, the minimum of
$G(p,a)$ over $0<a\le1$ is attained uniquely at $a=1$.
Moreover,
\begin{equation}\label{eq:least-normalized-gap}
\min_{0<a\le1}G(p,a)
=G(p,1)
=\frac{h_1(p)-h_\infty(p)}{H(p)}
\longrightarrow1
\qquad(t\downarrow0).
\end{equation}
For every such $p$,
\begin{equation}\label{eq:least-normalized-gap-margin}
\inf_{0<a<1}\bigl(G(p,a)-G(p,1)\bigr)=0.
\end{equation}
\end{proposition}

\begin{proof}
By \eqref{eq:bias-mass-reflection},
$G(p,a)=G(1-p,a)$, so it suffices to consider
$0<p\le1/2$.
By \eqref{eq:rare-rate}, \eqref{eq:rare-binary-entropy}
and \eqref{eq:largest-atom-rate},
\begin{equation}\label{eq:least-gap-rate-asymptotics}
h_1(p)\sim H(p)\sim p\log(1/p),
\qquad
h_\infty(p)=-\log(1-p)\sim p
\quad(p\downarrow0).
\end{equation}
In particular, for all sufficiently small $p$,
\begin{equation}\label{eq:least-gap-rate-ratio}
h_1(p)>3h_\infty(p).
\end{equation}

For $1<q<2$, we have $0<a<1/2$.
Taking $B=2$ in \eqref{eq:rare-tilt},
for all sufficiently small $p$, uniformly in
$1<q<2$,
\begin{align*}
\frac{h_1(p)-h_q(p)}a
&\ge p\left(\frac32\log(1/p)-\frac4{1-p}\right)
\\
&>p(\log(1/p)+1)
\ge H(p),
\end{align*}
where the last inequality follows from
\eqref{eq:rare-binary-entropy}.
Hence, by \eqref{eq:positive-rates},
\begin{equation}\label{eq:least-gap-small-orders-comparison}
G(p,a)>1\ge G(p,1).
\end{equation}

By \eqref{eq:entropy-largest-mass}, for every $1<q<\infty$, we have
\[
H_{\infty,p}(n)
\le H_{q,p}(n)
\le\frac q{q-1}H_{\infty,p}(n).
\]
Dividing by $n$ and letting $n\to\infty$,
by Proposition~\ref{prop:finite-entropy-rate},
we recover \eqref{eq:rate-largest-mass}:
\begin{equation}\label{eq:infinity-rate-comparison}
h_\infty(p)\le h_q(p)
\le\frac q{q-1}h_\infty(p).
\end{equation}
Thus, for $2\le q<\infty$,
\[
q\bigl(h_q(p)-h_\infty(p)\bigr)
\le\frac q{q-1}h_\infty(p)
\le2h_\infty(p).
\]
Since $a=1-1/q$, by \eqref{eq:least-gap-rate-ratio},
\begin{align}
G(p,a)-G(p,1)
&=
\frac{
h_1(p)-h_\infty(p)
-q(h_q(p)-h_\infty(p))
}{(q-1)H(p)}
\notag\\
&\ge
\frac{h_1(p)-3h_\infty(p)}
{(q-1)H(p)}
>0.
\label{eq:least-gap-large-orders-comparison}
\end{align}

We may therefore choose $\epsilon_\beta\in(0,1/2)$
independently of $q$ such that
\eqref{eq:least-gap-small-orders-comparison} and
\eqref{eq:least-gap-large-orders-comparison}
hold for $0<p\le\epsilon_\beta$.
Hence the minimum of $G(p,a)$ is attained uniquely
at $a=1$.
By \eqref{eq:least-gap-rate-asymptotics},
\[
G(p,1)
=\frac{h_1(p)}{H(p)}
-\frac{h_\infty(p)}{H(p)}
\longrightarrow1
\qquad(p\downarrow0).
\]
This proves \eqref{eq:least-normalized-gap}.

Finally, by \eqref{eq:infinity-rate-comparison},
$h_q(p)\to h_\infty(p)$ as $q\to\infty$.
Consequently, $G(p,a)\to G(p,1)$ as $a\uparrow1$,
which proves \eqref{eq:least-normalized-gap-margin}
and completes the proof.
\end{proof}
\section*{Finite criteria for uniform separation}

\begin{theorem}\label{thm:joint-finite-criterion}
Let $\beta\in(1,2)$ be a Salem number.
We use the notation of
Proposition~\ref{prop:least-normalized-gap} and write
\[
D_q(p)=D_q(\nu_{\beta,p}),\qquad
a=1-\frac1q,
\]
with $1/\infty=0$.
Choose $0<\epsilon<1/2$ with
$H(\epsilon)<\log\beta$ and set
$J=[\epsilon,1-\epsilon]$.
Let $\sigma_n$ and $\mathfrak{e}_n$ be as in
\eqref{eq:standard-deviation-definition}
and \eqref{eq:variance-remainder}, respectively.
Then the following conditions are equivalent:
\begin{enumerate}
\item There exists an integer $N\ge1$ such that
\[
\max_{p\in[0,1]}H_{1,p}(N)<N\log\beta.
\]

\item There exists an integer $n\ge1$ such that
\[
\min_{p\in J}\sigma_n(p)>\mathfrak{e}_n.
\]

\item
\[
\inf_{\substack{0<p<1\\0<a\le1}}G(p,a)>0.
\]

\item There exists $c>0$ such that, for every
$0<p<1$ and $1<q\le\infty$,
\begin{equation}\label{eq:joint-dimension-comparison}
D_q(p)\le(1-ca)D_1(p).
\end{equation}
\end{enumerate}
\end{theorem}

\begin{proof}
Such an $\epsilon$ exists by continuity of $H$
and $H(0)=0$.
By \eqref{eq:finite-entropy-error} and the uniform convergence in
\eqref{eq:entropy-rate-uniform},
\[
0\le
\max_{p\in[0,1]}\frac{H_{1,p}(N)}N
-\max_{p\in[0,1]}h_1(p)
\le\frac{\log K(N)}N
\longrightarrow0.
\]
Since $h_1$ is continuous on $[0,1]$
by Proposition~\ref{prop:finite-entropy-rate},
the extreme value theorem~\cite[Theorem~4.16]{RudinPMA}
shows that (1) is equivalent to
\begin{equation}\label{eq:joint-strict-shannon-loss}
h_1(p)<\log\beta,
\qquad p\in[0,1].
\end{equation}

By \eqref{eq:entropy-rate-limit}, $h_1(p)\le H_{1,p}(1)=H(p)$
for all $p\in[0,1]$. Since $H$ is symmetric about $1/2$
and increasing on $[0,1/2]$, we have
\[
h_1(p)\le H(p)\le H(\epsilon)<\log\beta
\qquad(p\in[0,1]\setminus J).
\]
By \eqref{eq:zero-variance-full-entropy}
and continuity of $\sigma$,
\eqref{eq:joint-strict-shannon-loss} is therefore
equivalent to $\min_{p\in J}\sigma(p)>0$.
Moreover, \eqref{eq:variance-remainder} gives
\begin{equation}\label{eq:joint-variance-minimum}
\left|
\min_{p\in J}\sigma_n(p)
-\min_{p\in J}\sigma(p)
\right|
\le\mathfrak{e}_n\longrightarrow0.
\end{equation}
If $\min_{p\in J}\sigma(p)>0$, we choose $n$ with
$2\mathfrak{e}_n<\min_{p\in J}\sigma(p)$
and obtain (2).
Conversely, (2) and
\eqref{eq:joint-variance-minimum} give
$\min_{p\in J}\sigma(p)>0$.
Thus (1) and (2) are equivalent.

We now assume \eqref{eq:joint-strict-shannon-loss}.
By \eqref{eq:least-normalized-gap}, we may choose
$0<\eta<1/2$ such that
\begin{equation}\label{eq:joint-boundary-gap}
G(p,a)\ge\frac12,
\qquad
0<\min(p,1-p)\le\eta,\quad 0<a\le1.
\end{equation}
Set $I=[\eta,1-\eta]$.
By \eqref{eq:zero-variance-full-entropy}
and continuity of $\sigma$,
\[
m=\min_{p\in I}\sigma^2(p)>0.
\]
By the uniform estimate
\eqref{eq:order-one-slope-error},
there exists $q_0\in(1,2]$ such that
\[
h_1(p)-h_q(p)\ge\frac m4(q-1),
\qquad p\in I,\quad 1<q\le q_0.
\]
Since $h_q(p)$ is nonincreasing in $q$,
$q_0-1\le1$ and $a=1-1/q$, we obtain
\begin{equation}\label{eq:joint-interior-gap}
\begin{aligned}
h_1(p)-h_q(p)
&\ge\frac m4\min\{q-1,q_0-1\}\\
&\ge\frac m4(q_0-1)a
\end{aligned}
\end{equation}
for every $p\in I$ and $1<q\le\infty$.
Since $H(p)\le\log2$,
combining \eqref{eq:joint-boundary-gap}
and \eqref{eq:joint-interior-gap} gives
\begin{equation}\label{eq:joint-positive-gap}
\inf_{\substack{0<p<1\\0<a\le1}}G(p,a)
\ge
\min\left\{
\frac12,\frac{m(q_0-1)}{4\log2}
\right\}>0.
\end{equation}
This proves (3).

Assume (3) with lower bound $c>0$.
By the definition of $G$ and
\eqref{eq:positive-rates},
\[
h_1(p)-h_q(p)
\ge caH(p)\ge ca h_1(p).
\]
Thus \eqref{eq:dimension-dictionary} gives (4).

Finally, assume (4).
By \eqref{eq:dimension-dictionary}, for every
$0<p<1$ and $1<q<\infty$,
\[
\frac{h_1(p)-h_q(p)}{q-1}
\ge\frac cq h_1(p).
\]
Letting $q\downarrow1$ and applying
\eqref{eq:order-one-right-derivative}
and \eqref{eq:positive-rates}, we obtain
\[
\frac{\sigma^2(p)}2\ge c h_1(p)>0.
\]
By \eqref{eq:zero-variance-full-entropy},
$h_1(p)<\log\beta$ for every $0<p<1$.
Since $h_1(0)=h_1(1)=0$,
\eqref{eq:joint-strict-shannon-loss} holds.
This completes the proof.
\end{proof}

\clearpage
\part{Dimension loss for the quartics}\label{part:quartics}
\chapter{Fourier coefficients and finite entropy}\label{ch:fourier}
\setcounter{secnumdepth}{1}

For each of the two quartic bases \(\beta\) in Theorem~\ref{thm:B},
we seek a single block length \(N\) for which
\[
\max_{0\le p\le1} H_{1,p}(N)<N\log\beta .
\]
This is condition~(1) of Theorem~\ref{thm:joint-finite-criterion}.
By \eqref{eq:typical-block-cover}, the same inequality gives an
upper bound for the Hausdorff dimension that is uniform in \(p\)
and strictly less than one.

\section*{Comparing Fourier moduli at different biases}
\label{sec:fourier-weights}

We shall use lower bounds for the modulus of the Fourier
transform of \(\nu_{\beta,p}\) to obtain an upper bound for
\(H_{1,p}(N)\).

For a probability measure \(\mu\) on \(\R\), we write
\[
\widehat\mu(t)=\int_{\R}e^{itx}\,d\mu(x)
\qquad(t\in\R).
\]
We first study how \(|\widehat\nu_{\beta,p}(t)|\) varies
with \(p\) when \(\beta\) and \(t\) are fixed.
For this comparison, we assume only that \(\beta>1\).

\begin{lemma}\label{lem:signed-factors}
Let \(\beta>1\) and \(p\in[0,1]\). Put \(r=\beta^{-1}\) and
\(L_\beta=(1-r)^{-1}\). With \(U_k\), \(X\) and \(X_N\) as in
Definition~\ref{def:word-sums}, we define
\[
\begin{aligned}
W   &:=\sum_{k=0}^{\infty}(2U_k-1)r^k
=2X-L_\beta,\\
W_N &:=\sum_{k=0}^{N-1}(2U_k-1)r^k
=2X_N-L_\beta(1-r^N).
\end{aligned}
\]
Then \(H_1(W_N)=H_1(X_N)=H_{1,p}(N)\) for every \(N\ge1\).

Write \(\varphi_p(t)=\E[e^{itW}]\) for the characteristic
function of \(W\). Then for every \(t\in\R\),
\begin{equation}\label{eq:signed-binary-fourier}
\varphi_p(t)=e^{-itL_\beta}\widehat\nu_{\beta,p}(2t)
=\prod_{k=0}^{\infty}\big((1-p)e^{-itr^k}+pe^{itr^k}\big).
\end{equation}
In particular,
\begin{equation}\label{eq:fair-fourier-minimal}
|\varphi_p(t)|^2
=\prod_{k=0}^{\infty}\big(1-4p(1-p)\sin^2(tr^k)\big)
\ge\prod_{k=0}^{\infty}\cos^2(tr^k)
=|\varphi_{1/2}(t)|^2.
\end{equation}
\end{lemma}

\begin{proof}
Since $(U_k)_{k\ge0}$ are independent and identically distributed,
the vectors \((U_0,\ldots,U_{N-1})\) and
\((U_{N-1},\ldots,U_0)\) have the same distribution. Thus
\[
S_N=\sum_{k=0}^{N-1}U_k\beta^k
\law\sum_{k=0}^{N-1}U_{N-1-k}\beta^k
=\beta^{N-1}X_N,
\]
where the last equality follows from \eqref{eq:word-reversal}.
Both \(W_N\) and \(\beta^{N-1}X_N\) are injective affine functions
of \(X_N\). Hence
\[
H_1(W_N)=H_1(X_N)=H_1(S_N)=H_{1,p}(N).
\]

Fix \(t\in\R\). The first equality in \eqref{eq:signed-binary-fourier}
follows from \(W=2X-L_\beta\). Since the digits are independent,
we have
\[
\E e^{itW_N}
=\prod_{k=0}^{N-1}\E e^{it(2U_k-1)r^k}
=\prod_{k=0}^{N-1}\big((1-p)e^{-itr^k}+pe^{itr^k}\big).
\]
Here \(|W-W_N|\le L_\beta r^N\) and \(|e^{itW_N}|=1\).
By the bounded convergence theorem,
\(\E e^{itW_N}\to\varphi_p(t)\) as \(N\to\infty\),
which proves the second equality in \eqref{eq:signed-binary-fourier}.

To compare the moduli, we note that for every \(u\in\R\),
\[
\big|(1-p)e^{-iu}+pe^{iu}\big|^2
=\cos^2u+(2p-1)^2\sin^2u
=1-4p(1-p)\sin^2u\ge\cos^2u.
\]
Equality holds for every \(u\) when \(p=1/2\).
We now take \(u=tr^k\) and multiply the resulting inequalities
over \(k=0,\ldots,N-1\). Letting \(N\to\infty\) yields
\eqref{eq:fair-fourier-minimal}.
\end{proof}

By \eqref{eq:signed-binary-fourier}, we have
\(|\widehat\nu_{\beta,p}(2\xi)|=|\varphi_p(\xi)|\).
Thus at each fixed frequency, the modulus of the Fourier
transform of \(\nu_{\beta,p}\) is smallest at \(p=1/2\).

\section*{A Fourier estimate for the entropy of finite sums}
\label{sec:fourier-entropy}

For \(0\le u\le1/2\), we define
\[
\Psi(u):=\log 2-H\big((1+u)/2\big)
=\tfrac12\big((1+u)\log(1+u)+(1-u)\log(1-u)\big),
\]
where \(H\) is the binary entropy function.
Since \(\Psi(0)=\Psi'(0)=0\) and
\(\Psi''(u)=1/(1-u^2)\ge1\), we have \(\Psi(u)\ge u^2/2\).

\begin{proposition}\label{prop:fourier-entropy}
Let \(\beta>1\) be a Salem number of degree \(d\) and put
\(r=\beta^{-1}\). Fix \(p\in[0,1]\) and let \(\varphi_p\)
be as in Lemma~\ref{lem:signed-factors}.

Let \(M,N\) be positive integers and let \(\lambda>2\).
Suppose that the real frequencies \(\xi_1,\ldots,\xi_M\) satisfy
\begin{equation}\label{eq:fourier-hypotheses}
\xi_1\ge\pi,\qquad
\xi_{j+1}\ge\lambda\xi_j\quad(1\le j<M),\qquad
r^N\xi_M\le1.
\end{equation}
Suppose further that
\(|\varphi_p(\xi_j)|\ge b_j\) for \(1\le j\le M\),
where \(0<b_j\le1/2\).
Then
\begin{equation}\label{eq:fourier-entropy}
H_{1,p}(N)\le N\log\beta-\sum_{j=1}^M\Psi(b_j)
+(d-2)\log N+C_{\beta,\lambda},
\end{equation}
where \(C_{\beta,\lambda}\) is a constant depending only on \(\beta\) and \(\lambda\).
\end{proposition}

\begin{proof}
By Lemma~\ref{lem:signed-factors}, \(H_{1,p}(N)=H_1(W_N)\).
Let \(\mathcal W_N\) denote the support of \(W_N\).
For any positive function \(G\) on \(\R\), we have
\begin{equation}\label{eq:fourier-entropy-comparison}
H_{1,p}(N)+\E\log G(W_N)
=\sum_{x\in\mathcal W_N}\Prob(W_N=x)
\log\frac{G(x)}{\Prob(W_N=x)}
\le\log\!\left(\sum_{x\in\mathcal W_N}G(x)\right),
\end{equation}
where the last step uses Jensen's inequality. Therefore, to prove \eqref{eq:fourier-entropy}, it suffices to find \(G\) such that
\begin{equation}\label{eq:gpart}
\E\log G(W_N)\ge\sum_{j=1}^M\Psi(b_j),
\qquad
\sum_{x\in\mathcal W_N}G(x)
\le e^{C_{\beta,\lambda}}\beta^N N^{d-2}.
\end{equation}

We begin with the first inequality in \eqref{eq:gpart}.
Fix \(1\le j\le M\).
Since \(W_N\) and \(W-W_N\) are independent,
\[
b_j\le|\varphi_p(\xi_j)|
=|\E e^{i\xi_jW}|
=|\E e^{i\xi_jW_N}|\,|\E e^{i\xi_j(W-W_N)}|
\le|\E e^{i\xi_jW_N}|.
\]
Let \(\alpha_j\) be an argument of \(\E e^{i\xi_jW_N}\).
Then
\[
\E\cos(\xi_jW_N-\alpha_j)
=\operatorname{Re}\bigl(e^{-i\alpha_j}\E e^{i\xi_jW_N}\bigr)
=|\E e^{i\xi_jW_N}|\ge b_j.
\]
Put \(v=\cos(\xi_jW_N-\alpha_j)\), so that
\(-1\le v\le1\) and \(\E v\ge b_j\).
By the definition of \(\Psi\),
\[
\begin{aligned}
\Psi(b_j)
&=\frac{1+b_j}{2}\log(1+b_j)
+\frac{1-b_j}{2}\log(1-b_j)\le\frac{1+\E v}{2}\log(1+b_j)
+\frac{1-\E v}{2}\log(1-b_j)\\
&=\E\left[
\frac{1+v}{2}\log(1+b_j)
+\frac{1-v}{2}\log(1-b_j)
\right]\le\E\log\left(
\frac{1+v}{2}(1+b_j)+\frac{1-v}{2}(1-b_j)
\right)\\
&=\E\log(1+b_jv).
\end{aligned}
\]
The first inequality follows from \(\E v\ge b_j\) and
\(\log(1-b_j)<0<\log(1+b_j)\).
The second inequality follows from the concavity of the logarithm.

Summing over \(1\le j\le M\), we obtain
\[
\sum_{j=1}^M\Psi(b_j)
\le\E\left[
\sum_{j=1}^M\log\bigl(1+b_j\cos(\xi_jW_N-\alpha_j)\bigr)
\right].
\]
Set
\begin{equation}\label{eq:positive-product}
G(t)=\prod_{j=1}^M\bigl(1+b_j\cos(\xi_jt-\alpha_j)\bigr).
\end{equation}
Since each factor is at least \(1-b_j\ge1/2\),
\(G\) is positive on \(\R\). Hence, with $G$ in \eqref{eq:positive-product}, we have
\begin{equation}\label{eq:fourier-gain}
\E\log G(W_N)\ge\sum_{j=1}^M\Psi(b_j).
\end{equation}
This proves the first inequality in \eqref{eq:gpart}.

We turn to the second inequality in \eqref{eq:gpart}.
By Lemma~\ref{lem:signed-factors},
\(W_N=2X_N-L_\beta(1-r^N)\), where \(L_\beta=(1-r)^{-1}\).
The separation estimate in Lemma~\ref{lem:endpoint-separation}
therefore implies
\[
|x-y|\ge2(\beta-1)r^N N^{-(d-2)}
\qquad(x,y\in\mathcal W_N,\ x\ne y).
\]
We take
\[
h=r^N N^{-(d-2)}\min\{1,2(\beta-1)\}.
\]
Then \(h\le r^N\), and the intervals \([x,x+h)\),
\(x\in\mathcal W_N\), are pairwise disjoint.
Since \(|W_N|\le L_\beta\) and \(h<1\), they all lie in
\([-L_\beta-1,L_\beta+1]\).

With this choice of \(h\), it suffices to bound
\(h\sum_{x\in\mathcal W_N}G(x)\) in terms of
\(\beta\) and \(\lambda\).
Since \(G\) is positive, we can write
\[
h\sum_{x\in\mathcal W_N}G(x)
=\sum_{x\in\mathcal W_N}\int_x^{x+h}
\frac{G(x)}{G(t)}G(t)\,dt.
\]
For \(x\le t<x+h\),
since \(h\xi_M\le r^N\xi_M\le1\), we have
\[
\left|\log\frac{G(x)}{G(t)}\right|
=|\log G(x)-\log G(t)|
\le h\|(\log G)'\|_\infty
\le\frac{\|(\log G)'\|_\infty}{\xi_M}.
\]
By our choice of $G$ in
\eqref{eq:positive-product},
\[
(\log G)'(t)
=-\sum_{j=1}^M
\frac{b_j\xi_j\sin(\xi_jt-\alpha_j)}
{1+b_j\cos(\xi_jt-\alpha_j)}.
\]
For \(1\le j\le M\), we have \(b_j/(1-b_j)\le1\)
and, by \eqref{eq:fourier-hypotheses},
\(\xi_j\le\lambda^{j-M}\xi_M\).
Consequently,
\begin{equation}\label{eq:fourier-derivative}
\|(\log G)'\|_\infty
\le\sum_{j=1}^M\frac{b_j\xi_j}{1-b_j}
\le\sum_{j=1}^M\xi_j
\le\xi_M\sum_{k=0}^{M-1}\lambda^{-k}
\le B_\lambda\xi_M,
\qquad B_\lambda=\frac{\lambda}{\lambda-1}.
\end{equation}
Thus \(G(x)\le e^{B_\lambda}G(t)\) for \(x\le t<x+h\).
We integrate over \([x,x+h)\) and sum over
\(x\in\mathcal W_N\). Since the intervals are disjoint
and \(G\) is positive,
\begin{equation}\label{eq:fourier-sum-bound}
h\sum_{x\in\mathcal W_N}G(x)
\le e^{B_\lambda}\sum_{x\in\mathcal W_N}\int_x^{x+h}G(t)\,dt
\le e^{B_\lambda}\int_{-L_\beta-1}^{L_\beta+1}G(t)\,dt.
\end{equation}

It remains to bound the integral in
\eqref{eq:fourier-sum-bound} independently of \(M\).
Let \(I=[-L_\beta-1,L_\beta+1]\) and put
\(a_k=b_k\cos(\xi_kt-\alpha_k)\) for \(1\le k\le M\).
Then
\[
G(t)=1+\sum_{j=1}^M a_j\prod_{k=1}^{j-1}(1+a_k).
\]
Since \(\cos u=(e^{iu}+e^{-iu})/2\) for $u \in \mathbb{R}$, we have
\begin{equation}\label{eq:fourier-factor-expansion}
1+a_k
=1+\frac{b_k}{2}e^{-i\alpha_k}e^{i\xi_kt}
+\frac{b_k}{2}e^{i\alpha_k}e^{-i\xi_kt},
\qquad 1\le k\le M.
\end{equation}
For \(1\le j\le M\), we write
\[
a_j\prod_{k=1}^{j-1}(1+a_k)
=\sum_{\omega\in F_j}c_{j,\omega}e^{i\omega t},
\]
where \(F_j\) is the set of distinct frequencies in the
expansion of the product on the left.
It follows that
\[
\int_I G(t)\,dt-|I|
=\sum_{j=1}^M\sum_{\omega\in F_j}
c_{j,\omega}\int_I e^{i\omega t}\,dt.
\]
By \eqref{eq:fourier-factor-expansion}, the factor \(a_j\)
contributes \(\pm\xi_j\) to each \(\omega\in F_j\),
while each factor \(1+a_k\) with \(k<j\) contributes
\(0\) or \(\pm\xi_k\).
Hence, by \eqref{eq:fourier-hypotheses},
\[
|\omega|\ge\xi_j-\sum_{k=1}^{j-1}\xi_k
\ge\xi_j\left(1-\sum_{k=1}^{j-1}\lambda^{-k}\right)
\ge\frac{\lambda-2}{\lambda-1}\xi_j>0.
\]
Consequently,
\[
\left|\int_I e^{i\omega t}\,dt\right|
\le\frac{2}{|\omega|}
\le\frac{2(\lambda-1)}{(\lambda-2)\xi_j}.
\]
For the coefficients, the triangle inequality and
\eqref{eq:fourier-factor-expansion} imply
\[
\sum_{\omega\in F_j}|c_{j,\omega}|\le\left(\frac{b_j}{2}+\frac{b_j}{2}\right)
\prod_{k=1}^{j-1}
\left(1+\frac{b_k}{2}+\frac{b_k}{2}\right)=b_j\prod_{k=1}^{j-1}(1+b_k)
\le\frac12\left(\frac32\right)^{j-1}.
\]
Since \(\xi_j\ge\pi\lambda^{j-1}\), we conclude that
\begin{equation}\label{eq:fourier-interval}
\begin{aligned}
\left|\int_I G(t)\,dt-|I|\right|
&\le\sum_{j=1}^M
\frac{2(\lambda-1)}{(\lambda-2)\xi_j}
\sum_{\omega\in F_j}|c_{j,\omega}|\le\frac{\lambda-1}{\pi(\lambda-2)}
\sum_{j=1}^M\left(\frac{3}{2\lambda}\right)^{j-1}\\
&\le\frac{\lambda(\lambda-1)}
{\pi(\lambda-2)(\lambda-3/2)}
=:D_\lambda.
\end{aligned}
\end{equation}
By \eqref{eq:fourier-sum-bound} and \eqref{eq:fourier-interval},
\begin{equation}\label{eq:fourier-integral}
\sum_{x\in\mathcal W_N}G(x)
\le\frac{e^{B_\lambda}}{h}\bigl(2L_\beta+2+D_\lambda\bigr)
=e^{C_{\beta,\lambda}}\beta^N N^{d-2},
\end{equation}
where
\begin{equation}\label{eq:fourier-cost}
C_{\beta,\lambda}=B_\lambda+\log\!\left(
\frac{2L_\beta+2+D_\lambda}{\min\{1,2(\beta-1)\}}
\right).
\end{equation}
This proves the second inequality in \eqref{eq:gpart}.
The proposition now follows from
\eqref{eq:fourier-entropy-comparison}.
\end{proof}

\section*{Dimension drop and the choice of frequencies}
\label{sec:dimension-frequencies}

Let \(\beta>5/3\) be a quartic Salem number
and let \(\lambda\ge25/9\). Then
\[
L_\beta<\frac52,\qquad
\min\{1,2(\beta-1)\}=1.
\]
By \eqref{eq:fourier-derivative} and
\eqref{eq:fourier-interval},
\[
B_\lambda=\frac{\lambda}{\lambda-1}
\le\frac{25}{16},
\qquad
D_\lambda=
\frac{1}{\pi}
\frac{\lambda}{\lambda-2}
\frac{\lambda-1}{\lambda-3/2}
\le\frac{800}{161\pi}.
\]
Thus \eqref{eq:fourier-cost} gives
\begin{equation}\label{eq:fourier-cost-four}
C_{\beta,\lambda}
\le\frac{25}{16}
+\log\left(7+\frac{800}{161\pi}\right)
<4.
\end{equation}

Suppose that \(\xi_1,\ldots,\xi_M\) satisfy
\eqref{eq:fourier-hypotheses} and
\[
|\varphi_{1/2}(\xi_j)|\ge a
\qquad(1\le j\le M)
\]
for some \(0<a\le1/2\).
By \eqref{eq:fair-fourier-minimal},
\[
|\varphi_p(\xi_j)|\ge a
\qquad(1\le j\le M,\ p\in[0,1]).
\]
Taking \(b_j=a\) in \eqref{eq:fourier-entropy}
and using \(d=4\), \(\Psi(a)\ge a^2/2\) and
\eqref{eq:fourier-cost-four}, we obtain
\begin{equation}\label{eq:fourier-positive-deficit}
N\log\beta-\max_{0\le p\le1}H_{1,p}(N)
\ge\frac{Ma^2}{2}-2\log N-4.
\end{equation}
If the right-hand side is positive,
\eqref{eq:typical-block-cover} gives
\[
\sup_{0\le p\le1}\dim_{\rm H}\nu_{\beta,p}<1.
\]
To apply \eqref{eq:fourier-positive-deficit},
we need to estimate the cosine product in
\eqref{eq:fair-fourier-minimal}.
For \(x\in\R\), we set
\begin{equation}\label{eq:V-definition}
V(x)=-\log\cos^2(\pi x),
\qquad
V(x)=+\infty\quad(x\in\tfrac12+\Z).
\end{equation}
Then
\[
V\ge0,\qquad V(x+1)=V(x),
\qquad V(x)=O(x^2)\quad(x\to0).
\]

Let \(c\ne0\) and let \(Y_j\in\R\) satisfy
\(Y_j\equiv c\beta^j\pmod1\) for \(j\in\Z\).
By \eqref{eq:fair-fourier-minimal} and
\eqref{eq:V-definition}, for every integer \(n\ge0\),
\begin{equation}\label{eq:trajectory-fair-product}
\begin{aligned}
|\varphi_{1/2}(\pi|c|\beta^n)|^2=\prod_{j=-\infty}^{n}\cos^2(\pi c\beta^j)=\exp\left(-\sum_{j=-\infty}^{n}V(Y_j)\right).
\end{aligned}
\end{equation}
Here \(e^{-\infty}=0\).
By \eqref{eq:fair-fourier-minimal} and
\eqref{eq:trajectory-fair-product}, for every \(A\ge0\),
\begin{equation}\label{eq:action-to-modulus}
\sum_{j=-\infty}^{n}V(Y_j)\le A
\quad\Longrightarrow\quad
|\varphi_p(\pi|c|\beta^n)|\ge e^{-A/2}
\qquad(0\le p\le1).
\end{equation}
It remains to choose a fixed \(c\ne0\) so that
\eqref{eq:action-to-modulus} gives the Fourier lower
bounds needed in \eqref{eq:fourier-positive-deficit}.

\clearpage

\chapter{Fourier bounds and dimension drop}\label{ch:orbits}

For each quartic Salem number \(\beta\in(1,2)\),
we construct \(c\in\R\setminus\{0\}\) such that
\[
\sum_{j=-\infty}^{n}V(c\beta^j)=o(\log n)
\qquad(n\to\infty).
\]
By \eqref{eq:action-to-modulus} and
\eqref{eq:fourier-entropy}, the construction gives
\[
\sup_{0\le p\le1}\dim_{\rm H}\nu_{\beta,p}<1.
\]

\section*{Quartic bases and initial orbits}
\label{sec:quartic-initial-orbit}

\begin{proposition}\label{prop:quartic-bases}
There are exactly two quartic Salem numbers in \((1,2)\).
We denote them by \(\beta_1\) and \(\beta_2\).
Their minimal polynomials are
\begin{equation}\label{eq:quartic-bases}
P_1(X)=X^4-X^3-X^2-X+1,\qquad
P_2(X)=X^4-2X^3+X^2-2X+1.
\end{equation}
The two numbers satisfy
\begin{equation}\label{eq:quartic-bounds}
\frac53<\beta_1<2,\qquad \frac{15}{8}<\beta_2<2.
\end{equation}
Exact overlaps first occur at length five for \(\beta_1\)
and at length six for \(\beta_2\).

For each of the two Salem numbers, let \(P\) be its minimal
polynomial and let \(\zeta\) be the root of \(P\) on the unit
circle with \(\operatorname{Im}\zeta>0\). Then \(\zeta\) is not
a root of unity, and
\begin{equation}\label{eq:quartic-conjugate-bounds}
|1-\zeta^2|>\frac32,\qquad |P'(\zeta)|>\frac{16}{3}.
\end{equation}
\end{proposition}

\begin{proof}
Let \(\beta\) be a quartic Salem number in \((1,2)\) with minimal
polynomial \(P\) and conjugate \(\zeta\) in the upper half-plane.
Since \(P\) is reciprocal, \(P(X)=X^4-aX^3+bX^2-aX+1\) for some
\(a,b\in\Z\). By Boyd~\cite[p.~60, (7) and Lemma~1]{Boyd1989},
the possible pairs \((a,b)\) are precisely \((1,-1)\) and \((2,1)\).

To bound \(\beta\), we group the roots of \(P\) into reciprocal pairs
and write
\begin{equation}\label{eq:quartic-factorization}
P(X)=(X^2-uX+1)(X^2-vX+1),\qquad
u=\beta+\beta^{-1}>2,\quad v=\zeta+\bar\zeta<2.
\end{equation}
We have \(u+v=a\) and \(uv=b-2\), so the pairs \((u,v)\)
for \(P_1\) and \(P_2\) are, respectively,
\begin{equation}\label{eq:quartic-traces}
\left(\frac{1+\sqrt{13}}2,\frac{1-\sqrt{13}}2\right)
\quad\text{and}\quad
(1+\sqrt2,1-\sqrt2).
\end{equation}
Since \(x\mapsto x+x^{-1}\) is strictly increasing on \((1,\infty)\),
the lower bounds in \eqref{eq:quartic-bounds} follow from
\[
\frac53+\frac35<\frac{1+\sqrt{13}}2,\qquad
\frac{15}8+\frac8{15}<1+\sqrt2.
\]

If \(\zeta\) were a root of unity, \(P\) would divide \(X^m-1\)
for some integer \(m\ge1\), contrary to \(\beta>1\).
Differentiating \eqref{eq:quartic-factorization} at \(\zeta\)
and using \(|\zeta|=1\), we obtain
\[
P'(\zeta)=(v-u)\zeta(\zeta-\bar\zeta)=(u-v)(1-\zeta^2),
\qquad |1-\zeta^2|^2=4-v^2.
\]
By \eqref{eq:quartic-traces},
\[
4-v^2>\frac94,\quad (u-v)^2=13 \quad(P=P_1),\qquad
4-v^2>\frac{15}4,\quad (u-v)^2=8 \quad(P=P_2).
\]
In both cases \(|P'(\zeta)|^2=(u-v)^2(4-v^2)>117/4>(16/3)^2\),
which proves \eqref{eq:quartic-conjugate-bounds}.

From \(P_1(\beta_1)=0\) and \((1+\beta_2)P_2(\beta_2)=0\) we obtain
\[
\underbrace{1+\beta_1^4}_{10001}
=\underbrace{\beta_1+\beta_1^2+\beta_1^3}_{01110},
\qquad
\underbrace{1+\beta_2^5}_{100001}
=\underbrace{\beta_2+\beta_2^2+\beta_2^3+\beta_2^4}_{011110}.
\]
To rule out shorter overlaps, suppose that \(w,w'\) form an
exact overlap of length \(n\). By Definition~\ref{def:word-sums},
the nonzero polynomial \(F(X)=\sum_{j=0}^{n-1}(w_j-w'_j)X^j\)
vanishes at \(\beta\). Thus \(P\mid F\) and \(4\le\deg F\le n-1\).
If \(n=5\), then \(F=\pm P\), since \(P\) is monic and the
coefficients of \(F\) lie in \(\{-1,0,1\}\).
The coefficient \(-2\) of \(X\) in \(P_2\) rules out length five
at \(\beta_2\).
\end{proof}

The two pairs of words above are the cases \(n=4,5\)
of the pair in Feng and Wang~
\cite[(3.1)]{FengWang2004}.
For the fair law, Feng~\cite[proof of Theorem~1.2]{Feng}
uses the pair of length six at \(\beta_2\).
At \(\beta_1\) he uses the ten words of length fifteen
in Table~1 of~\cite{Feng}, all of which give the same sum.
Feng credits Tsz-Chiu Kwok with the table and some of
the numerical computations.
Mercat~\cite[Proposition~4.23]{Mercat2013} studies the maps
\(x\mapsto\beta_2 x\) and \(x\mapsto\beta_2 x+1\).

Fix \(\beta\in\{\beta_1,\beta_2\}\) and put \(r=\beta^{-1}\).
We use \(P\) and \(\zeta\) as in
Proposition~\ref{prop:quartic-bases}.

Since \(\beta\) is an algebraic unit, for every \(j\in\Z\),
\[
\beta^j+r^j+2\operatorname{Re}(\zeta^j)\in\Z.
\]
Hence
\[
\beta^j\equiv-r^j-2\operatorname{Re}(\zeta^j)\pmod1.
\]
Unlike in the Pisot case~\cite[p.~975]{Erdos1939},
the term \(2\operatorname{Re}(\zeta^j)\) does not tend
to zero as \(j\to+\infty\).
Salem~\cite[Chapter~III, \S\S3 and~5]{Salem1963}
uses multipliers to reduce this oscillation.

We use the shift \(S\) of Lemma~\ref{lem:orbit-reconstruction}.
For a real sequence \((Y_j)_{j\in\Z}\) satisfying
\(Y_j\equiv c\beta^j\pmod1\), the expression in
\eqref{eq:orbit-recurrence} gives
\[
\kappa_j\coloneqq(P(S)Y)_j
\equiv c\beta^jP(\beta)=0\pmod1
\qquad(j\in\Z).
\]
We call the integer-valued sequence \(\kappa=P(S)Y\)
the \emph{forcing term}.

For \(i\in\Z\), we define \(\delta_i\) by
\[
(\delta_i)_j=\mathbf1_{\{j=i\}}
\qquad(j\in\Z).
\]
In the notation of Lindenstrauss and Schmidt
\cite[(2.17)--(2.18)]{LindenstraussSchmidt},
the sequences in the following lemma are
\[
g=w^{\Delta-},\qquad
w^g=w^{\Delta0},\qquad
g-w^g=w^{\Delta+}.
\]

\begin{lemma}\label{lem:unit-forcing}
Let \(\beta,P,\zeta\) be as in
Proposition~\ref{prop:quartic-bases} and put \(r=\beta^{-1}\).
For each root \(\lambda\) of \(P\), write
\(C_\lambda=1/P'(\lambda)\).

\begin{enumerate}
\renewcommand{\labelenumi}{\textup{(\roman{enumi})}}

\item
If \(Z\) is a bounded real solution of \(P(S)Z=0\)
and \(Z_j\to0\) as \(j\to-\infty\) or as \(j\to+\infty\),
then \(Z=0\).

\item
We define the real sequences \(w^g\) and \(g\) on \(\Z\) by
\begin{equation}\label{eq:bounded-unit-solution}
w^g_j=2\operatorname{Re}(C_\zeta\zeta^{j-1}),\qquad
g_j=
\begin{cases}
-C_\beta\beta^{j-1}, & j\le0,\\
C_r r^{j-1}+w^g_j,   & j\ge1.
\end{cases}
\end{equation}
Then \(P(S)g=\delta_0\) and \(\|g\|_\infty<1/2\).
Moreover, for every \(j\in\Z\),
\begin{equation}\label{eq:bounded-reflection}
g_j\equiv-C_\beta\beta^{j-1}\pmod1,\qquad
g_j=g_{4-j}+w^g_j.
\end{equation}

\end{enumerate}
\end{lemma}

\begin{proof}
\textup{(i)} By Lindenstrauss and Schmidt~\cite[(2.14)--(2.15)]{LindenstraussSchmidt}, we may write
\(Z_j=b\zeta^j+\bar b\,\bar\zeta^j\) for some \(b\in\mathbb C\).
For every \(j\in\Z\), we have
\[
|Z_{j+1}-\bar\zeta Z_j|
=|b\zeta^j(\zeta-\bar\zeta)|
=|b|\,|\zeta-\bar\zeta|.
\]
Since \(\zeta\ne\bar\zeta\), the assumed convergence of \(Z_j\)
to zero implies \(b=0\) and hence \(Z=0\).

\textup{(ii)} By Lindenstrauss and Schmidt~\cite[(2.17)--(2.18)]{LindenstraussSchmidt}, \(P(S)g=\delta_0\).
Write \(P(X)=\sum_{k=0}^4a_kX^k\) and set
\(b_j=g_j+C_\beta\beta^{j-1}\) for \(j\in\Z\).
By \eqref{eq:bounded-unit-solution}, \(b_j=0\) for \(j\le0\).
We have \(P(S)b=P(S)g=\delta_0\) since \(P(\beta)=0\).
As \(a_4=1\), we obtain
\begin{equation}\label{eq:unit-nonpositive}
b_{j+4}=(\delta_0)_j-\sum_{k=0}^3a_k b_{j+k}
\qquad(j\in\Z).
\end{equation}
Since the \(a_k\) are integers, it follows by induction that
\(b_j\in\Z\) for all \(j\in\Z\). Hence,
$ g_j\equiv-C_\beta\beta^{j-1}\pmod1$ for $j \in \Z$.

At \(j=-3,-2,-1,0\), \eqref{eq:unit-nonpositive} yields
\(b_1=b_2=b_3=0\) and \(b_4=1\). Hence
\begin{equation}\label{eq:unit-left}
g_j=-C_\beta\beta^{j-1}\quad(j\le3),\qquad
g_4=1-C_\beta\beta^3.
\end{equation}

We now prove $g_j=g_{4-j}+w^g_j$ for $j \in \mathbb{Z}$.
For \(j\in\Z\), let \(f_j=g_{4-j}\).
Since \(a_k=a_{4-k}\) for \(0\le k\le4\), we have
\[
(P(S)f)_j
=\sum_{k=0}^4a_k g_{4-j-k}
=(P(S)g)_{-j}
=(\delta_0)_j
\qquad(j\in\Z).
\]
Since \(P(\zeta)=0\), we also have
\(P(S)(g-w^g)=\delta_0\).
By \eqref{eq:bounded-unit-solution}, both \(f\) and \(g-w^g\)
are bounded and tend to zero as \(j\to+\infty\).
Applying \textup{(i)} to $f - (g-w^g)$, we obtain
\(f=g-w^g\), which proves $g_j=g_{4-j}+w^g_j$ for $j \in \mathbb{Z}$.

It remains to prove that \(\|g\|_\infty<1/2\).
We differentiate \eqref{eq:quartic-factorization} at \(X=r\).
By \eqref{eq:quartic-bounds} and \eqref{eq:quartic-traces},
\[
-P'(r)=(1-r^2)(u-v)
>\min\left\{\frac{16\sqrt{13}}{25},
\frac{322\sqrt2}{225}\right\}>2.
\]
Together with \eqref{eq:quartic-conjugate-bounds}, this implies
\begin{equation}\label{eq:unit-coefficient-bounds}
|C_r|=\frac{1}{|P'(r)|}<\frac12,\qquad
2|C_\zeta|=\frac{2}{|P'(\zeta)|}<\frac38.
\end{equation}

By \eqref{eq:bounded-reflection} with \(j=1\) and
\eqref{eq:bounded-unit-solution}, we have
\(g_3=g_1-w^g_1=C_r\).
Hence \eqref{eq:unit-left} implies
\[
\sup_{j\le3}|g_j|=|g_3|=|C_r|<\frac12.
\]
Since \(r^3<(3/5)^3<1/4\), it follows from
\eqref{eq:bounded-unit-solution} and \eqref{eq:unit-coefficient-bounds} that
\[
\sup_{j\ge4}|g_j|
\le |C_r|r^3+2|C_\zeta|
<\frac18+\frac38=\frac12.
\qedhere
\]
\end{proof}

\begin{definition}\label{def:admissible-orbit}
Let \(\beta\) be either of the two quartic Salem numbers in
\((1,2)\), with \(P\) and \(\zeta\) as in
Proposition~\ref{prop:quartic-bases}. Write \(r=\beta^{-1}\).

Let \(\ell\ge1\) be an integer and set \(I=\{0,\ldots,\ell-1\}\).
We consider a real sequence \(Y=(Y_j)_{j\in\Z}\) such that
\(\kappa=P(S)Y\) is a nonzero integer-valued sequence supported
in \(I\). The interval \(I\) need not be minimal.

For \(\gamma\in\mathbb C\setminus\{0\}\), we define \(w\) and \(H\)
on \(\Z\) by
\begin{equation}\label{eq:orbit-cut}
w_j=2\operatorname{Re}(\gamma\zeta^{j-\ell}),\qquad
H_j=
\begin{cases}
Y_j,     & j<\ell,\\
Y_j-w_j, & j\ge\ell.
\end{cases}
\end{equation}
We write \(\Delta=2|\gamma|\) for the amplitude of \(w\).

We call the data \((Y,H,\gamma,I)\) \emph{admissible} with
parameters \(h>0\) and \(0<\eta<1/4\) if
\begin{equation}\label{eq:orbit-margin}
|H_j|\le\tfrac12-2\eta \quad(j\in\Z),\qquad
\max\{|H_{-n}|,|H_{\ell-1+n}|\}\le hr^n \quad(n\ge1),
\end{equation}
and
\begin{equation} \label{eq:orbit-admissible}
4\Delta<\eta.
\end{equation}
\end{definition}

For admissible data, by \eqref{eq:orbit-cut},
\eqref{eq:orbit-margin} and \eqref{eq:orbit-admissible},
\begin{equation}\label{eq:admissible-Y-bound}
|Y_j|\le|H_j|+\Delta
\le\tfrac12-2\eta+\Delta
<\tfrac12-\eta
\qquad(j\in\Z).
\end{equation}

In the proof of the following lemma, we use the finite sums
of translates of \(g\) from Lindenstrauss and Schmidt
\cite[(4.4)--(4.6)]{LindenstraussSchmidt}.

\begin{lemma}\label{lem:first-forcing}
Let \(\beta\) be either of the two quartic Salem numbers in
\((1,2)\). Let \((Y,H,\gamma,I)\) be admissible with parameters \(h,\eta\)
as in Definition~\ref{def:admissible-orbit}. Put \(c=Y_0\).
Then \(0<|c|\le h\) and
\begin{equation}\label{eq:exact-real-tails}
Y_j=\langle c\beta^j\rangle\qquad(j\in\Z).
\end{equation}
Moreover,
\begin{equation}\label{eq:geometric-tails}
Y_j=c\beta^j\quad(j\le3),\qquad
H_j=H_\ell r^{j-\ell}\quad(j\ge\ell).
\end{equation}
\end{lemma}

\begin{proof}
Write \(\kappa=(\kappa_i)_{i\in\Z}=P(S)Y\) and let \(w\)
be as in \eqref{eq:orbit-cut}.
We first prove that
\begin{equation}\label{eq:orbit-from-forcing}
Y_j=\sum_{i=0}^{\ell-1}\kappa_i g_{j-i}\eqqcolon U_j^-,
\qquad
Y_j-w_j=\sum_{i=0}^{\ell-1}\kappa_i g_{4+i-j}\eqqcolon U_j^+
\qquad(j\in\Z).
\end{equation}
Since \(P(\zeta)=0\), we have \(P(S)w=P(S)w^g=0\).
Thus \(P(S)(Y-w)=P(S)Y=\kappa\).
By Lemma~\ref{lem:unit-forcing}\textup{(ii)},
\[
P(S)g=P(S)(g-w^g)=\delta_0,\qquad
g_j-w^g_j=g_{4-j}\quad(j\in\Z).
\]
Write \(P(X)=\sum_{k=0}^4a_kX^k\).
For \(i\in I\) and \(j\in\Z\), we have
\[
\begin{aligned}
\sum_{k=0}^4a_kg_{j-i+k}
&=(P(S)g)_{j-i}
=(\delta_0)_{j-i}=(\delta_i)_j,\\
\sum_{k=0}^4a_kg_{4+i-j-k}
&=\sum_{k=0}^4a_k(g_{j-i+k}-w^g_{j-i+k})
=(\delta_0)_{j-i}=(\delta_i)_j.
\end{aligned}
\]
By linearity,
\[
P(S)U^-=P(S)U^+
=\sum_{i=0}^{\ell-1}\kappa_i\delta_i=\kappa.
\]
By \eqref{eq:orbit-cut} and \eqref{eq:orbit-margin},
\(Y\) and \(Y-w\) are bounded, with
\[
\lim_{j\to-\infty}Y_j
=\lim_{j\to+\infty}(Y_j-w_j)=0.
\]
Since \(I\) is finite and \(g\) is bounded, \(U^-\) and \(U^+\)
are also bounded.
Moreover, \(g_j\to0\) as \(j\to-\infty\) by \eqref{eq:unit-left},
so
\[
\lim_{j\to-\infty}U_j^-
=\lim_{j\to+\infty}U_j^+=0.
\]
Applying Lemma~\ref{lem:unit-forcing}\textup{(i)} to
\(Y-U^-\) and \(Y-w-U^+\), we obtain
\(Y=U^-\) and \(Y-w=U^+\).
This proves \eqref{eq:orbit-from-forcing}.

For \(i\in I\) and \(j\in\Z\), the congruence in
\eqref{eq:bounded-reflection} and the definition of \(g\) imply
\[
g_{j-i}\equiv -C_\beta\beta^{j-i-1}
=\beta^j g_{-i}\pmod1.
\]
Since the \(\kappa_i\) are integers, the first identity in
\eqref{eq:orbit-from-forcing} yields
\[
Y_j=\sum_{i=0}^{\ell-1}\kappa_i g_{j-i}
\equiv\beta^j\sum_{i=0}^{\ell-1}\kappa_i g_{-i}
=\beta^j Y_0=c\beta^j\pmod1.
\]
By \eqref{eq:admissible-Y-bound}, \(|Y_j|<1/2\) for every
\(j\in\Z\), so \eqref{eq:exact-real-tails} follows.

For \(j\le3\), \eqref{eq:unit-left} implies
\(g_{j-i}=\beta^j g_{-i}\) for every \(i\in I\),
so \(Y_j=c\beta^j\).

For \(j\ge\ell\) and \(i\in I\), we have
\(4+i-j\le4+i-\ell\le3\), so
\(g_{4+i-j}=r^{j-\ell}g_{4+i-\ell}\)
by \eqref{eq:unit-left}.
Thus, by \eqref{eq:orbit-cut} and the second identity in
\eqref{eq:orbit-from-forcing},
\[
H_j=\sum_{i=0}^{\ell-1}\kappa_i g_{4+i-j}
=r^{j-\ell}\sum_{i=0}^{\ell-1}\kappa_i g_{4+i-\ell}
=r^{j-\ell}H_\ell.
\]
Finally, if \(c=0\), then \(Y=0\) by \eqref{eq:exact-real-tails},
contrary to \(\kappa\ne0\).
By \eqref{eq:orbit-margin}, $0<|c|=r^{-1}|Y_{-1}|=r^{-1}|H_{-1}|\le h$.
\end{proof}

We now construct admissible data with arbitrarily small
\(\Delta>0\).

\begin{lemma}\label{lem:initial-orbit}
Let \(\beta\) be either of the two quartic Salem numbers in
\((1,2)\). We use the notation of Lemma~\ref{lem:unit-forcing}.
Set \(\eta_\beta=\tfrac14(\tfrac12-\|g\|_\infty)\).
For each positive even integer \(L\), let
\[
\ell=L+1,\qquad
Y_j=g_{j-L}-g_j\quad(j\in\Z),\qquad
\gamma=C_\zeta(1-\zeta^L).
\]
Let \(I,w,H\) and \(\Delta\) be as in
Definition~\ref{def:admissible-orbit}.

For every \(\varepsilon>0\), there are infinitely many
positive even integers \(L\) for which
\(0<\Delta<\varepsilon\) and the data \((Y,H,\gamma,I)\)
are admissible with \(h=1\) and \(\eta=\eta_\beta\).
\end{lemma}

\begin{proof}
By Lemma~\ref{lem:unit-forcing}\textup{(ii)},
\(\|g\|_\infty<1/2\) and \(P(S)g=\delta_0\). Thus \(0<\eta_\beta<1/4\) and
\(P(S)Y=\delta_L-\delta_0\).
Since \(\zeta\) is not a root of unity by
Proposition~\ref{prop:quartic-bases}, \(\gamma\ne0\).

The second relation in \eqref{eq:bounded-reflection}, applied at
\(j-L\) and \(j\), yields
\begin{equation}\label{eq:two-site-reflection}
Y_j+Y_{L+4-j}=w^g_{j-L}-w^g_j
=2\operatorname{Re}(\gamma\zeta^{j-\ell})=w_j
\qquad(j\in\Z).
\end{equation}
Thus \(H_j=-Y_{L+4-j}\) for \(j\ge\ell\) by \eqref{eq:orbit-cut}.
For \(j\le3\), it follows from \eqref{eq:unit-left} that
\begin{equation}\label{eq:initial-left-tail}
g_j=g_3r^{3-j},\qquad
Y_j=-(1-r^L)g_j=Y_3r^{3-j}.
\end{equation}
For \(n\ge1\), we therefore have
\[
H_{-n}=Y_{-n}=Y_3r^{n+3},\qquad
H_{L+n}=-Y_{4-n}=-Y_3r^{n-1}.
\]
Since \(|Y_3|\le\|g\|_\infty<1/2<r\), it follows that
\(\max\{|H_{-n}|,|H_{L+n}|\}\le r^n\).

We next bound \(\|H\|_\infty\).
For \(j\in\Z\), let \(k=\min\{j,L+4-j\}\).
By \eqref{eq:two-site-reflection},
\begin{equation} \label{eq:Hinf-1}
|Y_j|\le |Y_k|+|w_j|\le |Y_k|+\Delta,
\end{equation}
where \(\Delta=2|\gamma|=2|C_\zeta|\,|1-\zeta^L|\).
Since \(k\le(L+4)/2\), we have \(k-L\le3\) and
\(L+3-k\ge L/2+1\).
By \eqref{eq:initial-left-tail},
\begin{equation}\label{eq:Hinf-2}
|Y_k|\le |g_k|+|g_{k-L}|
=|g_k|+|g_3|r^{L+3-k}
\le (1+r^{L/2+1})\|g\|_\infty.
\end{equation}
Hence, by \eqref{eq:Hinf-1} and \eqref{eq:Hinf-2},
\begin{equation}\label{eq:two-site-margin}
\|H\|_\infty\le\|Y\|_\infty
\le (1+r^{L/2+1})\|g\|_\infty+\Delta.
\end{equation}
We now choose \(L\) to make \(\Delta\) small.
For each integer \(R\ge1\), we divide the unit circle into
\(R\) arcs of length \(2\pi/R\).
At least two of the \(R+1\) distinct points
\(1,\zeta^2,\ldots,\zeta^{2R}\) lie in the same arc. Hence
\begin{equation}\label{eq:initial-return}
0<\min_{1\le q\le R}|1-\zeta^{2q}|
=\min_{0\le s<t\le R}|\zeta^{2s}-\zeta^{2t}|
\le\frac{2\pi}{R}.
\end{equation}
Let \(q(R)\) be the least integer attaining the minimum
in \eqref{eq:initial-return}.
For any fixed integer \(Q\ge1\), we have
\[
0<|1-\zeta^{2q(R)}|
\le\frac{2\pi}{R}
<\min_{1\le q\le Q}|1-\zeta^{2q}|
\]
for all sufficiently large \(R\).
Hence \(q(R)>Q\) for all sufficiently large \(R\), and
therefore \(q(R)\to\infty\).

Taking \(L=2q(R)\), we have \(L\to\infty\),
\(\Delta=2|C_\zeta|\,|1-\zeta^L|\to0\) and
\(r^{L/2+1}\to0\) as \(R\to\infty\).
Thus, for every \(\varepsilon>0\), infinitely many positive
even integers \(L\) satisfy
\[
0<\Delta<\min\{\varepsilon,\eta_\beta/4\},\qquad
r^{L/2+1}\|g\|_\infty<\eta_\beta.
\]
Combining these two bounds with \eqref{eq:two-site-margin},
we obtain
\[
\|H\|_\infty
\le (1+r^{L/2+1})\|g\|_\infty+\Delta
<\|g\|_\infty+2\eta_\beta
=\tfrac12-2\eta_\beta.
\]
Thus \eqref{eq:orbit-margin} and \eqref{eq:orbit-admissible}
hold with \(h=1\) and \(\eta=\eta_\beta\).
\end{proof}

\section*{Successive differences}
\label{sec:quartic-return-times}

For admissible data \((Y,H,\gamma,I)\), by
\eqref{eq:orbit-margin} and \(V(x)=O(x^2)\) as \(x\to0\),
\begin{equation}\label{eq:orbit-losses}
E\coloneqq\sum_{j\in\Z}V(H_j)<\infty.
\end{equation}
For \(c=Y_0\) and \(n<\ell\), by
\eqref{eq:exact-real-tails} and \eqref{eq:orbit-cut},
\[
\sum_{j=-\infty}^{n}V(c\beta^j)
=\sum_{j=-\infty}^{n}V(Y_j)
=\sum_{j=-\infty}^{n}V(H_j)
\le E.
\]

\begin{lemma}\label{lem:one-difference}
Let \(\beta\) be either of the two quartic Salem numbers in
\((1,2)\).
Let \((Y,H,\gamma,I)\) be admissible with parameters \(h,\eta\)
as in Definition~\ref{def:admissible-orbit}.
Write \(I=\{0,\ldots,\ell-1\}\), \(r=\beta^{-1}\),
\(\Delta=2|\gamma|\), \(\kappa=P(S)Y\) and \(c=Y_0\).
For an integer \(L>2\ell\), set
\begin{gather*}
d=L-\ell,\qquad \ell^+=\ell+L,\qquad
I^+=\{0,\ldots,\ell^+-1\},\\
Y_j^+=Y_j-Y_{j-L}\quad(j\in\Z),\qquad
\gamma^+=(\zeta^L-1)\gamma.
\end{gather*}
We define \(w^+\) and \(H^+\) by \eqref{eq:orbit-cut} with
\((Y,\gamma,\ell)\) replaced by \((Y^+,\gamma^+,\ell^+)\).

\begin{enumerate}
\renewcommand{\labelenumi}{\textup{(\roman{enumi})}}

\item The sequence \(\kappa^+=P(S)Y^+\) is nonzero,
integer-valued and supported in \(I^+\).
For every \(j\in I\), we have \(\kappa_j^+=\kappa_j\).
Moreover,
\begin{equation}\label{eq:family-difference}
c^+\coloneqq Y_0^+=(1-r^L)c,\qquad
\Delta^+\coloneqq 2|\gamma^+|=\Delta|1-\zeta^L|>0.
\end{equation}

\item The sequence \(H^+\) satisfies
\begin{equation}\label{eq:family-sup}
\|H^+\|_\infty\le\|H\|_\infty+\Delta+hr^{(d+1)/2},\qquad
\max\{|H^+_{-n}|,|H^+_{\ell^+-1+n}|\}\le hr^n\quad(n\ge1).
\end{equation}

\item Suppose that
\(\max\{\|H\|_\infty,\|H^+\|_\infty\}\le\tfrac12-\tau\)
for some \(0<\tau<1/2\).
Let \(E\) be as in \eqref{eq:orbit-losses} and set
\(E^+=\sum_{j\in\Z}V(H_j^+)\). Then
\begin{equation}\label{eq:family-loss-step}
\sqrt{E^+}\le\sqrt{2E}+\pi\csc(\pi\tau)
\left(\Delta\sqrt L+
\frac{\sqrt{2}\,h r^{(d+1)/2}}{\sqrt{1-r^2}}\right).
\end{equation}
\end{enumerate}
\end{lemma}

\begin{proof}
\textup{(i)} Write \(P(X)=\sum_{k=0}^4a_kX^k\).
For every \(j\in\Z\), we have
\[
\kappa_j^+
=\sum_{k=0}^4a_kY_{j+k}^+
=\sum_{k=0}^4a_k(Y_{j+k}-Y_{j-L+k})
=\kappa_j-\kappa_{j-L}.
\]
Thus \(\kappa^+\) is integer-valued and supported in
\(I\cup(I+L)\subseteq I^+\).
For \(j\in I\), we have \(j-L<0\), so \(\kappa_{j-L}=0\)
and \(\kappa_j^+=\kappa_j\).
By \eqref{eq:geometric-tails},
\(c^+=Y_0-Y_{-L}=c-cr^L=(1-r^L)c\).
Also, \(2|\gamma^+|=\Delta|1-\zeta^L|>0\), since \(\gamma\ne0\)
and \(\zeta\) is not a root of unity by
Proposition~\ref{prop:quartic-bases}.

\textup{(ii)} For every \(j\in\Z\),
\[
w_j^+=2\operatorname{Re}\bigl((\zeta^L-1)\gamma
\zeta^{j-\ell-L}\bigr)=w_j-w_{j-L}.
\]
Since \(j-L\ge\ell\) exactly when \(j\ge\ell^+\),
\eqref{eq:orbit-cut} implies
\begin{equation}\label{eq:family-cut}
H_j^+=Y_j-Y_{j-L}-\mathbf1_{\{j\ge\ell^+\}}(w_j-w_{j-L})
=H_j-H_{j-L}+\mathbf1_{\{\ell\le j<\ell^+\}}w_j.
\end{equation}
For \(n\ge1\), it follows from \eqref{eq:orbit-cut} and
\eqref{eq:geometric-tails} that
\[
\begin{aligned}
H^+_{-n}
&=H_{-n}-H_{-n-L}=(1-r^L)H_{-n},\\
H^+_{\ell^+-1+n}
&=H_{\ell-1+n+L}-H_{\ell-1+n}
=-(1-r^L)H_{\ell-1+n}.
\end{aligned}
\]
Since \(0<1-r^L<1\), the second inequality in
\eqref{eq:family-sup} follows from \eqref{eq:orbit-margin}.

We now prove the first inequality in \eqref{eq:family-sup}
and derive an \(\ell^2\) estimate for use in \textup{(iii)}.
Let \(m=(\ell^+-1)/2\) be the midpoint between
\(\ell-1\) and \(L\).
We write \(H_j-H_{j-L}=F_j+D_j\), where
\[
(F_j,D_j)=
\begin{cases}
(H_j,-H_{j-L}), & j\le m,\\
(-H_{j-L},H_j), & j>m.
\end{cases}
\]
By \eqref{eq:orbit-margin}, with \(n=L-j\) for \(j\le m\)
and \(n=j-\ell+1\) for \(j>m\), we have
\[
|D_j|\le
\begin{cases}
hr^{L-j},     & j\le m,\\
hr^{j-\ell+1}, & j>m.
\end{cases}
\]
Since \(L-m=m-\ell+1=(d+1)/2\), we have
\(\|D\|_\infty\le hr^{(d+1)/2}\) and
\[
\|D\|_2^2\le h^2\sum_{\substack{j\in\Z\\j\le m}}r^{2(L-j)}
+h^2\sum_{\substack{j\in\Z\\j>m}}r^{2(j-\ell+1)}\le 2h^2\sum_{n=\lceil(d+1)/2\rceil}^{\infty}r^{2n}
\le\frac{2h^2r^{d+1}}{1-r^2}.
\]
By \eqref{eq:family-cut},
\(H_j^+-F_j=D_j+\mathbf1_{\{\ell\le j<\ell^+\}}w_j\).
Since \(|w_j|\le\Delta\) and \(\ell^+-\ell=L\), 
\begin{equation}\label{eq:family-error}
\|H^+-F\|_\infty\le\Delta+hr^{(d+1)/2},\qquad
\|H^+-F\|_2\le\Delta\sqrt L+
\frac{\sqrt{2}\,h r^{(d+1)/2}}{\sqrt{1-r^2}}.
\end{equation}
As \(\|F\|_\infty\le\|H\|_\infty\), the first inequality
in \eqref{eq:family-error} implies the first inequality
in \eqref{eq:family-sup}.

\textup{(iii)} Since \(V\) is even and nonnegative, the definition
of \(F\) implies \(\sum_{j\in\Z}V(F_j)\le 2E\).
For \(0<u\le\tfrac12-\tau\), we have
\(V(u)=-\log(1-\sin^2(\pi u))\ge\sin^2(\pi u)\), so
\[
0\le(\sqrt V)'(u)
=\frac{\pi\tan(\pi u)}{\sqrt{V(u)}}
\le\frac{\pi}{\cos(\pi u)}\le\pi\csc(\pi\tau).
\]
Since \(\sqrt V\) is even and continuous at zero, the mean
value theorem yields
\begin{equation}\label{eq:sqrt-V-lipschitz}
\bigl|\sqrt{V(u)}-\sqrt{V(v)}\bigr|
\le\pi\csc(\pi\tau)|u-v|
\qquad(|u|,|v|\le\tfrac12-\tau).
\end{equation}
Since \(\|F\|_\infty\le\|H\|_\infty\le\tfrac12-\tau\)
and \(\|H^+\|_\infty\le\tfrac12-\tau\),
\eqref{eq:sqrt-V-lipschitz} applies to \(H_j^+\) and \(F_j\)
for every \(j\in\Z\). Hence,
\[
\sqrt{E^+}\le\|\sqrt{V(F)}\|_2
+\|\sqrt{V(H^+)}-\sqrt{V(F)}\|_2
\le\sqrt{2E}+\pi\csc(\pi\tau)\|H^+-F\|_2.
\]
The \(\ell^2\) estimate in \eqref{eq:family-error} proves
\eqref{eq:family-loss-step}.
\end{proof}

Lemma~\ref{lem:one-difference} gives estimates for a single
difference. The next lemma chooses a sequence of shifts
for successive differences. The shifts grow rapidly,
the amplitudes decrease rapidly, and the term
\(\Delta\sqrt L\) in \eqref{eq:family-loss-step} stays
bounded after the first step.

\begin{lemma}\label{lem:record-returns}
Let \(\zeta\) be as in Proposition~\ref{prop:quartic-bases}.
Fix an integer \(\ell_{-1}\ge1\) and a real number
\(\Delta_{-1}\in(0,1)\).
Given a sequence \((L_k)_{k\ge0}\) of positive even integers,
we define
\[
\ell_k=\ell_{k-1}+L_k,\qquad
\Delta_k=\Delta_{k-1}|1-\zeta^{L_k}|
\qquad(k\ge0).
\]

For every \(\varepsilon>0\) and every integer \(N\ge2\ell_{-1}\),
we can choose the sequence \((L_k)_{k\ge0}\) so that
\(L_0>N\), \(0<\Delta_0<\varepsilon\), and
\begin{equation}\label{eq:record-separation}
2\ell_{k-1}<L_k\le\Delta_{k-1}^{-2},\qquad
0<\Delta_k<\Delta_{k-1}^2
\qquad(k\ge1).
\end{equation}
Moreover,
\begin{equation}\label{eq:record-growth}
-\ln\Delta_k>27\cdot3^k\quad(k\ge0),\qquad
\ln L_k>6\cdot3^k\quad(k\ge2).
\end{equation}
\end{lemma}

\begin{proof}
Fix \(\varepsilon>0\) and an integer \(N\ge2\ell_{-1}\).
For each integer \(R\ge1\), let \(q(R)\) be the least integer
attaining the minimum in \eqref{eq:initial-return}.
As shown in the proof of Lemma~\ref{lem:initial-orbit},
\(q(R)\to\infty\) as \(R\to\infty\).
For every integer \(m\ge1\), we have
\(|1-z^m|\le m|1-z|\) whenever \(|z|=1\).
Taking \(z=\zeta^{2q(R)}\) and using \eqref{eq:initial-return},
we obtain
\begin{equation}\label{eq:record-geometric}
0<|1-\zeta^{2mq(R)}|
\le m|1-\zeta^{2q(R)}|\le\frac{2\pi m}{R}.
\end{equation}

We take \(q_0=q(R_0)\) and \(L_0=2q_0\), with \(R_0\) large enough
that \(L_0>N\) and \(0<\Delta_0<\min\{\varepsilon,e^{-32}\}\).
For \(k\ge1\), we set
\begin{equation}\label{eq:record-schedule}
R_k=\left\lfloor\frac{\Delta_{k-1}^{-2}}{2\cdot4^k}\right\rfloor,
\qquad q_k=q(R_k),\qquad L_k=2\cdot4^kq_k.
\end{equation}

We prove by induction that
\begin{equation}\label{eq:record-decay}
-\ln\Delta_k>27\cdot3^k+2k+5\qquad(k\ge0).
\end{equation}
The induction step also yields the upper bounds for \(L_k\)
and \(\Delta_k\) in \eqref{eq:record-separation}.
The case \(k=0\) follows from the choice of \(R_0\).
Suppose that \eqref{eq:record-decay} holds at \(k-1\) for some \(k\ge1\).
Then \(\ln(8\pi\cdot16^k)<4+3k<-\ln\Delta_{k-1}\).
In particular, \(\Delta_{k-1}^{-2}>4^{k+1}\), so
\[
R_k\ge\frac{\Delta_{k-1}^{-2}}{2\cdot4^k}-1
>\frac{\Delta_{k-1}^{-2}}{4^{k+1}}>1,\qquad
L_k\le2\cdot4^kR_k\le\Delta_{k-1}^{-2}.
\]
By \eqref{eq:record-geometric} with \(m=4^k\) and \(R=R_k\),
\begin{equation}\label{eq:record-error}
0<|1-\zeta^{L_k}|\le4^k|1-\zeta^{2q_k}|
\le\frac{2\pi\cdot4^k}{R_k}
\le8\pi\cdot16^k\Delta_{k-1}^2<\Delta_{k-1}.
\end{equation}
Hence \(0<\Delta_k\le8\pi\cdot16^k\Delta_{k-1}^3<\Delta_{k-1}^2\),
and the induction hypothesis yields
\[
-\ln\Delta_k>-3\ln\Delta_{k-1}-(4+3k)
>27\cdot3^k+3k+5.
\]
This completes the induction.

To prove the lower bounds for \(L_k\) and \(\ln L_k\),
we first show that \(q_k>R_{k-1}\) for every \(k\ge1\).
Since \(\Delta_j<1\) for all \(j\ge-1\),
\eqref{eq:record-error} and \eqref{eq:record-geometric} imply
\[
4^k|1-\zeta^{2q_k}|<\Delta_{k-1}
=\Delta_{k-2}|1-\zeta^{L_{k-1}}|
<4^{k-1}\min_{1\le q\le R_{k-1}}|1-\zeta^{2q}|.
\]
Thus \(q_k>R_{k-1}\ge q_{k-1}\), so \(L_k>4L_{k-1}\).
Since \(L_0>2\ell_{-1}\), induction yields
\(2\ell_{k-1}<3L_{k-1}<L_k\) for every \(k\ge1\).
This proves \eqref{eq:record-separation}.

For \(k\ge2\), we also have
\(L_k\ge2\cdot4^k(R_{k-1}+1)>4\Delta_{k-2}^{-2}\)
by \eqref{eq:record-schedule}.
It follows from \eqref{eq:record-decay} that
\[
\ln L_k>-2\ln\Delta_{k-2}
>54\cdot3^{k-2}=6\cdot3^k. \qedhere
\]
\end{proof}

We combine Lemmas~\ref{lem:one-difference}
and~\ref{lem:record-returns} to construct admissible data
at every step and estimate the corresponding values of
\(E\) in \eqref{eq:orbit-losses}.

\begin{proposition}\label{prop:delayed-differences}
Let \(\beta\in\{\beta_1,\beta_2\}\) and \(r=\beta^{-1}\).
Let \((Y^{(-1)},H^{(-1)},\gamma_{-1},I_{-1})\)
be admissible with parameters \(h,\eta\) as in
Definition~\ref{def:admissible-orbit}.
Set
\[
\ell_{-1}=|I_{-1}|,\qquad
\Delta_{-1}=2|\gamma_{-1}|.
\]
For a sequence \((L_k)_{k\ge0}\) of positive even integers,
we define \(\ell_k,\Delta_k\) as in
Lemma~\ref{lem:record-returns}, and set
\begin{equation}\label{eq:family-recursion}
\begin{aligned}
Y_j^{(k)}
&=Y_j^{(k-1)}-Y_{j-L_k}^{(k-1)}
\qquad(j\in\Z),\\
\gamma_k
&=(\zeta^{L_k}-1)\gamma_{k-1}
\qquad(k\ge0).
\end{aligned}
\end{equation}
Let \(I_k=\{0,\ldots,\ell_k-1\}\). We define \(H^{(k)}\)
by \eqref{eq:orbit-cut} with \(Y,\gamma,\ell\) replaced by
\(Y^{(k)},\gamma_k,\ell_k\), respectively.

There exists a sequence \((L_k)_{k\ge0}\) with
\(L_0>2\ell_{-1}\) satisfying
\eqref{eq:record-separation} and \eqref{eq:record-growth}
such that the following hold.

\begin{enumerate}
\renewcommand{\labelenumi}{\textup{(\roman{enumi})}}

\item For every \(k\ge0\), the data
\((Y^{(k)},H^{(k)},\gamma_k,I_k)\) are admissible with
parameters \(h,\eta/2\), and
\begin{equation}\label{eq:family-all-margins}
\|Y^{(k)}\|_\infty<\tfrac12-\eta.
\end{equation}

\item Writing \(c_k=Y_0^{(k)}\) for \(k\ge-1\), we have
\begin{equation}\label{eq:family-coefficients}
c_k=c_{-1}\prod_{i=0}^k(1-r^{L_i}),\qquad
0<|c_k|\le h
\qquad(k\ge0).
\end{equation}

\item There exists a constant \(D>0\), independent of \(k\),
such that
\begin{equation}\label{eq:family-rates}
E_k\coloneqq\sum_{j\in\Z}V(H_j^{(k)})
\le D\,2^k
\qquad(k\ge0).
\end{equation}

\end{enumerate}
\end{proposition}

\begin{proof}
By Lemma~\ref{lem:record-returns}, we may take
\(L_0>2\ell_{-1}\) arbitrarily large and
\(0<\Delta_0<1\) arbitrarily small.
By \eqref{eq:record-separation}, for \(i\ge0\),
\begin{equation}\label{eq:family-growth-bound}
\begin{aligned}
L_i&\ge2^iL_0\ge(i+1)L_0,\\
\Delta_i&\le\Delta_0^{2^i}\le\Delta_0^{i+1}.
\end{aligned}
\end{equation}
We choose \(L_0\) sufficiently large and \(\Delta_0\)
sufficiently small that, by \eqref{eq:family-growth-bound},
\begin{equation}\label{eq:family-margin-budget}
\sum_{i=0}^{\infty}(\Delta_i+hr^{L_i/4})
\le\frac{\Delta_0}{1-\Delta_0}
+\frac{hr^{L_0/4}}{1-r^{L_0/4}}
<\frac{\eta}{8}.
\end{equation}

By \eqref{eq:family-recursion} and the definition of
\(\Delta_k\) in Lemma~\ref{lem:record-returns},
\[
2|\gamma_k|=\Delta_k>0
\qquad(k\ge0).
\]

We prove \textup{(i)} by induction on \(k\).
Assume that the data at steps \(0,\ldots,k-1\)
are admissible with parameters \(h,\eta/2\).
For \(k=0\), we use the initial data.

Since \(L_i>2\ell_{i-1}\) for every \(i\ge0\),
we have
\[
\frac{L_i-\ell_{i-1}+1}{2}>\frac{L_i}{4}.
\]
Summing \eqref{eq:family-sup} over \(i=0,\ldots,k\)
gives
\begin{equation}\label{eq:family-H-margin}
\begin{aligned}
\|H^{(k)}\|_\infty+\Delta_k
&\le\|H^{(-1)}\|_\infty+\Delta_{-1}
+\sum_{i=0}^{k}(\Delta_i+hr^{L_i/4})\\
&<\tfrac12-2\eta+\tfrac{\eta}{4}
+\tfrac{\eta}{8}\\
&<\tfrac12-\eta,
\end{aligned}
\end{equation}
where we used \eqref{eq:orbit-margin},
\eqref{eq:orbit-admissible} and
\eqref{eq:family-margin-budget}.

By \eqref{eq:family-H-margin} and
\eqref{eq:family-margin-budget},
\[
\|H^{(k)}\|_\infty<\tfrac12-\eta,\qquad
4\Delta_k<\eta/2.
\]
Lemma~\ref{lem:one-difference}\textup{(i)--(ii)}
gives the required properties of \(P(S)Y^{(k)}\)
and the two tail bounds with the same \(h\).
Thus the data at step \(k\) are admissible with
parameters \(h,\eta/2\).
Moreover, by \eqref{eq:orbit-cut} and
\eqref{eq:family-H-margin},
\[
\|Y^{(k)}\|_\infty
\le\|H^{(k)}\|_\infty+\Delta_k
<\tfrac12-\eta.
\]
This proves \textup{(i)}.

By \eqref{eq:family-difference},
\[
c_k=(1-r^{L_k})c_{k-1}
=c_{-1}\prod_{i=0}^{k}(1-r^{L_i}).
\]
Since \(0<|c_{-1}|\le h\) by
Lemma~\ref{lem:first-forcing} and \(0<1-r^{L_i}<1\),
\eqref{eq:family-coefficients} follows.

Finally, \(E_0<\infty\) by \eqref{eq:orbit-losses}.
For \(k\ge1\), \eqref{eq:record-separation} gives
\[
\Delta_{k-1}\sqrt{L_k}\le1.
\]
By \eqref{eq:family-H-margin}, we may take \(\tau=\eta\)
in \eqref{eq:family-loss-step} to obtain
\begin{equation}\label{eq:family-energy-recursion}
\sqrt{E_k}
\le\sqrt{2E_{k-1}}
+\pi\csc(\pi\eta)
\left(1+\frac{\sqrt{2}\,h}{\sqrt{1-r^2}}\right).
\end{equation}
Dividing \eqref{eq:family-energy-recursion} by \(2^{k/2}\)
and summing, we obtain
\[
\begin{aligned}
2^{-k/2}\sqrt{E_k}
&\le\sqrt{E_0}
+\pi\csc(\pi\eta)
\left(1+\frac{\sqrt{2}\,h}{\sqrt{1-r^2}}\right)
\sum_{i=1}^{k}2^{-i/2}\\
&\le\sqrt{E_0}
+\frac{\pi\csc(\pi\eta)}{\sqrt{2}-1}
\left(1+\frac{\sqrt{2}\,h}{\sqrt{1-r^2}}\right).
\end{aligned}
\]
Taking \(D\) to be the square of the right-hand side
proves \eqref{eq:family-rates}.
\end{proof}

\section*{Fourier and entropy bounds}
\label{sec:quartic-fourier-entropy}

For either quartic, the estimates with varying coefficients
in OpenAI~\cite[\S5]{OpenAI} and in our earlier
preprint~\cite[proof of Proposition~6.3]{CFMZhausdorff}
each give a sequence of frequencies \(t\to\infty\)
along which
\[
-\log|\varphi_{1/2}(t)|=o(\log\log t).
\]

Indeed, in the notation of~\cite{OpenAI}, take
\(J_m=\lfloor e^{3L_m/2}\rfloor\) and
\(t=\pi A_m\beta^{J_m}\).
Since \(S_m=o(L_m)\) and \(\delta_m=e^{-L_m}\), we have
\[
-\log|\varphi_{1/2}(t)|
\le 2.01S_m+CJ_m\delta_m^2=o(L_m).
\]
Also, \(A_m\ge1\) gives
\(\log\log t\ge 3L_m/2-O(1)\).

In the notation of~\cite{CFMZhausdorff}, take
\(J_k=\lceil\Delta_k^{-1}\rceil\) and
\(t=\pi|c_k|\beta^{J_k}\).
By (6.2)--(6.4) there,
\[
-\log|\varphi_{1/2}(t)|
\le B_k/2=o(\log J_k).
\]
Since \(|c_k|\) is bounded above and away from zero,
\(\log\log t=\log J_k+O(1)\).

Thus, by \eqref{eq:signed-binary-fourier}, either estimate
already rules out decay of \(|\widehat\nu_{\beta,1/2}|\)
by any fixed negative power of the logarithm.

We now use \eqref{eq:family-coefficients} and
\eqref{eq:family-rates} to obtain an explicit lower bound
for \(|\varphi_p(\pi|c_\infty|\beta^n)|\) with
\(c_\infty\ne0\) fixed. The bound holds for every
\(n\ge0\), uniformly in \(p\in[0,1]\).

\begin{theorem}\label{thm:fixed-coefficient}
Let \(\beta\in\{\beta_1,\beta_2\}\) and let
\((c_k)_{k\ge0}\) be as in
Proposition~\ref{prop:delayed-differences}.
Then \(c_k\to c_\infty\ne0\).

Let \(\gamma_*=\log 2/\log 3\).
There exists a constant \(A_\beta>0\), depending on
the initial data and the sequence \((L_k)_{k\ge0}\)
in Proposition~\ref{prop:delayed-differences}, such that
\begin{equation}\label{eq:fixed-prefix-loss}
\sum_{j=-\infty}^{n}V(c_\infty\beta^j)
\le A_\beta(1+\log(n+1))^{\gamma_*}
\qquad(n\ge0).
\end{equation}
Consequently, with \(\varphi_p\) as in
Lemma~\ref{lem:signed-factors}, we have
\begin{equation}\label{eq:fixed-fourier-lower}
\begin{aligned}
|\varphi_p(\pi|c_\infty|\beta^n)|=|\widehat\nu_{\beta,p}(2\pi|c_\infty|\beta^n)|\ge\exp\left[
-\tfrac12 A_\beta(1+\log(n+1))^{\gamma_*}
\right]
\end{aligned}
\end{equation}
for every integer \(n\ge0\) and \(p\in[0,1]\).
\end{theorem}

\begin{proof}
By \eqref{eq:record-separation}, the positive integers
\(L_i\) are strictly increasing. Hence
\[
\sum_{i=0}^{\infty}r^{L_i}
\le\sum_{j=1}^{\infty}r^j
=\frac{r}{1-r}<\infty.
\]
Since \(c_{-1}\ne0\) by Lemma~\ref{lem:first-forcing},
\eqref{eq:family-coefficients} gives
\begin{equation}\label{eq:fixed-coefficient-limit}
c_k\longrightarrow
c_\infty\coloneqq
c_{-1}\prod_{i=0}^{\infty}(1-r^{L_i})\ne0.
\end{equation}

Fix an integer \(n\ge0\) and let \(k\ge0\) be the least
index such that \(n<\ell_k\).
By \eqref{eq:family-coefficients},
\[
c_i-c_{i-1}=-c_{i-1}r^{L_i}.
\]
Since \(L_{k+1}>2\ell_k>n\), it follows that
\begin{equation}\label{eq:fixed-coefficient-product}
\begin{aligned}
\beta^n|c_\infty-c_k|\le\sum_{i>k}|c_{i-1}|r^{L_i-n}\le\frac{hr^{L_{k+1}-n}}{1-r}
\le\frac{hr}{1-r}.
\end{aligned}
\end{equation}

By \eqref{eq:exact-real-tails} and
\eqref{eq:family-all-margins},
\begin{equation}\label{eq:fixed-cosine-bound}
|\cos(\pi c_i\beta^j)|
=\cos(\pi Y_j^{(i)})
\ge\sin(\pi\eta)
\qquad(i\ge0,\ j\in\Z).
\end{equation}
By \eqref{eq:fixed-coefficient-limit}, the same bound
holds for \(c_\infty\).

For \(j\le n<\ell_k\), \eqref{eq:orbit-cut} gives
\[
V(c_k\beta^j)=V(Y_j^{(k)})=V(H_j^{(k)}).
\]
Since \(V(x)=-2\log|\cos(\pi x)|\) and
\(x\mapsto|\cos(\pi x)|\) is \(\pi\)-Lipschitz,
\eqref{eq:fixed-cosine-bound} and the mean value
theorem give
\[
|V(c_\infty\beta^j)-V(H_j^{(k)})|
\le\frac{2\pi}{\sin(\pi\eta)}
\beta^j|c_\infty-c_k|
\qquad(j\le n).
\]
Summing over \(j\le n\) and using
\[
\sum_{j=-\infty}^{n}\beta^j=\frac{\beta^n}{1-r},
\]
together with \eqref{eq:fixed-coefficient-product}
and \eqref{eq:family-rates}, we obtain
\begin{equation}\label{eq:fixed-prefix-comparison}
\begin{aligned}
\sum_{j=-\infty}^{n}V(c_\infty\beta^j)\le E_k+
\frac{2\pi\beta^n|c_\infty-c_k|}
{(1-r)\sin(\pi\eta)}\le D2^k+
\frac{2\pi hr}{(1-r)^2\sin(\pi\eta)}.
\end{aligned}
\end{equation}

If \(k\ge3\), then \(n\ge\ell_{k-1}>L_{k-1}\).
By \eqref{eq:record-growth},
\[
\log(n+1)>\log L_{k-1}
>6\cdot3^{k-1}>3^k.
\]
Since \(3^{\gamma_*}=2\), we have
\[
2^k<(\log(n+1))^{\gamma_*}.
\]
For \(k\le2\), we have \(2^k\le4\).
In both cases,
\begin{equation}\label{eq:fixed-stage-bound}
2^k\le4(1+\log(n+1))^{\gamma_*}.
\end{equation}
Combining \eqref{eq:fixed-prefix-comparison} and
\eqref{eq:fixed-stage-bound} proves
\eqref{eq:fixed-prefix-loss} with
\[
A_\beta=4D+\frac{2\pi hr}{(1-r)^2\sin(\pi\eta)}.
\]
Finally, \eqref{eq:fixed-fourier-lower} follows from
\eqref{eq:action-to-modulus} and
\eqref{eq:signed-binary-fourier}.
\end{proof}

We now use \eqref{eq:fixed-fourier-lower} and
Proposition~\ref{prop:fourier-entropy}
to bound \(H_{1,p}(N)\).

\begin{theorem}\label{thm:common-shannon-deficit}
There exists an integer \(N_\ast\ge1\) such that for every
\(\beta\in\{\beta_1,\beta_2\}\), \(p\in[0,1]\) and
\(N\ge N_\ast\),
\begin{equation}\label{eq:common-shannon-block}
H_{1,p}(N)\le N\log\beta-1.
\end{equation}
Consequently,
\begin{equation}\label{eq:common-shannon-drop}
\dim_{\rm H}\nu_{\beta,p}
=D_1(\nu_{\beta,p})
\le1-\frac{1}{N_\ast\log\beta}<1.
\end{equation}
\end{theorem}

\begin{proof}
Fix \(\beta\in\{\beta_1,\beta_2\}\) and take
\(c_\infty\ne0\) as in Theorem~\ref{thm:fixed-coefficient}.
For sufficiently large \(N\), we take
\(\xi_1<\cdots<\xi_M\) given by
\begin{equation}\label{eq:quartic-list}
\{\xi_1,\ldots,\xi_M\}
=
\{\pi|c_\infty|\beta^{2j}:0\le2j\le N,\ j\in\Z\}
\cap[\pi,\beta^N].
\end{equation}
Since \(c_\infty\ne0\) is fixed,
\begin{equation}\label{eq:quartic-list-size}
M=N/2+O(1).
\end{equation}
By \eqref{eq:quartic-bounds}, the frequencies satisfy
\eqref{eq:fourier-hypotheses} with
\(\lambda=\beta^2>25/9\).

Since \(\gamma_*<1\), we have
\[
\frac{A_\beta}{2}(1+\log(N+1))^{\gamma_*}
=o(\log N).
\]
Thus, by \eqref{eq:fixed-fourier-lower}, for all sufficiently
large \(N\),
\begin{equation}\label{eq:quartic-uniform-amplitude}
|\varphi_p(\xi_j)|\ge N^{-1/4}\eqqcolon a_N
\qquad(1\le j\le M,\ p\in[0,1]).
\end{equation}

By \eqref{eq:fourier-derivative},
\eqref{eq:fourier-interval} and \eqref{eq:fourier-cost},
\[
C_{\beta,\beta^2}
\le\frac{25}{16}
+\log\left(7+\frac{800}{161\pi}\right)
<4.
\]
Taking \(b_j=a_N\) from \eqref{eq:quartic-uniform-amplitude}
in Proposition~\ref{prop:fourier-entropy} and using \(d=4\) and \(\Psi(a_N)\ge a_N^2/2\),
we obtain from \eqref{eq:fourier-entropy}
\begin{equation}\label{eq:quartic-shannon-gain}
\max_{0\le p\le1}H_{1,p}(N)
\le N\log\beta-\frac{Ma_N^2}{2}+2\log N+4.
\end{equation}

By \eqref{eq:quartic-list-size},
\[
\frac{Ma_N^2}{2}
=\frac{M}{2\sqrt N}
\sim\frac{\sqrt N}{4}.
\]
Hence, for all sufficiently large \(N\),
\[
\frac{Ma_N^2}{2}>2\log N+5.
\]
We choose \(N_\ast\) sufficiently large for both values
of \(\beta\). Then \eqref{eq:quartic-shannon-gain}
gives \eqref{eq:common-shannon-block}.

Finally, by Proposition~\ref{prop:finite-entropy-rate},
\eqref{eq:dimension-dictionary} and
\eqref{eq:common-shannon-block},
\[
\dim_{\rm H}\nu_{\beta,p}
=D_1(\nu_{\beta,p})
=\frac{h_1(p)}{\log\beta}
\le\frac{H_{1,p}(N_\ast)}{N_\ast\log\beta}
\le1-\frac{1}{N_\ast\log\beta}.
\]
This proves \eqref{eq:common-shannon-drop}.
\end{proof}

\section*{Collisions and dimensions}
\label{sec:quartic-collisions-dimensions}

\begin{corollary}\label{cor:uniform-quartic-collision}
Let \(N_\ast\) be as in Theorem~\ref{thm:common-shannon-deficit}.
For every \(\beta\in\{\beta_1,\beta_2\}\) and \(p\in[0,1]\),
we have
\begin{align}
\beta^n Q_n(p)
&\ge e^{\lfloor n/N_\ast\rfloor}
&&(n\ge N_\ast),\label{eq:uniform-quartic-collision}\\
\beta^n Q_n(p)
&\ge \frac{e^{n/N_\ast}}
{1+\beta n^2/(\beta-1)^2}
&&(n\ge1).\label{eq:uniform-quartic-finite-return}
\end{align}
In particular, \(\ppr(p)\ge1/N_\ast>0\).
\end{corollary}

\begin{proof}
By \eqref{eq:common-shannon-block},
\begin{equation}\label{eq:quartic-order-two-block}
H_{2,p}(n)\le H_{1,p}(n)\le n\log\beta-1
\qquad(n\ge N_\ast).
\end{equation}
For \(n\ge N_\ast\), we write
\[
n=mN_\ast+\ell,\qquad
m=\lfloor n/N_\ast\rfloor,\qquad
0\le\ell<N_\ast.
\]
By \eqref{eq:join-cost} and
\eqref{eq:quartic-order-two-block},
\[
\begin{aligned}
H_{2,p}(n)\le(m-1)H_{2,p}(N_\ast)+H_{2,p}(N_\ast+\ell)\le n\log\beta-m.
\end{aligned}
\]
Since \(Q_n(p)=e^{-H_{2,p}(n)}\) by
\eqref{eq:collision}, this proves
\eqref{eq:uniform-quartic-collision}.

By \eqref{eq:pressure-decomposition} and
\eqref{eq:uniform-quartic-collision},
\[
\ppr(p)
=\lim_{n\to\infty}\frac{\log(\beta^nQ_n(p))}{n}
\ge\lim_{n\to\infty}\frac{\lfloor n/N_\ast\rfloor}{n}
=\frac1{N_\ast}.
\]
By \eqref{eq:finite-entropy-error} with \(q=2\)
and \eqref{eq:split-bound} with \(d=4\),
\[
\begin{aligned}
\log(\beta^n Q_n(p))=n\log\beta-H_{2,p}(n)\ge n\ppr(p)-\log K_\beta(n)\ge\frac{n}{N_\ast}
-\log\left(1+\frac{\beta n^2}{(\beta-1)^2}\right).
\end{aligned}
\]
This proves \eqref{eq:uniform-quartic-finite-return}.
\end{proof}

\begin{corollary}\label{cor:strict-quartic-hierarchy}
For each fixed pair \(1\le s<q\le\infty\),
\begin{equation}\label{eq:quartic-fixed-order-comparison}
\sup_{\substack{\beta\in\{\beta_1,\beta_2\}\\0<p<1}}
\frac{D_q(\nu_{\beta,p})}{D_s(\nu_{\beta,p})}<1.
\end{equation}
Moreover, for every \(\beta\in\{\beta_1,\beta_2\}\)
and \(0<p<1\),
\begin{equation}\label{eq:quartic-dimension-hierarchy}
0=\dim_{\rm F}\nu_{\beta,p}
<D_2(\nu_{\beta,p})<D_1(\nu_{\beta,p})<1.
\end{equation}
\end{corollary}

\begin{proof}
By \eqref{eq:positive-rates} and
\eqref{eq:dimension-dictionary},
\(D_s(\nu_{\beta,p})>0\) for \(0<p<1\).

Let \(N_\ast\) be as in Theorem~\ref{thm:common-shannon-deficit}.
By monotonicity of the entropies and
\eqref{eq:common-shannon-block},
\[
\max_{0\le p\le1}H_{q,p}(N_\ast)
\le N_\ast\log\beta-1
\qquad(1\le q\le\infty).
\]
Applying Theorem~\ref{thm:fixed-pair-comparison}
to each base and taking the maximum of the two suprema
gives \eqref{eq:quartic-fixed-order-comparison}.

Taking \((s,q)=(1,2)\) in
\eqref{eq:quartic-fixed-order-comparison}
and using \eqref{eq:common-shannon-drop}, we obtain
\[
0<D_2(\nu_{\beta,p})<D_1(\nu_{\beta,p})<1.
\]

By \eqref{eq:fixed-fourier-lower},
\begin{equation}\label{eq:quartic-fourier-no-power}
\begin{aligned}
0
&\le-\log|\widehat\nu_{\beta,p}
(2\pi|c_\infty|\beta^n)|\\
&\le\tfrac12 A_\beta(1+\log(n+1))^{\gamma_*}
=o(n).
\end{aligned}
\end{equation}
If \(\dim_{\rm F}\nu_{\beta,p}>0\), there exists \(t>0\)
such that
\[
|\widehat\nu_{\beta,p}(\xi)|
=O((1+|\xi|)^{-t/2}).
\]
Taking \(\xi=2\pi|c_\infty|\beta^n\) gives
\[
-\log|\widehat\nu_{\beta,p}
(2\pi|c_\infty|\beta^n)|
\ge\frac{tn}{2}\log\beta-O(1),
\]
contrary to \eqref{eq:quartic-fourier-no-power}.
Hence \(\dim_{\rm F}\nu_{\beta,p}=0\).
This proves \eqref{eq:quartic-dimension-hierarchy}.
\end{proof}

For Salem numbers \(\beta\), the equality
\(\dim_{\rm F}\nu_{\beta,1/2}=0\) follows from
Kahane~\cite[p.~120]{Kahane1971};
see also \cite[author version, Lemma~5.2]{PSS}.
By Lemma~\ref{lem:signed-factors}, the equality holds
for every \(0<p<1\).
For every Salem number $\beta$ and $0<p<1$,
Marshall-Maldonado and Solomyak~
\cite[Corollary~B.1]{MMS2026} prove that
\[
|\widehat\nu_{\beta,p}(t)|
\ll_{\beta,p}\exp(-C_{\beta,p}\log^*|t|)
\longrightarrow0
\qquad(|t|\to\infty),
\]
where $C_{\beta,p}>0$ and
$\log^*x=\min\{k\ge0:\log^{\circ k}x\le1\}$.

Marshall-Maldonado and Solomyak~
\cite[Appendix~B.2, Propositions~B.2 and~B.3]{MMS2026}
also state lower bounds based on the observation
of Kahane recalled above.
They credit Varj\'u with suggesting the general idea
of these bounds.

For $\beta\in\{\beta_1,\beta_2\}$,
\eqref{eq:fixed-fourier-lower} gives
\[
\lim_{n\to\infty}(\log t_n)^a
\inf_{p\in[0,1]}|\widehat\nu_{\beta,p}(t_n)|
=+\infty
\qquad(a>0),
\]
where $t_n=2\pi|c_\infty|\beta^n$.
Indeed, $\log\log t_n=\log n+O(1)$ and $\gamma_*<1$.
Thus for each of the two quartics there is no $a>0$
such that
\[
|\widehat\nu_{\beta,1/2}(t)|
=O((\log|t|)^{-a})\qquad(|t|\to\infty).
\]
This gives a negative answer at both bases to the
question of Bufetov and Solomyak recorded by
Smyth~\cite[\S4.9, p.~391]{Smyth2015}.
Sahlsten~\cite[Problem~1, p.~303]{Sahlsten2025}
records the same question, suggested to him by Varj\'u.

For \(s=1\), we make the dependence on \(q\) in
\eqref{eq:quartic-fixed-order-comparison} explicit.

\begin{corollary}\label{cor:joint-quartic-comparison}
There exists a constant \(c>0\) such that for every
\(\beta\in\{\beta_1,\beta_2\}\), \(0<p<1\) and
\(1<q\le\infty\),
\begin{equation}\label{eq:joint-quartic-comparison}
D_q(\nu_{\beta,p})
\le\left[1-c\left(1-\frac1q\right)\right]
D_1(\nu_{\beta,p}),
\qquad \frac1\infty=0.
\end{equation}
\end{corollary}

\begin{proof}
By continuity of \(H\) at zero, we choose
\(0<\epsilon<1/2\) with
\(H(\epsilon)<\min\{\log\beta_1,\log\beta_2\}\).

By \eqref{eq:common-shannon-block}, for \(i=1,2\),
\[
\max_{0\le p\le1}H_{1,p}(N_\ast)
\le N_\ast\log\beta_i-1<N_\ast\log\beta_i.
\]
Thus condition~\textup{(1)} of
Theorem~\ref{thm:joint-finite-criterion} holds
for both bases.
By \eqref{eq:joint-dimension-comparison}, there exist
\(c_1,c_2>0\) such that
\[
D_q(\nu_{\beta_i,p})
\le\left[1-c_i\left(1-\frac1q\right)\right]
D_1(\nu_{\beta_i,p})
\]
for \(i=1,2\), \(0<p<1\) and \(1<q\le\infty\).
Taking \(c=\min\{c_1,c_2\}\) proves
\eqref{eq:joint-quartic-comparison}.
\end{proof}

By Proposition~\ref{prop:quartic-bases} and
\eqref{eq:common-shannon-drop}, it remains to
consider quartic Salem numbers \(\beta>2\).

\begin{corollary}\label{cor:all-quartics}
For every real \(\beta>2\) and \(p\in[0,1]\),
the measure \(\nu_{\beta,p}\) is exact dimensional with
\(\dim_{\rm H}\nu_{\beta,p}=D_1(\nu_{\beta,p})\), and
\begin{equation}\label{eq:separated-dimensions}
D_q(\nu_{\beta,p})
=\frac{H_{q,p}(1)}{\log\beta}
\qquad(1\le q\le\infty).
\end{equation}
Moreover, there exists \(\epsilon>0\) such that for every
quartic Salem number \(\beta\) and every \(p\in[0,1]\),
\begin{equation}\label{eq:all-quartic-drop}
\dim_{\rm H}\nu_{\beta,p}\le1-\epsilon.
\end{equation}
\end{corollary}

\begin{proof}
Fix \(\beta>2\).
Since \((\beta-1)^{-1}<1\), the first-level intervals
\[
[0,(\beta-1)^{-1}]
\quad\text{and}\quad
[1,1+(\beta-1)^{-1}]
\]
are disjoint. Hence, for every \(n\ge1\), the intervals
\[
x_n(u)+[0,\beta^{1-n}/(\beta-1)],
\qquad u\in\{0,1\}^n,
\]
are pairwise disjoint. Their masses are the probabilities
of the corresponding words, so their entropy of order
\(q\) is \(nH_{q,p}(1)\).

For \(\beta^{-n}\le\delta<\beta^{1-n}\), we have
\[
\frac{\delta}{\beta-1}
<\frac{\beta^{1-n}}{\beta-1}
\le\frac{\beta}{\beta-1}\delta
<2\delta.
\]
Thus each interval meets at most three cells of
\(\mathcal D_\delta\). Each cell meets at most
\(\beta+1\) intervals, since all but at most two
of these intervals are contained in the cell.

By the partition comparison in the proof of
\eqref{eq:mesh-endpoint-error},
\begin{equation}\label{eq:separated-mesh}
nH_{q,p}(1)-\log(\beta+1)
\le H_q(\nu_{\beta,p},\mathcal D_\delta)
\le nH_{q,p}(1)+\log3
\end{equation}
for every \(1\le q\le\infty\).
Since \(\log(1/\delta)=n\log\beta+O_\beta(1)\),
\eqref{eq:separated-dimensions} follows.

For \(0<p<1\), the Bernoulli shift is ergodic
and both similarities have contraction ratio
\(\beta^{-1}\).
By Feng and Hu~\cite[Theorems~2.3(i) and~2.8,
equation~(2.6)]{FengHu}, the measure
\(\nu_{\beta,p}\) is exact dimensional and
\[
\dim_{\rm H}\nu_{\beta,p}
=\lim_{n\to\infty}
\frac{H_1(\nu_{\beta,p},\mathcal D_{\beta^{-n}})}
{n\log\beta}
=D_1(\nu_{\beta,p}).
\]
For \(p=0,1\), the measures are point masses.

We now assume that \(\beta\) is a quartic Salem number.
If \(1<\beta<2\), Proposition~\ref{prop:quartic-bases}
and \eqref{eq:common-shannon-drop} give
\[
\dim_{\rm H}\nu_{\beta,p}
\le1-\frac{1}{N_\ast\log2}.
\]

If \(\beta>2\), let \(P\) be its minimal polynomial.
Since \(P(2)\in\Z\setminus\{0\}\) and all the other
conjugates of \(\beta\) have modulus at most one,
\[
1\le|P(2)|
=(\beta-2)
\prod_{\substack{P(z)=0\\z\ne\beta}}|2-z|
\le27(\beta-2).
\]
Hence \(\beta\ge2+1/27\). By
\eqref{eq:separated-dimensions},
\[
\dim_{\rm H}\nu_{\beta,p}
=\frac{H(p)}{\log\beta}
\le\frac{\log2}{\log(2+1/27)}.
\]
Since \(2\) is not a Salem number, for every quartic
Salem number \(\beta\) and every \(p\in[0,1]\),
\[
\dim_{\rm H}\nu_{\beta,p}
\le\max\left\{
1-\frac{1}{N_\ast\log2},
\frac{\log2}{\log(2+1/27)}
\right\}<1.
\]
This proves \eqref{eq:all-quartic-drop}.
\end{proof}

\section*{Finite convolutions}
\label{sec:quartic-finite-convolutions}

The frequencies in \eqref{eq:fixed-fourier-lower}
are independent of \(p\).
We use this fact to study finite convolutions
with the same base \(\beta\).

\begin{corollary}\label{cor:finite-convolutions}
For every integer \(m\ge1\), there exists \(\epsilon_m>0\)
such that for every \(\beta\in\{\beta_1,\beta_2\}\)
and \(p_1,\ldots,p_m\in[0,1]\),
\begin{equation}\label{eq:finite-convolution-drop}
\dim_{\rm H}(\nu_{\beta,p_1}*\cdots*\nu_{\beta,p_m})
\le1-\epsilon_m.
\end{equation}
In particular, every such convolution is singular with
respect to Lebesgue measure.
\end{corollary}

\begin{proof}
Fix \(m\) and \(\beta\).
Let \(T\) be the sum of \(m\) independent signed series
as in Lemma~\ref{lem:signed-factors}, with respective
biases \(p_1,\ldots,p_m\), and let \(T_N\) be the sum
of their \(N\)-term truncations.
The law of \(T\) is the image of
\(\nu_{\beta,p_1}*\cdots*\nu_{\beta,p_m}\) under
\(x\mapsto2x-mL_\beta\).

By independence and \eqref{eq:signed-binary-fourier},
\begin{equation}\label{eq:finite-convolution-amplitude}
|\E e^{i\xi T_N}|
\ge|\E e^{i\xi T}|
=\prod_{i=1}^m|\varphi_{p_i}(\xi)|
\qquad(\xi\in\R).
\end{equation}

Suppose that the frequencies \(\xi_1,\ldots,\xi_M\)
satisfy \eqref{eq:fourier-hypotheses} with
\(\lambda=\beta^2\), and that
\[
|\E e^{i\xi_jT_N}|\ge a
\qquad(1\le j\le M)
\]
for some \(0<a\le1/2\).
We use the proof of Proposition~\ref{prop:fourier-entropy}.
Take \(G\) as in \eqref{eq:positive-product}, with
\(b_j=a\) and \(\alpha_j=\arg\E e^{i\xi_jT_N}\).
The argument for \eqref{eq:fourier-gain} gives
\begin{equation}\label{eq:finite-convolution-gain}
\E\log G(T_N)\ge M\Psi(a)\ge\frac{Ma^2}{2}.
\end{equation}

For distinct values \(x,y\) of \(T_N\), the difference
\((x-y)/2\) is a polynomial in \(\beta^{-1}\) of
degree less than \(N\), with integer coefficients
of absolute value at most \(m\).
The norm argument in Lemma~\ref{lem:endpoint-separation}
gives
\begin{equation}\label{eq:finite-convolution-spacing}
1\le\frac{|x-y|}{2}
\frac{m\beta^N}{\beta-1}(mN)^2,
\qquad
|x-y|\ge\frac{2(\beta-1)}{m^3\beta^N N^2}.
\end{equation}

By \eqref{eq:finite-convolution-spacing}, since
\(\beta>3/2\) and \(|T_N|\le mL_\beta\),
we take \(h=\beta^{-N}/(m^3N^2)\) in the proof of
\eqref{eq:fourier-integral}, with \(mL_\beta\) in
place of \(L_\beta\).
This gives
\[
\sum_{x\in\operatorname{supp}(T_N)}G(x)
\le\frac{e^{B_\lambda}}{h}
(2mL_\beta+2+D_\lambda).
\]
By \eqref{eq:fourier-entropy-comparison} and
\eqref{eq:finite-convolution-gain},
\begin{equation}\label{eq:finite-convolution-entropy}
H_1(T_N)
\le N\log\beta-\frac{Ma^2}{2}
+2\log N+C_{\beta,m},
\end{equation}
where \(C_{\beta,m}\) depends only on \(\beta\) and \(m\).

We now take the frequencies in \eqref{eq:quartic-list}.
By \eqref{eq:finite-convolution-amplitude} and
\eqref{eq:fixed-fourier-lower},
\[
|\E e^{i\xi_jT_N}|
\ge\exp\left[
-\frac{mA_\beta}{2}
(1+\log(N+1))^{\gamma_*}
\right]
\ge N^{-1/4}
\]
for \(1\le j\le M\) and all sufficiently large \(N\),
since \(m\) is fixed and \(\gamma_*<1\).

Taking \(a=N^{-1/4}\) in
\eqref{eq:finite-convolution-entropy}, we obtain
\[
H_1(T_N)
\le N\log\beta-\frac{M}{2\sqrt N}
+2\log N+C_{\beta,m}.
\]
By \eqref{eq:quartic-list-size},
\[
\frac{M}{2\sqrt N}\sim\frac{\sqrt N}{4}.
\]
We choose \(N\) sufficiently large that, for both bases
and every \(p_1,\ldots,p_m\in[0,1]\),
\begin{equation}\label{eq:finite-convolution-block}
H_1(T_N)\le N\log\beta-1.
\end{equation}

The successive \(N\)-digit blocks of \(T\) are independent
and have the respective laws of \(\beta^{-kN}T_N\),
\(k\ge0\). After \(k\) blocks, the remaining sum lies in
\[
[-mL_\beta\beta^{-kN},mL_\beta\beta^{-kN}].
\]
Applying \eqref{eq:general-block-cover} to the independent
blocks of length \(N\) and using
\eqref{eq:finite-convolution-block}, we obtain
\[
\begin{aligned}
\dim_{\rm H}(\nu_{\beta,p_1}*\cdots*\nu_{\beta,p_m})
\le\frac{H_1(T_N)}{N\log\beta}\le1-\frac{1}{N\log\beta}\le1-\frac{1}{N\log2}<1.
\end{aligned}
\]
Taking \(\epsilon_m=1/(N\log2)\) proves
\eqref{eq:finite-convolution-drop}.
\end{proof}

For either base and each fixed \(0<p<1\), it follows
from Feng, Nguyen and Wang~\cite[Theorem~1.1,
equation~(1.2)]{FengNguyenWang} that
\[
\lim_{m\to\infty}\dim_{\rm H}(\nu_{\beta,p}^{*m})=1.
\]
Taking \(p_1=\cdots=p_m=p\) in
\eqref{eq:finite-convolution-drop}, we obtain
\(\epsilon_m\to0\) as \(m\to\infty\).

\clearpage

\chapter{Entropy loss for nearly deterministic digits}\label{app:extreme}
\setcounter{secnumdepth}{1}

Let $\mathbf U=(U_0,\ldots,U_{n-1})$ and
$1\le q\le\infty$.
By independence, $H_q(\mathbf U)=nH_{q,p}(1)$.
By Proposition~\ref{prop:finite-entropy-rate},
\begin{equation}\label{eq:entropy-loss-per-digit}
\frac{H_q(\mathbf U)-H_q(S_n)}n
=H_{q,p}(1)-\frac{H_{q,p}(n)}n
\longrightarrow H_{q,p}(1)-h_q(p)
\end{equation}
as $n\to\infty$.

Put $t=\min(p,1-p)$.
By \eqref{eq:rare-rate}, as $t\downarrow0$,
\[
h_1(p)\sim H(p),
\qquad
h_q(p)\sim\frac{q}{q-1}t
\quad(1<q<\infty\text{ fixed}).
\]
By Lemma~\ref{lem:rare-marks},
\[
\begin{aligned}
0\le nH(p)-H_{1,p}(n)
&=H_1(\mathbf M\mid S_n)\\
&\le\sum_{j=0}^{n-1}
H(\Prob(\mathsf M_j=1))\\
&\ll_\beta nt^2\log(1/t).
\end{aligned}
\]
Dividing by $n$ and letting $n\to\infty$ gives
\begin{equation}\label{eq:rare-shannon-loss}
0\le H(p)-h_1(p)
\ll_\beta t^2\log(1/t).
\end{equation}

We now consider $\beta_1$ and $\beta_2$
in Proposition~\ref{prop:quartic-bases}.
For each fixed $1\le q<\infty$, we obtain
an asymptotic formula for $H_{q,p}(1)-h_q(p)$
as $t\downarrow0$.

\section*{Exact overlaps and prefix weights}
\label{sec:quartic-prefix-weights}

By \eqref{eq:word-reversal}, we work with
$x_n(u)$ from Definition~\ref{def:word-sums}.
By \eqref{eq:bias-mass-reflection},
we may assume $p=t$.

For $u=(u_0,\ldots,u_{b-1})\in\{0,1\}^b$,
we set $k=\sum_{j=0}^{b-1}u_j$.
By independence,
\begin{equation}\label{eq:prefix-weight-probability}
\Prob(U_0=u_0,\ldots,U_{b-1}=u_{b-1})
=t^k(1-t)^{b-k}
=(1-t)^bw^k,
\qquad w=\frac{t}{1-t}.
\end{equation}

\begin{lemma}\label{lem:leading-words}
Let $(\beta,m)=(\beta_1,3)$ or $(\beta_2,4)$,
as in Proposition~\ref{prop:quartic-bases}.
Let
\[
U=0\underbrace{11\cdots1}_{m}0,
\qquad
V=1\underbrace{00\cdots0}_{m}1.
\]
For $\ell\ge0$, let
\(
0^\ell=\underbrace{00\cdots0}_{\ell}.
\)
Then $x_{m+2}(U)=x_{m+2}(V)$.
If $u,v\in\{0,1\}^n$ satisfy
\begin{equation}\label{eq:leading-finite-hypotheses}
\begin{gathered}
x_n(u)=x_n(v),\qquad u_0=0,\quad v_0=1,\\
\sum_{i=0}^{n-1}u_i\le m,
\qquad
\sum_{i=0}^{n-1}v_i<m,
\end{gathered}
\end{equation}
then $n\ge m+2$ and
\[
u=U0^{n-m-2},\qquad v=V0^{n-m-2}.
\]

For every integer $K>m$, there exists an integer
$b>m+1$, depending only on $\beta$ and $K$,
such that the following holds.
Let $n>b$ and suppose that
\[
x=x_n(u)=x_n(v),\qquad u_0=0,\quad v_0=1
\]
for some $u,v\in\{0,1\}^n$.
We set
\begin{equation}\label{eq:leading-prefix-minima}
\begin{aligned}
s=\min_{\substack{u\in\{0,1\}^n\\
x_n(u)=x,\ u_0=0}}
\sum_{i=0}^{b-1}u_i, \qquad
j=\min_{\substack{v\in\{0,1\}^n\\
x_n(v)=x,\ v_0=1}}
\sum_{i=0}^{b-1}v_i.
\end{aligned}
\end{equation}
Then
\begin{enumerate}
\item $s\ge m$, and $j=1$ implies $s\ge K$.

\item Suppose that $s=m$ and $j<m$. Then $j=2$.
Moreover, for any $u,v$ in \eqref{eq:leading-prefix-minima}
with
\[
\sum_{i=0}^{b-1}u_i=s,\qquad
\sum_{i=0}^{b-1}v_i=j,
\]
we have
\[
(u_0,\ldots,u_{b-1})=U0^{b-m-2},
\qquad
(v_0,\ldots,v_{b-1})=V0^{b-m-2}.
\]

\item For every $z\in\{0,1\}^{n-b}$, the value
\[
x=x_n(U0^{b-m-2}z)=x_n(V0^{b-m-2}z)
\]
satisfies $(s,j)=(m,2)$.
\end{enumerate}
\end{lemma}

\begin{proof}
Since $r=\beta^{-1}$ is a conjugate of $\beta$,
the polynomial identities in
\eqref{eq:quartic-bases} give
\begin{equation}\label{eq:leading-pair}
1+r^{m+1}=\sum_{i=1}^m r^i.
\end{equation}
In particular, $x_{m+2}(U)=x_{m+2}(V)$.
We set
\[
A=\sum_{i=1}^{m-1}r^i,
\qquad
B=\sum_{i=1}^{m-2}r^i+r^m+r^{m+1}.
\]
By \eqref{eq:leading-pair},
\[
1-A=(1-r)r^m>0,
\qquad
1-B=(1-2r^2)r^{m-1}>0,
\]
where the last inequality follows from
$r<3/5$ by \eqref{eq:quartic-bounds}.

Suppose that $u,v$ satisfy
\eqref{eq:leading-finite-hypotheses}.
Since $u_0=0$ and $v_0=1$,
\begin{equation}\label{eq:leading-cancellation}
\sum_{i=0}^{n-1}u_i(1-v_i)r^i
=
\sum_{i=0}^{n-1}v_i(1-u_i)r^i
\ge1.
\end{equation}
Since $A<1$, the left-hand side of
\eqref{eq:leading-cancellation}
has at least $m$ nonzero terms.
Thus, by \eqref{eq:leading-finite-hypotheses},
\[
m\le\sum_{i=0}^{n-1}u_i(1-v_i)
\le\sum_{i=0}^{n-1}u_i\le m.
\]
Consequently,
\[
\sum_{i=0}^{n-1}u_i=m,
\qquad u_iv_i=0\quad(0\le i<n).
\]
Since $B<1$, we must have
$u_i=1$ for $1\le i\le m-1$;
otherwise $x_n(u)\le B<1$.

Let $d$ be the largest index with $u_d+v_d>0$.
Since $r$ and $\beta$ are conjugate,
$x_n(u)=x_n(v)$ gives
$\sum_{i=0}^d u_i\beta^i
=\sum_{i=0}^d v_i\beta^i$.
Dividing by $\beta^d$, we obtain
\begin{equation}\label{eq:leading-reversed-equality}
\sum_{i=0}^d u_i r^{d-i}
=
\sum_{i=0}^d v_i r^{d-i}.
\end{equation}
If $u_d=1$, then the right-hand side of
\eqref{eq:leading-reversed-equality}
is at most $A<1$, while the left-hand side
is at least $1$.
Hence $v_d=1$ and $u_d=0$.
Applying $B<1$ to
\eqref{eq:leading-reversed-equality} gives
\[
u_i=1,\qquad d-m+1\le i\le d-1.
\]
Since $u_0=u_d=0$ and
$\sum_{i=1}^{d-1}u_i=m$, we have $d\ge m+1$.
If $d\ge m+2$, then $d-2\ge m$,
and hence
\[
\sum_{i=0}^{n-1}u_i
\ge\sum_{i=1}^{m-1}u_i+u_{d-2}+u_{d-1}
=m+1,
\]
a contradiction.
Thus $d=m+1$.
Since $u_iv_i=0$ for all $i$, we obtain
\[
u=U0^{n-m-2},\qquad v=V0^{n-m-2}.
\]

We now fix $K>m$.
For $n>b$, any two words $u,v\in\{0,1\}^n$
with $x_n(u)=x_n(v)$ satisfy
\begin{equation}\label{eq:leading-prefix-error}
\left|\sum_{i=0}^{b-1}(u_i-v_i)r^i\right|
\le\sum_{i=b}^{n-1}r^i
\le\frac{r^b}{1-r}.
\end{equation}
For $b$ sufficiently large that
$A+r^b/(1-r)<1$, this inequality gives $s\ge m$.

Let $b_\ell\to\infty$.
For each $\ell$, take words
$u^{(\ell)},v^{(\ell)}\in\{0,1\}^{n_\ell}$
with $n_\ell>b_\ell$ such that
\[
u^{(\ell)}_0=0,\qquad v^{(\ell)}_0=1,\qquad
x_{n_\ell}(u^{(\ell)})=x_{n_\ell}(v^{(\ell)}).
\]
Suppose that
\[
\sup_{\ell\ge1}
\sum_{i=0}^{b_\ell-1}
(u_i^{(\ell)}+v_i^{(\ell)})<\infty.
\]
Extend the first $b_\ell$ digits of each word by zeros.
By compactness of $\{0,1\}^{\mathbb N_0}$,
passing to a subsequence gives
\begin{equation}\label{eq:leading-prefix-limit}
(u_i^{(\ell)},v_i^{(\ell)})
\longrightarrow(u_i,v_i),
\qquad i\ge0.
\end{equation}
By Fatou's lemma,
\[
\sum_{i\ge0}(u_i+v_i)
\le\liminf_{\ell\to\infty}
\sum_{i=0}^{b_\ell-1}
(u_i^{(\ell)}+v_i^{(\ell)})
<\infty.
\]
By dominated convergence and
\eqref{eq:leading-prefix-error},
\begin{equation}\label{eq:leading-limit-equality}
\begin{aligned}
\left|\sum_{i\ge0}(u_i-v_i)r^i\right|
&=\lim_{\ell\to\infty}
\left|\sum_{i=0}^{b_\ell-1}
(u_i^{(\ell)}-v_i^{(\ell)})r^i\right|\\
&\le\lim_{\ell\to\infty}
\frac{r^{b_\ell}}{1-r}=0.
\end{aligned}
\end{equation}

Suppose that $j=1$ and $s<K$ for arbitrarily
large $b$. Choose $b_\ell\to\infty$ and
prefixes satisfying
\[
\sum_{i=0}^{b_\ell-1}u_i^{(\ell)}<K,
\qquad
\sum_{i=0}^{b_\ell-1}v_i^{(\ell)}=1.
\]
By \eqref{eq:leading-prefix-limit} and Fatou's lemma,
\[
u_0=0,\qquad v_0=1,\qquad
\sum_{i\ge0}u_i\le K-1,\qquad
v_i=0\quad(i\ge1).
\]
Thus \eqref{eq:leading-limit-equality} gives
\[
1=\sum_{i\ge1}u_i r^i.
\]
By conjugacy,
\[
1=\sum_{i\ge1}u_i\beta^i\ge\beta>1,
\]
a contradiction.
Hence $j=1$ implies $s\ge K$
for all sufficiently large $b$.

Next, suppose that $s=m$ and $j<m$.
We claim that, for all sufficiently large $b$,
\begin{equation}\label{eq:leading-initial-digits}
(u_0,\ldots,u_{m+1})=U,
\qquad
(v_0,\ldots,v_{m+1})=V
\end{equation}
whenever
\[
\sum_{i=0}^{b-1}u_i=m,
\qquad
\sum_{i=0}^{b-1}v_i=j<m.
\]
Otherwise, choose a sequence $b_\ell\to\infty$
for which \eqref{eq:leading-initial-digits} fails.
By \eqref{eq:leading-prefix-limit},
Fatou's lemma and \eqref{eq:leading-limit-equality},
the limits satisfy
\[
\begin{gathered}
u_0=0,\qquad v_0=1,\\
\sum_{i\ge0}u_i\le m,\qquad
\sum_{i\ge0}v_i<m,\\
\sum_{i\ge0}u_i r^i=\sum_{i\ge0}v_i r^i.
\end{gathered}
\]
By the first assertion of the lemma, the limits
are $U$ and $V$ followed by zeros.
By \eqref{eq:leading-prefix-limit},
\eqref{eq:leading-initial-digits} holds for all
sufficiently large $\ell$, a contradiction.

By \eqref{eq:leading-initial-digits} and
$\sum_{i=0}^{b-1}u_i=m$,
\[
(u_0,\ldots,u_{b-1})=U0^{b-m-2}.
\]
By \eqref{eq:leading-pair},
\begin{equation}\label{eq:leading-common-tail}
x_n(U0^{b-m-2}z)=x_n(V0^{b-m-2}z),
\qquad z\in\{0,1\}^{n-b}.
\end{equation}
Taking $z=(u_b,\ldots,u_{n-1})$ gives $j\le2$.
By (1), $s=m<K$ implies $j\ne1$.
Thus $j=2$.
By \eqref{eq:leading-initial-digits} and
$\sum_{i=0}^{b-1}v_i=2$,
\[
(v_0,\ldots,v_{b-1})=V0^{b-m-2}.
\]

Finally, choose $b>m+1$ sufficiently large
for (1) and (2) to hold.
For every $z\in\{0,1\}^{n-b}$,
\eqref{eq:leading-common-tail} gives
$s\le m$ and $j\le2$.
By (1) and (2),
\[
s=m,\qquad j<m
\quad\Longrightarrow\quad (s,j)=(m,2).
\]
This proves (3).
\end{proof}
\section*{Entropy rates and the largest atom}\label{sec:quartic-entropy-loss}

\begin{proposition}\label{prop:sharp-end-losses}
We use the notation of Lemma~\ref{lem:leading-words}.
As $t\downarrow0$,
\begin{align}
H(p)-h_1(p)
&\sim(m-2)t^m\log(1/t),
\label{eq:sharp-end-shannon}\\
H_{q,p}(1)-h_q(p)
&\sim\frac{q}{q-1}t^{m+2(q-1)}
\qquad(1<q<\infty\text{ fixed}).
\label{eq:sharp-end-renyi}
\end{align}
In particular,
\begin{equation}\label{eq:sharp-end-collision}
H_{2,p}(1)-h_2(p)\sim
\begin{cases}
2t^5,&\beta=\beta_1,\\
2t^6,&\beta=\beta_2.
\end{cases}
\end{equation}
\end{proposition}

\begin{proof}
By \eqref{eq:bias-mass-reflection},
we may assume $p=t$.
Fix $1\le q<\infty$ and set $H_{q,t}(0)=0$.
For $n\ge1$, write
\begin{equation}\label{eq:sharp-one-step-loss}
L_{q,n}=H_{q,t}(1)+H_{q,t}(n-1)-H_{q,t}(n).
\end{equation}
By \eqref{eq:entropy-loss-per-digit},
\begin{equation}\label{eq:sharp-average-loss}
\frac1N\sum_{n=1}^N L_{q,n}
=H_{q,t}(1)-\frac{H_{q,t}(N)}N
\longrightarrow H_{q,t}(1)-h_q(t).
\end{equation}
It therefore suffices to estimate $L_{q,n}$
uniformly for $n>b$, with $b$ fixed.

Choose an integer $K>m+q-1$ and let $b$ be
as in Lemma~\ref{lem:leading-words}.
Write $a_\ell=a_{\ell,t}$, extended by zero
outside $\A_\ell$, and let $w$ be as in
\eqref{eq:prefix-weight-probability}.
By independence,
\begin{equation}\label{eq:sharp-mass-decomposition}
\begin{aligned}
X(x)&=(1-t)a_{n-1}(x),\\
Y(x)&=t\,a_{n-1}(x-\beta^{n-1}),\\
a_n(x)&=X(x)+Y(x).
\end{aligned}
\end{equation}
For $n>b$, let $C_{s,j}$ be the set of $x$
with $X(x)Y(x)>0$ for which
\eqref{eq:leading-prefix-minima}, applied to
$\beta^{1-n}x$ by \eqref{eq:word-reversal},
gives the pair $(s,j)$.

We set
\begin{equation}\label{eq:sharp-power-sum}
M_q(\ell)=\sum_{x\in\A_\ell}a_\ell(x)^q,
\qquad
T_q=(1-t)^bM_q(n-b)^{1/q}.
\end{equation}
In particular, $M_1(\ell)=1$.

For $u\in\{0,1\}^b$, on the event
$(U_{n-1},\ldots,U_{n-b})=u$, we have
\[
S_n=S_{n-b}+\beta^{n-1}x_b(u).
\]
By independence and \eqref{eq:prefix-weight-probability},
\begin{equation}\label{eq:sharp-prefix-mass}
\begin{aligned}
&\Prob(S_n=x,\ (U_{n-1},\ldots,U_{n-b})=u)\\
&\qquad=(1-t)^bw^{\sum_{i=0}^{b-1}u_i}
a_{n-b}\bigl(x-\beta^{n-1}x_b(u)\bigr).
\end{aligned}
\end{equation}
For $u\in\{0,1\}^b$, set
\[
g_u(x)=\Prob(S_n=x,\ (U_{n-1},\ldots,U_{n-b})=u).
\]
By \eqref{eq:sharp-prefix-mass}
and \eqref{eq:sharp-power-sum},
\begin{equation}\label{eq:sharp-prefix-norm}
\|g_u\|_{\ell^q(C_{s,j})}
\le (1-t)^bw^{\sum_{i=0}^{b-1}u_i}
M_q(n-b)^{1/q}
=T_qw^{\sum_{i=0}^{b-1}u_i}.
\end{equation}
Since
\[
X(x)=\sum_{u:u_0=0}g_u(x),
\qquad
Y(x)=\sum_{u:u_0=1}g_u(x),
\]
\eqref{eq:leading-prefix-minima},
\eqref{eq:sharp-prefix-norm} and Minkowski's
inequality give
\begin{equation}\label{eq:sharp-class-norm}
\begin{aligned}
\|X\|_{\ell^q(C_{s,j})}
&\le T_q
\sum_{\substack{u_0=0\\\sum_{i=0}^{b-1}u_i\ge s}}
w^{\sum_{i=0}^{b-1}u_i}
\le2^bT_qw^s,\\
\|Y\|_{\ell^q(C_{s,j})}
&\le T_q
\sum_{\substack{u_0=1\\\sum_{i=0}^{b-1}u_i\ge j}}
w^{\sum_{i=0}^{b-1}u_i}
\le2^bT_qw^j.
\end{aligned}
\end{equation}

On $C_{m,2}$, Lemma~\ref{lem:leading-words}(2)
gives the unique minimizing prefixes
$U0^{b-m-2}$ and $V0^{b-m-2}$.
Thus \eqref{eq:sharp-prefix-norm} gives
\begin{equation}\label{eq:sharp-main-norm}
\begin{aligned}
\|X\|_{\ell^q(C_{m,2})}
&\le T_qw^m+2^bT_qw^{m+1}=(1+2^bw)T_qw^m,\\
\|Y\|_{\ell^q(C_{m,2})}
&\le T_qw^2+2^bT_qw^3=(1+2^bw)T_qw^2.
\end{aligned}
\end{equation}
We set $z_n=\beta^{n-1}(1+r^{m+1})$.
By Lemma~\ref{lem:leading-words}(2)--(3)
and \eqref{eq:leading-common-tail},
\[
C_{m,2}=z_n+\A_{n-b}.
\]
Moreover, \eqref{eq:sharp-prefix-mass} gives
\begin{equation}\label{eq:sharp-main-mass}
\begin{aligned}
X(z_n+y)&\ge(1-t)^bw^ma_{n-b}(y),\\
Y(z_n+y)&\ge(1-t)^bw^2a_{n-b}(y),
\end{aligned}
\qquad y\in\A_{n-b}.
\end{equation}

For $u,v\ge0$, put
\begin{equation}\label{eq:sharp-merging-function}
F_q(u,v)=
\begin{cases}
(u+v)\log(u+v)-u\log u-v\log v,&q=1,\\
(u+v)^q-u^q-v^q,&q>1,
\end{cases}
\end{equation}
where $0\log0=0$.
For $q=1$, merging the masses $u$ and $v$ reduces
the entropy by $F_1(u,v)$.
Feng and Wang~\cite[(3.9)--(3.10)]{FengWang2004} use the probability of
the digit $0$ as the bias. If the two words considered
there have length $\ell$ and probabilities $u$ and $v$
in our notation, then their function $g$ satisfies
\[
g(1-p)=\frac{F_1(u,v)}{\ell}.
\]
The function $F_q$ is nonnegative,
nondecreasing in each variable and homogeneous
of degree $q$.

For every class $C$, we have
\begin{equation}\label{eq:sharp-merging-norm}
\sum_{x\in C}F_q(X(x),Y(x))
\le F_q\bigl(\|X\|_{\ell^q(C)},
\|Y\|_{\ell^q(C)}\bigr).
\end{equation}
For $q>1$, \eqref{eq:sharp-merging-norm}
follows from \eqref{eq:sharp-merging-function}
and Minkowski's inequality
\[
\|X+Y\|_{\ell^q(C)}
\le\|X\|_{\ell^q(C)}+\|Y\|_{\ell^q(C)}.
\]
For $q=1$, the claim is immediate if $C$ is empty.
Otherwise, we use the identity
\[
F_1(u,v)=(u+v)H\left(\frac{u}{u+v}\right)
\qquad(u+v>0).
\]
By Jensen's inequality and the concavity of $H$,
\[
\begin{aligned}
&\sum_{x\in C}(X(x)+Y(x))
H\left(\frac{X(x)}{X(x)+Y(x)}\right)\\
&\le F_1\bigl(\|X\|_{\ell^1(C)},
\|Y\|_{\ell^1(C)}\bigr).
\end{aligned}
\]
This proves \eqref{eq:sharp-merging-norm} for $q=1$.
Combining \eqref{eq:sharp-class-norm}
and \eqref{eq:sharp-merging-norm} gives
\begin{equation}\label{eq:sharp-class-bound}
\sum_{x\in C_{s,j}}F_q(X(x),Y(x))
\le2^{bq}T_q^qF_q(w^s,w^j).
\end{equation}
By \eqref{eq:sharp-main-norm},
\eqref{eq:sharp-main-mass}
and \eqref{eq:sharp-merging-norm},
\begin{equation}\label{eq:sharp-main-bound}
\begin{aligned}
T_q^qF_q(w^m,w^2)
&\le\sum_{x\in C_{m,2}}F_q(X(x),Y(x))\\
&\le(1+2^bw)^qT_q^qF_q(w^m,w^2).
\end{aligned}
\end{equation}

We first consider $q=1$.
By independence and the Shannon entropy chain rule,
\begin{equation}\label{eq:sharp-shannon-step}
L_{1,n}
=H_1(U_{n-1}\mid S_n)
=\sum_{x\in\A_n}F_1(X(x),Y(x)).
\end{equation}
For $0<u\le v$,
\[
\begin{aligned}
F_1(u,v)
&=u\log(1+v/u)+v\log(1+u/v)\\
&=u\log(v/u)+O(u).
\end{aligned}
\]
Since $w=t/(1-t)$ and $m>2$,
\[
\begin{aligned}
F_1(w^m,w^2)
&=(m-2)w^m\log(1/w)+O(w^m)\\
&=(m-2)t^m\log(1/t)+O(t^m).
\end{aligned}
\]
By \eqref{eq:sharp-main-bound}
and $T_1=(1-t)^b$,
\begin{equation}\label{eq:sharp-shannon-main}
\sum_{x\in C_{m,2}}F_1(X(x),Y(x))
=(m-2)t^m\log(1/t)+O_b(t^m).
\end{equation}

For $(s,j)\ne(m,2)$ with $C_{s,j}\ne\varnothing$,
Lemma~\ref{lem:leading-words} gives either
$s=m$ and $j\ge m$, or $s\ge m+1$.
By monotonicity of $F_1$,
\[
F_1(w^s,w^j)\le
\begin{cases}
2w^m\log2,&s=m,\ j\ge m,\\
F_1(w^{m+1},1),&s\ge m+1.
\end{cases}
\]
Since
\[
F_1(w^{m+1},1)
\ll w^{m+1}\log(1/w)\ll t^m,
\]
by \eqref{eq:sharp-class-bound} we obtain
\begin{equation}\label{eq:sharp-shannon-error}
\sum_{\substack{0\le s,j\le b\\(s,j)\ne(m,2)}}
\sum_{x\in C_{s,j}}F_1(X(x),Y(x))
\ll_b (b+1)^2t^m\ll_b t^m.
\end{equation}
Combining \eqref{eq:sharp-shannon-step},
\eqref{eq:sharp-shannon-main}
and \eqref{eq:sharp-shannon-error} gives
\begin{equation}\label{eq:sharp-shannon-uniform}
L_{1,n}
=(m-2)t^m\log(1/t)+O_b(t^m),
\qquad n>b.
\end{equation}
The estimate is uniform in $n>b$.

We now consider $1<q<\infty$.
By \eqref{eq:sharp-mass-decomposition}
and \eqref{eq:sharp-power-sum},
\begin{equation}\label{eq:sharp-one-step-excess}
\begin{aligned}
\Delta_n
&=M_q(n)-\bigl((1-t)^q+t^q\bigr)M_q(n-1)\\
&=\sum_{x\in\A_n}F_q(X(x),Y(x)).
\end{aligned}
\end{equation}
Put $e=m+2(q-1)$.
Taylor's formula gives
\begin{equation}\label{eq:sharp-renyi-main}
\begin{aligned}
F_q(w^m,w^2)
&=w^{2q}
\bigl((1+w^{m-2})^q-1-w^{q(m-2)}\bigr)\\
&=(q+o(1))w^e.
\end{aligned}
\end{equation}
For every $0\le u\le v$, the mean value theorem gives
\[
F_q(u,v)\le q2^{q-1}uv^{q-1}.
\]
Consequently,
\begin{equation}\label{eq:sharp-class-exponent}
F_q(w^s,w^j)\ll_q w^{e_{s,j}},
\qquad
e_{s,j}=\max\{s,j\}+(q-1)\min\{s,j\}.
\end{equation}
For $(s,j)\ne(m,2)$ with $C_{s,j}\ne\varnothing$,
Lemma~\ref{lem:leading-words} gives
\[
e_{s,j}\ge
\begin{cases}
K+q-1,&j=1,\\
m+1+2(q-1),&j=2,\ s>m,\\
m+3(q-1),&j\ge3.
\end{cases}
\]
Since $K>m+q-1$ and $q>1$,
each lower bound is strictly greater than $e$.
Thus \eqref{eq:sharp-class-bound}
and \eqref{eq:sharp-class-exponent} give
\[
\sum_{(s,j)\ne(m,2)}
\sum_{x\in C_{s,j}}F_q(X(x),Y(x))
=o(t^e)M_q(n-b).
\]
Combining this estimate with
\eqref{eq:sharp-main-bound},
\eqref{eq:sharp-one-step-excess}
and \eqref{eq:sharp-renyi-main}, we obtain
\begin{equation}\label{eq:sharp-excess-uniform}
\Delta_n=(q+o(1))t^eM_q(n-b),
\qquad n>b,
\end{equation}
uniformly in $n>b$.

By \eqref{eq:sharp-mass-decomposition}
and Minkowski's inequality,
\[
(1-t)^qM_q(\ell-1)
\le M_q(\ell)\le M_q(\ell-1),
\qquad \ell\ge2.
\]
It follows that
\begin{equation}\label{eq:sharp-power-sum-ratio}
1\le\frac{M_q(n-b)}{M_q(n-1)}
\le(1-t)^{-q(b-1)}\longrightarrow1
\end{equation}
uniformly in $n>b$.
By \eqref{eq:sharp-one-step-loss},
\eqref{eq:sharp-one-step-excess},
\eqref{eq:sharp-excess-uniform}
and \eqref{eq:sharp-power-sum-ratio},
\begin{equation}\label{eq:sharp-renyi-uniform}
\begin{aligned}
L_{q,n}
&=\frac1{q-1}
\log\left(
1+\frac{\Delta_n}
{((1-t)^q+t^q)M_q(n-1)}
\right)\\
&=\left(\frac{q}{q-1}+o(1)\right)
t^{m+2(q-1)},
\qquad n>b,
\end{aligned}
\end{equation}
uniformly in $n>b$.

For fixed $t$ and $b$,
\[
\frac1N\sum_{n=1}^b L_{q,n}\longrightarrow0
\qquad(N\to\infty).
\]
Thus \eqref{eq:sharp-average-loss},
\eqref{eq:sharp-shannon-uniform}
and \eqref{eq:sharp-renyi-uniform}
give \eqref{eq:sharp-end-shannon}
and \eqref{eq:sharp-end-renyi}.
Taking $q=2$ gives \eqref{eq:sharp-end-collision}.
\end{proof}

By \eqref{eq:sharp-end-shannon}
and \eqref{eq:sharp-end-renyi},
for each fixed $1\le q<\infty$,
\[
h_q(p)<H_{q,p}(1)
\]
for all sufficiently small $t>0$.
For $q=\infty$, equality holds when
$0\le t\le1/3$.

\begin{corollary}\label{cor:quartic-largest-atom}
Let $\beta\in\{\beta_1,\beta_2\}$ as in
Proposition~\ref{prop:quartic-bases},
and use the notation of
Proposition~\ref{prop:largest-atom}.
If $t\le1/3$, then for every $n\ge1$,
\begin{equation}\label{eq:quartic-largest-atom}
\max_{x\in\A_n}a_{n,p}(x)=(1-t)^n,
\qquad
H_{\infty,p}(n)=-n\log(1-t).
\end{equation}
In particular,
\begin{equation}\label{eq:quartic-infinity-rate}
h_\infty(p)=H_{\infty,p}(1)=-\log(1-t).
\end{equation}
\end{corollary}

\begin{proof}
By \eqref{eq:quartic-bounds}, $r<3/5$.
Hence
\[
\frac{r^2}{1-r}
<\frac{(3/5)^2}{1-3/5}
=\frac9{10}<1.
\]
Since $t\le1/(2+1)$,
Proposition~\ref{prop:largest-atom} with $M=2$
gives the result.
\end{proof}

\setcounter{secnumdepth}{0}
\clearpage

\part{Finite estimates and bias profiles}\label{part:finite-bias}

\chapter{Finite errors and critical energies}\label{ch:finite}

By \eqref{eq:finite-entropy-error},
\[
0\le H_{q,p}(n)-nh_q(p)\le\log K(n).
\]
We refine this estimate for $q=1,2$ and obtain
bounds for $h_1(p)-h_2(p)$.

For $0<p<1$, we also prove the divergence of
\[
\E|X-X'|^{-D_2(\nu_{\beta,p})}
\]
and, for the two quartic Salem numbers
in Proposition~\ref{prop:quartic-bases}, of
\[
\sum_{n\ge0}e^{nh_2(p)}Q_n(p).
\]
Here $X,X'$ are independent copies of the series
in Definition~\ref{def:word-sums},
and $Q_n(p)$ is given by \eqref{eq:collision}.

For a Salem number $\beta\in(1,2)$ of degree $d$,
the estimate of Akiyama, Feng, Kempton and Persson~
\cite[Theorem~1.1]{AFKP} gives
\[
0\le H_{1,p}(n)-nh_1(p)
\le (d-2)\log(n+1)+O_\beta(1)
\qquad(0<p<1).
\]
For each fixed $0<p<1$, the next proposition reduces
the coefficient of $\log n$ in this upper bound
from $d-2$ to $(d-2)/2$.

\begin{proposition}\label{prop:centered-shannon-error}
We use the notation of
Proposition~\ref{prop:finite-entropy-rate}.
Let $d=2m+2$ be the degree of $\beta$,
and set $v=p(1-p)$.
For $n\ge1$, we put
\begin{equation}\label{eq:finite-entropy-defect}
e_q(n)=H_{q,p}(n)-nh_q(p).
\end{equation}
With $C_\beta^{\rm pair}$ and $K_\beta(n)$
as in \eqref{eq:split-bound}, we have
\begin{equation}\label{eq:centered-shannon-error}
0\le e_1(n)\le
\min\left\{
\log K_\beta(n),\
m+\log\left[
1+C_\beta^{\rm pair}m!
\left(\frac{4nv}{m}\right)^m
\right]
\right\}.
\end{equation}
For $p=0,1$, we have $e_1(n)=0$.
For each fixed $0<p<1$,
\[
e_1(n)\le m\log n+O_{\beta,p}(1).
\]
\end{proposition}

\begin{proof}
The first upper bound in
\eqref{eq:centered-shannon-error}
follows from \eqref{eq:finite-entropy-error}.
For $p=0,1$, all entropies and rates vanish.
We assume $0<p<1$.

For $\ell\ge n$, put
\[
B=\sum_{j=0}^{\ell-1}U_{n+j}\beta^j,
\qquad S_{n+\ell}=S_n+\beta^nB.
\]
By independence and the Shannon entropy chain rule,
\begin{equation}\label{eq:centered-conditional-entropy}
H_{1,p}(n)+H_{1,p}(\ell)-H_{1,p}(n+\ell)
=H_1(S_n,B\mid S_{n+\ell}).
\end{equation}

Let $\zeta_1,\overline{\zeta_1},\ldots,
\zeta_m,\overline{\zeta_m}$ be the conjugates
of $\beta$ on the unit circle.
For $1\le i\le m$, let
$\sigma_i:\mathbb Q(\beta)\to\mathbb C$
be the embedding with $\sigma_i(\beta)=\zeta_i$.
Set
\begin{equation}\label{eq:centered-distance}
\begin{aligned}
T(a)^2
=\sum_{i=1}^m
|\sigma_i(a)-\E\sigma_i(S_n)|^2=\sum_{i=1}^m
\left|\sigma_i(a)-p\sum_{j=0}^{n-1}\zeta_i^j\right|^2.
\end{aligned}
\end{equation}
By independence and $|\sigma_i(\beta)|=1$,
\begin{equation}\label{eq:centered-second-moment}
\begin{aligned}
\E T(S_n)^2
&=\sum_{i=1}^m
\E\left|\sum_{j=0}^{n-1}
(U_j-p)\sigma_i(\beta)^j\right|^2\\
&=\sum_{i=1}^m\sum_{j=0}^{n-1}
v|\sigma_i(\beta)|^{2j}
=mnv.
\end{aligned}
\end{equation}

For $x\in\A_{n+\ell}$ and $t\ge0$, we set
\[
\mathcal F_x
=\{(a,b)\in\A_n\times\A_\ell:
a+\beta^nb=x\},
\]
and
\[
N_x(t)=\#\{(a,b)\in\mathcal F_x:T(a)\le t\}.
\]
Let $(a,b),(a',b')\in\mathcal F_x$ with
\[
(a,b)\ne(a',b'),\qquad T(a),T(a')\le t.
\]
Since
\[
a+\beta^n b=a'+\beta^n b'=x,
\]
we have
\[
b-b'=\beta^{-n}(a'-a)\ne0.
\]
Hence
\begin{equation}\label{eq:centered-unit-circle-difference}
\begin{aligned}
\sum_{i=1}^m|\sigma_i(b-b')|^2
=\sum_{i=1}^m|\sigma_i(a-a')|^2\le(T(a)+T(a'))^2\le4t^2.
\end{aligned}
\end{equation}
By \eqref{eq:centered-unit-circle-difference}
and the arithmetic--geometric mean inequality,
\[
\prod_{i=1}^m|\sigma_i(b-b')|^2
\le
\left(\frac1m
\sum_{i=1}^m|\sigma_i(b-b')|^2\right)^m
\le\left(\frac{4t^2}{m}\right)^m.
\]
Let $\sigma_r$ be the embedding with
$\sigma_r(\beta)=r$.
Since $b,b'\in\A_\ell$,
\[
|\sigma_r(b-b')|
\le\sum_{j=0}^{\ell-1}r^j
\le\frac1{1-r}.
\]
Since $b-b'\in\mathbb Z[\beta]\setminus\{0\}$,
\begin{equation}\label{eq:centered-norm-bound}
\begin{aligned}
1
&\le|N_{\mathbb Q(\beta)/\mathbb Q}(b-b')|\\
&=|b-b'|\,|\sigma_r(b-b')|
\prod_{i=1}^m|\sigma_i(b-b')|^2\\
&\le\frac{|b-b'|}{1-r}
\left(\frac{4t^2}{m}\right)^m.
\end{aligned}
\end{equation}
In particular, $N_x(0)\le1$.
For $t>0$,
\[
|b-b'|\ge(1-r)
\left(\frac{4t^2}{m}\right)^{-m}.
\]
As in the proof of Lemma~\ref{lem:endpoint-split},
the possible values of $b$ lie in an interval
of length at most $(\beta-1)^{-1}$.
Thus, for every $t\ge0$,
\begin{equation}\label{eq:centered-fiber-count}
N_x(t)\le
1+C_\beta^{\rm pair}
\left(\frac{4t^2}{m}\right)^m.
\end{equation}

For $\lambda>0$, using
\eqref{eq:centered-fiber-count}, we obtain
\begin{equation}\label{eq:centered-gaussian-sum}
\begin{aligned}
Z_x(\lambda)
&:=\sum_{(a,b)\in\mathcal F_x}
e^{-\lambda T(a)^2}\\
&=\int_0^\infty
e^{-y}N_x\left(\sqrt{y/\lambda}\right)\,dy\\
&\le1+C_\beta^{\rm pair}
\left(\frac4{m\lambda}\right)^m
\int_0^\infty y^me^{-y}\,dy\\
&=1+C_\beta^{\rm pair}m!
\left(\frac4{m\lambda}\right)^m.
\end{aligned}
\end{equation}
Let $\pi_x$ denote the conditional law of
$(S_n,B)$ given $S_{n+\ell}=x$.
By nonnegativity of relative entropy
\cite[Theorem~8]{vanErvenHarremoes2014},
\begin{align*}
0
&\le\KL\left(
\pi_x\,\middle\Vert\,
\frac{e^{-\lambda T(a)^2}}{Z_x(\lambda)}
\right)\\
&=-H_1(\pi_x)
+\lambda\E(T(S_n)^2\mid S_{n+\ell}=x)
+\log Z_x(\lambda).
\end{align*}
Averaging over $S_{n+\ell}$ and using
\eqref{eq:centered-second-moment}
and \eqref{eq:centered-gaussian-sum} gives
\[
H_1(S_n,B\mid S_{n+\ell})
\le\lambda mnv+
\log\left[
1+C_\beta^{\rm pair}m!
\left(\frac4{m\lambda}\right)^m
\right].
\]
Taking $\lambda=(nv)^{-1}$, we obtain
\begin{equation}\label{eq:centered-conditional-bound}
H_1(S_n,B\mid S_{n+\ell})
\le m+\log\left[
1+C_\beta^{\rm pair}m!
\left(\frac{4nv}{m}\right)^m
\right]
=:E_n.
\end{equation}

By \eqref{eq:centered-conditional-entropy}
and \eqref{eq:centered-conditional-bound},
\[
H_{1,p}(n+\ell)
\ge H_{1,p}(n)+H_{1,p}(\ell)-E_n,
\qquad\ell\ge n.
\]
By induction,
\[
H_{1,p}(jn)
\ge jH_{1,p}(n)-(j-1)E_n,
\qquad j\ge1.
\]
Dividing by $j$ and letting $j\to\infty$,
Proposition~\ref{prop:finite-entropy-rate} gives
\[
nh_1(p)\ge H_{1,p}(n)-E_n.
\]
Thus $e_1(n)\le E_n$.
Together with \eqref{eq:finite-entropy-error},
this proves \eqref{eq:centered-shannon-error}.

For fixed $0<p<1$, we have
$E_n=m\log n+O_{\beta,p}(1)$,
which gives the last assertion.
\end{proof}
For $m=1$, we use $W,W_N$ and $L_\beta$
from Lemma~\ref{lem:signed-factors}.
Set
\[
J_N=\left\lfloor\frac{W}{r^N}\right\rfloor,
\qquad
C_{\rm sep}=1+\frac{1+2L_\beta}{2(\beta-1)}.
\]
Since $|W-W_N|\le L_\beta r^N$,
on the event $J_N=j$ we have
\[
(j-L_\beta)r^N
\le W_N<(j+1+L_\beta)r^N.
\]
Since $W_N=2X_N-L_\beta(1-r^N)$,
the possible values of $X_N$ given $J_N=j$
lie in an interval of length
\[
\frac{1+2L_\beta}{2}r^N.
\]

Let $T$ be as in \eqref{eq:centered-distance}
with $n=N$ and $m=1$.
By \eqref{eq:word-reversal}
and \eqref{eq:centered-second-moment},
\[
\beta^{N-1}X_N\law S_N,
\qquad
\E T(\beta^{N-1}X_N)^2=Nv.
\]
For distinct values $x,x'$ of $X_N$ satisfying
\[
T(\beta^{N-1}x),\ T(\beta^{N-1}x')\le t,
\]
the norm estimate in \eqref{eq:centered-norm-bound}
gives
\[
1\le
\frac{\beta^{N-1}|x-x'|}{1-r}(2t)^2.
\]
Hence, for $t>0$,
\begin{equation}\label{eq:signed-centered-separation}
|x-x'|\ge\frac{(\beta-1)r^N}{4t^2}.
\end{equation}

Set
\[
\mathcal B_j
=\{x:\Prob(X_N=x,J_N=j)>0\}.
\]
By \eqref{eq:signed-centered-separation},
\begin{equation}\label{eq:signed-centered-count}
\#\{x\in\mathcal B_j:
T(\beta^{N-1}x)\le t\}
\le1+4(C_{\rm sep}-1)t^2.
\end{equation}
The inequality also holds for $t=0$.

Integrating \eqref{eq:signed-centered-count}
as in \eqref{eq:centered-gaussian-sum} gives,
for $\lambda>0$,
\[
\sum_{x\in\mathcal B_j}
e^{-\lambda T(\beta^{N-1}x)^2}
\le1+\frac{4(C_{\rm sep}-1)}{\lambda}.
\]
By the relative entropy comparison used in
\eqref{eq:centered-conditional-bound},
\[
\begin{aligned}
H_1(W_N\mid J_N)
&=H_1(X_N\mid J_N)\\
&\le\lambda Nv+
\log\left(1+\frac{4(C_{\rm sep}-1)}{\lambda}\right).
\end{aligned}
\]
For $0<p<1$, taking $\lambda=(Nv)^{-1}$
and using $4v\le1$ gives
\begin{equation}\label{eq:signed-centered-entropy}
\begin{aligned}
H_1(W_N\mid J_N)
&\le1+\log[1+4(C_{\rm sep}-1)Nv]\\
&\le1+\log N+\log C_{\rm sep}.
\end{aligned}
\end{equation}
For $p=0,1$, we have $H_1(W_N\mid J_N)=0$.

\begin{lemma}\label{lem:midpoint-gaussian}
Let $\beta$ be a Salem number of degree $d=2m+2$,
and let $\zeta_i,\overline{\zeta_i}$,
$1\le i\le m$, be its conjugates on the unit circle.
For $x\in\Ord$, write $x^{(\zeta_i)}$
for its image under the embedding
$\beta\mapsto\zeta_i$.
We set
\begin{equation}\label{eq:midpoint-height}
H_\beta(x)=\left(\sum_{i=1}^m|x^{(\zeta_i)}|^2\right)^{1/2},
\qquad
c\ge\max\left\{
1,\ 2\max_{1\le i\le m}|1-\zeta_i^2|^{-1}
\right\}.
\end{equation}
With $Z_n$ as in \eqref{eq:difference-walk}, we set
\begin{equation}\label{eq:midpoint-transition}
\mathsf P^n(x,y)=\Prob(\beta^nx+Z_n=y),
\qquad x,y\in\Ord.
\end{equation}
Then for every $p\in[0,1]$, $n\ge1$ and
$x\in\Ord$,
\begin{equation}\label{eq:midpoint-gaussian}
\max\{\mathsf P^n(0,x),\mathsf P^n(x,0)\}
\le Q_n(p)
\exp\left(-\frac{H_\beta(x)^2}{m(n+c)}\right).
\end{equation}
\end{lemma}

\begin{proof}
Let $\theta=p^2+(1-p)^2\in[1/2,1]$
as in \eqref{eq:digit-factor}.
For $|z|=1$ and $\alpha\in\R$,
\begin{align*}
&\bigl(\theta\cosh\alpha
+(1-\theta)\Re z\bigr)^2\\
&\quad-
\left|\theta+\frac{1-\theta}{2}
(e^\alpha z+e^{-\alpha}\overline z)\right|^2\\
&=(2\theta-1)\sinh^2\alpha\ge0.
\end{align*}
Since
$\theta\cosh\alpha+(1-\theta)\Re z
\ge2\theta-1\ge0$, we obtain
\begin{equation}\label{eq:midpoint-factor-bound}
\left|\theta+\frac{1-\theta}{2}
(e^\alpha z+e^{-\alpha}\overline z)\right|
\le\theta\cosh\alpha+(1-\theta)\Re z.
\end{equation}

Let $\alpha_0,\ldots,\alpha_{n-1}\in\R$.
By \eqref{eq:collision-return}, independence,
\eqref{eq:orthogonality} and
\eqref{eq:midpoint-factor-bound},
\begin{align*}
&\E\left[
e^{\sum_{j=0}^{n-1}\alpha_j\Delta_j}
\mathbf1_{\{Z_n=x\}}\right]\\
&=\int_{\T^d}\chi_{-x}(y)
\prod_{j=0}^{n-1}
\E\left[
e^{\alpha_j\Delta_j}
\chi_{\beta^{n-1-j}\Delta_j}(y)
\right]\,d\Haar(y)\\
&\le\int_{\T^d}
\prod_{j=0}^{n-1}
\left[
\theta\cosh\alpha_j
+(1-\theta)\Re\chi_{\beta^{n-1-j}}(y)
\right]\,d\Haar(y)\\
&=\E\left[
\mathbf1_{\{Z_n=0\}}
\prod_{\substack{0\le j<n\\\Delta_j=0}}
\cosh\alpha_j
\right]\\
&\le Q_n(p)\prod_{j=0}^{n-1}\cosh\alpha_j.
\end{align*}
Here the last equality follows by expanding
the product and applying
\eqref{eq:orthogonality}.
Since $\log\cosh u\le u^2/2$
for $u\in\R$, we obtain
\begin{equation}\label{eq:midpoint-coefficient}
\E\left[
e^{\sum_{j=0}^{n-1}\alpha_j\Delta_j}
\mathbf1_{\{Z_n=x\}}
\right]
\le Q_n(p)
\exp\left(\frac12\sum_{j=0}^{n-1}\alpha_j^2\right).
\end{equation}

Fix $i\in\{1,\ldots,m\}$ and choose
$|\xi|=1$ such that
$\xi x^{(\zeta_i)}=|x^{(\zeta_i)}|$.
For $s\ge0$, set
\[
\alpha_j=s\Re(\xi\zeta_i^{n-1-j}),
\qquad 0\le j<n.
\]
On the event $Z_n=x$,
\[
\begin{aligned}
\sum_{j=0}^{n-1}\alpha_j\Delta_j
=s\Re\left(
\xi\sum_{j=0}^{n-1}\Delta_j\zeta_i^{n-1-j}
\right)=s|x^{(\zeta_i)}|.
\end{aligned}
\]
Moreover, by \eqref{eq:midpoint-height},
\begin{equation}\label{eq:midpoint-square-sum}
\begin{aligned}
\sum_{j=0}^{n-1}\alpha_j^2
&=s^2\sum_{j=0}^{n-1}
\Re(\xi\zeta_i^j)^2\\
&=s^2\left[
\frac n2+
\frac12\Re\left(
\xi^2\frac{1-\zeta_i^{2n}}{1-\zeta_i^2}
\right)
\right]\\
&\le s^2\left(
\frac n2+\frac1{|1-\zeta_i^2|}
\right)
\le\frac{s^2(n+c)}2.
\end{aligned}
\end{equation}
By \eqref{eq:midpoint-coefficient}
and \eqref{eq:midpoint-square-sum},
\[
\mathsf P^n(0,x)
\le Q_n(p)\exp\left(
-s|x^{(\zeta_i)}|+\frac{s^2(n+c)}4
\right).
\]
Taking $s=2|x^{(\zeta_i)}|/(n+c)$ gives
\[
\mathsf P^n(0,x)
\le Q_n(p)
\exp\left(-\frac{|x^{(\zeta_i)}|^2}{n+c}\right).
\]
Since
\[
\max_{1\le i\le m}|x^{(\zeta_i)}|^2
\ge\frac{H_\beta(x)^2}{m},
\]
we obtain
\begin{equation}\label{eq:midpoint-from-zero}
\mathsf P^n(0,x)
\le Q_n(p)
\exp\left(-\frac{H_\beta(x)^2}{m(n+c)}\right).
\end{equation}

By \eqref{eq:midpoint-height} and $|\zeta_i|=1$,
\[
H_\beta(-\beta^nx)^2
=\sum_{i=1}^m|\zeta_i^nx^{(\zeta_i)}|^2
=H_\beta(x)^2.
\]
By \eqref{eq:midpoint-transition}
and \eqref{eq:midpoint-from-zero},
\[
\begin{aligned}
\mathsf P^n(x,0)
&=\mathsf P^n(0,-\beta^nx)\\
&\le Q_n(p)
\exp\left(-\frac{H_\beta(-\beta^nx)^2}{m(n+c)}\right)\\
&=Q_n(p)
\exp\left(-\frac{H_\beta(x)^2}{m(n+c)}\right).
\end{aligned}
\]
Together with \eqref{eq:midpoint-from-zero},
this proves \eqref{eq:midpoint-gaussian}.
\end{proof}

\begin{proposition}\label{prop:gaussian-midpoint}
We use the notation of Lemma~\ref{lem:midpoint-gaussian}
and assume $1<\beta<2$.
We set
\begin{equation}\label{eq:midpoint-constants}
\begin{gathered}
a_\beta=\frac1{\beta-1},
\qquad L_\beta=\frac1{1-r},\\
\Lambda\ge2^{2m+2}a_\beta L_\beta m!m^m,
\qquad C_{\rm ret}=2^m+\Lambda.
\end{gathered}
\end{equation}
Write $Q_j=Q_j(p)$ and let $\rho=\rho(p)$
be as in \eqref{eq:pressure-rate}.
Then, for every $p\in[0,1]$ and $n,k\ge1$,
\begin{align}
Q_nQ_k
&\le Q_{n+k}
\le Q_nQ_k\left[
1+\Lambda
\left(\frac{(n+c)(k+c)}{n+k+2c}\right)^m
\right],
\label{eq:midpoint-split}\\
\frac{\rho^n}{C_{\rm ret}(n+c)^m}
&\le Q_n\le\rho^n.
\label{eq:midpoint-return}
\end{align}
For $\beta\in\{\beta_1,\beta_2\}$ as in
Proposition~\ref{prop:quartic-bases},
we may take
\begin{equation}\label{eq:quartic-return-constants}
c=2,\qquad\Lambda=60,\qquad C_{\rm ret}=62.
\end{equation}
\end{proposition}

\begin{proof}
For $n,k\ge1$, we set
\[
\mathcal M=
\{x\in\Ord:
\mathsf P^n(0,x)\mathsf P^k(x,0)>0\}.
\]
By independence and
\eqref{eq:midpoint-transition},
\begin{equation}\label{eq:midpoint-decomposition}
Q_{n+k}
=\sum_{x\in\mathcal M}
\mathsf P^n(0,x)\mathsf P^k(x,0)
\ge Q_nQ_k.
\end{equation}
For $x\in\mathcal M$,
\eqref{eq:midpoint-transition} gives
\[
\Prob(Z_n=x)>0,
\qquad
\Prob(Z_k=-\beta^kx)>0.
\]
Hence, by \eqref{eq:collision-return},
\begin{equation}\label{eq:midpoint-real-bounds}
\begin{aligned}
|x|
&\le\beta^{-k}\sum_{j=0}^{k-1}\beta^j
=\sum_{j=1}^k\beta^{-j}<a_\beta,\\
|x^{(r)}|
&\le\sum_{j=0}^{n-1}r^j<L_\beta,
\end{aligned}
\end{equation}
where $x^{(r)}$ denotes the image of $x$
under $\beta\mapsto r$.

For $u\ge0$, we put
\[
N(u)=\#\{x\in\mathcal M:H_\beta(x)\le u\}.
\]
Let $x,y\in\mathcal M$ satisfy
$x\ne y$ and $H_\beta(x),H_\beta(y)\le u$.
By \eqref{eq:midpoint-height}
and \eqref{eq:midpoint-real-bounds},
\[
|(x-y)^{(\zeta_i)}|\le2u,
\qquad |(x-y)^{(r)}|\le2L_\beta.
\]
Since $x-y\in\Ord\setminus\{0\}$,
\begin{equation}\label{eq:midpoint-norm}
\begin{aligned}
1
&\le|N_{\mathbb Q(\beta)/\mathbb Q}(x-y)|\\
&=|x-y|\,|(x-y)^{(r)}|
\prod_{i=1}^m|(x-y)^{(\zeta_i)}|^2\\
&\le2L_\beta|x-y|(2u)^{2m}.
\end{aligned}
\end{equation}
Thus, for $u>0$,
\[
|x-y|\ge\frac1{2L_\beta(2u)^{2m}}.
\]
Since $\mathcal M\subset(-a_\beta,a_\beta)$,
we obtain
\begin{equation}\label{eq:midpoint-state-count}
N(u)\le1+2^{2m+2}a_\beta L_\beta u^{2m}.
\end{equation}
For $u=0$, \eqref{eq:midpoint-norm}
gives $N(0)\le1$.

As in \eqref{eq:centered-gaussian-sum}, using
\eqref{eq:midpoint-state-count}, for every $s>0$,
\begin{equation}\label{eq:midpoint-gaussian-sum}
\begin{aligned}
\sum_{x\in\mathcal M}e^{-H_\beta(x)^2/s^2}
&=\int_0^\infty N(s\sqrt v)e^{-v}\,dv\\
&\le1+2^{2m+2}a_\beta L_\beta s^{2m}
\int_0^\infty v^me^{-v}\,dv\\
&=1+2^{2m+2}a_\beta L_\beta m!s^{2m}.
\end{aligned}
\end{equation}
By \eqref{eq:midpoint-gaussian},
\[
\begin{aligned}
\mathsf P^n(0,x)\mathsf P^k(x,0)
\le Q_nQ_k
\exp\left[
-\frac{H_\beta(x)^2}{m}
\left(\frac1{n+c}+\frac1{k+c}\right)
\right]=Q_nQ_ke^{-H_\beta(x)^2/s^2},
\end{aligned}
\]
where
\[
s^2=m\frac{(n+c)(k+c)}{n+k+2c}.
\]
By \eqref{eq:midpoint-decomposition},
\eqref{eq:midpoint-gaussian-sum}
and \eqref{eq:midpoint-constants},
\[
\begin{aligned}
Q_{n+k}\le Q_nQ_k\sum_{x\in\mathcal M}
e^{-H_\beta(x)^2/s^2}\le Q_nQ_k\left[
1+\Lambda
\left(\frac{(n+c)(k+c)}{n+k+2c}\right)^m
\right].
\end{aligned}
\]
This proves \eqref{eq:midpoint-split}.

Since
\[
\frac{(n+c)(k+c)}{n+k+2c}\le n+c,
\]
\eqref{eq:midpoint-split} gives
\[
Q_{n+k}\le Q_nQ_k[1+\Lambda(n+c)^m].
\]
By induction,
\begin{equation}\label{eq:midpoint-iteration}
Q_{jn}\le Q_n^j[1+\Lambda(n+c)^m]^{j-1},
\qquad j\ge1.
\end{equation}
Taking $j$th roots and letting $j\to\infty$,
we obtain from \eqref{eq:pressure-rate}
\[
\rho^n
\le Q_n[1+\Lambda(n+c)^m]
\le C_{\rm ret}(n+c)^mQ_n.
\]
Together with $Q_n\le\rho^n$ from
\eqref{eq:pressure-rate},
this proves \eqref{eq:midpoint-return}.

For $\beta\in\{\beta_1,\beta_2\}$, we have $m=1$.
By \eqref{eq:quartic-conjugate-bounds},
\[
|1-\zeta^2|>\frac32.
\]
Thus $c=2$ satisfies \eqref{eq:midpoint-height}.
Moreover, by \eqref{eq:quartic-bounds},
$\beta>5/3$, and hence
\[
\begin{aligned}
a_\beta L_\beta
=\frac{\beta}{(\beta-1)^2}=\frac1{\beta-1}+\frac1{(\beta-1)^2}<\frac32+\frac94=\frac{15}{4}.
\end{aligned}
\]
Consequently,
\[
2^{2m+2}a_\beta L_\beta m!m^m
=16a_\beta L_\beta<60.
\]
By \eqref{eq:midpoint-constants},
we may take $\Lambda=60$
and $C_{\rm ret}=62$.
This proves \eqref{eq:quartic-return-constants}.
\end{proof}
By \eqref{eq:finite-entropy-defect},
\eqref{eq:collision} and \eqref{eq:pressure-rate},
\begin{equation}\label{eq:midpoint-error-identity}
e_2(n)=H_{2,p}(n)-nh_2(p)
=\log\frac{\rho^n}{Q_n}.
\end{equation}
Combining \eqref{eq:finite-entropy-error}
and \eqref{eq:midpoint-return} gives
\begin{equation}\label{eq:midpoint-error}
\begin{gathered}
0\le e_2(n)\le E_\beta(n),\\
E_\beta(n)=\min\left\{
\log K_\beta(n),\
\log[C_{\rm ret}(n+c)^m]
\right\}.
\end{gathered}
\end{equation}

By Proposition~\ref{prop:pressure}
and \eqref{eq:midpoint-error-identity},
\[
n\ppr(p)=\log(\beta^nQ_n)+e_2(n)\ge0.
\]
Hence \eqref{eq:midpoint-error} gives
\begin{equation}\label{eq:midpoint-pressure-bound}
\max\left\{0,\frac{\log(\beta^nQ_n)}n\right\}
\le\ppr(p)
\le\frac{\log(\beta^nQ_n)+E_\beta(n)}n.
\end{equation}

For $\beta\in\{\beta_1,\beta_2\}$,
by \eqref{eq:split-bound}
and \eqref{eq:quartic-return-constants},
\begin{equation}\label{eq:quartic-collision-error}
0\le e_2(n)\le
\log\min\left\{
1+\frac{\beta}{(\beta-1)^2}n^2,\
62(n+2)
\right\}.
\end{equation}
For $p=0,1$, we have $Q_n=\rho=1$
and hence $e_2(n)=0$.

\begin{proposition}\label{prop:two-sided-finite-gap}
We use the notation of
Propositions~\ref{prop:centered-shannon-error}
and \ref{prop:pressure}.
For $n\ge1$, set
\begin{equation}\label{eq:finite-gap-notation}
\begin{aligned}
G_n^*&=H_{1,p}(n)-H_{2,p}(n),\\
S_\beta(n,p)
&=\min\left\{
\log K_\beta(n),\
m+\log\left[
1+C_\beta^{\rm pair}m!
\left(\frac{4nv}{m}\right)^m
\right]
\right\}.
\end{aligned}
\end{equation}
Let $E_\beta(n)$ be as in \eqref{eq:midpoint-error}.
Then
\begin{equation}\label{eq:two-sided-finite-gap}
\max\{0,G_n^*-S_\beta(n,p)\}
\le n\gap(p)
\le G_n^*+E_\beta(n).
\end{equation}
For $\beta\in\{\beta_1,\beta_2\}$, we take $c=2$, $\Lambda=60$
and $C_{\rm ret}=62$ as in \eqref{eq:quartic-return-constants}.
Then
\begin{equation}\label{eq:quartic-entropy-errors}
\begin{aligned}
S_\beta(n,p)
&=\min\left\{
\log(1+C_\beta^{\rm pair}n^2),\
1+\log(1+4C_\beta^{\rm pair}nv)
\right\},\\
E_\beta(n)
&=\log\min\left\{
1+C_\beta^{\rm pair}n^2,\ 62(n+2)
\right\}.
\end{aligned}
\end{equation}
For $p=0,1$, we have
$ e_1(n)=e_2(n)=G_n^*=\gap(p)=0.
$
Moreover, for every $p\in[0,1]$,
\begin{align}
\ppr(p)>0
&\quad\Longleftrightarrow\quad
\exists n\ge1:\ \beta^nQ_n(p)>1,
\label{eq:finite-pressure-test}\\
\ssr(p)>0
&\quad\Longleftrightarrow\quad
\exists n\ge1:\ H_{1,p}(n)<n\log\beta,
\label{eq:finite-shannon-test}\\
\gap(p)>0
&\quad\Longleftrightarrow\quad
\exists n\ge1:\ G_n^*>S_\beta(n,p)
\notag\\
&\quad\Longleftrightarrow\quad
\exists n\ge1:\ G_n^*>\log K_\beta(n).
\label{eq:finite-gap-test}
\end{align}
\end{proposition}

\begin{proof}
By \eqref{eq:finite-entropy-defect}
and \eqref{eq:finite-gap-notation},
\begin{equation}\label{eq:two-sided-gap-identity}
n\gap(p)=G_n^*-e_1(n)+e_2(n).
\end{equation}
By \eqref{eq:centered-shannon-error}
and \eqref{eq:midpoint-error},
\[
0\le e_1(n)\le S_\beta(n,p),
\qquad
0\le e_2(n)\le E_\beta(n).
\]
Combining these inequalities with
\eqref{eq:two-sided-gap-identity}
and $\gap(p)\ge0$ from Proposition~\ref{prop:pressure}
proves \eqref{eq:two-sided-finite-gap}.
Taking $m=1$ and using
\eqref{eq:quartic-return-constants}
gives \eqref{eq:quartic-entropy-errors}.
For $p=0,1$, Proposition~\ref{prop:finite-entropy-rate}
gives $e_1(n)=e_2(n)=0$.

The equivalence \eqref{eq:finite-pressure-test}
is part of Proposition~\ref{prop:pressure}.
By Proposition~\ref{prop:finite-entropy-rate},
\[
\begin{aligned}
\ssr(p)>0
&\quad\Longleftrightarrow\quad h_1(p)<\log\beta\\
&\quad\Longleftrightarrow\quad
\inf_{n\ge1}\frac{H_{1,p}(n)}n<\log\beta\\
&\quad\Longleftrightarrow\quad
\exists n\ge1:\ H_{1,p}(n)<n\log\beta.
\end{aligned}
\]
This proves \eqref{eq:finite-shannon-test}.

By \eqref{eq:finite-gap-notation}
and \eqref{eq:two-sided-finite-gap},
\[
\begin{aligned}
G_n^*>\log K_\beta(n)
&\quad\Longrightarrow\quad
G_n^*>S_\beta(n,p)\\
&\quad\Longrightarrow\quad
\gap(p)>0.
\end{aligned}
\]
Conversely, suppose that $\gap(p)>0$.
By Proposition~\ref{prop:finite-entropy-rate}
and \eqref{eq:split-bound},
\[
\frac{G_n^*-\log K_\beta(n)}n
\longrightarrow\gap(p)>0.
\]
Hence, for all sufficiently large $n$,
\[
G_n^*>\log K_\beta(n)\ge S_\beta(n,p).
\]
This proves \eqref{eq:finite-gap-test}.
\end{proof}

By \eqref{eq:dimension-dictionary}
and \eqref{eq:two-sided-finite-gap},
\begin{equation}\label{eq:two-sided-dimension-gap}
\frac{\max\{0,G_n^*-S_\beta(n,p)\}}{n\log\beta}
\le D_1(\nu_{\beta,p})-D_2(\nu_{\beta,p})
\le\frac{G_n^*+E_\beta(n)}{n\log\beta}.
\end{equation}

The divergence of the energy at the correlation
dimension also follows from an estimate for dyadic
sums. Indeed, let $0<r<1$, $\beta=r^{-1}$ and $0<p<1$.
Write $\nu=\nu_{\beta,p}$, $D=D_2(\nu)$ and
\[
B_n=\sum_{I\in\mathcal D_{2^{-n}}}\nu(I)^2.
\]
Peres and Solomyak~\cite[Theorem~1.1]{PeresSolomyak}
proved the existence of $D$.
Their proof also gives
\[
B_{n+m}\le M B_nB_m\qquad(n,m\ge1)
\]
for some $M>1$.
See Shmerkin and Solomyak~
\cite[Proposition~5.4 and the remark following it]{ShmerkinSolomyak}
with $q=2$.

For fixed $n\ge1$, iteration gives
$B_{kn}\le M^{k-1}B_n^k$.
Since $B_{kn}^{1/k}\to 2^{-nD}$ as $k\to\infty$,
we obtain, by \eqref{eq:cell-pairs},
\[
C_p(2^{-n})\ge B_n\ge M^{-1}2^{-nD}.
\]
We show below that $D>0$.
By monotonicity of $C_p$,
\[
D\int_{2^{-n}}^{2^{1-n}}C_p(u)u^{-D-1}\,\mathrm du
\ge\frac{1-2^{-D}}{M}.
\]
Summing over $n\ge1$ and using
\eqref{eq:energy-integral} gives $I_D(\nu)=\infty$.

At equal weights, Peres, Schlag and Solomyak~
\cite[author version, proof of Proposition~4.1(i),
(4.2)--(4.4)]{PSS} use a triangular kernel to estimate
the contribution of the translated tails.
We use Cauchy--Schwarz in \eqref{eq:translated-near-pair}
and obtain the explicit lower bound in
\eqref{eq:critical-energy-truncated}.

\begin{theorem}\label{thm:critical-near-energy}
Let $0<r<1$, $\beta=r^{-1}$ and $0<p<1$.
Let $X,X'$ be independent copies of the series in
Definition~\ref{def:word-sums}.
Set
\[
L_\beta=\frac1{1-r},
\qquad R=\frac2{(1-r)^2},
\qquad
C(t)=\Prob(|X-X'|\le t),
\qquad C_n=C(Rr^n).
\]
Then the correlation dimension $D=D_2(\nu_{\beta,p})$
exists, with $0<D\le1$, and
\begin{equation}\label{eq:near-critical-return}
C_{n+k}\le3C_nC_k,\qquad
C_n\ge\frac13r^{nD}
\qquad(n,k\ge1).
\end{equation}
Moreover, for every $N\ge1$,
\begin{equation}\label{eq:critical-energy-truncated}
\E\min\{|X-X'|^{-D},(Rr^N)^{-D}\}
\ge\frac{N(1-r^D)}{3R^D}.
\end{equation}
In particular,
\[
\E|X-X'|^{-D}=\infty.
\]
\end{theorem}

\begin{proof}
For $t>0$, let $I_j=[jt,(j+1)t)$,
$j\in\Z$.
For $z\in\R$, we set
\[
a_j=\Prob(X\in I_j),
\qquad b_j=\Prob(X'+z\in I_j).
\]
By the first inequality in \eqref{eq:cell-pairs},
\[
\sum_{j\in\Z}a_j^2\le C(t),
\qquad
\sum_{j\in\Z}b_j^2\le C(t).
\]
Hence, by Cauchy--Schwarz,
\begin{equation}\label{eq:translated-near-pair}
\begin{aligned}
\Prob(|X-X'-z|\le t)
&\le\sum_{h=-1}^1\sum_{j\in\Z}a_jb_{j+h}\\
&\le3
\left(\sum_{j\in\Z}a_j^2\right)^{1/2}
\left(\sum_{j\in\Z}b_j^2\right)^{1/2}\\
&\le3C(t).
\end{aligned}
\end{equation}

We write
\[
X=X_n+r^nY,\qquad X'=X'_n+r^nY',
\]
where $Y,Y'$ are independent copies of $X$,
independent of $(X_n,X'_n)$.
We set
\[
A_{n,k}=
\{|X_n-X'_n|\le r^n(L_\beta+Rr^k)\}.
\]
Since $|Y-Y'|\le L_\beta$ and
$2L_\beta+Rr^k\le R$, we have
\begin{equation}\label{eq:near-prefix-inclusions}
\{|X-X'|\le Rr^{n+k}\}
\subseteq A_{n,k}
\subseteq\{|X-X'|\le Rr^n\}.
\end{equation}
In particular, $\Prob(A_{n,k})\le C_n$.
By independence and \eqref{eq:translated-near-pair},
\begin{equation}\label{eq:near-conditional-pair}
\begin{aligned}
&\Prob(|X-X'|\le Rr^{n+k}\mid X_n,X'_n)\\
&\quad=
\Prob\left(
\left|Y-Y'+\frac{X_n-X'_n}{r^n}\right|
\le Rr^k\,\middle|\,X_n,X'_n
\right)\\
&\quad\le3C_k.
\end{aligned}
\end{equation}
Combining \eqref{eq:near-prefix-inclusions}
and \eqref{eq:near-conditional-pair} gives
\begin{equation}\label{eq:near-submultiplicativity}
\begin{aligned}
C_{n+k}
&=\E\left[
\mathbf1_{A_{n,k}}
\Prob(|X-X'|\le Rr^{n+k}\mid X_n,X'_n)
\right]\\
&\le3C_k\Prob(A_{n,k})
\le3C_nC_k.
\end{aligned}
\end{equation}

Since $X\in[0,L_\beta]$,
\[
\#\{j\in\Z:a_j>0\}
\le1+\left\lfloor\frac{L_\beta}{t}\right\rfloor
\le2+\frac{L_\beta}{t}.
\]
By Cauchy--Schwarz and \eqref{eq:cell-pairs},
\[
C(t)\ge\sum_{j\in\Z}a_j^2
\ge\left(2+\frac{L_\beta}{t}\right)^{-1}.
\]
In particular,
\begin{equation}\label{eq:near-grid-lower}
1\ge C_n\ge\frac{r^n}{2+L_\beta/R}>0.
\end{equation}
By \eqref{eq:near-submultiplicativity},
$\log(3C_n)$ is subadditive.
Fekete's lemma and \eqref{eq:near-grid-lower}
give
\begin{equation}\label{eq:near-dimension-supremum}
D:=\lim_{n\to\infty}\frac{\log(3C_n)}{n\log r}
=\sup_{n\ge1}\frac{\log(3C_n)}{n\log r}
\in[0,1].
\end{equation}
For $Rr^{n+1}\le t<Rr^n$,
\[
C_{n+1}\le C(t)\le C_n,
\qquad \log t=n\log r+O(1).
\]
Thus
\[
D=\lim_{t\downarrow0}\frac{\log C(t)}{\log t}.
\]
By \eqref{eq:cell-pairs},
\[
\log C(t)=\log\sum_{j\in\Z}a_j^2+O(1),
\]
so $D=D_2(\nu_{\beta,p})$.
Moreover, \eqref{eq:near-dimension-supremum}
gives
\[
\log(3C_n)\ge nD\log r,
\]
and therefore
\[
C_n\ge\frac13r^{nD}.
\]
This proves \eqref{eq:near-critical-return}.

We now prove $D>0$.
We write $\nu=\nu_{\beta,p}$.
Since $X\law U_0+rY$,
\begin{equation}\label{eq:near-atomic-identity}
\nu(\{x\})
=(1-p)\nu(\{x/r\})
+p\nu(\{(x-1)/r\}).
\end{equation}
Suppose that $\nu$ has an atom.
Let $M>0$ be its maximal atomic mass and set
\[
x_*=\max\{x:\nu(\{x\})=M\}.
\]
By \eqref{eq:near-atomic-identity}
and $0<p<1$,
\[
\nu(\{x_*/r\})
=\nu(\{(x_*-1)/r\})=M.
\]
By the definition of $x_*$,
\[
0\le x_*,\qquad x_*/r\le x_*,
\]
so $x_*=0$.
However, $\nu(\{-1/r\})=M>0$,
contrary to $\operatorname{supp}\nu\subset[0,L_\beta]$.
Thus $\nu$ has no atoms, and
\[
C_n\downarrow\Prob(X=X')=0.
\]
Taking $n$ with $3C_n<1$ in
\eqref{eq:near-dimension-supremum} gives
\[
D\ge\frac{\log(3C_n)}{n\log r}>0.
\]

Finally, for $\tau>0$,
\[
\min\{|X-X'|^{-D},\tau^{-D}\}
=\int_\tau^\infty
Dt^{-D-1}\mathbf1_{\{|X-X'|\le t\}}\,dt.
\]
By Tonelli's theorem, as in
\eqref{eq:energy-integral},
\[
\E\min\{|X-X'|^{-D},\tau^{-D}\}
=D\int_\tau^\infty t^{-D-1}C(t)\,dt.
\]
Taking $\tau=Rr^N$ and applying
\eqref{eq:near-critical-return}, we obtain
\[
\begin{aligned}
D\int_{Rr^N}^\infty t^{-D-1}C(t)\,dt&\ge
\sum_{j=1}^N C_j
\bigl[(Rr^j)^{-D}-(Rr^{j-1})^{-D}\bigr]\\
&\ge
\frac13\sum_{j=1}^N r^{jD}
\bigl[(Rr^j)^{-D}-(Rr^{j-1})^{-D}\bigr]=\frac{N(1-r^D)}{3R^D}.
\end{aligned}
\]
This proves \eqref{eq:critical-energy-truncated}.
Since $D>0$, letting $N\to\infty$ and applying
the monotone convergence theorem gives
$
\E|X-X'|^{-D}=\infty.
$
\end{proof}

\begin{corollary}\label{cor:critical-exact-returns}
We use the notation of
Proposition~\ref{prop:gaussian-midpoint}.
Let $\beta\in\{\beta_1,\beta_2\}$ and $0<p<1$.
Then, for every $N\ge1$,
\begin{equation}\label{eq:critical-exact-returns-truncated}
\sum_{n=1}^N\rho^{-n}Q_n(p)
\ge\frac1{62}\sum_{n=1}^N\frac1{n+2}.
\end{equation}
In particular,
\[
\sum_{n\ge0}\rho^{-n}Q_n(p)=\infty.
\]
\end{corollary}

\begin{proof}
Taking $m=1$ in \eqref{eq:midpoint-return}
and using \eqref{eq:quartic-return-constants},
we obtain
\[
\rho^{-n}Q_n(p)\ge\frac1{62(n+2)},
\qquad n\ge1.
\]
Summing over $1\le n\le N$ gives
\eqref{eq:critical-exact-returns-truncated}.
Consequently,
\[
\sum_{n\ge0}\rho^{-n}Q_n(p)
\ge\frac1{62}\sum_{n\ge1}\frac1{n+2}
=\infty.
\]
\end{proof}

For $m>1$,
$\sum_{n\ge1}\frac1{C_{\rm ret}(n+c)^m}<\infty.$
Thus \eqref{eq:midpoint-return} does not determine
whether
\[
\sum_{n\ge0}\rho^{-n}Q_n(p)
\]
diverges when $m>1$.

\clearpage
\chapter{The bias profile and finite tests}\label{ch:bias}

We study the dependence of $Q_n(p)$ and
$\ppr(p)$ on $p$.
By \eqref{eq:haar-product} and \eqref{eq:digit-factor},
\begin{equation}\label{eq:bias-product}
Q_n(p)=
\int_{\T^d}\prod_{j=0}^{n-1}
\left[
\theta+(1-\theta)\cos\bigl(2\pi(A^jy)_0\bigr)
\right]\,d\Haar(y),
\qquad
\theta=p^2+(1-p)^2.
\end{equation}

We fix a Salem number $\beta\in(1,2)$
of degree $d$ and use $A$ and $\Haar$
as in Proposition~\ref{prop:haar-product}.
Choose an integer
$K>\max\{2,1+\|A\|_\infty\}$, where
$\|A\|_\infty=\max_i\sum_j|A_{ij}|$.
We set
\[
I_h=\left[\frac{h-1/2}{K},\frac{h+1/2}{K}\right)
\pmod1,
\qquad 0\le h<K.
\]
For $n\ge1$, let $\mathcal P_n$ be the partition
of $\T^d$ consisting of the nonempty sets
\begin{equation}\label{eq:scalar-partition}
\{y\in\T^d:(A^jy)_0\in I_{h_j},\ 0\le j<n\},
\qquad
(h_0,\ldots,h_{n-1})\in\{0,\ldots,K-1\}^n.
\end{equation}

For $1/2\le\theta'\le1$, we set
\begin{equation}\label{eq:bias-psi-factor}
\psi(y)=1-\cos(2\pi y_0),
\qquad
g_{\theta'}(y)=1-(1-\theta')\psi(y).
\end{equation}
We define
\begin{equation}\label{eq:bias-normalized-product}
\begin{aligned}
\widetilde Q_n(\theta')
&=\int_{\T^d}
\prod_{j=0}^{n-1}g_{\theta'}(A^jy)\,d\Haar(y),\\
d\lambda_n(y)
&=\frac{\prod_{j=0}^{n-1}g_{\theta'}(A^jy)}
{\widetilde Q_n(\theta')}\,d\Haar(y).
\end{aligned}
\end{equation}
By \eqref{eq:bias-product},
\[
Q_n(p)=\widetilde Q_n(\theta(p)),
\qquad \theta(p)=p^2+(1-p)^2.
\]
Since $0\le g_{\theta'}\le1$ and $g_{\theta'}(0)=1$,
continuity gives $\widetilde Q_n(\theta')>0$.
We set
\begin{equation}\label{eq:scalar-frequency}
t_n=\frac1n\sum_{j=0}^{n-1}
\lambda_n\{y\in\T^d:(A^jy)_0\notin I_0\}.
\end{equation}

\begin{lemma}\label{lem:scalar-grid}
With the notation above, for every $n\ge d$
and $E\in\mathcal P_n$,
\begin{equation}\label{eq:scalar-partition-measure}
\Haar(E)\le C_{\rm name}\beta^{-n},
\qquad C_{\rm name}=d\beta^d.
\end{equation}
Moreover,
\begin{equation}\label{eq:scalar-partition-entropy}
\begin{aligned}
n\log\beta+\log\widetilde Q_n(\theta')
-\log C_{\rm name}
&\le H_1(\lambda_n,\mathcal P_n)\\
&\le n[H(t_n)+t_n\log(K-1)]\\
&\le nt_n\log(eK/t_n),
\end{aligned}
\end{equation}
where $t_n\log(eK/t_n)=0$ at $t_n=0$.

If $0<u\le\log\beta$ and
\begin{equation}\label{eq:scalar-pressure-hypothesis}
\liminf_{n\to\infty}
\left(\log\beta+\frac1n
\log\widetilde Q_n(\theta')\right)\ge u,
\end{equation}
then
\begin{equation}\label{eq:scalar-frequency-lower}
\liminf_{n\to\infty}t_n
\ge\frac{u}{2\log(eK/u)}.
\end{equation}
\end{lemma}

\begin{proof}
Fix $n\ge d$, $E\in\mathcal P_n$ and $y^*\in E$.
By \eqref{eq:toral-shift},
\[
(A^jy)_i=(A^{j+i}y)_0,
\qquad 0\le i<d.
\]
Thus, by \eqref{eq:scalar-partition},
for every $y\in E$,
\[
(A^jy)_i,\ (A^jy^*)_i\in I_{h_{j+i}},
\qquad 0\le j\le n-d,\quad 0\le i<d.
\]
For $0\le j\le n-d$, we set
$v_j=(v_{j,0},\ldots,v_{j,d-1})^{\mathsf T}$, where
\[
v_{j,i}=
\left\langle(A^jy)_i-(A^jy^*)_i\right\rangle,
\qquad 0\le i<d.
\]
Since $(A^jy)_i,(A^jy^*)_i\in I_{h_{j+i}}$
and $|I_{h_{j+i}}|=K^{-1}<1/2$, we have
\begin{equation}\label{eq:scalar-lifts}
v_j\equiv A^j(y-y^*)\pmod{\Z^d},
\qquad
\|v_j\|_\infty\le K^{-1}.
\end{equation}
For $0\le j<n-d$,
\[
v_{j+1}-Av_j\in\Z^d,
\qquad
\|v_{j+1}-Av_j\|_\infty
\le\frac{1+\|A\|_\infty}{K}<1.
\]
Consequently,
\begin{equation}\label{eq:scalar-lift-recursion}
v_{j+1}=Av_j,
\qquad v_{n-d}=A^{n-d}v_0.
\end{equation}

Since $\beta$ is an eigenvalue of $A$,
choose a real row vector $b$ with
\[
bA=\beta b,
\qquad \sum_{i=0}^{d-1}|b_i|=1.
\]
By \eqref{eq:scalar-lifts}
and \eqref{eq:scalar-lift-recursion},
\begin{equation}\label{eq:scalar-eigenvector-bound}
|bv_0|
=\beta^{-(n-d)}|bv_{n-d}|
\le K^{-1}\beta^{-(n-d)}.
\end{equation}
Since $2/K<1$, the projection of
$[-K^{-1},K^{-1}]^d$ onto $\T^d$ is injective.
Moreover, $\max_i|b_i|\ge1/d$.
By \eqref{eq:scalar-eigenvector-bound}
and Fubini's theorem,
\[
\begin{aligned}
\Haar(E)
&\le\operatorname{vol}\left\{
v\in[-K^{-1},K^{-1}]^d:
|bv|\le K^{-1}\beta^{-(n-d)}
\right\}\\
&\le\left(\frac2K\right)^{d-1}
\frac{2d}{K}\beta^{-(n-d)}\\
&\le d\beta^d\beta^{-n}.
\end{aligned}
\]
This proves \eqref{eq:scalar-partition-measure}.
By \eqref{eq:bias-normalized-product}
and \eqref{eq:scalar-partition-measure},
\[
\lambda_n(E)
\le\frac{\Haar(E)}{\widetilde Q_n(\theta')}
\le\frac{C_{\rm name}\beta^{-n}}
{\widetilde Q_n(\theta')}.
\]
Consequently,
\[
\begin{aligned}
H_1(\lambda_n,\mathcal P_n)
&\ge-\log\max_{E\in\mathcal P_n}\lambda_n(E)\\
&\ge n\log\beta+\log\widetilde Q_n(\theta')
-\log C_{\rm name}.
\end{aligned}
\]

For $0\le j<n$, we define $L_j$ by
\[
L_j(y)=h
\quad\Longleftrightarrow\quad
(A^jy)_0\in I_h,
\]
and set $t_{n,j}=\lambda_n\{L_j\ne0\}$.
If $t_{n,j}=0$, then $H_1(L_j)=0$.
If $t_{n,j}>0$, the Shannon entropy chain rule gives
\[
\begin{aligned}
H_1(L_j)
=H(t_{n,j})+
t_{n,j}H_1(L_j\mid L_j\ne0)\le H(t_{n,j})+t_{n,j}\log(K-1).
\end{aligned}
\]
By subadditivity of Shannon entropy,
concavity of $H$ and \eqref{eq:scalar-frequency},
\[
\begin{aligned}
H_1(\lambda_n,\mathcal P_n)
&=H_1(L_0,\ldots,L_{n-1})\\
&\le\sum_{j=0}^{n-1}H_1(L_j)\\
&\le\sum_{j=0}^{n-1}
[H(t_{n,j})+t_{n,j}\log(K-1)]\\
&\le n[H(t_n)+t_n\log(K-1)].
\end{aligned}
\]
Since $-(1-t)\log(1-t)\le t$ for $0\le t\le1$,
\[
H(t)+t\log(K-1)\le t\log(eK/t).
\]
This proves \eqref{eq:scalar-partition-entropy}.

By \eqref{eq:scalar-partition-entropy}
and \eqref{eq:scalar-pressure-hypothesis},
\begin{equation}\label{eq:scalar-frequency-entropy}
\liminf_{n\to\infty}
t_n\log(eK/t_n)\ge u.
\end{equation}
We set $L=\log(eK/u)>2$.
Since $\log(2L)<L$,
\[
\frac{u}{2L}\log\frac{2eKL}{u}
=\frac{u}{2L}(L+\log(2L))<u.
\]
The function $t\mapsto t\log(eK/t)$
is strictly increasing on $[0,1]$.
Hence \eqref{eq:scalar-frequency-entropy} gives
\[
t_n>\frac{u}{2L}
\]
for all sufficiently large $n$.
This proves \eqref{eq:scalar-frequency-lower}.
\end{proof}

By the definition of $I_0$
and \eqref{eq:bias-psi-factor},
\[
\psi(A^jy)\ge
\left(1-\cos\frac{\pi}{K}\right)
\mathbf1_{\{(A^jy)_0\notin I_0\}}.
\]
Hence, by \eqref{eq:scalar-frequency},
\begin{equation}\label{eq:scalar-frequency-integral}
\frac1n\sum_{j=0}^{n-1}
\int_{\T^d}\psi(A^jy)\,d\lambda_n(y)
\ge\left(1-\cos\frac{\pi}{K}\right)t_n.
\end{equation}

\begin{proposition}\label{prop:pressure-change}
Let $K$, $\psi$, $g_\theta$ and $\widetilde Q_n(\theta)$
be as in \eqref{eq:scalar-partition},
\eqref{eq:bias-psi-factor}
and \eqref{eq:bias-normalized-product}.
For $\theta=\theta(p)$, we set
\[
\mathcal P(\theta)=\ppr(p)=\log\beta-h_2(p).
\]
Then, for $1/2\le\theta'<\theta\le1$,
\begin{equation}\label{eq:pressure-change-upper}
0\le\mathcal P(\theta)-\mathcal P(\theta')
\le\log\frac{\theta}{\theta'}.
\end{equation}
Moreover, if $\mathcal P(\theta')\ge u>0$, then
\begin{equation}\label{eq:pressure-change-lower}
(\theta-\theta')b_K(u)
\le\mathcal P(\theta)-\mathcal P(\theta')
\le\log\frac{\theta}{\theta'},
\end{equation}
where
\begin{equation}\label{eq:bias-bK}
b_K(u)=\frac{(1-\cos(\pi/K))u}
{2\log(eK/u)}.
\end{equation}
\end{proposition}

\begin{proof}
By \eqref{eq:bias-product}
and \eqref{eq:pressure-rate},
\begin{equation}\label{eq:pressure-profile-limit}
\mathcal P(\theta)
=\lim_{n\to\infty}
\left(\log\beta+
\frac1n\log\widetilde Q_n(\theta)\right).
\end{equation}
In particular, $\mathcal P(\theta)$ is well defined
and $0\le\mathcal P(\theta)\le\log\beta$.
Moreover,
\begin{equation}\label{eq:pressure-log-ratio}
\mathcal P(\theta)-\mathcal P(\theta')
=\lim_{n\to\infty}
\frac1n\log
\frac{\widetilde Q_n(\theta)}
{\widetilde Q_n(\theta')}.
\end{equation}

For $a\in\{-1,0,1\}$, we write
\[
\pi_\theta(a)=
\begin{cases}
\theta,&a=0,\\
(1-\theta)/2,&a=\pm1.
\end{cases}
\]
Since $\theta>\theta'$,
\[
\pi_\theta(a)
\le\frac{\theta}{\theta'}\pi_{\theta'}(a),
\qquad a\in\{-1,0,1\}.
\]
By independence and \eqref{eq:collision-return},
\begin{align*}
\widetilde Q_n(\theta)
=\sum_{\substack{d\in\{-1,0,1\}^n\\
\sum_{j=0}^{n-1}d_j\beta^{n-1-j}=0}}
\prod_{j=0}^{n-1}\pi_\theta(d_j)\le\left(\frac{\theta}{\theta'}\right)^n
\widetilde Q_n(\theta').
\end{align*}
By Proposition~\ref{prop:haar-product},
\begin{equation}\label{eq:finite-collision-ratio}
1\le\frac{\widetilde Q_n(\theta)}
{\widetilde Q_n(\theta')}
\le\left(\frac{\theta}{\theta'}\right)^n.
\end{equation}
Thus, \eqref{eq:pressure-log-ratio} gives
\eqref{eq:pressure-change-upper}.

Suppose now that $\mathcal P(\theta')\ge u>0$.
We set $\delta=\theta-\theta'>0$.
By \eqref{eq:bias-psi-factor},
$0\le g_\theta\le1$ and $\psi\ge0$.
Hence
\[
\begin{aligned}
g_{\theta'}
=g_\theta-\delta\psi\le g_\theta(1-\delta\psi)\le g_\theta e^{-\delta\psi},
\end{aligned}
\]
which gives
\begin{equation}\label{eq:pressure-factor-comparison}
g_\theta\ge e^{\delta\psi}g_{\theta'}.
\end{equation}
By \eqref{eq:bias-normalized-product}
and \eqref{eq:pressure-factor-comparison},
\[
\frac{\widetilde Q_n(\theta)}
{\widetilde Q_n(\theta')}
\ge
\int_{\T^d}
\exp\left(
\delta\sum_{j=0}^{n-1}\psi(A^jy)
\right)\,d\lambda_n(y).
\]
Jensen's inequality and
\eqref{eq:scalar-frequency-integral} give
\begin{equation}\label{eq:pressure-frequency-bound}
\begin{aligned}
\frac1n\log
\frac{\widetilde Q_n(\theta)}
{\widetilde Q_n(\theta')}
&\ge\frac{\delta}{n}
\sum_{j=0}^{n-1}
\int_{\T^d}\psi(A^jy)\,d\lambda_n(y)\\
&\ge\delta\left(1-\cos\frac{\pi}{K}\right)t_n.
\end{aligned}
\end{equation}

Since $\mathcal P(\theta')\ge u>0$,
\eqref{eq:pressure-profile-limit}
gives \eqref{eq:scalar-pressure-hypothesis}.
By \eqref{eq:pressure-log-ratio},
\eqref{eq:pressure-frequency-bound}
and \eqref{eq:scalar-frequency-lower},
\[
\begin{aligned}
\mathcal P(\theta)-\mathcal P(\theta')
&\ge\delta\left(1-\cos\frac{\pi}{K}\right)
\liminf_{n\to\infty}t_n\\
&\ge\delta\left(1-\cos\frac{\pi}{K}\right)
\frac{u}{2\log(eK/u)}\\
&=(\theta-\theta')b_K(u).
\end{aligned}
\]
This proves \eqref{eq:pressure-change-lower}.
\end{proof}

\begin{proposition}\label{prop:explicit-unequal-gap}
Let $\beta\in(1,2)$ be a Salem number and suppose that
\[
0<p<1,\qquad p\ne\frac12,\qquad
0<\kappa_0\le\mathcal P(\theta(p)).
\]
With $b_K$ as in \eqref{eq:bias-bK}, we set
\[
s=\left|p-\frac12\right|,\qquad
v=p(1-p),\qquad B=b_K(\kappa_0/2).
\]
Then
\begin{equation}\label{eq:explicit-unequal-gap}
h_1(p)-h_2(p)
\ge\frac{4s^2B^2v}{1+2Bv}>0.
\end{equation}
Moreover, writing $D_i(p)=D_i(\nu_{\beta,p})$,
\begin{equation}\label{eq:explicit-unequal-dimension-gap}
D_1(p)-D_2(p)
\ge\frac{4s^2B^2v}{(1+2Bv)\log\beta}.
\end{equation}
\end{proposition}

\begin{proof}
By Proposition~\ref{prop:pressure-change}
and \eqref{eq:bias-bK},
\[
0<\kappa_0\le\log\beta<1,\qquad
0<B\le\kappa_0.
\]
We set
\begin{equation}\label{eq:unequal-bias-choice}
p'=\frac12+\frac{p-\frac12}{1+2Bv},
\qquad
\epsilon=|p-p'|=\frac{2sBv}{1+2Bv}.
\end{equation}
Then $0<\epsilon<s$ and
\[
\left|p'-\frac12\right|=s-\epsilon,
\qquad p'(1-p')\ge v.
\]

We write $\theta=\theta(p)$ and $\theta'=\theta(p')$.
Since $\theta(p)=1/2+2|p-1/2|^2$,
\begin{equation}\label{eq:unequal-theta-difference}
\frac12<\theta'<\theta<1,\qquad
\theta-\theta'=4s\epsilon-2\epsilon^2.
\end{equation}
Since $s^2+v=1/4$, we have
\[
s^2v\le\frac{(s^2+v)^2}{4}=\frac1{64}.
\]
By \eqref{eq:pressure-change-upper},
\[
\begin{aligned}
\mathcal P(\theta)-\mathcal P(\theta')
&\le\log\frac{\theta}{\theta'}\\
&\le\frac{\theta-\theta'}{\theta'}
\le8s\epsilon\\
&=\frac{16Bs^2v}{1+2Bv}
\le\frac B4
\le\frac{\kappa_0}{4}.
\end{aligned}
\]
Consequently,
\[
\mathcal P(\theta')
\ge\mathcal P(\theta)-\frac{\kappa_0}{4}
\ge\frac{3\kappa_0}{4}
\ge\frac{\kappa_0}{2}.
\]
By \eqref{eq:pressure-change-lower}
and \eqref{eq:unequal-theta-difference},
\begin{equation}\label{eq:unequal-pressure-lower}
\mathcal P(\theta)-\mathcal P(\theta')
\ge B(4s\epsilon-2\epsilon^2).
\end{equation}

For $u$ between $p$ and $p'$, we have $u(1-u)\ge v$.
Since
\[
\frac{\partial}{\partial u}
d_{\rm bin}(p\Vert u)=\frac{u-p}{u(1-u)},
\]
it follows that
\begin{equation}\label{eq:unequal-relative-entropy}
\begin{aligned}
d_{\rm bin}(p\Vert p')
&=\int_p^{p'}\frac{u-p}{u(1-u)}\,du\\
&=\int_{\min(p,p')}^{\max(p,p')}
\frac{|u-p|}{u(1-u)}\,du\\
&\le\frac{\epsilon^2}{2v}.
\end{aligned}
\end{equation}

Combining \eqref{eq:bias-kl},
\eqref{eq:unequal-pressure-lower}
and \eqref{eq:unequal-relative-entropy}, we obtain
\[
\begin{aligned}
h_1(p)-h_2(p)
&\ge\mathcal P(\theta)-\mathcal P(\theta')
-2d_{\rm bin}(p\Vert p')\\
&\ge4sB\epsilon-\left(2B+\frac1v\right)\epsilon^2\\
&=\frac{4s^2B^2v}{1+2Bv}>0,
\end{aligned}
\]
where the last equality follows from
\eqref{eq:unequal-bias-choice}.
This proves \eqref{eq:explicit-unequal-gap}.

By \eqref{eq:dimension-dictionary},
\[
D_1(p)-D_2(p)
=\frac{h_1(p)-h_2(p)}{\log\beta},
\]
which gives \eqref{eq:explicit-unequal-dimension-gap}.
\end{proof}

\begin{theorem}\label{thm:bias-shape}
Let $\beta\in(1,2)$ be a Salem number. Set
\[
D_2(p)=D_2(\nu_{\beta,p}),\qquad
\kappa=\mathcal P(1/2).
\]
Then $D_2$ is continuous on $[0,1]$ and satisfies
\[
D_2(p)=D_2(1-p),\qquad
D_2(0)=D_2(1)=0.
\]
\begin{enumerate}
\item If $\kappa>0$, then $D_2$ is strictly increasing
on $[0,1/2]$ and strictly decreasing on $[1/2,1]$,
with a unique maximum at $p=1/2$:
\[
D_2(1/2)=1-\frac{\kappa}{\log\beta}<1.
\]

\item If $\kappa=0$, then there exists
$p_c\in(0,1/2]$ such that
\begin{equation}\label{eq:bias-full-dimension-set}
\{p\in[0,1]:D_2(p)=1\}=[p_c,1-p_c].
\end{equation}
Moreover, $D_2$ is strictly increasing on $[0,p_c]$
and strictly decreasing on $[1-p_c,1]$.
\end{enumerate}

For every $p\in[0,1]$, with $s=|p-1/2|$,
\begin{equation}\label{eq:bias-fair-upper}
0\le [D_2(1/2)-D_2(p)]\log\beta
\le\log(1+4s^2).
\end{equation}
If $\kappa>0$, then
\begin{equation}\label{eq:bias-fair-lower}
[D_2(1/2)-D_2(p)]\log\beta
\ge 2b_K(\kappa)s^2,
\end{equation}
where $b_K$ is defined in \eqref{eq:bias-bK}.
In both cases,
\begin{equation}\label{eq:bias-fair-derivative}
D_2'(1/2)=0.
\end{equation}
\end{theorem}

\begin{proof}
By \eqref{eq:dimension-dictionary} and the definition
of $\mathcal P$ in Proposition~\ref{prop:pressure-change},
\begin{equation}\label{eq:bias-profile-identity}
D_2(p)=1-\frac{\mathcal P(\theta(p))}{\log\beta},
\qquad
\theta(p)=\frac12+2\left(p-\frac12\right)^2.
\end{equation}
By \eqref{eq:pressure-change-upper},
\[
0\le\mathcal P(\theta)-\mathcal P(\theta')
\le\log\frac{\theta}{\theta'}
\le2(\theta-\theta'),
\qquad \frac12\le\theta'<\theta\le1.
\]
Thus $\mathcal P$ is continuous and nondecreasing.
By \eqref{eq:bias-profile-identity}, $D_2$ is continuous
and $D_2(p)=D_2(1-p)$. Since $h_2(0)=h_2(1)=0$,
\[
\mathcal P(1)=\log\beta>0,\qquad
D_2(0)=D_2(1)=0.
\]

If $\mathcal P(\theta')>0$, then
\eqref{eq:pressure-change-lower} with
$u=\mathcal P(\theta')$ gives
\begin{equation}\label{eq:bias-strict-pressure}
\mathcal P(\theta)-\mathcal P(\theta')
\ge(\theta-\theta')b_K(\mathcal P(\theta'))>0,
\qquad \theta'<\theta\le1.
\end{equation}

If $\kappa>0$, then
$\mathcal P(\theta')\ge\kappa>0$ for every
$\theta'\in[1/2,1]$.
By \eqref{eq:bias-strict-pressure}, $\mathcal P$
is strictly increasing on $[1/2,1]$.
Since $\theta(p)$ is strictly decreasing on $[0,1/2]$
and strictly increasing on $[1/2,1]$,
\eqref{eq:bias-profile-identity} gives (1).

If $\kappa=0$, continuity, nonnegativity and
monotonicity of $\mathcal P$ give
\begin{equation}\label{eq:bias-pressure-zero-set}
\{\theta\in[1/2,1]:\mathcal P(\theta)=0\}
=[1/2,\theta_c],
\qquad \frac12\le\theta_c<1.
\end{equation}
By \eqref{eq:bias-profile-identity},
\[
\begin{aligned}
D_2(p)=1
&\Longleftrightarrow \theta(p)\le\theta_c\\
&\Longleftrightarrow
\left|p-\frac12\right|
\le\frac{\sqrt{2\theta_c-1}}{2}.
\end{aligned}
\]
This proves \eqref{eq:bias-full-dimension-set} with
\[
p_c=\frac{1-\sqrt{2\theta_c-1}}{2}\in(0,1/2].
\]
For $\theta_c<\theta'<\theta\le1$,
\eqref{eq:bias-strict-pressure} gives
$\mathcal P(\theta)>\mathcal P(\theta')$.
For $\theta_c<\theta\le1$,
\eqref{eq:bias-pressure-zero-set} gives
$\mathcal P(\theta)>0=\mathcal P(\theta_c)$.
Thus $\mathcal P$ is strictly increasing on
$[\theta_c,1]$.
By \eqref{eq:bias-profile-identity}, (2) follows.

Finally, by \eqref{eq:bias-profile-identity},
\[
[D_2(1/2)-D_2(p)]\log\beta
=\mathcal P(1/2+2s^2)-\kappa.
\]
For $s>0$, applying \eqref{eq:pressure-change-upper}
with $\theta'=1/2$ and $\theta=1/2+2s^2$
gives \eqref{eq:bias-fair-upper}.
If $\kappa>0$, applying
\eqref{eq:pressure-change-lower} with $u=\kappa$
gives \eqref{eq:bias-fair-lower}.
For $s=0$, both inequalities are immediate.

By \eqref{eq:bias-fair-upper}, for $p\ne1/2$,
\[
\left|
\frac{D_2(p)-D_2(1/2)}{p-1/2}
\right|
\le\frac{\log(1+4s^2)}{s\log\beta}
\le\frac{4s}{\log\beta}
\longrightarrow0
\qquad(s\downarrow0).
\]
This proves \eqref{eq:bias-fair-derivative}.
\end{proof}

Figure~\ref{fig:bias} illustrates the two cases in
Theorem~\ref{thm:bias-shape}.
In \eqref{eq:bias-full-dimension-set}, $p_c=1/2$
is not excluded. We do not prove that $p_c<1/2$ occurs.

\begin{proposition}\label{prop:digit-thresholds}
Let $\beta\in(1,2)$ be a Salem number.
For every $0<p<1$ and $1\le q<\infty$,
\begin{equation}\label{eq:strict-digit-entropy}
h_q(p)<H_{q,p}(1).
\end{equation}
In particular,
\begin{equation}\label{eq:digit-dimension-threshold}
H_{q,p}(1)\le\log\beta
\quad\Longrightarrow\quad
D_q(\nu_{\beta,p})<1.
\end{equation}
If $p_0\in(0,1)$ satisfies
$H_{q,p_0}(1)=\log\beta$, then
$D_q(\nu_{\beta,p})<1$ for all $p$ in some open
neighborhood of $p_0$, at the fixed order $q$.

We set
\begin{equation}\label{eq:digit-threshold-beta}
p_\beta=\frac{1-\sqrt{2/\beta-1}}{2}.
\end{equation}
Then, for $p\in[0,1]$ and $p_\beta$ as in
\eqref{eq:digit-threshold-beta},
\begin{equation}\label{eq:collision-digit-threshold}
H_{2,p}(1)\le\log\beta
\quad\Longleftrightarrow\quad
\min(p,1-p)\le p_\beta.
\end{equation}
Moreover,
\begin{equation}\label{eq:digit-correlation-loss}
D_2(p)<1,\qquad
p\in[0,p_\beta]\cup[1-p_\beta,1].
\end{equation}
If $\kappa=0$ in Theorem~\ref{thm:bias-shape},
then $p_c$ in \eqref{eq:bias-full-dimension-set}
satisfies
\begin{equation}\label{eq:digit-cutoff-strict}
p_c>p_\beta.
\end{equation}
\end{proposition}

\begin{proof}
By Lemma~\ref{lem:endpoint-separation}, we may choose
$n\ge1$ such that $\#\A_n<2^n$.
For $0<p<1$ and $u\in\{0,1\}^n$, we set
\[
\pi_p(u)
=p^{\sum_{j=0}^{n-1}u_j}
(1-p)^{n-\sum_{j=0}^{n-1}u_j}>0.
\]
Since
\[
a_{n,p}(x)
=\sum_{\substack{u\in\{0,1\}^n\\s_n(u)=x}}\pi_p(u),
\]
we have
\begin{equation}\label{eq:digit-mass-comparison}
a_{n,p}(s_n(u))\ge\pi_p(u),
\qquad u\in\{0,1\}^n.
\end{equation}
Since $\#\A_n<2^n$, there exist $u\ne v$ such that
$s_n(u)=s_n(v)=x$. Hence
\[
a_{n,p}(x)\ge\pi_p(u)+\pi_p(v)
>\max\{\pi_p(u),\pi_p(v)\}.
\]

For $1<q<\infty$, \eqref{eq:digit-mass-comparison}
gives
\[
\begin{aligned}
\sum_{x\in\A_n}a_{n,p}(x)^q
&=\sum_{u\in\{0,1\}^n}
\pi_p(u)a_{n,p}(s_n(u))^{q-1}\\
&>\sum_{u\in\{0,1\}^n}\pi_p(u)^q\\
&=(p^q+(1-p)^q)^n.
\end{aligned}
\]
Since $1-q<0$,
\[
H_{q,p}(n)
<\frac{n\log(p^q+(1-p)^q)}{1-q}
=nH_{q,p}(1).
\]
For $q=1$, we similarly have
\[
\begin{aligned}
H_{1,p}(n)
&=-\sum_{u\in\{0,1\}^n}
\pi_p(u)\log a_{n,p}(s_n(u))\\
&<-\sum_{u\in\{0,1\}^n}\pi_p(u)\log\pi_p(u)\\
&=nH(p).
\end{aligned}
\]
Thus, for every $1\le q<\infty$,
\begin{equation}\label{eq:strict-finite-digit-entropy}
H_{q,p}(n)<nH_{q,p}(1).
\end{equation}

By \eqref{eq:finite-entropy-error}
and \eqref{eq:strict-finite-digit-entropy},
\[
h_q(p)\le\frac{H_{q,p}(n)}n<H_{q,p}(1).
\]
This proves \eqref{eq:strict-digit-entropy}.
By \eqref{eq:dimension-dictionary},
\[
H_{q,p}(1)\le\log\beta
\quad\Longrightarrow\quad
D_q(\nu_{\beta,p})
=\frac{h_q(p)}{\log\beta}<1,
\]
which proves \eqref{eq:digit-dimension-threshold}.

If $H_{q,p_0}(1)=\log\beta$ for some $p_0\in(0,1)$,
then \eqref{eq:strict-digit-entropy} gives
$h_q(p_0)<\log\beta$.
By the continuity of $h_q$ in
Proposition~\ref{prop:finite-entropy-rate},
we have $h_q(p)<\log\beta$ for all $p$ in some open
neighborhood of $p_0$.
The assertion follows from \eqref{eq:dimension-dictionary}.

At order two, by \eqref{eq:bias-profile-identity},
\[
H_{2,p}(1)=-\log\theta(p),\qquad
\theta(p)=\frac12+2\left(p-\frac12\right)^2.
\]
Hence
\[
\begin{aligned}
H_{2,p}(1)\le\log\beta
&\Longleftrightarrow \theta(p)\ge\frac1\beta\\
&\Longleftrightarrow
\left|p-\frac12\right|
\ge\frac12\sqrt{\frac2\beta-1}\\
&\Longleftrightarrow
\min(p,1-p)\le p_\beta.
\end{aligned}
\]
This proves \eqref{eq:collision-digit-threshold}.
Since $0<p_\beta<1/2$, \eqref{eq:digit-correlation-loss}
follows from \eqref{eq:digit-dimension-threshold}
and $D_2(0)=D_2(1)=0$.

Finally, if $\kappa=0$, then
\eqref{eq:bias-full-dimension-set} gives $D_2(p_c)=1$.
By \eqref{eq:digit-correlation-loss}, we must have
$p_c>p_\beta$.
\end{proof}

For $q=1$, merging a single pair of distinct words
with the same sum already gives the strict inequality
in \eqref{eq:strict-finite-digit-entropy}.
Feng and Wang~\cite[Theorem~1.5 and (3.9)--(3.10)]{FengWang2004}
used the entropy loss from such a pair. They proved
that if $r=\beta^{-1}\in(1/2,1)$ is a root of a nonzero
polynomial with coefficients in $\{0,\pm1\}$, then
there is an interval $I\subset(0,1)$ such that
\[
H(p)>\log\beta,\qquad \nu_{\beta,p}\perp dx
\qquad(p\in I).
\]

\begin{example}\label{ex:sextic-test}
Let $\beta_6$ be the unique real root greater than one of
\[
P_6(X)=X^6-X^4-X^3-X^2+1.
\]
Then $\beta_6\in(1,2)$ is a Salem number of degree six.

For $p\in[0,1]$, set
\[
v=p(1-p),\qquad \theta=1-2v,\qquad
R_q=p^q+(1-p)^q,\qquad p_*=\frac{433}{2500}.
\]
We have
\begin{equation}\label{eq:sextic-endpoint-count}
\#\left\{x\in\A_7:
\#s_7^{-1}(\{x\})=2\right\}=4,
\qquad
\max_{x\in\A_7}\#s_7^{-1}(\{x\})=2.
\end{equation}
Moreover,
\[
\begin{aligned}
\sum_{x\in\A_7}a_{7,p}(x)^q
&=R_q^7+v^{2q}(1-R_q)R_q^2,
\qquad 1\le q<\infty,\\
H_{1,p}(7)&=(7-v^2)H(p).
\end{aligned}
\]
In particular,
\[
Q_7(p)=\theta^7+2\theta^2v^5.
\]

Writing $D_i(p)=D_i(\nu_{\beta_6,p})$,
for $\min(p,1-p)\le p_*$ we have
\begin{equation}\label{eq:sextic-pressure-bound}
\ppr(p)>\frac{\log(10001/10000)}7,
\qquad
D_2(p)<1-\frac{\log(10001/10000)}{7\log\beta_6}.
\end{equation}
For $0<p<1$ with $\min(p,1-p)\le p_*$,
\begin{equation}\label{eq:sextic-dimension-gap}
0<D_2(p)<D_1(p)\le1.
\end{equation}
If $\kappa=0$ in Theorem~\ref{thm:bias-shape},
then $p_c$ in \eqref{eq:bias-full-dimension-set}
satisfies $p_c>p_*$.
\end{example}

\begin{proof}
We write
\[
P_6(X)=X^3f(X+X^{-1}),
\qquad f(Y)=Y^3-4Y-1.
\]
Since $f$ has no rational root, it is irreducible
over $\mathbb Q$. Moreover,
\[
\begin{aligned}
f(-2)&=-1,\qquad f(-1)=2,\qquad f(0)=-1,\\
f(2)&=-1,\qquad f(3)=14.
\end{aligned}
\]
Thus $f$ has three real roots in
\[
(-2,-1),\qquad (-1,0),\qquad (2,3).
\]
Let $y$ be the root in $(2,3)$.
Let $y'\in(-2,-1)$ be another root of $f$.
Since $f$ is irreducible, there exists an embedding
$\sigma:\mathbb Q(y)\to\mathbb R$ with $\sigma(y)=y'$.
Then
\[
\sigma(y^2-4)=(y')^2-4<0.
\]
If $y^2-4=z^2$ for some $z\in\mathbb Q(y)$, then
\[
0>\sigma(y^2-4)=\sigma(z)^2\ge0,
\]
a contradiction. Hence $X^2-yX+1$ is irreducible
over $\mathbb Q(y)$.
Since $y=\beta_6+\beta_6^{-1}$,
\[
[\mathbb Q(\beta_6):\mathbb Q]
=[\mathbb Q(\beta_6):\mathbb Q(y)]
[\mathbb Q(y):\mathbb Q]
=2\cdot3=6.
\]
For each of the two roots $t\in(-2,2)$ of $f$,
the two roots of $X^2-tX+1=0$ are
\[
z_\pm=\frac{t\pm i\sqrt{4-t^2}}{2}.
\]
Since $z_\pm+z_\pm^{-1}=t$,
\[
P_6(z_\pm)=z_\pm^3f(t)=0,
\qquad
|z_\pm|^2=\frac{t^2+4-t^2}{4}=1.
\]
Thus $P_6$ is the minimal polynomial of $\beta_6$,
and $\beta_6$ is a Salem number.
We set
\[
\beta_-=\frac{70063}{50000},\qquad
\beta_+=\frac{140127}{100000}.
\]
Direct substitution gives
$P_6(\beta_-)<0<P_6(\beta_+)$, so
\begin{equation}\label{eq:sextic-root-bounds}
1<\beta_-<\beta_6<\beta_+<2.
\end{equation}

By Definition~\ref{def:word-sums}, for
$w,w'\in\{0,1\}^n$,
\[
s_n(w)=s_n(w')
\quad\Longleftrightarrow\quad
\sum_{j=0}^{n-1}(w_j-w'_j)\beta_6^j=0.
\]
Since $P_6$ is the minimal polynomial of $\beta_6$,
$s_n$ is injective for $n<7$.
For $n=7$ and $w\ne w'$,
\[
s_7(w)=s_7(w')
\quad\Longleftrightarrow\quad
\sum_{j=0}^{6}(w_j-w'_j)X^j=\pm P_6(X).
\]
For
\[
\sum_{j=0}^{6}(w_j-w'_j)X^j=P_6(X),
\]
comparing coefficients gives
\begin{equation}\label{eq:sextic-word-pairs}
\begin{aligned}
w&=(1,a,0,0,0,b,1),\\
w'&=(0,a,1,1,1,b,0),
\qquad a,b\in\{0,1\}.
\end{aligned}
\end{equation}
Similarly,
\[
\sum_{j=0}^{6}(w_j-w'_j)X^j=-P_6(X)
\quad\Longleftrightarrow\quad
\sum_{j=0}^{6}(w'_j-w_j)X^j=P_6(X).
\]
By \eqref{eq:sextic-word-pairs},
\[
\begin{aligned}
&\left\{s_7^{-1}(\{x\}):
x\in\A_7,\ \#s_7^{-1}(\{x\})\ge2\right\}\\
&\quad=
\left\{\{(1,a,0,0,0,b,1),(0,a,1,1,1,b,0)\}:
a,b\in\{0,1\}\right\}.
\end{aligned}
\]
This proves \eqref{eq:sextic-endpoint-count}.

For $a,b\in\{0,1\}$, put
\[
t_{ab}=p^{a+b}(1-p)^{2-a-b}.
\]
For $w,w'$ in \eqref{eq:sextic-word-pairs},
\[
\begin{aligned}
\Prob((U_0,\ldots,U_6)=w)
&=t_{ab}p^2(1-p)^3
=t_{ab}v^2(1-p),\\
\Prob((U_0,\ldots,U_6)=w')
&=t_{ab}p^3(1-p)^2
=t_{ab}v^2p.
\end{aligned}
\]
Hence
\[
a_{7,p}(s_7(w))
=a_{7,p}(s_7(w'))
=t_{ab}v^2.
\]
Since
\[
\sum_{a,b\in\{0,1\}}t_{ab}^q=R_q^2,
\]
we obtain, for $1\le q<\infty$,
\begin{equation}\label{eq:sextic-power-sum}
\begin{aligned}
\sum_{x\in\A_7}a_{7,p}(x)^q
&=R_q^7+
\sum_{a,b\in\{0,1\}}(t_{ab}v^2)^q(1-R_q)\\
&=R_q^7+v^{2q}(1-R_q)R_q^2.
\end{aligned}
\end{equation}

For $0<p<1$, the normalized probabilities
of each pair are $(1-p,p)$. Hence
\[
7H(p)-H_{1,p}(7)
=\sum_{a,b\in\{0,1\}}t_{ab}v^2H(p)
=v^2H(p).
\]
Consequently,
\begin{equation}\label{eq:sextic-shannon-entropy}
H_{1,p}(7)=(7-v^2)H(p).
\end{equation}
This identity also holds for $p=0,1$.
Taking $q=2$ in \eqref{eq:sextic-power-sum}
and using \eqref{eq:collision}, $R_2=\theta$
and $1-\theta=2v$, we obtain
\begin{equation}\label{eq:sextic-collision-formula}
Q_7(p)=\theta^7+2\theta^2v^5.
\end{equation}

At $p_*=433/2500$, we have
\[
v_*:=p_*(1-p_*)=\frac{895011}{6250000},
\qquad
\theta_*:=\theta(p_*)=\frac{2229989}{3125000}.
\]
Direct rational calculation gives
\begin{equation}\label{eq:sextic-rational-test}
\begin{aligned}
\beta_-^7(\theta_*^7+2\theta_*^2v_*^5)
>\frac{10001}{10000}, \qquad
\beta_+\theta_*
=1-\frac{18331397}{312500000000}<1.
\end{aligned}
\end{equation}
For $\min(p,1-p)\le p_*$, we have $\theta(p)\ge\theta_*$.
By Proposition~\ref{prop:haar-product},
\[
Q_7(p)\ge Q_7(p_*).
\]
Together with \eqref{eq:sextic-root-bounds},
\eqref{eq:sextic-collision-formula}
and \eqref{eq:sextic-rational-test}, this gives
\begin{equation}\label{eq:sextic-finite-test}
\beta_6^7Q_7(p)
\ge\beta_6^7Q_7(p_*)
>\frac{10001}{10000}.
\end{equation}
By \eqref{eq:pressure-rate}, \eqref{eq:pressure-supremum}
and \eqref{eq:sextic-finite-test},
\[
\ppr(p)
\ge\frac17\log(\beta_6^7Q_7(p))
>\frac{\log(10001/10000)}7.
\]
By \eqref{eq:bias-profile-identity},
\[
D_2(p)=1-\frac{\ppr(p)}{\log\beta_6}
<1-\frac{\log(10001/10000)}{7\log\beta_6}.
\]
For $0<p<1$ with $\min(p,1-p)\le p_*$,
Corollary~\ref{cor:strict-collision-comparison}
now gives \eqref{eq:sextic-dimension-gap}.

If $\kappa=0$ in Theorem~\ref{thm:bias-shape},
then \eqref{eq:bias-full-dimension-set} gives
$D_2(p_c)=1$. Hence $p_c>p_*$.

By \eqref{eq:sextic-root-bounds}
and \eqref{eq:sextic-rational-test},
\[
\beta_6\theta_*<1,
\qquad H_{2,p_*}(1)>\log\beta_6.
\]
Thus \eqref{eq:collision-digit-threshold} gives
$p_*>p_{\beta_6}$.
Moreover, since $s_n$ is injective for $n<7$,
\[
Q_n(p)=\theta(p)^n,\qquad 1\le n<7.
\]
Consequently,
\[
\beta_6^nQ_n(p_*)=(\beta_6\theta_*)^n<1,
\qquad 1\le n<7.
\]
At $p=1/2$, \eqref{eq:sextic-collision-formula} gives
$Q_7(1/2)=17/2048$. Hence
\begin{equation}\label{eq:sextic-fair-finite-test}
\begin{aligned}
\beta_6^nQ_n(1/2)
&=\left(\frac{\beta_6}{2}\right)^n<1,
&&1\le n<7,\\
\beta_6^7Q_7(1/2)
&<\beta_+^7\frac{17}{2048}<1.
\end{aligned}
\end{equation}

Finally, since $p_*<1/5$,
\[
-\log p_*>\log5>\frac32,\qquad
-\log(1-p_*)>p_*.
\]
Therefore, by \eqref{eq:sextic-shannon-entropy}
and direct rational calculation,
\begin{equation}\label{eq:sextic-shannon-finite-test}
\begin{aligned}
\frac{H_{1,p_*}(7)}7
&=\left(1-\frac{v_*^2}{7}\right)H(p_*)\\
&>\left(1-\frac{v_*^2}{7}\right)
\left(\frac32p_*+v_*\right)\\
&>\beta_+-1
>\log\beta_6.
\end{aligned}
\end{equation}
\end{proof}

\begin{theorem}\label{thm:fair-test}
Let $\beta\in(1,2)$ be a Salem number. Set
\begin{equation}\label{eq:relative-gap-infimum}
\delta_\beta
=\inf_{0<p<1}\frac{h_1(p)-h_2(p)}{H(p)}.
\end{equation}
Then
\begin{equation}\label{eq:fair-test-equivalence}
\exists\,n\ge1:\ \beta^nQ_n(1/2)>1
\quad\Longleftrightarrow\quad
\delta_\beta>0.
\end{equation}

Moreover, the function
\begin{equation}\label{eq:relative-gap-extension}
F(p)=
\begin{cases}
\displaystyle\frac{h_1(p)-h_2(p)}{H(p)},&0<p<1,\\[6pt]
1,&p=0,1,
\end{cases}
\end{equation}
is continuous on $[0,1]$, and
\begin{equation}\label{eq:relative-gap-minimum}
\delta_\beta=\min_{p\in[0,1]}F(p).
\end{equation}
At $p=0,1$, we have $h_1(p)=h_2(p)=0$.
\end{theorem}

\begin{proof}
By Proposition~\ref{prop:finite-entropy-rate},
$h_1$ and $h_2$ are continuous on $[0,1]$
and vanish at $p=0,1$. Since $H(p)>0$ for $0<p<1$,
$F$ is continuous on $(0,1)$.

We set $t=\min(p,1-p)$. By \eqref{eq:rare-rate},
as $t\downarrow0$,
\[
\frac{h_1(p)}{H(p)}\longrightarrow1,
\qquad
\frac{h_2(p)}{2t}\longrightarrow1.
\]
Since
\[
H(p)=H(t)\ge t\log(1/t),
\]
we have
\[
0\le\frac{2t}{H(p)}
\le\frac{2}{\log(1/t)}
\longrightarrow0.
\]
Consequently,
\[
\frac{h_2(p)}{H(p)}
=\frac{h_2(p)}{2t}\frac{2t}{H(p)}
\longrightarrow0.
\]
Therefore,
\begin{equation}\label{eq:relative-gap-endpoint-limit}
\lim_{p\downarrow0}
\frac{h_1(p)-h_2(p)}{H(p)}
=
\lim_{p\uparrow1}
\frac{h_1(p)-h_2(p)}{H(p)}
=1.
\end{equation}
Thus $F$ is continuous on $[0,1]$.
Since $(0,1)$ is dense in $[0,1]$,
\eqref{eq:relative-gap-minimum} follows.

Suppose that $\beta^nQ_n(1/2)>1$ for some $n\ge1$.
Since $\theta(p)\ge1/2$,
\eqref{eq:pressure-change-upper}
and \eqref{eq:pressure-rate} give
\[
\begin{aligned}
\ppr(p)
&=\mathcal P(\theta(p))\\
&\ge\mathcal P(1/2)
=\ppr(1/2)\\
&\ge\frac1n\log(\beta^nQ_n(1/2))>0.
\end{aligned}
\]
By Corollary~\ref{cor:strict-collision-comparison},
\[
h_1(p)-h_2(p)>0,\qquad 0<p<1.
\]
Together with $F(0)=F(1)=1$, this gives
$F(p)>0$ for every $p\in[0,1]$.
By \eqref{eq:relative-gap-minimum},
\[
\delta_\beta=\min_{p\in[0,1]}F(p)>0.
\]

Conversely, suppose that $\delta_\beta>0$.
By \eqref{eq:pressure-decomposition}
and \eqref{eq:relative-gap-infimum},
\[
\begin{aligned}
\ppr(1/2)
&\ge h_1(1/2)-h_2(1/2)\\
&\ge\delta_\beta H(1/2)
=\delta_\beta\log2>0.
\end{aligned}
\]
By \eqref{eq:finite-pressure-test}, there exists
$n\ge1$ such that $\beta^nQ_n(1/2)>1$.
This proves \eqref{eq:fair-test-equivalence}.
\end{proof}

For $\beta=\beta_6$ in Example~\ref{ex:sextic-test},
\eqref{eq:sextic-fair-finite-test} does not determine
whether $\delta_{\beta_6}>0$.

We fix a Salem number $\beta\in(1,2)$ and use
$F$ and $\delta_\beta$ from
\eqref{eq:relative-gap-extension}
and \eqref{eq:relative-gap-infimum},
and $K(n)$ and $k_n$ from Lemma~\ref{lem:separated-blocks}.
We also use $G_n^*$ from Proposition~\ref{prop:two-sided-finite-gap}.

For $n\ge1$ and $0<p<1$, we set
\begin{equation}\label{eq:uniform-gap-LR}
\begin{aligned}
L_n(p)
&=\frac{H_{1,p}(n)/(n+k_n)-H_{2,p}(n)/n}{H(p)},\\
R_n(p)
&=\frac{H_{1,p}(n)/n-H_{2,p}(n)/(n+k_n)}{H(p)},\\
J_n(p)&=H(p)L_n(p).
\end{aligned}
\end{equation}

We choose an integer $k_0\ge2$ with $r+r^{k_0}<1$, and set
\[
t=\min(p,1-p),\qquad
u=\min\left\{\frac12,2(k_0-1)t^2\right\},
\qquad \theta=p^2+(1-p)^2.
\]
We define
\begin{equation}\label{eq:uniform-gap-error-bounds}
\begin{aligned}
U_n&=\min\{\log K(n),nH(u)\},\\
V_n&=\min\{\log K(n),-n\log\theta\}.
\end{aligned}
\end{equation}

\begin{proposition}\label{prop:uniform-finite-gap}
\begin{enumerate}
\item For every $n\ge1$ and $0<p<1$,
\begin{equation}\label{eq:uniform-gap-first-bound}
L_n(p)\le F(p)\le R_n(p),\qquad
R_n(p)-L_n(p)\le\frac{2k_n}{n+k_n}.
\end{equation}
The functions $L_n$ and $R_n$ extend continuously
to $[0,1]$ and converge uniformly to $F$.
Moreover,
\begin{equation}\label{eq:uniform-gap-infimum-bounds}
\begin{aligned}
\inf_{0<p<1}L_n(p)
\le\delta_\beta
\le\inf_{0<p<1}R_n(p)\le\inf_{0<p<1}L_n(p)+\frac{2k_n}{n+k_n}.
\end{aligned}
\end{equation}

\item For every $n\ge1$ and $0<p<1$,
\begin{equation}\label{eq:uniform-gap-second-bound}
0\le F(p)-\frac{G_n^*-U_n}{nH(p)}
\le\frac{U_n+V_n}{nH(p)},
\end{equation}
where
\begin{equation}\label{eq:uniform-gap-error-limit}
\lim_{n\to\infty}
\sup_{0<p<1}\frac{U_n+V_n}{nH(p)}=0.
\end{equation}
Consequently,
\begin{equation}\label{eq:uniform-gap-positive-tests}
\begin{aligned}
\delta_\beta>0
&\Longleftrightarrow
\exists\,n\ge1:\ \inf_{0<p<1}L_n(p)>0\\
&\Longleftrightarrow
\exists\,n\ge1:\
\inf_{0<p<1}\frac{G_n^*-U_n}{nH(p)}>0.
\end{aligned}
\end{equation}
If $\delta_\beta>0$, both strict inequalities hold
for all sufficiently large $n$.

\item For fixed $n$, choose $a\in(0,1/2)$ such that
\begin{equation}\label{eq:uniform-gap-a-condition}
\begin{gathered}
6(k_0-1)a+
\frac{4(1+k_n/n)}{\log(1/a)}<\frac12,\quad
2(k_0-1)a^2\le\frac12,\quad
\log(1/a)\ge1.
\end{gathered}
\end{equation}
Then
\begin{equation}\label{eq:uniform-gap-endpoint-bound}
L_n(p)\ge\frac{n}{2(n+k_n)},
\qquad 0<t\le a.
\end{equation}
For $p,p'\in[a,1/2]$ with $|p-p'|\le s\le1/2$,
\begin{equation}\label{eq:uniform-gap-modulus}
|J_n(p)-J_n(p')|\le H(s)+2s.
\end{equation}

Let $0<s\le1/2$. Suppose that
$p_1,\ldots,p_M\in[a,1/2]$ and
$\ell_i\le J_n(p_i)$ satisfy
\begin{equation}\label{eq:uniform-gap-mesh-condition}
\begin{gathered}
\max_{p\in[a,1/2]}
\min_{1\le i\le M}|p-p_i|\le s, \qquad 
\min_{1\le i\le M}\ell_i>H(s)+2s.
\end{gathered}
\end{equation}
Then $\inf_{0<p<1}L_n(p)>0$.

Conversely, if $\inf_{0<p<1}L_n(p)>0$,
then \eqref{eq:uniform-gap-mesh-condition}
can be satisfied for every sufficiently small $s>0$,
with rational $p_i$ and $\ell_i$.
\end{enumerate}
\end{proposition}

\begin{proof}
By \eqref{eq:relative-entropy-error},
\[
\frac{H_{q,p}(n)}{n+k_n}
\le h_q(p)\le\frac{H_{q,p}(n)}n,
\qquad q=1,2.
\]
Together with \eqref{eq:uniform-gap-LR}
and \eqref{eq:relative-gap-extension}, this gives
\[
L_n(p)\le F(p)\le R_n(p).
\]
Since
\[
0\le H_{2,p}(n)\le H_{1,p}(n)\le nH(p),
\]
we have
\[
\begin{aligned}
R_n(p)-L_n(p)
=\frac{k_n(H_{1,p}(n)+H_{2,p}(n))}
{n(n+k_n)H(p)}\le\frac{2k_n}{n+k_n}.
\end{aligned}
\]
This proves \eqref{eq:uniform-gap-first-bound}.
Taking infima and using
\eqref{eq:relative-gap-infimum} gives
\eqref{eq:uniform-gap-infimum-bounds}.
Since $k_n=O_\beta(\log(2n))$,
\[
\sup_{0<p<1}|L_n(p)-F(p)|
\le\frac{2k_n}{n+k_n}\longrightarrow0,
\]
and
\[
\sup_{0<p<1}|R_n(p)-F(p)|
\le\frac{2k_n}{n+k_n}\longrightarrow0.
\]

By Lemma~\ref{lem:rare-marks}, the word
$\mathbf U=(U_0,\ldots,U_{n-1})$ is determined by
$S_n$ and $\mathbf M$, and
$\Prob(\mathsf M_j=1)\le2(k_0-1)t^2$.
Thus
\begin{equation}\label{eq:uniform-gap-shannon-loss}
\begin{aligned}
0\le nH(p)-H_{1,p}(n)
&=H_1(\mathbf U\mid S_n)\\
&=H_1(\mathbf M\mid S_n)\\
&\le H_1(\mathbf M)\\
&\le\sum_{j=0}^{n-1}H(\Prob(\mathsf M_j=1))\\
&\le nH(u).
\end{aligned}
\end{equation}
The last inequality follows from the monotonicity
of $H$ on $[0,1/2]$ if $u<1/2$, and from
$H(x)\le\log2$ if $u=1/2$.

By \eqref{eq:collision-return},
\begin{equation}\label{eq:uniform-gap-collision-loss}
Q_n(p)\ge\theta^n,\qquad
0\le H_{2,p}(n)\le-n\log\theta.
\end{equation}

For $2(k_0-1)t^2\le1/2$ and $\log(1/t)\ge1$,
using
\[
H(x)\le x(\log(1/x)+1),\qquad
H(p)=H(t)\ge t\log(1/t),
\]
we obtain
\begin{equation}\label{eq:uniform-gap-small-bias}
\begin{aligned}
\frac{H(u)}{H(p)}
&\le2(k_0-1)t
\left(2+\frac1{\log(1/t)}\right)
\le6(k_0-1)t,\\
\frac{-\log\theta}{H(p)}
&\le\frac{1-\theta}{\theta H(p)}
\le\frac4{\log(1/t)}.
\end{aligned}
\end{equation}

For fixed $n$, \eqref{eq:uniform-gap-shannon-loss},
\eqref{eq:uniform-gap-collision-loss}
and \eqref{eq:uniform-gap-small-bias} give
\[
\frac{H_{1,p}(n)}{nH(p)}\longrightarrow1,
\qquad
\frac{H_{2,p}(n)}{nH(p)}\longrightarrow0
\qquad(t\downarrow0).
\]
Hence $L_n$ and $R_n$ extend continuously by
\[
L_n(0)=L_n(1)=\frac{n}{n+k_n},
\qquad R_n(0)=R_n(1)=1.
\]
Since $F(0)=F(1)=1$ by
\eqref{eq:relative-gap-extension},
\eqref{eq:uniform-gap-first-bound}
and the uniform convergence hold on $[0,1]$.

Passing to the limit in
\eqref{eq:uniform-gap-shannon-loss} gives
\[
h_1(p)\ge H(p)-H(u).
\]
Using $e_q(n)=H_{q,p}(n)-nh_q(p)$
from \eqref{eq:finite-entropy-defect}, we have
\[
\begin{aligned}
e_1(n)&\le nH(p)-nh_1(p)\le nH(u),\\
e_2(n)&\le H_{2,p}(n)\le-n\log\theta.
\end{aligned}
\]
Together with \eqref{eq:finite-entropy-error}
and \eqref{eq:uniform-gap-error-bounds},
this gives
\[
0\le e_1(n)\le U_n,\qquad
0\le e_2(n)\le V_n.
\]
By \eqref{eq:two-sided-gap-identity},
\[
n\gap(p)=G_n^*-e_1(n)+e_2(n).
\]
Consequently,
\[
G_n^*-U_n\le n\gap(p)\le G_n^*+V_n.
\]
Dividing by $nH(p)$ proves
\eqref{eq:uniform-gap-second-bound}.

By \eqref{eq:uniform-gap-small-bias},
for sufficiently small $t>0$,
\[
\frac{U_n+V_n}{nH(p)}
\le6(k_0-1)t+\frac4{\log(1/t)}.
\]
On the other hand, for each fixed $a\in(0,1/2)$,
\[
\sup_{a\le p\le1-a}
\frac{U_n+V_n}{nH(p)}
\le\frac{2\log K(n)}{nH(a)}
\longrightarrow0
\qquad(n\to\infty).
\]
Letting $a\downarrow0$ proves
\eqref{eq:uniform-gap-error-limit}.
Hence
\[
\frac{G_n^*-U_n}{nH(p)}
\longrightarrow F(p)
\]
uniformly on $(0,1)$.
The uniform convergence of the two lower bounds
in \eqref{eq:uniform-gap-first-bound}
and \eqref{eq:uniform-gap-second-bound}
proves \eqref{eq:uniform-gap-positive-tests},
including the assertion for all sufficiently large $n$.

For fixed $n$, the conditions in
\eqref{eq:uniform-gap-a-condition}
hold for all sufficiently small $a>0$.
By \eqref{eq:uniform-gap-shannon-loss},
\eqref{eq:uniform-gap-collision-loss}
and \eqref{eq:uniform-gap-small-bias},
for $0<t\le a$, we obtain
\[
\begin{aligned}
L_n(p)
&\ge\frac{n}{n+k_n}
\left(
1-\frac{H(u)}{H(p)}
-\left(1+\frac{k_n}{n}\right)
\frac{-\log\theta}{H(p)}
\right)\\
&\ge\frac{n}{n+k_n}
\left(
1-6(k_0-1)t
-\frac{4(1+k_n/n)}{\log(1/t)}
\right)\\
&>\frac{n}{2(n+k_n)}.
\end{aligned}
\]
This proves \eqref{eq:uniform-gap-endpoint-bound}.

Suppose that $p,p'\in[a,1/2]$ and $0\le p'-p\le s$.
Let $W_0,\ldots,W_{n-1}$ be independent uniform
random variables on $[0,1]$. We set
\[
U_j=\mathbf1_{\{W_j\le p\}},\qquad
U'_j=\mathbf1_{\{W_j\le p'\}},\qquad
D_j=U'_j-U_j.
\]
Then the $D_j$ are independent Bernoulli variables
with parameter $p'-p$, and
\[
S'_n-S_n=\sum_{j=0}^{n-1}\beta^jD_j.
\]
Thus, either $S_n$ or $S'_n$, together with
$\mathbf D=(D_0,\ldots,D_{n-1})$,
determines the other. Hence
\begin{equation}\label{eq:uniform-gap-shannon-modulus}
\begin{aligned}
|H_{1,p}(n)-H_{1,p'}(n)|
\le H_1(\mathbf D)=nH(p'-p)\le nH(s).
\end{aligned}
\end{equation}

By \eqref{eq:finite-collision-ratio} and
$H_{2,p}(n)=-\log Q_n(p)$,
\[
\frac{|H_{2,p}(n)-H_{2,p'}(n)|}{n}
\le|\log\theta(p)-\log\theta(p')|.
\]
Moreover,
\[
\left|\frac{d}{dp}\log\theta(p)\right|
=\frac{4|1-2p|}{1+(1-2p)^2}\le2.
\]
Consequently,
\begin{equation}\label{eq:uniform-gap-collision-modulus}
|H_{2,p}(n)-H_{2,p'}(n)|
\le2n|p-p'|\le2ns.
\end{equation}
Combining \eqref{eq:uniform-gap-LR},
\eqref{eq:uniform-gap-shannon-modulus}
and \eqref{eq:uniform-gap-collision-modulus}, we obtain
\[
\begin{aligned}
|J_n(p)-J_n(p')|
&\le\frac{n}{n+k_n}H(s)+2s\\
&\le H(s)+2s.
\end{aligned}
\]
This proves \eqref{eq:uniform-gap-modulus}.

Suppose that \eqref{eq:uniform-gap-mesh-condition}
holds, and set
\[
\varepsilon=\min_{1\le i\le M}\ell_i-H(s)-2s>0.
\]
For every $p\in[a,1/2]$, there exists $p_i$
with $|p-p_i|\le s$. By \eqref{eq:uniform-gap-modulus},
\[
J_n(p)\ge J_n(p_i)-H(s)-2s\ge\varepsilon.
\]
Consequently,
\[
L_n(p)=\frac{J_n(p)}{H(p)}
\ge\frac{\varepsilon}{\log2},
\qquad p\in[a,1/2].
\]
By \eqref{eq:bias-mass-reflection},
\[
H_{q,p}(n)=H_{q,1-p}(n),\qquad q=1,2.
\]
Since $H(p)=H(1-p)$, \eqref{eq:uniform-gap-LR} gives
$
L_n(p)=L_n(1-p).
$
Together with \eqref{eq:uniform-gap-endpoint-bound},
this gives
\[
\inf_{0<p<1}L_n(p)
\ge\min\left\{
\frac{n}{2(n+k_n)},\frac{\varepsilon}{\log2}
\right\}>0.
\]

Conversely, suppose that $\inf_{0<p<1}L_n(p)>0$.
We set
\[
c=H(a)\inf_{0<p<1}L_n(p)>0.
\]
Then
\[
J_n(p)=H(p)L_n(p)\ge c,
\qquad p\in[a,1/2].
\]
For every sufficiently small $s>0$, we have
\[
H(s)+2s<\frac c2.
\]
By compactness and the density of $\mathbb Q$,
we can choose rational numbers
$p_1,\ldots,p_M\in[a,1/2]$ such that
\[
\max_{p\in[a,1/2]}
\min_{1\le i\le M}|p-p_i|\le s.
\]
At rational $p_i$, all the endpoint probabilities
$a_{n,p_i}(x)$ are rational. Hence we can compute
rational lower bounds $\ell_i$ satisfying
\[
0\le J_n(p_i)-\ell_i<\frac c2.
\]
Consequently,
\[
\ell_i>J_n(p_i)-\frac c2
\ge\frac c2>H(s)+2s,
\qquad 1\le i\le M.
\]
This proves \eqref{eq:uniform-gap-mesh-condition}.
\end{proof}

\begin{corollary}\label{cor:common-order-interval}
Let $\beta\in(1,2)$ be a Salem number and suppose that
$\delta_\beta>0$ in \eqref{eq:relative-gap-infimum}.
Then
\begin{equation}\label{eq:common-gap-rho}
1>\rho_\beta:=
\inf_{0<p<1}\frac{h_1(p)-h_2(p)}{h_1(p)}
>\delta_\beta>0.
\end{equation}
For every $0<p<1$, writing $D_q(p)=D_q(\nu_{\beta,p})$,
we have
\begin{equation}\label{eq:common-order-two-bound}
D_2(p)\le(1-\delta_\beta)D_1(p)
\end{equation}
and
\begin{equation}\label{eq:common-order-bound}
D_q(p)<D_1(p),
\qquad \frac{2}{1+\delta_\beta}\le q\le\infty.
\end{equation}

For the two quartic bases $\beta_1,\beta_2$ of
Proposition~\ref{prop:quartic-bases}, we set
$
\delta_*=\min_{i=1,2}\delta_{\beta_i}.
$
Then, $\delta_*>0$, and for $i=1,2$ and $0<p<1$,
\begin{equation}\label{eq:common-quartic-orders}
\begin{aligned}
D_2(\nu_{\beta_i,p})
&\le(1-\delta_*)D_1(\nu_{\beta_i,p}),\\
D_q(\nu_{\beta_i,p})
&<D_1(\nu_{\beta_i,p}),
\qquad \frac{2}{1+\delta_*}\le q\le\infty.
\end{aligned}
\end{equation}
\end{corollary}

\begin{proof}
By \eqref{eq:positive-rates}
and \eqref{eq:strict-digit-entropy},
\[
0<h_2(p)\le h_1(p)<H(p),
\qquad 0<p<1.
\]
By \eqref{eq:relative-gap-infimum},
\[
\gap(p)=h_1(p)-h_2(p)
\ge\delta_\beta H(p)>0.
\]
Moreover, by \eqref{eq:relative-gap-extension},
\eqref{eq:relative-gap-endpoint-limit}
and \eqref{eq:rare-rate},
\[
\frac{\gap(p)}{h_1(p)}
=F(p)\frac{H(p)}{h_1(p)}
\longrightarrow1
\qquad(p\downarrow0\ \text{or}\ p\uparrow1).
\]
Thus $\gap(p)/h_1(p)$ extends continuously
to $[0,1]$ with value one at both endpoints.
Since
\[
0<\frac{\gap(p)}{h_1(p)}
=1-\frac{h_2(p)}{h_1(p)}<1,
\qquad 0<p<1,
\]
its minimum is attained at some $p_0\in(0,1)$.
Hence
\[
1>\rho_\beta
=\frac{\gap(p_0)}{h_1(p_0)}
>\frac{\gap(p_0)}{H(p_0)}
\ge\delta_\beta>0.
\]
This proves \eqref{eq:common-gap-rho}.
By \eqref{eq:dimension-dictionary}
and \eqref{eq:common-gap-rho},
\begin{equation}\label{eq:common-order-two-ratio}
\frac{D_2(p)}{D_1(p)}
=\frac{h_2(p)}{h_1(p)}
\le1-\rho_\beta<1-\delta_\beta.
\end{equation}
This proves \eqref{eq:common-order-two-bound}.
For $1<q<2$, we have
\[
\|a_{n,p}\|_q\ge\|a_{n,p}\|_2,
\]
and consequently,
\[
\begin{aligned}
H_{q,p}(n)
=-\frac{q}{q-1}\log\|a_{n,p}\|_q\le-\frac{q}{q-1}\log\|a_{n,p}\|_2=\frac{q}{2(q-1)}H_{2,p}(n).
\end{aligned}
\]
Dividing by $n$ and letting $n\to\infty$ gives
\[
h_q(p)\le\frac{q}{2(q-1)}h_2(p).
\]
By \eqref{eq:dimension-dictionary}
and \eqref{eq:common-order-two-ratio},
\begin{equation}\label{eq:common-order-ratio}
\frac{D_q(p)}{D_1(p)}
\le\frac{q(1-\rho_\beta)}{2(q-1)},
\qquad 1<q<2.
\end{equation}

We set $q_0=2/(1+\delta_\beta)\in(1,2)$.
By \eqref{eq:common-order-ratio},
\[
\frac{D_{q_0}(p)}{D_1(p)}
\le\frac{1-\rho_\beta}{1-\delta_\beta}<1.
\]
Since $D_q(p)$ is nonincreasing in $q$,
\[
D_q(p)\le D_{q_0}(p)<D_1(p),
\qquad q_0\le q\le\infty.
\]
This proves \eqref{eq:common-order-bound}.
For the two quartic bases,
\eqref{eq:uniform-quartic-collision} gives
\[
\beta_i^{N_*}Q_{N_*}(1/2)\ge e>1,
\qquad i=1,2.
\]
By \eqref{eq:fair-test-equivalence},
\[
\delta_{\beta_i}>0,\qquad i=1,2,
\]
so $\delta_*>0$. Since
\[
1-\delta_{\beta_i}\le1-\delta_*,
\qquad
\frac{2}{1+\delta_{\beta_i}}
\le\frac{2}{1+\delta_*},
\]
applying \eqref{eq:common-order-two-bound}
and \eqref{eq:common-order-bound}
at $\beta=\beta_i$ gives
\eqref{eq:common-quartic-orders}.
\end{proof}

\clearpage
\part{Certified dimension bounds for the two quartics}\label{part:quant}

\chapter[Lower bounds at equal weights]
{Lower bounds for the Hausdorff and correlation dimensions at equal weights}
\label{ch:numeric}

For the two Salem numbers $\beta_1,\beta_2$ in
Proposition~\ref{prop:quartic-bases}, we write
\[
D_q^{(i)}:=D_q(\nu_{\beta_i,1/2}),
\qquad i=1,2,\quad q=1,2.
\]
In Part~\ref{part:quant}, we shall prove
\begin{equation}\label{eq:quartic-dimension-bounds}
a_{i,q}<1-D_q^{(i)}<b_i,
\qquad i=1,2,\quad q=1,2,
\end{equation}
where the constants are given by
\begin{center}\small
\begin{tabular}{@{}crrr@{}}
\toprule
$i$ & $a_{i,1}$ & $a_{i,2}$ & $b_i$\\
\midrule
$1$ & $3.261926983770\cdot10^{-9}$
& $2.24818292851456\cdot10^{-7}$
& $4.73894960346\cdot10^{-7}$\\
$2$ & $1.382003880089\cdot10^{-11}$
& $7.554592387009\cdot10^{-9}$
& $5.693235164354\cdot10^{-7}$\\
\bottomrule
\end{tabular}
\end{center}

In this chapter, we prove
\[
D_1^{(i)}\ge D_2^{(i)}>1-b_i
\qquad(i=1,2).
\]

\section*{Return probabilities and stopping times}

We fix $\beta\in\{\beta_1,\beta_2\}$ and take $p=1/2$.
We write $Q_n=Q_n(1/2)$ and $\rho=\rho(1/2)$.
By \eqref{eq:pressure-rate} and \eqref{eq:pressure-radius},
the radius of convergence of $\sum_{n\ge0}Q_ns^n$ is
\begin{equation}\label{eq:quartic-critical-radius}
s_c:=R(1/2)=\rho^{-1}=e^{h_2(1/2)}.
\end{equation}
In particular,
\begin{equation}\label{eq:quartic-dimension-radius}
D_2(\nu_{\beta,1/2})=\frac{\log s_c}{\log\beta}.
\end{equation}

We denote by $\Prob_x$ the law of the walk \eqref{eq:difference-walk}
starting at $x\in\Ord=\Z[\beta]$. At equal weights, the transition
matrix in \eqref{eq:midpoint-transition} acts by
\begin{equation}\label{eq:quartic-fair-transition}
(\mathsf P u)(x)=\frac14\bigl(u(\beta x-1)+2u(\beta x)+u(\beta x+1)\bigr).
\end{equation}
We set
\begin{equation}\label{eq:quartic-return-kernel}
g_n(x):=\mathsf P^n(x,0)=\Prob_x(Z_n=0),
\qquad n\ge0.
\end{equation}
For $S_n$ as in Definition~\ref{def:word-sums}, with $S_0=0$,
let $\mu_n(y)=\Prob(r^nS_n=y)$. Since $\beta$ is a unit,
$r^nS_n\in\Ord$.
By \eqref{eq:collision-return} and \eqref{eq:midpoint-transition},
\begin{equation}\label{eq:quartic-autocorrelation}
g_n(x)=\sum_{y\in\Ord}\mu_n(y)\mu_n(y+x),
\qquad g_n(0)=Q_n.
\end{equation}
Hence, by Cauchy--Schwarz and \eqref{eq:pressure-rate},
\begin{equation}\label{eq:quartic-return-kernel-bound}
0\le g_n(x)\le Q_n\le\rho^n.
\end{equation}
Moreover, $g_n$ is even and vanishes for $|x|\ge a$, since
\begin{equation}\label{eq:quartic-return-support}
0\le r^nS_n\le a(1-r^n),\qquad a:=\frac1{\beta-1}.
\end{equation}

For $0<s<s_c$, we set
\begin{equation}\label{eq:quartic-green-function}
G_x(s):=\sum_{n\ge0}s^ng_n(x),\qquad
f_s(x):=\frac{G_x(s)}{G_0(s)}.
\end{equation}
Let $\tau_0=\inf\{n\ge0:Z_n=0\}$ and $h_k(x)=\Prob_x(\tau_0=k)$.
By the strong Markov property,
\begin{equation}\label{eq:quartic-first-hit-decomposition}
g_n(x)=\sum_{k=0}^nh_k(x)Q_{n-k},\qquad
f_s(x)=\sum_{k\ge0}s^kh_k(x).
\end{equation}
Thus, by \eqref{eq:quartic-first-hit-decomposition},
\eqref{eq:quartic-return-kernel-bound} and monotone convergence,
\begin{equation}\label{eq:quartic-critical-function}
f(x):=\lim_{s\uparrow s_c}f_s(x)=\sum_{k\ge0}s_c^kh_k(x)\le1.
\end{equation}
In particular, $f(0)=1$, $f(-x)=f(x)$ and
\begin{equation}\label{eq:quartic-no-return}
f(x)=0\qquad(|x|\ge a).
\end{equation}

The Markov property also yields
\begin{equation}\label{eq:quartic-green-identity}
f_s(x)=\frac{\mathbf1_{\{x=0\}}}{G_0(s)}+s(\mathsf P f_s)(x).
\end{equation}
By Corollary~\ref{cor:critical-exact-returns}, $G_0(s)\to\infty$
as $s\uparrow s_c$. Since each row of $\mathsf P$ has finite support,
\eqref{eq:quartic-green-identity} implies
\begin{equation}\label{eq:quartic-critical-kernel}
f=s_c\mathsf P f.
\end{equation}

We write $[x]=\{x,-x\}$, $\bar Z_n=[Z_n]$, $o=[0]$ and $e=[1]$.
By symmetry, $(\bar Z_n)_{n\ge0}$ is a Markov chain with transition matrix
\begin{equation}\label{eq:quartic-sign-kernel}
K([x],[y])=\sum_{v\in[y]}\mathsf P(x,v).
\end{equation}
We denote its law under $\Prob_x$ by $\Prob_{[x]}$ and set $f([x])=f(x)$.
Since $K(o,o)=K(o,e)=1/2$, it follows from \eqref{eq:quartic-critical-kernel}
that
\begin{equation}\label{eq:q-critical-sign-kernel}
f=s_cKf,\qquad 1=\frac{s_c}{2}\bigl(1+f(e)\bigr).
\end{equation}

\begin{lemma}\label{lem:quartic-stopped-comparison}
Let $\sigma$ be the automorphism of $\mathbb Q(\beta)$ with
$\sigma(\beta)=r$, and set $\mathcal R[x]=[r\sigma(x)]$.
For a finite set $I$ of nonzero classes, let
\begin{equation}\label{eq:quartic-occupation-definition}
\tau:=\inf\{n\ge1:\bar Z_n\notin I\},\qquad
z_j:=\frac12\sum_{n\ge1}s_c^n\Prob_o(\bar Z_n=j,\tau>n)
\quad(j\in I).
\end{equation}
Then
\begin{equation}\label{eq:quartic-occupation-bound}
0\le z_j\le f(\mathcal Rj)\qquad(j\in I).
\end{equation}
Let $w$ be a nonnegative function on the classes, with $w_o=1$ and
$w_{\bar Z_\tau}\ge f(\bar Z_\tau)$ on $\{\tau<\infty\}$.
For every $T\ge s_c$,
\begin{equation}\label{eq:quartic-stopped-comparison}
1\le\frac T2(1+w_e)+\frac12\sum_{j\in I}z_jd_j(T),
\qquad d_j(T):=4\bigl(T(Kw)_j-w_j\bigr).
\end{equation}
\end{lemma}

\begin{proof}
By \eqref{eq:quartic-bases}, the map $x\mapsto r\sigma(x)$
is an involution of $\Ord$. For $d\in\{-1,0,1\}$,
\begin{equation}\label{eq:quartic-edge-reversal}
y=\beta x+d
\quad\Longleftrightarrow\quad
r\sigma(x)=\beta r\sigma(y)-d.
\end{equation}
By symmetry of the digits, the paths $(x_0,\ldots,x_n)$ and
$(r\sigma(x_n),\ldots,r\sigma(x_0))$ have the same probability.
Thus, for $y\ne0$ and $n\ge1$,
\begin{equation}\label{eq:quartic-first-hit-reversal}
\Prob_0(Z_n=y,\ Z_k\ne0\ \text{for }1\le k\le n)=h_n(r\sigma(y)).
\end{equation}
On $\{\tau>n\}$, the walk avoids zero at times $1,\ldots,n$.
Applying \eqref{eq:quartic-first-hit-reversal} to $y$ and $-y$,
we obtain, for $j=[y]\in I$,
\[
z_j\le\frac12\sum_{n\ge1}s_c^n
\bigl(h_n(r\sigma(y))+h_n(-r\sigma(y))\bigr)=f(\mathcal Rj).
\]

By \eqref{eq:quartic-occupation-definition} and the Markov property,
\begin{equation}\label{eq:quartic-occupation-recursion}
z_j=\frac{s_c}{4}\mathbf1_{\{j=e\}}
+s_c\sum_{i\in I}z_iK(i,j)\qquad(j\in I).
\end{equation}
Decomposing according to the step at which the walk exits $I$, we obtain
\begin{equation}\label{eq:quartic-stopped-identity}
\begin{aligned}
\E_o[s_c^\tau w_{\bar Z_\tau};\tau<\infty]
&=s_c\sum_{k\notin I}\left(K(o,k)+2\sum_{j\in I}z_jK(j,k)\right)w_k\\
&=\frac{s_c}{2}(1+w_e)+\frac12\sum_{j\in I}z_jd_j(s_c).
\end{aligned}
\end{equation}
The second equality in \eqref{eq:quartic-stopped-identity}
follows from \eqref{eq:quartic-occupation-recursion}, since
\[
s_c\left(K(o,k)+2\sum_{j\in I}z_jK(j,k)\right)
=2z_k
\qquad(k\in I).
\]

Taking \(w=f\) in \eqref{eq:quartic-stopped-identity}
and using \eqref{eq:q-critical-sign-kernel}, we obtain
\[
1=\E_o[s_c^\tau f(\bar Z_\tau);\tau<\infty]
\le\E_o[s_c^\tau w_{\bar Z_\tau};\tau<\infty].
\]
Since
\[
d_j(T)-d_j(s_c)=4(T-s_c)(Kw)_j\ge0,
\]
\eqref{eq:quartic-stopped-identity} gives
\eqref{eq:quartic-stopped-comparison}.
\end{proof}

\section*{Finite tests}

To bound $f$ by a step function, we first consider the truncated
kernel formed from \eqref{eq:quartic-return-kernel}:
\begin{equation}\label{eq:quartic-truncated-kernel}
F_N(x;s):=\frac{\sum_{n=0}^Ns^ng_n(x)}{\sum_{n=0}^Ns^nQ_n}
\qquad(x\in\Ord,\ N\ge0,\ 0<s<s_c).
\end{equation}

\begin{lemma}\label{lem:quartic-truncated-kernel}
Let $F=F_N(\,\cdot\,;s)$. For $x\in\Ord\setminus\{0\}$,
\begin{equation}\label{eq:quartic-kernel-cosine}
0\le F(x)\le\cos\frac{\pi}{k+1},
\qquad k=\left\lceil\frac{a}{|x|}\right\rceil.
\end{equation}
Moreover,
\begin{equation}\label{eq:quartic-kernel-doubling}
F(x)\le\frac12+F(2x),\qquad 2F(x)^2\le1+F(2x).
\end{equation}
\end{lemma}

\begin{proof}
Fix \(0\le n\le N\).
In each coset of \(\Z x\) meeting \(\operatorname{supp}\mu_n\),
let \(y_0\) and \(y_0+(l-1)x\) be the first and last
points of the support along the direction \(x\).
Set
\[
v_i=\mu_n(y_0+(i-1)x)
\qquad(1\le i\le l).
\]
By \eqref{eq:quartic-return-support},
\[
(l-1)|x|<a
\quad\Longrightarrow\quad
l\le\left\lceil\frac{a}{|x|}\right\rceil=k.
\]
The symmetric tridiagonal matrix with zero diagonal
and off-diagonal entries \(1/2\) has eigenvalues
\(\cos(m\pi/(l+1))\), \(1\le m\le l\),
with eigenvectors \((\sin(im\pi/(l+1)))_{i=1}^l\).
Hence
\begin{equation}\label{eq:quartic-coset-cosine}
\sum_{i=1}^{l-1}v_iv_{i+1}
\le\cos\frac{\pi}{l+1}\sum_{i=1}^lv_i^2
\le\cos\frac{\pi}{k+1}\sum_{i=1}^lv_i^2.
\end{equation}
Summing \eqref{eq:quartic-coset-cosine} over the cosets
and using \eqref{eq:quartic-autocorrelation}, we obtain
\[
0\le g_n(x)\le Q_n\cos\frac{\pi}{k+1}.
\]
Thus \eqref{eq:quartic-kernel-cosine} follows from
\eqref{eq:quartic-truncated-kernel}.

For any nonnegative vector \(v=(v_1,\ldots,v_l)\),
extended by \(v_i=0\) for \(i>l\), we claim that
\begin{equation}\label{eq:quartic-nonnegative-sequence}
D(v):=\sum_{i=1}^l
\bigl(v_i^2-2v_iv_{i+1}+2v_iv_{i+2}\bigr)\ge0.
\end{equation}
For \(l\le1\), the inequality is immediate.
For \(l\ge2\), set
\[
t=\min\{v_1,v_2\},\qquad
v'=(v_1-t,v_2-t,v_3,\ldots,v_l).
\]
Direct calculation gives
\[
D(v)=D(v')+2tv_4\ge D(v').
\]
If \(v'_1=0\), then
\[
D(v')=D(v'_2,\ldots,v'_l).
\]
If \(v'_2=0\), then
\[
D(v')=(v'_1)^2+2v'_1v'_3+D(v'_3,\ldots,v'_l).
\]
Since \(\min\{v'_1,v'_2\}=0\),
induction on \(l\) proves \eqref{eq:quartic-nonnegative-sequence}.
Summing over the cosets and using
\eqref{eq:quartic-autocorrelation}, we obtain
\[
Q_n-2g_n(x)+2g_n(2x)\ge0.
\]
By \eqref{eq:quartic-truncated-kernel},
\[
1-2F(x)+2F(2x)\ge0,
\]
which proves the first inequality in
\eqref{eq:quartic-kernel-doubling}.

By \eqref{eq:quartic-autocorrelation} and
\eqref{eq:quartic-truncated-kernel},
\(F\) is positive definite and even, with \(F(0)=1\).
Hence
\[
0\le
(1,-2F(x),1)
\bigl(F((i-j)x)\bigr)_{0\le i,j\le2}
(1,-2F(x),1)^{\mathsf T}
=2+2F(2x)-4F(x)^2.
\]
This proves the second inequality in
\eqref{eq:quartic-kernel-doubling}.
\end{proof}

Let $M$ be a positive integer, and let $0\le c_j\le1$ for $j\ge0$,
with $c_0=1$ and $c_j=0$ for $j\ge2M$. We set
\begin{equation}\label{eq:quartic-grid-function}
U(x):=c_{\lfloor M|x|\rfloor}\qquad(x\in\R).
\end{equation}
For rational bounds $3/2<\beta_-<\beta<\beta_+$ and $1\le j<2M$,
we write
\begin{equation}\label{eq:quartic-grid-entries}
\begin{aligned}
k_j&:=\left\lceil\frac{M}{(\beta_- -1)j}\right\rceil,
\qquad c_j^*:=\max\{c_{2j},c_{2j+1}\},\\
A_j&:=\max_{\beta_-j<t<\beta_+(j+1)}
\bigl(c_{\lfloor|t-M|\rfloor}+2c_{\lfloor t\rfloor}
+c_{\lfloor t+M\rfloor}\bigr).
\end{aligned}
\end{equation}
The expression maximized in $A_j$ is constant on each open interval
$(m,m+1)$, $m\in\Z$. The integers in $(\beta_-j,\beta_+(j+1))$
are considered separately.

\begin{lemma}\label{lem:quartic-grid-bound}
Suppose that $T_g>0$ and that, for $1\le j<2M$,
\begin{equation}\label{eq:quartic-grid-test}
c_j\ge\min\left\{\cos\frac{\pi}{k_j+1},\,
\frac{T_g}4A_j,\,\frac12+c_j^*,\,\sqrt{\frac{1+c_j^*}{2}}\right\}.
\end{equation}
Then
\begin{equation}\label{eq:quartic-grid-bound}
s_c\le T_g\quad\Longrightarrow\quad f([x])\le U(x)
\qquad(x\in\Ord).
\end{equation}
\end{lemma}

\begin{proof}
Suppose that \(s_c\le T_g\) and fix \(0<s<s_c\).
We prove \(F_N(\,\cdot\,;s)\le U\) by induction on \(N\).
By \eqref{eq:quartic-truncated-kernel},
\[
F_0(x;s)=\mathbf1_{\{x=0\}}\le U(x).
\]
Moreover, by \eqref{eq:quartic-return-kernel-bound},
\eqref{eq:quartic-return-support} and
\eqref{eq:quartic-grid-function}, for every \(N\ge0\),
\[
F_N(x;s)\le1=U(x)\quad(|x|<1/M),
\qquad
F_N(x;s)=0=U(x)\quad(|x|\ge2),
\]
since \(a<2\).

Let \(N\ge1\) and assume that \(F_{N-1}(\,\cdot\,;s)\le U\).
We prove the bound on the remaining intervals in decreasing
order of \(j=2M-1,\ldots,1\).
Fix \(x\in\Ord\) with \(j\le M|x|<j+1\).
By \eqref{eq:quartic-grid-entries},
\[
\left\lceil\frac{a}{|x|}\right\rceil
\le\left\lceil\frac{M}{(\beta_--1)j}\right\rceil=k_j.
\]
Putting \(t=M\beta|x|\), we have
\(\beta_-j<t<\beta_+(j+1)\). Hence, by
\eqref{eq:quartic-fair-transition} and
\eqref{eq:quartic-grid-entries},
\[
4(\mathsf P U)(x)
=c_{\lfloor|t-M|\rfloor}
+2c_{\lfloor t\rfloor}
+c_{\lfloor t+M\rfloor}
\le A_j.
\]

Since \(g_0(x)=0\), the Markov property and
\eqref{eq:quartic-truncated-kernel} give
\[
F_N(x;s)
=s\frac{\sum_{n=0}^{N-1}s^nQ_n}
{\sum_{n=0}^{N}s^nQ_n}
\bigl(\mathsf P F_{N-1}(\,\cdot\,;s)\bigr)(x).
\]
Thus, by the induction on \(N\),
\begin{equation}\label{eq:quartic-grid-recursion}
F_N(x;s)
\le s\bigl(\mathsf P F_{N-1}(\,\cdot\,;s)\bigr)(x)
\le T_g(\mathsf P U)(x)
\le\frac{T_g}{4}A_j.
\end{equation}

Moreover,
\[
\lfloor2M|x|\rfloor\in\{2j,2j+1\},
\qquad 2j>j.
\]
By the induction in decreasing order of \(j\),
\begin{equation}\label{eq:quartic-grid-doubling}
F_N(2x;s)\le U(2x)
\le\max\{c_{2j},c_{2j+1}\}=c_j^*.
\end{equation}
Combining \eqref{eq:quartic-kernel-cosine},
\eqref{eq:quartic-kernel-doubling},
\eqref{eq:quartic-grid-recursion} and
\eqref{eq:quartic-grid-doubling}, we obtain
\[
F_N(x;s)
\le\min\left\{
\cos\frac{\pi}{k_j+1},
\frac{T_g}{4}A_j,
\frac12+c_j^*,
\sqrt{\frac{1+c_j^*}{2}}
\right\}
\le c_j=U(x),
\]
where the last inequality follows from
\eqref{eq:quartic-grid-test}.
This completes the induction.

By \eqref{eq:quartic-green-function} and
\eqref{eq:quartic-critical-function},
\[
f([x])
=\lim_{s\uparrow s_c}\lim_{N\to\infty}F_N(x;s)
\le U(x).
\]
This proves \eqref{eq:quartic-grid-bound}.
\end{proof}

We assume \eqref{eq:quartic-grid-test}. For $x\in\Ord$, let $J_x$
be a closed interval with rational endpoints such that $x\in J_x$
and $J_{-x}=-J_x$. We set
\[
\overline U([x]):=\max_{y\in J_x}U(y).
\]
Let $\mathcal E$ be a finite set of classes containing $o$ and $e$.
We prescribe $w_j\ge0$ on $\mathcal E$, with $w_o=1$.
For $[x]\notin\mathcal E$, we set $w_{[x]}=\overline U([x])$
if $|x|<a$, and $w_{[x]}=0$ otherwise. We take
\begin{equation}\label{eq:quartic-stopping-set}
I=\{j\in\mathcal E:w_j<\overline U(j)\},\qquad
u_j^0=\overline U(\mathcal Rj)\quad(j\in I).
\end{equation}
If $s_c\le T_g$, then \eqref{eq:quartic-no-return} and
\eqref{eq:quartic-grid-bound} imply $w_j\ge f(j)$ for $j\notin I$.
Moreover, by \eqref{eq:quartic-occupation-bound},
\begin{equation}\label{eq:quartic-occupation-upper}
z_j\le f(\mathcal Rj)\le u_j^0\qquad(j\in I).
\end{equation}

We write $[x]_+=\max\{x,0\}$. For $u=(u_j)_{j\in I}\ge0$, let
\begin{equation}\label{eq:quartic-positive-sum}
\Phi_u(T):=1-\frac T2(1+w_e)-\frac12\sum_{j\in I}u_j[d_j(T)]_+.
\end{equation}
If $s_c\le T\le T_g$, then $z_jd_j(T)\le u_j^0[d_j(T)]_+$
by \eqref{eq:quartic-occupation-upper}.
Hence, by \eqref{eq:quartic-stopped-comparison},
\begin{equation}\label{eq:quartic-finite-test}
0<T\le T_g,\quad \Phi_{u^0}(T)>0
\quad\Longrightarrow\quad T<s_c.
\end{equation}

For the second base, we also use the negative terms in
\eqref{eq:quartic-stopped-comparison}.

\begin{lemma}\label{lem:quartic-signed-test}
Suppose that $0\le u\le u^0$ and that, for $j\in I$,
\begin{equation}\label{eq:quartic-improved-occupation-upper}
u_j<u_j^0\quad\Longrightarrow\quad
u_j\ge\frac{T_g}{4}\mathbf1_{\{j=e\}}
+T_g\sum_{i\in I}u_iK(i,j).
\end{equation}
Let $0<T_0<s_c$ and $e\in J\subseteq I$. We set
\begin{equation}\label{eq:quartic-local-matrix}
B:=T_0(K(i,j))_{i,j\in J},\qquad
\eta:=\frac{T_0}4(\mathbf1_{\{j=e\}})_{j\in J}.
\end{equation}
We regard $\eta$ and $\ell$ as row vectors on $J$ and assume that
\begin{equation}\label{eq:quartic-local-lower}
0\le\ell\le\eta+\ell B.
\end{equation}
For a column vector $h$ on $J$, we define
\begin{equation}\label{eq:quartic-local-residual}
R_j(T):=[-d_j(T)]_++(Bh)_j-h_j\qquad(j\in J)
\end{equation}
and
\begin{equation}\label{eq:quartic-signed-test}
G_h(T):=\Phi_u(T)+\frac12\left(\eta h+
\sum_{j\in J}\min\{\ell_jR_j(T),u_jR_j(T)\}\right).
\end{equation}
Then
\begin{equation}\label{eq:quartic-signed-test-criterion}
0<T\le T_g,\quad G_h(T)>0\quad\Longrightarrow\quad T<s_c.
\end{equation}
\end{lemma}

\begin{proof}
Suppose that $s_c\le T\le T_g$. For $N\ge0$, set
\[
z_j^{(N)}
=\frac12\sum_{n=1}^{N}s_c^n
\Prob_o(\bar Z_n=j,\tau>n)
\qquad(j\in I).
\]
As in \eqref{eq:quartic-occupation-recursion},
\begin{equation}\label{eq:quartic-truncated-occupation-recursion}
z_j^{(N+1)}
=\frac{s_c}{4}\mathbf1_{\{j=e\}}
+s_c\sum_{i\in I}z_i^{(N)}K(i,j).
\end{equation}
We prove $z^{(N)}\le u$ by induction on $N$.
Clearly, $z^{(0)}=0\le u$.
Suppose that $z^{(N)}\le u$.
If $u_j=u_j^0$, then by
\eqref{eq:quartic-occupation-upper},
\[
z_j^{(N+1)}\le z_j\le u_j^0=u_j.
\]
If $u_j<u_j^0$, then
\eqref{eq:quartic-truncated-occupation-recursion} and
\eqref{eq:quartic-improved-occupation-upper} give
\[
z_j^{(N+1)}
\le\frac{T_g}{4}\mathbf1_{\{j=e\}}
+T_g\sum_{i\in I}u_iK(i,j)
\le u_j.
\]
Letting $N\to\infty$, we obtain
\begin{equation}\label{eq:quartic-refined-occupation-bound}
z\le u.
\end{equation}

By \eqref{eq:midpoint-transition} and
\eqref{eq:midpoint-gaussian},
\[
\mathsf P^n(x,y)
=\mathsf P^n(0,y-\beta^nx)\le Q_n.
\]
Hence \eqref{eq:quartic-sign-kernel} gives
\[
0\le(B^n)_{ij}
\le T_0^nK^n(i,j)\le2T_0^nQ_n
\qquad(i,j\in J,\ n\ge1).
\]
Since $T_0<s_c$, by \eqref{eq:pressure-radius},
\[
\sum_{n=0}^{\infty}T_0^nQ_n<\infty.
\]
Consequently,
\begin{equation}\label{eq:quartic-local-inverse}
(\mathrm{Id}-B)^{-1}
=\sum_{n=0}^{\infty}B^n\ge0.
\end{equation}
By \eqref{eq:quartic-occupation-recursion} and
\eqref{eq:quartic-local-matrix},
\[
z|_J\ge\eta+z|_JB.
\]
Together with \eqref{eq:quartic-local-lower}, this gives
\[
\ell(\mathrm{Id}-B)
\le\eta
\le z|_J(\mathrm{Id}-B).
\]
Multiplying on the right by
$(\mathrm{Id}-B)^{-1}$ and using
\eqref{eq:quartic-local-inverse} and
\eqref{eq:quartic-refined-occupation-bound}, we obtain
\begin{equation}\label{eq:quartic-occupation-two-sided}
\ell\le v:=\eta(\mathrm{Id}-B)^{-1}
\le z|_J\le u|_J.
\end{equation}

By \eqref{eq:quartic-local-residual} and
$v(\mathrm{Id}-B)=\eta$,
\begin{equation}\label{eq:quartic-negative-correction}
\begin{aligned}
\sum_{j\in J}v_j[-d_j(T)]_+
&=\sum_{j\in J}v_jR_j(T)+v(\mathrm{Id}-B)h\\
&=\eta h+\sum_{j\in J}v_jR_j(T)\\
&\ge\eta h+\sum_{j\in J}
\min\{\ell_jR_j(T),u_jR_j(T)\},
\end{aligned}
\end{equation}
where the inequality follows from
\eqref{eq:quartic-occupation-two-sided}.

By \eqref{eq:quartic-stopped-comparison},
\eqref{eq:quartic-positive-sum} and
\eqref{eq:quartic-occupation-two-sided},
\[
\begin{aligned}
1
&\le\frac{T}{2}(1+w_e)
+\frac12\sum_{j\in I}z_jd_j(T)\\
&\le1-\Phi_u(T)
-\frac12\sum_{j\in J}v_j[-d_j(T)]_+\\
&\le1-G_h(T),
\end{aligned}
\]
where the last inequality follows from
\eqref{eq:quartic-negative-correction} and
\eqref{eq:quartic-signed-test}.
Thus $G_h(T)\le0$, proving
\eqref{eq:quartic-signed-test-criterion}.
\end{proof}
For the integer comparisons, we take $T=m/n$, with $m,n$
positive integers. We choose positive integers $S,S_g$ so that
$W_j:=Sw_j\in\Z$ for every class $j$ and
\begin{equation}\label{eq:quartic-integer-scales}
U_j^0:=S_gu_j^0\in\Z,\qquad U_j:=S_gu_j\in\Z\qquad(j\in I).
\end{equation}
For $j=[x]\in I$, we have
\begin{equation}\label{eq:quartic-successor-sum}
C_j:=4S(Kw)_j=W_{[\beta x-1]}+2W_{[\beta x]}+W_{[\beta x+1]}.
\end{equation}
Since $nS d_j(T)=mC_j-4nW_j$, using the scaling in
\eqref{eq:quartic-integer-scales}, \eqref{eq:quartic-positive-sum}
takes the form
\begin{equation}\label{eq:quartic-integer-test}
2nSS_g\Phi_u(T)
=[2nS-m(S+W_e)]S_g-\sum_{j\in I}U_j[mC_j-4nW_j]_+.
\end{equation}
For $\Phi_{u^0}$, we replace $U_j$ by $U_j^0$.
For $T_0=m_0/n_0$, we take $V_j=S_g\ell_j$ and $H_j=Sh_j$
in $\Z$ for $j\in J$. Then \eqref{eq:quartic-local-residual} becomes
\begin{equation}\label{eq:quartic-integer-residual}
\begin{aligned}
R_j^{\rm int}&:=4n_0nS R_j(T)\\
&=4n_0[4nW_j-mC_j]_+
+m_0n\sum_{i\in J}4K(j,i)H_i-4n_0nH_j
\qquad(j\in J).
\end{aligned}
\end{equation}
Consequently, by \eqref{eq:quartic-integer-residual},
\begin{equation}\label{eq:quartic-signed-integer-test}
8n_0nSS_g\bigl(G_h(T)-\Phi_u(T)\bigr)
=m_0nH_eS_g+\sum_{j\in J}\min\{V_jR_j^{\rm int},U_jR_j^{\rm int}\}.
\end{equation}

Finally, for $x\ge1$ and an integer $m\ge1$, we set
\[
\xi=\frac{x-1}{x+1},\qquad L_m(x)=2\sum_{k=0}^{m-1}\frac{\xi^{2k+1}}{2k+1}.
\]
By the series for $\log x=2\operatorname{arctanh}\xi$,
\begin{equation}\label{eq:quartic-log-comparison}
L_m(x)\le\log x\le L_m(x)+\frac{2\xi^{2m+1}}{(2m+1)(1-\xi^2)}.
\end{equation}

\section*{Dimension lower bounds}

For the finite calculations in Part~\ref{part:quant}, we use
\path{Quartic-Salem-Part-V-Verification-v1.0.zip}~\cite{CFMZverification}.
Paths are relative to the root of the extracted archive.
From that directory, the command \texttt{python3 -B verify.py}
runs the verification. The programs generate intermediate tables
in temporary directories.

The state files for $\beta_1$ and $\beta_2$ are
\path{data/green_p1_states.bin} and \path{data/green_p2_states.bin},
respectively. For $\beta=\beta_i$, each row $(x_0,x_1,x_2,x_3)$
of the corresponding file represents the class $[x]$, where
\begin{equation}\label{eq:quartic-state-coordinates}
x=-rx_0+(ir-r^2)x_1+(\beta-i)x_2+x_3,
\qquad x_0,x_1,x_2,x_3\in\Z.
\end{equation}
By \eqref{eq:quartic-bases}, the coordinates of
$\beta x+d$ and $r\sigma(x)$ are
\begin{equation}\label{eq:quartic-state-maps}
\begin{aligned}
\beta x+d&:\ 
(x_1,x_2,x_3,-x_0+ix_1-(-1)^ix_2+ix_3+d),\\
r\sigma(x)&:\ (-x_3,-x_2,-x_1,-x_0),
\end{aligned}
\qquad d\in\{-1,0,1\}.
\end{equation}

The rows of each state file correspond to $\mathcal E\setminus\{o\}$.
For $\beta_1$ and $\beta_2$, respectively, the integers $W_j=Sw_j$
are stored in \path{data/green_p1_weights.u64} and
\path{data/green_p2_weights.bin}.
The corresponding files \path{data/green_p1_grid.bin} and
\path{data/green_p2_grid.bin} contain $(S_gc_j)_{j=0}^{2M}$,
where $S_g=2^{60}$.
The remaining parameters are
\begin{equation}\label{eq:quartic-grid-parameters}
\begin{array}{c|cccc}
i&M&S&T_{g,i}&\#\mathcal E-1\\ \hline
1&2^{22}&2^{60}&1722083806/10^9&4\,063\,465\\
2&2^{21}&2^{96}&188320291/10^8&10\,172\,537
\end{array}.
\end{equation}

For $i=1,2$, the grid with the parameters in
\eqref{eq:quartic-grid-parameters} satisfies
\eqref{eq:quartic-grid-test} with $T_g=T_{g,i}$.
The bounds $\beta_-,\beta_+$ in
\eqref{eq:quartic-grid-entries} are obtained by
$160$ bisections of $[3/2,2]$ and outward rounding
to multiples of $2^{-60}$.
For $k_j=1,2$, we use
\[
\cos\frac{\pi}{2}=0,
\qquad
\cos\frac{\pi}{3}=\frac12.
\]
For $k_j\ge3$, the alternating cosine series gives
\begin{equation}\label{eq:quartic-grid-cosine-bound}
\cos\frac{\pi}{k_j+1}
\le 1+\sum_{b=1}^{6}\frac{(-1)^b}{(2b)!}
\left(\frac{\pi_b}{k_j+1}\right)^{2b},
\qquad
\pi_b=
\begin{cases}
\pi_-,& b\text{ odd},\\
\pi_+,& b\text{ even}.
\end{cases}
\end{equation}
The rational bounds $\pi_-<\pi<\pi_+$ in
\eqref{eq:quartic-grid-cosine-bound} are obtained
using the first $60$ and $61$ terms of the alternating
series for the two arctangents in
\[
\pi=16\arctan\frac15-4\arctan\frac1{239}.
\]

We obtain $J_x$ by interval arithmetic in
\eqref{eq:quartic-state-coordinates}, using the bounds
from the $160$ bisections and rounding the coefficient
intervals outwards to multiples of $2^{-80}$.
By \eqref{eq:quartic-grid-function},
\[
\overline U([x])
=\max_{y\in J_x}c_{\lfloor M|y|\rfloor}.
\]
We then determine $I$ and $u^0$ by
\eqref{eq:quartic-stopping-set}.
\begin{proposition}\label{prop:certified-correlation-lower}
For the constants $b_i$ in \eqref{eq:quartic-dimension-bounds}, we have
\begin{equation}\label{eq:quartic-dimension-lower}
D_1^{(i)}\ge D_2^{(i)}>1-b_i\qquad(i=1,2).
\end{equation}
\end{proposition}

\begin{proof}
We write $s_{c,i}$ for the radius in \eqref{eq:quartic-critical-radius}
at $\beta_i$. For $\beta_1$, we take
\begin{equation}\label{eq:quartic-T1}
T_1=\frac{m_1}{n_1}=\frac{107630210135455084357}{62500000000000000000}
<T_{g,1}.
\end{equation}
With the state maps in \eqref{eq:quartic-state-maps} and the
parameter in \eqref{eq:quartic-T1}, we obtain from
\eqref{eq:quartic-successor-sum} and \eqref{eq:quartic-integer-test}
\[
2n_1SS_g\Phi_{u^0}(T_1)
=3628017314018779943887903863571360864683>0.
\]
Hence, by \eqref{eq:quartic-finite-test},
\begin{equation}\label{eq:quartic-first-radius-lower}
s_{c,1}>T_1.
\end{equation}

For $\beta_2$, we first apply the same test at
\[
T_A=\frac{m_A}{n_A}=\frac{470800706696101}{250000000000000}<T_{g,2}.
\]
The integer comparison in \eqref{eq:quartic-integer-test} is
\[
2n_A S S_g\Phi_{u^0}(T_A)
=1044230503283509456245964767500392808191575228497788928>0.
\]
Hence, by \eqref{eq:quartic-finite-test},
\begin{equation}\label{eq:quartic-bootstrap-bound}
T_0:=\frac{m_0}{n_0}=\frac{94160139579}{50000000000}<T_A<s_{c,2}.
\end{equation}

We apply Lemma~\ref{lem:quartic-signed-test} with $T_0$ as in
\eqref{eq:quartic-bootstrap-bound}. After $200$ forward sweeps,
\path{verification/green_upper_gs.cpp} writes the integers $U_j$
to the temporary file \texttt{upper-forward.u64}.
For $j\in I$, the numbers $u_j=U_j/S_g$ satisfy $0\le u_j\le u_j^0$
and \eqref{eq:quartic-improved-occupation-upper}.
The files \path{data/green_p2_occupation.bin} and
\path{data/green_p2_krylov_potential.bin} contain $V_j$ and $H_j$,
respectively, on the same set $J\subseteq I$, with
$e\in J$ and $\#J=268\,039$. For $\ell_j=V_j/S_g$,
\eqref{eq:quartic-local-lower} follows from $V_j\ge0$ and
\begin{equation}\label{eq:quartic-local-integer-tests}
\min_{j\in J}
\left\{m_0\left(S_g\mathbf1_{\{j=e\}}
+\sum_{i\in J}4K(i,j)V_i\right)-4n_0V_j\right\}=447441256211.
\end{equation}

With $h_j=H_j/S$ and $T_b=1883202827269/10^{12}$, we obtain from
\eqref{eq:quartic-integer-test}--\eqref{eq:quartic-signed-integer-test}
\begin{equation}\label{eq:quartic-forward-comparison}
G_h(T_b)=
\frac{10215700836903972735853872752535775404152159209949481}
{9134385233318143238773030204476768872849578393600000000000}>0.
\end{equation}
In the \texttt{forward} run, \path{verification/green.py} reads
the value in \eqref{eq:quartic-forward-comparison} from the
\texttt{G} field on the \texttt{SAMPLE\_B} line of the temporary
file \texttt{scan.txt}.
Since $T_b<T_{g,2}$, \eqref{eq:quartic-signed-test-criterion} implies
\begin{equation}\label{eq:quartic-second-radius-lower}
s_{c,2}>T_b>T_2:=\frac{1883202827268939185}{10^{18}}.
\end{equation}

By \eqref{eq:quartic-dimension-radius},
\eqref{eq:quartic-first-radius-lower} and \eqref{eq:quartic-second-radius-lower},
\begin{equation}\label{eq:quartic-dimension-lower-reduction}
1-D_2^{(i)}<1-\frac{\log T_i}{\log\beta_i}\qquad(i=1,2).
\end{equation}
To evaluate the right-hand side of \eqref{eq:quartic-dimension-lower-reduction},
we enclose each $\beta_i$ by $192$ bisections of $[3/2,2]$.
Using \eqref{eq:quartic-log-comparison} with $m=100$, we round
the lower bound for $\log T_i$ down and the upper bound for
$\log\beta_i$ up to multiples of $10^{-90}$. We obtain
\begin{equation}\label{eq:quartic-final-lower-comparison}
\begin{aligned}
1-\frac{\log T_1}{\log\beta_1}
&<4.738949603459068250513524169\cdot10^{-7}<b_1,\\
1-\frac{\log T_2}{\log\beta_2}
&<5.693235164353033918908920219\cdot10^{-7}<b_2.
\end{aligned}
\end{equation}
Finally, $D_1^{(i)}\ge D_2^{(i)}$ by \eqref{eq:positive-rates}
and \eqref{eq:dimension-dictionary}.
\end{proof}

\clearpage

\chapter{Upper bounds for the correlation dimension at equal weights}
\label{ch:correlation-upper}

With the notation of \eqref{eq:quartic-dimension-bounds},
we shall prove
\[
a_{i,2}<1-D_2^{(i)},
\qquad i=1,2.
\]
By \eqref{eq:pressure-rate},
\[
1-D_2(\nu_{\beta,1/2})
=
\lim_{N\to\infty}
\frac{\log(\beta^N Q_N(1/2))}{N\log\beta}.
\]

\section*{Finite sums and return times}

Let $\beta\in(1,2)$ be a Salem number of degree $d$.
We use the notation of Definition~\ref{def:word-sums}
with $p=1/2$. By independence,
\begin{equation}\label{eq:q-fair-fourier-samples}
\begin{aligned}
\Pi_N(y)
:=\left|\E e^{2\pi i yS_N}\right|^2=\prod_{j=0}^{N-1}
\left|\frac{1+e^{2\pi i y\beta^j}}{2}\right|^2=\prod_{j=0}^{N-1}\cos^2(\pi\beta^j y),
\qquad y\in\R,\ N\ge1.
\end{aligned}
\end{equation}
We fix integers $h,D\ge1$ and a state space $\mathcal E$.
For $(t,x)\in\Z_{\ge0}\times\mathcal E$, let
$\mathcal B(t,x)$ be the set of allowed steps.
All these sets are contained in a fixed finite set.

Each $b\in\mathcal B(t,x)$ gives a transition
\begin{equation}\label{eq:q-step-transition}
(t,x)\xrightarrow{b}(t+d(b),x_b),
\qquad
d(b)\in\{1,\ldots,D\},\quad x_b\in\mathcal E,
\end{equation}
using the digit positions
\[
ht,\ldots,h(t+d(b))-1.
\]
For each $b\in\mathcal B(t,x)$, we take
$w_t(x,b)\ge0$.
For $f:\mathcal E\to\R$ and $1\le j\le D$, we define
\begin{equation}\label{eq:q-return-operators}
(K_{t,j}f)(x)
=
\sum_{\substack{b\in\mathcal B(t,x)\\d(b)=j}}
w_t(x,b)f(x_b).
\end{equation}

A path $\gamma$ is a sequence of successive steps.
Fix $x_*\in\mathcal E$.
For $n\ge0$, let $\Gamma_n$ consist of all paths
$\gamma$ starting at $(0,x_*)$ with
\begin{equation}\label{eq:q-complete-path-length}
\sum_{(t,x,b)\in\gamma}d(b)=n.
\end{equation}
Each $\gamma\in\Gamma_n$ uses exactly $N=nh$ digits.

\begin{lemma}\label{lem:quartic-return-pressure}
We use the notation of
\eqref{eq:q-fair-fourier-samples},
\eqref{eq:q-return-operators} and
\eqref{eq:q-complete-path-length}.
Suppose that the following conditions hold.

\begin{enumerate}
\renewcommand{\labelenumi}{\textup{(\roman{enumi})}}

\item There exists $b_*>0$ such that, for every
$(t,x)\in\Z_{\ge0}\times\mathcal E$,
\[
\exists b\in\mathcal B(t,x):
\quad d(b)=1,\quad w_t(x,b)\ge b_*.
\]
For some $H>0$ and $f\colon\mathcal E\to\R$
with $0<m\le f\le M<\infty$,
\begin{equation}\label{eq:quartic-duration-gate}
\sum_{j=1}^D e^{-Hj}(K_{t,j}f)(x)\ge f(x)
\qquad(t\ge0,\ x\in\mathcal E).
\end{equation}

\item For every $n\ge1$, there exist
$y_\gamma\in[-Y,Y]$, $\gamma\in\Gamma_n$, such that
\begin{equation}\label{eq:quartic-center-separation}
|y_\gamma-y_{\gamma'}|\ge c_{\rm sep}r^{nh}
\qquad(\gamma,\gamma'\in\Gamma_n,\ \gamma\ne\gamma').
\end{equation}

\item For every $n\ge1$,
\begin{equation}\label{eq:quartic-path-binding}
\Pi_{nh}(y_\gamma)\ge
A_0\prod_{(t,x,b)\in\gamma}w_t(x,b)
\qquad(\gamma\in\Gamma_n).
\end{equation}

\end{enumerate}

Here $Y,c_{\rm sep},A_0>0$ are independent of $n$.
Then
\begin{equation}\label{eq:quartic-physical-pressure}
1-D_2(\nu_{\beta,1/2})\ge\frac{H}{h\log\beta}.
\end{equation}
\end{lemma}

\begin{proof}
Using the transitions in \eqref{eq:q-step-transition}, as in
\eqref{eq:q-complete-path-length}, let
$\Gamma_{t,n}(x)$ consist of all paths from $(t,x)$
to time $t+n$.
For each $\gamma\in\Gamma_{t,n}(x)$,
let $x_\gamma$ be its final state.
We put
\begin{equation}\label{eq:quartic-path-sum}
Z_{t,n}(x)=
\sum_{\gamma\in\Gamma_{t,n}(x)}
f(x_\gamma)\prod_{(s,z,b)\in\gamma}w_s(z,b).
\end{equation}
In particular, $\Gamma_{0,n}(x_*)=\Gamma_n$.
For $n=0$, the empty product equals one, so
\[
Z_{t,0}(x)=f(x).
\]
By \eqref{eq:q-return-operators}, summing over
the first step gives
\begin{equation}\label{eq:quartic-path-recursion}
\begin{aligned}
Z_{t,n}(x)
&=\sum_{j=1}^{\min(D,n)}
\sum_{\substack{b\in\mathcal B(t,x)\\d(b)=j}}
w_t(x,b)Z_{t+j,n-j}(x_b)\\
&=\sum_{j=1}^{\min(D,n)}
(K_{t,j}Z_{t+j,n-j})(x),
\qquad n\ge1.
\end{aligned}
\end{equation}

We set
\[
c=\frac{m}{M}\min_{0\le j<D}(b_*e^{-H})^j>0.
\]
By \textup{(i)}, for $0\le n<D$,
\[
Z_{t,n}(x)\ge mb_*^n\ge ce^{Hn}f(x).
\]
For $n\ge D$, assuming the estimate holds at all
smaller lengths, \eqref{eq:quartic-path-recursion}
and \eqref{eq:quartic-duration-gate} give
\[
Z_{t,n}(x)
\ge c\sum_{j=1}^D e^{H(n-j)}(K_{t,j}f)(x)
\ge ce^{Hn}f(x).
\]
Hence, by induction,
\begin{equation}\label{eq:quartic-path-growth}
Z_{t,n}(x)\ge ce^{Hn}f(x)
\qquad(n,t\ge0,\ x\in\mathcal E).
\end{equation}

For $N=nh$ with $n\ge1$, it follows from
\eqref{eq:quartic-path-binding},
\eqref{eq:quartic-path-sum} and
\eqref{eq:quartic-path-growth} that
\begin{equation}\label{eq:quartic-fourier-sum-lower}
\begin{aligned}
\sum_{\gamma\in\Gamma_n}\Pi_N(y_\gamma)
&\ge A_0\sum_{\gamma\in\Gamma_n}
\prod_{(t,x,b)\in\gamma}w_t(x,b)\\
&\ge\frac{A_0}{M}Z_{0,n}(x_*)
\ge\frac{cA_0f(x_*)}{M}e^{Hn}.
\end{aligned}
\end{equation}

We fix $0<a<1-r$ with $aY\le1/2$ and set
\[
\delta_N=ar^N N^{-(d-2)}.
\]
For $u\in\R$, we define
\begin{equation}\label{eq:quartic-smoothed-density}
g_N(u)=\frac1{\delta_N}\sum_{x\in\A_N}
a_{N,1/2}(x)
\mathbf1_{[r^Nx-\delta_N/2,r^Nx+\delta_N/2]}(u).
\end{equation}
By \eqref{eq:growing-separation},
\[
r^N|x-x'|\ge(1-r)r^NN^{-(d-2)}>\delta_N
\qquad(x,x'\in\A_N,\ x\ne x').
\]
Thus the intervals in \eqref{eq:quartic-smoothed-density}
are pairwise disjoint.
By \eqref{eq:collision},
\begin{equation}\label{eq:quartic-smoothed-L2}
\|g_N\|_2^2
=\int_{\R}|g_N(u)|^2\,\mathrm du
=\frac1{\delta_N}\sum_{x\in\A_N}a_{N,1/2}(x)^2
=\frac{Q_N(1/2)}{\delta_N}.
\end{equation}

By \eqref{eq:quartic-smoothed-density},
\begin{equation}\label{eq:quartic-smoothed-fourier}
\begin{aligned}
\widehat g_N(2\pi\beta^Ny)
&=\int_{\R}g_N(u)e^{2\pi i\beta^Nyu}\,\mathrm du\\
&=\E e^{2\pi iyS_N}
\frac{\sin(\pi\delta_N\beta^Ny)}
{\pi\delta_N\beta^Ny},
\qquad y\in\R,
\end{aligned}
\end{equation}
where the quotient at $y=0$ equals one.
For $|y|\le Y$,
\[
\pi\delta_N\beta^N|y|
=\pi aN^{-(d-2)}|y|
\le\frac{\pi}{2}.
\]
Since $\sin v/v\ge2/\pi$ for $|v|\le\pi/2$,
\eqref{eq:q-fair-fourier-samples} and
\eqref{eq:quartic-smoothed-fourier} give
\begin{equation}\label{eq:quartic-smoothed-samples}
|\widehat g_N(2\pi\beta^Ny)|^2
\ge\frac4{\pi^2}\Pi_N(y)
\qquad(|y|\le Y).
\end{equation}

Since
\[
0\le r^NS_N\le\frac{r}{1-r},
\qquad
\operatorname{supp}g_N
\subset\left[-\frac a2,\frac{r}{1-r}+\frac a2\right],
\]
the functions $\widehat g_N$ are entire functions
of uniformly bounded exponential type.
Moreover, $\widehat g_N\in L^2(\R)$
by Plancherel's theorem.
By \eqref{eq:quartic-center-separation},
\[
|2\pi\beta^Ny_\gamma-2\pi\beta^Ny_{\gamma'}|
\ge2\pi c_{\rm sep}
\qquad(\gamma,\gamma'\in\Gamma_n,\ \gamma\ne\gamma').
\]
The Plancherel--P\'olya inequality
\cite[Theorem~1]{OlenkoPogany2009} therefore gives
\[
\sum_{\gamma\in\Gamma_n}
|\widehat g_N(2\pi\beta^Ny_\gamma)|^2
\ll\int_{\R}|\widehat g_N(u)|^2\,\mathrm du
=2\pi\|g_N\|_2^2.
\]
Combining \eqref{eq:quartic-fourier-sum-lower},
\eqref{eq:quartic-smoothed-samples} and
\eqref{eq:quartic-smoothed-L2}, we obtain
\begin{equation}\label{eq:quartic-sampling-L2}
e^{Hn}
\ll\sum_{\gamma\in\Gamma_n}\Pi_N(y_\gamma)
\ll\|g_N\|_2^2
\ll\beta^NN^{d-2}Q_N(1/2).
\end{equation}
All implicit constants are independent of $n$.

Taking $N$th roots in \eqref{eq:quartic-sampling-L2}
and using $N=nh$ and \eqref{eq:pressure-rate}, we obtain
\[
e^{H/h}
\le\beta\lim_{N\to\infty}Q_N(1/2)^{1/N}
=\beta^{1-D_2(\nu_{\beta,1/2})}.
\]
Taking logarithms gives
\eqref{eq:quartic-physical-pressure}.
\end{proof}

\section*{Sums of shifted orbits}

From now on, we use $\beta$, $P$ and $\zeta$ as in
Proposition~\ref{prop:quartic-bases}.

As in \eqref{eq:orbit-cut} and \eqref{eq:geometric-tails},
we consider real sequences $(H_j)_{j\in\Z}$ satisfying
\begin{equation}\label{eq:quartic-packet-data}
\begin{aligned}
H_j&=
\begin{cases}
c\beta^j,&j<0,\\
a_+r^{j-\ell},&j\ge\ell,
\end{cases}\\
c\beta^j&\equiv H_j+\mathbf1_{\{j\ge\ell\}}
\Re(\mathcal A\zeta^j)\pmod1
\qquad(j\in\Z),
\end{aligned}
\end{equation}
where $c,a_+\in\R$, $\mathcal A\in\mathbb C$
and $\ell\in\Z_{\ge1}$.

For $0\le j<\ell$, we may take
\[
H_j=\langle c\beta^j\rangle.
\]

\begin{lemma}\label{lem:signed-orbit-superposition}
\begin{enumerate}
\renewcommand{\labelenumi}{\textup{(\roman{enumi})}}

\item For the data in Lemma~\ref{lem:first-forcing},
\eqref{eq:quartic-packet-data} holds with
\[
c=Y_0,\qquad a_+=H_\ell,\qquad
\mathcal A=2\gamma\zeta^{-\ell}.
\]

\item Let $K\in\Z[X,X^{-1}]$ satisfy
\[
K(X^{-1})=\sigma X^{-m}K(X),
\qquad \sigma\in\{-1,1\},\quad m\in\Z.
\]
For $a\in\Z$ with $\ell=5-m-2a>0$, put
\begin{equation}\label{eq:pv-seed-coefficients}
c=-\frac{\beta^{a-1}K(\beta)}{P'(\beta)},
\qquad
\mathcal A=\frac{2\zeta^{a-1}K(\zeta)}{P'(\zeta)}.
\end{equation}
Then
\begin{equation}\label{eq:pv-seed-reflection}
c\beta^j\equiv
\sigma c\beta^{\ell-1-j}+\Re(\mathcal A\zeta^j)
\pmod1\qquad(j\in\Z).
\end{equation}
In particular, \eqref{eq:quartic-packet-data}
holds with $a_+=\sigma cr$.

\item Suppose that \eqref{eq:quartic-packet-data} holds.
For $L\in\Z_{\ge1}$ and $\epsilon\in\{-1,1\}$,
\eqref{eq:quartic-packet-data} also holds with
\begin{equation}\label{eq:quartic-packet-delay}
\begin{aligned}
\ell_L&=\ell+L,\qquad c_L=c(1+\epsilon r^L),\\
a_{+,L}&=a_+(r^L+\epsilon),\qquad
\mathcal A_L=\mathcal A(1+\epsilon\zeta^{-L}),\\
H_j^{(\epsilon,L)}
&=H_j+\epsilon H_{j-L}
+\mathbf1_{\{\ell\le j<\ell+L\}}\Re(\mathcal A\zeta^j).
\end{aligned}
\end{equation}
Moreover,
\[
a_+=\sigma cr
\quad\Longrightarrow\quad
a_{+,L}=\sigma\epsilon c_Lr.
\]

\item For $1\le i\le M$, let $(H_i(j))_{j\in\Z}$
satisfy \eqref{eq:quartic-packet-data} with parameters
$c_i,a_{+,i},\mathcal A_i,\ell_i$.
For $k_i\in\Z$ and $s_i\in\{-1,1\}$, put
\begin{equation}\label{eq:quartic-packet-shifts}
y=\sum_{i=1}^M s_ic_i r^{k_i},
\qquad
U_j=\sum_{\substack{1\le i\le M\\k_i+\ell_i\le j}}
s_i\mathcal A_i\zeta^{-k_i}.
\end{equation}
Then
\begin{equation}\label{eq:quartic-packet-superposition}
y\beta^j\equiv
\sum_{i=1}^M s_iH_i(j-k_i)+\Re(U_j\zeta^j)
\pmod1\qquad(j\in\Z).
\end{equation}
Moreover,
\begin{equation}\label{eq:quartic-packet-state-increment}
U_j-U_{j-1}
=\sum_{\substack{1\le i\le M\\k_i+\ell_i=j}}
s_i\mathcal A_i\zeta^{-k_i}.
\end{equation}
In particular, if exactly one index $i$ satisfies
$k_i+\ell_i=j$, then, writing $U=U_{j-1}$ and $U'=U_j$,
\begin{equation}\label{eq:quartic-packet-state}
U'=U+s_i\mathcal A_i\zeta^{-k_i}.
\end{equation}
\end{enumerate}
\end{lemma}

\begin{proof}
For \textup{(i)}, by \eqref{eq:orbit-cut} and
\eqref{eq:exact-real-tails},
\[
c\beta^j\equiv Y_j
=H_j+\mathbf1_{\{j\ge\ell\}}
\Re(2\gamma\zeta^{j-\ell})
\pmod1\qquad(j\in\Z).
\]
The two formulas for $H_j$ in
\eqref{eq:quartic-packet-data} follow from
\eqref{eq:orbit-cut} and \eqref{eq:geometric-tails}.

For \textup{(ii)}, write
\[
K(X)=\sum_{u\in\Z}k_uX^u,
\qquad k_{m-u}=\sigma k_u\quad(u\in\Z),
\]
where only finitely many $k_u$ are nonzero.
By \eqref{eq:bounded-reflection} and
\eqref{eq:pv-seed-coefficients},
\begin{equation}\label{eq:pv-seed-congruence}
\sum_{u\in\Z}k_ug_{j+a+u}
\equiv-\frac{\beta^{j+a-1}K(\beta)}{P'(\beta)}
=c\beta^j\pmod1
\qquad(j\in\Z).
\end{equation}
Using $\ell=5-m-2a$ and replacing $u$ by $m-u$,
we obtain
\[
\sum_{u\in\Z}k_ug_{4-j-a-u}
=\sigma\sum_{u\in\Z}k_ug_{\ell-1-j+a+u}.
\]
By \eqref{eq:bounded-unit-solution},
\[
\sum_{u\in\Z}k_uw^g_{j+a+u}
=\Re\left(\frac{2\zeta^{j+a-1}K(\zeta)}{P'(\zeta)}\right)
=\Re(\mathcal A\zeta^j).
\]
It follows from \eqref{eq:bounded-reflection} that
\[
\sum_{u\in\Z}k_ug_{j+a+u}
=\sigma\sum_{u\in\Z}k_ug_{\ell-1-j+a+u}
+\Re(\mathcal A\zeta^j).
\]
Applying \eqref{eq:pv-seed-congruence} at $j$
and $\ell-1-j$ proves \eqref{eq:pv-seed-reflection}.
Since
\[
\sigma c\beta^{\ell-1-j}
=\sigma cr\,r^{j-\ell}\qquad(j\ge\ell),
\]
\eqref{eq:quartic-packet-data} holds with
$a_+=\sigma cr$.

For \textup{(iii)}, by \eqref{eq:quartic-packet-data}
and \eqref{eq:quartic-packet-delay},
\begin{align*}
c_L\beta^j
&=c\beta^j+\epsilon c\beta^{j-L}\equiv H_j+\epsilon H_{j-L}
+\mathbf1_{\{j\ge\ell\}}\Re(\mathcal A\zeta^j)\\
&\qquad
+\epsilon\mathbf1_{\{j\ge\ell+L\}}
\Re(\mathcal A\zeta^{j-L})\\
&=H_j^{(\epsilon,L)}
+\mathbf1_{\{j\ge\ell_L\}}\Re(\mathcal A_L\zeta^j)
\pmod1.
\end{align*}
For $j<0$,
\[
H_j^{(\epsilon,L)}
=c\beta^j+\epsilon c\beta^{j-L}
=c_L\beta^j.
\]
For $j\ge\ell_L$,
\[
H_j^{(\epsilon,L)}
=a_+r^{j-\ell}+\epsilon a_+r^{j-L-\ell}
=a_{+,L}r^{j-\ell_L}.
\]
If $a_+=\sigma cr$, then
\[
a_{+,L}
=\sigma cr(r^L+\epsilon)
=\sigma\epsilon c_Lr.
\]
This proves \textup{(iii)}.

For \textup{(iv)}, by \eqref{eq:quartic-packet-data}
and \eqref{eq:quartic-packet-shifts},
\begin{align*}
y\beta^j
&=\sum_{i=1}^M s_ic_i\beta^{j-k_i}\equiv\sum_{i=1}^M s_iH_i(j-k_i)
+\Re\left(
\zeta^j\sum_{\substack{1\le i\le M\\k_i+\ell_i\le j}}
s_i\mathcal A_i\zeta^{-k_i}
\right)\pmod1\\
&=\sum_{i=1}^M s_iH_i(j-k_i)+\Re(U_j\zeta^j).
\end{align*}
This proves \eqref{eq:quartic-packet-superposition}.
Subtracting the sums defining $U_j$ and $U_{j-1}$
in \eqref{eq:quartic-packet-shifts} gives
\eqref{eq:quartic-packet-state-increment}
and hence \eqref{eq:quartic-packet-state}.
\end{proof}
\section*{The Fourier product along a path}

We use $V$ as in \eqref{eq:V-definition} and write
$q_\zeta=|1-\zeta^2|$. For any $U\in\mathbb C$, $a\in\Z$ and
integer $m\ge1$, the identity in \eqref{eq:midpoint-square-sum} implies
\begin{equation}\label{eq:whole-path-neutral-square}
\left|\sum_{j=a}^{a+m-1}\bigl(\Re(U\zeta^j)\bigr)^2-\frac m2|U|^2\right|
\le |U|^2/q_\zeta .
\end{equation}

In both applications, the step $b=0$ lasts one block and leaves
the state unchanged. For a path of $N=nh$ digits, let
\[
I_i=\{k_i,\ldots,e_i-1\},
\qquad e_i=k_i+\ell_i,\qquad 1\le i\le M,
\]
be the intervals corresponding to the steps $b\ne0$,
in increasing order of $k_i$. We use the point $y$ and the states $U_j$ of
Lemma~\ref{lem:signed-orbit-superposition}\textup{(iv)}.
The initial state is zero. Write $U_i^-=U_{k_i}$, $U_i^+=U_{e_i}$ and
$X_i(j)=s_iH_i(j-k_i)$. Assume that $|U_j|\le R$,
$k_{i+1}-e_i\ge G\ge1$ for $1\le i<M$, and
\begin{equation}\label{eq:pv-real-tails}
|X_i(j)|\le h_*
\begin{cases}
r^{k_i-j},&j<k_i,\\
r^{j-e_i+1},&j\ge e_i .
\end{cases}
\end{equation}
For $r\le q<1$, put $C_q=2q^2/(1-q^2)$ and suppose
$q(G+1+C_q)\le G+C_q$. We use the bounds
\begin{equation}\label{eq:pv-tail-constants}
\begin{aligned}
\varepsilon&\ge\frac{2h_*q^G}{1-q^G},&
E_*&=\frac{2h_*q}{1-q^G},&
T_*&=\frac{2h_*r}{1-r},\\
J_*&=h_*^2q\sum_{m=1}^\infty(mG+C_q)q^{mG}.
\end{aligned}
\end{equation}
Suppose $R+E_*<1/2$, $V(x)\le\kappa x^2$ for $|x|\le R$, and
$V''(x)/2\le C_{\rm out}$ for $|x|\le R+E_*$. Write
\begin{equation}\label{eq:pv-exterior-costs}
C_*=\frac{\kappa R^2}{q_\zeta},\qquad
D_{\rm core}=C_{\rm out}(2R+E_*)T_*,\qquad
D_{\rm iso}=2C_{\rm out}(RT_*+J_*).
\end{equation}

For $j\in I_i$, suppose the interval of radius $R+\varepsilon$ about
$X_i(j)$ lies in $(-1/2,1/2)$ and $V''/2\le C_{i,j}$ there.
Put $Q_i=\sum_{j\in I_i}C_{i,j}$, and choose $W_i,G_i$ so that, for $U\in\mathbb C$,
\[
\sum_{j\in I_i}|V'(X_i(j))|\le W_i,\qquad
\sum_{j\in I_i}C_{i,j}\bigl(\Re(U\zeta^j)\bigr)^2\le G_i|U|^2 .
\]
We may always take $G_i=Q_i$. For piecewise constant $C_{i,j}$,
we also use \eqref{eq:whole-path-neutral-square}. Put
\begin{equation}\label{eq:pv-core-variation}
\begin{aligned}
B_i&=\sum_{j\in I_i}V'(X_i(j))\zeta^j,\\
\mathcal D_i(U)&=\Re(UB_i)+W_i\varepsilon+G_i|U|^2
+Q_i(2\varepsilon|U|+\varepsilon^2).
\end{aligned}
\end{equation}
If the step containing $I_i$ starts at digit $ht_i$ and lasts $d_i$ blocks,
write $\tau_i=e_i-ht_i$ and set
\begin{equation}\label{eq:pv-exit-loss}
\mathcal N_i=\frac\kappa2
\left(\tau_i|U_i^-|^2+(hd_i-\tau_i)|U_i^+|^2\right).
\end{equation}

\begin{lemma}\label{lem:whole-path-fourier-loss}
For a path $\gamma$ as above, let
\[
E_i^{\rm core}\ge\sum_{j\in I_i}V(X_i(j)),
\qquad
E_i^{\rm iso}\ge\sum_{j\in\Z}V(X_i(j))
\qquad(1\le i\le M).
\]
We set
\[
w_t(U,b)=e^{-\mathcal L_b},
\qquad \mathcal L_0=\frac{\kappa h}{2}|U|^2.
\]
For the steps containing $I_i$, we take
$\mathcal L_b=\mathcal L_i^{\rm core}$ for all $i$
or $\mathcal L_b=\mathcal L_i^{\rm iso}$ for all $i$, where
\begin{align}
\mathcal L_i^{\rm core}
&=E_i^{\rm core}+\mathcal D_i(U_i^-)
+D_{\rm core}+C_*+\mathcal N_i,
\label{eq:whole-path-core-loss}\\
\mathcal L_i^{\rm iso}
&=E_i^{\rm iso}+\mathcal D_i(U_i^-)
+D_{\rm iso}+C_*+\mathcal N_i
\notag\\
&\qquad-\kappa\left(\frac{\ell_i}{2}-\frac1{q_\zeta}\right)
|U_i^-|^2.
\label{eq:whole-path-isolated-loss}
\end{align}
Then
\begin{equation}\label{eq:quartic-whole-path-weights}
\Pi_N(y)\ge e^{-C_*}
\prod_{(t,U,b)\in\gamma}w_t(U,b).
\end{equation}
\end{lemma}

\begin{proof}
We put
\[
O=\{0,\ldots,N-1\}\setminus\bigcup_{i=1}^M I_i,
\qquad b_j=\Re(U_j\zeta^j),
\qquad
\eta_j=\sum_{\substack{1\le i\le M\\j\notin I_i}}X_i(j).
\]
By \eqref{eq:q-fair-fourier-samples},
\eqref{eq:V-definition} and
\eqref{eq:quartic-packet-superposition},
\begin{equation}\label{eq:quartic-packet-fourier}
-\log\Pi_N(y)
=\sum_{i=1}^M\sum_{j\in I_i}V(X_i(j)+b_j+\eta_j)
+\sum_{j\in O}V(b_j+\eta_j).
\end{equation}
By \eqref{eq:pv-real-tails}, the separation
$k_{i+1}-e_i\ge G$ and \eqref{eq:pv-tail-constants},
\begin{equation}\label{eq:whole-path-tail-bounds}
\begin{aligned}
|\eta_j|&\le\varepsilon
&&(j\in I_i,\ 1\le i\le M),\\
\sum_{i=1}^M|X_i(j)|&\le E_*
&&(j\in O),\\
\sum_{j\in O}\sum_{i=1}^M|X_i(j)|&\le MT_*.
\end{aligned}
\end{equation}

Since $U_j=U_i^-$ for $j\in I_i$,
Taylor's formula and \eqref{eq:pv-core-variation} give
\begin{equation}\label{eq:whole-path-local-core}
\begin{aligned}
&\sum_{j\in I_i}
\bigl(V(X_i(j)+b_j+\eta_j)-V(X_i(j))\bigr)\\
&\quad\le\sum_{j\in I_i}
\bigl[V'(X_i(j))(b_j+\eta_j)
+C_{i,j}(b_j+\eta_j)^2\bigr]\\
&\quad\le\mathcal D_i(U_i^-).
\end{aligned}
\end{equation}
For $j\in O$, since $V'(0)=0$,
\[
V(b_j+\eta_j)
\le\kappa b_j^2+C_{\rm out}(2R+E_*)|\eta_j|.
\]
By \eqref{eq:whole-path-tail-bounds} and
\eqref{eq:pv-exterior-costs},
\begin{equation}\label{eq:whole-path-exterior-core}
\sum_{j\in O}V(b_j+\eta_j)
\le\kappa\sum_{j\in O}b_j^2+MD_{\rm core}.
\end{equation}

For $1\le i<i'\le M$, put $l=k_{i'}-e_i$.
By \eqref{eq:pv-real-tails}, summing over
$j<k_i$, $e_i\le j<k_{i'}$ and $j\ge e_{i'}$ gives
\begin{equation}\label{eq:whole-path-tail-product}
\begin{aligned}
\sum_{j\in O}|X_i(j)X_{i'}(j)|
&\le h_*^2r^{l+1}
\left(l+\frac{r^{\ell_i+1}+r^{\ell_{i'}+1}}{1-r^2}\right)\\
&\le h_*^2q^{l+1}(l+C_q).
\end{aligned}
\end{equation}
Since $l\ge(i'-i)G$ and $(l+C_q)q^l$ is nonincreasing
for integers $l\ge G$, \eqref{eq:whole-path-tail-product}
and \eqref{eq:pv-tail-constants} give
\begin{equation}\label{eq:whole-path-tail-cross}
\sum_{1\le i<i'\le M}\sum_{j\in O}|X_i(j)X_{i'}(j)|
\le Mh_*^2q\sum_{m=1}^\infty(mG+C_q)q^{mG}
=MJ_*.
\end{equation}

For $|x|+|y|\le R+E_*$,
\begin{equation}\label{eq:whole-path-V-interaction}
|V(x+y)-V(x)-V(y)|
=\left|\int_0^x\int_0^y V''(u+v)\,\mathrm dv\,\mathrm du\right|
\le2C_{\rm out}|xy|.
\end{equation}
For $j\in O$, we have $\eta_j=\sum_{i=1}^M X_i(j)$.
Applying \eqref{eq:whole-path-V-interaction} successively
and using \eqref{eq:whole-path-tail-bounds},
\eqref{eq:whole-path-tail-cross} and
\eqref{eq:pv-exterior-costs}, we obtain
\begin{equation}\label{eq:whole-path-exterior-iso}
\begin{aligned}
\sum_{j\in O}V(b_j+\eta_j)
&\le\kappa\sum_{j\in O}b_j^2
+\sum_{i=1}^M\sum_{j\in\Z\setminus I_i}V(X_i(j))\\
&\qquad+2MC_{\rm out}(RT_*+J_*)\\
&=\kappa\sum_{j\in O}b_j^2
+\sum_{i=1}^M\sum_{j\in\Z\setminus I_i}V(X_i(j))
+MD_{\rm iso}.
\end{aligned}
\end{equation}

By Lemma~\ref{lem:signed-orbit-superposition}\textup{(iv)},
$U_j$ is constant on at most $M+1$ intervals.
By \eqref{eq:whole-path-neutral-square} and
\eqref{eq:pv-exit-loss},
\begin{equation}\label{eq:whole-path-total-quadratic}
\begin{aligned}
\kappa\sum_{j=0}^{N-1}b_j^2
&\le\frac\kappa2\sum_{j=0}^{N-1}|U_j|^2+(M+1)C_*\\
&=C_*+
\sum_{\substack{(t,U,b)\in\gamma\\b=0}}\mathcal L_0
+\sum_{i=1}^M(\mathcal N_i+C_*).
\end{aligned}
\end{equation}
Moreover, by \eqref{eq:whole-path-neutral-square},
\begin{equation}\label{eq:whole-path-core-square}
\sum_{j\in I_i}b_j^2
\ge\left(\frac{\ell_i}{2}-\frac1{q_\zeta}\right)|U_i^-|^2
\qquad(1\le i\le M).
\end{equation}

For \eqref{eq:whole-path-core-loss}, we combine
\eqref{eq:quartic-packet-fourier},
\eqref{eq:whole-path-local-core},
\eqref{eq:whole-path-exterior-core} and
\eqref{eq:whole-path-total-quadratic} to obtain
\[
-\log\Pi_N(y)\le C_*+
\sum_{\substack{(t,U,b)\in\gamma\\b=0}}\mathcal L_0
+\sum_{i=1}^M\mathcal L_i^{\rm core}.
\]
For \eqref{eq:whole-path-isolated-loss}, we use
\eqref{eq:whole-path-exterior-iso} instead of
\eqref{eq:whole-path-exterior-core} and subtract
the lower bounds in \eqref{eq:whole-path-core-square}.
Then
\[
-\log\Pi_N(y)\le C_*+
\sum_{\substack{(t,U,b)\in\gamma\\b=0}}\mathcal L_0
+\sum_{i=1}^M\mathcal L_i^{\rm iso}.
\]
In either case,
\[
-\log\Pi_N(y)\le C_*+
\sum_{(t,U,b)\in\gamma}\mathcal L_b.
\]
Exponentiating proves \eqref{eq:quartic-whole-path-weights}.
\end{proof}

\section*{Separation of the sampling points}

Let $\mathcal S$ be finite. For each $s\in\mathcal S$,
we take data satisfying \eqref{eq:quartic-packet-data}
with $c_s>0$ and length $\ell_s$.
We fix $B\in\Z_{\ge0}$.

At each $(t,x)$, the elements of
$\mathcal B(t,x)\setminus\{0\}$ are tuples
\[
b=(s_b,L_b,v_b,\epsilon_{0,b},\epsilon_{1,b}),
\]
where
\[
s_b\in\mathcal S,\qquad
L_b\in\Z,\quad L_b>\ell_{s_b},\qquad
v_b\in\{0,\ldots,h-1\},\qquad
\epsilon_{0,b},\epsilon_{1,b}\in\{-1,1\}.
\]
By \eqref{eq:quartic-packet-delay}, we take
\[
k_b=ht+B+v_b,\qquad
[k_b,k_b+\ell_{s_b}+L_b)\cap\Z
\]
as the starting position and the corresponding interval,
respectively. We set $d(b)=d_{s_b}(L_b)$, where
\begin{equation}\label{eq:quartic-packet-duration}
d_s(L)=\left\lceil\frac{2B+L+\ell_s+h-1}{h}\right\rceil.
\end{equation}
For $\gamma\in\Gamma_n$, by
Lemma~\ref{lem:signed-orbit-superposition}\textup{(iii)--(iv)},
we put
\begin{equation}\label{eq:quartic-pulse-center}
y_\gamma=
\sum_{\substack{(t,x,b)\in\gamma\\b\ne0}}
\epsilon_{0,b}c_{s_b}
(r^{k_b}+\epsilon_{1,b}r^{k_b+L_b}).
\end{equation}

\begin{lemma}\label{lem:sparse-frequency-separation}
Suppose that for some integer $g\ge1$,
\[
L_b\ge g,\qquad 2B+\ell_{s_b}\ge g
\qquad(b\ne0).
\]
Let $r\le q<1$, $0<a\le A$ and $c_*,\delta_*>0$
satisfy
\[
ac_*\le c_s\le Ac_*\quad(s\in\mathcal S),
\qquad a-Aq^2>\delta_*,
\qquad \tau_*:=\frac{2Aq^g}{1-q^g}<\delta_*.
\]
Assume that
\begin{equation}\label{eq:quartic-leading-comparisons}
|c_s-\epsilon r^u c_{s'}|>\delta_*c_*
\end{equation}
for $s,s'\in\mathcal S$, $\epsilon\in\{-1,1\}$
and $u\in\{0,1\}$, except when
$s=s'$, $\epsilon=1$ and $u=0$.

Then
\[
k_{i+1}-e_i\ge2B\qquad(1\le i<M).
\]
For every $n\ge1$ and distinct $\gamma,\gamma'\in\Gamma_n$,
\begin{equation}\label{eq:quartic-pulse-separation}
|y_\gamma-y_{\gamma'}|
\ge c_*(\delta_*-\tau_*)r^{nh-1}.
\end{equation}
Moreover, for every $\gamma\in\Gamma_n$,
\begin{equation}\label{eq:quartic-center-bound}
|y_\gamma|\le\frac{\max_{s\in\mathcal S}c_s}{1-r^g}.
\end{equation}
\end{lemma}

\begin{proof}
By \eqref{eq:quartic-packet-duration},
\[
h(t+d(b))-(k_b+L_b+\ell_{s_b})
\ge B+h-1-v_b\ge B.
\]
Since $k_b\ge ht+B$, we have $k_{i+1}-e_i\ge2B$.
Together with $L_b\ge g$ and $2B+\ell_{s_b}\ge g$,
this gives separation by at least $g$ between
successive exponents in \eqref{eq:quartic-pulse-center}.
Hence
\[
|y_\gamma|\le\max_{s\in\mathcal S}c_s
\sum_{m=0}^\infty r^{mg}
=\frac{\max_{s\in\mathcal S}c_s}{1-r^g},
\]
proving \eqref{eq:quartic-center-bound}.

The terms in \eqref{eq:quartic-pulse-center}, ordered
by their exponents and grouped into successive pairs,
determine all nonzero steps.
Indeed, the absolute coefficient determines $s_b$
by \eqref{eq:quartic-leading-comparisons};
each pair determines $L_b,\epsilon_{0,b},\epsilon_{1,b}$,
and
\[
t=\left\lfloor\frac{k_b-B}{h}\right\rfloor,
\qquad v_b=k_b-B-ht.
\]
By \eqref{eq:quartic-packet-duration} and
\eqref{eq:q-complete-path-length},
these steps determine $\gamma$.

For distinct $\gamma,\gamma'\in\Gamma_n$,
we cancel their common initial terms and let $k$
be the smallest remaining exponent.
If both sums are nonempty, their first terms are
$\epsilon c_s r^k$ and $\epsilon'c_{s'}r^{k+u}$
with $u\in\Z_{\ge0}$.
For $u=0,1$, we use \eqref{eq:quartic-leading-comparisons};
for $u\ge2$, we have
\[
|\epsilon c_s-\epsilon'c_{s'}r^u|
\ge(a-Aq^2)c_*>\delta_*c_*.
\]
If one sum is empty, we use $a>\delta_*$.
Thus the absolute difference of the first terms
is at least $\delta_*c_*r^k$.

By the separation of successive exponents and
$0\le k\le nh-1$, we obtain
\[
\begin{aligned}
|y_\gamma-y_{\gamma'}|
&\ge c_*r^k
\left(\delta_*-2A\sum_{m=1}^\infty q^{mg}\right)\\
&=c_*(\delta_*-\tau_*)r^k\\
&\ge c_*(\delta_*-\tau_*)r^{nh-1}.
\end{aligned}
\]
This proves \eqref{eq:quartic-pulse-separation}.
\end{proof}

\section*{Returns for the first base}

\begin{lemma}\label{prop:first-quartic-return}
For $\beta=\beta_1$, the hypotheses of
Lemma~\ref{lem:quartic-return-pressure} hold with
\begin{equation}\label{eq:pv-first-pressure}
h=2491,\qquad H=\log z,\qquad z=\frac{100030443813}{10^{11}}.
\end{equation}
\end{lemma}

\begin{proof}
We apply Lemma~\ref{lem:signed-orbit-superposition}\textup{(ii)}
with $a=-8$ and
\begin{equation}\label{eq:pv-first-seed}
\begin{gathered}
K(X)=(1-X)(1+X+X^{-1})^2,\\
c_0=-\frac{r^9K(\beta)}{P_1'(\beta)},
\qquad \mathcal A_0=\frac{2\zeta^{-9}K(\zeta)}{P_1'(\zeta)}.
\end{gathered}
\end{equation}
Since $K(X^{-1})=-X^{-1}K(X)$, we have $\ell=20$.
In \eqref{eq:quartic-packet-delay}, we take
\[
L=62m,\qquad \epsilon_L=(-1)^{m+1}\qquad(1\le m\le8),
\]
and use the corresponding coefficients $c_L,\mathcal A_L$ with
\[
\ell_L=L+20,\qquad
H_L(j)=\langle c_L\beta^j\rangle\qquad(0\le j<\ell_L).
\]
By \eqref{eq:quartic-traces},
$0<c_L<c_{\rm tail}:=4172213/500000000$.

We take $B=100$, $R=18/50000$ and
$\mathcal E=\{U\in\mathbb C:|U|<R\}$.
For $v\in\{0,\ldots,h-1\}$ and $s\in\{-1,1\}$,
we allow the steps satisfying
\begin{equation}\label{eq:pv-first-branches}
k=ht+B+v,\qquad \tau=B+v+\ell_L,\qquad
U'=U+s\mathcal A_L\zeta^{-k},\qquad |U'|<R.
\end{equation}
By \eqref{eq:quartic-packet-duration}, these steps have
duration two. We start at zero and allow $b=0$
at every state.
Lemma~\ref{lem:sparse-frequency-separation}, with
\[
c_*=c_0,\qquad a=A=1,\qquad q=3/5,\qquad
g=62,\qquad \delta_*=3/8,
\]
gives \eqref{eq:quartic-center-separation}.

We put
\[
\mathcal B_L=\sum_{j=0}^{\ell_L-1}V'(H_L(j))\zeta^j,
\qquad \delta_L=|\mathcal A_L|,
\qquad C_L+iS_L=\frac{\mathcal A_L\mathcal B_L}{\delta_L}.
\]
The entries $E,W,D,\mathrm{CC},\mathrm{SS}$ in
\path{verification/return_p1_packets.py}, divided respectively
by $10^{12},10^9,10^{24},10^{15},10^{15}$, give
$E_L,W_L,\delta_L^+,C_L^+,S_L^+$ satisfying
\begin{equation}\label{eq:first-quartic-caps}
\begin{gathered}
\max_{0\le j<\ell_L}|H_L(j)|\le19/50,\qquad
\sum_{j=0}^{\ell_L-1}V(H_L(j))\le E_L,\qquad
\sum_{j=0}^{\ell_L-1}|V'(H_L(j))|\le W_L,\\
0<(1-10^{-12})\delta_L^+\le\delta_L\le\delta_L^+,
\qquad 0\le C_L\le C_L^+,\qquad |S_L|\le S_L^+.
\end{gathered}
\end{equation}
The program determines the nearest integers to
$c_L\beta^j$ uniquely for all $2392$ coordinates
by interval computations and verifies
\eqref{eq:first-quartic-caps} after reduction modulo one.

In \eqref{eq:pv-tail-constants}, we take $G=200$,
$h_*=c_{\rm tail}$ and $\varepsilon=10^{-40}$.
Then $E_*\le1.21c_{\rm tail}$ and $T_*\le3c_{\rm tail}$.
Since $V''(x)/2=\pi^2\sec^2(\pi x)$, we have
\[
V''(x)/2<100\quad(|x|\le19/50+R+\varepsilon),
\qquad V''(x)/2<99/10\quad(|x|\le R+E_*).
\]
We take $\kappa=99/10$, $C_{\rm out}=10$ and
$\lambda=\kappa/2$.
By \eqref{eq:quartic-conjugate-bounds},
\eqref{eq:pv-exterior-costs}, \eqref{eq:pv-core-variation}
and \eqref{eq:whole-path-core-loss},
we may take $w_t(U,b)=e^{-\mathcal L}$ for $b\ne0$, where
\begin{equation}\label{eq:first-quartic-branch-loss}
\begin{aligned}
\mathcal L
&=E_L+W_L\varepsilon+\Re(s\zeta^kU\mathcal B_L)
+100\ell_L(|U|+\varepsilon)^2\\
&\qquad+30c_{\rm tail}(2R+1.21c_{\rm tail})+10R^2
+\lambda\{\tau|U|^2+(2h-\tau)|U'|^2\}.
\end{aligned}
\end{equation}
Here $B_i=s\zeta^k\mathcal B_L$ by oddness of $V'$.
With $w_t(U,0)=e^{-\lambda h|U|^2}$,
\eqref{eq:quartic-whole-path-weights} gives
\eqref{eq:quartic-path-binding} with $A_0=e^{-10R^2}$.

To verify \eqref{eq:quartic-duration-gate}, fix $t,U,L$.
Let $\alpha$ be the angle from $U$ to $U'-U$,
divided by $2\pi$, with any reference direction at $U=0$.
We put
\[
Q=2h,\qquad \vartheta=\frac{\arg\zeta}{2\pi},
\qquad \eta=\frac{h-1}{48000000},
\qquad \omega=\pi(1/Q+2\eta).
\]
By \eqref{eq:quartic-traces},
$|\vartheta-1808/Q|<1/48000000$.
Writing $\alpha_0$ for the angle at $v=0$, $s=1$,
we have $\alpha\equiv\alpha_0-v\vartheta+\sigma/2\pmod1$
for $s=(-1)^\sigma$, $\sigma\in\{0,1\}$.
Since $\gcd(1808,h)=1$ and $h$ is odd, the indices
\begin{equation}\label{eq:pv-first-angle-grid}
j\equiv\lfloor Q\alpha_0\rfloor-1808v+\sigma h
\pmod Q,\qquad 0\le j<Q,
\end{equation}
run through all residues, with
\[
\alpha\in[j/Q-\eta,(j+1)/Q+\eta]\pmod1.
\]
The linear term in \eqref{eq:first-quartic-branch-loss} is
\[
\Re(s\zeta^kU\mathcal B_L)
=|U|\{C_L\cos(2\pi\alpha)+S_L\sin(2\pi\alpha)\}.
\]
For the pair $j,Q-1-j$ in the grid \eqref{eq:pv-first-angle-grid},
the sines differ from
$\pm\sin(2\pi(j+1/2)/Q)$ by at most $\omega$.
Thus, by \eqref{eq:first-quartic-caps},
the mean of the two linear terms is at most
\begin{equation}\label{eq:pv-first-pair}
|U|\min\{W_L,C_L^++\omega S_L^+\}.
\end{equation}

We group the pairs $0\le j<h$ by $g=\lfloor j/7\rfloor$.
For $0\le g\le355$, there are $m_g=\min\{7,h-7g\}$ pairs,
and both cosines are bounded above by $u_g$, where
\[
u_0=1,\qquad
u_g=\cos(2\pi(7g/Q-\eta))\qquad(1\le g\le355).
\]
Put $D_0=10^{-4}$, $J=900(R/D_0)^2=11664$,
$x=|U|/D_0$, and
\begin{equation}\label{eq:pv-first-vector}
f(U)=v_i\quad\text{if }i=\lfloor900x^2\rfloor,
\qquad v_0\ge\cdots\ge v_{J-1}>0.
\end{equation}
Let $d_+=\delta_L^+/D_0$ and $d_-=(1-10^{-12})d_+$.
By \eqref{eq:pv-first-branches}
and \eqref{eq:first-quartic-caps},
\begin{equation}\label{eq:pv-first-radius}
|U'|^2/D_0^2\le x^2+d_+^2+2x\max\{u_gd_+,u_gd_-\}.
\end{equation}
By convexity, the maximum of the right-hand side over
$x\in[\sqrt{i/900},\sqrt{(i+1)/900}]$
is attained at an endpoint.
Let $B_{L,g,i}$ be an upper bound on this maximum and put
$j=\lfloor900B_{L,g,i}\rfloor$.
We retain the pairs with $j<J$, for which both new
states belong to $\mathcal E$ and satisfy $f(U')\ge v_j$.

Put $p_i=D_0^2(i+1)/900$ and take $a_i^+\ge\sqrt{p_i}$.
By \eqref{eq:first-quartic-branch-loss} and
\eqref{eq:pv-first-pair}, the mean of the two exponents
is at most $C_{L,i}+D_{L,i,j}$, where
\begin{equation}\label{eq:pv-first-cost}
\begin{aligned}
C_{L,i}
&=E_L+W_L\varepsilon+
a_i^+\min\{W_L,C_L^++\omega S_L^+\}
+100\ell_L(a_i^++\varepsilon)^2\\
&\qquad+30c_{\rm tail}(2R+1.21c_{\rm tail})+10R^2,\\
D_{L,i,j}
&=\lambda\max_{\tau\in\{B+\ell_L,B+\ell_L+h-1\}}
\{\tau p_i+(2h-\tau)p_j\}.
\end{aligned}
\end{equation}
By the arithmetic--geometric mean inequality, with
$L=62m$ and $j=\lfloor900B_{L,g,i}\rfloor$, we obtain
\begin{equation}\label{eq:first-quartic-row}
\begin{aligned}
&\frac{z^{-1}(K_{t,1}f)(U)+z^{-2}(K_{t,2}f)(U)}{v_i}\\
&\qquad\ge\frac{e^{-\lambda hp_i}}z+
\sum_{\substack{1\le m\le8,\ 0\le g\le355\\j<J}}
\frac{2m_gv_j}{z^2v_i}e^{-C_{L,i}-D_{L,i,j}}.
\end{aligned}
\end{equation}

In \eqref{eq:pv-first-vector}, we take the integers in
\path{data/return_p1_witness_300.txt}.
The bounds in \eqref{eq:pv-first-radius} are rounded
outwards. For the endpoint $\tau$ attaining the maximum
in \eqref{eq:pv-first-cost},
\[
z^{-2}e^{-C_{L,i}-\lambda\tau p_i},
\qquad e^{-\lambda(2h-\tau)p_j}
\]
are rounded down on $2^{-90}\Z$ and $2^{-60}\Z$,
respectively. Their product and $z^{-1}e^{-\lambda hp_i}$
are rounded down on $2^{-76}\Z$ before summation in
\eqref{eq:first-quartic-row}.
After multiplication by $2^{76}v_i$, the resulting
integer sum exceeds $2^{76}v_i$ for every $0\le i<J$,
as verified by
\path{verification/return_p1_radial_second.cpp}.
Thus \eqref{eq:quartic-duration-gate} holds uniformly
in $t,U$. Finally,
\[
w_t(U,0)\ge e^{-\lambda hR^2}>0,
\qquad 0<v_{J-1}\le f\le v_0<\infty.
\]
\end{proof}
\section*{Returns for the second base}

For $\beta=\beta_2$, we put
\begin{equation}\label{eq:pv-second-parameters}
h=256,\quad B=100,\quad D_0=\frac1{40000},\quad R=12D_0,
\quad H=\frac{122415692109}{10^{17}}.
\end{equation}
We take $\mathcal E=\{U\in\mathbb C:|U|\le R\}$
with initial state $U=0$.
The program \nolinkurl{verification/returns.py}
uses the files in \nolinkurl{data/}
for the computations at $\beta_2$.

We apply Lemma~\ref{lem:signed-orbit-superposition}\textup{(ii)}
with the following polynomials.
Putting $t=X+X^{-1}$, we set
\begin{equation}\label{eq:pv-second-seeds}
K_N=(1-X)(5+12t),\qquad K_A=-(4698+11342t).
\end{equation}
We write $e$ for the initial length $\ell$
in \eqref{eq:quartic-packet-data}.
For $K_N$ and $K_A$, respectively, we take
\[
(a,e)=(-9,22),\qquad (-20,45).
\]
For the polynomials in the table below,
Lemma~\ref{lem:signed-orbit-superposition}\textup{(ii)}
gives $a=(5-m-e)/2$, with $K(X^{-1})=\sigma X^{-m}K(X)$.
We put
\[
E_+=-(p+qt),\qquad E_-=-(X-X^{-1})(p+qt),
\]
\[
O_+=-(1+X)(p+qt),\qquad O_-=(1-X)(p+qt).
\]
\begin{center}\small
\begin{tabular}{@{}ccrrr@{\qquad}ccrrr@{}}
\toprule
& $K$ & $p$ & $q$ & $e$ & & $K$ & $p$ & $q$ & $e$\\
\midrule
C45 & $E_+$ &4179&10089&45 & n42 & $O_-$ &2600&6277&42\\
a55 & $E_-$ &76026&183543&55 & c27 & $E_+$ &14&34&27\\
j46 & $O_+$ &1632&3940&46 & n28 & $O_-$ &31&75&28\\
c41 & $E_+$ &1323&3194&41 & H & $O_+$ &244&589&40\\
c63 & $E_+$ &1399551&3378815&63 & d21 & $E_+$ &2&5&21\\
a29 & $E_-$ &22&53&29 & f33 & $E_+$ &56&135&33\\
n34 & $O_-$ &198&478&34 & B & \multicolumn{3}{l}{$(1-X^{-4})K_A$}&49\\
n30 & $O_-$ &63&152&30 & j26 & \multicolumn{3}{l}{$-(1+X^5)(1+3t)$}&26\\
\bottomrule
\end{tabular}
\end{center}

For $g\in\Z_{\ge34}$ and $\epsilon\in\{-1,1\}$,
we take
\[
L=e+g,\qquad \ell=L+e
\]
in \eqref{eq:quartic-packet-delay}.
By \eqref{eq:quartic-packet-duration}, for
$u\in\{0,\ldots,255\}$,
\begin{equation}\label{eq:pv-second-time}
d=\left\lfloor\frac{\ell+710}{256}\right\rfloor,\qquad
\tau=\ell+100+u,\qquad 100\le256d-\tau\le610.
\end{equation}
For each $(K,L,\epsilon)$ specified below,
we allow all $u$ and signs satisfying
$U'\in\mathcal E$ in \eqref{eq:quartic-packet-state}.
We also allow $b=0$ at every state.

For C45, a55, j46, c41 and c63, respectively, we take
\[
K_0=1024,\ 16384,\ 256,\ 256,\ 128,\qquad M=20872.
\]
For $34\le g<34+MK_0$, we group the delays according to
\[
\frac{\arg(\epsilon\zeta^L)}{2\pi}
\in[j/1024,(j+1)/1024)\pmod1
\qquad(0\le j<1024).
\]
For each sign, every $M$ consecutive delays give at least
$20$ points in each interval.
By \eqref{eq:quartic-traces},
\[
\vartheta:=\arg\zeta/(2\pi)=5911/M+\xi,\qquad
0<\xi<\xi_*:=7/(6\cdot10^9)<1/(M(M-1)).
\]
Since $5911^{-1}\equiv18199\pmod M$, the fractional parts of
$j\vartheta$, $0\le j<M$, in increasing order are
\[
\frac jM+n_j\xi,\qquad n_j=18199j\bmod M,\quad 0\le j<M .
\]
With indices read modulo $M$, we have $n_{j+20}-n_j\le n_{20}$.
Thus any $20$ successive gaps have total length at most
$20/M+n_{20}\xi_*<1/1024$. The same holds after any rotation.
We select $20$ delays for each sign in each retained
interval and block in \texttt{packet-bounds.tsv},
generated by \nolinkurl{verification/return_direct_generate.py}.
Since each interval lies in one quadrant, its endpoints
bound both coordinates of $\epsilon\zeta^L$.

For the other thirteen polynomials, we use the distinct pairs
$(L,\epsilon)$ in the same table.
We also include the $600$ triples in \texttt{selected\_metadata}
in \nolinkurl{data/return_annular_selected_input_accepted.json},
without repetition.
The names \texttt{new22}, \texttt{old45} and \texttt{half40}
refer to $K_N$, $K_A$ and H, respectively.

We use $c,H_j,\mathcal A$ as in
\eqref{eq:quartic-packet-data}, with
\[
H_j=\langle c\beta^j\rangle\qquad(0\le j<e).
\]
The interval computations in
\nolinkurl{verification/return_p2_seed_scalar.py}
verify the hypotheses of Lemma~\ref{lem:sparse-frequency-separation}
with $g=34$ and
\[
(q,c_*,a,A,\delta_*)=(3/5,37/5000,53/100,51/50,10^{-7}).
\]
They also give $c(1+r^{34})<h_*=7514691/10^9$ and
\[
|H_j-\sigma H_{e-1-j}-\Re(\mathcal A\zeta^j)|<1
\qquad(0\le j<e).
\]
Since the expression inside the absolute value is an integer
by \eqref{eq:pv-seed-reflection},
\begin{equation}\label{eq:pv-initial-reflection}
H_j-\sigma H_{e-1-j}=\Re(\mathcal A\zeta^j)
\qquad(0\le j<e).
\end{equation}
By Lemma~\ref{lem:sparse-frequency-separation}, any two
consecutive intervals corresponding to nonzero steps
along a path satisfy
\[
k_{i+1}-e_i\ge2B=200.
\]
In Lemma~\ref{lem:whole-path-fourier-loss}, we take
\[
G=200,\qquad \varepsilon=10^{-40},\qquad
\kappa=9873/1000,\qquad C_{\rm out}=10.
\]
By \eqref{eq:quartic-conjugate-bounds} and
\eqref{eq:pv-tail-constants},
\[
q_\zeta>1,\qquad R+E_*<1/100,\qquad
20J_*<\varepsilon,\qquad T_*<3h_*.
\]
Moreover,
\[
\frac{2h_*q^G}{1-q^G}<\varepsilon,\qquad
\frac{V''(R)}2<\kappa,\qquad
\frac{V''(1/100)}2<10.
\]
By \eqref{eq:pv-exterior-costs},
\[
D_{\rm iso}=2C_{\rm out}(RT_*+J_*)
\le60Rh_*+\varepsilon.
\]

For \eqref{eq:whole-path-isolated-loss}, put
\[
A=\mathcal A/2,\quad \Delta=2|A|,\quad
z=\epsilon\zeta^L,\quad p=1+z,\quad
\delta=2|Ap|=|\mathcal A_L|,\quad b_g=cr^{g+1}.
\]
We retain only entries with $\delta\le\min(2\Delta,24D_0)$.
Write $P_j=H_j^{(\epsilon,L)}$ for $0\le j<\ell$. By
\eqref{eq:quartic-packet-delay} and \eqref{eq:pv-initial-reflection},
for $0\le j<e$ and $1\le k\le g$,
\begin{equation}\label{eq:pv-delayed-core}
\begin{aligned}
P_j&=H_j+\epsilon cr^{L-j},\\
\epsilon P_{L+j}
&=\sigma H_{e-1-j}+2\operatorname{Re}(A\zeta^jp)
+\sigma\epsilon cr^{g+1+j},\\
P_{e-1+k}&=x_k+y_k+z_k,\qquad
(x_k,y_k,z_k)=(\sigma cr^k,\epsilon cr^{g+1-k},
2\operatorname{Re}(A\zeta^{e-1+k})).
\end{aligned}
\end{equation}
By \eqref{eq:pv-seed-coefficients}, the symmetry of $K$ and the
identity $P'(\zeta^{-1})=-\zeta^{-2}P'(\zeta)$, we have
$\overline{\mathcal A}=-\sigma\zeta^{e-1}\mathcal A$. Thus
\eqref{eq:pv-delayed-core} implies
\begin{equation}\label{eq:pv-delayed-reflection}
P_j-\sigma\epsilon P_{\ell-1-j}=\Re(\mathcal A_L\zeta^j)
\qquad(0\le j<\ell).
\end{equation}

Let $C_e,C_m$ bound $V''/2$ on the symmetric intervals of radii
\[
\max_{0\le j<e}|H_j|+\delta+b_g+R+\varepsilon,\qquad
\Delta+2cr+R+\varepsilon,
\]
respectively. Both radii are less than $1/2$ for the retained entries.
We take
\begin{equation}\label{eq:pv-local-curvatures}
Q(g)=2eC_e+gC_m,\qquad G(g)=C_e(e+2)+C_m(g/2+1)
\end{equation}
in Lemma~\ref{lem:whole-path-fourier-loss}, by
\eqref{eq:whole-path-neutral-square}. We define the weights with the
least admissible $C_e,C_m$, since increasing either bound can
only decrease the weight.

Put $T(c)=\sum_{n=1}^\infty V(cr^n)$ and
$W_0=\sum_{j=0}^{e-1}|V'(H_j)|$. The enclosures yield
$\delta+b_g<\Theta/2$ for $\Theta=1/2-\max(cr,\max_{0\le j<e}|H_j|)$.
On both end intervals, $V''\le D_\Theta:=2\pi^2\csc^2(\pi\Theta/2)$.
Put $a_j=2\Re(A\zeta^jp)$ and $\mathcal M_j=V''(|H_{e-1-j}|+\delta)$.
By Taylor's inequality and \eqref{eq:pv-delayed-core},
\begin{equation}\label{eq:pv-second-ends}
\begin{aligned}
\sum_{j=0}^{e-1}\bigl(V(P_j)+V(P_{L+j})\bigr)
&\le 2\sum_{j=0}^{e-1}V(H_j)+2W_0b_g+D_\Theta e(\delta b_g+b_g^2)\\
&\quad+\sum_{j=0}^{e-1}
\left(\sigma V'(H_{e-1-j})a_j+\tfrac12\mathcal M_j a_j^2\right).
\end{aligned}
\end{equation}
Indeed, the two real displacements have modulus at most $b_g$, and
the change of the derivative under the displacement $a_j$ is at most
$D_\Theta\delta$.

For the intervening indices, put
\[
X=\sum_{k=1}^g x_ky_k,\qquad
Y=\sum_{k=1}^g (x_k+y_k)z_k,\qquad Z=\sum_{k=1}^g z_k^2 .
\]
Let $M_4=2\pi^2\tan^2(\pi(\Delta+cr+cr^g))$ and choose
$k_\Delta$ with $V(u)\le k_\Delta u^2$ for $|u|\le\Delta$.
Then
\begin{equation}\label{eq:pv-second-middle}
\begin{aligned}
\sum_{k=1}^g V(P_{e-1+k})
&\le 2T(c)+k_\Delta Z+2\pi^2(X+Y)\\
&\quad+M_4\left(X_++\frac{\Delta cr}{1-r}+\frac Y2\right).
\end{aligned}
\end{equation}
Indeed, $|x_k|+|y_k|\le cr+cr^g$ by convexity.
For $R_4(u)=V(u)-\pi^2u^2$, we have $0\le R_4''\le M_4$ on
$|u|\le\Delta+cr+cr^g$. Hence
\[
R_4(u+v)-R_4(u)-R_4(v)\le M_4(uv)_+
\qquad(|u|+|v|\le\Delta+cr+cr^g).
\]
We apply the inequality to $x_k,y_k$ and then to $x_k+y_k,z_k$.
The products $x_ky_k$ have constant sign, and
\[
\sum_{k=1}^g((x_k+y_k)z_k)_+
\le\tfrac12\left(Y+\sum_{k=1}^g(|x_k|+|y_k|)|z_k|\right)
\le Y/2+\Delta cr/(1-r).
\]
The value used for $k_\Delta$ is
\[
\pi^2+\frac{\pi^4\Delta^2}{6}+\frac{2\pi^6\Delta^4}{45}
+\frac{17\pi^8\Delta^6}{1260}
+\frac{4\cdot4^5\Delta^8}{9(1-4\Delta^2)} .
\]
By the product for the cosine, the coefficient of $u^{2j}$ in $V(u)$
is $(2\cdot4^j/j)\sum_{m=0}^\infty(2m+1)^{-2j}\le4^{j+1}/9$ for $j\ge5$.

The two exterior tails contribute $2T(c(1+\epsilon r^L))$.
For $\epsilon=-1$, the contribution is at most $2T(c)$.
For $\epsilon=1$, the excess
over $2T(c)$ is at most
\[
\frac{V''(c(1+r^L)r)c^2(2r^L+r^{2L})r^2}{1-r^2},
\]
by integration of $V'$. After $24$ terms, the remainder in $T(c)$
is at most $V''(cr^{25})c^2r^{50}/(2(1-r^2))$.
Together with \eqref{eq:pv-second-ends} and \eqref{eq:pv-second-middle},
the tail estimate yields an upper bound $E$ for
$\sum_{j\in\Z}V(H_j^{(\epsilon,L)})$.
By Cauchy--Schwarz and \eqref{eq:whole-path-neutral-square},
\begin{equation}\label{eq:pv-second-gradient}
\begin{aligned}
\sum_{j=0}^{\ell-1}|V'(P_j)|
&\le W:=2W_0+D_\Theta e(\delta+2b_g)\\
&\qquad +V''(\Delta+2cr)
\left(\frac{2cr}{1-r}+\Delta\sqrt{g(g/2+1/q_\zeta)}\right).
\end{aligned}
\end{equation}

In \eqref{eq:whole-path-isolated-loss}, we define $w$ using the
actual sums bounded by $E$ and $W$. For the linear term, put
\[
C+iS=\frac{\mathcal A_L}{\delta}
\sum_{j=0}^{\ell-1}V'(P_j)\zeta^j,\qquad
\chi_j=\operatorname{Re}(\mathcal A_L\zeta^j).
\]
Since $\zeta$ is not a root of unity and $K(\beta)\ne0$, we have
$\delta>0$. By \eqref{eq:pv-delayed-reflection} and oddness of $V'$,
\[
0\le 2\delta C
=\sum_{j=0}^{\ell-1}\bigl(V'(P_j)-V'(P_j-\chi_j)\bigr)\chi_j
\le 2G(g)\delta^2,
\]
where the last inequality follows from \eqref{eq:pv-local-curvatures}.
Also, $C^2+S^2\le W^2$. If $\theta$ is the angle of the signed increment
relative to $U$, the linear term is $|U|(C\cos\theta+S\sin\theta)$.
For $U=0$, we choose any reference direction.

For fixed $(K,L,\epsilon)$, time and state, the $512$ angles are
$\theta_0-2\pi u\vartheta+s\pi$, $0\le u<256$, $s=0,1$, where
$\theta_0$ corresponds to $u=0$ and overall sign $+1$. We take
\[
\eta=\frac{47654771528643711983}{5\cdot10^{23}},\qquad
\omega=\frac{6734770672114113425467}{10^{24}}.
\]
By \eqref{eq:quartic-traces}, $\cos(2\pi\vartheta)=(1-\sqrt2)/2$.
Bounds for the cosine yield $(255/2)|\vartheta-145/512|\le\eta$.
Also, $\pi(1/512+2\eta)\le\omega$. Put
\[
j_0=\left\lfloor512\bigl(\theta_0/(2\pi)-(255/2)(\vartheta-145/512)\bigr)\right\rfloor .
\]
Since $145$ is odd, the indices $j_0-145u+256s\bmod512$ run through
all residues. We pair $j$ with $511-j$ for $0\le j<256$.
With $\gamma_j=(2j+1)\pi/512$, the paired angles have representatives
\begin{equation}\label{eq:pv-second-angles}
\theta_\pm=m\pm d_\theta,\qquad |m|\le\omega,\quad
|d_\theta-\gamma_j|\le2\pi\eta,\quad |\theta_\pm\mp\gamma_j|\le\omega .
\end{equation}
Indeed, both angles have the same displacement from the center of
the corresponding mesh interval up to errors of at most $2\pi\eta$.
Thus, if $c_j$ bounds both cosines from above, the mean of the
linear terms is at most $|U|k_j$, where
\begin{equation}\label{eq:pv-second-angle-linear}
k_j=\min\{W,\min(W,\delta G(g))(c_j)_++\omega W\}.
\end{equation}
Here we used $|(\sin\theta_++\sin\theta_-)/2|\le\omega$.

Write $\rho=|U|/D_0$ and $q=\delta/D_0$. The two squared radii in
these units are
\begin{equation}\label{eq:pv-second-targets}
x_\pm=\rho^2+q^2+2q\rho\cos\theta_\pm.
\end{equation}
For $0\le q_-\le q\le q_+$, put $s(x)=2\max(q_-x,q_+x)$.
By \eqref{eq:pv-second-angles}, both cosines are at most
$c_j=\cos((2\pi(j/512-\eta))_+)$. With $c'=\cos((\gamma_j-2\pi\eta)_+)$,
their mean is $\cos m\cos d_\theta\le\bar c_j:=\max(c',c'\cos\omega)$.
Hence, by \eqref{eq:pv-second-targets},
\begin{equation}\label{eq:pv-second-radii}
\begin{aligned}
x_\pm&\le \rho^2+q_+^2+s(c_j)\rho,\\
(x_++x_-)/2&\le v(\rho):=\rho^2+q_+^2+s(\bar c_j)\rho,\qquad
|x_+-x_-|\le4q_+\rho\omega .
\end{aligned}
\end{equation}
We retain a pair on a closed interval only if
\eqref{eq:pv-second-radii} ensures $x_+,x_-,v(\rho)\in[0,144]$
throughout the interval.
For $v$, we require a nonpositive discriminant and take the
maximum at the two endpoints.

For $1\le j\le20$, let $2^{24}\alpha_j$ and $2^{48}w_j$
be the $j$th entries of \texttt{alpha\_Q24} and
\texttt{weights\_signed\_Q48}, respectively, in
\nolinkurl{data/return_action_trial.json}.
Here $\alpha_j\ge0$, and the $w_j$ have both signs.
For $x\in[0,144]$ and $m\in\Z_{\ge0}$, we put
\begin{equation}\label{eq:pv-second-trial}
\Phi_m(x)=\sum_{j=1}^{20}w_j\alpha_j^m e^{-\alpha_jx},
\qquad F=\Phi_0,\qquad \Lambda=1/5000.
\end{equation}
For $x_k=k/1024$, we take bounds satisfying
\[
L_{m,k}\le\Phi_m(x_k)\le U_{m,k},
\qquad
\sum_{j=1}^{20}|w_j|\alpha_j^m e^{-\alpha_jx_k}
\le A_{m,k}.
\]
We bound $e^{-\alpha_j/1024}$ by its Taylor polynomials
of degrees $13$ and $12$, take successive powers with
outward rounding and reverse the endpoints for $w_j<0$.
The program \nolinkurl{verification/return_p2_moments.py}
verifies, for $0\le k<147456$,
\begin{equation}\label{eq:pv-second-moment-bounds}
\begin{gathered}
L_{m,k}>A_{m+1,k}/1024\qquad(0\le m\le4),\\
L_{0,k+1}\ge0,\qquad L_{2,k+1}\ge0,\\
L_{0,k+1}L_{2,k+1}-U_{1,k}^2+\Lambda L_{0,k+1}^2>0.
\end{gathered}
\end{equation}
Since $\Phi_m'=-\Phi_{m+1}$, we have
\[
\Phi_m(x)\ge L_{m,k}-A_{m+1,k}/1024>0
\qquad(x_k\le x\le x_{k+1},\ 0\le m\le4).
\]
Thus $\Phi_m'<0$ and $\Phi_m''>0$ for $0\le m\le2$.
For $x_k\le x\le x_{k+1}$, we have
\[
F(x)\ge L_{0,k+1}\ge0,\qquad
\Phi_2(x)\ge L_{2,k+1}\ge0,\qquad
0<\Phi_1(x)\le U_{1,k}.
\]
It follows from \eqref{eq:pv-second-moment-bounds} that
\[
(\log F)''+\Lambda
=\frac{F\Phi_2-\Phi_1^2+\Lambda F^2}{F^2}\ge0.
\]

We put
\[
I_0=[0,1/64],\qquad
I_i=(i/64,(i+1)/64]\qquad(1\le i<768).
\]
For $x\in[0,144]$, we define
\[
\iota(x)=\#\{1\le j\le95:(j/8)^2<x\}.
\]
We take $h_j\in\mathbb Q_{\ge0}$, $0\le j<96$,
from \texttt{h\_exact} in
\nolinkurl{data/return_annular_trial.json} and put
\begin{equation}\label{eq:pv-second-function}
f(U)=F(\rho^2),\qquad
f_2(U)=f(U)(1+h_{\iota(\rho^2)}).
\end{equation}
Then
\[
\iota(\rho^2)=\lfloor i/8\rfloor
\qquad(\rho\in I_i,\ 0\le i<768).
\]

\begin{lemma}\label{lem:pv-second-return}
For $\beta=\beta_2$, the hypotheses of
Lemma~\ref{lem:quartic-return-pressure} hold with
the parameters in \eqref{eq:pv-second-parameters}
and the function $f_2$ in \eqref{eq:pv-second-function}.
\end{lemma}

\begin{proof}
By Lemmas~\ref{lem:sparse-frequency-separation}
and~\ref{lem:whole-path-fourier-loss},
\eqref{eq:quartic-center-separation} and
\eqref{eq:quartic-path-binding} hold with $A_0=e^{-\kappa R^2}$.
Moreover, $w_t(U,0)\ge e^{-128\kappa R^2}$.
By \eqref{eq:pv-second-function}, $f_2$ is bounded
above and bounded away from zero.

To verify \eqref{eq:quartic-duration-gate}, fix the starting
time and $\rho\in I_i$, $0\le i<768$, and put $I=\overline I_i$.
For $b\ne0$, we estimate the contributions of $f$ and $f_2-f$
separately, dividing both by $f(U)$.
For the weights $w_\pm$ of a retained pair,
convexity of $\log F(x)+\Lambda x^2/2$ and
\eqref{eq:pv-second-radii} give
\begin{equation}\label{eq:pv-second-pair}
\begin{aligned}
w_+F(x_+)+w_-F(x_-)
&\ge2\sqrt{w_+w_-}F((x_++x_-)/2)
e^{-\Lambda(x_+-x_-)^2/8}\\
&\ge2\sqrt{w_+w_-}F(v(\rho))
e^{-2\Lambda q_+^2\omega^2\rho^2}.
\end{aligned}
\end{equation}

By \eqref{eq:pv-exit-loss}, the sum of the last two
terms in \eqref{eq:whole-path-isolated-loss} equals
\[
\kappa\left(\frac{256d-\ell}{2}+\frac1{q_\zeta}\right)|U|^2
+\frac{\kappa D_0^2}{2}(256d-\tau)(x_\pm-\rho^2).
\]
Using \eqref{eq:pv-second-time},
\eqref{eq:pv-second-angle-linear} and
$2Q(g)\varepsilon R\le2^{-52}$,
we bound $Hd-\tfrac12\log(w_+w_-)
+2\Lambda q_+^2\omega^2\rho^2$ on $I$ by
\begin{equation}\label{eq:pv-second-cost}
\begin{aligned}
\mathcal P_g(\rho)
&=E+\varepsilon W+\varepsilon^2 Q(g)
+60Rh_*+\varepsilon+\kappa R^2
+\frac{H(g+2e+710)}{256}+2^{-52}\\
&\quad+D_0\bigl(\delta G(g)(c_j)_++\omega W\bigr)\rho\\
&\quad+\left[D_0^2(G(g)+356\kappa)
+2\Lambda q_+^2\omega^2\right]\rho^2\\
&\quad+305\kappa D_0^2
\max_{u\in I}\bigl(q_+^2+s(c_j)u\bigr)_+.
\end{aligned}
\end{equation}

For each arc, we take bounds affine in $g$.
In \eqref{eq:pv-second-ends} and
\eqref{eq:pv-second-gradient}, we use
\[
b_g\le cr^{35},\qquad
\sqrt{g(g/2+1/q_\zeta)}
\le(g+1/q_\zeta)/\sqrt2,
\]
and bound the increase on the exterior tails at $L=e+34$.
In \eqref{eq:pv-second-middle}, summing the geometric series gives
\begin{equation}\label{eq:pv-second-affine}
\begin{aligned}
Z&=\tfrac12\Delta^2g+
2\Re\left(A^2\frac{\zeta^{2e}-z^2}{1-\zeta^2}\right),
\qquad |X|\le34c^2r^{35},\\
Y&\le2c\Re\left(
\frac{\sigma A\zeta^er}{1-r\zeta}
+\frac{Azr}{\zeta(1-r\overline\zeta)}\right)
+\frac{4c|A|r^{35}}{|1-r\zeta|}.
\end{aligned}
\end{equation}

Based on the estimates in \eqref{eq:pv-second-affine}, the two
columns for each of $E,W,C,Q,J$ in
\texttt{packet-bounds.tsv}, generated by
\nolinkurl{verification/return_direct_generate.py},
bound the constant and linear coefficients in $g$ of,
respectively, the first line of \eqref{eq:pv-second-cost}
without $2^{-52}$, $W$, $\delta G(g)$, $Q(g)$ and
$D_0^2(G(g)+356\kappa)$.
The bounds on $C_e,M_4$ use $g=34$.
The table also bounds $q$, and \texttt{angles.tsv}
contains the cosine bounds.
We use $\mathcal P_g$ and $v$ with coefficients rounded upwards
on $2^{-52}\Z$. The coefficients of $\mathcal P_g$
in $g,\rho$ are nonnegative.

By \eqref{eq:pv-second-pair} and \eqref{eq:pv-second-cost},
\begin{equation}\label{eq:pv-second-model}
e^{-Hd}\frac{w_+F(x_+)+w_-F(x_-)}{F(\rho^2)}
\ge u_g(\rho):=2e^{-\mathcal P_g(\rho)}
\frac{F(v(\rho))}{F(\rho^2)}.
\end{equation}
For each arc, put
$g_0=34+M-1$ and
$\lambda_1(\rho)=\mathcal P_{g+1}(\rho)-\mathcal P_g(\rho)\ge0$.
Since $g\le g_0+kM$ in block $k$,
the $40$ choices of $(L,\epsilon)$ in each block give
\begin{equation}\label{eq:pv-second-long}
40\sum_{k=0}^{K_0-1}u_{g_0+kM}(\rho)
=40u_{g_0}(\rho)\sum_{k=0}^{K_0-1}e^{-kM\lambda_1(\rho)}.
\end{equation}
Each pair is counted at most once.

For $f_2-f$, we use the binary records for the $600$ triples
reconstructed by
\nolinkurl{verification/return_annular_materialize_subset.py}.
For each retained pair $\lambda$, we take $m_\lambda\ge0$ with
\begin{equation}\label{eq:pv-second-pair-bound}
m_\lambda\le e^{-H_8d}
\frac{w_+F(x_+)+w_-F(x_-)}{F(\rho^2)}
\qquad(\rho\in I),\qquad H_8=5254341873/2^{52}.
\end{equation}
By \eqref{eq:pv-second-angle-linear}, we use the individual
$g,d$ and replace in \eqref{eq:pv-second-cost}
\[
\begin{aligned}
H(g+2e+710)/256&\longmapsto H_8d,\\
2^{-52}+D_0(\delta G(g)(c_j)_++\omega W)\rho
&\longmapsto D_0(k_j+2Q(g)\varepsilon)\rho,\\
356\kappa&\longmapsto\kappa((256d-\ell)/2+1).
\end{aligned}
\]
For its last line, we maximize
\[
\tfrac{\kappa}{2}D_0^2(256d-\tau)(q_+^2+s(c_j)\rho)
\]
over the endpoints of $I$ and the extreme offsets in
\eqref{eq:pv-second-time}.
We evaluate $X,Y,Z$ by their finite sums and, for entries
$3997,4022,4057$, use
$\sum_{j=0}^{\ell-1}V(P_j)+2T(c(1+\epsilon r^L))$
directly for $E$.

By monotonicity of $F$,
\[
\frac{F(v(\rho))}{F(\rho^2)}
\ge\frac{F(\lceil128\max_Iv\rceil/128)}{F((\min I)^2)}
\qquad(\rho\in I).
\]
For \eqref{eq:pv-second-pair-bound}, we round the right-hand
side of this inequality and the exponential of the negative
constant term downwards, and use $e^{-x}\ge(1-x)_+$
for the remaining terms.

Put
\[
l_j=\cos\bigl(\min(\pi,\gamma_j+2\pi\eta+\omega)\bigr),
\qquad s_-=2\min(q_-l_j,q_+l_j).
\]
By \eqref{eq:pv-second-angles} and \eqref{eq:pv-second-radii},
both $x_\pm$ belong to $[l,r']$, where
\begin{equation}\label{eq:pv-second-annuli}
\begin{aligned}
l&=\max\left\{\operatorname{dist}(I,[q_-,q_+])^2,
\min_{u\in I}(u^2+q_-^2+s_-u)\right\},\\
r'&=\max_{u\in I}(u^2+q_+^2+s(c_j)u).
\end{aligned}
\end{equation}
The quadratic minimum includes the vertex if it belongs to $I$.
We round $l$ down and $r'$ up in \eqref{eq:pv-second-annuli},
and require $r'\le144$.
Since $0<(H-H_8)(d+1)<1$ for the selected triples,
\eqref{eq:pv-second-function} and \eqref{eq:pv-second-pair-bound}
give the following lower bound for the contribution of
$f_2-f$, divided by $f(U)$:
\begin{equation}\label{eq:pv-second-credit}
C_i=\sum_{\lambda\ {\rm retained\ on}\ I}
m_\lambda[1-(H-H_8)(d_\lambda+1)]
\min_{\iota(l_\lambda)\le j\le\iota(r'_\lambda)}h_j.
\end{equation}
Here we used $e^{-(H-H_8)d}\ge1-(H-H_8)(d+1)$.
The program
\nolinkurl{verification/return_annular_consume_intervals.cpp}
groups these terms by the two annular indices.
The same pair may occur in both estimates since
$f+(f_2-f)=f_2$.

Put $t=(2i+1)/128$.
By \eqref{eq:pv-second-model} and the bounds following
\eqref{eq:pv-second-trial},
\begin{equation}\label{eq:pv-second-derivatives}
\begin{aligned}
(\log u_g)'(t)
&=-\mathcal P_g'(t)
-v'(t)\frac{\Phi_1(v(t))}{F(v(t))}
+2t\frac{\Phi_1(t^2)}{F(t^2)},\\
-(\log u_g)''(\rho)
&\le\mathcal P_g''+\Lambda|v'(\rho)|^2
+2\frac{\Phi_1(v(\rho))}{F(v(\rho))}
+4\rho^2\frac{\Phi_2(\rho^2)}{F(\rho^2)}
\qquad(\rho\in I).
\end{aligned}
\end{equation}
For a single term or a group in \eqref{eq:pv-second-long},
let $m\ge0$ bound the total midpoint value from below,
$[D_-,D_+]$ enclose the first line for each term,
and $A_2\ge0$ bound the second line on $I$ from above.
Taylor's inequality and $e^x\ge1+x$ give the lower bound
\begin{equation}\label{eq:pv-return-cell}
m(1+D_\pm s-\tfrac12A_2s^2),
\qquad s=\rho-t,\qquad
D_\pm=
\begin{cases}
D_+,&s<0,\\
D_-,&s\ge0.
\end{cases}
\end{equation}
For a negative bracket, the bound follows from positivity.
For $b=0$, we apply the same estimate to
\[
(1+h_{\lfloor i/8\rfloor})e^{-H-c_0\rho^2},
\qquad c_0=2^{-52}\lceil2^{52}\cdot128\kappa D_0^2\rceil.
\]

We bound $F$ below by a tangent and above by a chord
on each mesh interval in \eqref{eq:pv-second-trial}.
In \eqref{eq:pv-second-derivatives}, we use monotonicity
of the moments and, for groups in \eqref{eq:pv-second-long},
the extreme values of $g$.
Geometric sums are evaluated by successive doubling,
rounding down on $2^{-48}\Z$.
The lower midpoint values are rounded down on $2^{-60}\Z$.

Let $L_i(s)$ be the sum of \eqref{eq:pv-return-cell}
over the retained individual pairs, the groups in
\eqref{eq:pv-second-long} and $b=0$.
The six tables generated by
\nolinkurl{verification/return_direct_evaluate.cpp}
give the lower midpoint sums, the two linear coefficient bounds
and the upper bounds on the quadratic errors.
Using \eqref{eq:pv-second-credit},
\nolinkurl{verification/return_direct_accept.py} verifies
\begin{equation}\label{eq:pv-second-final}
\min_{\substack{0\le i<768\\s\in\{-1/128,0,1/128\}}}
\frac{L_i(s)+C_i}{1+h_{\lfloor i/8\rfloor}}>1.
\end{equation}
Since $L_i$ is concave on each half of the cell,
\eqref{eq:pv-second-final} gives, for every starting time
$n$ and $\rho\in I_i$,
\[
\frac{\sum_{d=1}^D e^{-Hd}(K_{n,d}f_2)(U)}{f(U)}
\ge L_i(\rho-t)+C_i
>1+h_{\lfloor i/8\rfloor}
=\frac{f_2(U)}{f(U)}.
\]
This proves \eqref{eq:quartic-duration-gate}.
\end{proof}
\begin{proposition}\label{prop:certified-correlation-upper}
With the notation of \eqref{eq:quartic-dimension-bounds},
\begin{equation}\label{eq:pv-correlation-conclusion}
a_{i,2}<1-D_2^{(i)}\qquad(i=1,2).
\end{equation}
\end{proposition}

\begin{proof}
By Lemmas~\ref{prop:first-quartic-return}
and~\ref{lem:pv-second-return},
applying \eqref{eq:quartic-physical-pressure} with
\eqref{eq:pv-first-pressure} and \eqref{eq:pv-second-parameters}
gives
\begin{equation}\label{eq:pv-correlation-comparisons}
\begin{aligned}
1-D_2^{(1)}
&\ge\frac{\log z}{2491\log\beta_1}
>2.248182928514561901638469062\cdot10^{-7}>a_{1,2},\\
1-D_2^{(2)}
&\ge\frac{122415692109}{10^{17}\cdot256\log\beta_2}
>7.5545923870092056972087408\cdot10^{-9}>a_{2,2}.
\end{aligned}
\end{equation}
For the strict inequalities in \eqref{eq:pv-correlation-comparisons},
we enclose each $\beta_i$ by $192$ bisections of $[5/3,2]$.
As in \path{verification/exact_math.py}, we use
\eqref{eq:quartic-log-comparison} with $m=105$ and round
the lower bound for $\log z$ down and the upper bound for
$\log\beta_i$ up to multiples of $10^{-85}$.
\end{proof}

\clearpage
\chapter{Upper bounds for the Hausdorff dimension}\label{ch:hausdorff-upper}

We first prove
\[
a_{i,1}<1-D_1^{(i)}
\qquad(i=1,2)
\]
in \eqref{eq:quartic-dimension-bounds}.
We then obtain upper bounds for $D_1(\nu_{\beta_i,p})$
uniformly in $p\in(0,1)$.

The monotonicity of the entropy increments used in the
next lemma is a special case of a result of Kaimanovich
and Vershik~\cite[Proposition~1.3]{KV1983}.
Indeed, consider the random walk on the countable group
generated by $g_i(x)=rx+i$, $i=0,1$.
The product $g_{U_0}\circ\cdots\circ g_{U_{n-1}}$ has
slope $r^n$ and translation $X_n$.
By \eqref{eq:word-reversal}, $X_n\law r^{n-1}S_n$,
so the entropy of the product is $H_{1,p}(n)$.
We give a direct proof in our notation.

\begin{lemma}\label{lem:fair-entropy-secant}
Let $\beta\in(1,2)$ be a Salem number and $0<p<1$.
Set $H_{1,p}(0)=0$.
For integers $0\le k<N$, we have
\begin{equation}\label{eq:pv-secant}
\begin{aligned}
(N-k)(1-D_1(\nu_{\beta,p}))\log\beta\ge N\log\beta-H_{1,p}(N)
+H_{1,p}(k)-k\log\beta.
\end{aligned}
\end{equation}
\end{lemma}

\begin{proof}
By Definition~\ref{def:word-sums} and independence,
\[
\begin{aligned}
H_1(S_n\mid U_0)
=H_1\left(\sum_{j=1}^{n-1}U_j\beta^j\right)=H_{1,p}(n-1).
\end{aligned}
\]
Since
\[
U_0\longrightarrow S_n\longrightarrow
S_{n+1}=S_n+\beta^n U_n
\]
is a Markov chain, the data-processing inequality
\cite[Theorem~9]{vanErvenHarremoes2014} gives
\begin{equation}\label{eq:pv-entropy-increments}
\begin{aligned}
H_{1,p}(n)-H_{1,p}(n-1)
=I(U_0;S_n)\ge I(U_0;S_{n+1})=H_{1,p}(n+1)-H_{1,p}(n)
\qquad(n\ge1).
\end{aligned}
\end{equation}
By \eqref{eq:pv-entropy-increments},
\eqref{eq:entropy-rate-limit} and Ces\`aro convergence,
\[
H_{1,p}(n)-H_{1,p}(n-1)
\downarrow h_1(p).
\]
Hence, by \eqref{eq:dimension-dictionary},
\[
\begin{aligned}
H_{1,p}(N)-H_{1,p}(k)
\ge (N-k)h_1(p)=(N-k)D_1(\nu_{\beta,p})\log\beta,
\end{aligned}
\]
which is equivalent to \eqref{eq:pv-secant}.
\end{proof}
\section*{Fourier coefficients at finite scales}

For the rest of the chapter, we set $\beta=\beta_i$ with $i\in\{1,2\}$.
We use the notation of Lemma~\ref{lem:signed-factors} and
\eqref{eq:quartic-packet-data}.

\begin{lemma}\label{lem:pv-finite-restoration}
Suppose that \eqref{eq:quartic-packet-data} holds with $c\ne0$
and
\[
\sum_{j=-\infty}^{\infty}V(H_j)\le E<\infty,
\qquad |H_j|\le br^{j-\ell+1}\quad(j\ge\ell),
\qquad |\mathcal A|\le\Delta.
\]
Assume that $br+\Delta<1/2$ and
\[
V''(x)\le C
\qquad(|x|\le br+\Delta).
\]
For each integer $n\ge0$, set
\begin{equation}\label{eq:pv-restored-cost}
\mathcal L(n)=E+\frac{C\Delta br}{1-r}
+C\Delta^2\left(\frac{n+1}{4}
+\frac{1}{2|1-\zeta^2|}\right).
\end{equation}
Then
\begin{equation}\label{eq:pv-restored-modulus}
|\varphi_p(\pi|c|\beta^n)|
\ge\exp(-\mathcal L(n)/2)
\qquad(0\le p\le1).
\end{equation}
\end{lemma}

\begin{proof}
For $j\ge\ell$, put $\chi_j=\Re(\mathcal A\zeta^j)$.
By \eqref{eq:V-definition}, $V'(0)=0$ and
$V''\ge0$ on $(-1/2,1/2)$.
Since
\[
|H_j|\le br,\qquad |\chi_j|\le\Delta,
\qquad |V'(H_j)|\le C|H_j|,
\]
Taylor's formula gives
\begin{equation}\label{eq:pv-restored-variation}
V(H_j+\chi_j)-V(H_j)
\le V'(H_j)\chi_j+\frac C2\chi_j^2
\le C\Delta|H_j|+\frac C2\chi_j^2.
\end{equation}
Moreover,
\[
\sum_{j=\ell}^{\infty}|H_j|
\le b\sum_{k=1}^{\infty}r^k
=\frac{br}{1-r}.
\]
For $n\ge\ell$, \eqref{eq:whole-path-neutral-square} gives
\[
\sum_{j=\ell}^{n}\chi_j^2
\le\Delta^2\left(\frac{n-\ell+1}{2}
+\frac{1}{|1-\zeta^2|}\right)
\le\Delta^2\left(\frac{n+1}{2}
+\frac{1}{|1-\zeta^2|}\right).
\]
The last bound also holds for $n<\ell$, with the empty sum
equal to zero.

By \eqref{eq:quartic-packet-data},
\eqref{eq:pv-restored-variation} and the preceding bounds,
\[
\sum_{j=-\infty}^{n}V(c\beta^j)
\le E+C\Delta\sum_{j=\ell}^{n}|H_j|
+\frac C2\sum_{j=\ell}^{n}\chi_j^2
\le\mathcal L(n).
\]
Equation \eqref{eq:action-to-modulus} now yields
\eqref{eq:pv-restored-modulus}.
\end{proof}
\section*{The entropy of the longer sum}

We apply \eqref{eq:pv-secant} with $p=1/2$, $k=131072$ and $N=N_i$.
The parameters for the longer sum are
\begin{equation}\label{eq:pv-long-lengths}
\begin{array}{c|rrr}
i&N_i&n_{0,i}&M_i\\\hline
1&66972230304&77693411&66894536891\\
2&2400000000000&2000000640&2397999999358
\end{array},
\qquad N_i=n_{0,i}+M_i+2.
\end{equation}
As in \eqref{eq:signed-centered-entropy}, we partition $\R$ into
intervals $I_j=[jr^N,(j+1)r^N)$, $j\in\Z$. Write
\begin{equation}\label{eq:q-tail-and-cell}
A_N=\beta^{N-1}W_N,\qquad
W=W_N+r^NW',\qquad
J_N=\lfloor r^{-N}W\rfloor=\lfloor\beta A_N+W'\rfloor .
\end{equation}
Here $W'$ is independent of $A_N$ and has the law of $W$.
By Lemma~\ref{lem:signed-factors} and reversal of the order of the digits,
\begin{align}
H_1(A_N)&=H_1(W_N)=H_{1,1/2}(N),\label{eq:pv-signed-entropy}\\
Y_N:=A_N^{(r)}&=\sum_{j=0}^{N-1}(2U_j-1)r^{N-1-j}
\law W_N.\label{eq:pv-conjugate-law}
\end{align}

\begin{lemma}\label{lem:fair-cell-reference}
Let $f$ be a bounded step function, positive on $[-L_f,L_f)$
and zero elsewhere, where $L_f>L_\beta$.
For $m,h\in\Z$, set
\begin{equation}\label{eq:pv-cell-widths}
\begin{aligned}
u&=\beta+r-2,\\
d_\pm&=\frac{u^m\beta^{\mp h}(1+\beta^{\pm1})(1+u)}{2},\\
d&=u^{-m}(1+u^{-1})u^{-1/2},\\
V_\beta&=
\begin{cases}
13\sqrt3/2,&\beta=\beta_1,\\
4\sqrt7,&\beta=\beta_2.
\end{cases}
\end{aligned}
\end{equation}
For $\tau>0$ and $\epsilon\ge2d_-$, put
\[
\mathcal J_\epsilon(f)
=\int_{\R}\sup_{y\in[x-\epsilon,x+\epsilon]}f(y)\,dx.
\]
Then, for every integer $N\ge1$,
\begin{equation}\label{eq:pv-cell-entropy}
\begin{aligned}
H_{1,1/2}(N)&\le H_1(J_N)+F_N,\\
F_N&=\tau-\E\log f(Y_N)+\log\mathcal J_\epsilon(f)\\
&\quad+\log\left[
\frac{\pi(r+4d_+)}{16V_\beta}
\left(\frac N\tau+d\sqrt{\frac{\pi N}{\tau}}+d^2\right)
\right].
\end{aligned}
\end{equation}
\end{lemma}

\begin{proof}
Set $t=\tau/N$. For $j\in\Z$ and
$a\in\operatorname{supp} A_N$, put
\[
k_j(a)=\Prob\{j-\beta a\le W'<j+1-\beta a\}.
\]
By \eqref{eq:q-tail-and-cell} and independence,
\[
k_j(a)=\Prob(J_N=j\mid A_N=a).
\]
We set
\[
Z_j=\sum_{a\in\operatorname{supp} A_N}
e^{-t|a^{(\zeta)}|^2}f(a^{(r)})k_j(a).
\]
By \eqref{eq:pv-conjugate-law}, $|Y_N|\le L_\beta<L_f$
almost surely, so $f(Y_N)>0$.

We apply \eqref{eq:fourier-entropy-comparison}
to the conditional law of $A_N$ given $J_N=j$,
for every $j\in\Z$ with $\Prob(J_N=j)>0$,
using the summands of $Z_j$.
Since
\[
\E\log k_{J_N}(A_N)=-H_1(J_N\mid A_N),
\]
averaging over $J_N$ gives
\begin{equation}\label{eq:pv-cell-cancellation}
\begin{aligned}
&H_1(A_N\mid J_N)-H_1(J_N\mid A_N)\\
&\qquad\le t\E|A_N^{(\zeta)}|^2
-\E\log f(Y_N)+\E\log Z_{J_N}.
\end{aligned}
\end{equation}
By \eqref{eq:pv-signed-entropy} and the entropy chain rule,
\[
H_1(A_N\mid J_N)-H_1(J_N\mid A_N)
=H_{1,1/2}(N)-H_1(J_N).
\]
By \eqref{eq:q-tail-and-cell}, independence and $p=1/2$,
\[
\E|A_N^{(\zeta)}|^2
=\sum_{j=0}^{N-1}|\zeta|^{2(N-1-j)}=N.
\]

By \eqref{eq:q-tail-and-cell},
\[
A_N+\sum_{j=0}^{N-1}\beta^j\in2\Z[\beta].
\]
Thus $\operatorname{supp} A_N$ lies in a single coset
of $2\Z[\beta]$.
Under the embedding
\[
a\longmapsto(a,a^{(r)},a^{(\zeta)})
\in\R^2\times\mathbb C,
\]
the covolume of $\Z[\beta]$ is
$\sqrt{|\operatorname{disc}P|}/2=V_\beta$.
Indeed, writing $P(X)=X^2q(X+X^{-1})$,
\eqref{eq:quartic-factorization} gives
\[
\operatorname{disc}P
=(\operatorname{disc}q)^2q(2)q(-2).
\]
The values of $V_\beta$ in \eqref{eq:pv-cell-widths}
follow from \eqref{eq:quartic-traces}.

Moreover, $1,\beta,u,\beta u$ form a $\Z$-basis
of $\Z[\beta]$, since
\[
\beta u=(\beta-1)^2,\qquad
u=-\beta^3+a\beta^2+(1-b)\beta+a-2,
\]
where $P(X)=X^4-aX^3+bX^2-aX+1$.
Both $\beta$ and $u$ are units, by
\eqref{eq:quartic-bases} and \eqref{eq:quartic-traces}.
Multiplying the basis by $2\beta^{-h}u^m$ gives a basis
of $2\Z[\beta]$.

Let $\mathcal C$ be the corresponding centered fundamental
parallelepiped. Its volume is $16V_\beta$.
By \eqref{eq:pv-cell-widths},
\[
\mathcal C\subset
[-2d_+,2d_+]\times[-2d_-,2d_-]
\times\{z\in\mathbb C:|z|\le d\}.
\]
For the complex coordinate, we use
$u^{(\zeta)}=-u^{-1}$ and
\[
\max_{s,t\in[-1,1]}|s+t\zeta|
=|1-\zeta|=u^{-1/2}.
\]

For $j\in\Z$ and $w\in\R$, put
\[
\mathcal B_{j,w}
=\operatorname{supp} A_N
\cap[(j-w)r,(j+1-w)r).
\]
The translates of $\mathcal C$ centered at the points
of $\mathcal B_{j,w}$ have disjoint interiors.
For a point $(v,x,z)$ in the translate centered at
$(a,a^{(r)},a^{(\zeta)})$, we have
\[
f(a^{(r)})
\le\sup_{y\in[x-\epsilon,x+\epsilon]}f(y),
\qquad |a^{(\zeta)}|\ge(|z|-d)_+.
\]
The first coordinates of these translates lie in
\[
[(j-w)r-2d_+,(j+1-w)r+2d_+].
\]
Integrating over the translates and using their volume,
we obtain
\[
\begin{aligned}
&16V_\beta\sum_{a\in\mathcal B_{j,w}}
e^{-t|a^{(\zeta)}|^2}f(a^{(r)})\\
&\qquad\le(r+4d_+)\mathcal J_\epsilon(f)
\int_{\mathbb C}e^{-t(|z|-d)_+^2}\,dz,
\end{aligned}
\]
where $dz$ denotes planar Lebesgue measure.

Since
\[
Z_j=\E\sum_{a\in\mathcal B_{j,W'}}
e^{-t|a^{(\zeta)}|^2}f(a^{(r)}),
\]
integration in polar coordinates yields
\begin{equation}\label{eq:pv-lattice-sum}
Z_j\le
\frac{r+4d_+}{16V_\beta}\mathcal J_\epsilon(f)
\,2\pi\int_0^\infty s e^{-t(s-d)_+^2}\,ds.
\end{equation}
Finally,
\[
2\pi\int_0^\infty s e^{-t(s-d)_+^2}\,ds
=\pi\left(\frac1t+d\sqrt{\frac\pi t}+d^2\right).
\]
Substituting this identity and \eqref{eq:pv-lattice-sum}
in \eqref{eq:pv-cell-cancellation}, with $t=\tau/N$,
gives \eqref{eq:pv-cell-entropy}.
\end{proof}

For $N=N_i$ in \eqref{eq:pv-long-lengths}, put $w=2L_f/b$ and
\[
B_v=[-L_f+vw,-L_f+(v+1)w),
\qquad 0\le v<b.
\]
In Lemma~\ref{lem:fair-cell-reference}, we take
\[
f(x)=
\begin{cases}
a_v/10^{15},&x\in B_v,\quad 0\le v<b,\\
0,&x\notin[-L_f,L_f),
\end{cases}
\]
where $a_v>0$ for $0\le v<b$.
The parameters for \eqref{eq:pv-cell-widths} and
\eqref{eq:pv-cell-entropy} are
\begin{equation}\label{eq:pv-cell-inputs}
\begin{array}{c|rrrrr}
i&b&L_f&m&h&\tau\\\hline
1&2048&1192440401/500000000&5&2
&960142643686/970223019957\\
2&65536&2665302353/1250000000&10&-3
&245021983179/250000000000
\end{array}.
\end{equation}

For $1\le j\le44$, we have
\[
W_N\in\mathcal I_j
:=[W_j-r^jL_\beta,W_j+r^jL_\beta].
\]
We stop at the first $j$ such that $\mathcal I_j\subset B_v$
for some $0\le v<b$, or at $j=44$.
Each prefix of length $j$ is counted $2^{44-j}$ times.
By \eqref{eq:pv-cell-inputs},
\[
\mathcal I_j\subset[-L_\beta,L_\beta]
\subset[-L_f,L_f),
\qquad 2r^{44}L_\beta<w.
\]
Thus each interval at the stopping index meets at most
two consecutive intervals $B_v$.
Let $p_v$ be the count for $\mathcal I_j\subset B_v$,
and $c_v$ the count for $\mathcal I_j$ meeting both
$B_v$ and $B_{v+1}$. Then
\[
\sum_{v=0}^{b-1}p_v+\sum_{v=0}^{b-2}c_v=2^{44}.
\]
By \eqref{eq:pv-conjugate-law},
\begin{equation}\label{eq:pv-cell-counts}
-\E\log f(Y_N)\le 2^{-44}\left[
\sum_{v=0}^{b-1}p_v\log\frac{10^{15}}{a_v}
+\sum_{v=0}^{b-2}c_v
\log\frac{10^{15}}{\min(a_v,a_{v+1})}
\right].
\end{equation}

Set $a_v=0$ for $v\in\Z\setminus\{0,\ldots,b-1\}$ and write
\[
1+\frac{2\epsilon}{w}=l+\theta,
\qquad l\in\Z,\quad l\ge1,\quad 0\le\theta<1.
\]
For $x=-L_f-\epsilon+(v+t)w$ with $v\in\Z$ and $0\le t<1$,
\[
10^{15}\sup_{y\in[x-\epsilon,x+\epsilon]}f(y)
=
\begin{cases}
\displaystyle\max_{0\le s\le l}a_{v-s},
&0\le t<\theta,\\[4pt]
\displaystyle\max_{0\le s<l}a_{v-s},
&\theta\le t<1.
\end{cases}
\]
Integrating over $0\le t<1$ and summing over $v\in\Z$
gives
\begin{equation}\label{eq:pv-cell-dilation}
\mathcal J_\epsilon(f)=\frac{w}{10^{15}}
\sum_{v\in\Z}\left[
(1-\theta)\max_{0\le s<l}a_{v-s}
+\theta\max_{0\le s\le l}a_{v-s}
\right].
\end{equation}

The values of $1+2\epsilon/w$ in
\path{verification/shannon_prefix_params.py}
satisfy $\epsilon\ge2d_-$.
The counts $p_v,c_v$ are computed by
\path{verification/shannon_prefix_count.cpp}.
The values of $a_v$ for $\beta_1$ and $\beta_2$ are given in
\path{data/shannon_prefix_p1_heights.tsv} and
\path{data/shannon_prefix_p2_heights.tsv}, respectively.

Substituting \eqref{eq:pv-cell-inputs},
\eqref{eq:pv-cell-counts} and \eqref{eq:pv-cell-dilation}
in \eqref{eq:pv-cell-entropy} gives
\begin{equation}\label{eq:pv-cell-bound}
F_{N_i}\le F_i^+\qquad(i=1,2),
\end{equation}
where $F_i^+$ is given in \eqref{eq:pv-fair-table}.

\section*{Trigonometric polynomials and the entropy of the partition}

We estimate $H_1(J_N)$ using a positive trigonometric polynomial
\[
P(x)=1+\sum_{\xi\in\Xi}b_\xi e^{\mathrm i\xi x},
\qquad x\in\R,
\]
where $\Xi$ is a finite subset of $\R\setminus\{0\}$.
Suppose that $2M\ge N\ge100$, $r^N\le1/N$ and, for some
$T_{\max}\ge0$,
\[
1+\sum_{\xi\in\Xi}|b_\xi|\le(1+T_{\max})^M,
\qquad
\frac{\xi^2}{2N^2}\ge(1+T_{\max})M
\quad(\xi\in\Xi).
\]
Put
\[
U=\bigcup_{j\in\operatorname{supp}J_N}I_j,
\qquad L=L_\beta+\frac{11}{N}.
\]
Since $|W|\le L_\beta$ and $r^N\le1/N$,
\[
U\subset[-L_\beta-r^N,L_\beta+r^N]
\subset[-L+10/N,L-10/N].
\]

We set
\[
g_N(x)=\frac{N}{\sqrt{2\pi}}
\int_{-L}^{L}e^{-N^2(x-y)^2/2}\,dy
\qquad(x\in\R).
\]
For every $x\in U$, we have
\begin{equation}\label{eq:pv-grid-gaussian-lower}
g_N(x)\ge\frac{1}{\sqrt{2\pi}}
\int_{-10}^{10}e^{-s^2/2}\,ds\ge1-2^{-49},
\end{equation}
since
\[
\frac{2}{\sqrt{2\pi}}\int_{10}^{\infty}e^{-s^2/2}\,ds
\le\frac{2e^{-50}}{10\sqrt{2\pi}}<2^{-49}.
\]

By Fubini's theorem and the Fourier transform of the
Gaussian density, for every $\xi\in\R$,
\[
\int_{\R}e^{\mathrm i\xi x}g_N(x)\,dx
=e^{-\xi^2/(2N^2)}\int_{-L}^{L}e^{\mathrm i\xi y}\,dy.
\]
In particular,
\begin{equation}\label{eq:pv-grid-gaussian-fourier}
\int_{\R}g_N(x)\,dx=2L,\qquad
\left|\int_{\R}e^{\mathrm i\xi x}g_N(x)\,dx\right|
\le2Le^{-\xi^2/(2N^2)}.
\end{equation}
By \eqref{eq:pv-grid-gaussian-lower},
\eqref{eq:pv-grid-gaussian-fourier} and $P>0$,
\begin{equation}\label{eq:pv-grid-integral}
\begin{aligned}
(1-2^{-49})\int_U P(x)\,dx
&\le\int_{\R}P(x)g_N(x)\,dx\\
&\le2L\left(1+\sum_{\xi\in\Xi}
|b_\xi|e^{-\xi^2/(2N^2)}\right)\\
&\le2L\left(1+(1+T_{\max})^M
e^{-(1+T_{\max})M}\right)\\
&\le2L(1+e^{-M}),
\end{aligned}
\end{equation}
where the last inequality follows from
$\log(1+T_{\max})\le T_{\max}$.

Applying \eqref{eq:fourier-entropy-comparison} to $J_N$
with weights $\int_{I_j}P(x)\,dx$, we obtain
\begin{equation}\label{eq:pv-grid-entropy-comparison}
\begin{aligned}
H_1(J_N)+\E\log\left(\int_{I_{J_N}}P(x)\,dx\right)
&\le\log\left(
\sum_{j\in\operatorname{supp}J_N}\int_{I_j}P(x)\,dx
\right)\\
&=\log\int_U P(x)\,dx.
\end{aligned}
\end{equation}
Since $|I_j|=r^N$,
\[
\log\int_{I_j}P(x)\,dx
\ge-N\log\beta+\inf_{x\in I_j}\log P(x)
\qquad(j\in\Z).
\]
Moreover,
\[
\log(1+e^{-M})\le e^{-M}\le e^{-N/2}<\frac1N.
\]
Combining \eqref{eq:pv-grid-integral} and
\eqref{eq:pv-grid-entropy-comparison}, we obtain
\begin{equation}\label{eq:pv-long-grid}
H_1(J_N)\le N\log\beta
-\E\inf_{x\in I_{J_N}}\log P(x)
+\log\frac{2(L_\beta+11/N)}{1-2^{-49}}+\frac1N.
\end{equation}

We construct $P$ by retaining terms in the expansion of
\begin{equation}\label{eq:pv-long-product}
\begin{aligned}
R(x)&=\prod_{a=0}^{M-1}(1+X_a(x)),\\
X_a(x)&=\sum_{\lambda\in\mathcal F}b_{\lambda,a}
\cos(\pi c_0d_\lambda\beta^{n_0+a}x-\alpha_{\lambda,a}),
\qquad x\in\R.
\end{aligned}
\end{equation}
Here $(n_0,M)=(n_{0,i},M_i)$ in \eqref{eq:pv-long-lengths},
so $N=n_0+M+2$. The set $\mathcal F$ is finite, and
\[
c_0>0,\qquad 0<d_\lambda\le d_{\max},
\qquad b_{\lambda,a}\ge0
\quad(\lambda\in\mathcal F,\ 0\le a<M).
\]
We take
\[
T_{\max}=\max_{0\le a<M}
\sum_{\lambda\in\mathcal F}b_{\lambda,a}<\frac19.
\]
In particular, $|X_a(x)|\le T_{\max}$ for
$x\in\R$ and $0\le a<M$, so $R>0$.
The sum of the absolute values of its coefficients is at most
\[
\prod_{a=0}^{M-1}
\left(1+\sum_{\lambda\in\mathcal F}b_{\lambda,a}\right)
\le(1+T_{\max})^M.
\]
For the following estimate, put $T=T_{\max}$.
Since
\[
(1+T\cos u)^2-(1-T^2)\sin^2u=(T+\cos u)^2,
\]
we have
\[
\sqrt{1-T^2}\,|\sin u|\le 1+T\cos u.
\]
Applying this inequality to each term of $X_a'(x)$ gives
\[
\begin{aligned}
\sqrt{1-T^2}\,|X_a'(x)|
&\le \pi c_0d_{\max}\beta^{n_0+a}
\left(\sum_{\lambda\in\mathcal F}b_{\lambda,a}
+T X_a(x)\right)\\
&\le \pi c_0d_{\max}\beta^{n_0+a}T(1+X_a(x)).
\end{aligned}
\]
Dividing by $1+X_a(x)$ and summing over $a$, we obtain
\begin{equation}\label{eq:pv-long-derivative}
\|(\log R)'\|_\infty
\le\frac{\pi c_0d_{\max}T_{\max}}
{\sqrt{1-T_{\max}^2}}
\sum_{a=0}^{M-1}\beta^{n_0+a}.
\end{equation}
Since $N=n_0+M+2$,
\[
r^N\sum_{a=0}^{M-1}\beta^{n_0+a}
=\frac{1-r^M}{\beta^2(\beta-1)}
\le\frac1{\beta^2(\beta-1)}.
\]
By \eqref{eq:pv-long-derivative}, we obtain
\begin{equation}\label{eq:pv-grid-cost}
\begin{aligned}
\sup_{x,y\in I_j}|\log R(x)-\log R(y)|
&\le b_N:=
\frac{\pi c_0d_{\max}}{\beta^2(\beta-1)}
\frac{T_{\max}}{\sqrt{1-T_{\max}^2}}
\qquad(j\in\Z),\\
C_N&:=b_N+\log\frac{2(L_\beta+11/N)}{1-2^{-49}}
+\frac1N.
\end{aligned}
\end{equation}

For each $\lambda\in\mathcal F$, let $L=L_\lambda$ be its
delay and $c>0$ the coefficient of the corresponding
sequence in \eqref{eq:quartic-packet-data}.
For $n=n_0+a$, $0\le a<M$, we take
\begin{equation}\label{eq:pv-long-frequencies}
\begin{aligned}
c_0d_\lambda&=c(1+\epsilon_Lr^L),
\qquad \alpha_{\lambda,a}\in\{0,\pi\},\\
\E\cos(\pi c_0d_\lambda\beta^nW-\alpha_{\lambda,a})
&=|\varphi_{1/2}(\pi c_0d_\lambda\beta^n)|.
\end{aligned}
\end{equation}
The choice of $\alpha_{\lambda,a}$ follows from the symmetry
of $W$. The numerical estimates below use
\path{verification/shannon.py} and the files in \path{data/}.

For $\beta_1$, apply \eqref{eq:quartic-packet-delay}
to \eqref{eq:pv-first-seed} with $L=62$ and $\epsilon=1$.
In this chapter, for $\beta_1$ we use $c_0$ for the
coefficient after this shift. Thus
\[
\ell=82,\qquad c=c_0=c_{62},
\qquad\mathcal A=\mathcal A_{62}.
\]
We take the $1150153$ pairs $(L,\epsilon_L)$ in
\path{data/shannon_p1_longshift_family_choices.json}.
Their delays satisfy
\[
124\le L\le77693155,\qquad
|L-L'|\ge62\quad(L\ne L').
\]

For $\beta_2$, we denote the two families by $C$ and $A$.
We use $(1+X^{-256})K_N(X)$ and $K_A(X)$ from
\eqref{eq:pv-second-seeds}, with $a=-9$ and $a=-20$,
respectively, in \eqref{eq:pv-seed-coefficients}.
The corresponding lengths are $278$ and $45$.
Reduction modulo $P_2$ gives
\begin{equation}\label{eq:pv-two-coefficients}
c_0=\frac{\beta+r}{\beta^6P_2'(\beta)},\qquad
c_C=c_0(1-r^7)(1+r^{256}),\qquad
c_A=c_0(1+r^{30}).
\end{equation}
Write $\zeta=e^{\mathrm i\theta}$, where $0<\theta<\pi$,
and let $m_L$ be the nearest integer to $L\theta/\pi$.
Put
\[
v_L=\frac{L\theta}{\pi}-m_L,\qquad
\epsilon_L=(-1)^{m_L+1}.
\]
The delays $L\in\Z$ satisfy
\begin{equation}\label{eq:pv-two-delays}
\begin{array}{c|cc}
C&1024\le L\le2000000000&|v_L|<1/16\\
A&1024\le L\le200000&|v_L|<1/1024
\end{array}.
\end{equation}

For a sequence as in
Lemma~\ref{lem:signed-orbit-superposition}\textup{(ii)},
take $H_j\in[-1/2,1/2)$ for $0\le j<\ell$ and choose
\[
E\ge\sum_{j=-\infty}^{\infty}V(H_j),\qquad
W_0\ge\sum_{j=0}^{\ell-1}|V'(H_j)|,\qquad h\ge|c|,
\]
and
\[
0<\vartheta\le
\min_{0\le j<\ell}\operatorname{dist}(H_j,\tfrac12+\Z).
\]
For $L>\ell$, set
\[
g=L-\ell,\qquad q=r^L,\qquad e=hr^{g+1}.
\]
Choose
\[
\delta\ge|\mathcal A|,\qquad
\Delta\ge\delta|1+\epsilon_L\zeta^{-L}|.
\]
For the delays in \eqref{eq:pv-two-delays}, we may take
$\Delta=\pi\delta|v_L|$, since
\[
|1+\epsilon_L\zeta^{-L}|
=|1-e^{-\mathrm i\pi v_L}|\le\pi|v_L|.
\]
By \eqref{eq:V-definition}, we write
\[
D(t)=\max_{|x|\le t}V''(x)
=2\pi^2\sec^2(\pi t),\qquad 0\le t<1/2.
\]
We assume
\[
\Delta+e<\vartheta/2,\qquad
\delta+2hr<1/2,\qquad
h(1+q)r+\Delta<1/2.
\]
By \eqref{eq:quartic-packet-data} and
Lemma~\ref{lem:signed-orbit-superposition}\textup{(ii)},
\[
\sum_{j=-\infty}^{-1}V(H_j)
+\sum_{j=\ell}^{\infty}V(H_j)
=2\sum_{v=1}^{\infty}V(cr^v)
\le\frac{D(hr)h^2r^2}{1-r^2}.
\]

We now estimate $\sum_{j=-\infty}^{\infty}
V(H_j^{(\epsilon_L,L)})$.
By \eqref{eq:quartic-packet-delay} and
\eqref{eq:pv-seed-reflection} applied to
$(1+\epsilon_LX^{-L})K(X)$, for $0\le j<\ell$,
\[
\begin{aligned}
V(H_j^{(\epsilon_L,L)})
&=V(H_j+\epsilon_Lcr^{L-j}),\\
V(H_{\ell+L-1-j}^{(\epsilon_L,L)})
&=V(H_j+\epsilon_Lcr^{L-j}
-\Re(\mathcal A_L\zeta^j)).
\end{aligned}
\]
Since
\[
|H_j|\le\tfrac12-\vartheta,\qquad
|c|r^{L-j}\le e,\qquad|\mathcal A_L|\le\Delta,
\]
Taylor's formula gives
\begin{equation}\label{eq:pv-core-estimate}
\begin{aligned}
&\sum_{j=0}^{\ell-1}V(H_j^{(\epsilon_L,L)})
+\sum_{j=L}^{L+\ell-1}V(H_j^{(\epsilon_L,L)})\\
&\quad\le
2\sum_{j=0}^{\ell-1}V(H_j)
+W_0(\Delta+2e)
+\ell D((1-\vartheta)/2)(\Delta+e)^2.
\end{aligned}
\end{equation}

For $1\le v\le g$, put
\[
x_v=H_{\ell+v-1},\qquad
y_v=\epsilon_LH_{v-g-1},\qquad
z_v=\Re(\mathcal A\zeta^{\ell+v-1}).
\]
By \eqref{eq:quartic-packet-delay},
\[
H_{\ell+v-1}^{(\epsilon_L,L)}=x_v+y_v+z_v,
\]
where
\[
|x_v|\le hr^v,\qquad
|y_v|\le hr^{g+1-v},\qquad
|z_v|\le\delta.
\]
Since $V(0)=V'(0)=0$ and
$V''\le D(\delta+2hr)$ on $[-\delta-2hr,\delta+2hr]$,
Taylor's formula gives
\[
\begin{aligned}
&V(x_v+y_v+z_v)-V(x_v)-V(y_v)\\
&\qquad\le D(\delta+2hr)
\left(|x_vy_v|+(|x_v|+|y_v|)|z_v|
+\frac{z_v^2}{2}\right).
\end{aligned}
\]
By the geometric series bounds and
\eqref{eq:whole-path-neutral-square},
\[
\begin{aligned}
\sum_{v=1}^{g}|x_vy_v|
&\le h^2gr^{g+1},\\
\sum_{v=1}^{g}(|x_v|+|y_v|)|z_v|
&\le\frac{2\delta hr}{1-r},\\
\sum_{v=1}^{g}z_v^2
&\le\delta^2\left(\frac g2+\frac1{|1-\zeta^2|}\right).
\end{aligned}
\]
Consequently,
\begin{equation}\label{eq:pv-gap-estimate}
\begin{aligned}
&\sum_{j=\ell}^{L-1}V(H_j^{(\epsilon_L,L)})\\
&\quad\le
2\sum_{v=1}^{g}V(cr^v)
+D(\delta+2hr)\left[
h^2gr^{g+1}+\frac{2\delta hr}{1-r}
+\delta^2\left(\frac g4+\frac1{2|1-\zeta^2|}\right)
\right].
\end{aligned}
\end{equation}

By \eqref{eq:quartic-packet-delay},
\[
\sum_{j=-\infty}^{-1}V(H_j^{(\epsilon_L,L)})
+\sum_{j=\ell+L}^{\infty}V(H_j^{(\epsilon_L,L)})
=2\sum_{v=1}^{\infty}V(c_Lr^v).
\]
If $\epsilon_L=-1$, then $|c_L|\le|c|$.
If $\epsilon_L=1$, then, for $v\ge1$,
\[
\begin{aligned}
V(c_Lr^v)-V(cr^v)
&=\int_{|c|r^v}^{|c|(1+q)r^v}V'(s)\,ds\\
&\le D(h(1+q)r)
\int_{|c|r^v}^{|c|(1+q)r^v}s\,ds\\
&\le\frac12D(h(1+q)r)h^2(2q+q^2)r^{2v}.
\end{aligned}
\]
Hence
\begin{equation}\label{eq:pv-exterior-estimate}
\begin{aligned}
&\sum_{j=-\infty}^{-1}V(H_j^{(\epsilon_L,L)})
+\sum_{j=\ell+L}^{\infty}V(H_j^{(\epsilon_L,L)})\\
&\quad\le2\sum_{v=1}^{\infty}V(cr^v)
+\mathbf1_{\{\epsilon_L=1\}}D(h(1+q)r)
\frac{h^2(2q+q^2)r^2}{1-r^2}.
\end{aligned}
\end{equation}

Since $V\ge0$,
\[
\begin{aligned}
2\sum_{j=0}^{\ell-1}V(H_j)
+2\sum_{v=1}^{g}V(cr^v)
+2\sum_{v=1}^{\infty}V(cr^v)
&\le2\sum_{j=-\infty}^{\infty}V(H_j)\\
&\le2E.
\end{aligned}
\]
Combining \eqref{eq:pv-core-estimate},
\eqref{eq:pv-gap-estimate} and
\eqref{eq:pv-exterior-estimate}, we obtain
\begin{equation}\label{eq:pv-two-core-loss}
\begin{aligned}
\sum_{j=-\infty}^{\infty}V(H_j^{(\epsilon_L,L)})
&\le2E+W_0(\Delta+2e)
+\ell D((1-\vartheta)/2)(\Delta+e)^2\\
&\quad+D(\delta+2hr)
\left[
h^2gr^{g+1}+\frac{2\delta hr}{1-r}
+\delta^2\left(\frac g4+\frac1{2|1-\zeta^2|}\right)
\right]\\
&\quad+\mathbf1_{\{\epsilon_L=1\}}D(h(1+q)r)
\frac{h^2(2q+q^2)r^2}{1-r^2}.
\end{aligned}
\end{equation}

We apply Lemma~\ref{lem:pv-finite-restoration}
with the right side of \eqref{eq:pv-two-core-loss}
as the bound for $E$, and with $b=h(1+q)$.
By \eqref{eq:pv-restored-cost} and
\eqref{eq:pv-restored-modulus},
\begin{equation}\label{eq:pv-long-mean}
|\varphi_{1/2}(\pi c_0d_\lambda\beta^n)|
\ge e^{-(A_\lambda+\kappa_\lambda t)/2},
\qquad
t=
\begin{cases}
n-n_0,&i=1,\\
n,&i=2,
\end{cases}
\quad n_0\le n<n_0+M.
\end{equation}
Here
\[
A_\lambda\ge
\begin{cases}
\mathcal L(n_0),&i=1,\\
\mathcal L(0),&i=2,
\end{cases}
\qquad \kappa_\lambda\ge C\Delta^2/4.
\]
For $\beta_2$, we use
\[
b=h(1+r^{1024}),\qquad
C=\frac{2\pi^2}{1-\pi^2(br+\Delta)^2},
\]
where $\pi(br+\Delta)<1$.
The bound for $C$ follows from $\cos^2x\ge1-x^2$.
When estimating a group of delays from above, we retain
the last term of \eqref{eq:pv-two-core-loss}
for both $\epsilon_L=\pm1$.

For $\beta_1$, we round $A_\lambda$ and $\kappa_\lambda$
upwards to multiples of $10^{-3}$ and
$(5\cdot10^{15})^{-1}$, respectively,
obtaining $1142493$ distinct pairs.

For $\beta_2$, we group the $249999873$ delays in $C$
according to $L$ and $|v_L|$.
We divide $[1024,2\cdot10^9]$ into $100$ consecutive
intervals of length $2\cdot10^7$, truncating the last one.
For $32768|v_L|$, we use $384$ intervals with the following
upper endpoints and step sizes:
\[
\begin{array}{c|rrrrr}
\text{Upper endpoint}&128&256&512&1024&2048\\\hline
\text{Step size}&1&2&4&8&16
\end{array}.
\]
In \eqref{eq:pv-two-core-loss}, we bound $g$ in $\delta^2g$
and $|v_L|$ in $\Delta$ by their upper endpoints.
We bound $q$, $e$ and $gr^{g+1}$ at the least delay.
The $389$ delays in $A$ are treated individually.

For $\beta_1$, the bounds and multiplicities are computed by
\path{verification/shannon_p1_families.py}
and checked by
\path{verification/shannon_p1_check_physical.py}.
For $\beta_2$, the corresponding data are given in
\path{data/shannon_p2_profiles.json}
and checked by
\path{verification/shannon_p2_check_profiles.py}.

The coefficients $b_{\lambda,a}$ are constant on successive
intervals of $a$. On each interval, we suppress the index $a$
on the coefficients and write
\[
X=X_a(W),\qquad
T=\sum_{\lambda\in\mathcal F}b_\lambda,\qquad
Q=\sum_{\lambda\in\mathcal F}b_\lambda^2,\qquad
h=\max_{\lambda\in\mathcal F}b_\lambda.
\]
The sums are over all individual frequencies.
Subscripts $C,A$ restrict the sums and maxima
to the corresponding family.

To estimate $\E X^2$, we use \eqref{eq:trajectory-fair-product}
in the form
\begin{equation}\label{eq:pv-finite-window}
|\varphi_{1/2}(\pi u\beta^n)|
\le\prod_{j\in I}|\cos(\pi u\beta^j)|,
\qquad I\subset(-\infty,n]\cap\Z\text{ finite},
\end{equation}
for $u\in\R$ and integers $n\ge0$.
For $\xi,\xi',u,v\in\R$, the cosine product formula gives
\begin{equation}\label{eq:pv-cosine-pair}
\left|\E[\cos(\xi W-u)\cos(\xi'W-v)]\right|
\le\frac{|\varphi_{1/2}(\xi-\xi')|
+|\varphi_{1/2}(\xi+\xi')|}{2}.
\end{equation}
In \eqref{eq:pv-finite-window}, we use the bound
$|\cos(\pi u\beta^j)|\le1$ whenever interval arithmetic
does not determine the nearest integer to $u\beta^j$.

\section*{The mean of $\log R$ for $\beta_1$}

We divide $0\le a<M$ into five consecutive intervals.
For $1\le j\le5$, put
\[
l_j=13378907378+\mathbf1_{\{j=3\}},
\qquad u_j=\sum_{s=1}^{j-1}l_s.
\]
In \eqref{eq:pv-long-product}, we take
\[
b_{\lambda,a}=10^{-30}\rho_jW_{\lambda,j}
\quad(\lambda\in\mathcal F,\ u_j\le a<u_j+l_j,\ 1\le j\le5).
\]
Here $\rho_j$ is the entry \texttt{scale\_product} in row $j$
of the table computed by
\path{verification/shannon_p1_check_even.py}.
The group index of each delay is computed by
\path{verification/shannon_p1_families.py}.
The integers $W_{\lambda,j}$ are given in
\path{data/shannon_p1_group_00.u96} through
\path{data/shannon_p1_group_04.u96}.
We have $T_{\max}<0.060299$.

For integers $0\le u<u+l\le M$, put $m=u+(l-1)/2$.
Pairing the indices equidistant from $m$, we obtain
\[
\sum_{a=u}^{u+l-1}e^{-\kappa_\lambda(a-m)/2}
=\sum_{a=u}^{u+l-1}
\cosh\left(\frac{\kappa_\lambda(a-m)}2\right).
\]
Thus, using the first four even terms of $\cosh$,
\begin{equation}\label{eq:pv-even-mean}
\frac1l\sum_{a=u}^{u+l-1}
e^{-(A_\lambda+\kappa_\lambda a)/2}
\ge e^{-(A_\lambda+\kappa_\lambda m)/2}
(1+P_l(\kappa_\lambda)),
\end{equation}
where
\[
P_l(x)=\frac1l\sum_{j=0}^{l-1}\sum_{q=1}^3
\frac{(x(2j-l+1)/4)^{2q}}{(2q)!}.
\]
Equivalently,
\[
P_l(x)=(l^2-1)\left(
\frac{x^2}{96}
+\frac{(3l^2-7)x^4}{92160}
+\frac{(3l^4-18l^2+31)x^6}{61931520}
\right).
\]

We next estimate $\E X^2$ with $X=X_a(W)$.
Fix $0\le a<M$, put $n=n_0+a$, and write
\[
\xi_\lambda=\pi c_0d_\lambda\beta^n
\qquad(\lambda\in\mathcal F).
\]
For two delays $L\le L'$, put $d=L'-L$.
By \eqref{eq:pv-long-frequencies},
\[
\xi_\lambda-\xi_{\lambda'}
=\pi c_0\epsilon_L(1-\epsilon_L\epsilon_{L'}r^d)
\beta^{n-L}.
\]
For $L<L'$, the factors in \eqref{eq:pv-finite-window},
after shifting the indices by $L$, therefore have arguments,
up to sign,
\[
\pi c_0(\beta^j-\epsilon_L\epsilon_{L'}\beta^{j-d}).
\]
For $d=62$, the delay data give
$\epsilon_L\epsilon_{L'}=-1$.
We estimate the product directly for $0\le j\le162$.

For all other pairs with $L<L'$, the data give $d\ge124$.
In this case we use
\[
j\in([0,100]\cup[d,d+100])\cap\Z.
\]
On the first interval we have
\[
c_0(1-\epsilon_L\epsilon_{L'}r^d)
\in c_0[1-r^{124},1+r^{124}].
\]
On the second interval,
\eqref{eq:quartic-packet-data} gives
\[
|\langle c_0\beta^j\rangle|
\le|\mathcal A|+c_0r^{43}.
\]
The resulting bound for
$|\varphi_{1/2}(\xi_\lambda-\xi_{\lambda'})|$,
when $\lambda\ne\lambda'$, is
\[
\gamma_-=8.07880666\cdot10^{-8}.
\]

For the sum, including $L=L'$, we have
\[
\xi_\lambda+\xi_{\lambda'}
=\pi c_0(2+\epsilon_Lr^L+\epsilon_{L'}r^{L'})\beta^n.
\]
For $0\le j\le100$, we use
\[
c_0(2+\epsilon_Lr^L+\epsilon_{L'}r^{L'})
\in c_0[2-2r^{124},2+2r^{124}].
\]
For $L\le j\le L+162$, the coefficient of the delayed
terms, up to sign, belongs to
\[
c_0\left(
\{2,1-r^{62},1+r^{124},1+r^{135}\}
\cup[1-r^{186},1+r^{186}]
\right).
\]
Indeed, for $0<d<186$, the delay data give
\[
d\in\{62,124,135\},\qquad
\epsilon_L\epsilon_{L'}=
\begin{cases}
-1,&d=62,\\
1,&d\in\{124,135\}.
\end{cases}
\]
By \eqref{eq:quartic-packet-data}, the error from the term
$2c_0\beta^j$ is at most
$2|\mathcal A|+2c_0r^{43}$.
Using these two disjoint intervals, we obtain the bound
\[
\gamma_+=4.038\cdot10^{-12}
\]
for $|\varphi_{1/2}(\xi_\lambda+\xi_{\lambda'})|$.

For $d>162$, we use the additional interval
$121\le j\le d-40$ in the difference estimate.
Put
\[
\delta_0=|\mathcal A|,\qquad
\eta=2c_0r^{40},\qquad
\omega=\frac7{500000000}.
\]
By \eqref{eq:quartic-packet-data}, for $121\le j\le d-40$,
\[
\left|
\langle c_0(\beta^j-\epsilon_L\epsilon_{L'}\beta^{j-d})\rangle
-\Re(\mathcal A\zeta^j)
\right|\le\eta.
\]
These representatives have modulus below $1/2$.
By \eqref{eq:whole-path-neutral-square},
\[
\begin{aligned}
&\sum_{j=121}^{d-40}
\langle c_0(\beta^j-\epsilon_L\epsilon_{L'}\beta^{j-d})\rangle^2\\
&\qquad\ge(d-160)(\delta_0^2/2-2\delta_0\eta)
-\frac{\delta_0^2}{|1-\zeta^2|}\\
&\qquad\ge\frac{2\omega}{\pi^2}(d-162).
\end{aligned}
\]
The last inequality follows by comparing the slopes and
the values at $d=162$.
Since $\log\cos t\le-t^2/2$ for $|t|<\pi/2$,
\[
\prod_{j=121}^{d-40}
\left|\cos\left(\pi c_0
(\beta^j-\epsilon_L\epsilon_{L'}\beta^{j-d})\right)\right|
\le e^{-\omega(d-162)}.
\]
Consequently,
\begin{equation}\label{eq:pv-first-frequency-bounds}
\begin{aligned}
|\varphi_{1/2}(\xi_\lambda-\xi_{\lambda'})|
&\le\gamma_-
e^{-\omega(|L_\lambda-L_{\lambda'}|-162)_+}
\qquad(\lambda\ne\lambda'),\\
|\varphi_{1/2}(\xi_\lambda+\xi_{\lambda'})|
&\le\gamma_+
\qquad(\lambda,\lambda'\in\mathcal F).
\end{aligned}
\end{equation}
All indices used, before shifting, are at most
$77693155+162<n_0$.
The bounds are checked by
\path{verification/shannon_p1_check_harmonics.py}.

By \eqref{eq:pv-cosine-pair},
\[
\E X^2\le\frac12
\sum_{\lambda,\lambda'\in\mathcal F}b_\lambda b_{\lambda'}
\left(
|\varphi_{1/2}(\xi_\lambda-\xi_{\lambda'})|
+|\varphi_{1/2}(\xi_\lambda+\xi_{\lambda'})|
\right).
\]
Separating the terms $\lambda=\lambda'$ and applying
\eqref{eq:pv-first-frequency-bounds}, we obtain
\begin{equation}\label{eq:pv-first-quadratic}
\begin{aligned}
\E X^2\le V_1^*:=\frac12\bigg(
&(1-\gamma_-)Q+\gamma_+T^2\\
&+\gamma_-\sum_{\lambda,\lambda'\in\mathcal F}
b_\lambda b_{\lambda'}
e^{-\omega(|L_\lambda-L_{\lambda'}|-162)_+}
\bigg).
\end{aligned}
\end{equation}
For the double sum in \eqref{eq:pv-first-quadratic},
we round the unscaled coefficients upwards to multiples
of $2^{-64}$ and order the delays.
For $L-L'>162$ and $s\ge0$, we use
\[
e^{-\omega(L+s-L'-162)}
=e^{-\omega s}e^{-\omega(L-L'-162)}.
\]
The bounds computed by
\path{verification/shannon_p1_check_weights.py}
are multiplied by $\rho_j^2$ on the $j$th interval.

We now estimate $\E\log(1+X)$.
Put
\[
W_*=\sum_{j=n-88}^{n}(2U_j-1)r^j
\]
and
\[
\begin{aligned}
Z&=\sum_{\lambda\in\mathcal F}b_\lambda
e^{\mathrm i(\xi_\lambda(W-W_*)-\alpha_{\lambda,a})},\\
Y&=\Re(e^{\mathrm i\pi c_0\beta^nW_*}Z).
\end{aligned}
\]
By independence of the digits, $Z$ and $W_*$ are independent.
Moreover,
\[
|X|\le T,\qquad |Y|\le|Z|\le T.
\]
By \eqref{eq:pv-long-frequencies}, $|d_\lambda-1|\le r^{124}$.
Hence
\begin{equation}\label{eq:pv-first-carrier-error}
\begin{aligned}
|X-Y|
&\le\pi c_0\beta^n|W_*|
\sum_{\lambda\in\mathcal F}b_\lambda|d_\lambda-1|\\
&\le e_0:=\pi c_0Tr^{124}\sum_{j=0}^{88}\beta^j.
\end{aligned}
\end{equation}
Since $p=1/2$, independence gives
\[
\E e^{\mathrm iq\pi c_0\beta^nW_*}
=\prod_{j=0}^{88}\cos(q\pi c_0\beta^j)
\qquad(q\in\Z).
\]
Put
\[
g_0=1,\qquad
g_q\ge\left|\prod_{j=0}^{88}\cos(q\pi c_0\beta^j)\right|
\quad(1\le q\le12),
\]
and
\[
b_s^*=2^{-s}\sum_{j=0}^{s}\binom{s}{j}g_{|2j-s|}
\qquad(3\le s\le12).
\]
The bounds computed by
\path{verification/shannon_p1_check_carrier.py}
satisfy $g_2<1$.

By independence of $Z$ and $W_*$,
\[
\begin{aligned}
\E(Y^2\mid Z)
&=\frac{|Z|^2}{2}
+\frac12\Re\left(Z^2\E e^{2\mathrm i\pi c_0\beta^nW_*}\right)\\
&\ge\frac{1-g_2}{2}|Z|^2.
\end{aligned}
\]
For any $V_*\ge V_1^*$, \eqref{eq:pv-first-quadratic}
and \eqref{eq:pv-first-carrier-error} give
\[
\E|Z|^2\le\frac{2\E Y^2}{1-g_2}
\le A_*:=\frac{2(\sqrt{V_*}+e_0)^2}{1-g_2}.
\]
For integers $3\le s\le12$, expanding $Y^s$ gives
\[
|\E(Y^s\mid Z)|
\le2^{-s}|Z|^s\sum_{j=0}^{s}\binom{s}{j}g_{|2j-s|}
=b_s^*|Z|^s.
\]
Since $|Y|\le|Z|\le T$, we obtain
\begin{equation}\label{eq:pv-first-moment-bound}
\begin{aligned}
|\E Y^s|&\le A_*b_s^*T^{s-2},
&&3\le s\le12,\\
\E|Y|^s&\le A_*T^{s-2},
&&s\ge13.
\end{aligned}
\end{equation}

By the power series of $\log(1+y)$ for $|y|\le T<1$
and \eqref{eq:pv-first-moment-bound},
\[
\begin{aligned}
\E[\log(1+Y)-Y+Y^2/2]
&\ge-\sum_{s=3}^{12}\frac{|\E Y^s|}{s}
-\sum_{s=13}^{\infty}\frac{\E|Y|^s}{s}\\
&\ge-A_*\left(
\sum_{s=3}^{12}\frac{b_s^*T^{s-2}}s
+\frac{T^{11}}{13(1-T)}
\right).
\end{aligned}
\]
Moreover,
\[
\frac{d}{dx}\left(\log(1+x)-x+\frac{x^2}{2}\right)
=\frac{x^2}{1+x}.
\]
By \eqref{eq:pv-first-carrier-error}, the mean value theorem
and $|X|,|Y|\le T$,
\[
\left|
\left(\log(1+X)-X+\frac{X^2}{2}\right)
-\left(\log(1+Y)-Y+\frac{Y^2}{2}\right)
\right|
\le\frac{e_0(|X|+e_0)^2}{1-T}.
\]
Taking expectations and using $\E X^2\le V_*$, we obtain
\begin{equation}\label{eq:pv-first-log}
\begin{aligned}
\E\log(1+X)
&\ge\E X-\frac{V_*}{2}\\
&\quad-A_*\left(
\sum_{s=3}^{12}\frac{b_s^*T^{s-2}}s
+\frac{T^{11}}{13(1-T)}
\right)
-\frac{e_0(\sqrt{V_*}+e_0)^2}{1-T}.
\end{aligned}
\end{equation}

By \eqref{eq:pv-long-frequencies},
\eqref{eq:pv-long-mean} and \eqref{eq:pv-even-mean},
for $1\le j\le5$, with $m_j=u_j+(l_j-1)/2$,
\[
\begin{aligned}
\sum_{a=u_j}^{u_j+l_j-1}\E X_a(W)
&\ge l_j\sum_{\lambda\in\mathcal F}
b_{\lambda,u_j}e^{-(A_\lambda+\kappa_\lambda m_j)/2}\\
&\qquad\cdot(1+P_{l_j}(\kappa_\lambda)).
\end{aligned}
\]
Summing \eqref{eq:pv-first-log} using only the terms
without $P_{l_j}$ gives the lower bound $G_1^-$
in \eqref{eq:pv-fair-table}.
Moreover, \path{verification/shannon_p1_check_even.py}
verifies
\[
\sum_{j=1}^{5}l_j\sum_{\lambda\in\mathcal F}
b_{\lambda,u_j}e^{-(A_\lambda+\kappa_\lambda m_j)/2}
P_{l_j}(\kappa_\lambda)\ge E_1.
\]
Thus, by \eqref{eq:pv-long-product},
\begin{equation}\label{eq:pv-first-mean-bound}
\E\log R(W)=\sum_{a=0}^{M-1}\E\log(1+X_a(W))
\ge G_1^-+E_1.
\end{equation}

\section*{The mean of $\log R$ for $\beta_2$}

We partition $0\le a<M$ at
$\lfloor M/2^j\rfloor$, $1\le j\le7$,
and subdivide each resulting interval $[u,u+l)$ at
\[
u+\lfloor jl/8\rfloor,\qquad 1\le j\le7.
\]
Writing $n=n_0+a$, we obtain $64$ intervals in $n$.
On each interval $s\le n<s+l$, by \eqref{eq:pv-long-mean},
we take
\begin{equation}\label{eq:pv-second-weights}
\begin{aligned}
\mu_\lambda
&=\frac1l\sum_{n=s}^{s+l-1}e^{-(A_\lambda+\kappa_\lambda n)/2}\\
&=\frac{e^{-(A_\lambda+\kappa_\lambda s)/2}}{l}
\frac{1-e^{-\kappa_\lambda l/2}}
{1-e^{-\kappa_\lambda/2}},\\
b_\lambda
&=2^{-90}\left\lfloor
2^{90}\frac{(\mu_\lambda-\eta_F)_+}{\gamma_F}
\right\rfloor,\qquad \lambda\in F,\quad F\in\{C,A\}.
\end{aligned}
\end{equation}
For $\kappa_\lambda=0$, the quotient in the second line
is understood to be $l$.
Here
\[
\gamma_C=\frac{1258011}{2500000},\qquad
\gamma_A=\frac{501}{1000},\qquad \eta_A=0,
\]
and $\eta_C$ is given by the \texttt{eta\_C} entries in
\path{data/shannon_p2_recipe.json}.
We have $T_{\max}<3/40$.

By \eqref{eq:pv-second-weights},
\[
b_\lambda\mu_\lambda
\ge\eta_Fb_\lambda+\gamma_Fb_\lambda^2
\qquad(\lambda\in F,\ F\in\{C,A\}).
\]
Thus, by \eqref{eq:pv-long-frequencies} and
\eqref{eq:pv-long-mean},
\begin{equation}\label{eq:pv-second-linear}
\begin{aligned}
\sum_{n=s}^{s+l-1}\E X_{n-n_0}(W)
&\ge l\sum_{F\in\{C,A\}}\sum_{\lambda\in F}
b_\lambda\mu_\lambda\\
&\ge l\sum_{F\in\{C,A\}}
(\eta_FT_F+\gamma_FQ_F).
\end{aligned}
\end{equation}

We next estimate $\E X^2$.
Fix $0\le a<M$, put $n=n_0+a$ and write
\[
\xi_\lambda=\pi c_0d_\lambda\beta^n
\qquad(\lambda\in\mathcal F).
\]
For $F\in\{C,A\}$, put
\[
Z_F=\sum_{\lambda\in F}b_\lambda
e^{\mathrm i(\xi_\lambda W-\alpha_{\lambda,a})},
\qquad X=\Re(Z_C+Z_A).
\]
We use the bounds computed by
\path{verification/shannon_p2_ordinary_windows.py}
and recomputed at higher precision by
\path{verification/shannon_p2_ordinary_windows_second.py}.

For two delays $L<L'$ in the same family $F$, put
$d=L'-L$ and $m=m_{L'}-m_L$.
By \eqref{eq:pv-two-delays},
\[
\left|\frac{d\theta}{\pi}-m\right|<
\begin{cases}
1/8,&F=C,\\
1/512,&F=A,
\end{cases}
\qquad \epsilon_L\epsilon_{L'}=(-1)^m.
\]
For $1\le d<640$, we use \eqref{eq:pv-finite-window}
with $0\le j\le d+383$ after shifting by $L$.
The arguments of the factors, up to sign, are
\[
\pi c_F(\beta^j-(-1)^m\beta^{j-d}).
\]
For $F=C$, let $\gamma_d$ denote the resulting bound,
with $\gamma_d=0$ if no pair of delays has difference $d$.
The computed bounds satisfy
\[
\sum_{d=1}^{639}\gamma_d<4.455\cdot10^{-7}.
\]

For $d\ge640$, we use
\[
j\in([0,383]\cup[d,d+383])\cap\Z.
\]
By \eqref{eq:quartic-packet-data}, the errors from omitting
the other term in the two intervals are at most
\[
c_Fr^{640-383},\qquad
2|c_F^{(\zeta)}|+|c_F^{(r)}|r^{640},
\]
respectively, in units of $\pi$.
Here $c_F^{(\xi)}$ denotes the conjugate of $c_F$
under $\beta\mapsto\xi$.

For the sum of two frequencies in the same family,
we use $0\le j\le383$ with coefficient $2c_F$
and error at most $2c_Fr^{1024-383}$.
The resulting bounds are
\begin{equation}\label{eq:pv-second-frequency-bounds}
\begin{aligned}
|\varphi_{1/2}(\xi_\lambda-\xi_{\lambda'})|
&\le
\begin{cases}
\gamma_d,&\lambda,\lambda'\in C,\quad 1\le d<640,\\
1.4\cdot10^{-9},&\lambda,\lambda'\in C,\quad d\ge640,\\
3.174\cdot10^{-6},&\lambda,\lambda'\in A,\quad d>0,
\end{cases}\\
|\varphi_{1/2}(\xi_\lambda+\xi_{\lambda'})|
&\le
\begin{cases}
4\cdot10^{-10},&\lambda,\lambda'\in C,\\
1.344\cdot10^{-9},&\lambda,\lambda'\in A.
\end{cases}
\end{aligned}
\end{equation}

For $F\in\{C,A\}$,
\[
\E|Z_F|^2\le
\sum_{\lambda,\lambda'\in F}b_\lambda b_{\lambda'}
|\varphi_{1/2}(\xi_\lambda-\xi_{\lambda'})|.
\]
Extending the coefficients of $C$ by zero to all $L\in\Z$,
the Cauchy--Schwarz inequality gives
\[
\sum_{L\in\Z}b_Lb_{L+d}
\le\left(\sum_{L\in\Z}b_L^2\right)^{1/2}
\left(\sum_{L\in\Z}b_{L+d}^2\right)^{1/2}
=Q_C.
\]
Separating the diagonal terms and using
\eqref{eq:pv-second-frequency-bounds}, we obtain
\begin{equation}\label{eq:pv-complex-second}
\begin{aligned}
\E|Z_C|^2
&\le(1+2\cdot4.455\cdot10^{-7})Q_C
+1.4\cdot10^{-9}T_C^2,\\
\E|Z_A|^2
&\le Q_A+3.174\cdot10^{-6}T_A^2.
\end{aligned}
\end{equation}
Moreover, \eqref{eq:pv-second-frequency-bounds} gives
\[
|\E Z_C^2|\le4\cdot10^{-10}T_C^2,\qquad
|\E Z_A^2|\le1.344\cdot10^{-9}T_A^2.
\]
Since
\[
\E[(\Re Z_F)^2]
=\frac12(\E|Z_F|^2+\Re\E Z_F^2),
\]
we have
\begin{equation}\label{eq:pv-real-second}
\begin{aligned}
\E[(\Re Z_C)^2]
&\le(1/2+4.455\cdot10^{-7})Q_C
+9\cdot10^{-10}T_C^2,\\
\E[(\Re Z_A)^2]
&\le\frac12Q_A
+\frac{3.174\cdot10^{-6}+1.344\cdot10^{-9}}2T_A^2.
\end{aligned}
\end{equation}

For $\lambda\in C$ and $\lambda'\in A$,
\eqref{eq:pv-two-coefficients} gives
\[
c_A-c_C=c_0r^7(1+r^{23}-r^{249}+r^{256}).
\]
We use $7\le j\le390$ for the difference
and $0\le j\le383$ for the sum.
On an interval ending at $j$, the error is at most
$(c_A+c_C)r^{1024-j}$.

If $|L_\lambda-L_{\lambda'}|\ge1024$, we also use
\[
\min\{L_\lambda,L_{\lambda'}\}
\le j\le\min\{L_\lambda,L_{\lambda'}\}+383,
\]
with error bounded by
\[
\sum_{F\in\{C,A\}}
\left(
2|c_F^{(\zeta)}|+|c_F^{(r)}|r^{1024}
+c_Fr^{1024-383}
\right).
\]
All indices used are at most $2000000000+383<n_0$.
By \eqref{eq:pv-cosine-pair}, the computed bounds satisfy
\[
\begin{aligned}
&|\E[\cos(\xi_\lambda W-\alpha_{\lambda,a})
\cos(\xi_{\lambda'}W-\alpha_{\lambda',a})]|\\
&\qquad\le
\begin{cases}
\gamma_f,&|L_\lambda-L_{\lambda'}|\ge1024,\\
\gamma_c,&|L_\lambda-L_{\lambda'}|<1024,
\end{cases}
\end{aligned}
\]
where
\[
\gamma_f=\frac{1839}{10^{11}},\qquad
\gamma_c=\frac{4231}{500000000}.
\]
For every $\lambda'\in A$,
\[
\#\{\lambda\in C:|L_\lambda-L_{\lambda'}|<1024\}
\le2047.
\]
Consequently,
\begin{equation}\label{eq:pv-second-mixed}
\left|\E[(\Re Z_C)(\Re Z_A)]\right|
\le\gamma_fT_CT_A
+2047(\gamma_c-\gamma_f)h_CT_A.
\end{equation}

Since $X=\Re Z_C+\Re Z_A$,
\eqref{eq:pv-real-second} and \eqref{eq:pv-second-mixed}
give
\begin{equation}\label{eq:pv-second-quadratic}
\begin{aligned}
\E X^2\le V_2^*:={}&
\frac{2511}{5000}Q_C+10^{-9}T_C^2
+\frac12Q_A+\frac{423}{250000000}T_A^2\\
&+2\left(
\gamma_fT_CT_A
+2047(\gamma_c-\gamma_f)h_CT_A
\right).
\end{aligned}
\end{equation}

For the higher moments, write
\[
W=U+r^{n-512}W',\qquad U=W_{n-512},
\]
where $W'\law W$ and $W'$ is independent of $U$.
For $F\in\{C,A\}$, put
\[
z_F(U)=\sum_{\lambda\in F}b_\lambda
e^{\mathrm i(\xi_\lambda U-\alpha_{\lambda,a})},
\qquad |z_F(U)|\le T_F.
\]
We set
\[
Y=\Re\sum_{F\in\{C,A\}}
z_F(U)e^{\mathrm i\pi c_F\beta^{512}W'}.
\]
By \eqref{eq:pv-long-frequencies},
\eqref{eq:pv-two-delays} and $|W'|\le L_\beta$,
\begin{equation}\label{eq:pv-second-carrier-error}
\begin{aligned}
|X-Y|
&\le\pi\beta^{512}|W'|
\sum_{F\in\{C,A\}}\sum_{\lambda\in F}
b_\lambda c_Fr^{L_\lambda}\\
&\le\frac{\pi c_Ar^{512}}{1-r}T
\le\varepsilon T,\qquad \varepsilon=10^{-130}.
\end{aligned}
\end{equation}
Moreover, $|X|,|Y|\le T$.

For $j,k\in\Z$ with $1\le|j|+|k|\le4$,
the numbers $u_{j,k}$ in
\path{data/shannon_p2_profiles.json} satisfy
\[
|\varphi_{1/2}(\pi(jc_C+kc_A)\beta^{512})|
\le u_{j,k},\qquad u_{-j,-k}=u_{j,k}.
\]
These bounds use \eqref{eq:pv-finite-window}
with $I=\{0,\ldots,383\}$.
Put
\[
u_*=\max_{\substack{j,k\in\Z\\|j|+|k|\in\{2,4\}}}u_{j,k}.
\]
Intervals with $T=0$ give $X=0$ and may be omitted.
For $T>0$, we set
\begin{equation}\label{eq:pv-second-moments}
\begin{aligned}
2\lambda_0
&=1-\max(u_{2,0},u_{0,2})-u_{1,1}-u_{1,-1}>0,\\
4\Gamma_3
&=\max\bigl\{
(u_{3,0}+3u_{1,0})T_C\\
&\qquad\quad+3(u_{2,1}+u_{2,-1}+2u_{0,1})T_A,\\
&\qquad\quad
(u_{0,3}+3u_{0,1})T_A\\
&\qquad\quad+3(u_{1,2}+u_{1,-2}+2u_{1,0})T_C
\bigr\},\\
\Gamma_4
&=\frac{3(T_C^4+4T_C^2T_A^2+T_A^4)/8+u_*T^4}
{T_C^2+T_A^2}.
\end{aligned}
\end{equation}

Conditionally on $U$, write $x=|z_C(U)|$ and $y=|z_A(U)|$.
Thus $0\le x\le T_C$ and $0\le y\le T_A$.
Expanding the second moment gives
\[
\begin{aligned}
2\E(Y^2\mid U)
&\ge(1-u_{2,0})x^2+(1-u_{0,2})y^2
-2(u_{1,1}+u_{1,-1})xy\\
&\ge2\lambda_0(x^2+y^2),
\end{aligned}
\]
where the last inequality uses $2xy\le x^2+y^2$.
Similarly, expanding the third moment gives
\[
\begin{aligned}
4|\E(Y^3\mid U)|
&\le(u_{3,0}+3u_{1,0})x^3
+(u_{0,3}+3u_{0,1})y^3\\
&\quad+3(u_{2,1}+u_{2,-1}+2u_{0,1})x^2y\\
&\quad+3(u_{1,2}+u_{1,-2}+2u_{1,0})xy^2\\
&\le4\Gamma_3(x^2+y^2).
\end{aligned}
\]
For the fourth moment, the constant term is
$3(x^4+4x^2y^2+y^4)/8$, so
\[
\E(Y^4\mid U)
\le\frac38(x^4+4x^2y^2+y^4)+u_*(x+y)^4.
\]
The functions
\[
\frac{x^4+4x^2y^2+y^4}{x^2+y^2},
\qquad
\frac{(x+y)^4}{x^2+y^2}
\]
extend continuously to the origin by taking the value zero.
Both are nondecreasing in each variable on $[0,\infty)^2$.
Hence the right-hand side is at most
$\Gamma_4(x^2+y^2)$.
Consequently, with the constants in \eqref{eq:pv-second-moments},
\begin{equation}\label{eq:pv-second-conditional-moments}
\E(Y^2\mid U)\ge\lambda_0(x^2+y^2),
\qquad
|\E(Y^j\mid U)|\le\Gamma_j(x^2+y^2)
\quad(j=3,4).
\end{equation}

We set
\[
C_4=\sum_{j=0}^{20}\frac{T^j}{j+4}
+\frac{T^{21}}{25(1-T)},
\qquad g=\frac{\Gamma_3}{3}+C_4\Gamma_4.
\]
By the power series of $\log(1+x)$,
\[
\log(1+x)\ge x-\frac{x^2}{2}+\frac{x^3}{3}-C_4x^4
\qquad(|x|\le T).
\]
By \eqref{eq:pv-second-carrier-error} and the mean value theorem,
\[
|X^j-Y^j|\le j\varepsilon T^j
\qquad(j=2,3,4).
\]
Using \eqref{eq:pv-second-conditional-moments} and
\eqref{eq:pv-second-quadratic}, we obtain
\[
\E(x^2+y^2)
\le\frac{\E Y^2}{\lambda_0}
\le\frac{V_2^*+2\varepsilon T^2}{\lambda_0}.
\]
Moreover,
\[
\E\left(\frac{X^3}{3}-C_4X^4\right)
\ge-g\E(x^2+y^2)-\varepsilon(T^3+4C_4T^4).
\]
Consequently,
\begin{equation}\label{eq:pv-second-log}
\E\log(1+X)\ge\E X-
\left(\frac12+\frac g{\lambda_0}\right)V_2^*
-\varepsilon\left(
\frac{2T^2g}{\lambda_0}+T^3+4C_4T^4
\right).
\end{equation}
The last parenthesis is less than one on each interval.
Summing \eqref{eq:pv-second-log} and using
\eqref{eq:pv-second-linear}, we obtain from
\path{verification/shannon_p2_assemble.py}
and \eqref{eq:pv-fair-table} that
\begin{equation}\label{eq:pv-second-mean-bound}
\E\log R(W)=\sum_{a=0}^{M-1}\E\log(1+X_a(W))
\ge G_2^-.
\end{equation}
Here $E_2=0$, since \eqref{eq:pv-second-weights}
uses the exact geometric sum.

\section*{The constant coefficient}

By \eqref{eq:pv-long-frequencies} and
\eqref{eq:pv-two-coefficients},
\[
d_\lambda=
\begin{cases}
1+\epsilon_Lr^L,&i=1,\\
(1-r^7)(1+r^{256})(1+\epsilon_Lr^L),
&i=2,\ \lambda\in C,\\
(1+r^{30})(1+\epsilon_Lr^L),
&i=2,\ \lambda\in A.
\end{cases}
\]
Thus each $d_\lambda$ is a sum of at most $v$ terms
of the form $\pm r^j$, $0\le j\le L_*$, where
\[
\begin{array}{c|rrr}
i&v&L_*&n_0-L_*\\\hline
1&2&77693155&256\\
2&8&2000000263&377
\end{array}
\]

By \eqref{eq:pv-long-product}, every nonzero angular
frequency $\xi$ in the expansion of $R$ has the form
\begin{equation}\label{eq:pv-frequency-form}
\xi=\pi c_0\sum_{a\in J}\epsilon_a d_{\lambda_a}\beta^{n_0+a}
=\pi c_0\beta^{n_0-L_*}y,
\end{equation}
where $J\subseteq\{0,\ldots,M-1\}$,
$\epsilon_a\in\{-1,1\}$, $\lambda_a\in\mathcal F$ and
\[
y=\sum_{a\in J}\epsilon_a\beta^{a+L_*}d_{\lambda_a}
\in\Z[\beta]\setminus\{0\}.
\]
Since $a+L_*-j\ge a$ for $0\le j\le L_*$,
\[
|y^{(r)}|\le v\sum_{a=0}^{M-1}r^a\le\frac{v}{1-r},
\qquad
|y^{(\zeta)}|\le vM.
\]
As in the proof of Lemma~\ref{lem:endpoint-separation},
\[
1\le
|y|\,|y^{(r)}|\,|y^{(\zeta)}|^2
\le\frac{v^3M^2}{1-r}|y|.
\]
Hence
\[
|y|\ge\frac{1-r}{v^3M^2}.
\]

We use the finite bounds
\[
\begin{cases}
c_0^2\beta^{512}>200N^7,&i=1,\\
c_0^2\beta^{754}>2\cdot1280^2N^7,&i=2.
\end{cases}
\]
In both cases,
\[
c_0^2\beta^{2(n_0-L_*)}>3v^6N^7.
\]
By \eqref{eq:quartic-bounds}, $r<3/5$.
Since $M<N$ and $T_{\max}<1/9$,
\[
\frac{\pi^2c_0^2\beta^{2(n_0-L_*)}(1-r)^2}
{2N^2v^6M^4}
>
\frac{6\pi^2}{25}N
>(1+T_{\max})M.
\]
Consequently, by \eqref{eq:pv-frequency-form},
\begin{equation}\label{eq:pv-frequencies-separated}
\frac{\xi^2}{2N^2}
\ge\frac{\pi^2c_0^2\beta^{2(n_0-L_*)}(1-r)^2}
{2N^2v^6M^4}
>(1+T_{\max})M.
\end{equation}

Take $d_{\max}=\max_{\lambda\in\mathcal F}d_\lambda$.
By \eqref{eq:pv-long-frequencies} and
\eqref{eq:pv-two-coefficients},
\[
c_0d_{\max}\le
\begin{cases}
c_0(1+r^{124}),&i=1,\\
c_A(1+r^{1024}),&i=2.
\end{cases}
\]
The defining polynomials give
$1.72208<\beta_1<1.72209$ and
$1.88320<\beta_2<1.88321$.
Hence $c_0d_{\max}<0.00835$ for $\beta_1$
and $c_0d_{\max}<0.00752$ for $\beta_2$.
We use $T_{\max}<0.060299$ and $T_{\max}<3/40$,
respectively.
With $\pi<22/7$ and $\sqrt{1-T_{\max}^2}>0.99$,
\eqref{eq:pv-grid-cost} and
\eqref{eq:quartic-log-comparison} with $m=40$ give
\begin{equation}\label{eq:pv-grid-cost-bound}
C_{N_1}<1.5631<C_1^+,\qquad
C_{N_2}<1.4509<C_2^+,
\end{equation}
where $C_i^+$ is given in \eqref{eq:pv-fair-table}.
The programs for the two bases are
\path{verification/shannon_p1_check_carrier.py} and
\path{verification/shannon_p2_assemble.py}, respectively.

The constant coefficient of $R$ need not be one.
We now obtain $P$ by omitting terms from the expansion
in \eqref{eq:pv-long-product}.

\begin{lemma}\label{lem:pv-long-estimates}
For $N_i$ in \eqref{eq:pv-long-lengths} and the
constants in \eqref{eq:pv-fair-table},
\begin{equation}\label{eq:pv-fair-grid-bounds}
H_1(J_{N_i})\le N_i\log\beta_i-G_i^--E_i+B_i^++C_i^+
\qquad(i=1,2).
\end{equation}
\end{lemma}

\begin{proof}
For $\beta_1$, we write $C=\mathcal F$ and $A=\varnothing$.
For $F\in\{C,A\}$ and $0\le a<M$, set
\begin{equation}\label{eq:pv-word-terms}
Z_{F,a}(x)=\sum_{\lambda\in F}b_{\lambda,a}
e^{\mathrm i(\pi c_0d_\lambda\beta^{n_0+a}x-\alpha_{\lambda,a})}.
\end{equation}
By \eqref{eq:pv-long-product},
\[
1+X_a=\sum_{s\in\{0,\pm C,\pm A\}}Y_{a,s},
\qquad
Y_{a,0}=1,\quad
Y_{a,+F}=\frac{Z_{F,a}}2,\quad
Y_{a,-F}=\frac{\overline{Z_{F,a}}}2.
\]
For $\beta_1$, we omit the symbols $\pm A$.
For a word $w=w_1\cdots w_d$ of length $d\le m$, put
\[
Y_{m,w}^*=\prod_{j=1}^dY_{m-j,w_j}
\qquad(1\le d\le m\le M).
\]

Starting from $x_0=0$, we compute the frequencies
of $Y_{m,w}^*$ by the recursion
\begin{equation}\label{eq:pv-residual}
x_j=
\begin{cases}
\beta x_{j-1}+\sigma d_{\lambda_j},
&w_j=\sigma F,\ \lambda_j\in F,\ \sigma\in\{-1,1\},\\
\beta x_{j-1},&w_j=0,
\end{cases}
\qquad 1\le j\le d.
\end{equation}
The corresponding angular frequency is
$\pi c_0\beta^{n_0+m-d}x_d$.
Choose $E_*\ge d_{\max}/(\beta-1)$. Then
\[
|x|\ge E_*
\quad\Longrightarrow\quad
|\beta x+\sigma d_\lambda|
\ge\beta E_*-d_{\max}\ge E_*.
\]
Thus no continuation of \eqref{eq:pv-residual}
can reach zero once $|x|\ge E_*$.

We consider the tree of words with $w_1\ne0$.
In \eqref{eq:pv-residual}, we replace the possible
values of $d_\lambda$ in each family by an enclosing
interval. We stop at a word if its resulting interval
satisfies the threshold condition throughout
($|x|\ge E_*$ for $\beta_1$ and $|x|>E_*$ for $\beta_2$),
contains zero, or if the word has eight nonzero symbols.

Let $\mathcal I$ be the set of nonempty internal words
and $\mathcal B$ the set of terminal words not satisfying
the threshold condition. For $F\in\{C,A\}$, put
\[
k_F(w)=\#\{1\le j\le |w|:w_j\in\{-F,+F\}\},
\qquad
P_i^*(x,y)=\sum_{w\in\mathcal B}
\left(\frac{x}{2}\right)^{k_C(w)}
\left(\frac{y}{2}\right)^{k_A(w)}.
\]
The following bounds hold, with $D$ the maximum
length of the words in the tree:
\begin{equation}\label{eq:pv-omitted-words}
\begin{aligned}
P_1^*(x,y)
&=\frac{x^5}{16}+\frac{x^6}{32}
+\frac{x^7}{64}+\frac{23x^8}{16},
&D&=19,\\
P_2^*(x,y)
&\preceq\frac{x^6}{32}+13x^2(x+y)^6
+\frac{y^6}{32}+6xy^7+y^8,
&D&=37,
\end{aligned}
\end{equation}
where $\preceq$ denotes coefficientwise comparison.

For $\beta_1$, we use
$d_\lambda\in[1-10^{-12},1+10^{-12}]$.
In \path{data/shannon_p1_integer_frontiers.json}, the endpoints
in \nolinkurl{root_integer_bracket}, divided by \texttt{scale},
enclose $\beta_1$. The quotient of \nolinkurl{escape_upper_integer}
by \texttt{scale} is $E_*$.
The fields \texttt{polynomial} and \texttt{max\_depth}
in \texttt{base} specify $P_1^*$ and $D$, respectively.

For $\beta_2$, the corresponding intervals and $E_*$
are given by \texttt{root}, \texttt{digit\_C},
\texttt{digit\_A} and \texttt{escape}
in \path{data/shannon_p2_mixed_tree.json}.
The polynomial $P_2^*$ is the sum of
\texttt{BC}, \texttt{BA} and \texttt{Bq}.
In \eqref{eq:pv-residual}, the interval endpoints
are rounded outwards to multiples of $10^{-21}$
and $2^{-192}$ for $\beta_1$ and $\beta_2$, respectively.
Every terminal word whose interval contains zero
belongs to $\mathcal B$.

For $1\le m\le M$, let $\mathcal S_m$ consist of
the terminal words outside $\mathcal B$ of length
at most $m$ and the words in $\mathcal I$ of length $m$.
We define
\begin{equation}\label{eq:pv-pruned-polynomial}
\widetilde R_0=1,\qquad
\widetilde R_m=\widetilde R_{m-1}
+\sum_{w\in\mathcal S_m}
Y_{m,w}^*\widetilde R_{m-|w|}
\qquad(1\le m\le M).
\end{equation}
Opposite signs give conjugate terms, so
$\widetilde R_m$ is real.
For a terminal word in $\mathcal S_m$, no continuation
can reach zero. For an internal word in $\mathcal S_m$,
$|w|=m$ and its interval excludes zero.
Thus all terms in the sum in
\eqref{eq:pv-pruned-polynomial} have nonzero frequency.
By induction, the constant coefficient of
$\widetilde R_m$ is one.

The polynomial $\widetilde R_M$ retains a subset
of the terms in the expansion of $R$. Hence the
sum of the absolute values of its coefficients is
at most $(1+T_{\max})^M$, and its nonzero frequencies
satisfy \eqref{eq:pv-frequencies-separated}.

Put
\[
D_m^*=\widetilde R_m-(1+X_{m-1})\widetilde R_{m-1}
\qquad(1\le m\le M).
\]
At each internal word of length $d<m$, we substitute
\[
\widetilde R_{m-d}
=(1+X_{m-d-1})\widetilde R_{m-d-1}+D_{m-d}^*.
\]
Expanding until a terminal word is reached or $d=m$,
and using \eqref{eq:pv-pruned-polynomial}, we obtain
\begin{equation}\label{eq:pv-polynomial-difference}
D_m^*
=-\sum_{\substack{w\in\mathcal B\\|w|\le m}}
Y_{m,w}^*\widetilde R_{m-|w|}
-\sum_{\substack{w\in\mathcal I\\|w|<m}}
Y_{m,w}^*D_{m-|w|}^*.
\end{equation}

We take
\[
(c_*,t,u,\eta)=
\begin{cases}
(0.935,0.0603,0,1/4),&i=1,\\
(0.92,3/40,1/100,1/2),&i=2.
\end{cases}
\]
Recall that $T_{\max}\le t$. We also have
$T_{A,a}\le u$ for $0\le a<M$.
Indeed, for family $A$ at $\beta_2$,
the value of $E$ in \path{data/shannon_p2_profiles.json}
gives $A_\lambda\ge2E>24$.
By \eqref{eq:pv-second-weights},
\[
T_{A,a}\le\frac{389e^{-12}}{\gamma_A}<\frac1{100}.
\]

In an internal word of length at least two,
$w_2$ is nonzero and has sign opposite to $w_1$.
For $\beta_2$, if $|w|\ge3$, then $w_3$ is nonzero
and has the same sign as $w_2$.
Indeed, the enclosing intervals give
$0.98<d_\lambda<1.01$, and by
\eqref{eq:quartic-bounds},
\[
\frac53\cdot0.98>1.52>E_*
\qquad(i=1),
\]
\[
\frac{15}{8}
\left(\frac{15}{8}\cdot0.98-1.01\right)
>1.16>E_*
\qquad(i=2).
\]
Since
\[
\sum_{F\in\{C,A\}}|Y_{a,\pm F}|\le\frac t2,
\qquad
\sum_{s\in\{0,\pm C,\pm A\}}|Y_{a,s}|\le1+t,
\]
we obtain, with $j=i+1$,
\begin{equation}\label{eq:pv-internal}
\sum_{\substack{w\in\mathcal I\\|w|=d}}|Y_{m,w}^*|
\le a_d:=
\frac{t^{\min(d,j)}}{2^{\min(d,j)-1}}
(1+t)^{(d-j)_+}
\qquad(1\le d\le m).
\end{equation}
Summing the geometric progression gives
\[
\sum_{d=1}^{D-1}a_dc_*^{-d}<\eta
\qquad(i=1,2).
\]

We prove by induction that
$\widetilde R_m\ge c_*\widetilde R_{m-1}>0$.
Assume this holds at the preceding indices and put
\[
e_m=\frac{|D_m^*|}{\widetilde R_{m-1}},
\qquad
H_m=\sum_{\substack{w\in\mathcal B\\|w|\le m}}
|Y_{m,w}^*|.
\]
By the induction hypothesis,
\[
\frac{\widetilde R_{m-d}}{\widetilde R_{m-1}}
\le c_*^{1-d}\qquad(1\le d\le m),
\]
and
\[
\frac{|D_{m-d}^*|}{\widetilde R_{m-1}}
\le c_*^{-d}e_{m-d}\qquad(1\le d<m).
\]
Equations \eqref{eq:pv-polynomial-difference}
and \eqref{eq:pv-internal} therefore give
\begin{equation}\label{eq:pv-pruned-error}
e_m\le c_*^{1-D}H_m+
\sum_{d=1}^{\min(D-1,m-1)}a_dc_*^{-d}e_{m-d}.
\end{equation}
Since $H_m\le P_i^*(t,u)$,
\eqref{eq:pv-omitted-words} and
\eqref{eq:pv-pruned-error} yield inductively
\[
e_m\le\frac{c_*^{1-D}P_i^*(t,u)}{1-\eta}
<1-t-c_*.
\]
Consequently,
\begin{equation}\label{eq:pv-pruned-positive}
\frac{\widetilde R_m}{\widetilde R_{m-1}}
\ge1-t-e_m>c_*
\qquad(1\le m\le M).
\end{equation}

By the mean value theorem and
\eqref{eq:pv-pruned-positive},
\[
\left|
\log\frac{\widetilde R_m}{\widetilde R_{m-1}}
-\log(1+X_{m-1})
\right|\le\frac{e_m}{c_*}.
\]
Summing over $1\le m\le M$ gives
\[
|\log\widetilde R_M-\log R|
\le\frac1{c_*}\sum_{m=1}^M e_m.
\]
For $I=I_{J_N}$, taking suprema in
\eqref{eq:pv-pruned-error} and summing over $m$
yields
\[
(1-\eta)\sum_{m=1}^M\sup_{x\in I}e_m(x)
\le c_*^{1-D}\sum_{m=1}^M\sup_{x\in I}H_m(x).
\]
Since $W\in I$, by \eqref{eq:pv-grid-cost},
\begin{equation}\label{eq:pv-pruned-cell}
\inf_{x\in I}\log\widetilde R_M(x)
\ge\log R(W)-b_N
-\frac{c_*^{-D}}{1-\eta}
\sum_{m=1}^M\sup_{x\in I}H_m(x).
\end{equation}

For each $w\in\mathcal B$, choose two positions
of symbols $\pm C$ if $k_C(w)\ge2$, and two positions
of symbols $\pm A$ otherwise.
Such positions exist by \eqref{eq:pv-omitted-words}.
Using
\[
|zz'|\le\frac{|z|^2+|z'|^2}{2},
\qquad
|Z_{C,a}|\le t,\qquad |Z_{A,a}|\le u,
\]
we bound the product of the factors at the two
chosen positions by the average of their squares.
For each fixed position $j$ in $w$, the indices
$m-j$, $|w|\le m\le M$, are distinct and belong
to $\{0,\ldots,M-1\}$.

Thus, by \eqref{eq:pv-omitted-words},
\begin{equation}\label{eq:pv-cell-pair}
\begin{aligned}
\sum_{m=1}^M\sup_{x\in I}H_m(x)
&\le p_i\sum_{a=0}^{M-1}\sup_{x\in I}|Z_{C,a}(x)|^2
+q_i\sum_{a=0}^{M-1}T_{A,a}^2,\\
p_1&=\frac{P_1^*(t,0)}{t^2},\qquad q_1=0,\\
p_2&=\frac{t^4}{32}+13(t+u)^6,\qquad
q_2=\frac{u^4}{32}+6tu^5+u^6.
\end{aligned}
\end{equation}
Indeed, the monomials in \eqref{eq:pv-omitted-words}
with $C$-degree at least two are divided by $t^2$,
and the remaining monomials by $u^2$ when $i=2$.

By \eqref{eq:pv-word-terms},
\[
\sup_{x\in I}|Z_{C,a}(x)-Z_{C,a}(W)|
\le\pi c_0d_{\max}t r^{N-n_0-a}.
\]
Since $c_0d_{\max}<1$, $N=n_0+M+2$ and
$(x+y)^2\le1.1x^2+11y^2$, we have
\begin{equation}\label{eq:pv-grid-moment}
\begin{aligned}
\sum_{a=0}^{M-1}\E\sup_{x\in I}|Z_{C,a}(x)|^2
&\le1.1\sum_{a=0}^{M-1}\E|Z_{C,a}(W)|^2
+11(\pi t)^2\frac{r^6}{1-r^2}\\
&\le1.1\sum_{a=0}^{M-1}\E|Z_{C,a}(W)|^2+1.
\end{aligned}
\end{equation}

For $\beta_1$, by \eqref{eq:pv-first-frequency-bounds},
\[
\E|Z_{C,a}(W)|^2\le Q_{C,a}+\gamma_-t^2
\qquad(0\le a<M).
\]
The \texttt{scaled\_cap} values computed by
\path{verification/shannon_p1_check_weights.py}
give $Q_{C,a}\le2\cdot10^{-7}t$.
Since $M_1<7\cdot10^{10}$,
\eqref{eq:pv-grid-moment} yields
\[
\sum_{a=0}^{M-1}\E\sup_{x\in I}|Z_{C,a}(x)|^2
\le1.1M(2\cdot10^{-7}t+\gamma_-t^2)+1<1000.
\]
Moreover, by \eqref{eq:pv-omitted-words}
and \eqref{eq:pv-cell-pair},
\[
\frac{1000c_*^{-19}p_1}{1-\eta}<0.09<B_1^+.
\]
Combining \eqref{eq:pv-first-mean-bound},
\eqref{eq:pv-pruned-cell} and
\eqref{eq:pv-cell-pair}, we obtain
\begin{equation}\label{eq:pv-first-cell}
\E\inf_{x\in I}\log\widetilde R_M(x)
\ge G_1^-+E_1-b_N-B_1^+.
\end{equation}

For $\beta_2$, by Cauchy--Schwarz,
\[
T_{C,a}^2\le249999873 Q_{C,a}.
\]
Hence \eqref{eq:pv-complex-second} gives
\[
\E|Z_{C,a}(W)|^2\le1.36Q_{C,a}.
\]
By \eqref{eq:pv-grid-moment},
\[
\sum_{a=0}^{M-1}\E\sup_{x\in I}|Z_{C,a}(x)|^2
\le1.5\sum_{a=0}^{M-1}Q_{C,a}+1.
\]

Comparing \eqref{eq:pv-real-second} and
\eqref{eq:pv-second-mixed} with
\eqref{eq:pv-second-quadratic}, and using
\[
\frac{2511}{5000}
-\left(\frac12+4.455\cdot10^{-7}\right)
>2\cdot10^{-3},
\]
\[
\frac{423}{250000000}
-\frac{3.174\cdot10^{-6}+1.344\cdot10^{-9}}2
>10^{-7},
\]
we obtain
\begin{equation}\label{eq:pv-second-saving}
\E X_a(W)^2
\le V_2^*-2\cdot10^{-3}Q_{C,a}
-10^{-7}T_{A,a}^2.
\end{equation}
In the derivation of \eqref{eq:pv-second-log},
we replace the upper bound $V_2^*$ for $\E X^2$
by the right-hand side of \eqref{eq:pv-second-saving}.
Since $1/2+g/\lambda_0\ge1/2$, summing over $a$ improves
\eqref{eq:pv-second-mean-bound} to
\begin{equation}\label{eq:pv-log-improvement}
\E\log R(W)\ge G_2^-
+\sum_{a=0}^{M-1}
\bigl(10^{-3}Q_{C,a}+5\cdot10^{-8}T_{A,a}^2\bigr).
\end{equation}
By \eqref{eq:pv-cell-pair},
\[
\frac{c_*^{-D}}{1-\eta}=2c_*^{-37}<45,
\]
\[
45\cdot1.5p_2<10^{-3},\qquad
45q_2<5\cdot10^{-8},\qquad
45p_2<10^{-3}.
\]
Combining \eqref{eq:pv-pruned-cell},
\eqref{eq:pv-cell-pair} and
\eqref{eq:pv-log-improvement}, we obtain
\begin{equation}\label{eq:pv-second-cell-entropy}
\E\inf_{x\in I}\log\widetilde R_M(x)
\ge G_2^--b_N-10^{-3}
\ge G_2^-+E_2-b_N-B_2^+.
\end{equation}

Applying \eqref{eq:pv-long-grid} with
$P=\widetilde R_M$ and using
\eqref{eq:pv-grid-cost},
\eqref{eq:pv-first-cell} and
\eqref{eq:pv-second-cell-entropy}, we obtain
\[
\begin{aligned}
H_1(J_{N_i})
&\le N_i\log\beta_i
-\E\inf_{x\in I}\log\widetilde R_M(x)+C_{N_i}-b_N\\
&\le N_i\log\beta_i-G_i^--E_i+B_i^++C_{N_i}\\
&\le N_i\log\beta_i-G_i^--E_i+B_i^++C_i^+,
\end{aligned}
\]
where the last inequality follows from
\eqref{eq:pv-grid-cost-bound}.
\end{proof}
\section*{The entropy of the shorter sum}

Recall that $k=131072$. In \eqref{eq:difference-walk},
we take $p=1/2$ and write
\[
Q_n=Q_n(1/2)\quad(n\ge1),\qquad E_k=\{Z_k=0\}.
\]
By \eqref{eq:collision-return},
\begin{equation}\label{eq:pv-short-return}
\Prob(E_k)=Q_k\ge2^{-k}>0.
\end{equation}

\begin{lemma}\label{lem:pv-short-collision}
For $\beta=\beta_i$ and $R_i$ in \eqref{eq:pv-fair-table},
\begin{equation}\label{eq:pv-short-collision}
H_{2,1/2}(k)-k\log\beta
=-\log(\beta^kQ_k)>R_i
\qquad(i=1,2).
\end{equation}
\end{lemma}

\begin{proof}
By \eqref{eq:pv-short-return} and the estimate preceding
\eqref{eq:midpoint-coefficient} in the proof of
Lemma~\ref{lem:midpoint-gaussian},
\begin{equation}\label{eq:pv-bridge-mgf}
\E\left[
\exp\left(\sum_{j=0}^{k-1}u_j\Delta_j\right)
\,\middle|\,E_k\right]
\le\prod_{j=0}^{k-1}\cosh u_j
\qquad(u\in\R^k).
\end{equation}
Put
\[
M_t=\sum_{j=0}^{t-1}\zeta^{-j}\Delta_j
\qquad(0\le t\le k).
\]
By \eqref{eq:collision-return},
\[
|M_t|=|Z_t^{(\zeta)}|,
\qquad M_0=M_k=0\quad\text{on }E_k.
\]

For integers $0\le h<h+t<h+L\le k$, set
\[
a=1-\frac tL,\qquad b=\frac tL,\qquad
Y=M_{h+t}-aM_h-bM_{h+L}.
\]
Then
\begin{equation}\label{eq:pv-bridge-increment}
Y=a\sum_{j=h}^{h+t-1}\zeta^{-j}\Delta_j
-b\sum_{j=h+t}^{h+L-1}\zeta^{-j}\Delta_j.
\end{equation}
For $m\in\{2,4,6\}$, put
\[
A_m=ta^m+(L-t)b^m,\qquad B_m=a^m+b^m,
\qquad 0<d_m\le|1-\zeta^m|.
\]
We define
\begin{equation}\label{eq:pv-circular-coefficients}
\begin{aligned}
A&=A_2+\frac{2B_2}{d_2},\\
B&=\max\left\{0,\frac{3A_4}{8}
-\left(\frac1{d_2}+\frac1{4d_4}\right)B_4\right\},\\
C&=\min\left\{A_6,\frac{5A_6}{16}
+\left(\frac{15}{16d_2}+\frac3{8d_4}
+\frac1{16d_6}\right)B_6\right\}.
\end{aligned}
\end{equation}

For $\varphi\in\R$, write
$\Re(e^{-\mathrm i\varphi}Y)=\sum_{j=0}^{k-1}u_j\Delta_j$.
By \eqref{eq:pv-bridge-increment},
\[
u_j=
\begin{cases}
a\Re(e^{-\mathrm i\varphi}\zeta^{-j}),
&h\le j<h+t,\\
-b\Re(e^{-\mathrm i\varphi}\zeta^{-j}),
&h+t\le j<h+L,\\
0,&\text{otherwise}.
\end{cases}
\]
For $m,q\in\{2,4,6\}$ with $q\le m$,
\[
\left|
a^m\sum_{j=h}^{h+t-1}\zeta^{qj}
+b^m\sum_{j=h+t}^{h+L-1}\zeta^{qj}
\right|\le\frac{2B_m}{d_q}.
\]
Expanding $\cos^m$ for $m=2,4,6$ and using
\eqref{eq:pv-circular-coefficients}, we obtain
\begin{equation}\label{eq:pv-circular-powers}
\sum_{j=0}^{k-1}u_j^2\le\frac A2,\qquad
\sum_{j=0}^{k-1}u_j^4\ge B,\qquad
\sum_{j=0}^{k-1}u_j^6\le C.
\end{equation}

For $x\in\R$,
\[
\log\cosh x
\le\min\left\{\frac{x^2}{2},
\frac{x^2}{2}-\frac{x^4}{12}+\frac{x^6}{45}\right\}.
\]
The second bound follows from the product
\[
\cosh x=\prod_{j=1}^{\infty}
\left(1+\frac{4x^2}{\pi^2(2j-1)^2}\right)
\]
and $\log(1+y)\le y-y^2/2+y^3/3$ for $y\ge0$.
Hence, by \eqref{eq:pv-bridge-mgf}
and \eqref{eq:pv-circular-powers},
\[
\E\left[
e^{\lambda\Re(e^{-\mathrm i\varphi}Y)}
\mid E_k\right]\le e^{\Psi(\lambda)}
\qquad(\lambda>0),
\]
where
\[
\Psi(\lambda)=\frac{A\lambda^2}{4}
+\min\left\{0,-\frac{B\lambda^4}{12}
+\frac{C\lambda^6}{45}\right\}.
\]
Writing
\[
I_0(x)=\frac1{2\pi}\int_0^{2\pi}e^{x\cos\varphi}\,d\varphi
=\sum_{j=0}^{\infty}\frac{(x^2/4)^j}{(j!)^2},
\]
we obtain
\[
\E[I_0(\lambda|Y|)\mid E_k]
=\frac1{2\pi}\int_0^{2\pi}
\E[e^{\lambda\Re(e^{-\mathrm i\varphi}Y)}\mid E_k]
\,d\varphi
\le e^{\Psi(\lambda)}.
\]
Since $I_0$ is increasing on $[0,\infty)$,
Markov's inequality gives
\begin{equation}\label{eq:pv-circular-tail}
\Prob(|Y|>R\mid E_k)
\le\min\left\{1,\frac{e^{\Psi(\lambda)}}{I_0(\lambda R)}\right\}
\qquad(R>0,\ \lambda>0).
\end{equation}
Moreover, by \eqref{eq:pv-bridge-increment},
\begin{equation}\label{eq:pv-bridge-deterministic}
|Y|\le ta+(L-t)b=\frac{2t(L-t)}L.
\end{equation}
We denote the bound in \eqref{eq:pv-circular-tail}
by $\varepsilon(L,t,R)$ for a chosen $\lambda>0$,
and set $\varepsilon(L,t,R)=0$ if
$2t(L-t)/L\le R$.

Put $d=1024$ and $u=541/8$. On $E_k$, if
\[
|M_{jd}|\le600-u\qquad(1\le j<k/d),
\]
the linear interpolant through the points
$(jd,M_{jd})$, $0\le j\le k/d$,
has modulus at most $600-u$.
On each interval $[hd,(h+1)d]$, $0\le h<k/d$,
we estimate the deviations from this interpolant at
\[
hd+3j\qquad
\left(1\le j\le\left\lfloor\frac{d-1}{3}\right\rfloor\right).
\]
If these deviations are at most $u-4/3$,
then $|M_{hd+3j}|\le600-4/3$.
Between consecutive such points, including the endpoints,
the deviation from their linear interpolant is at most
\[
\max_{\substack{1\le L\le3\\0\le t\le L}}
\frac{2t(L-t)}L=\frac43,
\]
where $L$ and $t$ are integers, by
\eqref{eq:pv-bridge-deterministic}.
Consequently, by \eqref{eq:pv-circular-tail},
\begin{equation}\label{eq:pv-all-time}
\begin{aligned}
\Prob\left(\max_{0\le j\le k}|M_j|>600
\,\middle|\,E_k\right)
&\le\sum_{j=1}^{k/d-1}\varepsilon(k,jd,600-u)\\
&\quad+\frac{k}{d}
\sum_{j=1}^{\lfloor(d-1)/3\rfloor}
\varepsilon(d,3j,u-4/3)
<\eta_i,
\end{aligned}
\end{equation}
where
\[
\eta_1=0.070151525551536064,\qquad
\eta_2=0.070104155416647499.
\]
The rational choices of $\lambda$ are given in
\path{data/shannon_prefix_p1_eta_rows.csv} and
\path{data/shannon_prefix_p2_eta_rows.csv},
respectively. The comparisons use lower bounds for
$|1-\zeta^m|$, $m\in\{2,4,6\}$, on the grid
$10^{-35}\Z$, upper bounds for $e^{\Psi(\lambda)}$ and
\[
I_0(x)\ge\sum_{j=0}^{511}\frac{(x^2/4)^j}{(j!)^2}.
\]

By \eqref{eq:midpoint-constants}
and \eqref{eq:midpoint-real-bounds}, on
$E_k\cap\{\max_{0\le j\le k}|M_j|\le600\}$,
every state $Z_j$ belongs to
\begin{equation}\label{eq:pv-short-state-set}
\left\{x\in\Ord:
|x|<a_\beta,\ |x^{(r)}|<L_\beta,\
|\Re x^{(\zeta)}|\le600,\
|\Im x^{(\zeta)}|\le600\right\}.
\end{equation}
We retain all states in \eqref{eq:pv-short-state-set},
including undecided boundary cases, and denote
the resulting set by $\mathcal D$.

Let $\sigma$ be as in
Lemma~\ref{lem:quartic-stopped-comparison}
and put $\mathcal Jx=-r\sigma(x)$.
By \eqref{eq:midpoint-constants},
\[
|\mathcal Jx|=r|x^{(r)}|,\qquad
|(\mathcal Jx)^{(r)}|=\beta|x|,\qquad
|(\mathcal Jx)^{(\zeta)}|=|x^{(\zeta)}|.
\]
In particular, $\mathcal J$ interchanges the two
real-coordinate bounds in \eqref{eq:pv-short-state-set}.
By \eqref{eq:quartic-edge-reversal},
\[
y=\beta x+\delta
\quad\Longleftrightarrow\quad
\mathcal Jx=\beta\mathcal Jy+\delta
\qquad(\delta\in\{-1,0,1\}).
\]
Thus, for $l=k/2$, on
$E_k\cap\{\max_{0\le j\le k}|M_j|\le600\}$,
both paths
\[
(Z_0,\ldots,Z_l),\qquad
(\mathcal JZ_k,\ldots,\mathcal JZ_l)
\]
start at zero and remain in $\mathcal D$.

For $0\le j\le l$, put
\[
P_j^{\mathcal D}(x)
=\Prob(Z_j=x,\ Z_s\in\mathcal D\ (0\le s\le j)).
\]
Let $B_\beta=\lceil2^{36}\beta\rceil$ and
$v_0(x)=2^{55}\mathbf1_{\{x=0\}}$.
For $y\in\mathcal D$ and $0\le j<l$, we define
\begin{equation}\label{eq:pv-short-recurrence}
v_{j+1}(y)=
\left\lceil\frac{B_\beta}{2^{38}}
\bigl(v_j(r(y+1))+2v_j(ry)+v_j(r(y-1))\bigr)\right\rceil,
\end{equation}
with $v_j(x)=0$ for $x\notin\mathcal D$.
Since $B_\beta/2^{38}\ge\beta/4$, by induction,
\begin{equation}\label{eq:pv-short-recurrence-bound}
\beta^jP_j^{\mathcal D}(x)
\le2^{-55}v_j(x)
\qquad(x\in\Ord,\ 0\le j\le l).
\end{equation}

By \eqref{eq:pv-short-return},
\eqref{eq:pv-all-time} and independence of the
difference digits in the two halves,
\begin{equation}\label{eq:pv-short-half-pair}
\begin{aligned}
(1-\eta_i)Q_k
&\le\Prob\left(E_k,\max_{0\le j\le k}|M_j|\le600\right)\\
&\le\sum_{x\in\Ord}P_l^{\mathcal D}(x)
P_l^{\mathcal D}(\mathcal Jx).
\end{aligned}
\end{equation}
Combining \eqref{eq:pv-short-half-pair} with
\eqref{eq:pv-short-recurrence-bound} and using $k=2l$, we obtain
\begin{equation}\label{eq:pv-short-midpoint}
\beta^kQ_k\le\frac{\mathcal U_i}{2^{110}(1-\eta_i)},
\qquad
\mathcal U_i=\sum_{x\in\Ord}v_l(x)v_l(\mathcal Jx).
\end{equation}
Using the recurrence \eqref{eq:pv-short-recurrence}, the sums computed by
\path{verification/shannon_prefix_check_independent.py}
are
\[
\begin{aligned}
\mathcal U_1&=37866564099619714958224569975,\\
\mathcal U_2&=631227155144619398804354774512.
\end{aligned}
\]
By \eqref{eq:pv-short-midpoint} and
\eqref{eq:pv-fair-table},
\[
-\log(\beta^kQ_k)
\ge-\log\frac{\mathcal U_i}{2^{110}(1-\eta_i)}
>R_i
\qquad(i=1,2).
\]
Together with \eqref{eq:collision}, this proves
\eqref{eq:pv-short-collision}.
\end{proof}
\begin{lemma}\label{lem:pv-short-gap}
For $\beta=\beta_i$ and $J_i^-$ in \eqref{eq:pv-fair-table},
\begin{equation}\label{eq:pv-short-gap}
H_{1,1/2}(k)-H_{2,1/2}(k)>J_i^-
\qquad(i=1,2).
\end{equation}
\end{lemma}

\begin{proof}
Let
\[
M=\sum_{j=0}^{k-1}\mathbf1_{\{\Delta_j\ne0\}}.
\]
For $0<z<1$, we define
\[
(K_zw)(x)=\frac14
\bigl(zw(\beta x-1)+2w(\beta x)+zw(\beta x+1)\bigr),
\qquad x\in\Ord.
\]
By \eqref{eq:difference-walk} and \eqref{eq:pv-short-return},
\begin{equation}\label{eq:pv-marked-transform}
K_z^k(0,0)=\E[z^M\mathbf1_{E_k}]
=Q_k\E[z^M\mid E_k].
\end{equation}
The kernel $2K_z/(1+z)$ is the difference kernel
in \eqref{eq:midpoint-transition} at a bias $p$ with
$p(1-p)=z/(2(1+z))$.
Hence, by \eqref{eq:midpoint-gaussian},
\begin{equation}\label{eq:pv-marked-maximum}
K_z^n(x,0)\le K_z^n(0,0)
\qquad(x\in\Ord,\ n\ge1).
\end{equation}

We use the parameters
\begin{equation}\label{eq:pv-short-parameters}
\begin{array}{c|cccc}
i&z&T&\Lambda&s\\\hline
1&19/20&883/500&56&3.49198869\\
2&49/50&19017/10000&40&3.20721399
\end{array}
\end{equation}
and the tables
\path{data/shannon_prefix_p1_marked_prices.tsv} and
\path{data/shannon_prefix_p2_marked_prices.tsv},
respectively.
The entries are $2^{60}w(x)$, with
$0\le w\le1$ and $w(0)=1$.
For unlisted states, we set $w(x)=0$ if the bounds
imply $|x|>a_\beta$, and $w(x)=1$ otherwise.
By \eqref{eq:midpoint-constants},
\[
|x|>a_\beta
\quad\Longrightarrow\quad
|\beta x+\delta|\ge\beta|x|-1>|x|
\qquad(\delta\in\{-1,0,1\}).
\]
Thus $K_z^n(x,0)=0$ for $|x|>a_\beta$ and $n\ge1$.

The comparisons on the $11573$ and $35353$ rows,
respectively, give
\begin{equation}\label{eq:pv-marked-rows}
TK_zw(0)<1,\qquad TK_zw(x)\le w(x)
\end{equation}
at every listed $x\ne0$ with $w(x)<1$.

Put $u_n(x)=T^nK_z^n(x,0)$ for $n\ge0$.
We have $u_0=\mathbf1_{\{0\}}\le w$.
Assuming $u_{n-1}\le w$, by
\eqref{eq:pv-marked-rows},
\[
u_n=TK_zu_{n-1}\le TK_zw,
\qquad u_n(0)<1.
\]
At listed states with $w(x)<1$,
\eqref{eq:pv-marked-rows} gives $u_n(x)\le w(x)$.
Where $w(x)=1$, \eqref{eq:pv-marked-maximum} gives
\[
u_n(x)\le u_n(0)<1=w(x).
\]
At unlisted states with $w(x)=0$, we have $u_n(x)=0$.
Thus $u_n\le w$ for every $n\ge0$, and
\begin{equation}\label{eq:pv-marked-bound}
K_z^k(0,0)<T^{-k}.
\end{equation}

By \eqref{eq:quartic-conjugate-bounds},
we may take $m=1$ and $c=2$ in
\eqref{eq:midpoint-height}.
Moreover, by \eqref{eq:midpoint-constants}
and \eqref{eq:quartic-traces},
\[
16a_\beta L_\beta
=\frac{16}{\beta+r-2}
=\begin{cases}
\displaystyle\frac{32}{\sqrt{13}-3}<56,&i=1,\\[5pt]
\displaystyle\frac{16}{\sqrt2-1}<40,&i=2.
\end{cases}
\]
Hence $\Lambda$ in \eqref{eq:pv-short-parameters}
satisfies \eqref{eq:midpoint-constants}.
By \eqref{eq:positive-rates},
\eqref{eq:pressure-rate} and
\eqref{eq:midpoint-iteration},
\[
\beta^{-k}\le\rho(1/2)^k
\le Q_k[1+\Lambda(k+2)].
\]
Combining Jensen's inequality with
\eqref{eq:pv-marked-transform} and
\eqref{eq:pv-marked-bound}, we obtain
\[
z^{\E[M\mid E_k]}
\le\E[z^M\mid E_k]
<\left(\frac{\beta}{T}\right)^k[1+\Lambda(k+2)].
\]
Since $0<z<1$, taking logarithms gives
\begin{equation}\label{eq:pv-marked-mean}
\frac1k\E[M\mid E_k]>
\frac{\log(T/\beta)-k^{-1}\log(1+\Lambda(k+2))}
{\log(1/z)}
=:1-v.
\end{equation}

For $x\in\A_k$, put
\[
p_k(x)=a_{k,1/2}(x),\qquad
q_k(x)=\frac{p_k(x)^2}{Q_k},
\qquad
Y(x)=\frac1{\sqrt k}
\left(2x^{(\zeta)}-\sum_{j=0}^{k-1}\zeta^j\right).
\]
By \eqref{eq:word-reversal},
\eqref{eq:collision-return} and
\eqref{eq:conditional-collision-law},
the sum $\sum_{j=0}^{k-1}U_j\beta^{k-1-j}$
has law $p_k$ and conditional law $q_k$ given $E_k$.

On $E_k$,
\[
\sum_{\substack{0\le j<k\\\Delta_j\ne0}}
(2U_j-1)\zeta^{k-1-j}
=\sum_{j=0}^{k-1}\Delta_j\zeta^{k-1-j}
=Z_k^{(\zeta)}=0.
\]
Conditionally on $(\Delta_0,\ldots,\Delta_{k-1})$,
the variables $2U_j-1$ with $\Delta_j=0$
are independent and uniformly distributed on $\{-1,1\}$.
Consequently, on $E_k$,
\[
\E\left[
\left|\sum_{j=0}^{k-1}(2U_j-1)\zeta^{k-1-j}\right|^2
\,\middle|\,\Delta_0,\ldots,\Delta_{k-1}\right]
=k-M.
\]
By \eqref{eq:pv-marked-mean},
\begin{equation}\label{eq:pv-short-conditional-moment}
\E_{q_k}|Y|^2
=\frac1k\E[k-M\mid E_k]<v.
\end{equation}

By \eqref{eq:relative-entropy-definition}
and Jensen's inequality,
\[
\begin{aligned}
\E_{p_k}\log(1+s|Y|^2)-\KL(p_k\Vert q_k)
&=\sum_{x\in\A_k}p_k(x)
\log\frac{(1+s|Y(x)|^2)q_k(x)}{p_k(x)}\\
&\le\log\left(1+s\E_{q_k}|Y|^2\right).
\end{aligned}
\]
Therefore, by \eqref{eq:finite-gap}
and \eqref{eq:pv-short-conditional-moment},
\begin{equation}\label{eq:pv-short-variational}
H_{1,1/2}(k)-H_{2,1/2}(k)
=\KL(p_k\Vert q_k)
\ge\E_{p_k}\log(1+s|Y|^2)-\log(1+sv).
\end{equation}

Identifying $\mathbb C$ with $\R^2$, we have, under $p_k$,
\[
Y\law\frac1{\sqrt k}
\sum_{j=0}^{k-1}(2U_j-1)\zeta^{k-1-j}.
\]
Let $g_0,\ldots,g_{k-1}$ be independent standard
normal random variables and put
\[
G=\frac1{\sqrt k}\sum_{j=0}^{k-1}g_j\zeta^{k-1-j}.
\]
On any line parametrized by arclength,
$\log(1+s|x|^2)$ has the form
$\log(A+s(t+B)^2)$ with $A\ge1$.
Since
\[
\left|\frac{d^4}{dt^4}\log(A+s(t+B)^2)\right|
=12s^2\left|
\Re\bigl[(\sqrt A+\mathrm i\sqrt s(t+B))^{-4}\bigr]
\right|\le12s^2,
\]
and the first three moments of $2U_j-1$ and $g_j$
agree, successive applications of Taylor's formula give
\begin{equation}\label{eq:pv-short-normal-error}
\left|\E_{p_k}\log(1+s|Y|^2)
-\E\log(1+s|G|^2)\right|
\le k\frac{12s^2(1+3)}{24k^2}
=\frac{2s^2}{k}.
\end{equation}

By \eqref{eq:midpoint-square-sum}
and \eqref{eq:quartic-conjugate-bounds},
\[
\operatorname{Var}(\Re(\xi G))
=\frac1k\sum_{j=0}^{k-1}\Re(\xi\zeta^j)^2
\le\frac12+\frac1k
\qquad(|\xi|=1).
\]
Since $\operatorname{tr}\operatorname{Cov}(G)=\E|G|^2=1$,
both eigenvalues of $\operatorname{Cov}(G)$
are at least $(1-2/k)/2$.
Putting $a=s(1-2/k)$ and using
$\chi_2^2/2\law\operatorname{Exp}(1)$, we obtain
\begin{equation}\label{eq:pv-short-normal-integral}
\E\log(1+s|G|^2)
\ge\int_0^\infty e^{-x}\log(1+ax)\,dx
=a\int_0^\infty\frac{e^{-x}}{1+ax}\,dx.
\end{equation}

For any real polynomial $P$ of degree at most $128$,
\[
\frac1{1+ax}-2P(x)+(1+ax)P(x)^2
=\frac{(1-(1+ax)P(x))^2}{1+ax}\ge0
\qquad(x\ge0).
\]
Let $\ell_0,\ldots,\ell_{128}$ be the orthonormal
Laguerre polynomials for $e^{-x}\,dx$ on $[0,\infty)$,
with $\ell_0=1$, and write
\[
P(x)=\sum_{j=0}^{128}c_j\ell_j(x),
\qquad \mathbf c=(c_0,\ldots,c_{128})^{\mathsf T}.
\]
By the recurrence
\[
x\ell_j(x)=(2j+1)\ell_j(x)
-(j+1)\ell_{j+1}(x)-j\ell_{j-1}(x)
\qquad(j\ge0),
\]
with $\ell_{-1}=0$, the matrix
\[
L_{ij}=\int_0^\infty xe^{-x}\ell_i(x)\ell_j(x)\,dx
\qquad(0\le i,j\le128)
\]
is tridiagonal, with
\[
L_{jj}=2j+1\quad(0\le j\le128),\qquad
L_{j,j+1}=L_{j+1,j}=-(j+1)\quad(0\le j<128).
\]
Consequently,
\[
\begin{aligned}
\int_0^\infty\frac{e^{-x}}{1+ax}\,dx
&\ge\int_0^\infty e^{-x}
\bigl(2P(x)-(1+ax)P(x)^2\bigr)\,dx\\
&=2c_0-\mathbf c^{\mathsf T}(I+aL)\mathbf c.
\end{aligned}
\]
Taking $\mathbf c=(I+aL)^{-1}e_0$,
where $e_0=(1,0,\ldots,0)^{\mathsf T}\in\R^{129}$,
gives
\begin{equation}\label{eq:pv-short-laguerre-integral}
\int_0^\infty\frac{e^{-x}}{1+ax}\,dx
\ge[(I+aL)^{-1}]_{00}.
\end{equation}
Combining \eqref{eq:pv-short-variational},
\eqref{eq:pv-short-normal-error},
\eqref{eq:pv-short-normal-integral} and
\eqref{eq:pv-short-laguerre-integral}, we obtain
\begin{equation}\label{eq:pv-short-laguerre}
H_{1,1/2}(k)-H_{2,1/2}(k)
\ge a[(I+aL)^{-1}]_{00}
-\frac{2s^2}{k}-\log(1+sv)>J_i^-.
\end{equation}
The last comparison uses \eqref{eq:pv-short-parameters},
\eqref{eq:pv-marked-mean} and rational elimination in $I+aL$.
\end{proof}

\section*{Bounds at equal weights}

The constants in \eqref{eq:pv-cell-bound},
\eqref{eq:pv-fair-grid-bounds},
\eqref{eq:pv-short-collision} and
\eqref{eq:pv-short-gap} are the following rational numbers
from \path{data/shannon_bounds_operands.json}:
\begin{equation}\label{eq:pv-fair-table}
\begin{array}{c|rr}
&i=1&i=2\\\hline
G_i^-&132.68340965909280&41.17722397428599\\
E_i&0.01784685017477&0\\
B_i^+&0.09772739980997&0.0054395967396652\\
C_i^+&1.56339308286437&1.4509322517588\\
F_i^+&22.89751518059422&26.31072392632373\\
R_i&10.36959020496622&7.55604386651154\\
J_i^-&0.22742689005130&0.21437792257791
\end{array}
\end{equation}

\begin{proposition}\label{prop:fair-shannon-upper}
With the notation of \eqref{eq:quartic-dimension-bounds},
\begin{equation}\label{eq:pv-fair-conclusion}
a_{i,1}<1-D_1^{(i)}\qquad(i=1,2).
\end{equation}
\end{proposition}

\begin{proof}
By Lemmas~\ref{lem:fair-cell-reference} and~\ref{lem:pv-long-estimates},
\[
N_i\log\beta_i-H_{1,1/2}(N_i)\ge G_i^-+E_i-B_i^+-C_i^+-F_i^+ .
\]
By \eqref{eq:pv-short-collision} and \eqref{eq:pv-short-gap},
$H_{1,1/2}(k)-k\log\beta_i\ge R_i+J_i^-$ for $k=131072$.
Substitution in \eqref{eq:pv-secant} yields
\begin{equation}\label{eq:pv-fair-comparison}
1-D_1^{(i)}\ge
\frac{G_i^-+E_i-B_i^+-C_i^+-F_i^++R_i+J_i^-}{(N_i-k)\log\beta_i}.
\end{equation}
Using \eqref{eq:quartic-log-comparison} as in
\eqref{eq:pv-correlation-comparisons}, we have
$\log\beta_1<0.543535072497870$ and
$\log\beta_2<0.632974319200948$. With \eqref{eq:pv-long-lengths}
and \eqref{eq:pv-fair-table}, we obtain
\begin{align*}
1-D_1^{(1)}&\ge
\frac{118.73963794101653}{(66972230304-131072)\,0.543535072497870}
>a_{1,1},\\
1-D_1^{(2)}&\ge
\frac{21.1805499885532448}{(2400000000000-131072)\,0.632974319200948}
>a_{2,1}.\qedhere
\end{align*}
\end{proof}

\section*{Bounds uniform in the bias}

Recall from \eqref{eq:fair-fourier-minimal} that
\[
\inf_{0\le p\le1}|\varphi_p(\xi)|
=|\varphi_{1/2}(\xi)|
\qquad(\xi\in\R).
\]
We apply \eqref{eq:fourier-positive-deficit}
with the parameters in \path{data/uniform_geometry.json}.
The interval bounds are computed by
\path{verification/uniform.py} using the full precision
of the input parameters.

\begin{proposition}\label{prop:certified-hausdorff-upper}
For every $0<p<1$,
\begin{equation}\label{eq:pv-uniform-claim}
\begin{aligned}
\dim_{\rm H}\nu_{\beta_1,p}=D_1(\nu_{\beta_1,p})&<1-2.11\cdot10^{-23},\\
\dim_{\rm H}\nu_{\beta_2,p}=D_1(\nu_{\beta_2,p})&<1-8.15\cdot10^{-22}.
\end{aligned}
\end{equation}
\end{proposition}

\begin{proof}
We use $C_\lambda=1/P_i'(\lambda)$ as in Lemma~\ref{lem:unit-forcing}
and $D(t)=2\pi^2\sec^2(\pi t)$ as in \eqref{eq:pv-two-core-loss}.
In \eqref{eq:quartic-packet-delay}, we take $\epsilon=-1$.
Thus each delay $L$ multiplies $c$ by $1-r^L$ and $|\mathcal A|$
by $|1-\zeta^L|$. We denote the final coefficient by $c_i$.

For $\beta_1$, we take $K(X)=(1+X+X^{-1})^3$ and $a=-11$ in
\eqref{eq:pv-seed-coefficients}. Then
\[
\ell=27,\qquad c=-C_\beta r^{12}K(\beta),\qquad
\mathcal A=2C_\zeta\zeta^{-12}K(\zeta).
\]
For $0\le j<27$, the entries $H_j=\langle c\beta^j\rangle$ occur
at indices $j-12$ in the table \texttt{U1-coordinates.csv}
generated by \path{verification/uniform.py}. In the notation of
\eqref{eq:pv-two-core-loss}, the bounds $h,\delta,E,\vartheta$
are \texttt{h0}, \texttt{D0}, \texttt{E0}, \texttt{theta},
respectively, in the first parameter set. In particular,
\[
\begin{gathered}
|c|\le h<0.01,\qquad |\mathcal A|\le\delta<0.010147,\\
\sum_{j\in\Z}V(H_j)\le E<12.143280,\qquad \vartheta>0.07804.
\end{gathered}
\]
We apply \eqref{eq:pv-two-core-loss} successively with $L=124$
and $L=489637838$, keeping $h$ fixed. For $e=hr^{L-\ell+1}$, we use
\begin{equation}\label{eq:pv-uniform-update}
\begin{aligned}
W_0&=\sqrt{2D(1/2-\vartheta)\ell E},\qquad
\Delta=\delta|1-\zeta^L|,\\
\vartheta'&=\min\{\vartheta-\Delta-e,1/2-\delta-2hr,1/2-hr\}.
\end{aligned}
\end{equation}
The bound for $W_0$ follows from \eqref{eq:sqrt-V-lipschitz} and
Cauchy--Schwarz. The bound $\vartheta'$ for the distance to
$\tfrac12+\Z$ follows from the two perturbations and the intervening
terms in the proof of \eqref{eq:pv-two-core-loss}.
At both steps, $\Delta+e<\vartheta/2$, $\vartheta'>0.078$ and
$h(1+r^L)r+\Delta<1/2$. After the first step, we replace
$E,\delta,\vartheta$ by the right side of \eqref{eq:pv-two-core-loss},
$\Delta,\vartheta'$ from \eqref{eq:pv-uniform-update},
respectively, and take $\ell=151$. Thus
\begin{equation}\label{eq:pv-uniform-first}
c_1=-C_\beta r^{12}K(\beta)(1-r^{124})(1-r^{489637838}).
\end{equation}

For $\beta_2$, put $\ell=2885$ and
\[
K_b(X)=(1-X^7)\sum_{j=0}^4(-X)^j,\qquad
K_s(X)=(1-X^{2673})K_b(X)=\sum_{j=0}^{2684}k_jX^j.
\]
By \eqref{eq:bounded-unit-solution} and \eqref{eq:bounded-reflection},
$Y_t=\sum_{j=0}^{2684}k_jg_{t-100-j}$ satisfies $Y_t\equiv c\beta^t\pmod1$,
where the coefficients in \eqref{eq:quartic-packet-data} are
\begin{equation}\label{eq:pv-uniform-second}
\begin{aligned}
c&=-C_\beta r^{101}K_s(r),\qquad
a_+=C_r\sum_{j=0}^{2684}k_jr^{\ell-101-j},\\
\mathcal A&=2C_\zeta\zeta^{-101}K_s(\zeta^{-1}).
\end{aligned}
\end{equation}
Indeed, all indices of $g$ are negative for $t<0$ and positive for
$t\ge\ell$. We take $H_t=Y_t$ for $0\le t<\ell$. Then
$|c|,|a_+|<\tau:=10^{-24}$. From the table
\texttt{U2-coordinates.csv} generated by \path{verification/uniform.py}
and \eqref{eq:pv-uniform-second}, the bounds $a_*,\delta,E_c$
(\texttt{peak}, \texttt{D0}, \texttt{E0} in the second parameter set)
satisfy
\[
\begin{gathered}
\max_{0\le j<\ell}|H_j|\le a_*<0.393,\qquad
|\mathcal A|\le\delta<4.675\cdot10^{-6},\\
\sum_{j=0}^{\ell-1}V(H_j)\le E_c<23.705603.
\end{gathered}
\]

We take $L=1846082221$ and $d=L-\ell$, so $c_2=c(1-r^L)$.
For $m\ge1$, let
\[
R(m)=\sqrt{\frac{1-r^{2m}}{1-r^2}},\qquad
Z(m)=\sqrt{\min\{m,m/2+|1-\zeta^2|^{-1}\}} .
\]
By \eqref{eq:quartic-packet-delay}, for $0\le j<\ell$,
\[
H_j^{(-1,L)}-H_j=-cr^{L-j},
\]
\[
H_{L+j}^{(-1,L)}+H_j
=a_+r^{d+j}+\Re(\mathcal A\zeta^{L+j}).
\]
For $0\le j<d$,
\[
H_{\ell+j}^{(-1,L)}
=a_+r^j-cr^{d-j}+\Re(\mathcal A\zeta^{\ell+j}).
\]
By \eqref{eq:whole-path-neutral-square}, the respective Euclidean norms
are at most
\begin{equation}\label{eq:pv-uniform-perturbations}
\begin{aligned}
b_-&=\tau r^{d+1}R(\ell),\qquad
b_+=\delta Z(\ell)+\tau r^dR(\ell),\\
b_0&=\delta Z(d)+\tau(1+r)R(d).
\end{aligned}
\end{equation}
Set
\[
m_c=a_*+\delta+\tau r^d<1/2,\qquad
m_g=2\delta+2\tau<1/2.
\]
Then
\[
|H_j^{(-1,L)}|\le
\begin{cases}
m_c,&0\le j<\ell\ \text{or}\ L\le j<L+\ell,\\
m_g,&\ell\le j<L.
\end{cases}
\]
We use \eqref{eq:pv-uniform-perturbations} and apply
\eqref{eq:sqrt-V-lipschitz} on $[0,\ell)\cup[L,L+\ell)$.
On the remaining indices we use
$V(x)\le D(t)x^2/2$ for $|x|\le t<1/2$.
This gives
\begin{equation}\label{eq:pv-uniform-second-loss}
\sum_{j\in\Z}V(H_j^{(-1,L)})
\le\sum_{q\in\{-,+\}}\left(\sqrt{E_c}+\sqrt{D(m_c)/2}\,b_q\right)^2
+\tfrac12D(m_g)b_0^2+\frac{D(\tau)\tau^2}{1-r^2}.
\end{equation}
By \eqref{eq:quartic-packet-delay}, the exterior tails begin with
moduli at most $\tau r$ and $\tau$, respectively, and $\tau<10^{-23}r$.
The last term accounts for both tails.

For Lemma~\ref{lem:pv-finite-restoration}, we use the following
bounds $E,\Delta,b$ and parameters $J,s,a,T$.
\begin{equation}\label{eq:pv-uniform-inputs}
\begin{array}{c|rr}
&\beta_1&\beta_2\\\hline
E&50.269213491368154&47.626735096900776\\
\Delta&9.497532514076666\cdot10^{-14}&1.105304055834753\cdot10^{-15}\\
b&10^{-2}&10^{-23}\\
J&11\cdot10^{24}&2\cdot10^{26}\\
s&10&105\\
a&9472148/10^{18}&45469543/10^{18}\\
T&50.765330672576&47.627956793957
\end{array}
\end{equation}
The two bounds for $E$ follow from \eqref{eq:pv-two-core-loss} and
\eqref{eq:pv-uniform-second-loss}, respectively. Since
$br+\Delta<1/100$, we may take $C=20$ in \eqref{eq:pv-restored-cost}.
With $c_1$ from \eqref{eq:pv-uniform-first} and the parameters in
\eqref{eq:pv-uniform-inputs}, the program \path{verification/uniform.py}
verifies the comparisons
\begin{equation}\label{eq:pv-uniform-tests}
0<|c_i|<1,\qquad |c_i|\beta^s>1,\qquad
\mathcal L(J)<T,\qquad a^2e^T<1.
\end{equation}
With $N=J+3$ and $M=1+\lfloor(J-s)/2\rfloor$, let
\[
\xi_{j+1}=\pi|c_i|\beta^{s+2j}\qquad(0\le j<M).
\]
By \eqref{eq:pv-uniform-tests}, $\xi_1>\pi$,
$\xi_{j+1}/\xi_j=\beta^2>25/9$ for $1\le j<M$, and
$r^N\xi_M\le\pi|c_i|\beta^{-3}<1$. Thus \eqref{eq:fourier-hypotheses}
holds with $\lambda=25/9$. Since $s+2(M-1)\le J$, we have
\[
|\varphi_{1/2}(\xi_j)|\ge e^{-\mathcal L(J)/2}>a
\qquad(1\le j\le M)
\]
by \eqref{eq:pv-restored-modulus} and \eqref{eq:pv-uniform-tests}.
Consequently, \eqref{eq:fourier-positive-deficit},
\eqref{eq:entropy-rate-limit} and \eqref{eq:dimension-dictionary}
imply, for every $0<p<1$,
\begin{equation}\label{eq:pv-uniform-comparison}
1-D_1(\nu_{\beta,p})\ge\frac{Ma^2/2-2\log N-4}{N\log\beta}
>\frac{Ma^2/2-2\log N-5}{N\log\beta}.
\end{equation}
The last quotient exceeds $2.114348\cdot10^{-23}$ for $\beta_1$
and $8.1557689\cdot10^{-22}$ for $\beta_2$. Equation
\eqref{eq:local-dimension} completes the proof.
\end{proof}

\clearpage

\chapter{Certified dimension enclosures and applications}\label{ch:numeric-summary}

We combine the estimates in
Chapters~\ref{ch:numeric}--\ref{ch:hausdorff-upper}
with Theorem~\ref{thm:rigidity-all-orders}.
We then study the dependence on $p$ and obtain a common
length $n$ such that $\beta_i^nQ_n(p)>1$ for both bases.

By Proposition~\ref{prop:certified-correlation-lower},
\[
1-b_i<D_2^{(i)}\le D_1^{(i)},\qquad i=1,2.
\]

\begin{theorem}
\label{thm:certified-enclosures}
Let $\beta_1,\beta_2$ be the bases in
Proposition~\ref{prop:quartic-bases}.
For every $0<p<1$,
\begin{equation}\label{eq:quartic-uniform-hausdorff-bounds}
\begin{aligned}
D_1(\nu_{\beta_1,p})&<1-2.11\cdot10^{-23},\\
D_1(\nu_{\beta_2,p})&<1-8.15\cdot10^{-22}.
\end{aligned}
\end{equation}

With $D_q^{(i)}$ as in Chapter~\ref{ch:numeric}, we have
\begin{equation}\label{eq:quartic-certified-fair-bounds}
\begin{aligned}
3.261926983770\cdot10^{-9}
&<1-D_1^{(1)}<4.73894960346\cdot10^{-7},\\
2.24818292851456\cdot10^{-7}
&<1-D_2^{(1)}<4.73894960346\cdot10^{-7},\\
1.382003880089\cdot10^{-11}
&<1-D_1^{(2)}<5.693235164354\cdot10^{-7},\\
7.554592387009\cdot10^{-9}
&<1-D_2^{(2)}<5.693235164354\cdot10^{-7}.
\end{aligned}
\end{equation}
Moreover,
\begin{equation}\label{eq:quartic-strict-dimension-order}
0<D_2^{(i)}<D_1^{(i)}<1,\qquad i=1,2.
\end{equation}
All the numerical bounds are exact rational numbers.
\end{theorem}

\begin{proof}
The inequalities \eqref{eq:quartic-uniform-hausdorff-bounds}
follow from Proposition~\ref{prop:certified-hausdorff-upper}.

By Proposition~\ref{prop:certified-correlation-lower},
\begin{equation}\label{eq:quartic-common-lower-bound}
1-D_1^{(i)}\le 1-D_2^{(i)}<b_i,
\qquad i=1,2.
\end{equation}
By Propositions~\ref{prop:certified-correlation-upper}
and~\ref{prop:fair-shannon-upper}, respectively,
\begin{equation}\label{eq:quartic-separate-upper-bounds}
a_{i,2}<1-D_2^{(i)},\qquad
a_{i,1}<1-D_1^{(i)}.
\end{equation}
By \eqref{eq:quartic-common-lower-bound} and
\eqref{eq:quartic-separate-upper-bounds},
\[
a_{i,q}<1-D_q^{(i)}<b_i,
\qquad i=1,2,\quad q=1,2.
\]
Substituting the constants from Chapter~\ref{ch:numeric}
gives \eqref{eq:quartic-certified-fair-bounds}.

Finally, by \eqref{eq:quartic-certified-fair-bounds},
\[
D_1^{(i)}<1.
\]
Since $\beta_i$ is a Salem number in $(1,2)$
and $p=1/2$, Theorem~\ref{thm:rigidity-all-orders}
with $s=1$ and $q=2$ gives
\[
0<D_2^{(i)}<D_1^{(i)}<1,
\qquad i=1,2.
\]
This proves \eqref{eq:quartic-strict-dimension-order}.
\end{proof}

The strict inequality $D_2^{(i)}<D_1^{(i)}$ in
\eqref{eq:quartic-strict-dimension-order}
follows from Theorem~\ref{thm:rigidity-all-orders}.
Since the intervals in \eqref{eq:quartic-certified-fair-bounds}
overlap, they give no positive numerical lower bound for
$D_1^{(i)}-D_2^{(i)}$.

Kleptsyn, Pollicott and Vytnova~\cite[Appendix A.1,
p.~52, first two Salem rows]{KPV} give
\begin{equation}\label{eq:quartic-kpv-lower-bounds}
\begin{aligned}
D_2^{(1)}>0.997968750,\qquad
D_2^{(2)}>0.990312500.
\end{aligned}
\end{equation}
By Proposition~\ref{prop:certified-correlation-lower},
\begin{equation}\label{eq:quartic-improved-lower-bounds}
\begin{aligned}
D_2^{(1)}&>0.999999526105039654,\\
D_2^{(2)}&>0.9999994306764835646.
\end{aligned}
\end{equation}
Both lower bounds improve those in
\eqref{eq:quartic-kpv-lower-bounds}.

\section*{Dependence on the bias}

At base $\beta_i$, Proposition~\ref{prop:pressure},
\eqref{eq:dimension-dictionary} and
\eqref{eq:quartic-certified-fair-bounds} give
\begin{equation}\label{eq:quartic-fair-pressure-lower}
\ppr(1/2)
=(1-D_2^{(i)})\log\beta_i
>a_{i,2}\log\beta_i>0,
\qquad i=1,2.
\end{equation}

\begin{corollary}
\label{cor:quartic-profile-scales}
For the bases $\beta_i$ in Proposition~\ref{prop:quartic-bases},
we use $\theta$, $\mathcal P$ and $b_K$ as in
Proposition~\ref{prop:pressure-change}, and write
$\mathcal P_i$ for $\mathcal P$ at base $\beta_i$.
We set
\[
\underline{\kappa}_i=a_{i,2}\log\beta_i,
\qquad K_1=6,\qquad K_2=8,
\]
where $a_{i,2}$ is as in Chapter~\ref{ch:numeric}.
Then
\begin{equation}\label{eq:quartic-bias-pressure-lower}
\mathcal P_i(\theta(p))>\underline{\kappa}_i>0,
\qquad 0\le p\le1.
\end{equation}
For each $i=1,2$, the function
$p\mapsto D_2(\nu_{\beta_i,p})$ is strictly increasing on
$[0,1/2]$ and strictly decreasing on $[1/2,1]$,
with a unique maximum $D_2^{(i)}<1$ at $p=1/2$.

With $s=|p-1/2|$, for every $p\in[0,1]$,
\begin{equation}\label{eq:quartic-bias-dimension-difference}
\frac{2b_{K_i}(\underline{\kappa}_i)s^2}{\log\beta_i}
\le D_2^{(i)}-D_2(\nu_{\beta_i,p})
\le\frac{\log(1+4s^2)}{\log\beta_i}.
\end{equation}

For $0<p<1$ and $p\ne1/2$, we set
\[
\begin{aligned}
k_i(p)&=\max\{\underline{\kappa}_i,
\log(\beta_i\theta(p))\},\\
B_i(p)&=b_{K_i}(k_i(p)/2),
\qquad v=p(1-p).
\end{aligned}
\]
Then
\begin{equation}\label{eq:quartic-unequal-bias-gap}
D_1(\nu_{\beta_i,p})-D_2(\nu_{\beta_i,p})
\ge
\frac{4s^2B_i(p)^2v}
{(1+2B_i(p)v)\log\beta_i}>0.
\end{equation}
\end{corollary}

\begin{proof}
Let $A_i$ be the matrix in \eqref{eq:toral-shift}
at base $\beta_i$.
By \eqref{eq:quartic-bases},
\[
\|A_1\|_\infty=1+1+1+1=4,\qquad
\|A_2\|_\infty=1+2+1+2=6.
\]
Thus
\[
K_i>\max\{2,1+\|A_i\|_\infty\},
\qquad i=1,2,
\]
as required in Lemma~\ref{lem:scalar-grid}.

Since $\theta(p)\ge1/2$, Proposition~\ref{prop:pressure-change}
and \eqref{eq:quartic-fair-pressure-lower} give
\[
\mathcal P_i(\theta(p))
\ge\mathcal P_i(1/2)
>\underline{\kappa}_i>0.
\]
This proves \eqref{eq:quartic-bias-pressure-lower}.
The strict monotonicity on $[0,1/2]$ and $[1/2,1]$
follows from Theorem~\ref{thm:bias-shape}.

Since
\[
\theta(p)=\frac12+2s^2,
\]
Proposition~\ref{prop:pressure-change} with
$\theta'=1/2$ and $u=\underline{\kappa}_i$ gives
\begin{equation}\label{eq:quartic-bias-pressure-comparison}
2s^2b_{K_i}(\underline{\kappa}_i)
\le\mathcal P_i(\theta(p))-\mathcal P_i(1/2)
\le\log(1+4s^2).
\end{equation}
Since $s=0$ and $\theta(1/2)=1/2$ at $p=1/2$,
both inequalities in
\eqref{eq:quartic-bias-pressure-comparison}
hold with equality.
By \eqref{eq:dimension-dictionary},
\[
\mathcal P_i(\theta(p))-\mathcal P_i(1/2)
=\bigl(D_2^{(i)}-D_2(\nu_{\beta_i,p})\bigr)\log\beta_i.
\]
Substituting into \eqref{eq:quartic-bias-pressure-comparison}
gives \eqref{eq:quartic-bias-dimension-difference}.

By \eqref{eq:collision-return},
\[
Q_n(p)\ge
\Prob(\Delta_0=\cdots=\Delta_{n-1}=0)
=\theta(p)^n.
\]
Hence \eqref{eq:pressure-rate} gives
\begin{equation}\label{eq:quartic-pressure-zero-word}
\mathcal P_i(\theta(p))
\ge\log(\beta_i\theta(p)).
\end{equation}
By \eqref{eq:quartic-bias-pressure-lower}
and \eqref{eq:quartic-pressure-zero-word},
\[
0<k_i(p)\le\mathcal P_i(\theta(p))\le\log\beta_i.
\]
For $0<p<1$ and $p\ne1/2$,
Proposition~\ref{prop:explicit-unequal-gap}
with $\kappa_0=k_i(p)$ gives
\eqref{eq:quartic-unequal-bias-gap}.
\end{proof}

\section*{Collision probabilities at a common length}

By \eqref{eq:midpoint-error-identity} and
\eqref{eq:quartic-collision-error}, for either quartic base we have
\[
\frac{\rho(p)^n}{62(n+2)}
\le Q_n(p)\le\rho(p)^n,
\qquad n\ge1,\quad 0\le p\le1.
\]
By \eqref{eq:pressure-rate} and
\eqref{eq:quartic-bias-pressure-lower},
\begin{equation}\label{eq:quartic-common-length-lower}
\begin{aligned}
\log(\beta_i^nQ_n(p))
&\ge n\mathcal P_i(\theta(p))-\log[62(n+2)]\\
&>na_{i,2}\log\beta_i-\log[62(n+2)].
\end{aligned}
\end{equation}

\begin{corollary}
\label{prop:short-direct-collision}
Let $\beta_1,\beta_2$ be the bases in
Proposition~\ref{prop:quartic-bases}.
We denote $Q_n(p)$ in \eqref{eq:collision}
at base $\beta_i$ by $Q_n^{(i)}(p)$.
At the common length
\begin{equation}\label{eq:quartic-common-length}
n=36\cdot10^{25}-1,
\end{equation}
for every $p\in[0,1]$, we have
\begin{equation}\label{eq:quartic-common-length-log-bounds}
\begin{aligned}
\log(\beta_1^nQ_n^{(1)}(p))&>278,\\
\log(\beta_2^nQ_n^{(2)}(p))&>2826.
\end{aligned}
\end{equation}

For $s_1=1-10^{-65}$ and $s_2=1-10^{-75}$,
\begin{equation}\label{eq:quartic-common-length-energy-bounds}
\begin{aligned}
\beta_i^{s_i n}Q_n^{(i)}(p)>1,\quad
D_2(\nu_{\beta_i,p})<s_i,\quad
I_{s_i}(\nu_{\beta_i,p})=\infty,
\end{aligned}
\quad i=1,2.
\end{equation}
\end{corollary}

\begin{proof}
By \eqref{eq:quartic-bounds},
\[
\frac53<\beta_i<2.
\]
Since
\[
e^{1/2}
\le 1+\frac12+\frac{1/8}{1-1/6}
=\frac{33}{20}<\frac53,
\qquad e>2,
\]
we obtain
\begin{equation}\label{eq:quartic-base-log-bounds}
\frac12<\log\beta_i<1.
\end{equation}

At the length given by \eqref{eq:quartic-common-length},
\[
62(n+2)=2232\cdot10^{25}+62<10^{29}.
\]
Since
\[
e^7>\sum_{j=0}^{11}\frac{7^j}{j!}
=\frac{2959911103}{2851200}>10^3,
\]
we have $e^{70}>10^{30}$, and hence
\begin{equation}\label{eq:quartic-common-length-log-error}
\log[62(n+2)]<70.
\end{equation}

Both constants $a_{i,2}$ in
\eqref{eq:quartic-certified-fair-bounds}
satisfy $a_{i,2}>7\cdot10^{-9}$.
Thus, by \eqref{eq:quartic-common-length-lower},
\eqref{eq:quartic-base-log-bounds} and
\eqref{eq:quartic-common-length-log-error},
\begin{equation}\label{eq:quartic-common-length-strong-bound}
\begin{aligned}
\log(\beta_i^nQ_n^{(i)}(p))
>na_{i,2}\log\beta_i-\log[62(n+2)]
>\frac{7n}{2\cdot10^9}-70
>10^{18}.
\end{aligned}
\end{equation}
Since $10^{18}>2826>278$, this proves
\eqref{eq:quartic-common-length-log-bounds}.

By the definitions of $s_i$ and
\eqref{eq:quartic-base-log-bounds},
\[
0<(1-s_i)n\log\beta_i
<(1-s_i)n
\le 10^{-65}n
<36\cdot10^{-40}
<\frac1{500}.
\]
Together with \eqref{eq:quartic-common-length-strong-bound},
this gives
\[
\begin{aligned}
\log(\beta_i^{s_i n}Q_n^{(i)}(p))
=\log(\beta_i^nQ_n^{(i)}(p))
-(1-s_i)n\log\beta_i>10^{18}-\frac1{500}>0.
\end{aligned}
\]
Therefore, $\beta_i^{s_i n}Q_n^{(i)}(p)>1$.

At base $\beta_i$, by \eqref{eq:pressure-rate},
\[
h_2(p)\le-\frac{\log Q_n^{(i)}(p)}n
<s_i\log\beta_i.
\]
Using \eqref{eq:dimension-dictionary}, we obtain
\[
D_2(\nu_{\beta_i,p})
=\frac{h_2(p)}{\log\beta_i}<s_i.
\]
Finally, \eqref{eq:energy-convergence} gives
\[
I_{s_i}(\nu_{\beta_i,p})=\infty.
\]
This proves \eqref{eq:quartic-common-length-energy-bounds}.
\end{proof}
\section*{Numerical verification}

\begin{record}\label{rec:arithmetic-reproduction}
In the archive~\cite{CFMZverification}, the programs listed
below are in \path{verification/}. The last two columns identify
the rows of \path{results/bounds.csv}.
The eight computed endpoints are recorded in
\path{results/endpoints.json}.

\begin{center}
\begin{tabular}{@{}lclcc@{}}
\toprule
Bound & Comparison & Program & $\beta_1$ & $\beta_2$\\
\midrule
$1-D_2^{(i)}<b_i$
& \eqref{eq:quartic-final-lower-comparison}
& \path{green.py} & \texttt{B1} & \texttt{B2}\\
$a_{i,2}<1-D_2^{(i)}$
& \eqref{eq:pv-correlation-comparisons}
& \path{returns.py} & \texttt{A12} & \texttt{A22}\\
$a_{i,1}<1-D_1^{(i)}$
& \eqref{eq:pv-fair-comparison}
& \path{shannon.py} & \texttt{A11} & \texttt{A21}\\
\eqref{eq:quartic-uniform-hausdorff-bounds}
& \eqref{eq:pv-uniform-comparison}
& \path{uniform.py} & \texttt{U1} & \texttt{U2}\\
\bottomrule
\end{tabular}
\end{center}

The remaining entries, \texttt{BT1} and \texttt{BT2},
follow from \eqref{eq:quartic-common-lower-bound}
without further computation.

For \texttt{B2}, \path{verification/green.py} checks that the
chord through the two sampled points on the graph of $G_h$
is positive at $T_2$ for both sweep orders.
The values in \path{results/green_p2.json} correspond to
\texttt{alternate-reverse}, whereas
\eqref{eq:quartic-forward-comparison} uses \texttt{forward}.

For \texttt{A22}, the $600$ triples used in
\eqref{eq:pv-second-pair-bound} are reconstructed from
\path{data/return_radial_selected_packets.bin} and
\path{data/return_annular_added_packets.bin}.
Their selection from the original arrays is not repeated.

The files \path{docs/data-guide.md} and
\path{docs/reproduction.md} describe the inputs and
the verification procedure, respectively.
\end{record}

\clearpage
\begingroup
\thispagestyle{empty}
\pdfbookmark[-1]{Index of Mathematical Terms}{salem58-terms}
{\Large\bfseries Index of Mathematical Terms\par}
\medskip
\setlength{\parskip}{0pt}
\setlength{\tabcolsep}{1.5pt}
\fontsize{8}{10}\selectfont
\renewcommand{\arraystretch}{1.69}

\newcommand{\IxPage}[2]{\hyperlink{page.\getpagerefnumber{#1}}{#2}}
\newcommand{\IxNumber}[1]{\IxPage{#1}{\pageref*{#1}}}
\newcommand{\IxChapter}[1]{%
\begingroup\def\IxKey{#1}\def\IxIntro{intro}%
\hyperref[#1]{\ifx\IxKey\IxIntro Intro.\else\ref*{#1}\fi}%
\endgroup}
\newcommand{\IxCell}[2][l]{%
\begingroup\renewcommand{\arraystretch}{1.05}%
\begin{tabular}[c]{@{}#1@{}}#2\end{tabular}\endgroup}
\newcommand{\IxHead}{%
\toprule
\textbf{Term} & \textbf{Notation} & \textbf{Ch.} & \textbf{Page}\\
\midrule}

\newcommand{\TermEntry}[4]{%
\IxPage{#4}{\IxCell{#1}} & \hyperref[#4]{\IxCell{#2}} &
\IxChapter{#3} & \IxNumber{#4}\\}
\newcommand{\TermPage}[4]{%
\IxPage{#4}{\IxCell{#1}} & \IxPage{#4}{\IxCell{#2}} &
\IxChapter{#3} & \IxNumber{#4}\\}
\newcommand{\TermPair}[7]{%
\IxPage{#4}{\IxCell{#1}} &
\IxCell{\hyperref[#4]{#2}\\\hyperref[#7]{#5}} &
\IxCell[r]{\IxChapter{#3}\\\IxChapter{#6}} &
\IxCell[r]{\IxNumber{#4}\\\IxNumber{#7}}\\}

\noindent
\begin{minipage}[t]{.474\linewidth}\vspace{0pt}
\begin{tabular*}{\linewidth}{@{\extracolsep{\fill}}llrr@{}}
\IxHead
\TermEntry{Admissible data}{$(Y,H,\gamma,I)$}{ch:orbits}{eq:orbit-margin}
\addlinespace[6.655pt]
\TermEntry{Bernoulli convolution}{$\nu_{\beta,p}$}{ch:arithmetic}{def:word-sums}
\TermEntry{Bias}{$p$}{ch:arithmetic}{def:word-sums}
\TermEntry{Bias dependence of the\\correlation dimension}{$D_2(p),\ p_c$}{ch:bias}{thm:bias-shape}
\TermPage{Binary entropy}{$H(p)$}{ch:entropy}{ch:entropy}
\TermEntry{Block decomposition bound}{$K_\beta(k)$}{ch:arithmetic}{lem:endpoint-split}
\addlinespace[6.655pt]
\TermEntry{Characteristic function of $W$}{$\varphi_p(t)$}{ch:fourier}{eq:signed-binary-fourier}
\TermEntry{Close-pair probability}{$C_p(u)$}{ch:entropy}{eq:close-pair-probability}
\TermPair{Collision pressure}
{$\ppr(p)$}{ch:entropy}{prop:pressure}
{$\mathcal P(\theta)$}{ch:bias}{prop:pressure-change}
\TermEntry{Collision probability}{$Q_n(p)$}{ch:arithmetic}{eq:collision}
\TermEntry{Contraction ratio}{$r=\beta^{-1}$}{ch:arithmetic}{def:word-sums}
\TermEntry{Correlation dimension}{$D_2(\nu)$}{ch:entropy}{eq:correlation-dimension}
\addlinespace[6.655pt]
\TermEntry{Difference walk}{$Z_j,\ \Delta_j$}{ch:arithmetic}{eq:difference-walk}
\TermEntry{Dimension drop}{$D_q(\nu)<1$}{ch:entropy}{eq:one-length}
\TermPair{Dimensions at equal weights\\and their bounds}
{$D_q^{(i)}$}{ch:numeric}{ch:numeric}
{$1-D_q^{(i)}$}{ch:numeric-summary}{eq:quartic-certified-fair-bounds}
\TermPage{Dual torus}{$Y=\widehat{\Ord}$}{ch:rigidity}{eq:affinity-fourier-sum}
\addlinespace[6.655pt]
\TermEntry{Endpoints and masses}{$\A_n,\ a_{n,p}(x)$}{ch:arithmetic}{def:word-sums}
\TermPair{Energy of a measure\\and critical energy}
{$I_s(\nu)$}{ch:entropy}{eq:energy-integral}
{$\E\lvert X-X'\rvert^{-D}$}{ch:finite}{thm:critical-near-energy}
\TermEntry{Entropy gap}{$\gap(p)$}{ch:entropy}{prop:pressure}
\TermEntry{Entropy loss per digit}{$H_{q,p}(1)-h_q(p)$}{app:extreme}{eq:entropy-loss-per-digit}
\TermPage{Entropy of a finite sum\\(including collision entropy)}{$H_{q,p}(n)$\\$H_{2,p}(n)$}{ch:entropy}{ch:entropy}
\TermEntry{Entropy rate}{$h_q(p)$}{ch:entropy}{eq:entropy-rate-limit}
\TermEntry{Entropy rigidity}{$D_s,\ D_q$}{ch:rigidity}{thm:rigidity-all-orders}
\TermEntry{Exact overlap}{$u\ne v$\\$s_n(u)=s_n(v)$}{ch:arithmetic}{def:word-sums}
\TermEntry{Exponential return rate}{$\rho(p)$}{ch:entropy}{eq:pressure-rate}
\addlinespace[6.655pt]
\TermEntry{Finite-length entropy error}{$e_q(n)$}{ch:finite}{eq:finite-entropy-defect}
\TermEntry{Finite sums and word values}{$X_n,\ S_n$\\$x_n(u),\ s_n(u)$}{ch:arithmetic}{def:word-sums}
\TermPage{Forcing term}{$\kappa=P(S)Y$}{ch:orbits}{lem:unit-forcing}
\bottomrule
\end{tabular*}
\end{minipage}\hfill%
\begin{minipage}[t]{.474\linewidth}\vspace{0pt}
\begin{tabular*}{\linewidth}{@{\extracolsep{\fill}}llrr@{}}
\IxHead
\TermPage{Fourier dimension}{$\dim_{\rm F}\nu$}{intro}{intro}
\TermEntry{Fourier product at $p=1/2$}{$\Pi_N(y)$}{ch:correlation-upper}{eq:q-fair-fourier-samples}
\TermPage{Fourier transform}{$\widehat\mu(t)$}{ch:fourier}{ch:fourier}
\addlinespace[2pt]
\TermEntry{Gap normalized by\\binary entropy}{$F(p),\ \delta_\beta$}{ch:bias}{eq:relative-gap-extension}
\TermEntry{Green function of the\\difference walk}{$G_x(s),\ f_s(x)$}{ch:numeric}{eq:quartic-green-function}
\addlinespace[2pt]
\TermPage{Hausdorff dimension}{$\dim_{\rm H}\nu$}{ch:entropy}{eq:close-pair-probability}
\addlinespace[2pt]
\TermEntry{Joining error}{$R$}{ch:fluctuations}{eq:join-information}
\addlinespace[2pt]
\TermEntry{Limiting measure on\\the dual torus}{$\eta,\ b(v)$}{ch:rigidity}{eq:limiting-affinity}
\TermEntry{Logarithmic cosine loss}{$V(x)$}{ch:fourier}{eq:V-definition}
\TermEntry{Logarithmic mass}{$F_n,\ G_n$}{ch:rigidity}{eq:log-endpoint-mass}
\addlinespace[2pt]
\TermPage{Mesh entropy}{$H_q(\nu_{\beta,p},\mathcal D_\delta)$}{ch:entropy}{ch:entropy}
\TermPage{Minimal polynomial}{$P,\ d$}{ch:arithmetic}{lem:endpoint-separation}
\addlinespace[2pt]
\TermEntry{Normalized conditional\\probabilities}{$c_{J,e}(w),\ c_e(w)$}{ch:rigidity}{eq:normalized-digit-sections}
\addlinespace[2pt]
\TermEntry{Order-normalized\\entropy gap}{$G(p,a)$}{ch:uniform}{lem:joint-corner}
\addlinespace[2pt]
\TermEntry{Quartic Salem numbers\\in $(1,2)$}{$\beta_1,\ \beta_2$}{ch:orbits}{prop:quartic-bases}
\addlinespace[2pt]
\TermPage{Rare-digit probability}{$t=\min(p,1-p)$}{ch:entropy}{eq:rare-rate}
\TermEntry{Relative entropy}{$\KL(b\Vert u)$}{ch:entropy}{eq:relative-entropy-definition}
\TermEntry{R\'enyi dimension}{$D_q(\nu)$}{ch:entropy}{eq:dimension-dictionary}
\TermPage{R\'enyi entropy}{$H_q(v),\ H_\infty(v)$}{ch:entropy}{ch:entropy}
\addlinespace[2pt]
\TermPage{Salem number}{$\beta$}{ch:arithmetic}{lem:endpoint-separation}
\TermEntry{Shannon deficit}{$\ssr(p)$}{ch:entropy}{prop:pressure}
\TermPage{Shannon entropy}{$H_1(v)$}{ch:entropy}{ch:entropy}
\TermEntry{Signed series and its\\partial sums}{$W,\ W_N$}{ch:fourier}{lem:signed-factors}
\addlinespace[2pt]
\TermPage{Toral automorphism}{$Ay=M^{\mathsf T}y$}{ch:arithmetic}{eq:dual-orientation}
\TermEntry{Translation affinity}{$b_J(v)$}{ch:rigidity}{eq:translation-affinity}
\TermPair{Trigonometric polynomials,\\full and pruned}
{$R(x)$}{ch:hausdorff-upper}{eq:pv-long-product}
{$\widetilde R_m$}{ch:hausdorff-upper}{eq:pv-pruned-polynomial}
\addlinespace[2pt]
\TermPair{Variance per digit}
{$\sigma_n^2(p),\ \sigma^2(p)$}{ch:fluctuations}{prop:uniform-standard-deviation}
{$\sigma^2(p)=0$}{ch:fluctuations}{eq:zero-variance-full-entropy}
\addlinespace[2pt]
\TermEntry{Weighted return operators}{$K_{t,j}$}{ch:correlation-upper}{eq:q-return-operators}
\bottomrule
\end{tabular*}
\end{minipage}
\par
\clearpage
\endgroup

\subsection*{Funding}

G.~C. is supported by the National Natural Science Foundation of China (NSFC), grant no.~12371126.
X.~F. is supported by the National Science and Technology Council (NSTC), Taiwan, grant no.~114-2115-M-A49-003-MY3.

\subsection*{Use of AI}
The research began before the AI age, and the current proof was developed by the authors over an extended period, during which conversations with OpenAI's ChatGPT (including GPT-4, GPT-4o, GPT-o3, GPT-4.1, GPT-5, GPT-5.1, GPT-5.2, GPT-5.3, GPT-5.4, GPT-5.5, GPT-5.6, GPT-6, GPT-6.1, GPT-6.2, and GPT-6.3) assisted with language editing, \LaTeX{} formatting, and localized mathematical development.
The authors have written the manuscript and take full responsibility for its content.

\phantomsection\label{back:references}
\addcontentsline{toc}{chapter}{References}
\markboth{References}{References}
\begingroup
\renewcommand{\bibname}{References}
\setlength{\parskip}{3pt}

\endgroup

\bigskip
\begingroup
\small
\raggedright
\interlinepenalty=10000

\noindent\textbf{Guozheng Cheng}\hfill
\texttt{gzhcheng@dlut.edu.cn}\par
\nobreak\noindent
School of Mathematical Sciences, Dalian University of Technology,
Dalian, 116024, P. R. China\par\medskip

\noindent\textbf{Xiang Fang}\hfill
\texttt{xfang@nycu.edu.tw}\par
\nobreak\noindent
Department of Applied Mathematics, National Yang Ming Chiao Tung University,
Hsinchu, 300093, Taiwan\par\medskip

\noindent\textbf{Xueqing Ma}\hfill
\texttt{maxueqing4680@mail.dlut.edu.cn}\par
\nobreak\noindent
School of Mathematical Sciences, Dalian University of Technology,
Dalian, 116024, P. R. China\par\medskip

\noindent\textbf{Hongli Zhang}\hfill
\texttt{zhanghongli1@mail.dlut.edu.cn}\par
\nobreak\noindent
School of Mathematical Sciences, Dalian University of Technology,
Dalian, 116024, P. R. China\par\medskip

\endgroup

\end{document}